\documentclass[a4paper,oneside,reqno,11pt]{article}
\usepackage[T1]{fontenc}
\usepackage{iftex}
\ifPDFTeX\usepackage[utf8]{inputenc}\fi
\usepackage{lmodern,amsmath,amssymb,amsthm,mathtools}
\usepackage[textwidth=16.5cm,textheight=24.4cm,centering]{geometry}
\usepackage{microtype,enumitem,etoolbox}
\makeatletter
\patchcmd{\@maketitle}{\vskip 2em}{\vskip .1em}{}{}
\patchcmd{\@maketitle}{\vskip 1.5em}{\vskip .75em}{}{}
\patchcmd{\@maketitle}{\vskip 1em}{}{}{}
\makeatother
\usepackage[hidelinks]{hyperref}
\numberwithin{equation}{section}
\allowdisplaybreaks[2]
\newtheorem{theorem}{Theorem}[section]
\newtheorem{maintheorem}{Theorem}
\renewcommand{\themaintheorem}{\Alph{maintheorem}}

\newtheorem{proposition}[theorem]{Proposition} 
\newtheorem{lemma}[theorem]{Lemma}
\newtheorem{corollary}[theorem]{Corollary}

\newtheorem{example}[theorem]{Example}
\theoremstyle{remark}
\newtheorem{remark}[theorem]{Remark}
\newcommand{\m}{\mathfrak m}
\newcommand{\ord}{\operatorname{ord}}
\newcommand{\MAzero}{\operatorname{MA}_0}
\newcommand{\MA}{\operatorname{MA}}
\newcommand{\PSH}{\operatorname{PSH}}
\title{Mixed Monge-Amp\`ere masses of real order\\ and log canonical thresholds}
\author{PHAM HOANG HIEP}
\date{}
\hypersetup{pdftitle={Mixed Monge-Amp\`ere masses of real order and log canonical thresholds},pdfauthor={Pham Hoang Hiep}}

\providecommand{\C}{\mathbb C}
\providecommand{\R}{\mathbb R}

\providecommand{\supp}{\operatorname{supp}}
\providecommand{\conv}{\operatorname{conv}}
\providecommand{\vol}{\operatorname{vol}}
\providecommand{\covol}{\operatorname{covol}}
\providecommand{\one}{\mathbf 1}
\providecommand{\orth}{\mathbb R_+^n}

\begin{document}
\maketitle
\vspace{-12pt}
\begin{abstract}
We define mixed Monge--Amp\`ere masses of real order for plurisubharmonic functions in the local Cegrell class. We give an integral representation of these masses and prove their log-convexity with respect to the order. We obtain sharp lower bounds for weighted log canonical thresholds and characterize the ideals of finite colength attaining the lower bound for the log canonical threshold in terms of integer mixed masses. We determine the least residual mass for a prescribed first representing measure. When all the weighted log canonical thresholds are prescribed, we determine the least mixed masses of integer order. Using Demailly's approximation theorem, we give formulas for the general and toric infima of the mixed masses of real order. They agree for orders in $[0,2]$ and for all integer orders. In every dimension $n\geq3$, we show that for each order in $(2,3)$ the general infimum can be strictly smaller than the toric infimum. We also give conditions under which the same toric indicator minimizes the mixed masses of all real orders for prescribed thresholds and the weighted log canonical thresholds for prescribed mixed masses.
\end{abstract}
\par\smallskip

\setcounter{tocdepth}{1}
\hypersetup{bookmarksdepth=2}
{\small
\let\tocaddvspace\addvspace
\renewcommand{\addvspace}[1]{\tocaddvspace{0pt}}
\setlength{\baselineskip}{12pt}\tableofcontents}

\section{Introduction and main results}\label{sec:intro}

Let $u$ be a plurisubharmonic (psh) function in the local Cegrell class $\mathcal E_{\rm loc}$ near $0\in\mathbb C^n$, $n\geq2$. We may assume that $u<0$. Put $g(z)=\log\|z\|$ and $d^c=\frac{i}{2\pi}(\bar\partial-\partial)$. The mixed Monge-Amp\`ere masses of $u$ at $0$ are
\[
 e_j(u)=\int_{\{0\}}(dd^cu)^j\wedge(dd^cg)^{n-j},
 \qquad 0\leq j\leq n.
\]

\pagebreak[3]
\begingroup
\addtolength{\abovedisplayskip}{-1.8pt}\addtolength{\belowdisplayskip}{-1.8pt}%
For $0\leq\theta\leq1$ and $j=0,\ldots,n-1$ we define
\begin{equation}\label{mass:def}
\begin{aligned}
 v_\theta(u)&=-(-u)^\theta(-g)^{1-\theta},\\
 e_{j+\theta}(u)&=\int_{\{0\}}(dd^cu)^j\wedge dd^cv_\theta(u)\wedge(dd^cg)^{n-j-1}.
\end{aligned}
\end{equation}
The function $v_\theta(u)$ is psh and belongs to $\mathcal E_{\rm loc}$ (Section~\ref{mass:sec}).

Let $\m$ be the maximal ideal of $\mathcal O=\mathcal O_{\mathbb C^n,0}$. For an $\m$-primary ideal $I=(f_1,\ldots,f_m)$, we put
\[
 u_I=\log|I|=\frac12\log\sum_{i=1}^m|f_i|^2,\qquad e_t(I)=e_t(u_I).
\]
The integer masses do not determine the masses of real order (Section~\ref{sec:facet-formula}).

\begin{example}\label{ex:fractional-monomial-masses}
Let $n=2,\ I=(z_1^2,z_2^3)$ and $J=(z_1^2,z_1z_2,z_2^4)$. Then $e_1(I)=e_1(J)=2$ and $e_2(I)=e_2(J)=6$, whereas for $1<t<2$ we have
\[
e_t(J)=2^{t-1}+4^{t-1}<2\cdot 3^{t-1}=e_t(I).
\]
\end{example}

Let $u\not\equiv-\infty$ be a psh germ at $0$ with Lelong number $e_1(u)$. For $a>0$, $\max(u,ag)\in\mathcal E_{\rm loc}$, and $e_t(\max(u,ag))$ is nondecreasing in $a$ by comparison. We define the \emph{regularized mixed mass} by
\[
 \widehat e_t(u)=\lim_{a\to+\infty}e_t(\max(u,ag)),\qquad 0\leq t\leq n.
\]
The function $t\mapsto\widehat e_t(u)$ is left-continuous on $(0,n]$ with values in $[0,+\infty]$, and $\widehat e_1(u)=e_1(u)$. For $u\in\mathcal E_{\rm loc}$, $\widehat e_t(u)=e_t(u)$ for $0\leq t<n$.

\begin{maintheorem}\label{thm:intro-measures}
Let $u\in\mathcal E_{\rm loc}$ with $e_1(u)>0$. The masses $e_t(u)$ are finite, positive, invariant under bounded changes and local biholomorphic changes of coordinates, and log-convex on $[0,n]$. There are unique finite positive measures $\sigma_j^u$ on $[e_1(u),\infty)$ such that
\[
 e_{j+\theta}(u)=\int_{[e_1(u),\infty)} r^\theta\,d\sigma_j^u(r),
 \qquad 0\leq j<n,\quad 0\leq\theta<1.
\]
The measure $\sigma_j^u$ has mass $e_j(u)$ and first moment $\widehat e_{j+1}(u)$. Moreover, $\sigma_0^u=\delta_{e_1(u)}$ and
\[
 \sigma_j^u((a,\infty))\geq
 \int_{(a,\infty)} r\,d\sigma_{j-1}^u(r),
 \qquad a>0,\quad1\leq j<n.
\]
\end{maintheorem}

We call $\sigma_j^u$ the $j$th \emph{representing measure} of $u$ and write $\sigma_j$ when $u$ is fixed. For $u\in\mathcal E_{\rm loc}$, Corollary~\ref{mass:trace} gives
\[
 \lim_{t\uparrow n}e_t(u)=\widehat e_n(u)\leq e_n(u).
\]
We call $R(u)=e_n(u)-\widehat e_n(u)$ the \emph{residual mass defect} of $u$.
\par\endgroup

\subsection{Mixed masses and weighted log canonical thresholds}\label{sec:intro-thresholds}

\phantomsection\label{notation:lct}%
For a psh germ $u\not\equiv-\infty$ at $0$ and $t>-n$, the weighted log canonical threshold \cite{Ph17} is
\[
 c_t(u)=\sup\{c>0:\|z\|^{2t}e^{-2c u}\in L^1_{\rm loc}(0)\}.
\]
For a positive measurable function $f$ on $[-1,\infty)$, possibly taking the value $+\infty$, put
\[
 J(f)=(n-1)^n\int_{-1}^\infty\frac{dt}{f(t)^n},\qquad
 I_n(u)=J(t\mapsto c_t(u)),
\]
where $1/\infty=0$. By Theorem~\ref{thm:weighted-threshold-main}, $I_n(u)\leq\widehat e_n(u)$.

Assume $e_1(u)>0$ and $\widehat e_n(u)<\infty$. We denote by $\sigma_j^u$ the representing measures of the regularized masses (Proposition~\ref{prop:row-compat}). Put $c_{-n}(u)=0$. By H\"older's inequality, \eqref{eq:weighted-integral-bound} and \eqref{eq:initial-threshold-linear}, $t\mapsto c_t(u)$ is concave, unbounded and equal to $(n+t)/e_1(u)$ on $[-n,1-n]$. In particular, $0<c_1(u)-c_0(u)\leq c'_t(u)\leq1/e_1(u)$ for almost every $-n<t<0$. We denote the left and right derivatives by $c'_{t,-}(u)$ and $c'_{t,+}(u)$, respectively.

We apply the sectional threshold inequality \cite[Theorem~1.2]{Ph23} to Cartesian powers and pass to the limit.

\begin{maintheorem}\label{thm:real-thresholds}
Let $u$ be a psh germ with $e_1(u)>0$ and $\widehat e_n(u)<\infty$. Then
\begin{equation}\label{eq:real-thresholds}
 \exp\left(-\int_{-n}^{s-n}\log c'_t(u)\,dt\right)
 \leq\sup_{a>0}\frac{e_n(\max(u,ag))}{a^{n-s}}
 \leq\widehat e_s(u),\qquad 0\leq s\leq n.
\end{equation}
For $Z=(z^{(1)},\ldots,z^{(m)})\in(\C^n)^m$, put $\varphi_m(Z)=\max_{1\leq i\leq m}u(z^{(i)})$. Then
\begin{equation}\label{eq:power-limit}
 \lim_{m\to+\infty}\widehat e_{ms}(\varphi_m)^{1/m}
 =\sup_{a>0}\frac{e_n(\max(u,ag))}{a^{n-s}}
 \quad\text{uniformly for }s\in[0,n].
\end{equation}
If equality holds throughout \eqref{eq:real-thresholds} for some $s\in(j,j+1)$, $0\leq j<n$, then $\sigma_j^u=\widehat e_j(u)\delta_a$ for some $a>0$ and $t\mapsto c_t(u)$ is affine with slope $1/a$ on $[j-n,j+1-n]$. Both equalities then hold for every $s\in[j,j+1]$.
\end{maintheorem}

Under the hypotheses of Theorem~\ref{thm:real-thresholds}, Jensen's inequality on each interval of length one gives, for $1\leq j\leq n$,
\[
 \widehat e_j(u)\geq\exp\left(-\int_{-n}^{j-n}\log c'_t(u)\,dt\right)
 \geq\prod_{k=1}^j\frac{1}{c_{k-n}(u)-c_{k-1-n}(u)}.
\]
By \eqref{eq:sectional-threshold}, the product is the sectional threshold bound. Equality in the second inequality holds precisely when $t\mapsto c_t(u)$ is affine on each $[k-1-n,k-n]$, $1\leq k\leq j$.

We call $u=\max_{1\leq i\leq n}a_i\log|z_i|$, $0<a_1\leq\cdots\leq a_n$, a diagonal germ. For such a germ, both inequalities in \eqref{eq:real-thresholds} are equalities for every $s$ (Proposition~\ref{prop:diagonal} and Corollary~\ref{cor:diagonal-inverse}).

\subsection{Lower bounds in terms of reciprocal moments}\label{sec:recip-intro}

A function $F:[0,n]\to(0,\infty)$ or $F:(0,n)\to(0,\infty)$ is \emph{realizable} if $F(s)=e_s(u)$ on its domain for some $u\in\mathcal E_{\rm loc}$. For a realizable $F$ on $(0,n)$, we put $F(0)=1$ and $F(n-)=\lim_{s\uparrow n}F(s)$. A toric germ is invariant under independent rotations of the coordinates.

For a realizable $F$ on $(0,n)$ and $t>-n$, put
\begin{equation}\label{eq:intro-extremal-thresholds}
 c_{*,t}(F)=\inf\{c_t(u):u\in\mathcal E_{\rm loc},\ e_s(u)=F(s)
                     \text{ for every }0<s<n\}.
\end{equation}
We call such a germ $u$ a \emph{realization} of $F$ and $c_{*,t}(F)$ the \emph{extremal weighted threshold}. Restricting the infimum to toric realizations gives $c_{*,t}^{\rm tor}(F)$. Throughout the paper $\inf\varnothing=+\infty$.
By Theorem~\ref{thm:intro-measures}, $F$ determines the representing measures $\sigma_j$ of every realization. Put $x_+=\max(x,0)$.

For $-n<t\leq0$ put
\[
 Q_t(F)=\sum_{j=0}^{n-1}\frac{\min(1,(n+t-j)_+)}{F(j)}
             \int_{[F(1),+\infty)}\frac{d\sigma_j(r)}{r}.
\]

The measure $\mu_F=\sum_{j=0}^{n-1}\sigma_j/F(j)$ has mass $n$. For $0\leq x\leq n$ put
\[
 \mathcal R_F(x)=\sup\left\{
 \int_{[F(1),+\infty)}\frac{d\nu(r)}{r}:\;
 0\leq\nu\leq\mu_F,\quad \int_{[F(1),+\infty)}d\nu(r)=x
 \right\}.
\]
In particular, $\mathcal R_F(n)=Q_0(F)$.

For a psh germ $u$ with $e_1(u)>0$ and $\widehat e_n(u)<\infty$, the function $F(s)=\widehat e_s(u)$ on $(0,n)$ is realizable by Theorem~\ref{thm:regularized-realization}. We write $Q_0(u)=Q_0(F)$.

\begin{maintheorem}\label{th:reciprocal}
Let $F$ be realizable on $(0,n)$. Then
\[
c_{*,t}(F)\geq\mathcal R_F(n+t)\geq Q_t(F),\qquad -n<t\leq0.
\]
Moreover, if at least one of the measures $\sigma_j$, $0\leq j<n+t$, is not supported at a single point, then $c_{*,t}(F)>Q_t(F)$. In particular, $c_{*,0}(F)=Q_0(F)$ if and only if each of the measures $\sigma_0,\ldots,\sigma_{n-1}$ is supported at a single point.

In this case, writing $\sigma_j=F(j)\delta_{a_{j+1}}$ for $0\leq j<n$, we have $0<a_1\leq\cdots\leq a_n$. All the minima $c_{*,t}(F)$, $t>-n$, are attained by the same diagonal germ and
\[
c_{*,t}(F)=Q_0(F)+\frac{t}{a_n},\qquad t\geq0.
\]

For a psh germ $u$ with $e_1(u)>0$ and $\widehat e_n(u)<\infty$, we have $c_0(u)=Q_0(u)$ if and only if there exist local holomorphic coordinates $z_1,\ldots,z_n$ centered at $0$ and positive numbers $a_1,\ldots,a_n$ such that
\[
 u\leq\max_{1\leq i\leq n}a_i\log|z_i|+O(1),\qquad
 \widehat e_n(u)=a_1\cdots a_n.
\]
\end{maintheorem}

For $u\in\mathcal E_{\rm loc}$ with $e_1(u)>0$, Theorem~\ref{th:reciprocal} and Jensen's inequality for the probability measures $\sigma_j^u/e_j(u)$ give
\[
 c_0(u)\geq Q_0(u)\geq\sum_{j=1}^n\frac{e_{j-1}(u)}{\widehat e_j(u)}
 \geq\sum_{j=1}^n\frac{e_{j-1}(u)}{e_j(u)}.
\]
Equality in the second inequality holds if and only if each $\sigma_j^u$ is a point mass.

The following corollary proves Bivi\`a-Ausina's conjecture \cite[Remark~3.7(a) in the arXiv version]{BA25} on equality in the Demailly--Pham inequality \cite[Theorem~1.2]{DP14} for $\m$-primary ideals. Rashkovskii studied equality for multi-circled singularities \cite[Theorem~1.5]{Ra15}. Baily treated homogeneous ideals and the two-dimensional formal power series case \cite[Theorem~B and Propositions~6.7 and~6.9]{Ba26}.

\begin{corollary}\label{cor:dp-ideals}
Let $I$ be an $\m$-primary ideal of $\mathcal O$. Then
\[
 c_0(u_I)=\sum_{j=1}^n\frac{e_{j-1}(I)}{e_j(I)}
\]
if and only if there exist local holomorphic coordinates $z_1,\ldots,z_n$ centered at $0$ and positive integers $d_1,\ldots,d_n$ such that
\[
 \overline I=\overline{(z_1^{d_1},\ldots,z_n^{d_n})},
\]
where the bar denotes integral closure.
\end{corollary}

\begin{proof}
The preceding inequalities give $c_0(u_I)=Q_0(u_I)$ in the case of equality. Corollary~\ref{rec:integral-closure} gives the required coordinates. Conversely, by the monic equation criterion in Section~\ref{sec:comparison-algebra}, $u_I=\max_i d_i\log|z_i|+O(1)$. For $d_1\leq\cdots\leq d_n$, Proposition~\ref{prop:diagonal} and Corollary~\ref{cor:diagonal-inverse} give
\[
 e_j(I)=d_1\cdots d_j\quad(1\leq j\leq n),\qquad c_0(u_I)=\sum_{j=1}^n\frac1{d_j}.
\]
\end{proof}

Even if $c_{*,0}(F)=Q_0(F)$, a realization $u$ of $F$ may satisfy $c_0(u)>Q_0(F)$ (Example~\ref{id:equalprofile}). In dimension three the mixed masses of all real orders and the directional Lelong numbers in all local coordinates together do not determine $c_0(u)$ (Theorem~\ref{thm:directional-example}).

\subsection{The least residual mass for a prescribed first representing measure}

Let $\mu$ be a positive measure of mass $d>0$ on $[d,\infty)$. We call $u$ a realization of $\mu$ if $\sigma_1^u=\mu$. For $n=2$, the minimum of $e_2(u)$ over such realizations in $\mathcal E_{\rm loc}$ is $\int_{[d,\infty)}r\,d\mu(r)$ whenever this integral is finite (Theorem~\ref{thm:general-plane}).

For $n\geq3$ put
\[
 D_\mu(s)=\int_{(d,\infty)}\frac{(r-s)_+}{r-d}\,d\mu(r),\qquad s\geq d.
\]
Put $L_0(\mu)=1$, $L_1(\mu)=d$ and
\begin{equation}\label{p7:min-masses}
 L_j(\mu)=d^j+j\int_d^\infty\bigl(s^{j-1}-(s-D_\mu(s))^{j-1}\bigr)\,ds\qquad(2\leq j\leq n).
\end{equation}
Set $\eta_0^\mu=\delta_d$ and $\eta_1^\mu=\mu$. For $2\leq j<n$, define $\eta_j^\mu$ on $[d,\infty)$ by
\begin{equation}\label{p7:min-rows}
\begin{aligned}
 \eta_j^\mu(\{d\})&=\mu(\{d\})^j,\\
 d\eta_j^\mu(r)&=\frac{j}{r-d}
       \left(\int_d^r(s-D_\mu(s))^{j-1}\,ds\right)d\mu(r),\qquad r>d.
\end{aligned}
\end{equation}

In particular, $L_2(\mu)=\int_{[d,\infty)}r\,d\mu(r)$. A germ is circular if it is invariant under $z\mapsto e^{i\theta}z$ for every $\theta\in\mathbb R$.

\begin{maintheorem}\label{p7:first-measure-realization}
Let $n\geq3$ and let $\mu$ be a positive measure of mass $d>0$ on $[d,\infty)$. There exists $u\in\mathcal E_{\rm loc}$ with $\sigma_1^u=\mu$ if and only if
\[
 \int_{[d,\infty)}r^{n-1}\,d\mu(r)<\infty.
\]
Assume that this moment is finite. Then every such $u$ satisfies
\[
 e_n(u)\geq\widehat e_n(u)\geq L_n(\mu).
\]
There is a circular germ $v\in\mathcal E_{\rm loc}$ with $e_n(v)=\widehat e_n(v)=L_n(\mu)$ and $\sigma_j^v=\eta_j^\mu$ for $0\leq j<n$.

For every $u\in\mathcal E_{\rm loc}$ with $\sigma_1^u=\mu$, equality $\widehat e_n(u)=L_n(\mu)$ holds if and only if $\sigma_j^u=\eta_j^\mu$ for $0\leq j<n$.
\end{maintheorem}

\subsection{Weighted thresholds at the least residual mass}

By Theorem~\ref{p7:first-measure-realization}, every realization $u\in\mathcal E_{\rm loc}$ of $\mu$ with $\widehat e_n(u)=L_n(\mu)$ satisfies $e_s(u)=F_\mu(s)$ for $0\leq s<n$, where
\[
F_\mu(j+\theta)=\int_{[d,\infty)}r^\theta\,d\eta_j^\mu(r),\qquad 0\leq j<n,\quad 0\leq\theta<1.
\]
For $s\geq d$, put
\[
 B_\mu(s)=\sup_{r>d}\frac{(r-s)_+}{r-d}\,\mu(\{r\}).
\]
For a Borel function $\lambda:(d,\infty)\to[0,1]$, we define $D_{\lambda\mu}$ and $B_{\lambda\mu}$ by replacing $\mu$ on $(d,\infty)$ by $\lambda\mu$, keeping $d$ fixed.

\begin{maintheorem}\label{p7:min-exact-threshold}
Let $\mu$ be as in Theorem~\ref{p7:first-measure-realization} with finite moment of order $n-1$. For every $t>-n$ we have
\begin{equation}\label{p7:min-exact-formula}
\frac{1}{c_{*,t}(F_\mu)}
=\min_{s\geq d}\max\left\{
\frac{s}{n+t},\frac{D_\mu(s)}{2},B_\mu(s)
\right\}.
\end{equation}
For every Borel function $\lambda:(d,\infty)\to[0,1]$, there is a circular realization $v_\lambda\in\mathcal E_{\rm loc}$ of $F_\mu$ with $e_n(v_\lambda)=\widehat e_n(v_\lambda)=L_n(\mu)$ such that
\begin{equation}\label{p7:min-range-formula}
 \frac1{c_t(v_\lambda)}=\min_{s\geq d}\max\left\{\frac{s}{n+t},\frac{D_{\lambda\mu}(s)}2,B_{\lambda\mu}(s)\right\},\qquad t>-n.
\end{equation}
For $\lambda\equiv1$, the same $v_\lambda$ attains $c_{*,t}(F_\mu)$ for all $t>-n$. For each fixed $t>-n$, varying the constant $\lambda$ from $0$ to $1$ gives the full range $[c_{*,t}(F_\mu),(n+t)/d]$ of $c_t(u)$ among realizations of $F_\mu$, even when $e_n(u)=L_n(\mu)$ is prescribed.
\end{maintheorem}

\subsection{The least mixed masses for prescribed weighted thresholds}

For $f:(-n,\infty)\to(0,\infty)$ and $0\leq t\leq n$, we put
\[
 e_{*,t}(f)=\inf\{e_t(u):u\in\mathcal E_{\rm loc},\ c_s(u)=f(s)
                     \text{ for every }s>-n\}.
\]

We call $e_{*,t}(f)$ the \emph{extremal mixed mass} of order $t$ and denote the corresponding infimum over toric germs by $e_{*,t}^{\rm tor}(f)$.

A toric indicator is a toric psh function homogeneous of degree one in logarithmic coordinates (Section~\ref{sec:facet-formula}).

\begin{maintheorem}\label{thm:inverse-threshold}
Let $n\geq2$.

\smallskip
\noindent{\rm(i)} Let $f:[-1,\infty)\to(0,\infty)$. There exists $u\in\mathcal E_{\rm loc}$ with $c_s(u)=f(s)$ for every $s\geq-1$ if and only if $f$ is nondecreasing and concave, $f(s)/(n+s)$ is nonincreasing and $J(f)<\infty$. In this case the set of values of $e_n(u)$ for such germs is $[J(f),\infty)$. The minimum is attained by a toric indicator in $\mathcal F(\mathbb D^n)$.

\smallskip
\noindent{\rm(ii)} Let $d>0$ and $f:(-n,\infty)\to(0,\infty)$. There exists a psh germ $u$ with $e_1(u)=d$ and $c_s(u)=f(s)$ for every $s>-n$ if and only if $f$ is nondecreasing and concave and
\[
 f(s)=\frac{n+s}{d}\qquad(-n<s\leq1-n).
\]
One can take $u$ to be a toric indicator. Such a germ exists in $\mathcal E_{\rm loc}$ if and only if $J(f)<\infty$, in which case one can take a toric indicator in $\mathcal F(\mathbb D^n)$.

Assume these conditions on $f$, including $J(f)<\infty$. For each integer $1\leq m\leq n$,
\[
 e_{*,m}(f)=e_{*,m}^{\rm tor}(f).
\]
Both infima are attained by a toric indicator, which may depend on $m$. For $m<n$ the minimum depends only on $f|_{(-n,m-n]}$. Moreover,
\[
 \{e_n(u):u\in\mathcal E_{\rm loc},\ c_s(u)=f(s)\text{ for every }s>-n\}
       =[e_{*,n}(f),\infty).
\]
We have
\begin{equation}\label{eq:whole-threshold-minimum}
 e_{*,n}(f)=J(f)\quad\Longleftrightarrow\quad
 f(s)=\frac{n+s}{d}\quad(-n<s\leq-1).
\end{equation}

Moreover, for every $0\leq t\leq n$, we have
\[
 1\leq\frac{e_{*,t}^{\rm tor}(f)}{e_{*,t}(f)}<\frac{3600}{3313}.
\]
The two infima agree for $0\leq t\leq2$. For $0\leq t\leq n-1$, the infimum $e_{*,t}(f)$ is attained.

For every $n\geq3$ and every $2<t<3$, there exists an $\m$-primary ideal $I$ such that $f(s)=c_s(u_I)$, $s>-n$, has four affine pieces and
\[
 e_{*,t}(f)\leq e_t(u_I)<e_{*,t}^{\rm tor}(f).
\]
For this $f$ both infima are attained (Theorem~\ref{deform:strict}).
\end{maintheorem}

In dimension four a common minimizer of $e_3$ and $e_4$ need not exist (Example~\ref{rig9:example}).

By Theorem~\ref{anct:main}, for each psh germ $u$ with $e_1(u)>0$ and $\widehat e_n(u)<\infty$ there exists a toric indicator $v\in\mathcal F(\mathbb D^n)$ with $c_s(v)=c_s(u)$ for all $s>-n$ such that
\[
e_j(v)\leq\widehat e_j(u)\quad(1\leq j\leq n),\qquad
 e_t(v)<\frac{3600}{3313}\,\widehat e_t(u)\quad(0\leq t\leq n).
\]

\begin{samepage}
\begin{maintheorem}\label{thm:inverse-rigidity}
Let $u$ be a psh germ with $e_1(u)>0$. If $\widehat e_n(u)=I_n(u)<\infty$, then
\[
 e_1(u)=\frac{n-1}{c_{-1}(u)},\qquad
 \widehat e_t(u)=e_1(u)^t\quad(0\leq t\leq n-1),
\]
and
\[
 \sigma_{n-1}^u=\left(s\mapsto\frac1{c'_{s,+}(u)}\right)_*
       \left((n-1)^n\frac{c'_{s,+}(u)}{c_s(u)^n}\,ds\right).
\]
Here the subscript $*$ denotes the pushforward of the measure on $(-1,\infty)$. Consequently,
\begin{equation}\label{eq:inverse-last-masses}
 \widehat e_{n-1+\theta}(u)=(n-1)^n\int_{-1}^\infty
             \frac{[c'_s(u)]^{1-\theta}}{c_s(u)^n}\,ds,
             \qquad 0<\theta<1.
\end{equation}
\end{maintheorem}
\end{samepage}

\subsection{Extremal mixed masses and extremal weighted thresholds}\label{sec:paired-intro}

Let $n\geq2$, $0<d_1\leq\cdots\leq d_{n-1}$ and let $\sigma$ be a positive measure supported on $[d_{n-1},\infty)$, of mass $d_1\cdots d_{n-1}$ and finite first moment. For $0\leq\theta\leq1$, put
\begin{equation}\label{pair:mass}
 \begin{aligned}
 F(j+\theta)&=\left(\prod_{i=1}^j d_i\right)d_{j+1}^\theta,
                    &&0\leq j<n-1,\\
 F(n-1+\theta)&=\int_{[d_{n-1},\infty)}r^\theta\,d\sigma(r).
 \end{aligned}
\end{equation}
Here $F(n)=F(n-)$ and only $F|_{(0,n)}$ is prescribed in $c_{*,t}(F)$.

For $s\geq0$ let $\eta(s)\in[0,d_{n-1}]$ be determined by
\[
 \prod_{i=1}^{n-1}\min(d_i,\eta(s))=\sigma((s,\infty)).
\]
Put
\[
 P(r)=\sum_{i=1}^{n-1}\int_{d_i}^{\max(d_i,r)}
 \frac{ds}{\min(d_i,\eta(s))},\qquad r\geq0,
\]
with $1/0=+\infty$.

\begin{maintheorem}\label{thm:extremal-duality}\leavevmode
\begin{enumerate}[wide=0pt,label=\textup{(\roman*)},ref=\themaintheorem\textup{(\roman*)},topsep=\smallskipamount,itemsep=\smallskipamount,parsep=0pt]
\item\label{thm:paired-threshold} There exists a toric indicator $v\in\mathcal F(\mathbb D^n)$ with $e_s(v)=F(s)$ for $0\leq s\leq n$ such that
\begin{equation}\label{pair:ct}
 c_{*,t}(F)=c_{*,t}^{\rm tor}(F)=c_t(v)
 =\min_{r\geq d_1}\frac{n+t+P(r)}r,\qquad t>-n.
\end{equation}

\item\label{thm:paired} Put $f(-n)=0$ and $f(t)=c_{*,t}(F)$ for $t>-n$. Then
\begin{equation}\label{pair:et}
 e_{*,s}(f)=e_{*,s}^{\rm tor}(f)=F(s),\qquad 0\leq s\leq n.
\end{equation}
The function $f$ is affine on $[i-1-n,i-n]$ with slope $1/d_i$ for $1\leq i\leq n-1$.

Conversely, every concave function $f:(-n,\infty)\to(0,\infty)$ with $J(f)<\infty$ whose extension by $f(-n)=0$ is affine on each of these intervals arises in this way from a unique $F$ of the form \eqref{pair:mass}.

\item\label{thm:last-slope} If $d_1=\cdots=d_{n-1}=d$, put
\phantomsection\label{notation:tail}%
\begin{equation}\label{eq:last-profile}
 G_\sigma=F|_{[0,n)},\qquad
 H(a)=\int_d^a\frac{dr}{\sigma((r,\infty))^{1/(n-1)}},\qquad a\geq d.
\end{equation}
Then, for $v$ as in {\rm(i)},
\begin{equation}\label{eq:last-threshold}
 c_{*,t}(G_\sigma)=c_t(v)=\min_{a\geq d}\frac{n+t+(n-1)H(a)}{a},\qquad t>-n.
\end{equation}
For $-n<t\leq-1$, every realization $u$ of $G_\sigma$ satisfies $c_t(u)=(n+t)/d$.
\end{enumerate}
\end{maintheorem}

Formula~\eqref{pair:image} recovers $\sigma$ from $f$. For $u\in\mathcal E_{\rm loc}$, the inequalities $e_s(u)\geq F(s)$, $0\leq s\leq n$, follow already from $c_t(u)=f(t)$ for all $t\geq-1$ and all integers $-n<t<-1$.

For every realizable $F$ on $(0,n)$, Theorem~\ref{int:envelope} gives
\[
 J\bigl(t\mapsto c_{*,t}^{\rm tor}(F)\bigr)
 \leq J\bigl(t\mapsto c_{*,t}(F)\bigr)\leq F(n-).
\]
Each of the first two terms equals $F(n-)$ if and only if $F(n-1)=F(1)^{n-1}$. By Corollary~\ref{cor:last-stability}, this is also equivalent to the existence of a realization $u$ of $F$ with $I_n(u)=F(n-)$.

\subsection{Toric realizations}

If $F$ on $(0,n)$ admits a toric realization, then for each $t>-n$ a toric indicator attains $c_{*,t}^{\rm tor}(F)$ (Proposition~\ref{oc:attained}). For $n=2$, $c_{*,t}(F)=c_{*,t}^{\rm tor}(F)$ for every realizable $F$ on $(0,2)$ and every $t>-2$ (Corollary~\ref{p7:surface-threshold}).

Let $n\geq3$ and let $\mu$ be as in Theorem~\ref{p7:min-exact-threshold}. Then $F_\mu$ admits a toric realization if and only if $\mu|_{(d,\infty)}$ is supported on at most $n$ points (Corollary~\ref{p7:min-toric-obstruction}). In this case we have
\[
 \frac1{c_{*,t}^{\rm tor}(F_\mu)}
 =\min_{s\geq d}\max\left\{\frac{s}{n+t},B_\mu(s)\right\},
 \qquad t>-n.
\]

For $\mu\ne d\delta_d$ this follows from Theorem~\ref{thm:fixed-profile-extremal}. For $\mu=d\delta_d$ it follows from \eqref{p7:min-exact-formula} and the realization $d\cdot g$.

\begin{maintheorem}\label{ratio:all}
Let $n\geq3$ and put
\[
 t_n=n-\frac{n-1}{(1+\sqrt{3-1/n})^2}.
\]
For every $-n<t\leq t_n$, we have
\[
 \sup_F\frac{c_{*,t}^{\rm tor}(F)}{c_{*,t}(F)}
 =\max\{1,\min(n,n+t)\},
\]
where the supremum is taken over all functions $F$ on $(0,n)$ with $F(1)>0$ admitting a toric realization. For $-n<t\leq1-n$, the quotient is one for every such $F$. For $1-n<t\leq t_n$, the supremum is not attained. The value of the supremum is unchanged if these functions are also required to admit a realization by the logarithm of an ideal of finite colength.
\end{maintheorem}

For $0\leq t\leq t_n$, restricting the supremum in Theorem~\ref{ratio:all} to the functions $F_\mu$ admitting a toric realization reduces it from $n$ to $n/2$ (Corollary~\ref{cor:ratio-minimal}).

Section~\ref{mass:sec} recalls the mixed products of Bedford and Taylor \cite{BT76,BT82} and Cegrell's classes \cite{Ce98,Ce04}. For Monge-Amp\`ere measures, Lelong numbers and regularization, see \cite{De87a,De87b,De92,De93}. For the Dirichlet problem and the range of the Monge-Amp\`ere operator, see \cite{ACCP09,Ko94,Ko98}.

\section{Real-order mixed masses and representing measures}\label{sec:real-order-masses}
\subsection{Preliminaries and mixed masses of real order}\label{mass:sec}

We work on a ball centered at $0$ in $\mathbb C^n$ of radius less than one. We use the Euclidean norm $\|\cdot\|$. With the normalization of Section~\ref{sec:intro}, we have $dd^c=\frac{i}{\pi}\partial\bar\partial$ and $(dd^cg)^n=\delta_0$. Throughout the paper, $O(1)$ denotes a function bounded near $0$.
We denote by $\mathbb B^n$ and $\mathbb D^n$ the unit ball and the unit polydisc, respectively. We put $\|z\|_\infty=\max_i|z_i|$. Inequalities between germs are understood near $0$. We use the superscript $*$ to denote upper semicontinuous regularization.

A subset of a domain is pluripolar if locally it is contained in the pole set $\{v=-\infty\}$ of a psh function $v\not\equiv-\infty$. We write $F'_+(b)$ and $F'_-(b)$ for the right and left derivatives of $F$ at $b$, respectively. We write $dV_{2n}$ for Lebesgue measure on $\mathbb C^n$ and $dV$ when the dimension is clear. For nonnegative functions, $F\asymp G$ means $C^{-1}G\leq F\leq CG$ for some constant $C\geq1$. In estimates, $C$ denotes a positive constant which may change from line to line.

\subsubsection{Local classes and mixed masses}

We write $\mathcal O(\Omega)$ and $\PSH(\Omega)$ for the holomorphic and plurisubharmonic functions on a domain $\Omega$, respectively, and $\PSH^{-}(\Omega)$ for the nonpositive plurisubharmonic functions. Functions identically equal to $-\infty$ are excluded unless stated otherwise. A psh germ $u$ has an isolated pole at $0$ if $u(0)=-\infty$ and $u$ is locally bounded outside $0$. When no domain is specified, $\PSH$ denotes the set of psh germs at $0$. Recall that the Lelong number of $u$ at $0$ is given by
\[
 e_1(u)=\liminf_{z\to0}\frac{u(z)}{\log\|z\|}.
\]
In particular, if $0<b<e_1(u)$, then $u\leq bg$ near $0$. Since $\max(u,ag)/g=\min(u/g,a)$ outside $0$, we have
\[
 e_1(\max(u,ag))=\min(e_1(u),a),\qquad a>0.
\]

Recall that a bounded domain $\Omega$ is hyperconvex if there exists a continuous negative psh function $\varphi$ on $\Omega$ such that $\{\varphi<c\}\Subset\Omega$ for every $c<0$.
Following \cite{Ce98,Ce04}, we define $\mathcal E_0(\Omega)$ as the class of bounded negative psh functions $u$ on $\Omega$ such that
\[
 \lim_{\Omega\ni z\to\partial\Omega}u(z)=0,
 \qquad \int_\Omega(dd^cu)^n<+\infty.
\]
A function $u\in\PSH^-(\Omega)$ belongs to $\mathcal F(\Omega)$ if there exists a sequence $u^{(\ell)}\in\mathcal E_0(\Omega)$ decreasing to $u$ on $\Omega$ such that
\[
 \sup_\ell\int_\Omega(dd^cu^{(\ell)})^n<+\infty.
\]
We say that $u\in\mathcal E(\Omega)$ if for every $z\in\Omega$ there exists a decreasing sequence in $\mathcal E_0(\Omega)$ satisfying the same bound and converging to $u$ in a neighborhood of $z$. Equivalently, for every compact subset $K$ of $\Omega$, there exists $v\in\mathcal F(\Omega)$ such that $u=v$ in a neighborhood of $K$.
We denote by $\mathcal E_{\rm loc}$ the class of germs at $0$ having a representative in $\mathcal E(\Omega)$ for some hyperconvex neighborhood $\Omega$ of $0$.
We say that a psh germ $u$ is logarithmically bounded if
\[
 cg-O(1)\leq u\leq bg+O(1)
\]
for some $0<b\leq c$.

\pagebreak[3]
For locally bounded potentials, the mixed Monge-Amp\`ere product is defined by the \mbox{Bedford--Taylor} construction \cite{BT76,BT82}. For potentials in $\mathcal E$, the product is the weak limit of the corresponding products of bounded decreasing approximants; the limit is independent of the approximants. For $u\in\mathcal E_{\rm loc}$, we have $e_0(u)=1$, $e_1(u)$ is the Lelong number of $u$ at $0$ and $e_n(u)$ is the residual Monge-Amp\`ere mass of $u$ at $0$. By \cite[Lemma~2.1]{DP14}, we have
\[
 e_j(u)^2\leq e_{j-1}(u)e_{j+1}(u),\qquad 1\leq j<n.
\] For $u_1,\ldots,u_n\in\mathcal E_{\rm loc}$, write $\MAzero(u_1,\ldots,u_n)=\int_{\{0\}}dd^cu_1\wedge\cdots\wedge dd^cu_n$, and use $u^{[j]}$ for $j$ copies of $u$. An empty wedge product is equal to $1$.

Throughout the paper, $\MAzero$ denotes the classical atom of the mixed product in $\mathcal E_{\rm loc}$. In \cite[Definition~2.7]{Ph23}, the same notation is used for
\[
 \lim_{a\to\infty}
 \MAzero\bigl(\max(u_1,ag),\ldots,\max(u_n,ag)\bigr).
\]
The two expressions coincide if $u_j\geq ag-O(1)$ for $1\leq j\leq n$ and some $a>0$, but need not coincide in general. We denote regularized masses by a hat.
For formal differences of psh germs, mixed masses and integrals of mixed products over $\{0\}$ are understood by multilinearity.

Recall that $\mathcal E_{\rm loc}$ is a convex cone and that if $u\in\mathcal E_{\rm loc}$ and $u\leq v\leq0$ with $v$ psh, then $v\in\mathcal E_{\rm loc}$.
By the comparison principle for mixed masses at $0$ \cite[remark after Lemma~4.1]{ACCP09}, if $u_i\leq v_i+O(1)$ for $1\leq i\leq n$, then
\[
 \MAzero(u_1,\ldots,u_n)\geq\MAzero(v_1,\ldots,v_n).
\]

Let $\pi:(\C^n,0)\to(\C^n,0)$ be a finite holomorphic map of local degree $k$. For $u_1,\ldots,u_n\in\mathcal E_{\rm loc}$, we have $u_j\circ\pi\in\mathcal E_{\rm loc}$, $1\leq j\leq n$, and
\begin{equation}\label{eq:finite-push}
 \pi_*\left(\bigwedge_{j=1}^n dd^c(u_j\circ\pi)\right)
 =k\bigwedge_{j=1}^n dd^cu_j.
\end{equation}
Indeed, let $B$ be a sufficiently small ball centered at $0$ such that $\pi$ has a proper representative over $B$ and $\pi^{-1}(0)=\{0\}$. For smooth functions, \eqref{eq:finite-push} follows from the change of variables formula off the branch locus. By local decreasing approximation, it also holds for bounded psh functions.
Since $B$ is hyperconvex, so is $\pi^{-1}(B)$. For $u\in\mathcal E_0(B)$, we have $u\circ\pi\in\mathcal E_0(\pi^{-1}(B))$ and
\[
 \int_{\pi^{-1}(B)}(dd^c(u\circ\pi))^n=k\int_B(dd^cu)^n.
\]
Hence, by the definition of $\mathcal E$, we have $u_j\circ\pi\in\mathcal E_{\rm loc}$ for $1\leq j\leq n$. By weak convergence of the mixed Monge--Amp\`ere measures for the bounded decreasing approximants in the definition of $\mathcal E$, we obtain \eqref{eq:finite-push}.
In particular,
\[
 \MAzero(u_1\circ\pi,\ldots,u_n\circ\pi)=k\MAzero(u_1,\ldots,u_n).
\]

\subsubsection{Interpolation between consecutive integer masses}

If $u$ is logarithmically bounded, then $u$ is locally bounded outside $0$, $u\in\mathcal E_{\rm loc}$ and, in a neighborhood of $0$,
\[
 cg\leq u\leq bg
\]
for some $0<b\leq c<+\infty$.
Let $u\in\mathcal E_{\rm loc}$ be negative and $0\leq\theta\leq1$. Since the function
\[
 (x,y)\longmapsto-(-x)^\theta(-y)^{1-\theta}
\]
is convex and increasing in each variable on $(-\infty,0)^2$, the function $v_\theta(u)$ defined in \eqref{mass:def} is psh after upper semicontinuous extension at $0$. Moreover,
\[
 v_\theta(u)\geq\theta u+(1-\theta)g.
\]
Hence $v_\theta(u)\in\mathcal E_{\rm loc}$ and the mixed mass in \eqref{mass:def} is finite.
If $u,w$ are logarithmically bounded and $u=w+O(1)$, then $v_\theta(u)=v_\theta(w)+O(1)$, since the first derivatives of the above convex function are bounded when $x/y$ stays in a compact subinterval of $(0,+\infty)$. Hence, by mixed comparison, $e_t(u)=e_t(w)$.

\subsubsection{Radial cutoffs and the residual mass}

Let $u$ be a psh germ. We may assume that $u<0$ near $0$. For every $a>0$, $\max(u,ag)\in\mathcal E_{\rm loc}$ since $\max(u,ag)\geq ag$. By mixed comparison \cite[remark after Lemma~4.1]{ACCP09} and the monotonicity of $v_\theta$, the function $a\mapsto e_t(\max(u,ag))$ is nondecreasing. Thus $\widehat e_t(u)$ is well defined in $[0,+\infty]$.

By Proposition~\ref{mass:singlecut}, we have
\begin{equation}\label{mass:ordered}
 \widehat e_t(u)=\lim_{\varepsilon\downarrow0}\lim_{a\to+\infty}
 e_t\bigl(\max(u+\varepsilon g,ag)\bigr).
\end{equation}

For $u\in\mathcal E_{\rm loc}$ and $j<n$, Theorem~\ref{mass:capbound} identifies the integer masses defined by simultaneous radial truncation in \cite{Ph23} with $e_j(u)$. At $j=n$ the same procedure gives $\widehat e_n(u)$. Corollary~\ref{mass:trace} gives
\[
 \widehat e_n(u)
 =\lim_{a\to\infty}e_n(\max(u,ag))
 =\lim_{t\uparrow n}e_t(u)\leq e_n(u).
\]

\subsubsection{Log-convexity and invariance}

\begin{theorem}\label{mass:convex}
Let $0\leq s<t\leq n$ and $0<\tau<1$.
\begin{enumerate}
\item Let $u$ be a psh germ such that $\widehat e_s(u),\widehat e_t(u)<+\infty$. Then
\[
 \widehat e_{(1-\tau)s+\tau t}(u)\leq
 \widehat e_s(u)^{1-\tau}\widehat e_t(u)^\tau.
\]
In particular, $t\mapsto\log\widehat e_t(u)$ is convex on every interval where $0<\widehat e_t(u)<\infty$. If $e_1(u)>0$, it is convex on $[0,n]$ with values in $\mathbb R\cup\{+\infty\}$.
\item If $u\in\mathcal E_{\rm loc}$, then for $0\leq r<n$,
\[
 e_r(u)=\widehat e_r(u).
\]
All the masses are finite and satisfy
\begin{equation}
 e_{(1-\tau)s+\tau t}(u)\leq e_s(u)^{1-\tau}e_t(u)^\tau.
 \label{mass:global}
\end{equation}
If $e_1(u)>0$, then $t\mapsto\log e_t(u)$ is finite and convex on $[0,n]$. If $e_1(u)=0$, then $e_t(u)=0$ for $0<t<n$.
\end{enumerate}
\end{theorem}

The proof of Theorem~\ref{mass:convex} is given in Sections~\ref{sec:measures}--\ref{sec:truncations}.

\begin{proposition}\label{prop:basic-invariance}
For $0\leq t\leq n$, the regularized masses $\widehat e_t$ are invariant under bounded changes of the potential and local biholomorphic changes of coordinates. They satisfy
\[
 \widehat e_t(cu)=c^t\widehat e_t(u)\quad(c>0),\qquad
 u\leq v+O(1)\ \Longrightarrow\ \widehat e_t(u)\geq\widehat e_t(v).
\]
The same assertions hold for $e_t$ on $\mathcal E_{\rm loc}$.
\end{proposition}
\begin{proof}
For fixed $0<\varepsilon<a$, the germ $\max(u+\varepsilon g,ag)$ is logarithmically bounded. Hence the comparison inequality and invariance under bounded changes follow from mixed comparison and \eqref{mass:ordered}.
Since $v_\theta(cu)=c^\theta v_\theta(u)$, we have $e_t(cu)=c^te_t(u)$ by multilinearity. The identity
\[
\max(cu+\varepsilon g,ag)=c\max\bigl(u+(\varepsilon/c)g,(a/c)g\bigr)
\]
gives $\widehat e_t(cu)=c^t\widehat e_t(u)$ by \eqref{mass:ordered}.

Let $\pi$ be a biholomorphic germ fixing $0$. Suppose first that $u$ is logarithmically bounded. As in Section~\ref{mass:sec}.2, the mean value theorem and the equality $g\circ\pi=g+O(1)$ give
\[
 v_\theta(u)\circ\pi=v_\theta(u\circ\pi)+O(1).
\]
Hence $e_t(u\circ\pi)=e_t(u)$ by \eqref{eq:finite-push} and mixed comparison. For an arbitrary psh germ $u$ we have
\[
 \max(u+\varepsilon g,ag)\circ\pi
 =\max(u\circ\pi+\varepsilon g,ag)+O(1).
\]
Applying the result for logarithmically bounded germs to $\max(u+\varepsilon g,ag)$ and using \eqref{mass:ordered}, we obtain $\widehat e_t(u\circ\pi)=\widehat e_t(u)$.

For $u\in\mathcal E_{\rm loc}$ the assertions at integer orders follow from multilinearity, mixed comparison and \eqref{eq:finite-push}. At noninteger orders they follow from Proposition~\ref{prop:direct}.
\end{proof}
\subsection{Representing measures for logarithmically bounded germs}\label{sec:measures}

For $u\in\mathcal E_{\rm loc}$, $0\leq j<n$ and $a>0$, we put
\[
 T_j^u(a)=\MAzero(u^{[j]},\max(u,ag),g^{[n-j-1]}).
\]

\begin{lemma}\label{mass:row}
Let $0<b\leq c$ and suppose that $cg\leq u\leq bg$ near $0$. For each $0\leq j<n$, there is a unique finite positive measure $\sigma_j^u$ on $[b,c]$ such that, for every $a>0$ and $0\leq\theta\leq1$,
\begin{align}
 T_j^u(a)&=\int_{[b,c]}\min(r,a)\,d\sigma_j^u(r),
 \label{mass:cut}\\
 e_{j+\theta}(u)&=\int_{[b,c]} r^\theta\,d\sigma_j^u(r).
 \label{mass:moment}
\end{align}
In particular, $\sigma_j^u([b,c])=e_j(u)$ and $\int_{[b,c]} r\,d\sigma_j^u(r)=e_{j+1}(u)$.
\end{lemma}
\begin{proof}
For $a,a'>0$ and $0<\tau<1$, we have
\[
\max(u,((1-\tau)a+\tau a')g)\leq(1-\tau)\max(u,ag)+\tau\max(u,a'g).
\]
Hence, by mixed comparison and multilinearity, $T_j^u$ is concave and nondecreasing. Since $cg\leq u\leq bg$, we have
\[
T_j^u(a)=\begin{cases}ae_j(u),&0<a\leq b,\\ e_{j+1}(u),&a\geq c.\end{cases}
\]
Hence $\sigma_j^u:=-D^2T_j^u$ is a finite positive measure supported on $[b,c]$. Since $T_j^u$ is constant on $[c,+\infty)$, we have $(T_j^u)'_+(a)=\sigma_j((a,+\infty))$. Since $T_j^u(0^+)=0$, by Tonelli's theorem,
\[
T_j^u(a)=\int_0^a\sigma_j((s,+\infty))\,ds=\int_{[b,c]}\min(r,a)\,d\sigma_j(r).
\]
Taking $a\leq b$ and $a\geq c$, respectively, gives the total mass and first moment. Uniqueness follows from $\sigma_j=-D^2T_j^u$.

For $0<\theta<1$, we have
\[
r^\theta=\theta(1-\theta)\int_0^{+\infty}\min(r,a)a^{\theta-2}\,da.
\]
The integrals over $(0,\varepsilon)$ and $(1/\varepsilon,+\infty)$ tend uniformly to zero on $[b,c]$ as $\varepsilon\downarrow0$. Hence, for every $0<\delta<1$, we can choose a finite Riemann sum with $a_\ell,\lambda_\ell>0$ such that
\[
(1-\delta)r^\theta\leq\sum_\ell\lambda_\ell\min(r,a_\ell)\leq(1+\delta)r^\theta,\qquad r\in[b,c].
\]
\newpage
Since $b\leq u/g\leq c$ and $g<0$, we have
\[
(1+\delta)v_\theta(u)\leq\sum_\ell\lambda_\ell \max(u,a_\ell g)\leq(1-\delta)v_\theta(u).
\]
By mixed comparison, multilinearity and \eqref{mass:cut},
\[
\begin{aligned}
 (1-\delta)e_{j+\theta}(u)
 &\leq\sum_\ell\lambda_\ell T_j^u(a_\ell)\\
 &=\int_{[b,c]}\sum_\ell\lambda_\ell\min(r,a_\ell)\,d\sigma_j(r)\\
 &\leq(1+\delta)e_{j+\theta}(u).
\end{aligned}
\]
Letting $\delta\downarrow0$, we obtain \eqref{mass:moment}. For $\theta=0,1$ the equality follows from the total mass and the first moment of $\sigma_j$.
\end{proof}

\begin{proposition}\label{prop:mellin-inverse}
With the notation of Lemma~\ref{mass:row}, for $0<\theta<1$ we have
\begin{equation}\label{eq:mellin-integral}
 e_{j+\theta}(u)=\theta(1-\theta)\int_0^\infty T_j^u(a)a^{\theta-2}\,da,
 \qquad \sigma_j^u=-D^2T_j^u.
\end{equation}
The values of $e_{j+\theta}(u)$ on any open subinterval of $(0,1)$ determine $\sigma_j^u$. The function $\theta\mapsto e_{j+\theta}(u)$ is real analytic on $(0,1)$. The function $\theta\mapsto\log e_{j+\theta}(u)$ is strictly convex unless $\sigma_j^u$ is concentrated at a single point, in which case it is affine.
\end{proposition}
\begin{proof}
By \eqref{mass:cut}, \eqref{mass:moment} and Tonelli's theorem, we obtain \eqref{eq:mellin-integral}. Since $0<b\leq c<\infty$, the function $z\mapsto\int_{[b,c]}r^z\,d\sigma_j(r)$ is entire. By \eqref{mass:moment}, its restriction to $(0,1)$ is the real analytic function $\theta\mapsto e_{j+\theta}(u)$. Its values on any open subinterval determine the entire function by the identity theorem. Taking $z=0,1,2,\ldots$ gives all the polynomial moments, which determine $\sigma_j$ by the density of polynomials in $C([b,c])$.

For $0<\theta<1$, we have $e_{j+\theta}(u)>0$, since $e_j(u)\geq b^j>0$. Differentiation under the integral gives
\begin{align*}
 \frac{d^2}{d\theta^2}\log e_{j+\theta}(u)
 &=\frac{\displaystyle\int_{[b,c]}r^\theta(\log r)^2\,d\sigma_j(r)}
 {e_{j+\theta}(u)}\\
 &\quad-\left(\frac{\displaystyle\int_{[b,c]}r^\theta\log r\,d\sigma_j(r)}
 {e_{j+\theta}(u)}\right)^2.
\end{align*}
The right side is nonnegative by the Cauchy--Schwarz inequality. It vanishes precisely when $\log r$ is constant $\sigma_j$-almost everywhere, that is, when $\sigma_j$ is concentrated at one point.
\end{proof}

For $j=0$, we have
\[
 T_0^u(a)=e_1(\max(u,ag))=\min(e_1(u),a).
\]
Thus $\sigma_0^u=\delta_{e_1(u)}$ and $e_\theta(u)=e_1(u)^\theta$ for $0<\theta\leq1$.

\newpage
\subsection{Comparison at integer orders}\label{sec:integer-comparison}

\begin{lemma}\label{lem:mixed-maximum}
Let $n\geq2$ and fix negative germs $w_1,\ldots,w_{n-2}\in\mathcal E_{\rm loc}$. Put
\[
 \mathcal Q(\varphi,\psi)=\MAzero(\varphi,\psi,w_1,\ldots,w_{n-2}),
 \qquad \varphi,\psi\in\mathcal E_{\rm loc}.
\]
If $h=\max(\varphi,\psi)$, then
\begin{equation}
 \mathcal Q(\varphi-h,\psi-h)=0.
 \label{mass:blocki}
\end{equation}
Moreover, the bilinear extension of $\mathcal Q$ to the real vector space of formal differences of negative germs is positive semidefinite. In particular, the Cauchy--Schwarz inequality holds on this space.
\end{lemma}
\begin{proof}
For locally bounded plurisubharmonic $\varphi,\psi$, \cite[Theorem~4, p.~3596]{Bl00} with $k=2$ gives
\[
 (dd^ch)^2=dd^ch\wedge(dd^c\varphi+dd^c\psi)-dd^c\varphi\wedge dd^c\psi.
\]

By the definition of $\mathcal E$, we may replace $\varphi,\psi,w_i$ by representatives in $\mathcal F(\Omega)$ agreeing with them near $0$, for some hyperconvex neighborhood $\Omega$. Let $\varphi^{(\ell)},\psi^{(\ell)},w_i^{(\ell)}$ be decreasing approximants in $\mathcal E_0(\Omega)$ with uniformly bounded total Monge--Amp\`ere masses. Put $h^{(\ell)}=\max(\varphi^{(\ell)},\psi^{(\ell)})$. By comparison, $h^{(\ell)}\in\mathcal E_0(\Omega)$ and
\[
\sup_\ell\int_\Omega(dd^ch^{(\ell)})^n<+\infty.
\]
Applying the above identity to $\varphi^{(\ell)},\psi^{(\ell)}$ and taking the wedge product with $\bigwedge_{i=1}^{n-2}dd^cw_i^{(\ell)}$, we obtain an equality of measures. By decreasing continuity of mixed products in $\mathcal F$ \cite[Section~4]{Ce04}, the equality holds in the limit. Taking the masses at $0$ gives \eqref{mass:blocki}.

By \cite[Theorem~1.4]{KR21}, we have
\[
 \mathcal Q(\varphi,\psi)^2
 \leq\mathcal Q(\varphi,\varphi)\mathcal Q(\psi,\psi).
\]
Hence
\begin{equation}
 \mathcal Q(\varphi-\psi,\varphi-\psi)\geq0.
 \label{mass:psd}
\end{equation}
Every element of the real span of the negative germs in $\mathcal E_{\rm loc}$ is a difference of two such germs. Thus \eqref{mass:psd} proves the last assertion.
\end{proof}

\begin{theorem}\label{mass:glue}
For the measures of Lemma~\ref{mass:row} and $1\leq k<n$,
\begin{equation}
 \sigma_k^u((a,\infty))\geq
       \int_{(a,\infty)} r\,d\sigma_{k-1}^u(r)\qquad(a>0).
 \label{mass:dominance}
\end{equation}
Then
\[
 \left.\frac{d}{dt}\log e_t(u)\right|_{t=k^-}\leq \left.\frac{d}{dt}\log e_t(u)\right|_{t=k^+}.
\]
Equality holds if and only if $d\sigma_k^u(r)=r\,d\sigma_{k-1}^u(r)$.
\end{theorem}
\begin{proof}
Fix the $n-2$ factors $u^{[k-1]},g^{[n-k-1]}$ in $\mathcal Q$. For $0<a\leq a'$, we have $\max(u,a'g,ag)=\max(u,ag)$. Applying \eqref{mass:blocki} to the pairs $(u,ag)$ and $(\max(u,a'g),ag)$ and subtracting, we obtain
\[
 \mathcal Q\bigl(u-\max(u,a'g),ag-\max(u,ag)\bigr)=0.
\]
Since $\mathcal Q(u,g)=e_k(u)$, it follows that
\[
 \mathcal Q(\max(u,ag),\max(u,a'g))
 =T_k^u(a)+a\bigl(T_{k-1}^u(a')-e_k(u)\bigr).
\]
For $a<a'$ we apply \eqref{mass:psd} to $\max(u,ag)$ and $\max(u,a'g)$. Using the preceding formula for the three terms, we obtain
\[
 \frac{T_k^u(a')-T_k^u(a)}{a'-a}
 \geq e_k(u)-T_{k-1}^u(a')+a\,\frac{T_{k-1}^u(a')-T_{k-1}^u(a)}{a'-a}.
\]
As $a'\downarrow a$ the left side tends to $\sigma_k((a,\infty))$. The right side tends to $e_k(u)-T_{k-1}^u(a)+a(T_{k-1}^u)'_+(a)$, which is $\int_{(a,\infty)} r\,d\sigma_{k-1}(r)$ by \eqref{mass:cut}. This proves \eqref{mass:dominance}, including at atoms.

Both measures $d\sigma_k(r)$ and $r\,d\sigma_{k-1}(r)$ have mass $e_k(u)\geq b^k>0$. By \eqref{mass:moment} and the identity
\[
 \log r=\log b+\int_b^c\mathbf1_{\{a<r\}}\,\frac{da}{a},\qquad b\leq r\leq c,
\]
we have
\begin{equation}\label{mass:jump}
 \begin{aligned}
 &\left.\frac{d}{dt}\log e_t(u)\right|_{t=k^+}
 -\left.\frac{d}{dt}\log e_t(u)\right|_{t=k^-}\\
 &\quad=\frac{1}{e_k(u)}\left(\int_{[b,c]}\log r\,d\sigma_k(r)
               -\int_{[b,c]}r\log r\,d\sigma_{k-1}(r)\right)\\
 &\quad=\frac{1}{e_k(u)}\int_b^c\left(\sigma_k((a,\infty))
       -\int_{(a,\infty)}r\,d\sigma_{k-1}(r)\right)\frac{da}{a}\geq0.
 \end{aligned}
\end{equation}
The last inequality follows from \eqref{mass:dominance}. Since the two moment formulas agree at $k$, Proposition~\ref{prop:mellin-inverse} gives convexity across $k$. If the derivatives agree, the two tails in \eqref{mass:dominance} are equal almost everywhere on $[b,c)$, hence everywhere on this interval by right continuity. They agree also for $a<b$ and $a\geq c$ by equality of the total masses and the support condition. Thus $d\sigma_k(r)=r\,d\sigma_{k-1}(r)$. The converse follows from \eqref{mass:jump}. In this case
\[
 e_t(u)=\int_{[b,c]} r^{t-k+1}\,d\sigma_{k-1}(r),\qquad k-1<t<k+1.\qedhere
\]
\end{proof}

\subsection{Radial truncations and local mixed masses}\label{sec:truncations}

Let $u\in\mathcal E_{\rm loc}$. Its radial cutoffs satisfy $\max(u,ag)\searrow u$ as $a\to\infty$. Weak convergence of \mbox{Monge-Amp\`ere} measures does not imply convergence of their atoms at $0$. We prove convergence of the mixed masses at all integer indices below $n$.

\subsubsection{Estimates at integer orders}

\begin{theorem}\label{mass:capbound}
Let $u,v\in\mathcal E_{\rm loc}$ be negative and let $a>0$. We put $h=\max(u,av)$. For integers $1\leq j\leq n$ write
\[
 \Delta_j=\int_{\{0\}}\bigl((dd^cu)^j-(dd^ch)^j\bigr)\wedge(dd^cv)^{n-j}.
\]
For every integer $1\leq j<n$ we have
\begin{equation}\label{mass:rate}
 0\leq\Delta_j\leq\frac{\Delta_{j+1}}{a}
 \leq\frac{\Delta_n}{a^{n-j}}\leq\frac{e_n(u)}{a^{n-j}}.
\end{equation}
Moreover,
\[
 a\Delta_j=\int_{\{0\}}\bigl((dd^cu)^j-(dd^ch)^j\bigr)\wedge dd^ch\wedge(dd^cv)^{n-j-1}.
\]
In particular, $\Delta_j\searrow0$ as $a\to\infty$ for $1\leq j<n$.

More generally, fix $1\leq k<n$ and negative germs
\[
 u_1,\ldots,u_k,v,w_1,\ldots,w_{n-k-1}\in\mathcal E_{\rm loc}.
\]
Let $a_i>0,\ h_i=\max(u_i,a_i v)$ for $1\leq i\leq k$. Then
\begin{align*}
 0&\leq\MAzero(u_1,\ldots,u_k,v,w_1,\ldots,w_{n-k-1})
   -\MAzero(h_1,\ldots,h_k,v,w_1,\ldots,w_{n-k-1})\\
 &\leq\sum_{i=1}^k\frac{1}{a_i}\MAzero(u_i,u_1,\ldots,u_k,w_1,\ldots,w_{n-k-1}).
\end{align*}
\end{theorem}
\begin{proof}
For any fixed $n-2$ factors, the bilinear form $\mathcal Q$ of Section~\ref{sec:integer-comparison} satisfies, by \eqref{mass:blocki},
\[
 a\mathcal Q(u-h,v)=\mathcal Q(u-h,h).
\]
Both sides are nonnegative by mixed comparison \cite{ACCP09}.
For $0\leq i<j$, take the remaining factors to be $u^{[j-1-i]},h^{[i]},v^{[n-j-1]}$. Summing over $i$ gives the asserted identity for $a\Delta_j$. Since $u\leq h$,
\[
 \Delta_{j+1}-a\Delta_j
 =\MAzero\bigl(u^{[j]},u-h,v^{[n-j-1]}\bigr)\geq0.
\]
This gives \eqref{mass:rate} by induction. Monotonicity in $a$ follows from mixed comparison.

For the last assertion we replace $u_i$ by $h_i$ successively, starting with $u_1$. At the $i$th step we use \eqref{mass:blocki} with $\varphi=u_i$, $\psi=a_i v$ and the remaining factors
$h_1,\ldots,h_{i-1},u_{i+1},\ldots,u_k,w_1,\ldots,w_{n-k-1}$.
By mixed comparison, we have
\[
 0\leq\mathcal Q(u_i-h_i,v)
 =\frac{1}{a_i}\mathcal Q(u_i-h_i,h_i)
 \leq\frac{1}{a_i}\mathcal Q(u_i,u_i).
\]
Comparing with the original factors and summing over $i$, we obtain the desired inequality.
\end{proof}

If $e_n(u)=\widehat e_n(u)$, then by \eqref{mass:rate} with $v=g$, we have
\[
e_j(u)-e_j(\max(u,ag))=o(a^{j-n})\qquad(a\to+\infty),\quad j=1,\ldots,n-1.
\]

\subsubsection{The mixed-product formula at real orders}

\begin{proposition}\label{prop:direct}
Let $u\in\mathcal E_{\rm loc}$ be negative and let $t=j+\theta$, where $j\in\{0,\ldots,n-1\}$ and $0<\theta<1$. Then
\[
 \widehat e_t(u)=e_t(u)=\int_{\{0\}}(dd^cu)^j\wedge dd^cv_\theta(u)\wedge(dd^cg)^{n-j-1}.
\]
Moreover, for every $a>0$ we have
\begin{equation}\label{eq:sharp-fractional-error}
\begin{aligned}
 0&\leq e_t(u)-e_t(\max(u,ag))\\
 &\leq a^{\theta-1}\bigl(e_{j+1}(u)-e_{j+1}(\max(u,ag))\bigr)
 \leq a^{\theta-1}e_{j+1}(u).
\end{aligned}
\end{equation}
\end{proposition}
\begin{proof}
For $j\geq1$, Theorem~\ref{mass:capbound} with $v=g$ gives
\[
 T_j^u(a)-e_{j+1}(\max(u,ag))=a\bigl(e_j(u)-e_j(\max(u,ag))\bigr).
\]
Since
\[
 \max\bigl(u+v_\theta(\max(u,ag)),\max(u,ag)+a^\theta g\bigr)=\max(u,ag)+v_\theta(\max(u,ag)),
\]
we apply \eqref{mass:blocki} to the two germs on the left with the remaining factors $u^{[i]},\max(u,ag)^{[j-1-i]},g^{[n-j-1]}$. Summing over $0\leq i<j$, we obtain
\[
 \int_{\{0\}}\big((dd^cu)^j-(dd^c\max(u,ag))^j\big)\wedge dd^c\big(v_\theta(\max(u,ag))-a^\theta g\big)\wedge(dd^cg)^{n-j-1}=0.
\]
Both identities hold also for $j=0$.
By concavity of $r^\theta$, we have
\[
 v_\theta(u)+\theta a^{\theta-1}\max(u,ag)\geq v_\theta(\max(u,ag))+\theta a^{\theta-1}u.
\]
Hence, by mixed comparison,
\begin{align*}
 e_t(u)-e_t(\max(u,ag))
 &\leq \theta a^{\theta-1}\bigl(e_{j+1}(u)-T_j^u(a)\bigr)
       +a^\theta\bigl(e_j(u)-e_j(\max(u,ag))\bigr)\\
 &\leq a^{\theta-1}\bigl(e_{j+1}(u)-e_{j+1}(\max(u,ag))\bigr).
\end{align*}

By mixed comparison, $T_j^u(a)\leq e_{j+1}(u)$ and $e_t(u)\geq e_t(\max(u,ag))$. This proves \eqref{eq:sharp-fractional-error}. Letting $a\to+\infty$, we obtain $\widehat e_t(u)=e_t(u)$.

By subadditivity of $r^\theta$, for every $\varepsilon>0$ we have
\[
 v_\theta(u)+\varepsilon^\theta g
 \leq v_\theta(u+\varepsilon g)\leq v_\theta(u).
\]
By mixed comparison,
\[
\begin{aligned}
 0&\leq e_t(u+\varepsilon g)
   -\MAzero\bigl((u+\varepsilon g)^{[j]},v_\theta(u),g^{[n-j-1]}\bigr)\\
  &\leq\varepsilon^\theta e_j(u+\varepsilon g).
\end{aligned}
\]
By multilinearity, the mixed mass is a polynomial in $\varepsilon$ with constant term $e_t(u)$. Since $e_j(u+\varepsilon g)$ is bounded as $\varepsilon\downarrow0$, we obtain
\[
\lim_{\varepsilon\to0^+}e_t(u+\varepsilon g)=e_t(u).\qedhere
\]
\end{proof}

\subsubsection{Convergence of the mixed masses of radial cutoffs}

\begin{proposition}\label{mass:singlecut}
Let $u\not\equiv-\infty$ be a negative psh germ at $0$. For every real $0\leq t\leq n$,
\begin{equation}\label{eq:integer-single}
 \widehat e_t(u)
 =\lim_{a\to\infty}e_t(\max(u,ag))
 =\lim_{\varepsilon\downarrow0}\lim_{a\to\infty}e_t(\max(u,ag)+\varepsilon g).
\end{equation}
On the first interval $\widehat e_t(u)=e_1(u)^t$ for $0<t\leq1$. If $e_1(u)=0$, then $\widehat e_t(u)=0$ for $0<t\leq n$.
\end{proposition}
\begin{proof}
For every $a,\varepsilon>0$ we have
\[
 \max(u+\varepsilon g,(a+\varepsilon)g)=\max(u,ag)+\varepsilon g.
\]
By Section~\ref{sec:measures},
\[
 e_t(\max(u,ag)+\varepsilon g)=(\min(e_1(u),a)+\varepsilon)^t,\qquad 0<t\leq1.
\]
Assume that $e_1(u)=0$. By mixed comparison,
\[
 0\leq e_i(\max(u,ag))\leq a^{i-1}e_1(\max(u,ag))=0,\qquad 1\leq i\leq n.
\]
By multilinearity, $e_i(\max(u,ag)+\varepsilon g)=\varepsilon^i$ for $i=0,\ldots,n$. By the moment formula and H\"older's inequality on each unit interval, $e_t(\max(u,ag)+\varepsilon g)\leq\varepsilon^t$ for $0\leq t\leq n$. Since $\max(u,ag)+\varepsilon g\leq\varepsilon g$, the reverse inequality follows from mixed comparison. Hence
\[
 0\leq e_t(\max(u,ag))\leq e_t(\max(u,ag)+\varepsilon g)=\varepsilon^t,\qquad 0<t\leq n.
\]
Letting $\varepsilon\downarrow0$, we obtain $e_t(\max(u,ag))=\widehat e_t(u)=0$ for $0<t\leq n$. This proves \eqref{eq:integer-single} when $e_1(u)=0$, since $e_0=1$.

Assume now that $e_1(u)>0$. Let $0<b<e_1(u)$. For $a>b$, we have $\max(u,ag)\leq bg$ near $0$. Since
\[
 (1+\varepsilon/b)\max(u,ag)\leq \max(u,ag)+\varepsilon g\leq \max(u,ag),
\]
by mixed comparison and homogeneity we obtain
\[
 e_t(\max(u,ag))\leq e_t(\max(u,ag)+\varepsilon g)
 \leq(1+\varepsilon/b)^t e_t(\max(u,ag)),\qquad 0\leq t\leq n.
\]
Letting first $a\to\infty$ and then $\varepsilon\downarrow0$, we obtain \eqref{eq:integer-single}, including the case $\widehat e_t(u)=+\infty$. The formula on the first interval follows by taking the same limits for $0<t\leq1$.
\end{proof}

\pagebreak[3]
\begin{proof}[Proof of Theorem~\ref{mass:convex}]
If $e_1(u)=0$, the first assertion follows from Proposition~\ref{mass:singlecut}. Suppose that $e_1(u)>0$. For $a>e_1(u)$, the germ $\max(u,ag)$ is logarithmically bounded. By Lemma~\ref{mass:row} and Proposition~\ref{prop:mellin-inverse}, the function $t\mapsto\log e_t(\max(u,ag))$ is convex on each interval $[j,j+1]$. For $n\geq2$, Theorem~\ref{mass:glue} gives convexity on $[0,n]$. Hence
\[
 e_{(1-\tau)s+\tau t}(\max(u,ag))
 \leq e_s(\max(u,ag))^{1-\tau}e_t(\max(u,ag))^\tau.
\]
Letting $a\to+\infty$ gives
\[
 \widehat e_{(1-\tau)s+\tau t}(u)
 \leq\widehat e_s(u)^{1-\tau}\widehat e_t(u)^\tau.
\]
By Proposition~\ref{mass:singlecut}, $\widehat e_t(u)=e_1(u)^t$ for $0<t\leq1$. For $1<t\leq n$ with $\widehat e_t(u)<+\infty$, applying the preceding inequality at $0$ and $t$ with $\tau=1/t$ gives
\[
 e_1(u)=\widehat e_1(u)\leq\widehat e_t(u)^{1/t}.
\]
Thus $\widehat e_t(u)\geq e_1(u)^t>0$ on $[0,n]$.

Now let $u\in\mathcal E_{\rm loc}$. By \eqref{mass:rate} with $v=g$ and the equality $e_0(u)=1$, we have
\[
 \widehat e_j(u)=\lim_{a\to\infty}e_j(\max(u,ag))=e_j(u),\qquad 0\leq j<n.
\]
For noninteger orders the equality follows from Proposition~\ref{prop:direct}. By mixed comparison,
\[
 \widehat e_n(u)=\lim_{a\to\infty}e_n(\max(u,ag))\leq e_n(u)<+\infty.
\]
Thus \eqref{mass:global} follows from the log-convexity of $\widehat e_t(u)$. If $e_1(u)=0$, Proposition~\ref{mass:singlecut} gives $e_t(u)=0$ for $0<t<n$.
\end{proof}

If $cg\leq u\leq bg$ near $0$, where $0<b\leq c$, then $\max(u,ag)=u$ near $0$ for $a>c$. Hence, by Proposition~\ref{mass:singlecut}, $\widehat e_t(u)=e_t(u)$ for $0\leq t\leq n$.

\begin{corollary}\label{mass:trace}
For every psh germ $u\not\equiv-\infty$ and every $0<s\leq n$,
\[
 \lim_{t\uparrow s}\widehat e_t(u)=\widehat e_s(u),
\]
including the case $\widehat e_s(u)=+\infty$. In particular, for $u\in\mathcal E_{\rm loc}$,
\begin{equation}\label{eq:endpoint-trace}
 \lim_{t\uparrow n}e_t(u)
 =\widehat e_n(u)
 =\lim_{a\to\infty}e_n(\max(u,ag)).
\end{equation}
Moreover, $e_n(u)-\widehat e_n(u)\geq0$.
\end{corollary}
\begin{proof}
If $e_1(u)=0$, the first assertion follows from Proposition~\ref{mass:singlecut}. Assume that $e_1(u)>0$. For $a>e_1(u)$, the germ $\max(u,ag)$ is logarithmically bounded. By Lemma~\ref{mass:row}, the function $t\mapsto e_t(\max(u,ag))$ is continuous on $[0,n]$. Hence
\[
 \liminf_{t\uparrow s}\widehat e_t(u)\geq
 \sup_{a>e_1(u)} e_s(\max(u,ag))=\widehat e_s(u).
\]
If $\widehat e_s(u)<\infty$, Theorem~\ref{mass:convex} and $\widehat e_0(u)=1$ give $\widehat e_t(u)\leq\widehat e_s(u)^{t/s}$ for $0<t<s$. Hence $\limsup_{t\uparrow s}\widehat e_t(u)\leq\widehat e_s(u)$. This proves the first assertion, also when $\widehat e_s(u)=+\infty$. For $u\in\mathcal E_{\rm loc}$, Theorem~\ref{mass:convex} identifies the regularized and classical masses below $n$, and Proposition~\ref{mass:singlecut} gives the last equality in \eqref{eq:endpoint-trace}.
\end{proof}

\newpage
\subsection{Representing measures for regularized mixed masses}\label{sec:general-measures}

\begin{proposition}\label{prop:row-compat}
Let $u$ be a psh germ with $e_1(u)>0$. Suppose that $1\leq m\leq n$ is an integer with $\widehat e_m(u)<\infty$. For each $0\leq j<m$ there is a unique finite positive measure $\sigma_j^u$ on $[e_1(u),\infty)$ such that
\begin{equation}\label{eq:scalar-rows}
 \widehat e_{j+\theta}(u)=\int_{[e_1(u),\infty)} r^\theta\,d\sigma_j^u(r)\quad(0\leq\theta\leq1).
\end{equation}
Moreover, $\sigma_0^u=\delta_{e_1(u)}$ and, for $1\leq j<m$ and $a>0$,
\begin{equation}\label{eq:scalar-dom}
 \sigma_j^u((a,\infty))\geq \int_{(a,\infty)} r\,d\sigma_{j-1}^u(r).
\end{equation}
For fixed $j$, the function $\theta\mapsto \widehat e_{j+\theta}(u)$ is real analytic on $(0,1)$. Its logarithm is strictly convex unless $\sigma_j^u$ is concentrated at one point, in which case the logarithm is affine. For $u\in\mathcal E_{\rm loc}$ we can take $m=n$, and $\widehat e_t(u)=e_t(u)$ for $0\leq t<n$.
\end{proposition}

\begin{proof}
Put $d=e_1(u)$ and let $b>d$. Since $u\leq ag$ near $0$ for every $0<a<d$, by Lemma~\ref{mass:row} the measures $\sigma_j^{\max(u,bg)}$, $0\leq j<m$, are supported on $[d,b]$. Moreover,
\[
 \sigma_j^{\max(u,bg)}([d,b])=e_j(\max(u,bg))\leq\widehat e_j(u),\qquad
 \int_{[d,b]}r\,d\sigma_j^{\max(u,bg)}(r)=e_{j+1}(\max(u,bg))\leq\widehat e_{j+1}(u).
\]
By Theorem~\ref{mass:convex}, the right-hand sides are finite. The first moment bounds imply tightness. Along a common sequence $b\to\infty$, the measures converge weakly to finite positive measures $\sigma_j^u$. By truncating $r$ we obtain
\[
 \int_{[d,\infty)}r\,d\sigma_j^u(r)\leq\widehat e_{j+1}(u).
\]
For $0\leq\theta<1$ and $c>d$, we have
\[
 \int_{(c,\infty)}r^\theta\,d\sigma_j^{\max(u,bg)}(r)\leq c^{\theta-1}\widehat e_{j+1}(u).
\]
By weak convergence and this estimate, along the chosen sequence,
\[
 \int_{[d,\infty)}r^\theta\,d\sigma_j^u(r)
 =\lim_{b\to\infty}e_{j+\theta}(\max(u,bg))=\widehat e_{j+\theta}(u),\qquad 0\leq\theta<1.
\]
Since $r^\theta\leq1+r$ for $0\leq\theta\leq1$, by dominated convergence and Corollary~\ref{mass:trace},
\[
 \int_{[d,\infty)}r\,d\sigma_j^u(r)=\lim_{\theta\uparrow1}\widehat e_{j+\theta}(u)=\widehat e_{j+1}(u).
\]
This proves \eqref{eq:scalar-rows}.

Since $|r^z|\leq1+r$ for $0\leq\operatorname{Re}z\leq1$, the function
\[
 z\longmapsto\int_{[d,\infty)}r^z\,d\sigma_j^u(r)
\]
is continuous on the closed strip and holomorphic in its interior. By the identity theorem and continuity, its values on any open subinterval of $(0,1)$ determine its restriction to the imaginary axis. This restriction is the Fourier transform of $(\log)_*\sigma_j^u$. Thus $\sigma_j^u$ is uniquely determined, and $\sigma_j^{\max(u,bg)}$ converges weakly to $\sigma_j^u$ as $b\to\infty$.

\pagebreak[3]
Since $\widehat e_\theta(u)=d^\theta$ for $0\leq\theta\leq1$, we have $\sigma_0^u=\delta_d$. Real analyticity follows from the holomorphic extension. The assertion on strict convexity follows as in Proposition~\ref{prop:mellin-inverse}, since $d>0$ and the first moment is finite.

For $1\leq j<m$, the measures $r\,d\sigma_{j-1}^{\max(u,bg)}$ converge vaguely to $r\,d\sigma_{j-1}^u$. Moreover,
\[
 \lim_{b\to\infty}e_j(\max(u,bg))=\widehat e_j(u)=\int_{[d,\infty)}r\,d\sigma_{j-1}^u(r).
\]
Hence the convergence is weak. Applying \eqref{mass:dominance} to $\max(u,bg)$ and letting $b\to\infty$, we obtain \eqref{eq:scalar-dom} at every common continuity point of the two tails. Since both tails are right continuous, it holds for every $a>0$.
\end{proof}

\begin{proof}[Proof of Theorem~\ref{thm:intro-measures}]\phantomsection\label{pr:A}%
Theorem~\ref{mass:convex} and Proposition~\ref{prop:basic-invariance} give log-convexity and invariance. Since $\widehat e_n(u)\leq e_n(u)<\infty$, Proposition~\ref{prop:row-compat} applies with $m=n$. The identities $\widehat e_t(u)=e_t(u)$ for $t<n$ and $\widehat e_n(u)=\lim_{t\uparrow n}e_t(u)$ give the assertion.
\end{proof}

Fix $u\in\mathcal E_{\rm loc}$ with $e_1(u)>0$. For $a>0$ and $0\leq j<n$, we have
\begin{equation}\label{eq:cutoff-base}
\begin{aligned}
 T_j^u(a)&=\int_{[e_1(u),\infty)}\min(r,a)\,d\sigma_j^u(r)\\
 &=e_{j+1}(\max(u,ag))+a\bigl(e_j(u)-e_j(\max(u,ag))\bigr).
\end{aligned}
\end{equation}
For $j\geq1$, the last equality follows from Theorem~\ref{mass:capbound}. For $j=0$, both sides are equal to $\min(e_1(u),a)$.
For $b>\max(e_1(u),a)$, applying \eqref{mass:cut} and the last equality to $\max(u,bg)$, we obtain
\[
\begin{aligned}
\int_{[e_1(u),b]}\min(r,a)\,d\sigma_j^{\max(u,bg)}(r)
&=e_{j+1}(\max(u,ag))\\
&\quad+a\bigl(e_j(\max(u,bg))-e_j(\max(u,ag))\bigr).
\end{aligned}
\]
By Proposition~\ref{prop:row-compat}, $\sigma_j^{\max(u,bg)}$ converges weakly to $\sigma_j^u$ as $b\to+\infty$. Moreover, by \eqref{mass:rate} and $e_0=1$, we have $e_j(\max(u,bg))\to e_j(u)$ for $0\leq j<n$. Since $r\mapsto\min(r,a)$ is bounded and continuous, letting $b\to+\infty$ gives the first equality in \eqref{eq:cutoff-base}.

The one-sided difference quotients of $\min(r,a)$ with respect to $a$ are bounded by one. Hence, by dominated convergence,
\[
(T_j^u)'_+(a)=\sigma_j^u((a,\infty)),\qquad
(T_j^u)'_-(a)=\sigma_j^u([a,\infty)).
\]
In particular, $\sigma_j^u=-D^2T_j^u$, where $D^2$ denotes the second distributional derivative on $(0,\infty)$.

For $0<a<b$, applying \eqref{eq:cutoff-base} to $u$ and $\max(u,bg)$ and using $\max(u,bg,ag)=\max(u,ag)$, we obtain
\[
 T_j^u(a)-T_j^{\max(u,bg)}(a)
 =a\bigl(e_j(u)-e_j(\max(u,bg))\bigr).
\]
Taking the negative second distributional derivative in $a$ yields
\begin{equation}\label{eq:local-cap-measures}
 \sigma_j^u|_{(0,b)}=\sigma_j^{\max(u,bg)}|_{(0,b)}
 \qquad(b>e_1(u),\ 0\leq j<n).
\end{equation}

\newpage
\begin{corollary}\label{gap:rec}
Let $u\in\mathcal E_{\rm loc}$ with $e_1(u)>0$. For $a>0$ and $0\leq j<n$, we have
\begin{align}
 C_j^u(a)&:=\int_{[e_1(u),\infty)}(a-r)_+\,d\sigma_j^u(r)
 =a e_j(\max(u,ag))-e_{j+1}(\max(u,ag)),\label{gap:rec1}\\
 e_{j+\theta}(u)&=\int_{[e_1(u),\infty)}r^\theta\,d\sigma_j^u(r),\qquad 0<\theta<1.\label{gap:rec2}
\end{align}
Two such germs $u,v$ satisfy $e_s(u)=e_s(v)$ for every $0<s<n$ if and only if $e_j(\max(u,ag))=e_j(\max(v,ag))$ for every $a>0$ and $1\leq j\leq n$.
\end{corollary}
\begin{proof}
Since $\sigma_j^u$ has mass $e_j(u)$, we have $C_j^u(a)=a e_j(u)-T_j^u(a)$. Thus \eqref{gap:rec1} follows from \eqref{eq:cutoff-base}. By \mbox{Proposition}~\ref{prop:row-compat}, \eqref{gap:rec2} determines $\sigma_j^u$ uniquely. Starting with $e_0(\max(u,ag))=1$, we obtain $e_1(\max(u,ag)),\ldots,\allowbreak e_n(\max(u,ag))$ successively from \eqref{gap:rec1}. Conversely, $D_a^2(a-r)_+=\delta_r$ on $(0,\infty)$. Differentiating \eqref{gap:rec1} twice in the sense of distributions gives $\sigma_j^u$, and \eqref{gap:rec2} then gives $e_s(u)$ for $0<s<n$.
\end{proof}

% Preserve the numbering of the subsequent statements and equations.
\begingroup
\theoremstyle{plain}
\newtheorem{mixedcutoffs}{Theorem}
\renewcommand{\themixedcutoffs}{\thetheorem a}
\begin{mixedcutoffs}\label{thm:mixed-radial-cutoffs}
Let $u\in\mathcal E_{\rm loc}$ with $e_1(u)>0$. For $0<a_1\leq\cdots\leq a_n$ we have
\begin{equation*}\tag{\theequation a}\label{eq:mixed-radial-cutoffs}
 \MAzero(\max(u,a_1g),\ldots,\max(u,a_ng))
 =\prod_{j=1}^n a_j-\sum_{j=1}^n\left(\prod_{1\leq k<j}a_k\right)C_{n-j}^u(a_j),
\end{equation*}
where the empty product is $1$.
For arbitrary $u,v\in\mathcal E_{\rm loc}$, we have $e_t(u)=e_t(v)$ for every $0<t<n$ if and only if
\[
 \MAzero(\max(u,a_1g),\ldots,\max(u,a_ng))
 =\MAzero(\max(v,a_1g),\ldots,\max(v,a_ng))
\]
for all $a_1,\ldots,a_n>0$.
\end{mixedcutoffs}
\begin{proof}
We first prove \eqref{eq:mixed-radial-cutoffs}. For $n=1$ it follows from \eqref{gap:rec1} with $j=0$. Suppose $n\geq2$. For $0<a\leq b$ we have $\max(u,ag)=\max(u,bg,ag)$. By \eqref{mass:blocki}, for any $w_1,\ldots,w_{n-2}\in\mathcal E_{\rm loc}$,
\[
 \mathcal Q(ag-\max(u,ag),\max(u,bg)-\max(u,ag))
 =0.
\]
In the mixed product in \eqref{eq:mixed-radial-cutoffs}, replace $\max(u,a_j g)$ by $a_jg$ successively for $j=1,\ldots,n$. In the difference at the $j$th step, the preceding identity allows us to replace $\max(u,a_k g)$ by $\max(u,a_j g)$ for every $k>j$. Thus, by \eqref{gap:rec1}, the increase in mass at this step is
\[
\begin{aligned}
 &\left(\prod_{1\leq k<j}a_k\right)
 \MAzero\bigl(g^{[j-1]},a_jg-\max(u,a_j g),
 \max(u,a_j g)^{[n-j]}\bigr)\\
 &\quad=\left(\prod_{1\leq k<j}a_k\right)
 \bigl(a_j e_{n-j}(\max(u,a_j g))-e_{n-j+1}(\max(u,a_j g))\bigr)\\
 &\quad=\left(\prod_{1\leq k<j}a_k\right)C_{n-j}^u(a_j).
\end{aligned}
\]
Summing over $j$ and using $e_n(g)=1$, we obtain \eqref{eq:mixed-radial-cutoffs}.

We now prove the equivalence for all $n\geq1$. If $e_1(u)=0$, then $e_t(u)=0$ for $0<t<n$ by Theorem~\ref{mass:convex}, and the mixed mass is at most $e_1(u)\prod_{j=2}^n a_j=0$ by comparison. If $e_1(u)>0$, then $e_{1/2}(u)=e_1(u)^{1/2}>0$ and the mixed mass is $b^n$ when all levels are equal to $b$ with $0<b<e_1(u)$. It therefore suffices to consider $u,v$ with positive Lelong numbers.

\newpage
By \eqref{gap:rec2} and Proposition~\ref{prop:row-compat}, equality of the masses of real order on $(0,n)$ gives $\sigma_j^u=\sigma_j^v$ for $0\leq j<n$. The mixed masses are then equal by symmetry and \eqref{eq:mixed-radial-cutoffs}. Conversely, fix $0<b<\min(e_1(u),e_1(v))$. Since $\max(u,bg)=\max(v,bg)=bg$ near $0$, taking $j$ levels equal to $a>0$ and the remaining $n-j$ levels equal to $b$ gives
\[
 b^{n-j}e_j(\max(u,ag))=b^{n-j}e_j(\max(v,ag)),\qquad 1\leq j\leq n.
\]
The conclusion follows from Corollary~\ref{gap:rec}.
\end{proof}
\endgroup

\begin{proposition}\label{prop:finite-support}
Let $u\in\mathcal E_{\rm loc}$ with $e_1(u)>0$. Suppose that the measures $\sigma_j^u$, $0\leq j<n$, are supported on $[e_1(u),b]$ for some $b<\infty$. Then
\[
 e_t(\max(u,bg))=e_t(u)\quad(0\leq t<n),\qquad
 e_n(\max(u,bg))=\widehat e_n(u)=\lim_{t\uparrow n}e_t(u).
\]
\end{proposition}
\begin{proof}
By \eqref{eq:scalar-rows} and \eqref{eq:cutoff-base}, $T_j^u(b)=\widehat e_{j+1}(u)$ for $0\leq j<n$. Hence
\[
 \widehat e_{j+1}(u)-e_{j+1}(\max(u,bg))
 =b\bigl(e_j(u)-e_j(\max(u,bg))\bigr).
\]
Starting with $e_0=1$, we obtain by induction
\[
 e_j(\max(u,bg))=\widehat e_j(u),\qquad 0\leq j\leq n.
\]
For $j<n$ the two measures $\sigma_j^u$ and $\sigma_j^{\max(u,bg)}$ thus have the same mass $e_j(u)$. Since $e_1(\max(u,bg))=e_1(u)$, Lemma~\ref{mass:row} and Proposition~\ref{prop:row-compat} show that the second measure is also supported on $[e_1(u),b]$. If $b>e_1(u)$, the two measures agree on $(0,b)$ by \eqref{eq:local-cap-measures}, hence also at $b$. If $b=e_1(u)$, both are concentrated at $b$. The assertion follows from \eqref{gap:rec2} and \eqref{eq:endpoint-trace}.
\end{proof}

\subsection{Local representing measures and atoms at the Lelong number}
\label{sec:local-slope-measures}

Let $u$ be a negative psh germ with $d=e_1(u)>0$ and fix $0\leq j<n$. For $d<b<a$, we have
\[
\max(u,bg)=\max(u,ag,bg).
\]
Hence, by \eqref{eq:local-cap-measures},
\[
\sigma_j^{\max(u,ag)}|_{[d,b)}=\sigma_j^{\max(u,bg)}|_{[d,b)}.
\]
Since these restrictions are compatible and every compact subset of $[d,+\infty)$ is contained in $[d,b)$ for some $b>d$, they define a unique positive Radon measure $\sigma_j^u$ such that
\begin{equation}\label{eq:local-slope-measure}
\sigma_j^u|_{[d,b)}=\sigma_j^{\max(u,bg)}|_{[d,b)},\qquad b>d.
\end{equation}
If $\widehat e_{j+1}(u)<+\infty$, then by Proposition~\ref{prop:row-compat} the cutoff measures converge weakly to the measure defined by \eqref{eq:scalar-rows}. By \eqref{eq:local-slope-measure}, their integrals against compactly supported continuous functions on $[d,b)$ are constant for cutoff levels greater than $b$. Hence the two definitions agree.

\phantomsection\label{notation:slope}%
Put
\begin{equation}\label{eq:local-least-atoms}
\gamma_j(u)=\sigma_j^u(\{d\})=\sigma_j^{\max(u,bg)}(\{d\}),\qquad b>d.
\end{equation}
If $u\in\mathcal E_{\rm loc}$, then
\[
\gamma_j(u)=(T_j^u)'_-(d)-(T_j^u)'_+(d).
\]
\newpage
In particular, $\gamma_0(u)=1$. By \eqref{eq:scalar-dom} and the equality of the total mass of $\sigma_j^{\max(u,bg)}$ and the first moment of $\sigma_{j-1}^{\max(u,bg)}$, we have
\[
0\leq\gamma_j(u)\leq d\gamma_{j-1}(u),\qquad 1\leq j<n.
\]
If $u=v+O(1)$, then $\max(u,bg)=\max(v,bg)+O(1)$. Hence $\sigma_j^u=\sigma_j^v$ and $\gamma_j(u)=\gamma_j(v)$.

\vspace{6.7pt}
For $a>0$, define $C_j^u(a)$ by the integral in \eqref{gap:rec1} with the measure in \eqref{eq:local-slope-measure}. If $b>\max(d,a)$, then $C_j^u(a)=C_j^{\max(u,bg)}(a)$, since $(a-r)_+=0$ for $r\geq b$. Applying \eqref{gap:rec1} to $\max(u,bg)$, we obtain
\begin{equation}\label{eq:local-cutoff-recurrence}
 C_j^u(a)=a e_j(\max(u,ag))-e_{j+1}(\max(u,ag)).
\end{equation}
Since $C_j^u(d)=0$, we have
\begin{equation}\label{p1:def}
 \gamma_j(u)=(C_j^u)'_+(d)=\lim_{a\downarrow d}\frac{C_j^u(a)}{a-d}.
\end{equation}
Indeed, for $a>d$,
\[
 \gamma_j(u)\leq\frac{C_j^u(a)}{a-d}
 \leq\sigma_j^u([d,a))\longrightarrow\gamma_j(u)\qquad(a\downarrow d),
\]
since $\sigma_j^u$ is finite on compact sets.

\section{Minkowski inequalities and the equality case}\label{sec:minkowski}

\phantomsection\label{notation:root}%
We put
\[
 \mathcal W=\{u\in\PSH:u\geq cg-O(1)
                     \text{ for some }c>0\}.
\]
For $a>0$, the radial truncation $\max(u,ag)$ belongs to $\mathcal W$. Every germ in $\mathcal W$ with positive Lelong number has two-sided logarithmic bounds.

\begin{theorem}\label{thm:minkowski}
For $u,v\in\mathcal E_{\rm loc}$ and every $0<t\leq n$,
\begin{equation}\label{eq:minkowski}
 e_t(u+v)^{1/t}\leq e_t(u)^{1/t}+e_t(v)^{1/t}.
\end{equation}
For arbitrary psh germs the same inequality holds with $\widehat e_t$ in place of $e_t$, allowing infinite values. Both masses are positively homogeneous of degree $t$ for $0<t\leq n$ and convex for $1\leq t\leq n$. For $0<t\leq1$, their $t$-th roots are the Lelong number, and equality holds.
\end{theorem}

In this section we write $E_t=e_t$ on $\mathcal E_{\rm loc}$ or $E_t=\widehat e_t$ for arbitrary germs.

\begin{theorem}\label{thm:minkowski-equality}
Let $1<t\leq n$ and suppose $E_t(u),E_t(v)<\infty$. If one mass is zero, equality holds in the corresponding Minkowski inequality. Otherwise put
\[
 \varphi=\frac{u}{E_t(u)^{1/t}},\qquad \psi=\frac{v}{E_t(v)^{1/t}},\qquad
 w=\max(\varphi,\psi).
\]
Equality holds if and only if
\begin{equation}\label{eq:minkowski-equality}
 E_t(w)=1.
\end{equation}
At $t=n$, $E_n$ denotes $e_n$ in the classical inequality and $\widehat e_n$ in the regularized inequality.

For positive masses and $t=j+\theta$, $j\in\{1,\ldots,n-1\}$, $0<\theta<1$, \eqref{eq:minkowski-equality} is equivalent to
\begin{equation}\label{eq:minkowski-equality-caps}
 e_{j+1}(\max(\varphi,ag))=e_{j+1}(\max(\psi,ag))=e_{j+1}(\max(w,ag))\qquad\text{for every }a>0.
\end{equation}
It suffices to check these equalities along an unbounded sequence of common cutoff levels. If $\widehat e_{j+1}(\varphi),\widehat e_{j+1}(\psi)<+\infty$, then \eqref{eq:minkowski-equality-caps} is also equivalent to
\begin{equation}\label{eq:minkowski-equality-hat}
 \widehat e_{j+1}(\varphi)=\widehat e_{j+1}(\psi)=\widehat e_{j+1}(w).
\end{equation}
For $u,v\in\mathcal E_{\rm loc}$ these masses are finite and the hats may be omitted if $j+1<n$. For $n-1<t<n$ we use $\widehat e_n$ in \eqref{eq:minkowski-equality-hat}.
\end{theorem}

\subsection{Mixed products and radial truncations}

Let $n\geq2$. Fix $w_1,\ldots,w_{n-2}\in\mathcal E_{\rm loc}$ and let $\mathcal Q$ be as in Lemma~\ref{lem:mixed-maximum}. By this lemma (see also \cite[Theorem~1.4]{KR21} and \cite[Theorem~4]{Bl00}), for $u,v$ in the real span of $\mathcal E_{\rm loc}$ we have
\begin{equation}\label{eq:minkowski-cauchy-schwarz}
 \mathcal Q(u,v)^2\leq\mathcal Q(u,u)\mathcal Q(v,v),\qquad
 \mathcal Q(u-v,u-v)\geq0.
\end{equation}
If $u,v\in\mathcal E_{\rm loc}$ and $w=\max(u,v)$, then
\begin{equation}\label{eq:minkowski-maximum}
 \mathcal Q(u-w,v-w)=0.
\end{equation}

\begin{proposition}\label{prop:minkowski-truncation}
Let $u\in\mathcal E_{\rm loc}$ and $a>0$. The function
\[
 t\longmapsto a^{-t}\bigl(\widehat e_t(u)-e_t(\max(u,ag))\bigr)
\]
is nondecreasing and convex on $[0,n]$. For $0<t<s\leq n$,
\begin{equation}\label{eq:minkowski-truncation}
 0\leq\widehat e_t(u)-e_t(\max(u,ag))
 \leq\frac{t}{s}\,a^{t-s}\bigl(\widehat e_s(u)-e_s(\max(u,ag))\bigr).
\end{equation}
If $a\geq e_1(u)$ and $1<t<s\leq n$, then $t/s$ can be replaced by $(t-1)/(s-1)$. Both constants are optimal. The estimates also hold for arbitrary psh germs, allowing infinite masses.
\end{proposition}
\begin{proof}
Since $\max(u/a,g)=\max(u,ag)/a$, by Proposition~\ref{prop:basic-invariance} we may replace $u$ by $u/a$ and assume $a=1$. Put $\Psi(t)=\widehat e_t(u)-e_t(\max(u,g))$. If $e_1(u)=0$, then $\widehat e_t(u)=e_t(\max(u,g))=0$ for $t>0$ by Proposition~\ref{mass:singlecut}. Suppose $e_1(u)>0$. By Lemma~\ref{mass:row} applied on intervals decreasing to $[\min(e_1(u),1),1]$ and uniqueness, $\sigma_j^{\max(u,g)}$ is supported on this interval. The measures $\sigma_j^u$ and $\sigma_j^{\max(u,g)}$ agree on $(0,1)$ by \eqref{eq:local-cap-measures} if $e_1(u)<1$, and both vanish there otherwise. Hence, for $0\leq j<n$ and $0\leq \theta\leq1$,
\[
 \Psi(j+\theta)-\Psi(j)=\int_{(1,\infty)}(r^\theta-1)\,d\sigma_j^u(r),
\]
where for $j+\theta=n$ we use the first moment in Theorem~\ref{thm:intro-measures}. Thus $\Psi$ is nondecreasing and convex on each interval $[j,j+1]$. By \eqref{eq:scalar-dom} and Tonelli's theorem, for $1\leq j<n$ we have
\[
 \begin{aligned}
 \Psi'_-(j)&=\int_{(1,\infty)}r\log r\,d\sigma_{j-1}^u(r)\\
 &\leq\int_{(1,\infty)}\log r\,d\sigma_j^u(r)=\Psi'_+(j)<\infty.
 \end{aligned}
\]
Here we use $\log r=\int_1^r dx/x$ and the first moment bound. The derivative formulas follow by monotone convergence on the left and dominated convergence on the right, since $(r^\delta-1)/\delta\leq r-1$ for $r>1$ and $0<\delta\leq1$.
Thus $\Psi$ is convex on $[0,n]$. Since $\Psi(0)=0$, and $\Psi(1)=0$ if $e_1(u)\leq1$, we obtain the two estimates. For an arbitrary germ apply the estimates to $\max(u,mg)$ and let $m\to\infty$, using $\max(u,mg,g)=\max(u,g)$ and $e_1(\max(u,mg))=\min(e_1(u),m)$ for $m\geq1$.

Let $b>1$. For $u=bg$ and $u=\max(\log|z_1|,bg)$ we have $\max(u,g)=g$. In the first case $\Psi(t)=b^t-1$. In the second, by Proposition~\ref{prop:diagonal}, $\Psi(t)=b^{t-1}-1$ for $1\leq t\leq n$. As $b\downarrow1$, the quotient $\Psi(t)/\Psi(s)$ tends to $t/s$ for $0<t<s\leq n$ in the first case and to $(t-1)/(s-1)$ for $1<t<s\leq n$ in the second. Thus both constants are optimal.
\end{proof}

\newpage
Let $u$ be a psh germ such that $u\geq cg-O(1)$ for some $c>0$ and $e_1(u)>0$. Then
\begin{equation}\label{eq:minkowski-lelong-bounds}
 e_t(u)^{1/t}=e_1(u)\quad(0<t\leq1),\qquad
 e_1(u)^t\leq e_t(u)\leq c^{t-1}e_1(u)\quad(1\leq t\leq n).
\end{equation}
Indeed, by mixed comparison,
\[
 e_n(u)\leq\MAzero(u,(cg)^{[n-1]})=c^{n-1}e_1(u).
\]
For $n\geq2$ and $1\leq t\leq n$, Theorem~\ref{mass:convex} gives
\[
 e_1(u)^t\leq e_t(u)\leq e_1(u)^{\frac{n-t}{n-1}}e_n(u)^{\frac{t-1}{n-1}}
 \leq c^{t-1}e_1(u).
\]
For $n=1$ the assertion is immediate. Since $\max(u,ag)=u+O(1)$ for $a\geq c$, we have $\widehat e_t(u)=e_t(u)$ for $0\leq t\leq n$. The assertion for $0<t\leq1$ follows from Proposition~\ref{mass:singlecut}.

\subsection{A local representation of the mixed product}

Assume $n\geq2$. Fix $u,v\in\mathcal W$ with positive Lelong numbers. In a punctured neighborhood of $0$, the map $(u/g,v/g)$ takes values in the interior of a rectangle $K=[b,c]^2\Subset(0,+\infty)^2$.
Write $x=(x_1,x_2)\in K$. For a function $F$ on $K$ put
\[
 F_{u,v}=gF\left(\frac ug,\frac vg\right).
\]
In particular, $(1)_{u,v}=g$, $(x_1)_{u,v}=u$ and $(x_2)_{u,v}=v$.
A function $F\in C^2(K)$ is called admissible if it is concave and satisfies
\[
\frac{\partial F}{\partial x_i}\geq0,\quad i=1,2,\qquad F-x\cdot\nabla F\geq0.
\]
If $F$ is admissible, then $F_{u,v}\in\mathcal W$. Indeed, by concavity and since $g<0$, we have
\[
 F_{u,v}=\sup_{y\in K}\bigl(\nabla F(y)\cdot(u,v)+(F(y)-y\cdot\nabla F(y))g\bigr).
\]
Equality is attained at $y=(u/g,v/g)$. Each function under the supremum is psh. By compactness of $K$ and local boundedness of $u,v,g$ outside $0$, the supremum is upper semicontinuous there. Hence $F_{u,v}$ is psh and extends across $0$. Since $F_{u,v}\geq(\max_K F)g$, we have $F_{u,v}\in\mathcal W$. For admissible $F,G$,
\[
 \big(\min(F,G)\big)_{u,v}=\max(F_{u,v},G_{u,v})\in\mathcal W.
\]
Put $\chi_0(x)=C(1+x_1+x_2)-2|x|^2$ with $C>0$ sufficiently large so that $\chi_0\pm F$ are admissible for every $F\in C^2(K)$ with $\|F\|_{C^2(K)}\leq1$. Here we use the uniform norms of the function and its derivatives of order at most two, including their continuous boundary values.

Let $\mathcal D_K$ be the space of continuous functions $G$ on $K$ such that $G_{u,v}=\varphi-\psi$ outside $0$ for some $\varphi,\psi\in\mathcal W$. Equalities between differences give equalities between psh sums outside $0$ and hence at $0$ by removable extension. Their mixed products with fixed remaining factors therefore coincide. By the preceding construction, $C^2(K)\subset\mathcal D_K$.
\newpage
If $G_{u,v}=\varphi-\psi$, then, since $g<0$,
\[
 (G_+)_{u,v}=\varphi-\max(\varphi,\psi).
\]
Thus $G_+\in\mathcal D_K$. Since $\max(F,G)=G+(F-G)_+$, the space $\mathcal D_K$ is closed under maxima and minima. Moreover,
\[
 \varphi\geq\psi+\|G\|_\infty g,\qquad
 \psi\geq\varphi+\|G\|_\infty g.
\]
By mixed comparison, for $w_1,\ldots,w_{n-1}\in\mathcal W$ we have
\begin{equation}\label{eq:minkowski-local-bound}
 \begin{aligned}
 \left|\MAzero(G_{u,v},w_1,\ldots,w_{n-1})\right|
 &\leq\|G\|_\infty\MAzero(g,w_1,\ldots,w_{n-1}),\\
 \MAzero(G_{u,v},w_1,\ldots,w_{n-1})&\geq0\qquad\text{if }G\geq0.
 \end{aligned}
\end{equation}
By multilinearity and \eqref{eq:minkowski-local-bound}, the functional in $G$ extends continuously to $C(K)$ when the other factors are fixed differences of psh germs.
For $\|F\|_{C^2(K)}\leq1$, we have $F_{u,v}=(\chi_0+F)_{u,v}-(\chi_0)_{u,v}$, where both terms have a common logarithmic lower bound independent of $F$. By multilinearity and mixed comparison, the mixed products are uniformly bounded on products of the unit balls of $C^2(K)$. Hence they are jointly continuous with respect to the $C^2$ norm.

\begin{lemma}\label{lem:minkowski-local-representation}
Fix $w_1,\ldots,w_{n-2}\in\mathcal W$. For $F,G\in\mathcal D_K$ put
\[
 \mathcal Q_K(F,G)=\mathcal Q(F_{u,v},G_{u,v}).
\]
Then there exist a finite positive measure $\mu$ and a symmetric matrix $\Gamma$ of finite signed measures on $K$ such that $\xi^{\mathsf t}\Gamma\xi\geq0$ for every $\xi\in\mathbb R^2$ and, for $F,G\in C^2(K)$,
\begin{equation}\label{eq:minkowski-local-representation}
 \mathcal Q_K(F,G)=\int_K FG\,d\mu+\int_K d\Gamma(F,G),\qquad d\Gamma(F,G)=(\nabla F)^{\mathsf t}\,d\Gamma\,\nabla G.
\end{equation}
The measures are additive in each $w_i$. If we replace $w_i$ by $w_i+H_{u,v}\in\mathcal W$, where $H\in\mathcal D_K$, the measures remain unchanged on any relatively open subset of $K$ on which $H=0$.
\end{lemma}
\begin{proof}
By \eqref{eq:minkowski-local-bound} and the Riesz representation theorem, for every $F\in\mathcal D_K$ there exists a finite signed measure $\nu_F$ on $K$ such that
\begin{equation}\label{eq:minkowski-LF}
\mathcal Q_K(F,G)=\int_K G\,d\nu_F,\qquad G\in\mathcal D_K.
\end{equation}
If $F_{u,v}$ is psh, then $\nu_F\geq0$. In particular, $\mu=\nu_1$ is a positive measure.

We shall prove that $\mathcal Q_K(F,G)=0$ if $F,G\in\mathcal D_K$ and $FG=0$. Assume first that $F,G\geq0$. We can write $F_{u,v}=\varphi-w$ and $G_{u,v}=\psi-w$ with $\varphi,\psi,w\in\mathcal W$. Since $\min(F,G)=0$, we have $w=\max(\varphi,\psi)$. Hence $\mathcal Q_K(F,G)=0$ by \eqref{eq:minkowski-maximum}.
The general case follows by taking positive and negative parts. By testing \eqref{eq:minkowski-LF} against smooth functions supported in a relatively open subset of $K$ on which $F=0$, we see that $\nu_F$ vanishes there.
\newpage
For $F\in C^2(K)$, by the admissibility of $\chi_0\pm F$ for $\|F\|_{C^2(K)}\leq1$ and by linearity, we have
\[
|\nu_F|\leq\|F\|_{C^2(K)}\nu_{\chi_0}.
\]
For $1\leq i,\ell\leq2$ put
\[
2\Gamma_{i\ell}=x_i\nu_{x_\ell}+x_\ell\nu_{x_i}-\nu_{x_ix_\ell}-x_ix_\ell\mu.
\]
We shall prove that
\begin{equation}\label{eq:minkowski-local-taylor}
\nu_F=F\mu+\sum_{i=1}^2\frac{\partial F}{\partial x_i}(\nu_{x_i}-x_i\mu)
 -\sum_{i,\ell=1}^2\frac{\partial^2 F}{\partial x_i\,\partial x_\ell}\Gamma_{i\ell},
 \qquad F\in C^2(K).
\end{equation}
This identity holds for polynomials of degree at most two. Applying the bound for $|\nu_F|$ to $1,x_i,x_ix_\ell$ and using the boundedness of $K$, we obtain
\[
 \mu+|\nu_{x_i}|+|\Gamma_{i\ell}|\leq C\nu_{\chi_0},\qquad 1\leq i,\ell\leq2.
\]

Let $0<\delta<1$. We take a finite partition of $K$ into Borel sets of diameter less than $\delta$. For each such set $E$, let $y\in E$ and let $P_y$ be the Taylor polynomial of degree two of $F$ at $y$. Let $\eta$ be a smooth function equal to $1$ in a neighborhood of $E$, supported in the ball of center $y$ and radius $2\delta$, such that $|D^k\eta|\leq C\delta^{-k}$ for $0\leq k\leq2$. By Taylor's formula and the uniform continuity of $D^2F$ on the convex set $K$, we have $D^k(F-P_y)=o(\delta^{2-k})$ on $K\cap B(y,2\delta)$ for $0\leq k\leq2$, uniformly in $y$. Thus $\|\eta(F-P_y)\|_{C^2(K)}=o(1)$ uniformly in $E$, including the sets meeting the boundary of $K$. By locality,
\[
 |\nu_F-\nu_{P_y}|(E)=|\nu_{\eta(F-P_y)}|(E)
 \leq\|\eta(F-P_y)\|_{C^2(K)}\nu_{\chi_0}(E)=o(1)\nu_{\chi_0}(E).
\]
By the bounds on the coefficient measures, replacing $F$ by $P_y$ on the right of \eqref{eq:minkowski-local-taylor} changes the measure on $E$ by at most $o(1)\nu_{\chi_0}(E)$ in total variation, uniformly in $E$. Summing over the partition and letting $\delta\downarrow0$ proves \eqref{eq:minkowski-local-taylor}.

For $F,G\in C^2(K)$, by \eqref{eq:minkowski-local-taylor} and the product rule,
\[
 d\nu_{FG}=F\,d\nu_G+G\,d\nu_F-FG\,d\mu-2\,d\Gamma(F,G).
\]
Integrating over $K$ and using \eqref{eq:minkowski-LF} and the symmetry of $\mathcal Q_K$, we obtain \eqref{eq:minkowski-local-representation}.
To prove positivity, apply $\mathcal Q_K(F,F)\geq0$ to the functions $\chi\cos(m\xi\cdot x)$ and $\chi\sin(m\xi\cdot x)$ for smooth $\chi$. Add the two inequalities, divide by $m^2$, and let $m\to\infty$. We obtain $\int_K\chi^2\xi^{\mathsf t}\,d\Gamma\,\xi\geq0$. Approximation of square roots of continuous nonnegative functions proves the assertion for measures.

Finally, $\nu_F$ is additive in each fixed factor. Suppose that $w_i$ is replaced by $w_i+H_{u,v}$. For every smooth $G$ supported in an open set where $H=0$, the change in $\int_K G\,d\nu_F$ is a mixed product with factors $H_{u,v}$ and $G_{u,v}$. Writing $F_{u,v}$ as a difference of germs in $\mathcal W$ and using symmetry, we see that this product vanishes since $HG=0$. Taking $F=1,x_i,x_ix_\ell$ gives the assertion for $\mu$ and $\Gamma$.
\end{proof}

\newpage
\subsection{Convexity along segments}

In this subsection and the next we put
\[
 \varphi=(1-\tau)u+\tau v,\qquad \Phi(\tau)=e_t(\varphi),\qquad 0\leq\tau\leq1,
\]
where $\Phi$ is defined for $u,v\in\mathcal E_{\rm loc}$ and $1<t\leq n$. For $u,v\in\mathcal W$ with positive Lelong numbers we use the rectangle $K$ of the preceding subsection and put
\[
 F_\tau(x)=(1-\tau)x_1+\tau x_2,\qquad \dot F(x)=x_2-x_1.
\]
Then $(F_\tau)_{u,v}=\varphi$ and $(\dot F)_{u,v}=v-u$.

\begin{lemma}\label{lem:minkowski-concave-factor}
Let $n\geq3$ and let $u,v\in\mathcal W$ have positive Lelong numbers. Fix $w_1,\ldots,w_{n-3}\in\mathcal W$. For $w\in\mathcal W$ let $\Gamma_w$ be the matrix of measures in Lemma~\ref{lem:minkowski-local-representation} with fixed factors $w,w_1,\ldots,w_{n-3}$. For $0<\theta<1$ we have
\[
 \Gamma_{v_\theta(\varphi)}\geq \theta F_\tau^{\theta-1}\Gamma_\varphi
\]
in the sense of positive semidefinite matrix measures.
\end{lemma}
\begin{proof}
We have $(\min(F_\tau,a))_{u,v}=\max(\varphi,ag)$. Applying Lemma~\ref{lem:minkowski-local-representation} with $H=\min(F_\tau,a)-F_\tau$, we see that $\Gamma_{\max(\varphi,ag)}$ and $\Gamma_\varphi$ agree on $\{F_\tau<a\}$. Hence
\[
\Gamma_{\max(\varphi,ag)}\geq\mathbf1_{\{F_\tau<a\}}\Gamma_\varphi.
\]
We extend $\Gamma_w$ by linearity to differences of germs. For $\chi\in C^2(K)$, $\chi\geq0$, and $\xi\in\mathbb R^2$, the functional
\[
 H\longmapsto\int_K\chi\,\xi^{\mathsf t}\,d\Gamma_{H_{u,v}}\,\xi,\qquad H\in\mathcal D_K,
\]
is bounded in the uniform norm. Indeed, by the formula for $\Gamma_{i\ell}$ and \eqref{eq:minkowski-LF}, it suffices to apply \eqref{eq:minkowski-local-bound} to the factor $H_{u,v}$, using symmetry. Thus the functional extends to $C(K)$.

By the formula in the proof of Lemma~\ref{mass:row} and since $F_\tau(c,c)=c$, we have
\[
 \begin{gathered}
 F_\tau^\theta=\theta(1-\theta)\int_0^\infty\min(F_\tau,a)a^{\theta-2}\,da,\\
 \theta(1-\theta)\int_0^\infty\|\min(F_\tau,a)\|_\infty a^{\theta-2}\,da=c^\theta.
 \end{gathered}
\]
Since $(F_\tau^\theta)_{u,v}=v_\theta(\varphi)$, the Riesz representation theorem and Fubini's theorem give the first equality below in the weak sense. By Tonelli's theorem applied to $\xi^{\mathsf t}\Gamma_\varphi\xi$, we obtain
\[
 \begin{aligned}
 \Gamma_{v_\theta(\varphi)}
 &=\theta(1-\theta)\int_0^\infty\Gamma_{\max(\varphi,ag)}a^{\theta-2}\,da\\
 &\geq\theta(1-\theta)\left(\int_{F_\tau}^\infty a^{\theta-2}\,da\right)\Gamma_\varphi
 =\theta F_\tau^{\theta-1}\Gamma_\varphi.
 \end{aligned}\qedhere
\]
\end{proof}

\newpage
For $1<t\leq n$ put
\[
 \beta_t=\begin{cases}
 t(t-1),&t\text{ integral},\\[2pt]
 \theta\displaystyle\min\left\{t+j-1,\frac{(j+1)(t-1)}{2-\theta}\right\},
    &t=j+\theta,\quad j\in\mathbb N,\quad 0<\theta<1.
 \end{cases}
\]
Let $u,v\in\mathcal W$ have positive Lelong numbers and let $t=j+\theta$, where $1\leq j<n$ is an integer and $0<\theta<1$. For each $\tau$ we take $\mathcal Q_K,\mu,\Gamma$ and $\nu_F$ in \eqref{eq:minkowski-local-representation} and \eqref{eq:minkowski-LF} with fixed factors $\varphi^{[j-1]},g^{[n-j-1]}$.

\begin{proposition}\label{prop:minkowski-segment-convexity}
For $0\leq\tau\leq1$ we have
\begin{equation}\label{eq:minkowski-segment-second}
 \Phi''(\tau)\geq \beta_t\int_K F_\tau^{\theta-1}\bigl((\dot F)^2\,d\mu+d\Gamma(\dot F,\dot F)\bigr).
\end{equation}
In particular, $\Phi$ is convex on $[0,1]$.
\end{proposition}
\begin{proof}
Since $(F_\tau^\theta)_{u,v}=v_\theta(\varphi)$, we have
\[
 \Phi(\tau)=\MAzero(\varphi^{[j]},v_\theta(\varphi),g^{[n-j-1]})=\mathcal Q_K(F_\tau,F_\tau^\theta).
\]
Since $F_\tau\geq b>0$ on $K$, the map $\tau\mapsto F_\tau^\theta$ is twice differentiable in $C^2(K)$. By multilinearity and joint continuity, differentiating all $j$ copies of $\varphi$ and the factor $v_\theta(\varphi)$ gives
\begin{align*}
 \Phi''(\tau)={}&j(j-1)\MAzero\bigl((v-u)^{[2]},\varphi^{[j-2]},v_\theta(\varphi),g^{[n-j-1]}\bigr)\\
 &+2j\theta\mathcal Q_K(\dot F,F_\tau^{\theta-1}\dot F)-\theta(1-\theta)\mathcal Q_K(F_\tau,F_\tau^{\theta-2}(\dot F)^2).
\end{align*}
The first term is omitted if $j=1$. For $j\geq2$, Lemmas~\ref{lem:minkowski-local-representation} and~\ref{lem:minkowski-concave-factor} give the lower bound
\[
 \theta j(j-1)\int_K F_\tau^{\theta-1}\,d\Gamma(\dot F,\dot F)
\]
for this term.
By \eqref{eq:minkowski-local-representation}, we obtain
\begin{align*}
 \frac{\Phi''(\tau)}{\theta}\geq{}&
 (t+j-1)\int_K F_\tau^{\theta-1}(\dot F)^2\,d\mu
 +j(j+1)\int_K F_\tau^{\theta-1}\,d\Gamma(\dot F,\dot F)\\
 &-2(j+1)(1-\theta)\int_K F_\tau^{\theta-2}\dot F\,d\Gamma(\dot F,F_\tau)\\
 &+(1-\theta)(2-\theta)\int_K F_\tau^{\theta-3}(\dot F)^2\,d\Gamma(F_\tau,F_\tau).
\end{align*}
By uniform approximation by simple functions, the positivity of $\Gamma$ holds for continuous vector fields. Applying it to
\[
 (j+1)\nabla\dot F-(2-\theta)\frac{\dot F}{F_\tau}\nabla F_\tau,
\]
we see that the sum of the last three terms is bounded below by
\[
 \left(j(j+1)-\frac{(1-\theta)(j+1)^2}{2-\theta}\right)
 \int_K F_\tau^{\theta-1}\,d\Gamma(\dot F,\dot F).
\]
Since the coefficient is $(j+1)(t-1)/(2-\theta)$, we obtain \eqref{eq:minkowski-segment-second}.
\end{proof}

\newpage
\begin{proof}[Proof of Theorem~\ref{thm:minkowski}]
For $u,v\in\mathcal E_{\rm loc}$ and an integer $2\leq t\leq n$, by \eqref{eq:minkowski-cauchy-schwarz} we have
\begin{equation}\label{eq:minkowski-integer-second}
 \Phi''(\tau)=t(t-1)\MAzero\bigl((v-u)^{[2]},\varphi^{[t-2]},g^{[n-t]}\bigr)\geq0.
\end{equation}
For noninteger $t>1$, Proposition~\ref{prop:minkowski-segment-convexity} gives convexity on $\mathcal W$ when the two Lelong numbers are positive. To remove this assumption add $\varepsilon g$ to both germs.
By the proof of Proposition~\ref{prop:direct}, $e_t(u+\varepsilon g)\to e_t(u)$. This proves convexity on $\mathcal W$.

For arbitrary negative psh germs $u,v$ and $0<\tau<1$ we have
\begin{equation}\label{eq:minkowski-truncation-sandwich}
 \max(\varphi,mg)\leq(1-\tau)\max(u,mg)+\tau \max(v,mg)\leq\max(\varphi,m\min(\tau,1-\tau)g).
\end{equation}
The first inequality follows by convexity of the maximum. For the second, if either summand is truncated, its weighted value is at most $m\min(\tau,1-\tau)g$, and the other term is nonpositive. Thus $e_t((1-\tau)\max(u,mg)+\tau \max(v,mg))\to\widehat e_t(\varphi)$ at every order, including when the limit is infinite. Convexity passes to $\widehat e_t$. For the masses $e_t$ the assertion follows from Theorem~\ref{mass:convex} for $t<n$ and from \eqref{eq:minkowski-integer-second} for $t=n$. For $0<t\leq1$ the assertion follows from \eqref{eq:minkowski-lelong-bounds}, Proposition~\ref{mass:singlecut} and the additivity of the Lelong number.

Let $t>1$ and $E_t(u),E_t(v)<+\infty$. Applying convexity to $u/(1-\tau)$ and $v/\tau$ and using the homogeneity of $E_t$ (Proposition~\ref{prop:basic-invariance}), we obtain
\[
 E_t(u+v)\leq\inf_{0<\tau<1}
 \left\{\frac{E_t(u)}{(1-\tau)^{t-1}}+\frac{E_t(v)}{\tau^{t-1}}\right\}
 =\bigl(E_t(u)^{1/t}+E_t(v)^{1/t}\bigr)^t.
\]
If $E_t(u)=0$ or $E_t(v)=0$, we let $\tau$ tend to $1$ or $0$, respectively. If either mass is infinite, the inequality is immediate.
\end{proof}

\subsection{Quantitative estimates for the Minkowski inequality}

For $E_t(u),E_t(v)<\infty$ put
\begin{equation}\label{eq:minkowski-loss-notation}
 J_t(u,v)=\frac{E_t(u)+E_t(v)}{2}-E_t\left(\frac{u+v}{2}\right).
\end{equation}

\begin{theorem}\label{thm:minkowski-quantitative}
For $1<t\leq n$ we have
\begin{equation}\label{eq:minkowski-quantitative}
 0\leq E_t\left(\frac{u+v}{2}\right)-E_t(\max(u,v))
 \leq 2t\sqrt{\frac{(E_t(u)+E_t(v))J_t(u,v)}{\beta_t}}.
\end{equation}
No bound on masses of higher order is needed.
\end{theorem}
\begin{proof}
Put $w=\max(u,v)$. For integer $t$ and $u,v\in\mathcal E_{\rm loc}$, or for noninteger $t$ and $u,v\in\mathcal W$ with positive Lelong numbers, we first prove
\begin{equation}\label{eq:minkowski-loss-second}
 0\leq \Phi(\tau)-e_t(w)\leq
 t\sqrt{\frac{\Phi(\tau)\Phi''(\tau)}{\beta_t}}.
\end{equation}
The lower bound follows from $\varphi\leq w$.
\newpage
For integer $t$ we take $\mathcal Q$ with the fixed factors $\varphi^{[t-2]},g^{[n-t]}$. By \eqref{eq:minkowski-maximum}, $\mathcal Q(u-w,v-w)=0$. Expanding $\varphi-w=(1-\tau)(u-w)+\tau(v-w)$ and using \eqref{eq:minkowski-integer-second}, we obtain
\[
 \mathcal Q(\varphi-w,\varphi-w)\leq\mathcal Q(u-v,u-v)
 =\frac{\Phi''(\tau)}{t(t-1)}.
\]
By convexity along the segment from $\varphi$ to $w$ and \eqref{eq:minkowski-cauchy-schwarz},
\[
 \Phi(\tau)-e_t(w)\leq t\mathcal Q(\varphi-w,\varphi)
 \leq t\sqrt{\frac{\Phi(\tau)\Phi''(\tau)}{t(t-1)}}.
\]

Let $t=j+\theta$, $0<\theta<1$. Since $w=(\min(x_1,x_2))_{u,v}$, by convexity we have
\begin{equation}\label{eq:minkowski-loss-derivative}
 \Phi(\tau)-e_t(w)\leq
 \int_K\bigl(F_\tau-\min(x_1,x_2)\bigr)
 \bigl(j\,d\nu_{F_\tau^\theta}+\theta F_\tau^{\theta-1}\,d\nu_{F_\tau}\bigr).
\end{equation}
Indeed, the right-hand side is the negative of the right derivative of $e_t((1-\delta)\varphi+\delta w)$ at $\delta=0$. To see this, expand the first $j$ factors by multilinearity. Since $(1-\delta)F_\tau+\delta\min(x_1,x_2)\geq b$ for $0\leq\delta\leq1$, we have, uniformly on $K$,
\[
 \frac{\bigl((1-\delta)F_\tau+\delta\min(x_1,x_2)\bigr)^\theta-F_\tau^\theta}{\delta}
 \longrightarrow\theta F_\tau^{\theta-1}\bigl(\min(x_1,x_2)-F_\tau\bigr)
 \quad(\delta\downarrow0).
\]
In each term the other factors are fixed. Thus we may pass to the limit by \eqref{eq:minkowski-local-bound} and \eqref{eq:minkowski-LF}.

For $s\in\{\theta,1\}$, the measure $\nu_{F_\tau^s}$ is positive since $(F_\tau^s)_{u,v}$ is psh. By the \mbox{Cauchy--Schwarz} inequality and the symmetry of $\mathcal Q_K$,
\begin{align*}
 \left(\int_K F_\tau^{\theta-s}|\dot F|\,d\nu_{F_\tau^s}\right)^2
 &\leq\int_K F_\tau^{1+\theta-s}\,d\nu_{F_\tau^s}
       \int_K F_\tau^{\theta-s-1}(\dot F)^2\,d\nu_{F_\tau^s}\\
 &=\Phi(\tau)\mathcal Q_K\bigl(F_\tau^s,F_\tau^{\theta-s-1}(\dot F)^2\bigr).
\end{align*}
Both arguments of $\mathcal Q_K$ belong to $C^2(K)$. Applying the positivity of $\Gamma$ to
$\nabla\dot F-(\dot F/F_\tau)\nabla F_\tau$ and using $\theta\leq s\leq1$, we obtain
\begin{align*}
 &d\Gamma\bigl(F_\tau^s,F_\tau^{\theta-s-1}(\dot F)^2\bigr)\\
 &\quad=sF_\tau^{\theta-1}\left(2\frac{\dot F}{F_\tau}\,d\Gamma(F_\tau,\dot F)
 -(1+s-\theta)\frac{(\dot F)^2}{F_\tau^2}\,d\Gamma(F_\tau,F_\tau)\right)\\
 &\quad\leq F_\tau^{\theta-1}\,d\Gamma(\dot F,\dot F).
\end{align*}
Hence, by \eqref{eq:minkowski-local-representation} and \eqref{eq:minkowski-segment-second},
\[
 \mathcal Q_K\bigl(F_\tau^s,F_\tau^{\theta-s-1}(\dot F)^2\bigr)
 \leq\int_K F_\tau^{\theta-1}\bigl((\dot F)^2\,d\mu+d\Gamma(\dot F,\dot F)\bigr)
 \leq\frac{\Phi''(\tau)}{\beta_t}.
\]
Since $0\leq F_\tau-\min(x_1,x_2)\leq|\dot F|$ and $j+\theta=t$, \eqref{eq:minkowski-loss-derivative} now gives \eqref{eq:minkowski-loss-second}.

\newpage
For the last step we use the probability measure $4\min(\tau,1-\tau)\,d\tau$ on $[0,1]$ with barycenter $1/2$. Convexity, the chord bound and integration by parts give
\[
 \begin{gathered}
 \Phi(1/2)\leq4\int_0^1 \Phi(\tau)\min(\tau,1-\tau)\,d\tau
 \leq\frac{\Phi(0)+\Phi(1)}{2},\\
 4\int_0^1 \Phi''(\tau)\min(\tau,1-\tau)\,d\tau=8J_t(u,v).
 \end{gathered}
\]
Integrating \eqref{eq:minkowski-loss-second} and using the Cauchy--Schwarz inequality, we obtain
\[
0\leq \Phi(1/2)-e_t(w)\leq2t\sqrt{\frac{(\Phi(0)+\Phi(1))J_t(u,v)}{\beta_t}}.
\]
This proves \eqref{eq:minkowski-quantitative}.

For arbitrary $u,v\in\mathcal W$, we apply the inequality to $u+\varepsilon g$ and $v+\varepsilon g$ and let $\varepsilon\to0^+$ as in the proof of Theorem~\ref{thm:minkowski}. For the regularized masses, we apply the inequality to $\max(u,mg),\ \max(v,mg)$ and use \eqref{eq:minkowski-truncation-sandwich} and $\max(u,v,mg)=\max(w,mg)$. By Theorem~\ref{thm:minkowski}, all masses of order $t$ occurring in the limit are finite. For $u,v\in\mathcal E_{\rm loc}$ and $t<n$, the inequality follows from Theorem~\ref{mass:convex}. For the classical masses at $t=n$, it follows from the inequality for integer orders.
\end{proof}

\subsection{Equality at different orders}

For $u\in\PSH$, $0\leq j<n$ and $a>0$ we put
\begin{equation}\label{eq:minkowski-T-cutoff}
 T_j^u(a)=\lim_{m\to\infty}T_j^{\max(u,mg)}(a)
 =e_{j+1}(\max(u,ag))+a\bigl(\widehat e_j(u)-e_j(\max(u,ag))\bigr).
\end{equation}
The limit exists by mixed comparison. If $e_1(u)>0$, the last equality follows from \eqref{eq:cutoff-base} applied to $\max(u,mg)$ with $m\geq a$. If $e_1(u)=0$, both sides vanish by Proposition~\ref{mass:singlecut} and mixed comparison. Indeed, $T_0^u(a)=\min(a,e_1(u))$ and $0\leq T_j^u(a)\leq a e_j(u)$ for $j\geq1$ in $\mathcal E_{\rm loc}$, in particular for each truncation. Since $\widehat e_j=e_j$ on $\mathcal E_{\rm loc}$ for $j<n$, \eqref{eq:minkowski-T-cutoff} agrees with the definition in Section~\ref{sec:measures}.

For $0<a\leq b$, we have
\[
 \max(u,ag)+(b-a)g\leq\max(u,bg)\leq\max(u,ag).
\]
Hence, if $\widehat e_j(u)<+\infty$, mixed comparison and passage to the limit give
\[
 0\leq T_j^u(b)-T_j^u(a)\leq(b-a)\widehat e_j(u).
\]
Thus $T_j^u$ is Lipschitz continuous in this case. For $e_1(u)>0$, applying \eqref{eq:mellin-integral} to $\max(u,mg)$ and using monotone convergence, we obtain
\begin{equation}\label{eq:minkowski-T-moment}
 \widehat e_{j+\theta}(u)=\theta(1-\theta)\int_0^\infty
 T_j^u(a)a^{\theta-2}\,da,\qquad 0<\theta<1.
\end{equation}
This formula holds also for infinite values. If $e_1(u)=0$, both sides vanish.

\begin{lemma}\label{lem:minkowski-equal-integer-caps}
Let $u,v\in\PSH$ be such that $u\leq v$ and $\widehat e_\ell(u)=\widehat e_\ell(v)<+\infty$ for some integer $1\leq\ell\leq n$. Then, for every $a>0$,
\[
 \begin{aligned}
 \widehat e_t(u)&=\widehat e_t(v),&\qquad&0\leq t\leq\ell,\\
 T_i^u(a)&=T_i^v(a),&&0\leq i<\ell,\\
 e_i(\max(u,ag))&=e_i(\max(v,ag)),&&1\leq i\leq\ell.
 \end{aligned}
\]
\end{lemma}
\newpage
\begin{proof}
For $\ell=1$ the assertion follows from Proposition~\ref{mass:singlecut} and $T_0^u(a)=\min(a,e_1(u))$. Let $\ell\geq2$ and assume that the assertion holds for $\ell-1$.

We first prove that for any $u,v\in\mathcal E_{\rm loc}$ with $u\leq v$,
\[
 0\leq T_{\ell-1}^u(a)-T_{\ell-1}^v(a)
 \leq\ell\sqrt{e_\ell(u)\bigl(e_\ell(u)-e_\ell(v)\bigr)}.
\]
In $\MAzero(u^{[\ell-1]},\max(u,ag),g^{[n-\ell]})$ we replace the first $\ell-1$ factors $u$ by $v$ one at a time. Each time the mass decreases by
\[
 \mathcal Q(u-v,\max(u,ag)),
\]
where the fixed factors are $u^{[i]},v^{[\ell-2-i]},g^{[n-\ell]}$ for some $0\leq i\leq\ell-2$. By \eqref{eq:minkowski-cauchy-schwarz} and mixed comparison,
\[
 \begin{aligned}
 0\leq\mathcal Q(u-v,u-v)&\leq\mathcal Q(u-v,u)
 =\mathcal Q(u,u)-\mathcal Q(v,u)\leq e_\ell(u)-e_\ell(v),\\
 \mathcal Q(\max(u,ag),\max(u,ag))&\leq e_\ell(u).
 \end{aligned}
\]
Thus each decrease is at most $\sqrt{e_\ell(u)(e_\ell(u)-e_\ell(v))}$ by \eqref{eq:minkowski-cauchy-schwarz}. Finally, we replace $\max(u,ag)$ by $\max(v,ag)$. Since
\[
 u+\max(v,ag)\leq v+\max(u,ag),
\]
mixed comparison and multilinearity give
\[
 \begin{aligned}
 0&\leq\MAzero\bigl(v^{[\ell-1]},\max(u,ag)-\max(v,ag),g^{[n-\ell]}\bigr)\\
 &\leq\MAzero(v^{[\ell-1]},u-v,g^{[n-\ell]})
 \leq e_\ell(u)-e_\ell(v)
 \leq\sqrt{e_\ell(u)(e_\ell(u)-e_\ell(v))}.
 \end{aligned}
\]
This proves the estimate.

Now let $u,v$ be as in the lemma. Applying the estimate to $\max(u,mg)$ and $\max(v,mg)$ and letting $m\to+\infty$, we obtain $T_{\ell-1}^u=T_{\ell-1}^v$ by \eqref{eq:minkowski-T-cutoff}. If the common mass is zero, both Lelong numbers vanish by Theorem~\ref{mass:convex}, and the assertion follows from Proposition~\ref{mass:singlecut} and \eqref{eq:minkowski-T-cutoff}. Otherwise both Lelong numbers are positive. For $0<a<\min(e_1(u),e_1(v))$ we have
\[
 a\widehat e_{\ell-1}(u)=T_{\ell-1}^u(a)=T_{\ell-1}^v(a)=a\widehat e_{\ell-1}(v).
\]
These masses are finite by log-convexity. By the induction hypothesis and \eqref{eq:minkowski-T-cutoff} with $j=\ell-1$, the truncated masses of order $\ell$ are equal. Formula~\eqref{eq:minkowski-T-moment} gives equality for $\ell-1<t<\ell$.
\end{proof}

\begin{proof}[Proof of Theorem~\ref{thm:minkowski-equality}]
If one mass vanishes, comparison with the other summand and Theorem~\ref{thm:minkowski} give equality. Suppose that both masses are positive. By homogeneity, equality holds if and only if $E_t((1-\tau)\varphi+\tau\psi)=1$ for some $0<\tau<1$. Since $E_t$ is convex and equals $1$ at both endpoints, this is equivalent to $J_t(\varphi,\psi)=0$. By \eqref{eq:minkowski-quantitative}, we then have $E_t(w)=1$. Conversely, if $E_t(w)=1$, comparison and convexity give $1\leq E_t((\varphi+\psi)/2)\leq1$. This proves \eqref{eq:minkowski-equality}.

Let $t=j+\theta$, $0<\theta<1$. By Theorem~\ref{mass:convex} we may use $\widehat e_t$ in both cases. By Proposition~\ref{mass:singlecut}, $e_1(w)=\min(e_1(\varphi),e_1(\psi))>0$. By comparison and log-convexity,
\[
 \widehat e_j(w)\leq\widehat e_j(\varphi)\leq\widehat e_t(\varphi)^{j/t}=1,\qquad
 \widehat e_j(w)\leq\widehat e_j(\psi)\leq\widehat e_t(\psi)^{j/t}=1.
\]

\newpage
Assume \eqref{eq:minkowski-equality}. Since $\varphi,\psi\leq w$, by mixed comparison and \eqref{eq:minkowski-T-moment}, we have
\[
 T_j^\varphi,T_j^\psi\geq T_j^w,\qquad
 \int_0^{+\infty}\bigl(T_j^\varphi(a)+T_j^\psi(a)-2T_j^w(a)\bigr)a^{\theta-2}\,da=0.
\]
By continuity, the three functions coincide on $(0,+\infty)$. For $0<a<e_1(w)$, we have $T_j^\varphi(a)=a\widehat e_j(\varphi)$ and similarly for $\psi$ and $w$. Hence $\widehat e_j(\varphi)=\widehat e_j(\psi)=\widehat e_j(w)$. Applying Lemma~\ref{lem:minkowski-equal-integer-caps} at order $j$ to the pairs $(\varphi,w)$ and $(\psi,w)$ and using \eqref{eq:minkowski-T-cutoff}, we obtain \eqref{eq:minkowski-equality-caps}.

Conversely, suppose that \eqref{eq:minkowski-equality-caps} holds along a sequence $a\to+\infty$. For each such $a$, the classical and regularized masses of the truncated germs coincide, even at order $n$. By Lemma~\ref{lem:minkowski-equal-integer-caps} at order $j+1$, the three truncated germs have the same mass of order $t$. Letting $a\to+\infty$ gives \eqref{eq:minkowski-equality}. If the masses in \eqref{eq:minkowski-equality-hat} are finite, \eqref{eq:minkowski-equality-caps} implies \eqref{eq:minkowski-equality-hat} by passage to the limit, and the converse follows from Lemma~\ref{lem:minkowski-equal-integer-caps}.
\end{proof}

\section{Ideals and prescribed mixed masses}\label{sec:ideal-planar}

\subsection{Mixed masses of real order for ideals and Newton polyhedra}\label{sec:primary}

Let $I=(f_1,\ldots,f_m)$ be an $\m$-primary ideal of $\mathcal O$. For $0\leq j<n$ we write $\sigma_j(I)=\sigma_j^{u_I}$ and extend $T_j^{u_I}$ to $a=0$ by continuity, setting $T_j^{u_I}(0)=0$. Denote by $\ord_0 f$ the order of vanishing of $f$ at $0$. Put $d=e_1(I)=\ord_0 I=\min_{f\in I}\ord_0 f$ and choose an integer $M_I$ such that $\m^{M_I}\subseteq I\subseteq\m^d$. Then $M_I g-O(1)\leq u_I\leq d\cdot g+O(1)$.

We say that $u$ has analytic singularities if $u=c\log|I|+O(1)$ for a coherent ideal $I$ and a constant $c>0$. If $I$ is $\m$-primary, we say that $u$ has an isolated analytic singularity at $0$. In dimension one $I=(z^d)$ and $e_t(I)=d^t$ on $[0,1]$. In the study of curves and polygons we assume $n\geq2$. We identify the measures of Lemma~\ref{mass:row} with the lengths and heights of the edges of the Newton polygons for $(I,\m)$ and its linear~sections~\cite{Te78}.

\subsubsection{Restrictions to curves and Newton polygons}

A general choice means a choice outside a proper algebraic subset of the parameter space. Let $0\leq j<n$. For almost all choices of the coefficients, the common zero set of $j$ linear combinations of $f_1,\ldots,f_m$ and $n-j-1$ linear forms in $z$ is a curve. For each branch let $\gamma$ be its primitive parametrization. For a holomorphic germ $f$ and an ideal $L$ put
\[
 \ord_\gamma f=\ord_0(f\circ\gamma),\qquad
 \ord_\gamma L=\min_{f\in L}\ord_\gamma f,\qquad
 b_\gamma=\ord_\gamma\m,\qquad c_\gamma=\ord_\gamma I.
\]
Then $db_\gamma\leq c_\gamma\leq M_I b_\gamma$.

\vspace{2.4645pt}
\begin{proposition}\label{prop:ideal-measures}
For almost all choices of the coefficients, we have
\begin{equation}\label{eq:sigma-def}
 \sigma_j(I)=\sum_\gamma b_\gamma\,\delta_{c_\gamma/b_\gamma}.
\end{equation}
In particular, for $a>0$ and $0\leq\theta\leq1$,
\begin{equation}\label{eq:main-mellin}
 T_j^{u_I}(a)=\sum_\gamma\min(c_\gamma,ab_\gamma),\qquad
 e_{j+\theta}(I)=\sum_\gamma b_\gamma^{1-\theta}c_\gamma^\theta.
\end{equation}
\end{proposition}
\begin{proof}
We first prove a restriction formula for mixed masses. For $1\leq i<n$, let $\mathbf f_i$ be a holomorphic map germ with an isolated zero at $0$ and put $u_i=\log\|\mathbf f_i\|$. Let $v\in\mathcal W$ be negative. For almost all choices of linear forms $\eta_i$ on the target spaces of the maps $\mathbf f_i$, we have
\begin{equation}\label{eq:analytic-slice}
 \MAzero(u_1,\ldots,u_{n-1},v)
 =\sum_\gamma e_1(v\circ\gamma),
\end{equation}
where the sum is over the branches of $C_\eta=\{z:\eta_i(\mathbf f_i(z))=0,\ 1\leq i<n\}$ at $0$.

Indeed, let $S_i$ be the unit sphere in the dual of the target space of $\mathbf f_i$. Let $\rho_i$ be probability measures on $S_i$ with arbitrary smooth densities. Put
\[
 w_i(z)=\int_{S_i}\log|\eta_i(\mathbf f_i(z))|\,d\rho_i(\eta_i).
\]
Then $w_i=u_i+O(1)$ and $w_i$ is smooth outside $0$. Indeed, after a unitary change of coordinates taking $\mathbf f_i/\|\mathbf f_i\|$ to the first coordinate vector, $w_i-u_i$ is the integral of $\log|\eta_{i,1}|$ against the transformed density. Locally on the sphere we can choose this change of coordinates to depend smoothly on $\mathbf f_i/\|\mathbf f_i\|$.

Since $\mathbf f_i(z)\ne0$ outside $0$, by Sard's theorem applied to the projections of the incidence manifolds, the successive intersections are smooth outside $0$ and have the expected dimensions whenever nonempty, for almost all coefficients. By the Poincar\'e--Lelong formula on these intersections and Fubini's theorem,
\[
 dd^cw_1\wedge\cdots\wedge dd^cw_{n-1}
 =\int_{S_1\times\cdots\times S_{n-1}} [C_\eta]\,\prod_{i=1}^{n-1} d\rho_i(\eta_i).
\]
At each step we integrate $\log|\eta_i(\mathbf f_i)|$ on the preceding intersection and apply $dd^c$. The bound $w_i=u_i+O(1)$ gives local integrability outside $0$. The equality holds also at $0$ since neither side charges this point.

By the Lelong number formula, the trace measure of $\bigwedge_{i=1}^{n-1}dd^cw_i$ has mass $O(r^2)$ on the ball of radius $r$. Since $v\in\mathcal W$ is negative, it is integrable with respect to this measure. We multiply the preceding identity by $v$, apply $dd^c$ and take the masses at $0$. By Fubini's theorem, normalization of the branches and mixed comparison, we obtain
\[
 \MAzero(u_1,\ldots,u_{n-1},v)=\int_{S_1\times\cdots\times S_{n-1}}\sum_\gamma e_1(v\circ\gamma)\,\prod_{i=1}^{n-1} d\rho_i(\eta_i).
\]
Since the equality of the averages holds for all the smooth probability densities, testing against products of smooth functions gives \eqref{eq:analytic-slice} almost everywhere.

Apply \eqref{eq:analytic-slice} with $j$ copies of $(f_1,\ldots,f_m)^{\mathsf t}$, $n-j-1$ copies of $(z_1,\ldots,z_n)^{\mathsf t}$ and $v=\max(u_I,ag)$ for all positive rational $a$. Since $e_1(v\circ\gamma)=\min(c_\gamma,ab_\gamma)$, continuity in $a$ gives the first equality in \eqref{eq:main-mellin} for every $a>0$. By Lemma~\ref{mass:row}, $\sigma_j(I)=-D^2T_j^{u_I}$. This gives \eqref{eq:sigma-def} and hence the second equality in \eqref{eq:main-mellin}. In particular,
\begin{equation}\label{eq:sigma-moments}
 \sum_\gamma b_\gamma=e_j(I),\qquad \sum_\gamma c_\gamma=e_{j+1}(I).
\end{equation}
\end{proof}

For a $k$-dimensional linear subspace $H$ of $\C^n$ put $\m_H=\m|_H$. For general $H$ we have
\[
 T_j^{u_I|_H}(a)=T_j^{u_I}(a),\qquad \sigma_j(I|_H)=\sigma_j(I),
 \qquad 0\leq j<k,\quad a>0.
\]
Indeed, fix the last $n-k$ linear forms defining $H$. By Fubini's theorem, for almost every such choice, Proposition~\ref{prop:ideal-measures} applies for almost all remaining coefficients. The restriction of linear forms to $H$ is surjective. Hence on $H$ the proposition applies to the same curve with the same orders $b_\gamma,c_\gamma$. For $k=1$ the formula on $H$ is immediate. This proves the assertion for almost every $H$.

Since $\m_H^{M_I}\subseteq I|_H$, \eqref{eq:sigma-moments} and comparison show that the possible breakpoints $c_\gamma/b_\gamma$ of $T_j^{u_I|_H}$ satisfy
\[
 1\leq b_\gamma\leq e_j(I|_H)\leq M_I^j,\qquad
 b_\gamma\leq c_\gamma\leq M_I b_\gamma.
\]
\newpage
It suffices to know $T_j^{u_I|_H}$ at $0$ and at these finitely many rational numbers, since it is affine between consecutive points and constant on $[M_I,\infty)$. In a matrix chart of the Grassmannian the Taylor coefficients of the restricted generators depend polynomially on the entries of the matrix. By the finite rank tests in Section~\ref{sec:comparison-algebra}, all these values, for all $j<k$, are constant on a common dense Zariski open set. They therefore agree with the almost everywhere values. This also gives the equality of the measures by right differentiation.

For $k=j+1$, each branch contributes horizontal length $c_\gamma$ and vertical height $b_\gamma$ to the Newton polygon of $(I|_H,\m_H)$ \cite{Te78}. Hence an atom of mass $b$ at $r$ corresponds to an edge of horizontal length $rb$ and vertical height $b$. By Proposition~\ref{prop:mellin-inverse}, the Newton polygon and the function $t\mapsto e_t(I)$ on $(j,j+1)$ determine each other.

\subsubsection{Jacobian polygons}

Let $f$ be a holomorphic germ with an isolated critical point at $0$ and let $I$ be its Jacobian ideal. For a $k$-dimensional linear subspace $H$ of $\C^n$, denote by $J_H$ the Jacobian ideal of $f_H=f|_H$. We first show that for general $H$,
\[
 \|df_H(z)\|\asymp\|df(z)\|,\qquad z\in H,\quad z\to0.
\]
We may assume $1\leq k<n$. Let $E$ be the fiber at $0$ of the closure of the graph of $z\mapsto([z],[df(z)])$ for $z\ne0$. The closure is analytic, as is seen by discarding the components of the incidence equations supported over $0$. By Chow's theorem, $E$ is an algebraic subset of $\mathbb P^{n-1}\times\mathbb P((\C^n)^*)$. Since the graph has dimension $n$, we have $\dim E\leq n-1$. We claim that
\[
 \dim\{([Z],[\eta])\in E:\eta(Z)=0\}\leq n-2.
\]
Otherwise let $D$ be a component of dimension $n-1$ of this set. On the normalization of the graph take a component over $D$ mapping onto $D$. At a general point of this component we may choose local coordinates $(\zeta,\zeta')\in\C\times\C^{n-1}$ in which it is given by $\zeta=0$. Write
\[
 z=\zeta^b\mathbf X(\zeta,\zeta'),\qquad df(z)=\zeta^c\mathbf Y(\zeta,\zeta'),\qquad \mathbf X(0,\zeta')\ne0,\quad \mathbf Y(0,\zeta')\ne0.
\]
Since $\mathbf Y(0,\zeta')\mathbf X(0,\zeta')=0$, we have $\partial_\zeta f(z(\zeta,\zeta'))=O(\zeta^{b+c})$ and hence $f(z(\zeta,\zeta'))-f(0)=O(\zeta^{b+c+1})$. Differentiating in $\zeta'_i$ gives
\[
 \mathbf Y(0,\zeta')\,\partial_{\zeta'_i}\mathbf X(0,\zeta')=0,\qquad 1\leq i\leq n-1.
\]
We may assume that $\zeta'\mapsto[\mathbf X(0,\zeta')]$ has constant rank $r$. Along each local fiber, $\mathbf Y(0,\zeta')$ annihilates the same $(r+1)$-dimensional tangent space to the cone over the local image. Thus $\zeta'\mapsto[\mathbf Y(0,\zeta')]$ maps a fiber of dimension $n-1-r$ into a projective space of dimension $n-2-r$. This is impossible since the normalization is finite and $[\mathbf X(0,\zeta')]$ is fixed on the fiber.

For each $([Z],[\eta])\in E$ with $\eta(Z)=0$, the $k$-planes satisfying
$\C Z\subseteq H\subseteq\ker\eta$ form $G(k-1,n-2)$, of dimension $(k-1)(n-k-1)$. The projection of this incidence variety onto $G(k,n)$ is a closed algebraic set of dimension at most
\[
 n-2+(k-1)(n-k-1)=k(n-k)-1.
\]
If $\|df_H(z)\|/\|df(z)\|\to0$ along a sequence in $H\setminus\{0\}$ tending to $0$, a limit point of $([z],[df(z)])$ gives such a pair. This proves the norm comparison.

Thus $u_{J_H}=u_{I|_H}+O(1)$ and, by the restriction formula following Proposition~\ref{prop:ideal-measures}, $\sigma_j(J_H)=\sigma_j(I)$ for $0\leq j<k$. Fix such an $H$. For a general linear form $\eta_0$ on $H$ we have $|\eta_0(z)|\geq C\|z\|$ near $0$ whenever $[df_H(z)]$ is sufficiently close to $[\eta_0]$, for some $C>0$. Indeed, otherwise the preceding argument applied to $f_H$ and $\ker\eta_0$ gives an exceptional pair $([Z],[\eta_0])$ with $\eta_0(Z)=0$. For $k=1$ this estimate is immediate.

\newpage
On each branch $\gamma$ of the polar curve $df_H=\lambda\eta_0$ we therefore have
\[
 b_\gamma=\ord_\gamma\eta_0=\ord_\gamma\m_H,\qquad
 c_\gamma=\ord_\gamma\lambda=\ord_\gamma J_H.
\]
Since $(f_H\circ\gamma)'=(\lambda\circ\gamma)(\eta_0\circ\gamma)'$ and $\lambda\circ\gamma\not\equiv0$, we get $\ord_\gamma(f_H-f_H(0))=b_\gamma+c_\gamma$.

We verify \eqref{eq:sigma-def} for these polar curves. For $k=1$ the assertion is clear. Let $k\geq2$ and choose $[\eta_0]$ also outside the projectivized tangent cone to the discriminant of the finite map $df_H$. Over the product of a small punctured disc in $\lambda$ and a small ball about $\eta_0$ in $\eta$, the solutions of $df_H(z)=\lambda\eta$ form an unramified covering. Since the ball is simply connected, each connected component corresponds to a single branch $\gamma$ over $\eta_0$. Its degree is $\ord_\gamma\lambda=c_\gamma$. Thus on this component we can write
\[
 \lambda=\zeta^{c_\gamma},\qquad z=z(\zeta,\eta).
\]
By boundedness, $z$ extends holomorphically across $\zeta=0$. For each fixed $\eta$ this parametrization is primitive, since it is one-to-one off $0$. Shrinking the ball, we have $|\eta(z(\zeta,\eta))|\geq(C/2)\|z(\zeta,\eta)\|$. Hence the order at $\zeta=0$ of $\eta(z(\zeta,\eta))$ equals that of $z(\zeta,\eta)$ and is locally constant in $\eta$ by the argument principle. At $\eta_0$ it is $b_\gamma$.

It follows that the sum in \eqref{eq:sigma-def} is locally constant. It equals $\sigma_{k-1}(J_H)$ by Proposition~\ref{prop:ideal-measures}, since every nonempty open set of directions lifts to a nonempty open set of independent $(k-1)$-tuples of linear forms on the target of $df_H$.

Consequently the branch contributes $b_\gamma\delta_{c_\gamma/b_\gamma}$ to $\sigma_{k-1}(I)$. In the Jacobian polygon it gives a segment of horizontal length $b_\gamma+c_\gamma$ and vertical height $b_\gamma$.

Starting with $\C^n$, choose successively in each section the kernel of a general polar direction. At each step the restriction formula and the norm comparison hold on a common dense Zariski open set. For $1\leq k<n$ and $a>0$, at the polar threshold $a+1$ the height in dimension $k+1$ is $\sigma_k([a,\infty))$, whereas length minus height in dimension $k$ is $\int_{[a,\infty)}r\,d\sigma_{k-1}(r)$, where $\sigma_j=\sigma_j(I)$. Taking the limit in \eqref{mass:dominance} from the left gives the comparison in \cite[Theorem~6.2, (6.3)]{Si26}.

\subsubsection{Multiplicities and Taylor coefficients}\label{sec:comparison-algebra}

For a psh germ $\psi$ let $\mathcal J(\psi)_0$ be the stalk at $0$ of the multiplier ideal sheaf (see \cite{Na90}), i.e., the ideal consisting of germs $h\in\mathcal O$ such that $|h|^2e^{-2\psi}\in L^1_{\rm loc}(0)$.

Let $L$ be an ideal of $\mathcal O=\mathcal O_{\C^\ell,0}$ containing a power of $\m$. With $e_\ell(\mathcal O)=0$, we have
\[
 e_\ell(L)\leq\ell!\dim_\C(\mathcal O/L),\qquad
 e_\ell(L)=\lim_{k\to\infty}\frac{\ell!}{k^\ell}\dim_\C(\mathcal O/L^k).
\]
For the unit ideal both sides vanish. Otherwise choose $M_L$ with $\m^{M_L}\subseteq L$. Take a basis of $L/\m^{M_L}$ represented by Taylor polynomials of degree less than $M_L$, reduce it by increasing degree and then lexicographically, and append the monomials of degree $M_L$. The dilation and unit cube argument of \eqref{sl:upper} applies to this tuple. Indeed, the number of missing leading monomials of degree less than $M_L$ is $\dim_\C(\mathcal O/L)$. This proves the first inequality and, applied to $L^k$, gives the lower limit. By Skoda's $L^2$ division theorem \cite{Sk72},
\[
 \mathcal J((k+\ell+1)u_L)_0\subset L^k.
\]
We divide $k$ times by the generators, repeating a generator if necessary so that their number $m$ is at least two. The exponent decreases by one at each division and before each division is at least $\ell+2>1+\min(\ell,m-1)$. Lemma~\ref{sl:peak} applied to $u_L$, smooth off $0$, gives the upper limit.

Let $I_1,\ldots,I_n$ be $\m$-primary ideals in $\mathcal O_{\C^n,0}$. Applying the limit to $\prod_{i=1}^n I_i^{k_i}$ for fixed positive integers $k_i$ gives the leading homogeneous term along every integral ray. By multilinearity its value is $e_n(\sum_i k_i u_{I_i})/n!$. Taking the coefficient of $k_1\cdots k_n$ gives the mixed Hilbert--Samuel multiplicity
\[
 e(I_1,\ldots,I_n)=\MAzero(u_{I_1},\ldots,u_{I_n})
\]
(cf.\ \cite[Proposition~4.3]{Ph23}). In particular, $e_j(I)=e(I^{[j]},\m^{[n-j]})$ for $0\leq j\leq n$.

\newpage
\emph{A monic equation.} Let $L=(f_1,\ldots,f_m)$, where the $f_i$ have an isolated common zero at $0\in\C^\ell$. Put $\mathbf f=(f_1,\ldots,f_m)^{\mathsf t}$ and $\mathbf p=A\mathbf f$ for $A\in\C^{\ell\times m}$. For general $A$ we have $\|\mathbf p\|\asymp\|\mathbf f\|$. Indeed, the limiting projective directions of the tuple at zero form a compact analytic set of dimension at most $\ell-1$. In each projective chart take the closure of the graph by removing the components of the incidence equations supported over $0$. The graph has dimension $\ell$ and its fiber at $0$ has strictly smaller dimension. Thus $\ell$ general hyperplanes have no common point on this fiber. Compactness gives the norm comparison. The map $\mathbf p$ is finite near $0$, since it is proper over a small ball and a compact analytic subset of a ball is finite. Its degree is $e_\ell(L)$ by \eqref{eq:finite-push}. If $f\in\mathcal O$ satisfies $|f(z)|\leq C\|\mathbf f(z)\|$, the coefficients of
\[
 \prod_{\mathbf p(z)=\zeta}(T-f(z))
\]
are holomorphic off the critical values and locally bounded, hence extend holomorphically. The coefficient of degree $e_\ell(L)-j$ is $O(\|\zeta\|^j)$. Substituting $\zeta=\mathbf p(z)$ gives a monic equation for $f$ with the $j$th coefficient in $L^j$. Any larger degree is obtained by multiplication by a power of $T$. Conversely the elementary root bound gives $|f(z)|\leq C\|\mathbf f(z)\|$ from any such equation.

\emph{Finite rank tests.} With the same notation, choose $M_L$ such that $\m^{M_L}\subseteq L\subseteq\m$. For $N=\ell(M_L-1)+1$ we have
\begin{equation}\label{eq:ideal-finite-rank}
 e_\ell(L)=\min_{A\in\C^{\ell\times m}}
 \dim_\C\frac{\mathcal O}{(A\mathbf f)+\m^N},
\end{equation}
where $(A\mathbf f)$ is the ideal generated by the components of $A\mathbf f$.

Indeed, for general $A$ we have $\|\mathbf p\|\asymp\|\mathbf f\|\geq c\|z\|^{M_L}$. By \eqref{eq:finite-push} and the local multiplicity theorem for finite holomorphic maps,
\[
 e_\ell(L)=\deg_0\mathbf p=\dim_\C(\mathcal O/(\mathbf p)).
\]
We claim that $\m^N\subseteq(\mathbf p)$. This is clear for $\ell=1$. For $\ell\geq2$, take $0<\varepsilon<1/M_L$. If $|\beta|=N$, then
\[
 \frac{|z^\beta|^2}{\|\mathbf p(z)\|^{2(\ell+\varepsilon)}}
 \leq C\|z\|^{-2\ell+2-2M_L\varepsilon}\in L^1_{\rm loc}(0).
\]
Since $\ell+\varepsilon>1+(\ell-1)$, Skoda's division theorem \cite{Sk72} applied to the $\ell$ components of $\mathbf p$ gives $z^\beta\in(\mathbf p)$. Modulo $\m^N$ the matrix of the monomial multiples of the components of $A\mathbf f$ has maximal rank for general $A$. This proves \eqref{eq:ideal-finite-rank}.

The exponent $N$ in \eqref{eq:ideal-finite-rank} is optimal. Take $L=\m^{M_L}$ generated by all monomials of degree $M_L$ and choose $A\mathbf f=(z_1^{M_L},\ldots,z_\ell^{M_L})^{\mathsf t}$. The quotient by $(A\mathbf f)$ has dimension $M_L^\ell=e_\ell(L)$ and the class of $\prod_{i=1}^\ell z_i^{M_L-1}$ is nonzero. Replacing $N$ by $N-1$ makes this class zero and strictly decreases the minimum.

If the generators depend polynomially on finitely many parameters, the maximal rank is determined by the coefficients in $A$ of the minors of the matrix above. Thus finitely many polynomial equalities and nonvanishings determine the mass. The unit ideal is detected by the constant terms. For mixed products apply polarization, using $\m^{M_{L_1}+\cdots+M_{L_p}}\subseteq L_1\cdots L_p$ if $\m^{M_{L_i}}\subseteq L_i$. For positive integers $p,q$ we have
\[
 qT_j^{u_I}(p/q)=e(I^q+\m^p,I^{[j]},\m^{[n-j-1]}).
\]
Thus the values of $T_j^{u_I}$ at the finitely many possible breakpoints listed after Proposition~\ref{prop:ideal-measures} determine $\sigma_j(I)$ and all the masses on $[j,j+1]$.

\emph{Comparison of conventions.} In the notation of \cite[Propositions~4.7 and~4.9]{BFJ08}, put $r(\mathfrak v)=\mathfrak v(I)$ for semivaluations with $\mathfrak v(\m)=1$. Then $d\leq r\leq M_I$. If a finite positive measure $\mu_j$ on this space satisfies
\[
 \int_{\{\mathfrak v:\,\mathfrak v(\m)=1\}}\min\{r(\mathfrak v),a\}\,d\mu_j(\mathfrak v)=T_j^{u_I}(a),
 \qquad a\in\mathbb Q_{>0},
\]
then $r_*\mu_j=\sigma_j(I)$ by continuity and right differentiation. Here $\mu_j=\MA((-r)^{[j]},(-1)^{[n-j-1]})$ in the notation of \cite[Proposition~4.7]{BFJ08}.

The last curve measure also has the following direct description
\[
 \sigma_{n-1}(I)=\sum_E d_E\,\ord_E(\m)\,\delta_{\ord_E(I)/\ord_E(\m)} .
\]
Indeed, on the normalization of the graph of the projective map defined by the generators of $I$, let $E$ run over the components of the fiber at zero of dimension $n-1$, and let $d_E$ count the inverse images on $E$ of a general linear section of codimension $n-1$ in the target. A component with smaller image contributes zero. For almost every section these points are smooth and transverse by Sard's theorem. They avoid the singular locus of the normal space, the intersections of components and the proper analytic subsets where the generic orders of either tuple increase. These exceptional sets have dimension at most $n-2$ and are missed by almost every section, by integration over the linear forms. The inverse curve at each such point is a smooth disc transverse to $E$. Off the fiber the graph projects biholomorphically to the source, so the discs parametrize exactly the branches in \eqref{eq:sigma-def}, with the indicated orders. 

\subsubsection{Indicator diagrams and the mixed facet formula}\label{sec:facet-formula}

Put $\mathbb R_+^n=[0,\infty)^n$ and $\Delta=\{x\in\mathbb R_+^n:\sum_i x_i\geq1\}$. For a nonempty closed convex set $Q\subset\mathbb R_+^n$ satisfying $Q+\mathbb R_+^n=Q$, put
\[
 h_Q(\xi)=\inf_{x\in Q}\langle x,\xi\rangle\quad(\xi\in\mathbb R_+^n),\qquad
 \varphi_Q(z)=-h_Q(-\log|z_1|,\ldots,-\log|z_n|).
\]
The function $h_Q$ is the lower support function of $Q$, and $\varphi_Q$ is the associated local indicator as defined in \cite{LR99}. It is first defined on $(\mathbb D\setminus\{0\})^n$ and extended across the coordinate hyperplanes by upper semicontinuity. Equivalently, $\varphi_Q(z)=\sup_{x\in Q}\sum_i x_i\log|z_i|$ off these hyperplanes. For every $c>0$, we have $\varphi_Q(|z_1|^c,\ldots,|z_n|^c)=c\varphi_Q(z)$. In particular, $h_\Delta(\xi)=\min_i\xi_i$ and $\varphi_\Delta=g+O(1)$. For a toric germ $v$, its indicator diagram is the set $Q$ of this form determined by $h_Q(\xi)=\lim_{r\to+\infty}(-1/r)v(e^{-r\xi_1},\ldots,e^{-r\xi_n})$ for $\xi_i>0$.

We denote by $\vol_\ell$ Lebesgue measure on $\mathbb R^\ell$, identifying $\mathbb C^n$ with $\mathbb R^{2n}$ when $\ell=2n$, and put $\covol(Q)=\vol_n(\mathbb R_+^n\setminus Q)$. The mixed covolume is the polarization of the covolume with respect to Minkowski addition. By \cite[Theorems 4.1, 4.6, 5.3 and Lemma~5.1]{KR21}, the mixed mass of toric germs in $\mathcal E_{\rm loc}$ is $n!$ times the mixed covolume of their indicator diagrams. Conversely, every diagram $Q$ of finite covolume defines $\varphi_Q\in\mathcal F(\mathbb D^n)$.

Let $P\subset\mathbb R_+^n$ be a polyhedron with $P+\mathbb R_+^n=P$, $0\notin P$ and bounded complement in $\mathbb R_+^n$. For each inward unit normal $\xi$ to a compact facet of $P+\Delta$, let $P^\xi$ and $\Delta^\xi$ be the faces where the lower supports are attained. We write $\operatorname{MV}_{n-1}$ for Euclidean mixed volume in the $(n-1)$-dimensional hyperplane $\xi^\perp$. We compute the mixed volumes after translating the faces to $\xi^\perp$. In dimension one, the zero-dimensional volume is $1$. For $0\leq j<n$, put
\[
 b_j(\xi)=(n-1)!\operatorname{MV}_{n-1}
       \bigl((P^\xi)^{[j]},(\Delta^\xi)^{[n-1-j]}\bigr).
\]
For any diagram $Q$ and $a>0$, put $Q_a=\overline{\operatorname{conv}}(Q\cup a\Delta)$. If $v$ is a toric germ with diagram $Q$, then $\max(v,ag)$ has diagram $Q_a$, since $h_{Q_a}=\min(h_Q,ah_\Delta)$. For the polyhedron $P$ above, the mixed covolume formula \cite[formula (11)]{Sc18} gives
\[
 T_j^{\varphi_P}(a)=\sum_\xi b_j(\xi)\min\{h_P(\xi),a h_\Delta(\xi)\}.
\]
Indeed, the faces on the boundary of $\mathbb R_+^n$ have zero displacement. By Lemma~\ref{mass:row},
\[
 \sigma_j^{\varphi_P}=\sum_\xi b_j(\xi)h_\Delta(\xi)\,
 \delta_{h_P(\xi)/h_\Delta(\xi)}.
\]
Taking the moment of order $\theta$, we obtain
\[
 e_{j+\theta}(\varphi_P)=\sum_\xi b_j(\xi)\,h_P(\xi)^\theta h_\Delta(\xi)^{1-\theta},
 \qquad 0\leq j<n,\quad 0\leq\theta\leq1.
\]

For the ideal $I$ in Example~\ref{ex:fractional-monomial-masses}, the Newton polygon has one compact edge with inward unit normal parallel to $(3,2)$. For $J$, the two compact edges have inward unit normals parallel to $(1,1)$ and $(3,1)$, respectively. Applying the above formula with $j=1$, we get
\[
 \sigma_1(I)=2\delta_3,\qquad \sigma_1(J)=\delta_2+\delta_4.
\]
Example~\ref{ex:fractional-monomial-masses} follows from the strict concavity of $r\mapsto r^{t-1}$ for $1<t<2$.

\subsubsection{Diagonal singularities}

\begin{proposition}\label{prop:diagonal}
Let $0<a_1\leq\cdots\leq a_n$ and put
\[
 u(z)=\max_{1\leq k\leq n}a_k\log|z_k|.
\]
Then
\[
 e_{j+\theta}(u)=a_1\cdots a_j a_{j+1}^{\theta},
 \qquad 0\leq j<n,\quad 0\leq\theta\leq1,
\]
where the empty product is $1$.
Every positive log-convex sequence of length $n+1$ with first term $1$ occurs as $(e_j(u))_{j=0}^n$ by taking the successive ratios as $a_j$. For every $v\in\mathcal E_{\rm loc}$ with $e_1(v)>0$, taking $a_j=e_j(v)/e_{j-1}(v)$ for $1\leq j\leq n$, we have $e_t(v)\leq e_t(u)$ for $0\leq t\leq n$.
\end{proposition}
\begin{proof}
For $n=1$ the assertion is immediate. Let $n\geq2$ and suppose first that $a_1,\ldots,a_n$ are integers. Put $I=(z_1^{a_1},\ldots,z_n^{a_n})$. Then $u=u_I+O(1)$. Fix $0\leq j<n$ and choose the coefficients so that Proposition~\ref{prop:ideal-measures} applies and all maximal minors of both coefficient matrices are nonzero.

On each branch $\gamma$ we have
\[
 b_\gamma=\min_i\ord_\gamma z_i,\qquad
 c_\gamma=\min_i a_i\ord_\gamma z_i.
\]
The first minimum is attained for at least $n-j$ indices. Indeed, comparing the coefficients of order $b_\gamma$ in the $n-j-1$ linear equations, we obtain a nonzero vector in the kernel of the coefficient matrix. Any $n-j-1$ columns are linearly independent. Similarly, comparing the coefficients of order $c_\gamma$ in the $j$ linear combinations of $z_1^{a_1},\ldots,z_n^{a_n}$, we see that the second minimum is attained for at least $j+1$ indices. If either system is empty, the corresponding minimum is attained at least once.

The first minimum is therefore attained for some $i\leq j+1$, so $c_\gamma\leq a_{j+1}b_\gamma$. The second is attained for some $i\geq j+1$, so $c_\gamma\geq a_{j+1}b_\gamma$. Hence $c_\gamma=a_{j+1}b_\gamma$ on every branch. By \eqref{eq:main-mellin} and \eqref{eq:sigma-moments},
\[
 e_{j+\theta}(u)=a_{j+1}^\theta\sum_\gamma b_\gamma
 =a_{j+1}^\theta e_j(u),\qquad 0\leq\theta\leq1.
\]
Taking $\theta=1$ and using $e_0(u)=1$ gives $e_j(u)=a_1\cdots a_j$ for $1\leq j\leq n$.

The formula for rational exponents follows by homogeneity. For real exponents we take rational approximations from both sides, preserving the order of the exponents, and apply Proposition~\ref{prop:basic-invariance}. By uniqueness in Lemma~\ref{mass:row}, $\sigma_j^u=e_j(u)\delta_{a_{j+1}}$.

Finally, for $a_j=e_j(v)/e_{j-1}(v)$, \eqref{mass:global} gives $a_1\leq\cdots\leq a_n$ and
\[
 e_{j+\theta}(v)\leq e_j(v)^{1-\theta}e_{j+1}(v)^\theta=e_{j+\theta}(u).
\]
\end{proof}

\newpage
\subsection{Realization and the residual mass}\label{sec:top-range}

\subsubsection{Realization of prescribed regularized masses}\label{sec:regularized-realization}

\begin{lemma}\label{lem:green-profile}
Let $w\in\PSH^-(\mathbb B^n)$ satisfy $w\geq cg$ for some $c>0$ and $e_1(w)>0$. Define its complete greenification by
\[
 \phi_w=\left(\sup\{v\in\PSH^-(\mathbb B^n):
                   v\leq w+O(1)\text{ near }0\}\right)^*.
\]
Then $\phi_w\in\mathcal F(\mathbb B^n)$, $w\leq \phi_w\leq0$, and
\[
 (dd^c\phi_w)^n=e_n(w)\delta_0,\qquad
 e_t(\phi_w)=e_t(w)\quad(0\leq t\leq n).
\]
\end{lemma}
\begin{proof}
Since $cg\leq w\leq \phi_w\leq0$, we have $\phi_w\in\mathcal F(\mathbb B^n)$ and both functions are locally bounded outside $0$. By \cite[Proposition~5.5]{Ra06}, $\phi_w$ is maximal outside $0$ and $e_1(\phi_w)=e_1(w)>0$. By \cite[Proposition~5.6]{Ra06}, $e_n(\phi_w)=e_n(w)$. Since both germs are logarithmically bounded, we have
\[
 \widehat e_n(\phi_w)=e_n(\phi_w)=e_n(w)=\widehat e_n(w).
\]
By Lemma~\ref{lem:minkowski-equal-integer-caps}, $e_t(\phi_w)=e_t(w)$ for $0\leq t\leq n$. Since $\phi_w$ is maximal outside $0$, $(dd^c\phi_w)^n=e_n(w)\delta_0$.
\end{proof}

\begin{theorem}\label{thm:regularized-realization}
Let $n\geq2$ and let $u\not\equiv-\infty$ be a psh germ with $\widehat e_n(u)<\infty$. After subtracting a constant, assume that $u\leq0$ on a ball $B$ centered at $0$. Then there exists $v\in\mathcal F(B)$ with $u\leq v\leq0$ on $B$ such that
\[
 (dd^cv)^n=\widehat e_n(u)\delta_0,\qquad
 e_t(v)=\widehat e_t(u)\quad(0\leq t\leq n).
\]
If $u\leq u'$ on $B$ and both germs satisfy the hypotheses, we subtract the same constant from both. The functions $v,v'$ constructed below then satisfy $v\leq v'$.
\end{theorem}
\begin{proof}
After a dilation we may assume that $B=\mathbb B^n$. If $e_1(u)=0$, Proposition~\ref{mass:singlecut} gives $\widehat e_t(u)=0$ for $0<t\leq n$, so $v=0$ has the required properties. Suppose that $e_1(u)>0$.

For $k=1,2,\ldots$ put $v^{(k)}=\phi_{\max(u,kg)}$. Since $e_1(\max(u,kg))=\min(e_1(u),k)>0$, Lemma~\ref{lem:green-profile} gives
\[
 \begin{gathered}
 kg\leq \max(u,kg)\leq v^{(k)}\leq0,\\
 (dd^cv^{(k)})^n=e_n(\max(u,kg))\delta_0,\qquad
 e_t(v^{(k)})=e_t(\max(u,kg))\quad(0\leq t\leq n).
 \end{gathered}
\]
The sequence $(v^{(k)})$ decreases by the definition of the complete greenification and $v^{(k)}\geq u$. By Proposition~\ref{mass:singlecut},
\[
 \sup_k\int_{\mathbb B^n}(dd^cv^{(k)})^n
 =\sup_k e_n(\max(u,kg))=\widehat e_n(u)<+\infty.
\]
Hence $v^{(k)}\downarrow v\in\mathcal F(\mathbb B^n)$. By decreasing continuity of the Monge--Amp\`ere operator, $(dd^cv)^n=\widehat e_n(u)\delta_0$.

Since $u\leq v\leq v^{(k)}$, by comparison and the logarithmic bounds of $v^{(k)}$, we have
\[
 \widehat e_t(u)\geq\widehat e_t(v)\geq\widehat e_t(v^{(k)})
 =e_t(\max(u,kg)),\qquad 0\leq t\leq n.
\]
Letting $k\to+\infty$, we obtain $\widehat e_t(v)=\widehat e_t(u)$ for $0\leq t\leq n$. By Theorem~\ref{mass:convex}, $e_t(v)=\widehat e_t(v)$ for $0\leq t<n$. Moreover, $e_n(v)=\widehat e_n(u)=\widehat e_n(v)$.

The last assertion follows from the monotonicity of the complete greenification and the choice $v'=0$ when $e_1(u')=0$.
\end{proof}

Thus the finite-valued functions $t\mapsto\widehat e_t(u)$ for arbitrary psh germs $u$ are precisely the functions $t\mapsto e_t(v)$ for $v\in\mathcal E_{\rm loc}$ with $R(v)=0$. The germ constructed above has the same weighted thresholds with holomorphic factors (Corollary~\ref{cor:weighted-test-representative}).

\subsubsection{Addition of psh functions with zero Lelong number}
\label{sec:zero-lelong-perturbations}

\begin{theorem}\label{thm:zero-lelong-cutoffs}
Let $n\geq2$ and let $u,v,h$ be negative psh germs such that
\[
 u+h\leq v\leq u,\qquad e_1(h)=0.
\]
Then, for every $a>0$ and every tuple of negative germs $w_1,\ldots,w_{n-1}\in\mathcal E_{\rm loc}$,
\begin{equation}\label{eq:zero-lelong-mixed-cutoffs}
 \MAzero(\max(v,ag),w_1,\ldots,w_{n-1})=\MAzero(\max(u,ag),w_1,\ldots,w_{n-1}).
\end{equation}
If $e_1(u)>0$, then
\begin{equation}\label{eq:zero-lelong-cutoff-data}
 \sigma_j^{\max(v,ag)}=\sigma_j^{\max(u,ag)}\quad(0\leq j<n),\qquad
 e_t(\max(v,ag))=e_t(\max(u,ag))\quad(0\leq t\leq n).
\end{equation}
Without any assumption on $e_1(u)$ or the finiteness of the regularized masses, we have
\begin{equation}\label{eq:zero-lelong-regularized}
 \widehat e_t(v)=\widehat e_t(u),\qquad 0\leq t\leq n,
\end{equation}
where both sides may be infinite.
\end{theorem}
\begin{proof}
Fix $a>0$. By monotonicity and Proposition~\ref{mass:singlecut},
\[
 0\leq e_t(\max(h,ag))\leq\widehat e_t(h)=0,\qquad 0<t\leq n.
\]
By \eqref{eq:minkowski} and comparison,
\[
 e_n(w_1+\cdots+w_{n-1}+\max(h,ag))
 =e_n(w_1+\cdots+w_{n-1}).
\]
Expanding the left-hand side and using the nonnegativity of the mixed masses, we obtain
\[
 \MAzero(\max(h,ag),w_1,\ldots,w_{n-1})=0.
\]
Since
\[
 \max(u,ag)+\max(h,ag)\leq\max(u+h,ag)\leq \max(v,ag)\leq \max(u,ag),
\]
mixed comparison gives \eqref{eq:zero-lelong-mixed-cutoffs}. Moreover, by \eqref{eq:minkowski},
\[
 e_t(\max(u,ag))\leq e_t(\max(v,ag))\leq e_t(\max(u,ag)+\max(h,ag))=e_t(\max(u,ag)),\qquad 0<t\leq n.
\]
For $t=0$ both masses are $1$. If $e_1(u)>0$, then $e_1(\max(v,ag))=e_1(\max(u,ag))>0$ and the uniqueness of the representing measures gives \eqref{eq:zero-lelong-cutoff-data}. Letting $a\to+\infty$ in the equality of the masses, we obtain \eqref{eq:zero-lelong-regularized} by \eqref{eq:integer-single}, including the case of infinite masses.
\end{proof}

The theorem does not assert that $e_n(u)=e_n(v)$ when $u,v\in\mathcal E_{\rm loc}$.

\newpage
\subsubsection{The range of the classical residual mass}

\begin{lemma}\label{lem:addition}
Let $u,w\in\mathcal E_{\rm loc}$ with $e_1(w)=0$. Then for every $c\geq0$,
\[
 \widehat e_t(u+cw)=\widehat e_t(u)\quad(0\leq t\leq n),\qquad
 e_t(u+cw)=e_t(u)\quad(0\leq t<n).
\]
If $e_n(w)>0$, the function $c\mapsto e_n(u+cw)$ is continuous and strictly increasing on $[0,+\infty)$, and tends to $+\infty$ as $c\to+\infty$. If $n\geq2$ and $e_n(u)=\widehat e_n(u)>0$, then $\MAzero(u^{[n-i]},w^{[i]})=0$ for $1\leq i<n$, and
\begin{equation}\label{eq:minimal-addition}
 e_n(u+cw)=e_n(u)+c^n e_n(w)\qquad(c\geq0).
\end{equation}
\end{lemma}
\begin{proof}
For $n=1$, the first two identities follow from $e_1(u+cw)=e_1(u)$ and $\widehat e_t(u)=e_t(u)=e_1(u)^t$ for $0<t\leq1$. For $n\geq2$, they follow from Theorems~\ref{thm:zero-lelong-cutoffs} and~\ref{mass:convex}. We have
\[
 e_n(u+cw)=\sum_{i=0}^n\binom ni c^i\,
          \MAzero(u^{[n-i]},w^{[i]}).
\]
Since all the coefficients are nonnegative, the assertion for $e_n(w)>0$ follows.

Suppose that $n\geq2$ and $e_n(u)=\widehat e_n(u)>0$. Fix the factors $u^{[n-2]}$ in $\mathcal Q$. Expanding $e_{n-1}(u+w)=e_{n-1}(u)$ and using nonnegativity, we obtain $\mathcal Q(g,w)=0$. Hence for every $a>0$,
\[
 0\leq\mathcal Q(\max(u,ag),w)\leq a\mathcal Q(g,w)=0.
\]
By \eqref{eq:minkowski-cauchy-schwarz} and the estimate in the proof of Lemma~\ref{lem:minkowski-equal-integer-caps} applied to $u\leq\max(u,ag)$ with $\ell=n$ and $i=n-2$, we have
\[
 \begin{aligned}
 \mathcal Q(u,w)^2
 &=\mathcal Q(u-\max(u,ag),w)^2\\
 &\leq\bigl(e_n(u)-e_n(\max(u,ag))\bigr)\mathcal Q(w,w)
 \longrightarrow0\qquad(a\to+\infty).
 \end{aligned}
\]
Successive applications of \eqref{eq:minkowski-cauchy-schwarz} give $\MAzero(u^{[n-i]},w^{[i]})=0$ for $1\leq i<n$. This proves \eqref{eq:minimal-addition}.
\end{proof}

\begin{theorem}\label{thm:mintrace}
Let $n\geq2$, $u\in\mathcal E_{\rm loc}$ and $e_1(u)>0$. Then
\[
 \{e_n(v):v\in\mathcal E_{\rm loc},\ e_t(v)=e_t(u)
                     \text{ for all }0\leq t<n\}=[\widehat e_n(u),\infty).
\]
The minimum is attained by a germ $v$ such that $(dd^cv)^n=\widehat e_n(u)\delta_0$ near $0$.
\end{theorem}
\begin{proof}
If $e_t(v)=e_t(u)$ for $0\leq t<n$, then
\[
 e_n(v)\geq\lim_{t\uparrow n}e_t(v)=\lim_{t\uparrow n}e_t(u)=\widehat e_n(u)
\]
by Corollary~\ref{mass:trace}. By Theorem~\ref{thm:regularized-realization}, there exists $v\in\mathcal F(B)$ for a ball $B$ about $0$ such that
\[
 (dd^cv)^n=\widehat e_n(u)\delta_0,\qquad
 e_t(v)=e_t(u)\quad(0\leq t<n).
\]

By \cite[Corollary~1.2]{LX26}, there exists a negative psh germ $w$, locally bounded outside $0$, such that $e_1(w)=0$ and $(dd^cw)^n=\delta_0$. Thus $w\in\mathcal E_{\rm loc}$ by \cite{De93,Ce04}. Since $e_n(v)=\widehat e_n(v)=\widehat e_n(u)>0$ and $e_n(w)=1$, Lemma~\ref{lem:addition} gives, for every $c\geq0$,
\[
 e_t(v+cw)=e_t(u)\quad(0\leq t<n),\qquad
 e_n(v+cw)=\widehat e_n(u)+c^n.
\]
\end{proof}

\newpage
\subsection{Realization in dimension two}\label{sec:plane-range}

\begin{theorem}\label{thm:general-plane}
Let $F:[0,2]\to(0,\infty)$ and $d=F(1)$. There exists $u\in\mathcal E_{\rm loc}$ at $0\in\mathbb C^2$ such that $e_t(u)=F(t)$ for $0\leq t\leq2$ if and only if there is a positive measure $\mu$ on $[d,\infty)$ satisfying
\begin{align}
 F(t)&=d^t &&(0\leq t\leq1),\nonumber\\
 F(1+\theta)&=\int_{[d,\infty)} r^\theta\,d\mu(r) &&(0\leq\theta<1),\label{eq:plane-range}\\
 \int_{[d,\infty)} r\,d\mu(r)&\leq F(2).\nonumber
\end{align}
In this case $\mu([d,\infty))=d$ and $F(2-)=\int_{[d,\infty)}r\,d\mu(r)$. There exists such a toric germ if and only if $F(2)=F(2-)$.
\end{theorem}

\begin{proof}
The necessity of \eqref{eq:plane-range} follows from Theorem~\ref{thm:intro-measures} with $\mu=\sigma_1^u$ and $F(2-)=\widehat e_2(u)$. Suppose that $u$ is toric and let $Q$ be its indicator diagram. By Section~\ref{sec:facet-formula}, the diagram of $\max(u,ag)$ is $Q_a$ and
\[
 h_{Q_a}(\xi)=\min\{h_Q(\xi),a h_\Delta(\xi)\}\uparrow h_Q(\xi)
 \qquad(\xi_1,\xi_2>0).
\]
Thus $Q_a\downarrow Q$ as $a\to+\infty$. Indeed, any point of $\mathbb R_+^2\setminus Q$ can be strictly separated from $Q$ by a nonnegative vector. Adding a small multiple of $(1,1)$, we may assume that both coordinates are positive. By \cite[Theorem~4.1]{KR21} and monotone convergence,
\[
 \widehat e_2(u)=\lim_{a\to+\infty}e_2(\max(u,ag))
 =\lim_{a\to+\infty}2\covol(Q_a)=2\covol(Q)=e_2(u).
\]

\vspace{5.8157pt}
Conversely, suppose that \eqref{eq:plane-range} holds. Taking $\theta=0$ gives $\mu([d,\infty))=d$. By dominated convergence, $F(2-)=\int_{[d,\infty)}r\,d\mu(r)$. For $n=2$, $d_1=d$ and $\sigma=\mu$, \eqref{pair:mass} gives $F$ on $[0,2)$ and $F(2-)$ at $2$. By Theorem~\ref{thm:paired-threshold}, there is a toric indicator $v$ such that
\[
 e_t(v)=F(t)\quad(0\leq t<2),\qquad e_2(v)=F(2-).
\]
Since $e_1(v)=d>0$ and $\widehat e_2(v)=F(2-)\leq F(2)$, the assertion follows from Theorem~\ref{thm:mintrace}.
\end{proof}

\section{Mixed mass defects and complete metrics}\label{sec:endpoint-metric}

\subsection{Mixed mass defects and comparison}\label{sec:mixed-defects}

For negative germs $w,u_1,\ldots,u_n\in\mathcal E_{\rm loc}$, we put
\begin{align}
 \widehat M_w(u_1,\ldots,u_n)
 &=\lim_{a\to\infty}\MAzero\bigl(\max(u_1,aw),\ldots,\max(u_n,aw)\bigr),
 \label{eq:relative-mixed-defect}\\
 R_w(u_1,\ldots,u_n)
 &=\MAzero(u_1,\ldots,u_n)-\widehat M_w(u_1,\ldots,u_n).
 \notag
\end{align}
We call $\widehat M_w$ the regularized mixed mass with respect to $w$ and $R_w$ the corresponding mass defect.

\begin{proposition}\label{prop:relative-mixed-defects}
In \eqref{eq:relative-mixed-defect}, it suffices to truncate any nonempty subset of the factors. Both $\widehat M_w$ and $R_w$ are nonnegative, symmetric, additive and positively homogeneous in each argument, and satisfy the reversed mixed mass inequality. Moreover,
\begin{equation}\label{eq:relative-defect-zero}
 R_w(u_1,\ldots,u_{n-1},w)=0.
\end{equation}
\end{proposition}
\begin{proof}
Assume first that $n\geq2$. Fix $b>0$ and put $h=\max(u_1,bw)$. For $a\geq b$ and $2\leq i\leq n$,
\[
 \max(u_i,(a/b)h)\geq\max(u_i,aw).
\]
Since $h\geq\max(u_1,aw)$, Theorem~\ref{mass:capbound} with reference $h$ and mixed comparison give
\begin{align*}
 &\MAzero(h,u_2,\ldots,u_n)-\frac ba\sum_{i=2}^n\MAzero(u_2,\ldots,u_n,u_i)\\
 &\quad\leq\MAzero(h,\max(u_2,aw),\ldots,\max(u_n,aw))\\
 &\quad\leq\MAzero(\max(u_1,aw),\ldots,\max(u_n,aw))\\
 &\quad\leq\MAzero(\max(u_1,aw),u_2,\ldots,u_n).
\end{align*}
Letting first $a\to+\infty$ and then $b\to+\infty$, we obtain
\[
\widehat M_w(u_1,\ldots,u_n)=\lim_{a\to+\infty}\MAzero(\max(u_1,aw),u_2,\ldots,u_n).
\]
The assertion for any nonempty subset follows from mixed comparison.

For $n=1$, $\widehat M_w(u_1)$ equals $e_1(u_1)$ if $e_1(w)>0$ and is zero otherwise. This proves the proposition in dimension one.

For $n\geq2$, additivity and positive homogeneity in one argument follow by truncating another one. Fix $w_1,\ldots,w_{n-2}\in\mathcal E_{\rm loc}$ and take $\mathcal Q$ as in Lemma~\ref{lem:mixed-maximum}. By the preceding limit,
\[
 R_w(u,v,w_1,\ldots,w_{n-2})
 =\lim_{a\to+\infty}\mathcal Q\bigl(u-\max(u,aw),v-\max(v,aw)\bigr).
\]
Hence the Cauchy--Schwarz inequality for $R_w$ follows from \eqref{eq:minkowski-cauchy-schwarz}. For $\widehat M_w$ it follows by truncating all the factors.

For either form, fix $n-k$ arguments and take $i$ copies of $u$ and $k-i$ copies of $v$ in the remaining places. By Cauchy--Schwarz the resulting sequence is log-convex in $i$. If either endpoint vanishes, all the interior terms vanish. Interpolation between the endpoints and induction on the number of distinct arguments give the reversed mixed mass inequality. Finally, truncating only $w$ gives \eqref{eq:relative-defect-zero}, since $\max(w,aw)=w$ for $a\geq1$.
\end{proof}

\subsubsection{The mixed mass defect}

\phantomsection\label{notation:mixed}%
Taking $w=g$ in \eqref{eq:relative-mixed-defect}, we write $\widehat M=\widehat M_g$ and $R=R_g$. We call $R(u_1,\ldots,u_n)$ the mixed mass defect. By Corollary~\ref{mass:trace},
\[
 R(u^{[n]})=R(u)=e_n(u)-\widehat e_n(u).
\]

\begin{theorem}\label{thm:mixed-endpoint-defect}
Let $n\geq2$. The functions $\widehat M$ and $R$ are nonnegative, symmetric, additive and positively homogeneous in each argument on the cone of negative germs in $\mathcal E_{\rm loc}$. For fixed negative $w_1,\ldots,w_{n-2}\in\mathcal E_{\rm loc}$, we have
\[
 R(u,v,w_1,\ldots,w_{n-2})^2\leq R(u,u,w_1,\ldots,w_{n-2})R(v,v,w_1,\ldots,w_{n-2}).
\]
The same inequality holds for $\widehat M$. Both forms satisfy comparison in each argument. In particular,
\[
 0\leq R(u_1,\ldots,u_n)\leq\prod_{i=1}^n R(u_i)^{1/n}.
\]
If $R(u_1)=0$, then $\MAzero(u_1,\ldots,u_n)=\widehat M(u_1,\ldots,u_n)$.
\end{theorem}

\newpage
\begin{proof}
By Proposition~\ref{prop:relative-mixed-defects} with $w=g$, we obtain the first assertions and
\begin{equation}\label{eq:single-slot-endpoint-limit}
 \lim_{a\to\infty}\MAzero\bigl(\max(u_1,ag),u_2,\ldots,u_n\bigr)
       =\widehat M(u_1,\ldots,u_n).
\end{equation}
If $u\leq v$ near $0$, then $u+\max(v,ag)\leq v+\max(u,ag)$. By mixed comparison and multilinearity,
\[
 \MAzero(u-\max(u,ag),w_1,\ldots,w_{n-1})
 \geq\MAzero(v-\max(v,ag),w_1,\ldots,w_{n-1}).
\]
Letting $a\to+\infty$ and using \eqref{eq:single-slot-endpoint-limit}, we obtain comparison for $R$. The case $u\leq v+O(1)$ follows by adding a constant. Comparison for $\widehat M$ follows from its definition.
\end{proof}

The limit obtained by truncating all $n$ factors at the same level defines $\widehat M(u_1,\ldots,u_n)$ also for arbitrary negative psh germs $u_1,\ldots,u_n$ with $\widehat e_n(u_i)<\infty$ for $1\leq i\leq n$. Indeed, the mixed masses of the simultaneous radial cutoffs increase with $a$. By the mixed mass inequality and Proposition~\ref{mass:singlecut}, we have
\[
 \MAzero\bigl(\max(u_1,ag),\ldots,\max(u_n,ag)\bigr)
 \leq\prod_{i=1}^n e_n\bigl(\max(u_i,ag)\bigr)^{1/n}
 \longrightarrow\prod_{i=1}^n\widehat e_n(u_i)^{1/n}<\infty.
\]

\subsubsection{A comparison estimate for mixed masses}

\phantomsection\label{notation:envelope}%
For obstacles $F,G$ on a domain, let $P(F,G)$ be the upper semicontinuous regularization of the supremum of psh functions below $\min(F,G)$ outside a pluripolar set.

\phantomsection\label{notation:polar-parts}%
For $v\in\mathcal E$, write $\mu(v)=(dd^cv)^n$. Its polar and non-pluripolar parts are denoted by $\mu_{\rm s}(v)=\mathbf1_{\{v=-\infty\}}\mu(v)$ and $\mu_{\rm r}(v)=\mu(v)-\mu_{\rm s}(v)$, respectively.

In the rest of this section we use the notation of Section~\ref{sec:minkowski} and take
\[
 (L,E_t)=(\MAzero,e_t)\quad\text{or}\quad (L,E_t)=(\widehat M,\widehat e_t).
\]
In particular, $E_n(u)=L(u^{[n]})$.

\begin{proposition}\label{prop:mixed-comparison-rigidity}
Let $n\geq2$ and let $u,v\in\mathcal E_{\rm loc}$ be negative germs such that $u\leq v+O(1)$. For arbitrary negative germs $w_1,\ldots,w_{n-1}\in\mathcal E_{\rm loc}$,
\begin{equation}\label{eq:mixed-comparison-rigidity}
\begin{split}
0&\leq L(u,w_1,\ldots,w_{n-1})-L(v,w_1,\ldots,w_{n-1})\\
 &\leq \bigl(E_n(u)-E_n(v)\bigr)^{1/n}\prod_{i=1}^{n-1}E_n(w_i)^{1/n}.
\end{split}
\end{equation}
The constant $1$ is optimal. The exponent $1/n$ is optimal even if $E_n(u)=E_n(w_i)=1$ for all $i$. In particular, if $E_n(u)=E_n(v)$, then
\[
L(u,w_1,\ldots,w_{n-1})=L(v,w_1,\ldots,w_{n-1}).
\]
For $L=\widehat M$ the assertions also hold for arbitrary psh germs of finite regularized residual mass.
\end{proposition}
\begin{proof}
Adding constants and restricting to a smaller ball, we may assume that $u,v\in\mathcal E$ and $u\leq v\leq0$. By Lemma~\ref{metric:env}, \eqref{metric:env1} and \eqref{metric:env2} with $t=1$, there exists $w\in\mathcal E$ such that $u\leq w\leq0$, $w+v\leq u$ and $\mu(w)+\mu_{\rm s}(v)\leq\mu(u)$. Since $\mu_{\rm r}(v)(\{0\})=0$, we obtain
\begin{equation}\label{eq:ordered-correcting-envelope}
 u\leq w,\qquad w+v\leq u,\qquad e_n(w)\leq e_n(u)-e_n(v).
\end{equation}

\newpage
For $L=\MAzero$, since $w+v\leq u\leq v$, by mixed comparison and multilinearity,
\begin{align*}
0&\leq\MAzero(u-v,w_1,\ldots,w_{n-1})\\
&\leq\MAzero(w,w_1,\ldots,w_{n-1})\\
&\leq e_n(w)^{1/n}\prod_{i=1}^{n-1}e_n(w_i)^{1/n}\\
&\leq(e_n(u)-e_n(v))^{1/n}\prod_{i=1}^{n-1}e_n(w_i)^{1/n}.
\end{align*}
For $L=\widehat M$, we apply this inequality to $\max(u,ag)$, $\max(v,ag)$ and $\max(w_i,ag)$, $1\leq i<n$. Letting $a\to+\infty$, we obtain \eqref{eq:mixed-comparison-rigidity}, also for arbitrary negative germs of finite regularized residual mass.

Equality holds for $u=w_i=g$ and $v=0$. To prove the optimality of the exponent, take $0<a<1$ and put
\[
 h=\max\{\log|z_1|,\ldots,\log|z_{n-1}|,2\log|z_n|\},\qquad
 u=(1-a)g+ah.
\]
Then $u\leq g$ near $0$. By Proposition~\ref{prop:diagonal},
\[
 e_j(h)=1\quad(0\leq j<n),\qquad e_n(h)=2.
\]
Since $u,g,h$ are logarithmically bounded, the two mixed masses coincide. By multilinearity,
\[
 \begin{aligned}
 E_n(u)&=\sum_{j=0}^n\binom nj(1-a)^{n-j}a^j e_j(h)=1+a^n,\\
 L(u-g,h^{[n-1]})&=a\bigl(e_n(h)-e_{n-1}(h)\bigr)=a.
 \end{aligned}
\]
Apply \eqref{eq:mixed-comparison-rigidity} to
\[
 \frac{u}{(1+a^n)^{1/n}},\qquad
 \frac{g}{(1+a^n)^{1/n}},\qquad
 w_i=\frac{h}{2^{1/n}}\quad(1\leq i<n).
\]
The difference of the residual masses is $a^n/(1+a^n)$ and that of the mixed masses is
\[
 2^{-(n-1)/n}\left(\frac{a^n}{1+a^n}\right)^{1/n}.
\]
Letting $a\to0^+$ proves the assertion.
\end{proof}

For continuity under analytic approximation and its relation to asymptotic multiplicities, see \cite{KR23}.
\begin{corollary}\label{cor:strong-real}
Let $u,u^{(\ell)}$ be germs in $\mathcal E_{\rm loc}$ if $L=\MAzero$, or psh germs of finite regularized residual mass if $L=\widehat M$. Assume that $e_1(u)>0$ and $E_n(u^{(\ell)})\to E_n(u)$. Suppose that either $u\leq u^{(\ell)}+O(1)$ for every $\ell$ or $u^{(\ell)}\leq u+O(1)$ for every $\ell$. Then $E_t(u^{(\ell)})\to E_t(u)$ uniformly on $[0,n]$. Moreover, for all sufficiently large $\ell$,
\[
 \sup_{0\leq t\leq n}|E_t(u^{(\ell)})-E_t(u)|
 \leq C|E_n(u^{(\ell)})-E_n(u)|^{1/n},
\]
where $C$ depends only on $n$, a positive lower bound for $e_1(u)$ and an upper bound for $E_n(u)$ and $E_n(u^{(\ell)})$.
\end{corollary}
\newpage
\begin{proof}
We first show that if $u\leq v+O(1)$, then
\[
 0\leq E_t(u)^{1/t}-E_t(v)^{1/t}
 \leq\bigl(E_n(u)-E_n(v)\bigr)^{1/n},\qquad 0<t\leq n.
\]
For $n=1$ this follows from $E_t(u)^{1/t}=e_1(u)$. Let $n\geq2$ and suppose first that $u,v\in\mathcal E_{\rm loc}$. Adding a constant, we may assume that $u\leq v$. By \eqref{eq:ordered-correcting-envelope} there exists $w\in\mathcal E_{\rm loc}$ such that
\[
 v+w\leq u\leq v,\qquad e_n(w)\leq e_n(u)-e_n(v).
\]
By comparison, the Minkowski inequality \eqref{eq:minkowski} and the log-convexity in Theorem~\ref{mass:convex}, we have
\[
 \begin{aligned}
 0\leq e_t(u)^{1/t}-e_t(v)^{1/t}
 &\leq e_t(w)^{1/t}\leq e_n(w)^{1/n}\\
 &\leq\bigl(e_n(u)-e_n(v)\bigr)^{1/n}.
 \end{aligned}
\]
For arbitrary psh germs of finite regularized residual mass, we apply the preceding inequality to $\max(u,ag)$ and $\max(v,ag)$. Letting $a\to+\infty$ and using \eqref{eq:integer-single}, we obtain
\[
 0\leq\widehat e_t(u)^{1/t}-\widehat e_t(v)^{1/t}
 \leq\bigl(\widehat e_n(u)-\widehat e_n(v)\bigr)^{1/n}.
\]

Applying the estimate to $u$ and $u^{(\ell)}$, interchanging them if necessary, we get
\[
 \sup_{0<t\leq n}\left|E_t(u^{(\ell)})^{1/t}-E_t(u)^{1/t}\right|
 \leq\left|E_n(u^{(\ell)})-E_n(u)\right|^{1/n}.
\]
Taking $t=1$ gives $e_1(u^{(\ell)})\to e_1(u)>0$. By Proposition~\ref{mass:singlecut}, $E_t(u)^{1/t}=e_1(u)$ for $0<t\leq1$. For $1\leq t\leq n$ we use Theorem~\ref{mass:convex} and $E_0(u)=1$. Thus
\[
 e_1(u)\leq E_t(u)^{1/t}\leq E_n(u)^{1/n},\qquad 0<t\leq n,
\]
and the same inequalities hold for $u^{(\ell)}$. Thus for large $\ell$ all these roots lie in a fixed compact subinterval of $(0,+\infty)$. The derivative of $x^t$ with respect to $x$ is bounded there uniformly for $0<t\leq n$. The assertion follows from the mean value theorem, since $E_0=1$.
\end{proof}

\subsection{Representation of the mixed mass defect and equality classes}\label{sec:atomic-representatives}

For $u,v\in\mathcal E_{\rm loc}$ we write $u\sim_L v$ if
\[
 L(u,h_1,\ldots,h_{n-1})=L(v,h_1,\ldots,h_{n-1})
\]
for all negative germs $h_1,\ldots,h_{n-1}\in\mathcal E_{\rm loc}$. We write $u\sim v$ when $L=\MAzero$.

\newpage
\begin{theorem}\label{thm:endpoint-decomposition}
For every negative germ $u\in\mathcal E_{\rm loc}$ there are $v,w\in\mathcal E_{\rm loc}$ such that
\[
 u\leq v,\quad u\leq w,\quad v+w\leq u,\quad R(v)=0,\quad e_1(w)=0,
\]
and for all negative germs $h_1,\ldots,h_{n-1}\in\mathcal E_{\rm loc}$,
\begin{equation}\label{eq:endpoint-decomposition}
 \begin{aligned}
 \MAzero(v,h_1,\ldots,h_{n-1})&=\widehat M(u,h_1,\ldots,h_{n-1}),\\
 \MAzero(w,h_1,\ldots,h_{n-1})&=R(u,h_1,\ldots,h_{n-1}).
 \end{aligned}
\end{equation}
In particular, $u\sim v+w$, $e_n(v)=\widehat e_n(u)$ and $e_n(w)=R(u)$. The classes of $v$ and $w$ for $\sim$ are unique.
\end{theorem}
\begin{proof}
For $n=1$ take $v=u$ and $w=0$. Assume that $n\geq2$. Fix negative germs $h_1,\ldots,h_{n-1}\in\mathcal E_{\rm loc}$. We choose $v$ by Theorem~\ref{thm:regularized-realization}. Then $u\leq v$, $R(v)=0$ and $\widehat e_n(v)=\widehat e_n(u)$. By Proposition~\ref{prop:mixed-comparison-rigidity} and Theorem~\ref{thm:mixed-endpoint-defect},
\[
 \MAzero(v,h_1,\ldots,h_{n-1})=\widehat M(v,h_1,\ldots,h_{n-1})=\widehat M(u,h_1,\ldots,h_{n-1}).
\]
By \eqref{eq:ordered-correcting-envelope}, there exists $w$ such that
\[
 u\leq w,\qquad v+w\leq u,\qquad e_n(w)\leq R(u).
\]
Since $R(v)=0$, Theorem~\ref{thm:mixed-endpoint-defect} gives $R(v,h_1,\ldots,h_{n-1})=0$. By additivity and comparison applied to $v+w\leq u\leq w$, we obtain
\[
 R(u,h_1,\ldots,h_{n-1})=R(w,h_1,\ldots,h_{n-1}).
\]
Replacing the factors successively, we get
\[
 R(u)=R(w)\leq e_n(w)\leq R(u).
\]
Hence $e_n(w)=R(u)$ and $\widehat e_n(w)=0$. By the mixed mass inequality for $\widehat M$,
\[
 \widehat M(w,h_1,\ldots,h_{n-1})=0,\qquad \MAzero(w,h_1,\ldots,h_{n-1})=R(u,h_1,\ldots,h_{n-1}).
\]
In particular, $e_1(w)=0$. This proves \eqref{eq:endpoint-decomposition}. Uniqueness of the classes follows from the \mbox{definition of $\sim$}.
\end{proof}

\begin{proposition}\label{prop:one-slot-equality}
Let $u,v\in\mathcal E_{\rm loc}$. Then $u\sim_L v$ if and only if
\[
 E_n(u)=E_n(v)=E_n(\max(u,v)).
\]
If $E_n(u)E_n(v)>0$, then
\[
 E_n(u+v)^{1/n}=E_n(u)^{1/n}+E_n(v)^{1/n}
\]
if and only if $u\sim_L\bigl(E_n(u)/E_n(v)\bigr)^{1/n}v$.
\end{proposition}
\begin{proof}
For $n=1$ the assertions follow from the additivity of $e_1$ and the identity $e_1(\max(u,v))=\min(e_1(u),e_1(v))$. Suppose that $n\geq2$. If $u\sim_L v$, then by multilinearity,
\[
 E_n(u)=E_n(v)=E_n\left(\frac{u+v}{2}\right).
\]
Hence $J_n(u,v)=0$ by \eqref{eq:minkowski-loss-notation}. Theorem~\ref{thm:minkowski-quantitative} gives
\[
 E_n(\max(u,v))=E_n\left(\frac{u+v}{2}\right).
\]
Conversely, if $E_n(u)=E_n(v)=E_n(\max(u,v))$, then Proposition~\ref{prop:mixed-comparison-rigidity} gives $u\sim_L\max(u,v)\sim_L v$.

For positive masses, Theorem~\ref{thm:minkowski-equality} with $t=n$ and the first assertion show that equality in the Minkowski inequality is equivalent to
\[
 \frac{u}{E_n(u)^{1/n}}\sim_L\frac{v}{E_n(v)^{1/n}}.
\]
This proves the second assertion.
\end{proof}

\newpage
\begin{theorem}\label{thm:atomic-representative}
Let $\Omega\subset\mathbb C^n$ be a bounded hyperconvex domain containing $0$. For every $u\in\mathcal E_{\rm loc}$, there exists a unique $\phi_{\Omega,u}\in\mathcal F(\Omega)$ such that
\[
 \phi_{\Omega,u}\sim u,\qquad \mu(\phi_{\Omega,u})=e_n(u)\delta_0.
\]
Moreover,
\[
 e_t(\phi_{\Omega,u})=e_t(u)\quad(0\leq t\leq n),\qquad \phi_{\Omega,cu}=c\phi_{\Omega,u}\quad(c>0).
\]
For $u,v\in\mathcal E_{\rm loc}$ with $e_n(u)e_n(v)>0$, we have
\[
 e_n(u+v)^{1/n}=e_n(u)^{1/n}+e_n(v)^{1/n}
\]
if and only if
\[
 \phi_{\Omega,u}=\left(\frac{e_n(u)}{e_n(v)}\right)^{1/n}\phi_{\Omega,v}.
\]
\end{theorem}
\begin{proof}
Let $B\Subset\Omega$ be a small ball centered at $0$ and let $v\in\mathcal F(B)$ be such that $v=u+O(1)$ near $0$. Since $e_n(u)\delta_0\leq\mu(v)$, by the subsolution theorem \cite[Theorem~4.14(3)]{ACCP09}, with zero boundary reference, there exists $h\in\mathcal E(B)$ such that
\[
 v\leq h\leq0,\qquad \mu(h)=e_n(u)\delta_0.
\]
Since $v\in\mathcal F(B)$, we have $h\in\mathcal F(B)$. By Proposition~\ref{prop:one-slot-equality}, $h\sim u$.

By \cite[Theorem~2.2]{CZ03} (see also \cite[Lemma~4.5]{Ph08}), there exists $w\in\mathcal F(\Omega)$ such that $w\leq h$ on $B$ and $\int_\Omega\mu(w)\leq e_n(u)$. By mixed comparison,
\[
 e_n(u)=e_n(h)\leq e_n(w)\leq\int_\Omega\mu(w)\leq e_n(u).
\]
Hence $\mu(w)=e_n(u)\delta_0$ and, by Proposition~\ref{prop:one-slot-equality}, $w\sim h\sim u$.

Let $v,v'\in\mathcal F(\Omega)$ be two such representatives and put $w=\max(v,v')$. By Proposition~\ref{prop:one-slot-equality}, $e_n(w)=e_n(u)$. Since $w\in\mathcal F(\Omega)$ and $v\leq w$,
\[
 e_n(u)\leq\int_\Omega\mu(w)\leq\int_\Omega\mu(v)=e_n(u).
\]
Hence $\mu(v)=\mu(v')=\mu(w)$. Since the smallest maximal psh majorant of every function in $\mathcal F(\Omega)$ is zero and $v,v'\leq w$, \cite[Theorem~3.5]{ACLR25} gives $v=v'=w$. By uniqueness, $\phi_{\Omega,cu}=c\phi_{\Omega,u}$ for $c>0$.

For $v=\phi_{\Omega,u}$, Proposition~\ref{prop:one-slot-equality} gives $e_n(u)=e_n(v)=e_n(\max(u,v))$. Comparing $u$ and $v$ with $\max(u,v)$ by the estimate for the roots in the proof of Corollary~\ref{cor:strong-real}, we obtain $e_t(u)=e_t(v)$ for $0<t\leq n$. The case $t=0$ is immediate. The equality criterion follows from Proposition~\ref{prop:one-slot-equality} and uniqueness.
\end{proof}

Under the hypotheses of Lemma~\ref{lem:green-profile}, we have $w\leq \phi_w$ and $e_n(w)=e_n(\phi_w)$. By Proposition~\ref{prop:one-slot-equality}, $\phi_w\sim w$. Hence the uniqueness in Theorem~\ref{thm:atomic-representative} gives $\phi_w=\phi_{\mathbb B^n,w}$.

\subsection{Metrics on classes of mixed masses}\label{sec:mixed-mass-metrics}

Let $n\geq2$. For $u,v\in\mathcal E_{\rm loc}$ put $h=\max(u,v)$ and
\[
 D_L(u,v)=E_n(u)+E_n(v)-2E_n(h),\qquad d_L(u,v)=D_L(u,v)^{1/n}.
\]
\newpage
By Proposition~\ref{prop:one-slot-equality},
\[
 D_L(u,v)=0\quad\Longleftrightarrow\quad u\sim_L v.
\]
We write $X_L=\mathcal E_{\rm loc}/\sim_L$ and denote the class of $u$ by $[u]_L$.

By Theorem~\ref{thm:minkowski}, $E_n$ is convex. Hence, by multilinearity,
\begin{equation}\label{metric:tangent}
 E_n(u)-E_n(\psi)\geq nL(u-\psi,\psi^{[n-1]}).
\end{equation}
By the mixed mass inequality and Lemma~\ref{lem:mixed-maximum},
\begin{align}
 L(u_1,\ldots,u_n)&\leq\prod_{i=1}^n E_n(u_i)^{1/n},\label{metric:holder}\\
 L(u-h,v-h,w_1,\ldots,w_{n-2})&=0,\label{metric:max}
\end{align}
where $w_1,\ldots,w_{n-2}\in\mathcal E_{\rm loc}$. For $L=\widehat M$, the maximum identity and the positive semidefiniteness in Lemma~\ref{lem:mixed-maximum} follow by taking common radial cutoffs and passing to the limit.

\begin{lemma}\label{metric:env}
Let $\Omega$ be a bounded hyperconvex domain and let $v,\varphi\in\mathcal E(\Omega)$ satisfy $v\leq \varphi\leq0$. For each $0\leq t \leq1$ there exists $w_t \in\mathcal E(\Omega)$ such that
\begin{align}
 v\leq w_t \leq (1-t)\varphi,\qquad
 w_t + t\varphi&\leq v,\label{metric:env1}\\
 \mu(w_t )+\big[1-(1-t)^n\big]\mu_{\rm s}(\varphi)&\leq\mu(v).
 \label{metric:env2}
\end{align}
In particular, for $s>0$ there exists $h_s\in\mathcal E(\Omega)$ such that
\begin{align}
 (1+s)v\leq h_s,\qquad h_s+s\varphi&\leq(1+s)v,\label{metric:Qs}\\
 \mu(h_s)(\{z\})&\leq\mu(\varphi)(\{z\})+(1+s)^n\bigl(\mu(v)(\{z\})-\mu(\varphi)(\{z\})\bigr).\label{metric:massQ}
\end{align}
Here $z$ is any fixed point of $\Omega$.
\end{lemma}

\begin{proof}
For $k\geq1$, put
\[
 v^{(k)}=\max(v,\varphi-k),\qquad w_t^{(k)}=\hyperref[notation:envelope]{P}(v^{(k)}-t\varphi,0),
\]
where $v^{(k)}-t\varphi$ is evaluated outside $\{\varphi=-\infty\}$.
Since $v$ and $(1-t)\varphi-k$ are admissible and $v^{(k)}\leq\varphi$, we have
\[
 v\leq w_t^{(k)},\qquad (1-t)\varphi-k\leq w_t^{(k)}\leq(1-t)\varphi,
\]
\[
 w_t^{(k)}+t\varphi\leq v^{(k)}.
\]
These inequalities between psh functions hold also on $\{\varphi=-\infty\}$.
By \cite[Corollary~2.10 and Lemma~3.2]{ACLR25},
\begin{align*}
 \hyperref[notation:polar-parts]{\mu_{\rm r}}(w_t^{(k)})&\leq\mu_{\rm r}(v^{(k)}),\\
 \mu_{\rm s}(w_t^{(k)})&=(1-t)^n\mu_{\rm s}(\varphi),\\
 \mu_{\rm s}(v^{(k)})&=\mu_{\rm s}(\varphi).
\end{align*}
For $t=1$, $\mu_{\rm s}(w_1^{(k)})=0$ since $w_1^{(k)}$ is bounded. Adding the inequalities gives
\[
 \mu(w_t^{(k)})+\big[1-(1-t)^n\big]\mu_{\rm s}(\varphi)
 \leq\mu(v^{(k)}).
\]
Both sequences of functions decrease and are bounded below by $v$. By continuity under decreasing limits in $\mathcal E$, we obtain \eqref{metric:env2} for $w_t=\lim_{k\to\infty} w_t^{(k)}$, and \eqref{metric:env1} follows from the inequalities between the functions. We take the atom only after passing to the weak limit of the measures. Since $\mu_{\rm r}(\varphi)$ does not charge points, $h_s=(1+s)w_{s/(1+s)}$ satisfies \eqref{metric:Qs} and \eqref{metric:massQ}.
\end{proof}

\begin{proposition}\label{metric:mixed}
Let $v\leq \varphi,\psi$, $x=E_n(v)-E_n(\varphi)$ and $y=E_n(v)-E_n(\psi)$. Then $0\leq y-nL(v-\psi,\psi^{[n-1]})\leq y$ and for all $s>0$,
\begin{equation}\label{metric:mainest}
 nsL(v-\varphi,\psi^{[n-1]})+nL(v-\psi,\psi^{[n-1]})
 \leq \big((1+s)^n-1\big)x+y .
\end{equation}
For $x,y\geq0$ set
\begin{equation}\label{metric:function}
  \Phi_n(x,y)=\inf_{s>0}\frac{\big((1+s)^n-1\big)x+y}{ns}.
\end{equation}
Then
\[
 L(v-\varphi,\psi^{[n-1]})
 \leq \Phi_n\big(x,y-nL(v-\psi,\psi^{[n-1]})\big)\leq \Phi_n(x,y).
\] The last bound is optimal for each prescribed pair $(x,y)$.
\end{proposition}

\begin{proof}
The bounds for $y-nL(v-\psi,\psi^{[n-1]})$ follow from \eqref{metric:tangent} and comparison. For $\MAzero$ take representatives on a small ball and apply Lemma~\ref{metric:env}. Comparison in \eqref{metric:Qs}, followed by \eqref{metric:tangent} and \eqref{metric:massQ} at $0$, gives
\begin{align*}
 ns \MAzero(v-\varphi,\psi^{[n-1]})+n\MAzero(v-\psi,\psi^{[n-1]})
 &\leq n\MAzero(h_s-\psi,\psi^{[n-1]})\\
 &\leq e_n(h_s)-e_n(\psi)\\
 &\leq \big((1+s)^n-1\big)x+y .
\end{align*}
For $\widehat M$ apply this inequality to $\max(v,ag),\max(\varphi,ag),\max(\psi,ag)$, and let $a$ tend to infinity. The sharpness assertion is proved in Proposition~\ref{metric:optimal}.
\end{proof}

We have $\Phi_n(0,y)=0$ and $\Phi_n(x,0)=x$.
For $x,y>0$, differentiating with respect to $s$ and putting $s=(1-a)/a$ at the minimum, we obtain
\begin{equation}\label{metric:optq}
 \Phi_n(x,y)=xa^{1-n},\qquad
 \frac{y}{x}=\frac{n-1-na+a^n}{a^n},\quad 0<a<1.
\end{equation}
The function $a\mapsto(n-1-na+a^n)/a^n$ is strictly decreasing from $+\infty$ to $0$ on $(0,1)$. Hence $a$ is uniquely determined.

\begin{lemma}\label{metric:reduction}
Let $0<\alpha\leq1$. To prove the triangle inequality for $D_L^\alpha$, it suffices to prove that
\begin{equation}\label{metric:ordered}
 D_L(\varphi,\psi)^\alpha\leq x^\alpha+y^\alpha
\end{equation}
for $v\leq\varphi,\psi$, where $x=E_n(v)-E_n(\varphi)$ and $y=E_n(v)-E_n(\psi)$.
\end{lemma}
\begin{proof}
Given $u,v,w$, put $\varphi=\max(u,v)$ and $\psi=\max(v,w)$. By comparison,
\[
 D_L(u,w)\leq E_n(u)-E_n(\varphi)+E_n(w)-E_n(\psi)+D_L(\varphi,\psi).
\]
Thus \eqref{metric:ordered} gives
\[
 D_L(u,w)-D_L(u,v)-D_L(v,w)
 \leq (x^\alpha+y^\alpha)^{1/\alpha}-x-y.
\]
The right-hand side is nondecreasing in each variable, as is seen by differentiation in the positive quadrant and continuity at the boundary. Since $x\leq D_L(u,v)$ and $y\leq D_L(v,w)$, the assertion follows.
\end{proof}

\begin{theorem}\label{metric:triangle}
For either choice of $L$, $d_L=D_L^{1/n}$ is a metric on $X_L$. Moreover,
\begin{equation}\label{metric:strict}
 d_L(u,w)<d_L(u,v)+d_L(v,w)
\end{equation}
whenever both terms on the right are positive.
\end{theorem}
\begin{proof}
We prove \eqref{metric:ordered} for $\alpha=1/n$. Interchanging $\varphi,\psi$ if necessary, suppose $0\leq x\leq y$. We write
\[
 h=\max(\varphi,\psi),\quad \xi=v-\varphi,\quad \eta=v-\psi,\quad \delta=E_n(\psi)-E_n(h).
\]
We regard $\xi,\eta,\psi-h$ as formal differences of psh germs. Then $D_L(\varphi,\psi)=y-x+2\delta$. Since $v+h\leq \varphi+\psi$, for $w_1,\ldots,w_{n-1}\in\mathcal E_{\rm loc}$ we have
\begin{equation}\label{metric:ord}
             0\leq L(\psi-h,w_1,\ldots,w_{n-1})\leq L(\xi,w_1,\ldots,w_{n-1}).
\end{equation}
For $0\leq i<n$ put
\[
 r_i=L(\psi-h,\psi^{[i]},h^{[n-1-i]})
    =L(\psi-h,\psi^{[i]},\varphi^{[n-1-i]}),
\]
where the equality follows from \eqref{metric:max}. The differences $r_{i+1}-r_i$ are nonnegative by the positive semidefiniteness of the mixed form with $n-2$ factors fixed. By \eqref{metric:ord} and \eqref{metric:tangent},
\[
 r_0\leq L(\xi,\varphi^{[n-1]})\leq x/n.
\]
Consequently,
\begin{equation}\label{metric:sequences}
 \begin{gathered}
 \delta=\sum_{i=0}^{n-1}r_i,\qquad 0\leq r_0\leq\cdots\leq r_{n-1},\\
 r_0\leq x/n,\qquad r_{n-1}\leq L(\xi,\psi^{[n-1]}).
 \end{gathered}
\end{equation}
If $x=0$, Proposition~\ref{metric:mixed} gives $r_{n-1}=0$, hence $\delta=0$. We may thus assume that $x>0$.

\smallskip\noindent
\emph{Dimension two.} By \eqref{metric:ord} and the Cauchy--Schwarz inequality,
\[
 \delta\leq L(\xi,\varphi)+L(\xi,\psi)=x-L(\xi,\eta)\leq x+\sqrt{xy}.
\]
Indeed, $L(\xi,\xi)\leq L(\xi,v)\leq x$ and similarly $L(\eta,\eta)\leq y$. Equality in the last bound would give a null vector $\xi/\sqrt{x}+\eta/\sqrt{y}$. But $2L(\xi,v)=x+L(\xi,\xi)\geq x$ and $2L(\eta,v)\geq y$. Thus its pairing with $v$ is positive, a contradiction. This proves the strict ordered inequality.

\smallskip\noindent
\emph{Dimensions at least three.} By homogeneity we may take $y=1$ and $x=t^n$ with $0<t\leq1$. We must prove
\begin{equation}\label{metric:goal}
 \delta<\tfrac12\big((1+t)^n-1+t^n\big).
\end{equation}
We use $s=1/(2t)$ in \eqref{metric:mainest}. We obtain
\begin{equation}\label{metric:last}
 L(\xi,\psi^{[n-1]})\leq\frac{2t}{n}\big(1+(t+1/2)^n-t^n\big).
\end{equation}

For $n=3$, \eqref{metric:last} gives $r_2\leq3t/4+t^2/2+t^3$. Since $v=\varphi+\xi$, multilinearity gives
\[
 x=3L(\xi,\varphi,\varphi)+2L(\xi,\xi,\varphi)+L(\xi,\xi,v).
\]
All three terms are nonnegative by comparison and positive semidefiniteness. Hence
\[
 L(\xi,\xi,\varphi)\leq x/2,\qquad L(\xi,v+\varphi,\varphi)\leq 2x/3.
\]
By \eqref{metric:ord} and Cauchy--Schwarz,
\begin{align*}
 r_0+r_1&\leq L(\xi,v+\varphi,\varphi)-L(\xi,\eta,\varphi)\\
 &\leq \tfrac23 x+\sqrt{L(\xi,\xi,\varphi)L(\eta,\eta,\varphi)}.
\end{align*}
Moreover,
\begin{align*}
 L(\eta,\eta,\varphi)&\leq L(\eta,v,\varphi)=L(\eta,v,v)-L(\eta,v,\xi)\\
 &\leq 1+\sqrt{L(\xi,\xi,v)L(\eta,\eta,v)}
 \leq 1+\sqrt x\leq 2 .
\end{align*}
Indeed, $L(\xi,\xi,v)\leq L(\xi,v,v)\leq x$ and the same argument gives $L(\eta,\eta,v)\leq1$. Consequently
\[
 \delta\leq \tfrac34t+\tfrac12t^2+t^{3/2}+\tfrac53t^3
 \leq \tfrac32t+\tfrac32t^2+t^3-\tfrac{t}{12},
\]
where we used $t^{3/2}\leq(t+t^2)/2$ and $t^3\leq t^2$. This proves \eqref{metric:goal} for $n=3$.

For $n\geq4$, by \eqref{metric:sequences} and \eqref{metric:last},
\[
 \delta\leq \frac{t^n}{n}+
 \frac{2(n-1)t}{n}\bigl(1+(t+1/2)^n-t^n\bigr).
\]
We compare this upper bound with the right-hand side of \eqref{metric:goal}. The coefficient of $t$ in the bound is $2(n-1)(1+2^{-n})/n<n/2$. For $2\leq j<n$ the ratio of the coefficients of $t^j$ in the two expressions is
\[
 \frac{2(n-1)j}{n(n-j+1)}\,2^{j-n}.
\]
These ratios increase with $j$, and the ratio in degree $n$ is $n-1+1/n>1$. Thus the polynomial obtained by subtracting the upper bound from the right-hand side of \eqref{metric:goal} has exactly one change of sign in its nonzero coefficients. At $t=1$ its value is
\[
 2^{n-1}-\frac{1+2(n-1)(3/2)^n}{n}>0.
\]
Indeed, this difference is $5/32$ for $n=4$, and $2(3/2)^n<2^{n-1}$ for $n\geq5$. Since the leading coefficient is negative, Descartes' rule of signs shows that the only positive root is greater than $1$. 

Lemma~\ref{metric:reduction} gives the triangle inequality, with strict inequality if $xy>0$. If $xy=0$ and both distances on the right of \eqref{metric:strict} are positive, the same proof gives
\[
 D_L(u,w)\leq D_L(u,v)+D_L(v,w)<\bigl(d_L(u,v)+d_L(v,w)\bigr)^n.
\]
By Proposition~\ref{prop:one-slot-equality}, the distance vanishes precisely on equivalent pairs. Hence $d_L$ induces a metric on $X_L$.
\end{proof}

\subsubsection{Optimality on monomial ideals}

For closed convex upper polyhedra $P,Q$ with bounded complements in $\mathbb R_+^n$, we have $\max(\varphi_P,\varphi_Q)=\varphi_{\conv(P\cup Q)}$. Thus by \cite[Theorem~4.1]{KR21} and the logarithmic lower bound,
\[
 d_L(\varphi_P,\varphi_Q)^n=n!\bigl(\covol(P)+\covol(Q)-2\covol(\conv(P\cup Q))\bigr).
\]

For the distance $d_1$ between saturated monomial filtrations, given up to normalization by the volume of the symmetric difference of the corresponding convex sets, see \cite[Theorem~1.2]{Qi26}.

For the next two propositions we use the diagonal singularities of Proposition~\ref{prop:diagonal}. Let $0<a<1$, $\varepsilon>0$ and put
\[
 \begin{aligned}
 \varphi&=\max_{1\leq i\leq n}\log|z_i|,\qquad
 h=\max\{\log|z_1|,\ldots,\log|z_{n-1}|,(1+\varepsilon)\log|z_n|\},\\
 v&=(1-a)\varphi+ah,\qquad \psi=\lambda h,\quad \lambda>0.
 \end{aligned}
\]
Since $(1+\varepsilon)\varphi\leq h\leq\varphi\leq0$, we have $v\leq\varphi$ and $v\leq\frac{1+a\varepsilon}{1+\varepsilon}h$. Hence $v\leq\psi$ when $\lambda\leq(1+a\varepsilon)/(1+\varepsilon)$. As $\varphi=g+O(1)$, the calculation in Proposition~\ref{prop:mixed-comparison-rigidity} gives
\[
 \begin{aligned}
 E_n(\varphi)&=1,\qquad E_n(v)=1+\varepsilon a^n,\qquad
 E_n(\psi)=(1+\varepsilon)\lambda^n,\\
 L(v-\varphi,\psi^{[n-1]})&=a\lambda^{n-1}\bigl(e_n(h)-e_{n-1}(h)\bigr)
 =\varepsilon a\lambda^{n-1}.
 \end{aligned}
\]

\begin{proposition}\label{metric:obstr}
Let $\alpha>0$. If $D_L^\alpha$ satisfies the triangle inequality on $\m$-primary monomial ideals in dimension $n$, then $\alpha\leq1/n$.
\end{proposition}
\begin{proof}
Take $\varepsilon=1$, $\lambda=(1+a)/2$ and $a=p/q$ with integers $0<p<q$. Then $v\leq\varphi,\psi$. For $I=(z_1,\ldots,z_{n-1},z_n^2)$ the weights $2q\varphi$, $2qv$ and $2q\psi$ correspond, up to bounded terms, to the monomial ideals
\[
 \m^{2q},\qquad \m^{2(q-p)}I^{2p},\qquad I^{q+p},
\]
respectively. By homogeneity we may use the triangle inequality for $\varphi,v,\psi$.

Since
\[
 \max(\varphi,\psi)=\max\{\lambda\log|z_1|,\ldots,\lambda\log|z_{n-1}|,\log|z_n|\},
\]
Proposition~\ref{prop:diagonal} gives $E_n(\max(\varphi,\psi))=\lambda^{n-1}$. Consequently,
\[
 \begin{aligned}
 D_L(\varphi,v)&=a^n,\\
 D_L(\varphi,\psi)-D_L(v,\psi)&=2a\lambda^{n-1}-a^n.
 \end{aligned}
\]
As $a\to0^+$ through rational values, both $D_L(\varphi,\psi)$ and $D_L(v,\psi)$ tend to $1-2^{1-n}>0$. By the mean value theorem and the triangle inequality, for some $c>0$ and all sufficiently small rational $a>0$,
\[
 ca\leq D_L(\varphi,\psi)^\alpha-D_L(v,\psi)^\alpha
 \leq D_L(\varphi,v)^\alpha=a^{n\alpha}.
\]
Hence $n\alpha\leq1$.
\end{proof}

\begin{proposition}\label{metric:optimal}
For every $x,y\geq0$, we have
\[
\sup L(v-\varphi,\psi^{[n-1]})=\Phi_n(x,y),
\]
where the supremum is taken over $v\leq\varphi,\psi$ with $E_n(v)-E_n(\varphi)=x$ and $E_n(v)-E_n(\psi)=y$. The supremum is unchanged if we restrict to toric weights.
\end{proposition}
\begin{proof}
The upper bound follows from Proposition~\ref{metric:mixed}. If $x=0$, take $v=\varphi=y^{1/n}g$ and $\psi=0$. If $y=0$, take $v=\psi=x^{1/n}g$ and $\varphi=0$. In both cases equality holds.

Let $x,y>0$ and choose $a$ by \eqref{metric:optq}. For $\varepsilon>0$ sufficiently small take
\[
 \lambda=\left(1-\frac{n(1-a)\varepsilon}{1+\varepsilon}\right)^{1/n}.
\]
By Bernoulli's inequality,
\[
 0<\lambda\leq 1-\frac{(1-a)\varepsilon}{1+\varepsilon}
 =\frac{1+a\varepsilon}{1+\varepsilon}.
\]
Thus the above toric weights satisfy $v\leq\varphi,\psi$ and
\[
 \begin{aligned}
 E_n(v)-E_n(\varphi)&=\varepsilon a^n,\\
 E_n(v)-E_n(\psi)&=\varepsilon(n-1-na+a^n)
 =\varepsilon a^n\,\frac{y}{x}.
 \end{aligned}
\]
Multiplying $v,\varphi,\psi$ by $(x/(\varepsilon a^n))^{1/n}$, we obtain the prescribed differences $x,y$. For the rescaled weights,
\[
 L(v-\varphi,\psi^{[n-1]})=xa^{1-n}\lambda^{n-1}
 \longrightarrow xa^{1-n}=\Phi_n(x,y)\qquad(\varepsilon\to0^+).
\]
This proves the assertion.
\end{proof}

\subsubsection{Completeness and stability}

\phantomsection\label{notation:atomic}%
Let $\Omega$ be a bounded hyperconvex domain containing $0$.

By Theorem~\ref{thm:atomic-representative}, every class for $\sim$ has a unique representative $h\in\mathcal F(\Omega)$ with $\mu(h)=e_n(h)\delta_0$.

\newpage
\begin{lemma}\label{metric:correction}
Let $h_1,h_2\in\mathcal F(\Omega)$ satisfy $\mu(h_i)=e_n(h_i)\delta_0$ for $i=1,2$. Then there exist $w_1,w_2\in\mathcal F(\Omega)$ such that
\begin{equation}\label{metric:two}
 h_2+w_1\leq h_1,\qquad h_1+w_2\leq h_2,\qquad
 \sum_{i=1}^2\int_\Omega\mu(w_i)\leq D_{\MAzero}(h_1,h_2).
\end{equation}
In particular $w=w_1+w_2$ satisfies $h_2+w\leq h_1$ and $h_1+w\leq h_2$, and $\int_\Omega\mu(w)\leq2^{n-1}D_{\MAzero}(h_1,h_2)$.
\end{lemma}
\begin{proof}
By Lemma~\ref{metric:env} with $t=1$, $v=h_i$ and $\varphi=\max(h_1,h_2)$, there exist $w_i\in\mathcal E(\Omega)$ such that
\[
h_i\leq w_i\leq0,\qquad w_i+\varphi\leq h_i,\qquad i=1,2.
\]
Since $h_i\in\mathcal F(\Omega)$, we have $w_i\in\mathcal F(\Omega)$. In particular, $h_2+w_1\leq h_1$ and $h_1+w_2\leq h_2$. The measure $\mu_{\rm s}(\varphi)$ dominates $e_n(\varphi)\delta_0$, so \eqref{metric:env2} gives $\mu(w_i)\leq(e_n(h_i)-e_n(\varphi))\delta_0$. Summing proves \eqref{metric:two}. For $w=w_1+w_2$, \cite[Corollary~5.6]{Ce04} and convexity give
\[
 \int_\Omega\mu(w)
 \leq\left(\sum_{i=1}^2\left(\int_\Omega\mu(w_i)\right)^{1/n}\right)^n
 \leq 2^{n-1}\sum_{i=1}^2\int_\Omega\mu(w_i).
\]
\end{proof}

Let $\operatorname{Cap}_\Omega$ denote the relative Monge-Amp\`ere capacity, given on a Borel set $A\subset\Omega$ by the supremum of $\int_A(dd^c\varphi)^n$ over $\varphi\in\PSH(\Omega)$ with $-1\leq\varphi\leq0$. For $w\in\mathcal F(\Omega)$ and $t>0$ we shall use the estimates
\begin{equation}\label{metric:capacity}
 t^n\operatorname{Cap}_\Omega\{w<-t\}\leq\int_\Omega\mu(w),\qquad
 \int_\Omega|w|^n\,dV_{2n}\leq C_\Omega\int_\Omega\mu(w).
\end{equation}
For the first estimate take $\varphi\in\PSH(\Omega)$ with $-1\leq\varphi\leq0$. For bounded decreasing $\mathcal E_0$ approximants $w^{(\ell)}$ use comparison on $\{w^{(\ell)}<t\varphi\}$ to bound $t^n\int_{\{w^{(\ell)}<-t\}}(dd^c\varphi)^n$ by $\int_\Omega\mu(w^{(\ell)})$. Pass to the limit using total mass convergence \cite[Corollary~3.4]{ACCP09} and take the supremum. The second estimate follows from \cite[Lemma~3.5]{ACCP09} with a suitable positive multiple of a strictly plurisubharmonic quadratic test function.

\begin{theorem}\label{metric:complete}
For $L=\MAzero$ or $\widehat M$, the metric $d_L$ is complete. The natural map $X_{\MAzero}\to X_{\widehat M}$ is $1$-Lipschitz. The map $[u]_{\widehat M}\mapsto [v]_{\MAzero}$, where $v$ is a representative with $R(v)=0$ and $v\sim_{\widehat M}u$, is an isometry onto the closed subset $R=0$ of $X_{\MAzero}$.
\end{theorem}
\begin{proof}
For a Cauchy sequence in $X_{\MAzero}$ take the representatives $h_i\in\mathcal F(\Omega)$ given by Theorem~\ref{thm:atomic-representative}. We pass to a subsequence with $\sum_i d_{\MAzero}(h_i,h_{i+1})<\infty$. We use the sums $w_i$ of the two corrections for consecutive terms in Lemma~\ref{metric:correction} and put $\varphi_i=\sum_{j\geq i}w_j$. For each $m\geq i$, the $n$th root of the total Monge-Amp\`ere mass of $\sum_{j=i}^m w_j$ is bounded by $2^{1-1/n}\sum_{j\geq i}d_{\MAzero}(h_j,h_{j+1})$. The second estimate in \eqref{metric:capacity} bounds the $L^n$ norms by a constant times this sum. By the stability of $\mathcal F$ under decreasing limits with uniformly bounded total masses, we have $\varphi_i\in\mathcal F$ and $e_n(\varphi_i)\to0$.

The sequence $h_i+\varphi_i$ increases to a function with upper semicontinuous regularization $h\in\mathcal F$ since it is bounded below by $h_1+\varphi_1$. Iterating the two inequalities gives
\[
                       h_i+\varphi_i\leq h,\qquad h+\varphi_i\leq h_i .
\]
For the second inequality, if $j>i$, then $(h_j+\varphi_j)+\varphi_i\leq h_j+\sum_{\ell=i}^{j-1}w_\ell\leq h_i$. Letting $j\to\infty$ gives the assertion almost everywhere, hence everywhere since both sides are psh.
\newpage
Since $\max(h_i,h)+\varphi_i\leq h_i,h$, comparison and \eqref{eq:minkowski} give
\[
 \begin{aligned}
 0\leq\tfrac12 D_{\MAzero}(h_i,h)
 &\leq e_n(\max(h_i,h)+\varphi_i)-e_n(\max(h_i,h))\\
 &\leq\bigl(e_n(h)^{1/n}+e_n(\varphi_i)^{1/n}\bigr)^n-e_n(h)
 \longrightarrow0.
 \end{aligned}
\]
In the last inequality we used $e_n(\max(h_i,h))\leq e_n(h)$ and the binomial formula. By the triangle inequality the original sequence converges to the class of $h$.

By comparison for $R$ in Theorem~\ref{thm:mixed-endpoint-defect},
\[
 D_{\MAzero}(u,v)-D_{\widehat M}(u,v)=R(u)+R(v)-2R(\max(u,v))\geq0.
\]
Hence the map $[u]_{\MAzero}\mapsto[u]_{\widehat M}$ is well-defined and $1$-Lipschitz. Since
\[
 e_n(u)^{1/n}=d_{\MAzero}(u,0),\qquad
 \widehat e_n(u)^{1/n}=d_{\widehat M}(u,0),
\]
both $e_n$ and $\widehat e_n$ are continuous on $X_{\MAzero}$. Thus $\{R=0\}$ is closed.

If $R(u)=R(v)=0$, then $R(\max(u,v))=0$ by comparison. Hence
\[
 d_{\MAzero}(u,v)=d_{\widehat M}(u,v).
\]
By Theorems~\ref{thm:mixed-endpoint-defect} and~\ref{thm:endpoint-decomposition}, every $u\in\mathcal E_{\rm loc}$ admits $v\sim_{\widehat M}u$ with $R(v)=0$. Thus the natural map restricted to $\{R=0\}$ is an isometry onto $X_{\widehat M}$. Since $\{R=0\}$ is closed, $X_{\widehat M}$ is complete.
\end{proof}

The completion of the classes of germs with a logarithmic lower bound is $\{R=0\}$ for $d_{\MAzero}$ and $X_{\widehat M}$ for $d_{\widehat M}$. Indeed, if $R(u)=0$, then
\[
 D_{\MAzero}(u,\max(u,ag))=e_n(u)-e_n(\max(u,ag))\longrightarrow0\qquad(a\to\infty)
\]
by Corollary~\ref{mass:trace}. The same completions are obtained for logarithmically bounded germs. If $e_1(u)>0$, then $\max(u,ag)$ is logarithmically bounded for $a>e_1(u)$. If $e_1(u)=0$, then $e_n(\max(u,ag))=0$ by comparison, and $d_L(\varepsilon g,0)=\varepsilon\to0$ as $\varepsilon\to0^+$.

\begin{corollary}\label{metric:mixed-tests}
Let $u,v,h_1,\ldots,h_{n-1}\in\mathcal E_{\rm loc}$ be negative germs. Then
\[
 |L(u,h_1,\ldots,h_{n-1})-L(v,h_1,\ldots,h_{n-1})|\leq d_L(u,v)\prod_{i=1}^{n-1}E_n(h_i)^{1/n}.
\]
If $d_L(u^{(\ell)},u)\to0$, then
\[
 \lim_{\ell\to+\infty}\sup_{\varepsilon\leq t\leq n}|E_t(u^{(\ell)})-E_t(u)|=0
\]
for every $0<\varepsilon<n$. If $e_1(u)>0$, the convergence is uniform on $[0,n]$. Moreover, for $0\leq j<n$, $\sigma_j^{u^{(\ell)}}$ converges weakly to $\sigma_j^u$ and
\[
 \lim_{\ell\to+\infty}\int_{[0,+\infty)}r\,d\sigma_j^{u^{(\ell)}}(r)
 =\int_{[0,+\infty)}r\,d\sigma_j^u(r).
\]
Here we put $\sigma_0^w=\delta_0$ and $\sigma_j^w=0$ for $1\leq j<n$ whenever $e_1(w)=0$.
\end{corollary}
\begin{proof}
Put $h=\max(u,v)$. By comparison, both differences obtained by replacing $u$ or $v$ by $h$ in the first argument of $L$ are nonnegative. Applying Proposition~\ref{prop:mixed-comparison-rigidity} to the pairs $(u,h)$ and $(v,h)$, we get
\[
 \begin{aligned}
 \big|L(u-v,h_1,\ldots,h_{n-1})\big|
 &\leq \max\{D_L(u,h),D_L(v,h)\}^{1/n}
           \prod_{i=1}^{n-1}E_n(h_i)^{1/n}\\
 &\leq d_L(u,v)\prod_{i=1}^{n-1}E_n(h_i)^{1/n}.
 \end{aligned}
\]

\newpage
Applying the estimate in the proof of Corollary~\ref{cor:strong-real} to the same two pairs, we obtain, for $0<t\leq n$,
\[
 \big|E_t(u)^{1/t}-E_t(v)^{1/t}\big|
 \leq\max\{D_L(u,h),D_L(v,h)\}^{1/n}
 \leq d_L(u,v).
\]
Suppose that $d_L(u^{(\ell)},u)\to0$. By Theorem~\ref{mass:convex}, the roots $E_t(u^{(\ell)})^{1/t}$ are bounded above by $E_n(u^{(\ell)})^{1/n}$. As $E_n(u^{(\ell)})^{1/n}\to E_n(u)^{1/n}$, the roots lie in $[0,C]$ for some $C>0$. Uniform continuity of $(x,t)\mapsto x^t$ on $[0,C]\times[\varepsilon,n]$ gives the first convergence assertion.

If $e_1(u)>0$, then $e_1(u^{(\ell)})\to e_1(u)$, so the roots are bounded away from zero for all large $\ell$. As in Corollary~\ref{cor:strong-real}, the mean value theorem gives
\[
 \sup_{0\leq t\leq n}|E_t(u^{(\ell)})-E_t(u)|\leq C' d_L(u^{(\ell)},u)
\]
for all sufficiently large $\ell$, with $C'$ independent of $\ell$.

\vspace{9.3526pt}
By Proposition~\ref{prop:row-compat} and the conventions above,
\[
 \sigma_j^{u^{(\ell)}}([0,+\infty))=\widehat e_j(u^{(\ell)}),\qquad
 \int_{[0,+\infty)}r\,d\sigma_j^{u^{(\ell)}}(r)=\widehat e_{j+1}(u^{(\ell)}).
\]
By Theorem~\ref{metric:complete}, $d_{\widehat M}(u^{(\ell)},u)\leq d_L(u^{(\ell)},u)$. Applying the preceding estimate for the roots with $L=\widehat M$ gives
\[
 \lim_{\ell\to+\infty}\widehat e_t(u^{(\ell)})=\widehat e_t(u),
 \qquad 0<t\leq n.
\]
Thus both the masses and the first moments converge, including the first moment for $j=n-1$.

If $e_1(u)=0$, then
\[
 \sigma_0^{u^{(\ell)}}=\delta_{e_1(u^{(\ell)})}\longrightarrow\delta_0,\qquad
 \sigma_j^{u^{(\ell)}}([0,+\infty))\longrightarrow0\quad(1\leq j<n).
\]
Suppose now that $e_1(u)>0$. The boundedness of the masses and the first moments gives tightness. Since $e_1(u^{(\ell)})\to e_1(u)$, every subsequential weak limit $\sigma$ is supported on $[e_1(u),+\infty)$. For $0<\theta<1$ and $s>0$,
\[
 \int_{[s,+\infty)}r^\theta\,d\sigma_j^{u^{(\ell)}}(r)
 \leq s^{\theta-1}\widehat e_{j+1}(u^{(\ell)}).
\]
The right-hand side tends to zero uniformly in $\ell$ as $s\to+\infty$. Passing to the limit along the subsequence, we get
\[
 \int_{[e_1(u),+\infty)} r^\theta\,d\sigma(r)=\widehat e_{j+\theta}(u),
 \qquad 0<\theta<1.
\]
By lower semicontinuity, $\sigma$ has finite first moment. Letting $\theta$ tend to $0$ and to $1$ and using dominated convergence for $\sigma$ and $\sigma_j^u$, we get the same identities at the endpoints. By uniqueness in Proposition~\ref{prop:row-compat}, $\sigma=\sigma_j^u$. Hence $\sigma_j^{u^{(\ell)}}$ converges weakly to $\sigma_j^u$.
\end{proof}

\section{Weighted thresholds and mixed masses}\label{sec:weighted}

\subsection{An integral lower bound}\label{sec:weighted-thresholds}

Let $u\not\equiv-\infty$ be a psh germ at $0\in\mathbb C^n$, $n\geq2$. We use the \hyperref[notation:lct]{weighted thresholds} $c_t(u)$, $t>-n$, and the integral $I_n(u)$ of Section~\ref{sec:intro-thresholds}.

\begin{theorem}\label{thm:weighted-threshold-main}
For every such $u$,
\begin{equation}\label{eq:weighted-integral-bound}
 \widehat e_n(u)\geq I_n(u)
 =(n-1)^n\int_{-1}^{\infty}\frac{dt}{c_t(u)^n}
 \geq\frac{n^n}{c_0(u)^n}.
\end{equation}
The constant $(n-1)^n$ is optimal. If $u\in\mathcal E_{\rm loc}$, then
\[
 e_n(u)-R(u)=\lim_{s\uparrow n}e_s(u)\geq I_n(u).
\]
If $e_1(u)>0$ and $\widehat e_n(u)<\infty$, then $\widehat e_n(u)=\int_{[e_1(u),\infty)}r\,d\sigma_{n-1}^u(r)$.
\end{theorem}

\subsubsection{An estimate on the slices}

Let $u$ be a psh germ with two-sided logarithmic bounds. We use the $L^2$ extension theorem \cite{OT87} and the partial energy formula \cite[Theorem~3.1]{ACKPZ09}, as in \cite[Section~3]{Ph18}.

\emph{Restriction to a hyperplane.} Let $h$ be a nonzero linear form, $H=\ker h$ and $v$ a psh germ such that $v|_H\not\equiv-\infty$. Then
\begin{equation}\label{eq:weighted-hyperplane-restriction}
 0<c<c_0(v|_H),\quad\alpha>-1
 \quad\Longrightarrow\quad |h|^{2\alpha}e^{-2cv}\in L^1_{\rm loc}(0).
\end{equation}
Indeed, we may assume that $h=z_n$. Let $N$ be a positive integer such that $-1+1/N\leq\alpha$. By applying \cite[Proposition~2.2]{DK01} to the restriction of $v(z',w^N)$ to $\{w=0\}$, we obtain the integrability of $e^{-2cv(z',w^N)}$ near $0$. Changing variables $z_n=w^N$, we get
\[
 |z_n|^{2(-1+1/N)}e^{-2cv}\in L^1_{\rm loc}(0),
\]
which proves \eqref{eq:weighted-hyperplane-restriction}.

Put $k=n-1$ and write $z=(z',w)\in\C^k\times\C$. After a unitary change of coordinates, we may assume that for every rational $s>0$,
\[
 c_{s-1}(u)=\sup\{c>0:|w|^{2(s-1)}e^{-2cu}\in L^1_{\rm loc}(0)\}.
\]
Indeed, for $c<c_{s-1}(u)$, the integrability for almost every choice of $w$ follows by integration over the unitary group, since
\[
 \int_{\|\xi\|=1}|\xi_n|^{2(s-1)}\,dS(\xi)<\infty.
\]
Let $c>c_{s-1}(u)$. If $s\leq1$, then $|w|^{2(s-1)}e^{-2cu}$ is not integrable near $0$. If $s>1$ and this integrability holds for $n$ linearly independent forms, then $\|z\|^{2(s-1)}e^{-2cu}$ is integrable near $0$, a contradiction. Thus the exceptional forms are contained in a proper linear subspace. It suffices to consider rational $s,c>0$.

\begin{lemma}\label{lem:analytic-slice-lower}
Let $u$ have two-sided logarithmic bounds and choose coordinates as above. Let $s>0$ be rational and $c>c_{s-1}(u)$. For any sufficiently small polydisc $D'\times D$ centered at $0$, there exists $C>0$ such that
\begin{equation}\label{eq:slice-lower}
 \int_{D'}e^{-2cu(z',w)}\,dV_{2k}(z')\geq C|w|^{-2s}
\end{equation}
for all sufficiently small $w\ne0$.
\end{lemma}
\begin{proof}
Let $N$ be a positive integer such that $Ns\in\mathbb N$ and put $v(z',\zeta)=u(z',\zeta^N)$. Let $m$ be the smallest nonnegative integer such that $|\zeta|^{2m}e^{-2cv}$ is integrable near $0$. The logarithmic lower bound for $u$ gives $m<\infty$. Since $c>c_{s-1}(u)$, the choice of $w$ and the change of variables $w=\zeta^N$ show that $|\zeta|^{2(Ns-1)}e^{-2cv}$ is not integrable near $0$. Thus $m\geq Ns$.

For $\eta\ne0$ sufficiently small, by \cite{OT87}, extending the constant function $1$ from $\{\zeta=\eta\}$, we obtain a holomorphic function $f_\eta$ on a fixed smaller polydisc $D_0$ such that
\[
 f_\eta(z',\eta)=1,\qquad
 \int_{D_0}|f_\eta|^2e^{-2cv}\,dV_{2n}
 \leq C\int_{D'}e^{-2cu(z',\eta^N)}\,dV_{2k}.
\]
Put $f_\eta=1+(\zeta-\eta)h_\eta$. Since we may assume that $v\leq0$, the mean value inequality and Cauchy's estimate give, on a fixed smaller polydisc,
\[
 \sup|h_\eta|\leq C'
 \left(\int_{D'}e^{-2cu(z',\eta^N)}\,dV_{2k}\right)^{1/2}.
\]

The ideal $\mathcal J(cv)_0$ contains a power of the maximal ideal. In the finite dimensional space $\mathcal O/\mathcal J(cv)_0$ we have $[f_\eta]=[\zeta^m]=0$ and $[\zeta^{m-1}]\ne0$. Multiplying $(\eta-\zeta)h_\eta=1-f_\eta$ by $\sum_{j=0}^{m-1}\eta^{m-1-j}\zeta^j$, we get
\[
 \eta^m[h_\eta]=\sum_{j=0}^{m-1}\eta^{m-1-j}[\zeta^j]
       \longrightarrow[\zeta^{m-1}]\ne0 .
\]
Since $[h_\eta]$ is determined by finitely many Taylor coefficients, Cauchy's estimate gives $\|[h_\eta]\|\leq C\sup|h_\eta|$ on the smaller polydisc. Hence
\[
 \int_{D'}e^{-2cu(z',\eta^N)}\,dV_{2k}(z')\geq C|\eta|^{-2m}
 \geq C|\eta^N|^{-2s}.
\]
Taking $w=\eta^N$ proves \eqref{eq:slice-lower}.
\end{proof}

\subsubsection{Partial energy and the weighted thresholds}

Let $v\in\mathcal E_0(\mathbb D^k)\cap C(\overline{\mathbb D}^k)$. For $y\geq0$, put
\[
 \varphi_y=P(v+y,0),
 \qquad M_v(y)=\int_{\mathbb D^k}(dd^c\varphi_y)^k.
\]
Since $v\leq\varphi_y\leq0$, we have $\varphi_y\in\mathcal E_0$ and $M_v$ is nonincreasing by comparison. We have
\begin{equation}\label{eq:fiber-energy}
 \int_{\mathbb D^k}(-v)(dd^cv)^k
 \geq(k+1)\int_0^\infty M_v(y)\,dy.
\end{equation}
Indeed, if $\varphi_y\not\equiv0$, then $\varphi_y<0$. On sufficiently small balls in $\{\varphi_y<v+y\}$, local maximal replacement stays below both obstacles. Hence $\varphi_y$ is maximal on $\{\varphi_y<v+y\}$. Thus $(dd^c\varphi_y)^k$ is carried by $\{\varphi_y=v+y\}$, also when $\varphi_y\equiv0$.

For $0\leq x<y$, put $h=\varphi_y-\varphi_x$. Since $0\leq h\leq y-x$ and $\varphi_x\leq v+x$, we have $h=y-x$ on $\{\varphi_y=v+y\}$. By integration by parts,
\begin{align*}
 &\int_{\mathbb D^k}(-\varphi_x)(dd^c\varphi_x)^k
 -\int_{\mathbb D^k}(-\varphi_y)(dd^c\varphi_y)^k\\
 &=\sum_{j=0}^k\int_{\mathbb D^k}h(dd^c\varphi_x)^j\wedge(dd^c\varphi_y)^{k-j}\\
 &\geq(k+1)\int_{\mathbb D^k}h(dd^c\varphi_y)^k
 =(k+1)(y-x)M_v(y).
\end{align*}
The inequality follows from
\begin{align*}
 &\int_{\mathbb D^k}h(dd^c\varphi_x)^{j+1}\wedge(dd^c\varphi_y)^{k-j-1}
 -\int_{\mathbb D^k}h(dd^c\varphi_x)^j\wedge(dd^c\varphi_y)^{k-j}\\
 &=\int_{\mathbb D^k}dh\wedge d^ch\wedge(dd^c\varphi_x)^j
 \wedge(dd^c\varphi_y)^{k-j-1}\geq0
\end{align*}
for $0\leq j<k$. Since $\varphi_0=v$, summing over a partition of $[0,a]$ and letting the mesh tend to zero, we obtain
\[
 \int_{\mathbb D^k}(-v)(dd^cv)^k\geq(k+1)\int_0^a M_v(y)\,dy.
\]
Letting $a\to+\infty$ proves \eqref{eq:fiber-energy}.

\newpage
\begin{proof}[Proof of Theorem~\ref{thm:weighted-threshold-main}]
Suppose first that $u$ is continuous outside $0$ and has two-sided logarithmic bounds. Choose coordinates as in Lemma~\ref{lem:analytic-slice-lower}. After a dilation, we may assume that $u$ is defined on a neighborhood of $\overline{\mathbb D}^n$. Put
\[
 \psi=\max(u-C,\lambda\varphi_\Delta),\qquad \varphi_\Delta=\log\|z\|_\infty,
\]
where $\lambda$ is larger than the constant in the logarithmic lower bound and $C$ is sufficiently large. Then $\psi=u-C$ near $0$, $\psi=\lambda\varphi_\Delta$ near the boundary and $\psi\in\mathcal F(\mathbb D^n)$.

For $0<|w|<1$ put $v_w=\psi(\cdot,w)$ and $\rho=-\log|w|$.
Since $v_w$ is continuous, has zero boundary values and is bounded below by $\lambda\max(\log\|z'\|_\infty,\log|w|)$, we have $v_w\in\mathcal E_0(\mathbb D^k)$. By \cite[Theorem~3.1]{ACKPZ09},
\[
 -E(w)=\int_{\mathbb D^k}v_w(dd^cv_w)^k
\]
is the Green potential of the image of $\mu(\psi)$ under the projection $(z',w)\mapsto w$. Since $\mu(\psi)$ does not charge $\{w=0\}\setminus\{0\}$, the Lelong number of $-E$ at $0$ is $e_n(u)$. Applying \eqref{eq:fiber-energy} along a sequence realizing the lower limit and using Fatou's lemma, we obtain
\begin{equation}\label{eq:partial-mass-bound}
 e_n(u)=\liminf_{w\to0}\frac{E(w)}\rho
\geq n\int_0^\infty\liminf_{w\to0}M_{v_w}(x\rho)\,dx.
\end{equation}

For $x\geq0$ put
\[
 B_u(x)=\sup\{r>0:r c_{x/r-1}(u)<1\},\qquad \sup\varnothing=0.
\]
By H\"older's inequality, $p(s)=c_{s-1}(u)$ is concave and nondecreasing on $[0,\infty)$. If $0<r_1<r_2$, then
\[
 r_2p(x/r_2)\geq r_1p(x/r_1)+(r_2-r_1)p(0).
\]
Thus $r\mapsto rp(x/r)$ is continuous and strictly increasing for $r>0$, since $p(0)>0$. In particular,
\[
 r<B_u(x)\quad\Longleftrightarrow\quad rp(x/r)<1\qquad(r>0).
\]
We claim that
\begin{equation}\label{eq:partial-mass-lower}
\liminf_{w\to0}M_{v_w}(x\rho)\geq k^kB_u(x)^k.
\end{equation}
Let $0<r<B_u(x)$ and put $c=1/r$. Choose a rational number $s>cx$ so close to $cx$ that $p(s)<c$. Suppose that $M_{v_w}(x\rho)\leq\beta^k$ along a sequence tending to zero, where $0<\beta<kr$. By \cite[Theorem~5.1]{ACKPZ09} applied to $c\varphi_{x\rho}$ for the obstacle $v_w+x\rho$, we have
\[
 \int_{\mathbb D^k}e^{-2cv_w}\,dV_{2k}
 \leq e^{2cx\rho}\int_{\mathbb D^k}e^{-2c\varphi_{x\rho}}\,dV_{2k}
 \leq Ce^{2cx\rho}.
\]
Since $\psi=u-C$ near zero and $cx<s$, this contradicts \eqref{eq:slice-lower}. Thus the lower limit is at least $(kr)^k$, which proves \eqref{eq:partial-mass-lower}.

Writing $B_u(x)^k=k\int_0^{B_u(x)}r^{k-1}\,dr$ and using Tonelli's theorem with the change of variables $x=sr$, we get
\begin{equation}\label{eq:analytic-energy-layer}
nk^k\int_0^\infty B_u(x)^k\,dx
 =nk^n\int_0^\infty\int_0^{1/p(s)}r^k\,dr\,ds=I_n(u).
\end{equation}
The identity \eqref{eq:analytic-energy-layer} uses only the positivity, monotonicity and concavity of $p$. By \eqref{eq:partial-mass-bound}, \eqref{eq:partial-mass-lower} and \eqref{eq:analytic-energy-layer}, we have $e_n(u)\geq I_n(u)$.

For $u=g$ we have $c_t(g)=n+t$ for $t>-n$ and $I_n(g)=\widehat e_n(g)=1$. This proves the optimality of the constant.

\newpage
Now let $u$ be an arbitrary psh germ. If $e_1(u)=0$, all $c_t(u)$ are infinite by the local integrability theorem \cite{De12} and H\"older's inequality. Otherwise $c_t(u)$ is finite and positive on $(-n,\infty)$ by the same theorem and $u\leq e_1(u)g+O(1)$. It is concave by H\"older's inequality. If $c_t(u)$ is bounded on $[-1,\infty)$ then $I_n(u)=\infty$. Otherwise let $c+bt$ be a supporting line at zero, with $c=c_0(u)$. Then $b>0$ and $c-b\geq c_{-1}(u)>0$. Thus
\begin{equation}\label{eq:weighted-ordinary-threshold}
 I_n(u)\geq k^n\int_{-1}^\infty\frac{dt}{(c+bt)^n}
 =\frac{k^k}{b(c-b)^k}\geq\frac{n^n}{c^n}.
\end{equation}
The last inequality follows from the arithmetic--geometric mean inequality applied to $b$ and $k$ copies of $(c-b)/k$. More generally, if $p$ is positive, nondecreasing and concave on $[0,\infty)$, then
\[
 k^n\int_\varepsilon^\infty\frac{ds}{p(s)^n}\geq\frac{n^n(\rho-\varepsilon)}{p(\rho)^n},
 \qquad 0\leq \varepsilon<\rho .
\]
Indeed, apply the same argument to $t\mapsto p(\varepsilon+(\rho-\varepsilon)(1+t))$ at $t=0$ and change variables.

We may therefore suppose that $e_1(u)>0$ and $\widehat e_n(u)<\infty$.

\phantomsection\label{notation:mult}%
\emph{Analytic approximation.} For each positive integer $m$, let $\mathbf f_m$ be a finite tuple of local generators of $\mathcal J(mu)_0$ and put
\[
 v^{(m)}=\frac1m\log\|\mathbf f_m\|.
\]
By the point extension estimate in the local approximation theorem \cite{De92}, \cite[proof of Theorem~4.2]{DK01}, we have $u\leq v^{(m)}+O(1)$. For $me_1(u)\geq n$ we have $I=\mathcal J(mu)_0\subseteq\m$ since $u\leq e_1(u)g+O(1)$. For each integer $j\geq1$, by \eqref{eq:ideal-finite-rank} and comparison,
\[
 \dim_\C\frac{\mathcal O}{I+\m^j}
 \leq e_n(I+\m^j)
 =m^n e_n\left(\max\left(v^{(m)},\frac jm g\right)\right)
 \leq m^n\widehat e_n(u).
\]
Indeed, the ideals in the minimum in \eqref{eq:ideal-finite-rank} are contained in $I+\m^j$. For the last inequality we compare with $\max(u,(j/m)g)$.

The dimensions on the left form a bounded nondecreasing sequence of integers. Hence $I+\m^j=I+\m^{j+1}$ for all large $j$. By Nakayama's lemma applied to $(I+\m^j)/I$, we get $\m^j\subseteq I$. Thus $\|\mathbf f_m\|\geq C\|z\|^j$ near zero. It follows that $v^{(m)}$ has an isolated pole and two-sided logarithmic bounds. Applying the first part of the proof to $v^{(m)}$ and taking $j$ large in the above estimate, we obtain
\begin{equation}\label{eq:weighted-approximation-mass}
 I_n(v^{(m)})\leq e_n(v^{(m)})\leq \widehat e_n(u).
\end{equation}
For $t>-n$ we have the following weighted version of the Demailly--Koll\'ar estimate \cite[Theorem~4.2]{DK01} (see \cite[proof of Theorem~6.1, (6.5), (6.9) and (6.13)]{LPT21}).
\begin{equation}\label{eq:weighted-threshold-convergence}
 0\leq\frac1{c_t(u)}-\frac1{c_t(v^{(m)})}
 \leq\frac1m\max\left\{1,\frac n{n+t}\right\}.
\end{equation}
The first inequality follows from comparison. Let $0<\beta<c_t(v^{(m)})$ and let $\lambda>0$ be such that
\[
 \frac1\lambda>\frac1\beta+\frac1m\max\left(1,\frac n{n+t}\right).
\]
Put $a=\lambda/\beta$ and $b=\lambda/m$. Then $a+b<1$ and
\[
 \|z\|^{2t}e^{-2\lambda u}
 =(\|z\|^{2t}e^{-2\beta v^{(m)}})^a
 (\|\mathbf f_m\|^2e^{-2mu})^b
 \|z\|^{2t(1-a)}.
\]
Since $(n+t)(1-a)>nb$, we have $t(1-a)/(1-a-b)>-n$. Applying H\"older's inequality with exponents $1/a$, $1/b$ and $1/(1-a-b)$, we get
\[
 \|z\|^{2t}e^{-2\lambda u}\in L^1_{\rm loc}(0).
\]
Thus $\lambda\leq c_t(u)$. Letting $\lambda$ and then $\beta$ tend to their upper bounds gives \eqref{eq:weighted-threshold-convergence}. The same estimate holds if the measure $\|z\|^{2t}dV_{2n}$ in the definition of both thresholds is multiplied by $|q|^2$ for a nonzero holomorphic germ $q$. Indeed, in the preceding identity we include $|q|^{2a}$ in the first factor and use that $|q|^{2(1-a)}$ is locally bounded.

By \eqref{eq:weighted-threshold-convergence}, Fatou's lemma and \eqref{eq:weighted-approximation-mass}, we have
\[
 I_n(u)\leq\liminf_{m\to\infty}I_n(v^{(m)})\leq\widehat e_n(u).
\]
The assertions on $R(u)$ and $\sigma_{n-1}^u$ follow from Corollary~\ref{mass:trace} and Proposition~\ref{prop:row-compat}.
\end{proof}

\begin{corollary}\label{cor:weighted-residual-bound}
If $u\in\mathcal E_{\rm loc}$, then
\[
 e_n(u)\geq R(u)+I_n(u)
 \geq R(u)+\frac{n^n}{c_0(u)^n}.
\]
For every $d>0$ and $b\geq0$, there exists $u\in\mathcal E_{\rm loc}$ such that $e_1(u)=d$, $R(u)=b$ and both inequalities are equalities.
\end{corollary}
\begin{proof}
Since $e_n(u)=R(u)+\widehat e_n(u)$, the inequalities follow from \eqref{eq:weighted-integral-bound}.

As in Theorem~\ref{thm:mintrace}, take $w\in\mathcal E_{\rm loc}$ with $w\leq0$, $e_1(w)=0$ and $e_n(w)=1$. For $u=d\cdot g+b^{1/n}w$, Lemma~\ref{lem:addition} gives
\[
 e_1(u)=d,\qquad \widehat e_n(u)=d^n,\qquad R(u)=b.
\]
For any negative psh germ $w$ with $e_1(w)=0$, Skoda's theorem and H\"older's inequality give $c_t(w)=\infty$ for $t>-n$. Applying H\"older's inequality with respect to $\|z\|^{2t}dV_{2n}$ and using $v+aw\leq v$, we obtain $c_t(v+aw)=c_t(v)$ for every psh germ $v$ and $a\geq0$. Thus $c_t(u)=c_t(d\cdot g)=(n+t)/d$ and
\[
 I_n(u)=d^n=\frac{n^n}{c_0(u)^n}.
\]
\end{proof}

\subsubsection{Restrictions to linear subspaces and radial cutoffs}\label{sec:threshold-sections}

Let $v$ be a psh germ at $0\in\C^N$ with positive Lelong number. For every $1\leq \ell\leq N$, we have
\begin{equation}\label{eq:sectional-threshold}
 c_{\ell-N}(v)=\sup\{c_0(v|_H):\dim H=\ell,\quad v|_H\not\equiv-\infty\},
\end{equation}
where $H$ ranges over the linear subspaces of $\C^N$. Indeed, integration in polar coordinates and averaging over $H$ give $c_0(v|_H)\geq c_{\ell-N}(v)$ for almost all $H$. Conversely, let $H=\{z_{\ell+1}=\cdots=z_N=0\}$ and $0<c<c_0(v|_H)$. For a positive integer $m$ extend the constant function one from $H$ with weight $2c v(z_1,\ldots,z_\ell,z_{\ell+1}^m,\ldots,z_N^m)$ by \cite{OT87}. The extension does not vanish near zero. Changing variables gives the local integrability of
\[
 e^{-2c v}\prod_{i=\ell+1}^N|z_i|^{-2(1-1/m)}
 \geq e^{-2c v}\|z\|^{-2(N-\ell)(1-1/m)}.
\]
Let $m\to\infty$ and use continuity in the weight. This proves \eqref{eq:sectional-threshold}.

Let $d=e_1(u)>0$ in dimension $n$. Since the restriction to almost every line has Lelong number $d$, we obtain $c_{1-n}(u)=1/d$ (cf. \cite[Theorem~1.3]{Ph17}). The inequality $u\leq d\cdot g+O(1)$ gives $c_{\tau-n}(u)\leq\tau/d$. By concavity,
\begin{equation}\label{eq:initial-threshold-linear}
 c_{\tau-n}(u)=\frac{\tau}{e_1(u)} \qquad(0<\tau\leq1).
\end{equation}

\newpage
Suppose $\widehat e_n(u)<\infty$. By \eqref{eq:weighted-integral-bound}, the function $t\mapsto c_t(u)$ is unbounded. For $x>0$ we have $c'_{x-n,-}(u)>0$. Put $b=1/c'_{x-n,-}(u)$. Then $b\geq d$ and
\begin{equation}\label{eq:tangent-cutoff}
 c_{\tau-n}(\max(u,bg))=
 \begin{cases}
 c_{\tau-n}(u),&0\leq\tau\leq x,\\
 c_{x-n}(u)+(\tau-x)/b,&\tau\geq x.
 \end{cases}
\end{equation}
Let $a>b$ and $0<\tau<x$. On $\{u<ag\}$ we have
\[
 \|z\|^{2(\tau-n)}e^{-2cu}
 \leq\|z\|^{2(x-n)}e^{-2(c+(x-\tau)/a)u}.
\]
On the complement $u=\max(u,ag)$. Hence
\[
 c_{\tau-n}(u)\geq
 \min\left\{c_{\tau-n}(\max(u,ag)),\ c_{x-n}(u)-\frac{x-\tau}{a}\right\}.
\]
By concavity, $c_{x-n}(u)-c_{\tau-n}(u)\geq (x-\tau)/b>(x-\tau)/a$. Thus the first term in the minimum equals $c_{\tau-n}(u)$. By continuity this holds also at $\tau=x$. Since $(a/b)\max(u,bg)\leq\max(u,ag)\leq\max(u,bg)$ for negative representatives, we may let $a\downarrow b$. For $\tau>x$, concavity gives the upper bound in \eqref{eq:tangent-cutoff}. The reverse inequality follows from $\max(u,bg)\geq bg$, since for $0<c<c_{x-n}(u)$,
\[
 \|z\|^{2(\tau-n)}e^{-2(c+(\tau-x)/b)\max(u,bg)}
 \leq \|z\|^{2(x-n)}e^{-2c \max(u,bg)}.
\]

Moreover, $b$ is the least $a>0$ such that $c_{x-n}(\max(u,ag))=c_{x-n}(u)$. Indeed, if equality holds at $x$, then for $0<\tau<x$ we have
\[
 c_{x-n}(u)=c_{x-n}(\max(u,ag))\geq c_{\tau-n}(\max(u,ag))+(x-\tau)/a
                          \geq c_{\tau-n}(u)+(x-\tau)/a
\]
by $\max(u,ag)\geq ag$. Letting $\tau\uparrow x$ gives $a\geq b$. Conversely, if $a\geq b$, then $u\leq \max(u,ag)\leq \max(u,bg)$, and \eqref{eq:tangent-cutoff} gives equality for $0\leq\tau\leq x$.

\subsubsection{An inequality for the sectional thresholds}\label{sec:integer-product}

Let $v$ be a psh function in a neighborhood of $0\in\mathbb C^N$ such that
\[
 a\log\|z\|-O(1)\leq v(z)\leq b\log\|z\|+O(1),\qquad 0<b\leq a.
\]
We set $c_{-N}(v)=0$. The sectional threshold inequality of \cite[Theorem~1.2]{Ph23} takes the following form by \eqref{eq:sectional-threshold}.
\[
 e_N(v)\prod_{j=1}^N\big(c_{j-N}(v)-c_{j-1-N}(v)\big)\geq1.
\]

Here is a direct proof. First let $v=u_I$ for an ideal of finite colength. By summation over the levels of $-v$, along a sequence $R\to\infty$ the sets $\{v<-R\}$ in a small ball have volumes $e^{-2c_0(v)R+o(R)}$. Apply the fiber construction of Section~\ref{sec:fiber-volumes} in the coordinates of Lemma~\ref{lem:fiber-threshold-product}. If a nonzero polynomial belongs to $I^k$, its supremum on these sets is $O(e^{-kR})$. Apply the leading coefficient estimate there successively in the variables $z_N,\ldots,z_1$. For the largest exponent $\beta$ in this lexicographic order the resulting nonzero constant is bounded by
\[
 C\exp\left(\Big(\sum_{i=1}^N\Delta_i\beta_i-k\Big)R+o(R)\right).
\]
Thus the monomials with $\sum_i\Delta_i\beta_i<k$ are linearly independent modulo $I^k$. Counting lattice points in this simplex, using the dimension limit in Section~\ref{sec:comparison-algebra} and then Lemma~\ref{lem:fiber-threshold-product}, we get
\[
 e_N(v)\geq\frac{1}{\prod_i\Delta_i}\geq
 \frac{1}{\prod_{j=1}^N(c_{j-N}(v)-c_{j-1-N}(v))}.
\]
The assertion for positive multiples follows by homogeneity. In general take $v^{(k)}=k^{-1}\log|\mathcal J(kv)_0|$. The logarithmic bounds give proper ideals of finite colength for large $k$. By point extension $v\leq v^{(k)}+O(1)$, so $e_N(v^{(k)})\leq e_N(v)$. The thresholds converge by the H\"older estimate \eqref{eq:weighted-threshold-convergence}. This proves the assertion.

\subsubsection{Masses and thresholds on Cartesian products}\label{sec:cartesian}

\begin{lemma}\label{lem:product-poles}
Let $v,w$ be logarithmically bounded psh germs at the origins of $\C^j,\C^k$, respectively. Then
\[
 e_{j+k}(\max(v(z),w(\zeta)))=e_j(v)e_k(w).
\]
\end{lemma}
\begin{proof}
After subtracting constants, take negative representatives $v\in\mathcal E(D)$ and $w\in\mathcal E(D')$ on small balls. Since $v$ and $w$ are locally bounded outside the origins, the pluripolar parts of their Monge-Amp\`ere measures are $e_j(v)\delta_0$ and $e_k(w)\delta_0$. By \cite[Theorem~4.5, p.~647]{ACP10}, the pluripolar part of the Monge-Amp\`ere measure of $\max(v(z),w(\zeta))$ is the tensor product of these two measures. Taking the atom at $(0,0)$ gives the assertion.
\end{proof}

\begin{proof}[Proof of Theorem~\ref{thm:real-thresholds}]\phantomsection\label{pr:B}%
\addtolength{\abovedisplayskip}{-2pt}\addtolength{\belowdisplayskip}{-2pt}%
For the function $\varphi_m$ in Theorem~\ref{thm:real-thresholds}, we use $\max(\varphi_m,a\log\|Z\|)$ for $a>0$.
Put $d=e_1(u)$. For $s=j+\theta<n$, $0\leq\theta<1$, mixed comparison gives
\begin{equation}\label{eq:product-bound}
 \frac{e_n(\max(u,ag))}{a^{n-s}}\leq
 a^{\theta-1}\int_{[d,\infty)}\min(a,r)\,d\sigma_j^u(r)
 \leq \widehat e_s(u).
\end{equation}
Indeed, by mixed comparison and \eqref{eq:minkowski-T-cutoff},
\[
 e_n(\max(u,ag))\leq a^{n-j-1}e_{j+1}(\max(u,ag))
                   \leq a^{n-j-1}T_j^u(a).
\]
By Proposition~\ref{prop:row-compat}, $T_j^u(a)=\int_{[d,\infty)}\min(a,r)\,d\sigma_j^u(r)$. This gives the first inequality in \eqref{eq:product-bound}. The second follows from $\min(a,r)\leq a^{1-\theta}r^\theta$. In particular,
\[
 \sup_{a>0}\frac{e_n(\max(u,ag))}{a^n}=1,\qquad
 \sup_{a>0}e_n(\max(u,ag))=\widehat e_n(u).
\]

\smallskip
\noindent\emph{Mixed masses on products.} Since
\[
 \log\|Z\|=\max_{1\leq i\leq m}\log\|z^{(i)}\|+O(1),
\]
by Lemma~\ref{lem:product-poles}, we have
\[
 e_{mn}(\max(\varphi_m,a\log\|Z\|))=e_n(\max(u,ag))^m,\qquad
 \widehat e_{mn}(\varphi_m)=\widehat e_n(u)^m.
\]
Hence
\[
 \left(\sup_{a>0}\frac{e_n(\max(u,ag))}{a^{n-s}}\right)^m
 =\sup_{a>0}\frac{e_{mn}(\max(\varphi_m,a\log\|Z\|))}{a^{m(n-s)}}
 \leq\widehat e_{ms}(\varphi_m).
\]
For $0<s<n$, applying \eqref{eq:minkowski-truncation} to $\max(\varphi_m,b\log\|Z\|)$ in dimension $mn$ gives
\[
 \begin{aligned}
 0&\leq e_{ms}(\max(\varphi_m,b\log\|Z\|))-e_{ms}(\max(\varphi_m,a\log\|Z\|))\\
  &\leq \frac sn a^{m(s-n)}
       \big(e_n(\max(u,bg))^m-e_n(\max(u,ag))^m\big),
       \qquad 0<a<b.
 \end{aligned}
\]
The functions $a\mapsto e_n(\max(u,ag))$ and $a\mapsto e_{ms}(\max(\varphi_m,a\log\|Z\|))$ are continuous by comparison and homogeneity. Summing over partitions of compact subintervals of $(0,\infty)$ and passing to the limit, we obtain
\begin{align*}
 \widehat e_{ms}(\varphi_m)
 &\leq\frac sn\int_{(0,\infty)}a^{m(s-n)}\,d\big(e_n(\max(u,ag))^m\big)\\
 &=\frac{ms(n-s)}n\int_0^\infty
       \left(\frac{e_n(\max(u,ag))}{a^{n-s}}\right)^m\,\frac{da}a.
\end{align*}
Here $\lim_{a\downarrow0}e_{ms}(\max(\varphi_m,a\log\|Z\|))=0$, and the boundary terms vanish since $e_n(\max(u,ag))\leq\min(a^n,\widehat e_n(u))$. Put
\[
 \lambda=\sup_{a>0}\frac{e_n(\max(u,ag))}{a^{n-s}}.
\]
Since
\[
 \frac{e_n(\max(u,ag))}{a^{n-s}}
 \leq\min\left(a^s,\lambda,\frac{\widehat e_n(u)}{a^{n-s}}\right)
\]
and $\lambda\leq\widehat e_n(u)^{s/n}$, we have
\begin{align*}
 &\int_0^\infty\left(\frac{e_n(\max(u,ag))}{a^{n-s}}\right)^m\frac{da}{a}\\
 &\quad\leq \frac{\lambda^m}{ms}+\lambda^m\log\frac{(\widehat e_n(u)/\lambda)^{1/(n-s)}}{\lambda^{1/s}}
 +\frac{\lambda^m}{m(n-s)}.
\end{align*}
Hence
\begin{equation}\label{eq:power-error}
 \lambda^m\leq\widehat e_{ms}(\varphi_m)
 \leq \lambda^m\left(1+m\log\frac{\widehat e_n(u)^{s/n}}\lambda\right).
\end{equation}
Since $\lambda\geq d^s$ by taking $a=d$, we have
\[
 0\leq\log\frac{\widehat e_n(u)^{s/n}}\lambda
 \leq\log\frac{\widehat e_n(u)}{d^n}.
\]
Thus the convergence in \eqref{eq:power-limit} is uniform for $0<s<n$. At $s=0$ and $s=n$, $\widehat e_{ms}(\varphi_m)^{1/m}$ equals the supremum in \eqref{eq:power-limit} for every $m$.

\smallskip
\noindent\emph{Weighted thresholds on products.} We have
\begin{equation}\label{eq:power-threshold}
 c_{mt}(\varphi_m)=mc_t(u)\qquad(-n<t\leq0).
\end{equation}
For $c>0$,
\[
 \|Z\|^{2mt}e^{-2mc \varphi_m(Z)}
 \leq\prod_{i=1}^m\|z^{(i)}\|^{2t}e^{-2c u(z^{(i)})}.
\]
This gives one inequality. Conversely, suppose the left-hand side is integrable on $D^m$ for a small ball $D$ centered at the origin. We may assume $u\leq0$ and $g\leq0$ on $D$. For nonnegative integers $j,\ell$ put
\[
 E_{j\ell}=\{z\in D:j\leq-u(z)<j+1,\ \ell\leq-g(z)<\ell+1\}.
\]
Integration on $E_{j\ell}^m$ gives $\vol_{2n}(E_{j\ell})e^{2c j-2t\ell}\leq C$ independently of $j,\ell$. Since $u\leq d\cdot g+O(1)$, $E_{j\ell}\ne\varnothing$ implies $\ell\leq(j+C')/d$. For $0<c'<c$ we obtain
\[
 \int_D\|z\|^{2t}e^{-2c'u}\,dV_{2n}
 \leq C''\sum_{j\geq0}(j+1)e^{-2(c-c')j}<\infty.
\]
This proves \eqref{eq:power-threshold}.

\smallskip
\noindent\emph{The lower bound.} Let $0<s\leq n$. We set
\[
 b=\frac1{c'_{s-n,-}(u)}.
\]
By \eqref{eq:tangent-cutoff}, $c_t'(\max(u,bg))=c_t'(u)$ almost everywhere on $(-n,s-n)$ and $c_t'(\max(u,bg))=1/b$ on $(s-n,0)$.
The $m$th Cartesian power of $\max(u,bg)$ agrees with $\max(\varphi_m,b\log\|Z\|)$ up to a bounded term and has two-sided logarithmic bounds. By Lemma~\ref{lem:product-poles} and \eqref{eq:power-threshold},
\[
 \begin{aligned}
 e_{mn}(\max(\varphi_m,b\log\|Z\|))&=e_n(\max(u,bg))^m,\\
 c_{mt}(\max(\varphi_m,b\log\|Z\|))&=m c_t(\max(u,bg))\qquad(-n\leq t\leq0).
 \end{aligned}
\]
\newpage
Applying the inequality in Section~\ref{sec:integer-product} to this Cartesian power, we obtain
\[
 \log e_n(\max(u,bg))\geq-\frac1m\sum_{i=1}^{mn}
 \log\left[m\big(c_{i/m-n}(\max(u,bg))-c_{(i-1)/m-n}(\max(u,bg))\big)\right].
\]
By concavity, the difference quotients lie between $1/b$ and $1/d$. As step functions on $(-n,0)$ they converge almost everywhere to $c'_t(\max(u,bg))$. Letting $m\to+\infty$, we get
\begin{align*}
 \log e_n(\max(u,bg))
 &\geq-\int_{-n}^0\log c'_t(\max(u,bg))\,dt\\
 &=-\int_{-n}^{s-n}\log c'_t(u)\,dt+(n-s)\log b.
\end{align*}
Hence
\[
 \exp\left(-\int_{-n}^{s-n}\log c'_t(u)\,dt\right)
 \leq\frac{e_n(\max(u,bg))}{b^{n-s}}\leq\sup_{a>0}\frac{e_n(\max(u,ag))}{a^{n-s}}.
\]
For $s=0$ all three terms in \eqref{eq:real-thresholds} are equal to one.

\smallskip
\noindent\emph{Equality.} For $0<s<n$, the function $a\mapsto e_n(\max(u,ag))/a^{n-s}$ tends to zero as $a\downarrow0$ or $a\to\infty$. Let $a>0$ be a point where it attains its maximum. If $j<s<j+1$ and
\[
 \widehat e_s(u)=\exp\left(-\int_{-n}^{s-n}\log c_t'(u)\,dt\right),
\]
then both inequalities in \eqref{eq:product-bound} are equalities. Since $0<\theta=s-j<1$, we have
\[
 \min(a,r)<a^{1-\theta}r^\theta\quad\text{for }r>0,\ r\ne a.
\]
Thus $\sigma_j^u=\widehat e_j(u)\delta_a$. Hence $r\mapsto\log\widehat e_r(u)$ is affine on $[j,j+1]$ with slope $\log a$. By concavity of $t\mapsto c_t(u)$, the function
\[
 r\longmapsto-\int_{-n}^{r-n}\log c_t'(u)\,dt
\]
is convex. It lies below this affine function and agrees with it at $s$. The two functions therefore coincide on $[j,j+1]$. Thus $c_t'(u)=1/a$ for almost every $t\in(j-n,j+1-n)$, so $t\mapsto c_t(u)$ is affine with slope $1/a$ on $[j-n,j+1-n]$. Equality holds in both inequalities in \eqref{eq:real-thresholds} for every order in $[j,j+1]$.
\end{proof}

\subsubsection{The lower masses and the equality case}\label{sec:weighted-equality}

\begin{proposition}\label{prop:weighted-equality-rigidity}
Let $d=e_1(u)>0$, $\widehat e_n(u)<\infty$ and $a=(n-1)/c_{-1}(u)$. Then $d\leq a\leq (n-1)d$. For $n\geq3$ we have
\begin{equation}\label{eq:weighted-strict-gap}
 \widehat e_n(u)-I_n(u)\geq\frac{n-1}{2(n-2)}a^n(1-d/a)^3.
\end{equation}
For every $n\geq2$, if $\widehat e_n(u)=I_n(u)$, then, with $v^{(m)}$ as in the proof of Theorem~\ref{thm:weighted-threshold-main},
\[
 \lim_{m\to\infty}e_j(v^{(m)})=\widehat e_j(u)\quad(1\leq j\leq n),
 \qquad c_{-1}(u)=\frac{n-1}{d},
 \qquad \widehat e_s(u)=d^s\quad(0\leq s\leq n-1).
\]
\end{proposition}
\begin{proof}
Put $k=n-1$. By \eqref{eq:initial-threshold-linear}, monotonicity and concavity, $1/d\leq c_{-1}(u)\leq k/d$. Let $B_u$ be as in the proof of Theorem~\ref{thm:weighted-threshold-main}.

\newpage
Suppose first that $bg\leq u\leq d\cdot g$ on the unit ball for some $b>d$. For $x\geq0$ put
\[
 w_x=P(u-xg,0).
\]
We have $u\leq w_x\leq0$ and $w_x=0$ for $x\geq b$. Since $\widehat e_n(u)=e_n(u)$, by Lemma~\ref{dg:variation} below and \eqref{eq:analytic-energy-layer},
\[
 \widehat e_n(u)-I_n(u)
 =n\int_0^\infty\big(e_k(w_x)-(kB_u(x))^k\big)\,dx .
\]

Fix $x>0$ and put $r=B_u(x)$. We show that the integrand is nonnegative. This is clear if $r=0$. If $r>0$, then $c>c_{cx-1}(u)$ for every $c>1/r$ by the definition of $B_u$. Since $w_x+xg\leq u$, we have
\[
 \|z\|^{-2}e^{-2cw_x}\geq\|z\|^{2(cx-1)}e^{-2cu}.
\]
The right-hand side is not integrable near zero. Letting $c\downarrow1/r$, we obtain $c_{-1}(w_x)\leq1/r$. By Skoda's theorem and $w_x\geq u$, we have $0<\delta=e_1(w_x)\leq d$. Since $w_x\geq bg$, we have $e_k(w_x)=\widehat e_k(w_x)$. By \eqref{eq:real-thresholds} and Jensen's inequality on $[-n,-1]$,
\[
 e_k(w_x)\geq\exp\left(-\int_{-n}^{-1}\log c_t'(w_x)\,dt\right)
 \geq\left(\frac{k}{c_{-1}(w_x)}\right)^k\geq(kr)^k .
\]

For $k\geq2$ we claim that
\begin{equation}\label{eq:weighted-refined-slice}
 \widehat e_n(u)-I_n(u)\geq\frac{nk}{2(k-1)}
 \int_0^\infty(kB_u(x))^{k-2}(kB_u(x)-d)_+^2\,dx,
\end{equation}
where the first factor in the integrand is one for $k=2$.

It suffices to consider $kr>d$. The function $t\mapsto c_t(w_x)$ is strictly increasing since it is concave and unbounded. By \eqref{eq:initial-threshold-linear}, $c_t(w_x)=(n+t)/\delta$ for $-n<t\leq1-n$. Hence
\[
 1/\delta=c_{1-n}(w_x)<c_{-1}(w_x)\leq1/r .
\]
Applying Jensen's inequality only on $[1-n,-1]$, we get
\[
 e_k(w_x)\geq\delta\left(\frac{k-1}{c_{-1}(w_x)-1/\delta}\right)^{k-1}
 \geq\delta\left(\frac{k-1}{1/r-1/\delta}\right)^{k-1}.
\]
Put $y=kr/\delta$. Since $r<\delta\leq d<kr$, we have $1<y<k$. The binomial expansion gives
\[
\frac{e_k(w_x)}{(kr)^k}
 \geq\frac1y\left(1-\frac{y-1}{k-1}\right)^{1-k}
 \geq 1+\frac{k}{2(k-1)}\frac{(y-1)^2}{y}.
\]
Since $(kr)^2(y-1)^2/y=y(kr-\delta)^2\geq(kr-d)^2$, we obtain
\[
 e_k(w_x)-(kr)^k\geq
 \frac{k}{2(k-1)}(kr)^{k-2}(kr-d)_+^2 .
\]
This holds also for $kr\leq d$. Integration gives \eqref{eq:weighted-refined-slice}.

\newpage
By concavity and $c_{-n}(u)=0$, we have $c_{s-1}(u)\leq(k+s)/a$ for $s\geq0$. If $0<x<a$ and $0<r<(a-x)/k$, then $r c_{x/r-1}(u)\leq(kr+x)/a<1$. Hence $kB_u(x)\geq a-x$. For $a>d$ we have
\begin{align*}
 \int_0^{a-d}(a-x)^{k-2}(a-d-x)^2\,dx
 &\geq a^{k-2}(a-d)^3\int_0^1(1-t)^k\,dt\\
 &=\frac1n a^{k-2}(a-d)^3,
\end{align*}
by taking $x=(a-d)t$. Thus \eqref{eq:weighted-refined-slice} gives \eqref{eq:weighted-strict-gap}, which is immediate for $a=d$.

\emph{The equality case.} For every $k\geq1$ we also have
\begin{equation}\label{eq:weighted-equality-slice-gap}
 \widehat e_n(u)-I_n(u)\geq nd\int_0^1
       \big(t^k\widehat e_k(u)-a^k\big)_+\,dt .
\end{equation}
Indeed, if $0\leq x<d$, then
\[
 w_x\leq u-xg\leq(1-x/d)u\quad(0<\|z\|<1),\qquad
 kB_u(x)\leq kB_u(0)=a .
\]
By comparison and the nonnegativity of $e_k(w_x)-(kB_u(x))^k$,
\[
 \widehat e_n(u)-I_n(u)
 \geq n\int_0^d\big((1-x/d)^ke_k(u)-a^k\big)_+\,dx .
\]
Taking $t=1-x/d$ gives \eqref{eq:weighted-equality-slice-gap}.

For arbitrary $u$, after a dilation and subtraction of a constant, we may assume that $u\leq d\cdot g$ on the unit ball. Apply \eqref{eq:weighted-strict-gap} for $n\geq3$ and \eqref{eq:weighted-equality-slice-gap} for $n\geq2$ to $\max(u,bg)$ with $b>d$. Its Lelong number is $d$. For each $t>-n$, by \eqref{eq:tangent-cutoff},
\[
 c_t(\max(u,bg))=c_t(u)\quad\text{for all sufficiently large }b.
\]
Thus $I_n(\max(u,bg))\uparrow I_n(u)$ by monotone convergence. Letting $b\to\infty$ and using \eqref{eq:integer-single} gives both inequalities for $u$.

For every positive integer $\ell$ with $\ell d\geq n$, we have $1/\ell\leq d$ and $e_k(v^{(\ell)})\leq\widehat e_k(u)$ by comparison with $\max(u,bg)$ for $b$ sufficiently large. Hence \eqref{eq:weighted-equality-slice-gap} gives
\begin{equation}\label{eq:weighted-positive-part}
 \widehat e_n(u)-I_n(u)\geq\frac n\ell\int_0^1\big(t^k e_k(v^{(\ell)})-a^k\big)_+\,dt .
\end{equation}

Suppose $\widehat e_n(u)=I_n(u)$. Then $a=d$ by \eqref{eq:weighted-strict-gap} for $n\geq3$ and by \eqref{eq:initial-threshold-linear} for $n=2$. By \eqref{eq:weighted-equality-slice-gap}, $\widehat e_k(u)\leq d^k$. Since $\widehat e_s(u)=d^s$ on $[0,1]$, log-convexity gives the same equality on $[0,k]$.

Finally, \eqref{eq:weighted-approximation-mass}, \eqref{eq:weighted-threshold-convergence} and Fatou's lemma give $e_n(v^{(m)})\to\widehat e_n(u)$. Since $u\leq v^{(m)}+O(1)$ and $v^{(m)}$ has two-sided logarithmic bounds for all large $m$, Corollary~\ref{cor:strong-real} with $L=\widehat M$ gives
\[
 \lim_{m\to\infty}\sup_{0\leq s\leq n}
      |e_s(v^{(m)})-\widehat e_s(u)|=0.\qedhere
\]
\end{proof}

\newpage
\subsubsection{An estimate for the dimension of a space of jets}

We give the corresponding strict inequality for an ideal of finite colength, using the notation of Section~\ref{sec:primary}.

\begin{proposition}\label{prop:weighted-colength}
For every $\m$-primary ideal $I$ in dimension $n\geq2$,
\begin{equation}\label{eq:weighted-colength}
 n!\,\dim_{\mathbb C}(\mathcal O/I)>I_n(u_I)\geq\frac{n^n}{c_0(u_I)^n}.
\end{equation}
\end{proposition}
\begin{proof}
Put $k=n-1$. We proceed by induction, using the ordinary colength bound in dimension $k$. For $n=1$, we have
\[
 \dim_{\mathbb C}(\mathcal O/(z^N))=N=1/c_0(N\log|z|).
\]

Choose a linear form $h$ as in the argument preceding Lemma~\ref{lem:analytic-slice-lower} for $u_I$, simultaneously for all rational $s>0$. Put $H=\ker h$ and $J_j=(I:h^j)|_H$ for $j\geq0$. The map $f|_H\mapsto[h^jf]$ induces an isomorphism
\[
 \mathcal O_{H,0}/J_j\simeq\frac{I+(h^j)}{I+(h^{j+1})},
\]
since $h^jf\in I+(h^{j+1})$ if and only if $f\in(I:h^j)+(h)$. As $h$ is nilpotent modulo $I$, summing the dimensions gives
\begin{equation}\label{eq:weighted-colength-sum}
 \dim_{\mathbb C}(\mathcal O/I)
 =\sum_{j\geq0}\dim_{\mathbb C}(\mathcal O_{H,0}/J_j).
\end{equation}

We claim that
\begin{equation}\label{eq:weighted-colength-claim}
 k!\,\dim_{\mathbb C}(\mathcal O_{H,0}/J_j)\geq k^k B_{u_I}(j)^k
 \qquad(j\geq0).
\end{equation}
There is nothing to prove if $B_{u_I}(j)=0$. Let $0<r<B_{u_I}(j)$ and put $c=1/r$. Since $c_{jc-1}(u_I)<c$, choose a rational number $s>jc$ such that $c_{s-1}(u_I)<c$. Then
\[
 c_0(u_{J_j})\leq c,
\]
where the threshold of the unit ideal is $+\infty$. Otherwise lift generators of $J_j$ to a tuple $\mathbf f$ in $(I:h^j)$. Since $jc<s$, by \eqref{eq:weighted-hyperplane-restriction},
\[
 |h|^{2(s-1)}|I|^{-2c}\leq C|h|^{2(s-1-jc)}\|\mathbf f\|^{-2c}\in L^1_{\rm loc}(0).
\]
This contradicts the choice of $h$. Thus $J_j$ is proper and has finite colength since it contains $I|_H$. By induction,
\[
 k!\,\dim_{\mathbb C}(\mathcal O_{H,0}/J_j)
\geq \frac{k^k}{c_0(u_{J_j})^k}\geq k^k r^k.
\]
Letting $r\uparrow B_{u_I}(j)$ gives \eqref{eq:weighted-colength-claim}.

By the logarithmic bounds on $u_I$, the function $t\mapsto c_t(u_I)$ is unbounded, hence strictly increasing by concavity. Thus for $x>0$ and $r=B_{u_I}(0)=1/c_{-1}(u_I)$ we have
\[
 r c_{x/r-1}(u_I)>r c_{-1}(u_I)=1.
\]
Thus $B_{u_I}(x)<B_{u_I}(0)$ by continuity.
\newpage
Since $B_{u_I}$ is nonincreasing, by \eqref{eq:weighted-colength-sum}, \eqref{eq:weighted-colength-claim} and \eqref{eq:analytic-energy-layer},
\[
 n!\,\dim_{\mathbb C}(\mathcal O/I)
 \geq nk^k\sum_{j\geq0} B_{u_I}(j)^k
 > nk^k\int_0^\infty B_{u_I}(x)^k\,dx=I_n(u_I).
\]
The strict inequality already holds on the first interval. The second inequality in \eqref{eq:weighted-colength} follows from \eqref{eq:weighted-ordinary-threshold}.
\end{proof}

\subsection{Prescribed weighted thresholds}\label{sec:inverse-threshold}

\begin{proof}[Proof of the realization assertions of Theorem~\ref{thm:inverse-threshold} and of \eqref{eq:whole-threshold-minimum}]\phantomsection\label{pr:F}%
Let $u$ be a psh germ with $e_1(u)>0$. The function $f(s)=c_s(u)$ is nondecreasing and concave on $(-n,\infty)$ by H\"older's inequality. We have $f(s)=(n+s)/e_1(u)$ for $-n<s\leq1-n$ by \eqref{eq:initial-threshold-linear}. Thus $f(s)/(n+s)$ is nonincreasing. By Theorem~\ref{thm:weighted-threshold-main}, $J(f)\leq\widehat e_n(u)\leq e_n(u)$ if $u\in\mathcal E_{\rm loc}$.

\emph{Realization of $f$.} Let $f$ satisfy the conditions in {\rm(ii)} and set $f(-n)=0$. For $t\geq0$ put
\[
 H_f(t)=\inf_{s>-n}\frac{n+s+t}{f(s)} .
\]
Since $f(s)=(n+s)/d$ for $-n<s\leq1-n$, we may restrict the infimum to $s\geq1-n$. The function $H_f$ is concave and nondecreasing, $H_f(0)=d$, and its right derivatives $H'_{f,+}$ belong to $[0,d]$. We have
\begin{equation}\label{eq:full-threshold-dual}
 f(s)=\inf_{t\geq0}\frac{n+s+t}{H_f(t)} .
\end{equation}
The definition of $H_f$ gives one inequality. If a line of positive slope $b$ supports $f$ at $s$, then, since $f(-n)=0$, it has the form $r\mapsto b(n+r+t)$ with $t\geq0$. Thus $H_f(t)=1/b$ and $f(s)=b(n+s+t)$. For a horizontal supporting line we have $f(s)=\sup_{r>-n}f(r)$. Interchanging the two infima gives
\[
 \lim_{t\to\infty}\frac{H_f(t)}t
 =\inf_{t>0}\frac{H_f(t)}t
 =\inf_{r>-n}\frac1{f(r)},
\]
since $(n+r+t)/t$ decreases to $1$. This gives the reverse inequality also in this case.

For $r\geq0$ set $B_f(r)=\sup_{t\geq0}(H_f(t)-rt)$. We have $d\leq B_f(r)\leq+\infty$. For $r>0$, by \eqref{eq:full-threshold-dual},
\begin{equation}\label{eq:threshold-inverse}
 B_f(r)=r\inf\{n+s:s>-n,\ f(s)\geq1/r\},\qquad \inf\varnothing=+\infty .
\end{equation}
In fact $f(s)\geq1/r$ is equivalent to $r(n+s)\geq B_f(r)$.

\emph{Construction of $\Gamma$.} Let $\one=(1,\ldots,1)$ and let $\mathbf e_i$ denote the coordinate vectors. We put
\[
 \rho=d/(n-1),\qquad t_0=\inf\{t\geq0:H'_{f,+}(t)\leq\rho\},
\qquad
 y(t)=\one+\min(t,t_0)\mathbf e_1+
             \frac{(t-t_0)_+}{n-1}\sum_{i=1}^{n-1} \mathbf e_i .
\]
For $t_0=\infty$ take $y(t)=\one+t\mathbf e_1$. Each $y(t)$ has minimum coordinate one and coordinate sum $n+t$. We set
\[
 \Gamma=\{\xi\in\R_+^n:\langle \xi,y(t)\rangle\geq H_f(t)\text{ for all }t\geq0\}.
\]
\newpage
The set $\Gamma$ is closed and convex, and $\Gamma+\R_+^n=\Gamma$. For $y\in(0,\infty)^n$ use the lower support function $h_\Gamma(y)$ of Section~\ref{sec:facet-formula}. We claim that
\begin{equation}\label{eq:full-normal-direction}
 \max_{\min_i y_i=1,\ \sum_i y_i=n+t} h_\Gamma(y)=h_\Gamma(y(t))=H_f(t).
\end{equation}

We take $r\in[0,d]$ such that $B_f(r)<\infty$. We choose $\xi\in\R_+^n$ with
\[
 \begin{gathered}
 \xi_1=r,\qquad 0\leq \xi_i\leq r\quad(1\leq i\leq n-1),\\
 \sum_{i=1}^{n-1} \xi_i=\min((n-1)r,d),\qquad
 \xi_n=B_f(r)-\min((n-1)r,d).
 \end{gathered}
\]
This is possible since $r\leq\min((n-1)r,d)\leq(n-1)r$ and $B_f(r)\geq d$. For $t\leq t_0$ or $r\leq\rho$ we have $\langle \xi,y(t)\rangle=B_f(r)+tr\geq H_f(t)$. For $t>t_0$ and $r>\rho$, right continuity of $H'_{f,+}$ and concavity give
\[
 \langle \xi,y(t)\rangle=B_f(r)+t_0r+(t-t_0)\rho
 \geq H_f(t_0)+(t-t_0)\rho\geq H_f(t).
\]
Thus $\xi\in\Gamma$. For a given $t$ take $r=H'_{f,+}(t)$. By concavity, $B_f(r)=H_f(t)-tr$. Since $r\leq\rho$ when $t>t_0$, we get $\langle \xi,y(t)\rangle=H_f(t)$.

Let $\min_i y_i=1$ and $\sum_i y_i=n+t$. Choose $j$ with $y_j=1$. If $j\ne n$, transfer $(\xi_n-r)_+$ from the last coordinate of $\xi$ to the $j$th one. The resulting vector still belongs to $\Gamma$ since $y_j(a)\geq y_n(a)=1$ for all $a\geq0$. Its coordinate sum is $B_f(r)$ and each coordinate with $y_i>1$ is at most $r$. Hence
\[
 h_\Gamma(y)\leq B_f(r)+r\sum_{i=1}^n(y_i-1)=H_f(t),
\]
which proves \eqref{eq:full-normal-direction}.

\emph{Computation of $c_s(v)$.} Let $v=\varphi_\Gamma$ as in Section~\ref{sec:facet-formula}. Then $e_1(v)=h_\Gamma(\one)=d$. For $s>-n$, $c>0$ and $R>0$, the change of variables $y_i=-\log|z_i|$ gives
\[
 \int_{\{\|z\|_\infty<e^{-R}\}}\|z\|^{2s}e^{-2cv}\,dV_{2n}
 \asymp\int_{(R,\infty)^n}e^{-2(\sum_i y_i+s\min_i y_i-c h_\Gamma(y))}\,dy .
\]
Dividing $y$ by $\min_i y_i$ and using \eqref{eq:full-normal-direction} and \eqref{eq:full-threshold-dual}, we obtain
\[
 c h_\Gamma(y)\leq\frac c{f(s)}\left(\sum_i y_i+s\min_i y_i\right).
\]
Since $\sum_i y_i+s\min_i y_i\geq\min(1,1+s/n)\sum_i y_i$, the integral is finite for $c<f(s)$. For $c>f(s)$ choose $t\geq0$ with $cH_f(t)>n+s+t$. The integral diverges on a cone about $y(t)$ by continuity and homogeneity. Hence $c_s(v)=f(s)$.

\emph{Finiteness of the covolume.} Suppose $J(f)<\infty$. Then $f$ is unbounded, $H_f(t)/t\to0$ and $t_0<\infty$. We write $S=\sum_i \xi_i$, $r=\frac1{n-1}\sum_{i=1}^{n-1}\xi_i$. For $\xi\in\R_+^n$ with $S\geq H_f(t_0)$, all the defining inequalities up to $t_0$ hold. For $t>t_0$ we have $\langle \xi,y(t)\rangle\geq S+(t-t_0)r$. Thus, if $\xi\notin\Gamma$ and $S\geq H_f(t_0)$, necessarily
\[
 0\leq r<\rho,\qquad S<B_f(r)+t_0r .
\]
Indeed, for $r\geq\rho$ one uses the supporting slope bound at $t_0$, and otherwise one uses the definition of $B_f$. Integrating over the sections on which the sum of the first $n-1$ coordinates is constant, we see that $\covol(\Gamma)=\vol_n(\R_+^n\setminus\Gamma)$ is finite if $\int_0^\rho r^{n-2}B_f(r)\,dr<\infty$. By \eqref{eq:threshold-inverse} and Tonelli's theorem,
\[
 \int_0^\rho r^{n-2}B_f(r)\,dr
 =\int_{-n}^\infty\int_0^{\min(\rho,1/f(s))}r^{n-1}\,dr\,ds
 =\frac1n\int_{-n}^\infty\min(\rho,1/f(s))^n\,ds<\infty.
\]
\newpage
By \cite[Lemma~5.1]{KR21} the indicator $v$ belongs to $\mathcal F(\mathbb D^n)$ and $e_n(v)=n!\covol(\Gamma)$.

\emph{The least residual mass.} Now let $f$ satisfy the conditions in {\rm(i)}. Then $f$ is unbounded since $J(f)<\infty$, hence strictly increasing by concavity. It is continuous at $-1$ since $f(-1)\leq f(s)\leq(n+s)f(-1)/(n-1)$. We put $d=(n-1)/f(-1)$ and extend $f$ to $[-n,\infty)$ by
\[
 f(s)=(n+s)/d\qquad(-n\leq s<-1).
\]
The inequality $f(s)\leq f(-1)+(s+1)/d$ gives concavity at $-1$. In the preceding construction $H_f(t)\leq(n-1+t)/f(-1)=d+td/(n-1)$, hence $t_0=0$. The inequalities defining $\Gamma$ reduce to
\[
 \xi_n+\xi_1+\cdots+\xi_{n-1}\geq B_f\big((\xi_1+\cdots+\xi_{n-1})/(n-1)\big).
\]
For $0<x\leq d$, \eqref{eq:threshold-inverse} gives
\[
 B_f(x/(n-1))=x+\frac{x}{n-1}\big(f^{-1}((n-1)/x)+1\big),
\]
and $B_f(x/(n-1))=d$ for $x>d$. Thus
\begin{equation}\label{eq:inverse-indicator-diagram}
 \Gamma=\{\xi\in\R_+^n:\xi_n\geq h(\xi_1+\cdots+\xi_{n-1})\},\qquad
 h(x)=\begin{cases}
 \dfrac{x}{n-1}\big(f^{-1}((n-1)/x)+1\big)&(0<x\leq d),\\
 0&(x>d),
 \end{cases}
\end{equation}
where $h(0)=\lim_{x\downarrow0}h(x)$, possibly $+\infty$. By Tonelli's theorem,
\begin{align*}
 n!\covol(\Gamma)
 &=n(n-1)\int_0^d x^{n-2}h(x)\,dx
   =n\int_0^d x^{n-1}\big(f^{-1}((n-1)/x)+1\big)\,dx\\
 &=n\int_{-1}^\infty\int_0^{(n-1)/f(s)}x^{n-1}\,dx\,ds=J(f).
\end{align*}
Thus $c_s(v)=f(s)$ for all $s\geq-1$ and $\widehat e_n(v)=e_n(v)=J(f)$ by \eqref{eq:weighted-integral-bound}.

Take $w$ as in \cite[Corollary~1.2]{LX26}, with $e_1(w)=0$ and $e_n(w)=1$. For $a\geq0$, the proof of Corollary~\ref{cor:weighted-residual-bound} gives $c_s(v+aw)=c_s(v)$ for $s>-n$, and Lemma~\ref{lem:addition} gives $e_n(v+aw)=J(f)+a^n$. This proves (i).

Finally, let $f$ satisfy the conditions in (ii) and assume that $J(f)<\infty$. If $f(s)=(n+s)/d$ for $-n<s\leq-1$, the extension used in (i) agrees with $f$. Hence the same indicator and the germs $v+aw$ give the whole interval $[J(f),\infty)$. Otherwise $n\geq3$. Put $a=(n-1)/f(-1)>d$, since $f(s)/(n+s)$ is nonincreasing. Every realization has Lelong number $1/f(1-n)=d$. By \eqref{eq:weighted-strict-gap},
\[
 e_{*,n}(f)\geq J(f)+\frac{n-1}{2(n-2)}a^n(1-d/a)^3>J(f).
\]
This proves \eqref{eq:whole-threshold-minimum}.
\end{proof}

\subsubsection{The least mixed masses of integer order}\label{em:subsection}

Let $f$ satisfy the conditions of Theorem~\ref{thm:inverse-threshold}{\rm(ii)} and assume that $J(f)<\infty$. Put $d=1/f(1-n)$, $\chi(0)=0$ and $\chi(x)=f(x-n)$ for $x>0$. Since $\chi$ is concave and unbounded, it is strictly increasing and $\chi'_+(x)>0$ for every $x>0$. Since $\chi(x)=x/d$ for $0\leq x\leq1$, we have
\[
 e_{*,t}(f)=e_{*,t}^{\rm tor}(f)=d^t,\qquad 0\leq t\leq1 .
\]
We put $\chi_n=\chi$. For $2\leq m<n$ we put
\[
 \chi_m(x)=
 \begin{cases}
 \chi(x)&\text{if }0\leq x\leq m,\\
 \chi(m)+(x-m)\chi'_-(m)&\text{if }x>m.
 \end{cases}
\]
For $w=(w_1,\ldots,w_m)$ with $w_1\geq\cdots\geq w_m>0$, let
\[
 S_w(x)=xw_m+\sum_{i=1}^{m-1}(w_i-w_{i+1})\min(x,i),\qquad x\geq0.
\]
Thus $S_w(j)=\sum_{i=1}^j w_i$ for $1\leq j\leq m$. The function $S_w$ is affine on each interval $[j-1,j]$ and on $[m,\infty)$.

Let $D$ be a countable dense set of points of differentiability of $\chi_m$ in $(0,\infty)$ if $m=n$ and in $(0,m)$ if $m<n$. In the latter case, we include $m$ in $D$. For $r\in D$, put
\[
 b_r=\chi_m'(r),\qquad L_r(x)=\chi_m(r)+(x-r)b_r.
\]
In particular $b_m=\chi'_-(m)$ if $m<n$. For each $r\in D$, choose $w(r)\in\R^m$ such that
\begin{equation}\label{em:feas}
 \begin{gathered}
 w_1(r)\geq\cdots\geq w_m(r)=b_r,\qquad \sum_{i=1}^m w_i(r)=L_r(m),\\
 S_{w(r)}(x)\geq\chi_m(x)\quad(0\leq x\leq m).
\end{gathered}
\end{equation}
Put $\mathcal W_m=(w(r))_{r\in D}$. Let $d\omega_m$ be the normalized $(m-1)$-dimensional Lebesgue measure on the simplex $\Sigma_m=\{y\in\R_+^m:\sum_{i=1}^m y_i=1\}$.

\begin{theorem}\label{em:integer}
For each integer $2\leq m\leq n$, we have
\begin{equation}\label{em:formula}
 e_{*,m}(f)=e_{*,m}^{\rm tor}(f)
 =\min_{\mathcal W_m}\int_{\Sigma_m}
       \sup_{r\in D}\frac{1}{\langle w(r),y\rangle^m}\,d\omega_m(y),
\end{equation}
where the minimum is taken over the families satisfying \eqref{em:feas}. The functional in \eqref{em:formula} and the set of families satisfying \eqref{em:feas} are convex. If $\chi_m$ is piecewise affine with finitely many pieces, it suffices to take one vector for each affine piece and to verify the last inequality in \eqref{em:feas} at the integers and the points of nondifferentiability of $\chi_m$ in $[0,m]$.
\end{theorem}

Let $\mathcal W_m$ be a nonempty family of vectors with positive coordinates and put
\[
 P=P(\mathcal W_m)=\{\xi\in\R_+^m:\langle w,\xi\rangle\geq1
                       \text{ for every } w\in\mathcal W_m\}.
\]
Integrating in radial coordinates, we obtain
\begin{equation}\label{em:volume}
 m!\covol(P)=\int_{\Sigma_m}\sup_{w\in\mathcal W_m}
                 \frac{1}{\langle w,y\rangle^m}\,d\omega_m(y).
\end{equation}
Indeed, for $y\in\Sigma_m$ and $a\geq0$, we have
\[
 ay\notin P\quad\Longleftrightarrow\quad a<\sup_{w\in\mathcal W_m}1/\langle w,y\rangle.
\] If $\covol(P)<\infty$, then $\varphi_P\in\mathcal F(\mathbb D^m)$ and $e_m(\varphi_P)=m!\covol(P)$ by Section~\ref{sec:facet-formula}. By the computation in logarithmic coordinates following \eqref{eq:full-normal-direction}, we have
\begin{equation}\label{em:toric}
 c_{x-m}(\varphi_P)=\inf_{y\in(0,\infty)^m}
             \frac{\sum_{i=1}^m y_i+(x-m)\min_i y_i}{h_P(y)},\qquad x>0 .
\end{equation}

\newpage
\begin{lemma}\label{em:realize}
Assume that $\covol(P)<\infty$ and $w_1\geq\cdots\geq w_m>0$ for all $w\in\mathcal W_m$. Let $q$ be a positive function on $(0,\infty)$ such that, for $x>0$,
\[
 S_w(x)\geq q(x)\quad(w\in\mathcal W_m),\qquad
 q(x)=\inf_{w\in\mathcal W_m}\left(\sum_{i=1}^m w_i+(x-m)w_m\right).
\]
Then $c_{x-m}(\varphi_P)=q(x)$ for all $x>0$.
\end{lemma}
\begin{proof}
Let $x>0$ and $y\in(0,\infty)^m$. If $0<x\leq m$, put $\xi_i=\min(1,(x-i+1)_+)$. If $x>m$, take $\xi_i=1$ except for an index $k$ with $y_k=\min_i y_i$, and put $\xi_k=1+x-m$. In both cases
\[
 \langle w,\xi\rangle\geq S_w(x)\geq q(x),\qquad
 \langle y,\xi\rangle\leq\sum_i y_i+(x-m)\min_i y_i.
\]
Since $\xi/q(x)\in P$, we have
\[
 h_P(y)\leq\frac{\sum_i y_i+(x-m)\min_i y_i}{q(x)}.
\]
By \eqref{em:toric}, $c_{x-m}(\varphi_P)\geq q(x)$. Conversely, since $h_P(w)\geq1$ for every $w\in\mathcal W_m$, by \eqref{em:toric},
\[
 c_{x-m}(\varphi_P)\leq\inf_{w\in\mathcal W_m}\left(\sum_i w_i+(x-m)w_m\right)=q(x).
\]
\end{proof}

\subsubsection{Mixed masses on linear subspaces}

\begin{lemma}\label{em:crofton}
Let $1\leq \ell<n$ and let $\varphi_1,\ldots,\varphi_\ell$ be psh germs at $0\in\C^n$ with two-sided logarithmic bounds. Denote by $\MA_{0,H}$ the mixed mass at $0$ on an $\ell$-dimensional linear subspace $H$. Then for almost every $H$, we have
\begin{equation}\label{p1:linear}
 \MA_{0,H}(\varphi_1|_H,\ldots,\varphi_\ell|_H)
   =\MAzero(\varphi_1,\ldots,\varphi_\ell,g^{[n-\ell]}).
\end{equation}
\end{lemma}
\begin{proof}
After a dilation we may suppose that the $\varphi_i$ are defined near the closed unit ball $\overline B$. Take $a$ sufficiently large and then $b$ sufficiently large. Replacing each $\varphi_i$ by $\max(\varphi_i-b,ag)$, we have $\varphi_i=ag$ near $\partial B$ without changing the masses at $0$ on $B$ or on any section.

Let $S$ be the unit sphere of linear forms on $\C^n$. For $1\leq j\leq n-\ell$ take probability measures $d\rho_j$ on $S$ with arbitrary smooth densities and put
\[
 w_j(z)=\int_S\log|\eta_j(z)|\,d\rho_j(\eta_j),\qquad
 H=\bigcap_{j=1}^{n-\ell}\ker\eta_j .
\]
As in the proof of \eqref{eq:analytic-slice}, $w_j=g+O(1)$, the $w_j$ are smooth off $0$ and, by the Poincar\'e--Lelong formula and Fubini's theorem,
\[
 \bigwedge_{j=1}^{n-\ell}dd^cw_j
 =\int_{S^{n-\ell}}[H]\,\prod_{j=1}^{n-\ell}d\rho_j(\eta_j)
 \quad\text{on } B\setminus\{0\}.
\]
The trivial extension is closed by \cite{EM84}. By the support theorem the equality holds on $B$ since $n-\ell<n$.

On $B\setminus\{0\}$ we may take the wedge product with $\bigwedge_{i=1}^\ell dd^c\varphi_i$. We use smooth decreasing approximations. The \mbox{Chern--Levine--Nirenberg} inequalities give local mass bounds uniform in $H$. By exhaustion, the mass off $0$ on $B$ is the average of the masses off $0$ on $H\cap B$.

\newpage
The total mass is $a^\ell$ in both cases. In fact, by Stokes' formula we may replace all $\varphi_i$ by $ag$ in computing the total masses. This follows first for bounded truncations agreeing near the boundary and then by decreasing continuity. On $B\setminus\{0\}$ the forms $dd^cg$ and $dd^cw_j$ are pullbacks from $\mathbb P^{n-1}$, so their product of degree $n$ vanishes there. At $0$ we use $w_j=g+O(1)$ and mixed comparison. On $H$ we have $(dd^c(g|_H))^\ell=\delta_0$.

Subtracting the masses off $0$, we get
\[
 \int_{S^{n-\ell}}\MA_{0,H}(\varphi_1|_H,\ldots,\varphi_\ell|_H)
    \prod_{j=1}^{n-\ell}d\rho_j(\eta_j)
 =\MAzero(\varphi_1,\ldots,\varphi_\ell,g^{[n-\ell]}).
\]
Since the densities are arbitrary, testing against products of smooth functions gives \eqref{p1:linear} for almost all tuples of forms. The image of the product of the normalized surface measures under $(\eta_1,\ldots,\eta_{n-\ell})\mapsto H$ is the invariant probability measure on the Grassmannian.
\end{proof}

\subsubsection{Convex sets associated with psh functions}\label{sec:dg-flag}

\phantomsection\label{notation:discr}%
Let $\rho:Y\to\mathbb C^n$ be a smooth modification and $E$ a prime divisor on $Y$ with $\rho(E)=\{0\}$. We write $\nu_E(u)$ for the generic Lelong number of $u\circ\rho$ along $E$, that is, the value of $\nu(u\circ\rho,y)$ outside a countable union of proper analytic subsets of $E$. Denote by $\ord_E$ the order of vanishing along $E$, taking the minimum over generators for an ideal. In particular, $\nu_E(g)=\ord_E(\m)$. We denote the Jacobian determinant of $\rho$ in local coordinates by $\operatorname{Jac}\rho$. For $\nu=\ord_E/\ord_E(\m)$ we write $\nu(u)=\nu_E(u)/\ord_E(\m)$ and define the log discrepancy by $A_{\C^n}(\nu)=(1+\ord_E\operatorname{Jac}\rho)/\ord_E(\m)$.

Let $\varphi$ be psh near $0\in\C^m$, $m\geq2$, and let $c>0$. If $e^{-2c\varphi}$ is integrable near zero on $\{z_1=0\}$, then
\begin{equation}\label{inverse}
 |z_1|^{-2b}e^{-2c\varphi}\in L^1_{\rm loc}(0)
                        \qquad(b<1).
\end{equation}
Indeed, as in \eqref{eq:weighted-hyperplane-restriction}, take an integer $\ell\geq1$ with $b\leq1-1/\ell$. Extend $1$ by \cite{OT87} after the substitution $z_1=\zeta^\ell$. The extension is nonzero near $0$, so changing variables back gives \eqref{inverse}.

We use the notation of Section~\ref{sec:facet-formula} for $\Delta$, $\covol$ and $h_Q$. We write $\one=(1,\ldots,1)$ in the dimension under consideration.

\begin{lemma}\label{dg:subtract}
Let $v,\varphi,\psi\leq0$ be psh functions on a ball centered at $0$, bounded below near $0$ by a multiple of $g$ up to an additive constant and locally bounded elsewhere. If $v\leq\varphi+\psi$, then
\[
 e_n(P(v-\varphi,0))\leq e_n(v)-e_n(\varphi+\psi)+e_n(\psi).
\]
\end{lemma}
\begin{proof}
As in the proof of Lemma~\ref{metric:env}, put
\[
 v^{(k)}=\max(v,\varphi+\psi-k),\qquad w^{(k)}=P(v^{(k)}-\varphi,0).
\]
Then $\psi-k\leq w^{(k)}\leq\psi$ and $w^{(k)}\geq v$. By \cite[Corollary~2.10]{ACLR25},
\[
 \mu_{\rm r}(w^{(k)})\leq\mu_{\rm r}(v^{(k)}).
\]
Moreover, $e_n(w^{(k)})=e_n(\psi)$ and $e_n(v^{(k)})=e_n(\varphi+\psi)$. Hence
\[
 \mu(w^{(k)})+e_n(\varphi+\psi)\delta_0
 \leq \mu(v^{(k)})+e_n(\psi)\delta_0.
\]
Since $v^{(k)}\downarrow v$, the decreasing limit of $w^{(k)}$ is admissible for $P(v-\varphi,0)$ and dominates it. Hence $w^{(k)}\downarrow P(v-\varphi,0)$. By continuity under decreasing limits in $\mathcal E$, we obtain
\[
 \mu(P(v-\varphi,0))+e_n(\varphi+\psi)\delta_0
 \leq\mu(v)+e_n(\psi)\delta_0.
\]
Taking the masses at $0$ gives the assertion.
\end{proof}

\newpage
\begin{lemma}\label{dg:variation}
Let $u$ be psh on the unit ball $B\subset\C^n$, $n\geq2$, such that $bg\leq u\leq0$ for some $b>0$. For $s\geq0$, we have
\[
 P(u-sg,0)=\left(\sup\{v\in\PSH^-(B):v+sg\leq u\}\right)^* .
\]
Then
\[
 e_n(u)=n\int_0^b e_{n-1}(P(u-sg,0))\,ds.
\]
\end{lemma}
\begin{proof}
The inequality $P(u-sg,0)+sg\leq u$ holds outside a pluripolar set and hence everywhere. We have $u\leq P(u-sg,0)\leq0$, $P(u,0)=u$ and $P(u-bg,0)=0$. Fix $s\geq0$ and $h>0$. Put $v=P(u-sg,0)$ and $w=P(u-(s+h)g,0)$. Then
\[
 w+hg\leq v\leq w,\qquad w=P(v-hg,0).
\]
Indeed, $w+hg$ is admissible for $P(u-sg,0)$. Conversely, if $\psi\leq0$ is psh and $\psi+hg\leq v$, then $\psi+(s+h)g\leq v+sg\leq u$. Replace the factors of $e_n(v)$ successively by $w$. Since $w+hg\leq v\leq w$, comparison and multilinearity show that each replacement decreases the mass by at most $h e_{n-1}(v)$. Thus
\[
 0\leq e_n(v)-e_n(w)\leq nh e_{n-1}(v)\leq nh b^{n-1}.
\]

If $d=e_1(v)>0$, then $v\leq d\cdot g$ by convexity of the radial maximum in the logarithm of the radius. For $0<h<d$, we have $v\leq(1-h/d)v+hg$. By Lemma~\ref{dg:subtract} with $\varphi=hg$, we get
\[
 e_n(v)-e_n(w)\geq e_n((1-h/d)v+hg)-(1-h/d)^n e_n(v)
 \geq nh(1-h/d)^{n-1}e_{n-1}(v).
\]
If $d=0$, comparison with $bg$ in all but one factor gives $e_n(v)=e_{n-1}(v)=0$. Consequently,
\[
 \lim_{h\to0^+}\frac{e_n(P(u-sg,0))-e_n(P(u-(s+h)g,0))}{h}
 =ne_{n-1}(P(u-sg,0)).
\]
Since $s\mapsto e_n(P(u-sg,0))$ is Lipschitz on $[0,b]$, integration gives the assertion.
\end{proof}
\medskip
\noindent\emph{Volumes of level sets.}
In $\C^m$ consider Borel sets $K_R$ along a sequence $R\to\infty$ with
\[
 g=-R+o(R)\quad\text{uniformly on }K_R,\qquad
 |K_R|=\exp(-2\delta R+o(R)),\quad \delta<\infty.
\]
Thus $\delta\geq m$. Put
\[
 \rho_K(v)=\liminf_{R\to\infty}\inf_{K_R}(-v/R).
\]
We have $\rho_K(g)=1$, $\rho_K(v)\geq e_1(v)$,
$\rho_K(\max(v,w))=\min(\rho_K(v),\rho_K(w))$ and
$\rho_K(v+w)\geq\rho_K(v)+\rho_K(w)$. Integrating on $K_R$ for $0<c<c_{x-m}(v)$ gives
\[
 c\,\rho_K(v)\leq\delta+x-m\qquad(x>0).
\]
In particular $\rho_K(v)=0$ if $e_1(v)=0$, by Skoda's integrability theorem.

Suppose $ag\leq v\leq d\cdot g+O(1)$ near zero, $a\geq d>0$. For $r>0$, summation over the sets $\{j<-v\leq j+1\}$ in a fixed small ball gives
\[
 c_{r-m}(v)=\liminf_{j\to\infty}
 \frac{-1}{2j}\log\int_{\{j<-v\leq j+1\}}\|z\|^{2(r-m)}\,dV_{2m}.
\]
Along a sequence realizing this lower limit, divide the range of $-g$ into intervals of length $\sqrt j$. One of the $O(\sqrt j)$ intervals carries at least the corresponding fraction of the weighted integral. Passing to a subsequence gives $-g=\alpha j+o(j)$ there, with $1/a\leq\alpha\leq1/d$. For $R=\alpha j$ the retained sets satisfy
\[
 \rho_K(v)=1/\alpha,\qquad
 \delta=m-r+c_{r-m}(v)/\alpha .
\]
Indeed $-v=j+O(1)$ on the sets and the weight there is $\exp(-2(r-m)R+o(R))$.

Let $e_1(u)>0$, $\widehat e_m(u)<\infty$ and $\chi_u(x)=c_{x-m}(u)$. If $\chi_u$ is differentiable at $r>0$, take $a=1/\chi_u'(r)$ and $v=\max(u,ag)$. By \eqref{eq:tangent-cutoff}, $c_{r-m}(v)=\chi_u(r)$. Since $u\leq v$, we have $\rho_K(u)\geq1/\alpha$. Integration at $r$ gives $\rho_K(u)\chi_u(r)\leq\delta+r-m=\chi_u(r)/\alpha$, hence equality. Thus $\chi_u(x)\leq\alpha(\delta+x-m)$ with equality at $r$, so $\alpha=\chi_u'(r)$. We have proved that the sets may be chosen with
\[
 \rho_K(u)=a,\qquad \delta=m-r+a\chi_u(r).
\]
For $m=1$ one may always use round annuli of radii $e^{-R}$ and $2e^{-R}$, since $c_{x-1}(u)=x/e_1(u)$.

A given divisor in the notation above also gives such sets. In a small coordinate polydisc about a general smooth point of $E=\{s=0\}$ take the image under $\rho$ of $e^{-R/\ell}<|s|<2e^{-R/\ell}$, where $\ell=\ord_E\m$. There $\|\rho\|\asymp |s|^\ell$ and $|\operatorname{Jac}\rho|\asymp |s|^{\ord_E\operatorname{Jac}\rho}$. The change of variables formula gives $\delta=A_{\C^m}(\nu)$. Moreover $\rho_K(v)\geq\nu(v)$ since $v\circ\rho-\nu_E(v)\log|s|$ is locally bounded above, by the one-variable maximum principle on the normal discs. Indeed, the order on each normal disc is at least the ambient Lelong number at its center, which is at least the generic value. The bound on the outer circles is uniform. For a holomorphic germ $f\ne0$ the leading coefficient of $f\circ\rho$ in $s$ is nonzero on an open set of tangential variables. Thus $\rho_K(\log|f|)=\nu(f)$.

\begin{lemma}\label{dg:flag}
Let $\mathcal U$ be a countable family of psh functions on the unit ball in $\C^n$ such that $bg\leq u\leq0$ for $u\in\mathcal U$, where $b>0$ may depend on $u$. Let a countable family of sequences $K_R$ as above be given, with $\delta=1$ if $n=1$. For each $u\in\mathcal U$, there is a closed convex set $Q(u)\subset\R_+^n$ such that $b\Delta\subset Q(u)$, $Q(u)+\R_+^n=Q(u)$ and
\begin{equation}\label{dg:sections}
 j!\,\covol\big(Q(u)\cap\R_+^j\big)=e_j(u)\qquad(1\leq j\leq n).
\end{equation}
Here $\R_+^j$ is identified with the first $j$ coordinate directions in $\R_+^n$ and the covolume is taken in $\R_+^j$. If $x\in Q(u)$, $i<j$ and $0\leq a\leq x_j$, then
\[
 x+a(\mathbf e_i-\mathbf e_j)\in Q(u),
\]
where $\mathbf e_i$ denotes the $i$th coordinate vector. We have $Q(cg)=c\Delta$ for $c>0$, $Q(0)=\R_+^n$ and, for $u,v,w\in\mathcal U$ and $\lambda,\tau\geq0$,
\begin{equation}\label{dg:inclusion}
 w\geq\lambda u+\tau v\quad\Longrightarrow\quad
 Q(w)\supset\lambda Q(u)+\tau Q(v).
\end{equation}
For each sequence there is a vector $y$, independent of $u$, such that
\begin{equation}\label{dg:normal}
 y_1\geq\cdots\geq y_n=1,\quad \sum_{i=1}^n y_i= \delta,\quad
 h_{Q(u)}(y)\geq\rho_K(u)\qquad(u\in\mathcal U).
\end{equation}
Moreover, with $S_y$ as in \eqref{em:feas}, for each $u\in\mathcal U$ with $e_1(u)>0$,
\begin{equation}\label{dg:prefix}
 S_y(x)\geq\rho_K(u)c_{x-n}(u)\qquad(x>0).
\end{equation}
If $n\geq2$, for almost every unit linear form $\eta$ we may pass in each sequence to a subsequence and retain subsets of relative volume $1-o(1)$ on which $\log|\eta|=-R+o(R)$ uniformly. After fixing $H=\ker\eta$ and these subsets, one may prescribe for each sequence countably many pairs $(\psi,b)$, where $b>0$, $\psi$ is a negative psh germ, $\psi|_H$ has an isolated analytic singularity and $\psi\leq-bR+o(R)$ on the retained subsets. The diagrams and vectors can then be chosen so that, for the same $y$ in \eqref{dg:normal},
\[
 h_{Q_H(\psi|_H)}(y_1,\ldots,y_{n-1})\geq b
\]
for every pair prescribed for that sequence. The diagrams on $H$ satisfy \eqref{dg:sections} in dimension $n-1$ and are common to all the sequences.

In particular, for a countable family of normalized divisorial valuations we may replace $\delta,\rho_K(u)$ by $A_{\C^n}(\nu),\nu(u)$, respectively.
\end{lemma}
\begin{proof}
We proceed by induction on $n$. For $n=1$ take $Q(u)=[e_1(u),\infty)$ and $y_1=1$. The preceding integral estimate gives $\rho_K(u)=e_1(u)$, and $c_{x-1}(u)=x/e_1(u)$ when $e_1(u)>0$.

For $n\geq2$ include in $\mathcal U$ all nonnegative rational multiples of $g$. For almost every hyperplane $H$ through $0$ we have
\[
 e_j(P(u-sg,0)|_H)=e_j(P(u-sg,0))
 \qquad(1\leq j<n,\ u\in\mathcal U,\ s\in\mathbb Q\cap[0,\infty)).
\]
This follows from \eqref{p1:linear}, applied with $j$ factors equal to $P(u-sg,0)$ and the remaining factors equal to $g$. If the Lelong number vanishes, we first add $g$ and use multilinearity. Moreover, by integration in polar coordinates and averaging over the hyperplanes, we may assume that
\[
 c_{x-n+1}(u|_H)\geq c_{x-n}(u)\qquad(0<x\leq n-1,\ u\in\mathcal U).
\]
Indeed, it suffices to consider rational $x$ and rational exponents in the integrability condition and then use continuity in $x$.

In each sequence take a subsequence with $\sum_R e^{-2\sqrt R}<\infty$. For the invariant probability measure on the unit forms, Tonelli's theorem gives
\[
 \int_{\|\eta\|=1}\sum_R
 \frac{|\{z\in K_R:|\eta(z)|<e^{-\sqrt R}\|z\|\}|}{|K_R|}\,d\eta
 \leq C_n\sum_R e^{-2\sqrt R}<\infty .
\]
For almost every $\eta$ these relative volumes tend to zero in every sequence and $H=\ker\eta$ satisfies the preceding restriction properties. Discarding the exceptional sets gives $\log|\eta|=-R+o(R)$ uniformly, preserves $\delta$ and can only increase the rates. We retain the original $\rho_K$.

For each prescribed restriction $\psi|_H$ choose a common representative on the unit ball of $H$ for all sequences. Since the analytic singularity is isolated, $\psi|_H\geq Ag|_H-O(1)$ near $0$ for $A$ sufficiently large. On a small ball take $\max(\psi|_H-C,Ag|_H)$ with $C$ so large that the maximum equals $Ag|_H$ near the boundary, and extend it by $Ag|_H$. This changes the germ by $O(1)$.

For each sequence add to the prescribed pairs $(\psi,b)$ the pairs
\[
 \big(P(u-sg,0),\rho_K(u)-s\big),\qquad
 u\in\mathcal U,\quad s\in\mathbb Q,\quad 0\leq s<\rho_K(u).
\]
Since $P(u-sg,0)+sg\leq u$, every pair in this list satisfies $\psi\leq-bR+o(R)$ on the retained sets. For any nonempty finite sublist put
\[
 \varphi=\max\left(g,\max_{(\psi,b)}\psi/b\right).
\]
Then $\varphi\leq-R+o(R)$ on these sets. For $0<c<c_0(\varphi|_H)$ and $0<\beta<1$, the integrand in \eqref{inverse} with $z_1=\eta$ is at least $\exp(2(c+\beta)R+o(R))$ there. Hence $c+\beta\leq\delta$ and $c_0(\varphi|_H)\leq\delta-1$. By Skoda's theorem $e_1(\varphi|_H)>0$. Since $\varphi|_H\geq g|_H$, the level set construction at $r=n-1$ gives a sequence $K'$ on $H$ with volume exponent $c_0(\varphi|_H)\rho_{K'}(\varphi|_H)$ and $0<\rho_{K'}(\varphi|_H)\leq1$. For $n=2$ take round annuli.

Exhaust each list by increasing finite sublists. Apply induction on $H$ simultaneously to all the resulting sequences $K'$, the chosen representatives of the prescribed restrictions and the functions $P(u-sg,0)|_H$ for $u\in\mathcal U$ and all rational $s\geq0$. Put
\[
 Q(u)=\overline{\bigcup_{s\in\mathbb Q,\ s\geq0}
 Q_H(P(u-sg,0)|_H)\times\{s\}} .
\]
For nonnegative rational $s,t$ we have $P(u-tg,0)+(t-s)_+g\leq P(u-sg,0)$. Hence by \eqref{dg:inclusion} on $H$,
\[
 Q_H(P(u-tg,0)|_H)+(t-s)_+\mathbf e_i
 \subset Q_H(P(u-sg,0)|_H)\qquad(1\leq i<n).
\]
Since the set on the right is closed and the translation tends to zero as $t\to s$, this set is exactly the section of $Q(u)$ at height $s$. The inclusion gives monotonicity for $t\leq s$ and the transfer from the last coordinate to the $i$th for $t\geq s$. The corresponding properties in the first $n-1$ coordinates hold by induction. Passing to the closure gives all the transfers and $Q(u)+\R_+^n=Q(u)$.

If $w\geq\lambda u+\tau v$ and $\lambda,\tau,s,t$ are nonnegative rationals, then
\[
 P(w-(\lambda s+\tau t)g,0)\geq\lambda P(u-sg,0)+\tau P(v-tg,0)
\]
by the definition of the envelope. By induction and closure, we obtain \eqref{dg:inclusion} for rational coefficients. This implies convexity by taking $u=v=w$ and $\lambda+\tau=1$. For real coefficients, approximate $\lambda,\tau$ from above by rationals and use $u,v\leq0$ and closedness of $Q(w)$. Since $P(cg-sg,0)=(c-s)_+g$, we get the asserted formulas for radial functions. Comparison with rational multiples of $g$ gives $b\Delta\subset Q(u)$.

The section at height zero gives \eqref{dg:sections} for $j<n$. The covolume of the section at height $s$ equals $e_{n-1}(P(u-sg,0))/(n-1)!$ for rational $s$, hence almost everywhere by monotonicity. By Fubini's theorem and Lemma~\ref{dg:variation},
\[
 n!\covol(Q(u))=n\int_0^b e_{n-1}(P(u-sg,0))\,ds=e_n(u),
\]
since $P(u-sg,0)=0$ for $s\geq b$.

For each $K'$ divide the vector given by induction by $\rho_{K'}(\varphi|_H)$. The resulting vector $y'$ satisfies
\[
 y'_1\geq\cdots\geq y'_{n-1}\geq1,\qquad
 \sum_{i=1}^{n-1} y'_i=c_0(\varphi|_H)\leq\delta-1 .
\]
For every pair in the sublist we have $\psi\leq b\varphi$ near $0$. Since bounded changes preserve the rates, \eqref{dg:normal} on $H$ gives
\[
 h_{Q_H(\psi|_H)}(y')\geq
 \frac{\rho_{K'}(\psi|_H)}{\rho_{K'}(\varphi|_H)}\geq b .
\]
If $e_1(u)>0$, the pair $(u,\rho_K(u))$ corresponding to $s=0$ occurs eventually. By \eqref{dg:prefix} on $H$,
\[
 S_{y'}(x)\geq\frac{\rho_{K'}(u|_H)}{\rho_{K'}(\varphi|_H)}c_{x-n+1}(u|_H)
       \geq\rho_K(u)c_{x-n}(u)\qquad(0<x\leq n-1).
\]
For each original sequence pass to a convergent subsequence of these vectors. Append $1$ to the limit and increase the first coordinate to make the sum $\delta$. Each pair occurs eventually. The diagrams are fixed and their lower support functions are continuous on the positive orthant and nondecreasing in each coordinate. Thus the support bound holds for every pair with $y'=(y_1,\ldots,y_{n-1})$. In particular,
\[
 h_{Q_H(P(u-sg,0)|_H)}(y')+s\geq\rho_K(u)
\]
for all nonnegative rational $s$, trivially if $s\geq\rho_K(u)$. This gives \eqref{dg:normal} by the definition of $Q(u)$. The inequalities for $S_{y'}$ pass to the limit on $(0,n-1]$. For $x\geq n-1$, $S_y(x)=\delta+x-n$, so integration on the original sets gives the rest of \eqref{dg:prefix}. The last assertion follows from the coordinate tubes above.
\end{proof}

\newpage
\begin{lemma}\label{em:top}
Let $u$ be a psh germ at $0\in\C^m$ with $e_1(u)>0$ and $\widehat e_m(u)<\infty$. Put $\chi_u(x)=c_{x-m}(u)$ for $x>0$ and $\chi_u(0)=0$. Given a nonempty countable set of points $r>0$ of differentiability of $\chi_u$, there exists a family $\mathcal W_m=(w(r))$ satisfying \eqref{em:feas} with $\chi_m$ replaced by $\chi_u$ such that
\begin{equation}\label{em:sectionbound}
 i!\covol\big(P(\mathcal W_m)\cap\R_+^i\big)\leq\widehat e_i(u),
 \qquad 1\leq i\leq m.
\end{equation}
One may also include any countable set of left or right tangents at positive points.
\end{lemma}
\begin{proof}
After a dilation and subtraction of a constant suppose $u\leq0$ on the unit ball. For each $r$ take the sets constructed before Lemma~\ref{dg:flag} with $a=1/\chi_u'(r)$, $\rho_K(u)=a$ and $\delta=m-r+a\chi_u(r)$. Apply that lemma simultaneously to these sequences and to $\max(u,bg)$ for all positive integers $b$. We may include countably many auxiliary psh functions $\varphi$ with $cg\leq\varphi\leq0$, where $c>0$ may depend on $\varphi$. Put $w=w(r)=y/a$. Since $\rho_K(\max(u,bg))=\min(a,b)$, taking $b\geq a$ in \eqref{dg:prefix} gives $S_w(x)\geq c_{x-m}(\max(u,bg))\geq\chi_u(x)$. Moreover
\[
 \sum_i w_i+(x-m)w_m=\frac{\delta+x-m}{a}
 =\chi_u(r)+(x-r)\chi_u'(r).
\]
This gives \eqref{em:feas}. By \eqref{dg:normal},
\begin{equation}\label{em:aux}
 h_{Q(\varphi)}(w)\geq\rho_K(\varphi)/a,\qquad
 h_{Q(\max(u,bg))}(w)\geq\min(1,bw_m)\quad(b=1,2,\ldots).
\end{equation}
For a one-sided tangent we include a sequence of points of differentiability tending to the point of tangency from the corresponding side and take a limit of the associated vectors. The second inequality of \eqref{em:aux} still holds.

If $\xi\in\R_+^m\setminus P(\mathcal W_m)$, choose $w\in\mathcal W_m$ with $\langle w,\xi\rangle<1$. By \eqref{em:aux}, $\xi\notin Q(\max(u,bg))$ for every integer $b$ with $bw_m\geq1$. Applying Fatou's lemma to the characteristic functions of the complements in $\R_+^i$ and using \eqref{dg:sections} and \eqref{eq:integer-single}, we get
\[
 i!\covol\big(P(\mathcal W_m)\cap\R_+^i\big)
 \leq\liminf_{b\to\infty}e_i(\max(u,bg))=\widehat e_i(u),
 \qquad 1\leq i\leq m.
\]
\end{proof}

\subsubsection{Restriction and extension of indicators}

\begin{lemma}\label{em:section}
Let $u$ have two-sided logarithmic bounds near $0\in\C^n$. For $2\leq m<n$ and almost every $m$-dimensional linear subspace $H$, we have
\[
 c_{x-m}(u|_H)=c_{x-n}(u)\quad(0<x\leq m),\qquad
 e_t(u|_H)=e_t(u)\quad(0\leq t\leq m).
\]
\end{lemma}
\begin{proof}
Integration in polar coordinates and averaging over $H$ give $c_{x-m}(u|_H)\geq c_{x-n}(u)$ for almost every $H$, first for rational $x$ and then for every $0<x\leq m$ by continuity. Conversely, let $0<c<c_{x-m}(u|_H)$ and put $v=cu+(m-x)g$. Since $0<x\leq m$, $v$ is psh and \eqref{eq:sectional-threshold} gives $c_{m-n}(v)\geq c_0(v|_H)\geq1$. Hence
\[
 \lambda c\leq c_{m-n-\lambda(m-x)}(u)\qquad(0<\lambda<1).
\]
Letting $\lambda\uparrow1$ gives $c\leq c_{x-n}(u)$ by continuity.

For $0\leq j<m$ apply \eqref{p1:linear} with $j$ arguments equal to $u$, one equal to $v_\theta(u)$ and $m-j-1$ equal to $g$, for all rational $\theta\in[0,1]$. These functions have two-sided logarithmic bounds and $v_\theta(u)|_H=v_\theta(u|_H)$. By Lemma~\ref{mass:row} the masses are continuous in $\theta$. This proves the second equality.
\end{proof}

\newpage
Suppose that $c_{x-n}(u)=\chi(x)$ for all $x>0$ and $u\in\mathcal E_{\rm loc}$. For $2\leq m<n$ set $a=1/\chi'_-(m)$. By \eqref{eq:tangent-cutoff} and Lemma~\ref{em:section}, for almost every $m$-plane $H$ through $0$, we have
\begin{equation}\label{em:cut}
\begin{aligned}
 c_{x-m}(\max(u,ag)|_H)&=\chi_m(x) &&(x>0),\\
 e_t(\max(u,ag)|_H)&=e_t(\max(u,ag))\leq e_t(u) &&(0\leq t\leq m).
\end{aligned}
\end{equation}
Indeed the first equality holds for $x\leq m$. For $x>m$ concavity gives the upper bound by the left tangent at $m$. The reverse inequality follows from $\max(u,ag)|_H\geq ag|_H$ by multiplying the integrand at $m$ by $\|z\|^{2(x-m)}e^{-2(x-m)\max(u,ag)/a}\leq1$.

\begin{lemma}\label{em:coordinate}
Let $P\subset\R_+^m$ be a closed convex set of finite covolume with $P+\R_+^m=P$. Assume that transferring any part of a coordinate of a point of $P$ to an earlier coordinate gives another point of $P$. In particular, this holds for $P(\mathcal W_m)$ when $w_1\geq\cdots\geq w_m>0$ for all $w\in\mathcal W_m$. Put $Q_i=P\cap\R_+^i$ for $1\leq i\leq m$. Then
\[
 e_i(\varphi_P)=i!\covol(Q_i)\qquad(1\leq i\leq m).
\]
Moreover, $e_t(\varphi_P)=e_t(\varphi_{Q_i})$ for $2\leq i<m$ and $0\leq t\leq i$.
\end{lemma}
\begin{proof}
The formula for $i=m$ follows from Section~\ref{sec:facet-formula}. For $i=1$ we have $e_1(\varphi_P)=h_P(\one)=\covol(Q_1)$, since moving all the coordinates of any point of $P$ to the first coordinate gives another point of $P$.

Let $2\leq i<m$. We may assume $P\ne\R_+^m$. Choose an $i$-plane $z''=Az'$ for which Lemma~\ref{em:section} holds for $\max(\varphi_P,bg)$ for every positive integer $b$, with $\|A\|_{\infty\to\infty}<1$ and no zero row. The last two conditions define a nonempty open set, and the lemma applies on a set of full measure for each $b$. We claim that
\[
 \varphi_P(z',Az')=\varphi_{Q_i}(z').
\]
Indeed, choose $j\leq i$ with $|z_j|=\|z'\|_\infty$. For $\xi\in P$, transferring the last $m-i$ coordinates to the $j$th gives a point of $Q_i$ and can only increase $\sum_{k=1}^m\xi_k\log|z_k|$. The reverse inequality follows from $Q_i\times\{0\}\subset P$. The equality extends across the hyperplanes $z_j=0$ and $(Az')_k=0$ by upper semicontinuous regularization.

Since $g(z',Az')=\log\|z'\|+O(1)$, Lemma~\ref{em:section} and invariance under bounded changes and linear isomorphisms give
\[
 e_t(\max(\varphi_P,bg))=e_t(\max(\varphi_{Q_i},bg))\qquad(0\leq t\leq i).
\]
The diagram $(Q_i)_b=\overline{\conv}(Q_i\cup b\Delta)$ decreases to $Q_i$. Indeed, for $\xi\in\R_+^i\setminus Q_i$ separation gives $y\in\R_+^i$ with $\langle\xi,y\rangle<h_{Q_i}(y)$. Adding a small positive multiple of $\one$ to $y$, we may assume $y>0$. Then $h_{b\Delta}(y)=b\min_j y_j\to\infty$, so $\xi\notin(Q_i)_b$ for large $b$. Taking $t=i$ and letting $b\to\infty$, we get
\[
 i!\covol(Q_i)=\lim_{b\to\infty}i!\covol((Q_i)_b)=e_i(\varphi_P)<\infty,
\]
since $i<m$. Thus $\varphi_{Q_i}\in\mathcal F(\mathbb D^i)$, and passage to the limit for $t<i$ gives the remaining equalities.
\end{proof}

\begin{corollary}\label{em:domination}
Let $u$ be a psh germ at $0\in\C^n$ with $e_1(u)>0$ and $\widehat e_n(u)<\infty$. There exists a toric indicator $v\in\mathcal F(\mathbb D^n)$ such that
\[
 c_s(v)=c_s(u)\quad(s>-n),\qquad
 e_j(v)\leq\widehat e_j(u)\quad(1\leq j\leq n).
\]
\end{corollary}
\begin{proof}
Apply Lemma~\ref{em:top} with $m=n$ to a countable dense set of points of differentiability of $x\mapsto c_{x-n}(u)$ in $(0,\infty)$. By \eqref{em:sectionbound}, $P=P(\mathcal W_n)$ has finite covolume. The infimum of the tangent lines at these points is $c_{x-n}(u)$. By Lemma~\ref{em:realize}, $c_s(\varphi_P)=c_s(u)$ for $s>-n$. By Lemma~\ref{em:coordinate} and \eqref{em:sectionbound},
\[
 e_j(\varphi_P)=j!\covol(P\cap\R_+^j)\leq\widehat e_j(u),\qquad 1\leq j\leq n.
\]
\end{proof}

\begin{lemma}\label{em:lift}
Let $2\leq m<n$, let $\mathcal W_m$ satisfy \eqref{em:feas} and put $P=P(\mathcal W_m)$. There exists a toric indicator $v\in\mathcal F(\mathbb D^n)$ such that
\[
 c_{x-n}(v)=\chi(x)\quad(x>0),\qquad
 e_t(v)=e_t(\varphi_P)\quad(0\leq t\leq m).
\]
\end{lemma}
\begin{proof}
We first extend each $w\in\mathcal W_m$ by adding $n-m$ coordinates equal to $w_m$. The function $S_w$ is unchanged and dominates $\chi$, since for $x\geq m$ it is the tangent line $L_r(x)$ associated with $w=w(r)$. Write $\beta=w(m)$ for the vector in $\R^m$ corresponding to $m$.

For each tangent line $c+bx$ at a point of differentiability of $\chi$ in $(m,\infty)$, we construct a vector $w\in\R^n$ with
\[
 \begin{gathered}
 w_1\geq\cdots\geq w_n=b,\qquad \sum_{i=1}^n w_i=c+nb,\qquad
 w_i\geq\beta_i\quad(1\leq i\leq m),\\
 S_w(x)\geq\chi(x)\quad(x\geq0).
 \end{gathered}
\]
When $b+c/(n-1)\geq\beta_1$, take
\[
 w=\left(b+\frac{c}{n-1},\ldots,b+\frac{c}{n-1},b\right).
\]
Indeed, $\beta_1\geq\chi(1)=1/d$, so $S_w(x)\geq x/d$ for $0\leq x\leq n-1$ and $S_w(x)=c+bx$ for $x\geq n-1$.

Otherwise take
\[
 w_i=\beta_i\quad(2\leq i\leq m),\qquad
 w_i=\max(b,\chi'_-(i))\quad(m<i<n),\qquad w_n=b,
\]
and choose $w_1$ so that $\sum_i w_i=c+nb$. Since $\beta_m=\chi'_-(m)\geq b$, we have $w_2\geq\cdots\geq w_n$. For $x\geq n-1$, $S_w(x)=c+bx\geq\chi(x)$. We proceed backwards on the intervals $[i-1,i]$, $m<i<n$. If $w_i=b$, all the following coordinates are equal to $b$, so $S_w(x)=c+bx$ on this interval. Otherwise, by concavity,
\[
 S_w(x)=S_w(i)+(x-i)\chi'_-(i)\geq\chi(i)+(x-i)\chi'_-(i)\geq\chi(x).
\]
Thus $S_w(m)\geq\chi(m)=\sum_{i=1}^m\beta_i$, which gives $w_1\geq\beta_1$. Hence $S_w\geq S_\beta\geq\chi$ on $[0,m]$.

Let $Q$ be the diagram in $\R_+^n$ defined by the extended vectors and by the new vectors for a countable dense set of points of differentiability in $(m,\infty)$. The coordinates of the extended vectors are bounded below by $\chi'_-(m)>0$. For the vectors corresponding to $b+c/(n-1)<\beta_1$, the slopes $b$ are bounded below by a positive constant, since $c\geq\chi(x)-bx$ for every $x>0$ and $\chi$ is unbounded. Thus the inequalities associated with these two families hold outside a bounded subset of $\R_+^n$.

For $\xi\in\R_+^n$ put $s=(\xi_1+\cdots+\xi_{n-1})/(n-1)$. If $s>0$, each remaining vector satisfies
\[
 \langle w,\xi\rangle=s\big(c+b(n-1+\xi_n/s)\big)\geq s\chi(n-1+\xi_n/s).
\]
By \eqref{eq:inverse-indicator-diagram} applied to $f|_{[-1,\infty)}$, the set where $s\chi(n-1+\xi_n/s)\geq1$ is precisely the diagram in that formula off the axis $s=0$. Indeed, the condition is automatic for $sf(-1)\geq1$ and otherwise reads $\xi_n\geq s(f^{-1}(1/s)+1)$. Thus the volume excluded by the remaining vectors is at most $J(f)/n!$. Hence $v=\varphi_Q\in\mathcal F(\mathbb D^n)$. Since the infimum of all the corresponding lines is $\chi$, Lemma~\ref{em:realize} gives $c_{x-n}(v)=\chi(x)$.

Since the new vectors satisfy $w_i\geq\beta_i$ for $1\leq i\leq m$ and $\beta\in\mathcal W_m$, we have
\[
 Q\cap(\R_+^m\times\{0\})=P\times\{0\}.
\]
By Lemma~\ref{em:coordinate}, we obtain $e_t(v)=e_t(\varphi_P)$ for $0\leq t\leq m$.
\end{proof}

\begin{proof}[Proof of Theorem~\ref{em:integer}]
Let $u\in\mathcal E_{\rm loc}$ satisfy $c_s(u)=f(s)$ for every $s>-n$. For $m=n$, apply Lemma~\ref{em:top} to $u$, and for $m<n$, to the restriction in \eqref{em:cut}. In both cases there is a family satisfying \eqref{em:feas} such that
\[
 \int_{\Sigma_m}\sup_{r\in D}\frac{1}{\langle w(r),y\rangle^m}\,d\omega_m(y)\leq\widehat e_m(u)\leq e_m(u).
\]

Conversely, let $\mathcal W_m$ satisfy \eqref{em:feas} and suppose that the integral in \eqref{em:formula} is finite. By \eqref{em:volume} it equals $e_m(\varphi_{P(\mathcal W_m)})$. Since $\chi_m(x)=\inf_{r\in D}L_r(x)$, Lemma~\ref{em:realize} gives
\[
 c_{x-m}(\varphi_{P(\mathcal W_m)})=\chi_m(x),\qquad x>0.
\]
When $m<n$, Lemma~\ref{em:lift} gives a toric indicator in dimension $n$ with the prescribed thresholds and the same mass of order $m$. Thus the three infima in \eqref{em:formula} coincide.

The constraints in \eqref{em:feas} are convex. So is the functional in \eqref{em:formula}, since $s\mapsto s^{-m}$ is convex on $(0,\infty)$. Exhaust $D$ and a countable dense subset of $[0,m]$ by increasing finite sets. At each step restrict $r$ and $x$ in \eqref{em:feas} and $r$ in \eqref{em:formula} to these sets. For each $r$ the ordered vectors with last coordinate $b_r>0$ and sum $L_r(m)$ form a compact set. Thus the finite problems are feasible by restriction and have continuous functionals on compact sets. Their minima increase and are bounded above by the infimum in \eqref{em:formula}.

By a diagonal argument the minimizing vectors converge along a subsequence for each $r\in D$. The limit family satisfies \eqref{em:feas} by continuity in $x$. For each $y\in\Sigma_m$ the supremum for this family is at most the lower limit of the finite maxima, since every fixed $r$ occurs eventually. Fatou's lemma shows that the family attains the infimum and that the finite minima converge to it.

If several points give the same tangent line, using one of their vectors at all these points cannot increase the integral. For piecewise affine $\chi_m$ with finitely many pieces the last assertion follows by linear interpolation.
\end{proof}

\begin{proof}[Proof of Theorem~\ref{thm:inverse-threshold}{\rm(ii)} for integer orders]
The assertion for $m=1$ follows from \eqref{eq:initial-threshold-linear} and the existence of an indicator with the prescribed thresholds. For $2\leq m\leq n$ the preceding proof gives a toric indicator attaining both infima. If $2\leq m<n$, \eqref{em:formula} depends only on $\chi|_{[0,m]}$, hence only on $f|_{(-n,m-n]}$. Take a minimizing indicator $v$ for $m=n$ and $w$ as in \cite[Corollary~1.2]{LX26} with $e_1(w)=0$ and $e_n(w)=1$. As in the proof of Corollary~\ref{cor:weighted-residual-bound}, we have $c_s(v+aw)=f(s)$ for $s>-n$ and $a\geq0$. By Lemma~\ref{lem:addition}, $e_n(v+aw)$ takes all values in $[e_{*,n}(f),\infty)$.
\end{proof}

Put
\[
 \mathcal P_t(f)=\exp\left(-\int_{-n}^{t-n}\log f'(s)\,ds\right),\qquad 0\leq t\leq n,
\]
where $f$ is a concave function on $(-n,+\infty)$ whose derivative is bounded above and below by positive constants almost everywhere on $(-n,0)$.

\newpage
\begin{corollary}\label{cor:diagonal-inverse}
Let $0<a_1\leq\cdots\leq a_n$. For $0\leq j<n$ put
\begin{equation}\label{eq:diagonal-inverse}
 f(s)=\sum_{i=1}^j\frac1{a_i}+\frac{n+s-j}{a_{j+1}}
 \qquad(j-n\leq s\leq j+1-n)
\end{equation}
and continue the last affine function to $[0,\infty)$. Then
\begin{gather*}
 e_{*,n}(f)=a_1\cdots a_n,\\
 \{e_n(u): u\in\mathcal E_{\rm loc},\ c_s(u)=f(s)\text{ for all }s>-n\}
 =[a_1\cdots a_n,\infty).
\end{gather*}
The germ $v(z)=\max_i a_i\log|z_i|$ minimizes all the regularized masses simultaneously among psh germs with $c_s(u)=f(s)$ for all $s>-n$ and $\widehat e_n(u)<\infty$.
\end{corollary}
\begin{proof}
Since $-v(e^{-y_1},\ldots,e^{-y_n})=\min_i a_i y_i$, by \eqref{em:toric} and homogeneity we have
\[
 c_s(v)=\inf\left\{\sum_i y_i+s\min_i y_i: y\in(0,\infty)^n,\ \min_i a_i y_i=1\right\}.
\]
For any such $y$ and $0\leq j\leq n$,
\[
 \sum_i y_i+(j-n)\min_i y_i\geq \sum_{i=1}^j y_i\geq\sum_{i=1}^j\frac1{a_i}.
\]
For $0\leq j<n$, taking $y_i=\max(1/a_i,1/a_{j+1})$ gives equality both at $j$ and at $j+1$. Linear interpolation in $s$ gives \eqref{eq:diagonal-inverse}. For $s\geq0$ the infimum is attained at $y_i=1/a_i$. Thus $c_s(v)=f(s)$ for all $s>-n$. By Proposition~\ref{prop:diagonal},
\[
 e_{j+\theta}(v)=a_1\cdots a_j a_{j+1}^\theta
 =\mathcal P_{j+\theta}(f)\qquad(0\leq\theta\leq1).
\]
The assertion follows from Theorem~\ref{thm:real-thresholds} and the addition of a zero Lelong number pole as in the proof of Theorem~\ref{thm:inverse-threshold}.
\end{proof}

For the diagonal germ $v$ in Corollary~\ref{cor:diagonal-inverse}, \eqref{eq:diagonal-inverse}, Proposition~\ref{prop:diagonal} and the arithmetic--geometric mean inequality give
\[
 I_n(v)=a_n\left(\frac{n-1}{\sum_{j=1}^{n-1}1/a_j}\right)^{n-1}
 \leq a_1\cdots a_n=e_n(v),
\]
with equality if and only if $a_1=\cdots=a_{n-1}$.

For $0<d\leq a$ and $f(s)=\min((n+s)/d,1/d+(n+s-1)/a)$, $s>-n$, we get $e_{*,n}(f)=da^{n-1}$. For $d=1$, $a=2$ and $n\geq3$, the germ $\max(\log|z_1|,2g)$ gives
\[
 J(f)=2^n\left(\frac{n-1}{n}\right)^{n-1}<2^{n-1}=e_{*,n}(f).
\]

\begin{example}\label{ex:nonintegral-break}
Let $n=3$ and $f(s)=\min(s+3,(s+3)/2+3/4)$ for $s>-3$, with $f(-3)=0$. For this threshold function (Theorem~\ref{thm:inverse-threshold}{\rm(ii)}), we have
\[
 J(f)=\frac{128}{49}<\prod_{i=1}^3
     \big(f(i-3)-f(i-4)\big)^{-1}
 =\frac83<\mathcal P_3(f)=2\sqrt2<e_{*,3}(f)=\frac{29}9 .
\]
The last equality follows from the formula for $e_{*,t}(f)$ in Example~\ref{oc:example}.
\end{example}

\newpage
\subsubsection{The mixed masses of a minimizing sequence}\label{rig9:section}

\begin{theorem}\label{rig9:rigid}
Let $f$ be as in Theorem~\ref{em:integer}. Fix an integer $2\leq m\leq n$ and put $k=m-1$. The diagram $P(\mathcal W_m)$ of a minimizing family in \eqref{em:formula} is unique. Let $v$ be its indicator, extended to dimension $n$ as in Lemma~\ref{em:lift} if $m<n$. Assume that $u^{(j)}\in\mathcal E_{\rm loc}$, $c_s(u^{(j)})=f(s)$ for every $s>-n$~and
\[
 \lim_{j\to\infty}\widehat e_m(u^{(j)})=e_{*,m}(f).
\]
Then
\begin{align*}
 \lim_{j\to\infty}e_i(u^{(j)})&=e_i(v)\qquad(1\leq i<m,\ i\ \text{an integer}),\\
 \lim_{j\to\infty}T_k^{u^{(j)}}(c)&=T_k^v(c)\qquad(c>0),\\
 \lim_{j\to\infty}e_t(u^{(j)})&=e_t(v)\qquad(k\leq t<m).
\end{align*}
In particular, if $u$ realizes $f$ and $e_m(u)=e_{*,m}(f)$, then $e_i(u)=e_i(v)$ for $1\leq i\leq m$ and $\sigma_{m-1}^u{=}\sigma_{m-1}^v$.
\end{theorem}
\begin{proof}
Let $\varphi,\psi\in\mathcal E_{\rm loc}$ in dimension $m$ with $\varphi\leq\psi+O(1)$. We first show that
\begin{equation}\label{rig9:ordered}
\begin{split}
 0&\leq e_i(\varphi)-e_i(\psi)\leq i e_m(\varphi)^{(i-1)/m}\big(e_m(\varphi)-e_m(\psi)\big)^{1/m}\qquad(1\leq i\leq m),\\
 0&\leq T_k^\varphi(c)-T_k^\psi(c)\leq m e_m(\varphi)^{k/m}\big(e_m(\varphi)-e_m(\psi)\big)^{1/m}\qquad(c>0).
\end{split}
\end{equation}
The first estimate follows from the bound for the roots in the proof of Corollary~\ref{cor:strong-real} and the mean value theorem, since $e_i(\varphi)^{1/i}\leq e_m(\varphi)^{1/m}$. For the second we may assume $\varphi\leq\psi$. Then $\max(\varphi,cg)\leq\max(\psi,cg)$ and $\varphi+\max(\psi,cg)\leq\psi+\max(\varphi,cg)$. For $w_1,\ldots,w_{m-1}\in\mathcal E_{\rm loc}$, mixed comparison gives
\[
 0\leq\MAzero(\max(\varphi,cg)-\max(\psi,cg),w_1,\ldots,w_{m-1})
 \leq\MAzero(\varphi-\psi,w_1,\ldots,w_{m-1}).
\]
Replacing the $m$ factors in $T_k^\varphi(c)$ successively and applying Proposition~\ref{prop:mixed-comparison-rigidity} gives the second estimate, since all remaining factors have residual mass at most $e_m(\varphi)$.

\emph{Comparison of the diagrams.}
For a family satisfying \eqref{em:feas} with finite covolume write $\rho(y)=\sup_{r\in D}\langle w(r),y\rangle^{-1}$ on $\Sigma_m$. Let $\rho_0$ be the radial function of a minimizing diagram $P_0$. The arithmetic mean of the two families satisfies \eqref{em:feas} and its radial function is at most $\sqrt{\rho\rho_0}$. Hence
\[
 \int_{\Sigma_m}(\rho^{m/2}-\rho_0^{m/2})^2\,d\omega_m
 \leq \int_{\Sigma_m}\rho^m\,d\omega_m-e_{*,m}(f).
\]
This proves uniqueness since the diagrams are closed convex sets with nonempty interiors. For a \mbox{minimizing} sequence, $\|\rho^{m/2}\|_{L^2(d\omega_m)}$ is bounded. Factoring $\rho^m-\rho_0^m$ and applying the \mbox{Cauchy--Schwarz} inequality gives $\|\rho^m-\rho_0^m\|_{L^1(d\omega_m)}\to0$. The intersection of the two diagrams has radial function $\max(\rho,\rho_0)$, so its normalized covolume tends to $e_{*,m}(f)$. Applying \eqref{rig9:ordered} to the indicator of the intersection and to each of the two indicators, we get convergence of their integer masses and cutoff transforms. Lemma~\ref{em:lift} and Theorem~\ref{thm:intro-measures} show that the extension of $\varphi_{P_0}$ preserves these masses up to order $m$ and the measure $\sigma_k$.

\emph{Comparison with an arbitrary realization.}
Fix a realization $u$ of $f$ and put $M=\widehat e_m(u)$. After a dilation and addition of a constant we may assume that $u\leq0$ on the unit ball. For $m=n$ take $\varphi=u$ and $w_\ell=\max(u,\ell g)$ for positive integers $\ell$. For $m<n$ take $a=1/\chi'_-(m)$ and $\varphi=\max(u,ag)|_H$ as in \eqref{em:cut}. Put $w_\ell=\max(u,\ell g)|_H$, taking the $m$-plane $H$ general also for all integers $\ell>a$. In both cases
\[
 c_{x-m}(\varphi)=\chi_m(x),\qquad e_m(w_\ell)\leq M,\qquad
 e_i(w_\ell)\longrightarrow e_i(u)\quad(1\leq i<m).
\]
By Lemma~\ref{em:section} and \eqref{eq:cutoff-base}, $T_k^{w_\ell}(c)\to T_k^u(c)$ for every $c>0$.

For $c,h\in\mathbb Q$ with $c>0$ and $|h|<1$ put
\[
 w_\ell(h)=P\big(w_\ell+h\max(w_\ell,cg),0\big).
\]
For $h\geq0$ the obstacle is already psh and nonpositive. For $h<0$ we have $w_\ell\leq w_\ell(h)\leq0$. Since $w_\ell\leq(1+h)w_\ell-h\max(w_\ell,cg)$, Lemma~\ref{dg:subtract} and multilinearity give
\[
 e_m(w_\ell(h))\leq e_m(w_\ell)+mh(1+h)^kT_k^{w_\ell}(c)\qquad(-1<h<0).
\]
For $h<0$ we use $1-(1+h)^k\leq k|h|$ and $mk\leq2^m$. For $h\geq0$ we expand by multilinearity. Since each mixed mass is at most $e_m(w_\ell)\leq M$ by comparison, in both cases we get
\[
 e_m(w_\ell(h))\leq e_m(w_\ell)+mhT_k^{w_\ell}(c)+2^m h^2M\qquad(|h|<1).
\]

Apply Lemma~\ref{em:top} to $\varphi$, including simultaneously all $w_\ell(h)$ for the above choices of $\ell,c,h$. Each is bounded below by a multiple of $g$. The resulting family satisfies \eqref{em:feas} and its indicator $v_u$ in dimension $m$ satisfies
\[
 e_{*,m}(f)\leq e_m(v_u)\leq M.
\]
Let $v'$ be the indicator of a finite nonempty subfamily. For every vector $\xi$ of this subfamily and $\ell\xi_m>1$, we have
\begin{equation}\label{rig9:normal}
 h_{Q(w_\ell(h))}(\xi)\geq1+h\min(1,c\xi_m)\qquad(-1<h<1,\ h\in\mathbb Q).
\end{equation}
Indeed, at a point of differentiability take the sets in \eqref{em:aux} with $\rho_K(\varphi)=1/\xi_m$. On these sets $w_\ell\leq\max(\varphi,\ell g)\leq-R/\xi_m+o(R)$. Since $t\mapsto t+h\max(t,cg)$ is increasing,
\[
 w_\ell(h)\leq w_\ell+h\max(w_\ell,cg)
 \leq-\big(1/\xi_m+h\min(1/\xi_m,c)\big)R+o(R).
\]
Now \eqref{rig9:normal} follows from \eqref{em:aux}. For a one-sided tangent the strict inequality $\ell\xi_m>1$ persists along the approximating sequence, so the assertion follows by continuity of the support functions.

Take $\ell$ large enough for all the vectors in the subfamily. By \eqref{rig9:normal} with $h=0$, $Q(w_\ell)$ is contained in the diagram of $v'$. By Lemma~\ref{em:coordinate} and \eqref{dg:sections}, $e_i(\varphi_{Q(w_\ell)})=e_i(w_\ell)$ for $1\leq i\leq m$. Applying \eqref{rig9:ordered} to the two indicators gives
\[
 0\leq e_i(w_\ell)-e_i(v')\leq iM^{(i-1)/m}(M-e_m(v'))^{1/m}.
\]
For each compact facet of the diagram of $v'$ choose a defining vector $\xi$. Denote by $V_\xi$ the normalized volume ($m!$ times the volume) of the cone from $0$ to this facet. These cones have disjoint interiors. By \eqref{rig9:normal}, dilating each cone about $0$ by the factor $1+h\min(1,c\xi_m)$ leaves its interior outside $Q(w_\ell(h))$. Thus by \eqref{dg:sections},
\[
 e_m(w_\ell(h))\geq\sum_\xi V_\xi\big(1+h\min(1,c\xi_m)\big)^m
 \geq e_m(v')+mhT_k^{v'}(c).
\]
Here we use $(1+x)^m\geq1+mx$ for $x>-1$, $\sum_\xi V_\xi=e_m(v')$ and, by the mixed facet formula in Section~\ref{sec:facet-formula}, $\sum_\xi V_\xi\min(1,c\xi_m)=T_k^{v'}(c)$ since $\xi_m=\min_i\xi_i$.

Combine the two bounds for $e_m(w_\ell(h))$ and use both $h$ and $-h$ for $0<h<1$. Let $\ell\to\infty$ and then exhaust the family by increasing finite subfamilies. By \eqref{em:volume}, $e_m(v')\uparrow e_m(v_u)$. Since $v_u\leq v'$, \eqref{rig9:ordered} gives $e_i(v')\to e_i(v_u)$ and $T_k^{v'}(c)\to T_k^{v_u}(c)$. We obtain
\begin{gather*}
 0\leq e_i(u)-e_i(v_u)\leq i M^{(i-1)/m}(M-e_m(v_u))^{1/m}\quad(1\leq i<m),\\
 |T_k^u(c)-T_k^{v_u}(c)|\leq\frac{M-e_m(v_u)}{mh}+\frac{2^m}{m}hM .
\end{gather*}
By continuity in $c$ and $h$, the inequalities hold for $c>0$ and $0<h<1$.

Since $e_{*,m}(f)\leq e_m(v_{u^{(j)}})\leq\widehat e_m(u^{(j)})\to e_{*,m}(f)$, we have $e_i(v_{u^{(j)}})\to e_i(v)$ and $T_k^{v_{u^{(j)}}}(c)\to T_k^v(c)$ by the first part of the proof. Applying the above inequalities to $u^{(j)}$, letting $j\to\infty$ and then $h\downarrow0$ proves the first two assertions. Since $\sigma_k^{u^{(j)}}$ is supported on $[1/f(1-n),\infty)$, \eqref{eq:cutoff-base} gives $T_k^{u^{(j)}}(c)\leq\widehat e_m(u^{(j)})\min(1,cf(1-n))$. For $k<t<m$ integrate against $(t-k)(m-t)c^{t-k-2}\,dc$ and apply dominated convergence. Finally, for a minimizer $u$ we have $e_{*,m}(f)\leq\widehat e_m(u)\leq e_m(u)=e_{*,m}(f)$. Taking a constant sequence and using $\sigma_k^u=-D^2T_k^u$ proves the last assertion.
\end{proof}

\begin{corollary}\label{rig9:adjacent}
There exists a realization of $f$ minimizing all the integer masses simultaneously if and only if for each $2\leq m\leq n$ some realization of $f$ minimizes both $e_{m-1}$ and $e_m$. In this case the indicator minimizing \eqref{em:formula} for $m=n$ minimizes all the integer masses. All germs minimizing these masses simultaneously have the same masses of real orders.
\end{corollary}
\begin{proof}
Let $v$ be the minimizing indicator for $m=n$. If $e_m(v)=e_{*,m}(f)$, Theorem~\ref{rig9:rigid}, applied to $v$ and a common minimizer of orders $m-1,m$, gives equality of their masses on $[m-1,m]$. In particular, $e_{m-1}(v)=e_{*,m-1}(f)$. Induction from $m=n$ to $m=2$ proves the assertion. The necessity follows immediately.
\end{proof}

\begin{example}\label{rig9:example}
\setlength{\abovedisplayskip}{5pt plus 2pt minus 2pt}
\setlength{\belowdisplayskip}{\abovedisplayskip}
\begin{samepage}
Let $n=4$ and
\[
 f(x-4)=\min\left(x,\frac{3x+1}{4},\frac{x+6}{4}\right),
 \qquad x>0.
\]
Then
\[
 \inf_{u}\big(e_3(u)+e_4(u)\big)>e_{*,3}(f)+e_{*,4}(f),
\]
where the infimum is taken over all realizations of $f$.
\end{samepage}

For $j=3,4$, the slopes of $\chi_j$ change at $1$ and $5/2$. By \eqref{em:feas} the three vectors are
\[
 (1,\ldots,1),\quad (1,3/4,\ldots,3/4),\quad
 (1+r/24,1-r/24,1/4,\ldots,1/4),\quad 0\leq r\leq18.
\]
Indeed, $S_w$ lies between $\chi_j$ and the line corresponding to $w$. For the second vector, equality at $1$ gives $w_1=1$. For the third, equality at $5/2$ gives $w_3=\cdots=w_j=1/4$ and $w_1+w_2=2$. Conversely, for $0\leq r\leq18$ the third vector satisfies $S_w(1)=1+r/24\geq1$, $S_w(2)=2\geq7/4$ and $S_w(x)=(x+6)/4$ for $x\geq2$.

The inequality given by the first vector follows from the second. Put $A_r(x,y)=4(1-x-y)+r(y-x)/6$. By Theorem~\ref{em:integer} and \eqref{em:volume}, integration in the last $j-2$ variables gives
\[
 e_{*,j}(f)=\min_{0\leq r\leq18}V_j(r),\qquad
 V_j(r)=j(j-1)\int_{\R_+^2}\max\left(0,\tfrac43(1-x)-y,A_r\right)^{j-2}\,dx\,dy.
\]
By Lemma~\ref{em:coordinate}, the corresponding indicator in $\C^4$ has mass of order three $V_3(r)$.

Both $V_3$ and $V_4$ are continuous and convex on $[0,18]$. At $r=1$, for $(x,y)\in\R_+^2$, we have
\[
 A_1>\max\left(0,\tfrac43(1-x)-y\right)
 \quad\Longleftrightarrow\quad
 (x,y)\in D=\{(x,y)\in\R_+^2:x+y<16/17\}.
\]
The maximum is attained uniquely almost everywhere and vanishes outside a fixed bounded set. Differentiating under the integral sign and using the symmetry of $D$, we obtain
\[
 V_3'(1)=\int_D(y-x)\,dx\,dy=0,\qquad
 V_4'(1)=4\int_D(y-x)A_1\,dx\,dy
 =\frac23\int_D(y-x)^2\,dx\,dy>0 .
\]
Thus $V_3$ attains its minimum at $1$, whereas every minimizer of $V_4$ is less than $1$. The minimizer of $V_3$ is unique by Theorem~\ref{rig9:rigid}. Indeed, at $x=0$, $y=1/2$ the least third coordinate in the diagram is $2+r/12$, so distinct parameters give distinct diagrams.

For any realization $u$ of $f$, apply Lemma~\ref{em:top} in dimension four to one interior point of each affine piece of $\chi_4$. By \eqref{em:sectionbound} the same $r$ satisfies $V_j(r)\leq\widehat e_j(u)\leq e_j(u)$ for $j=3,4$. Since the two minima are attained on disjoint compact sets,
\[
 \inf_u\big(e_3(u)+e_4(u)\big)
 \geq\min_{0\leq r\leq18}\big(V_3(r)+V_4(r)\big)>e_{*,3}(f)+e_{*,4}(f).
\]
\end{example}

\newpage
\subsection{Weighted thresholds for prescribed mixed masses}\label{sec:fixed-profile-thresholds}

Let $F$ be realizable on $(0,n)$. We use the notation of \eqref{eq:intro-extremal-thresholds}, with no condition on $e_n(u)$.

\begin{proposition}\label{p7:endpoint-independence}
Prescribing any admissible value of $e_n(u)$ for a fixed realizable function $F$ on $(0,n)$ does not change the set of functions $t\mapsto c_t(u)$ on $(-n,\infty)$ obtained from unrestricted realizations of $F$.
\end{proposition}
\begin{proof}
Let $v,w$ be as in Theorem~\ref{thm:endpoint-decomposition}. Since $e_1(w)=0$ and $v+w\leq u\leq v$, the proof of Corollary~\ref{cor:weighted-residual-bound} gives $c_t(v+w)=c_t(u)=c_t(v)$ for $t>-n$. Moreover, $e_s(v)=F(s)$ for $0<s<n$ and $e_n(v)=F(n-)$. Adding to $v$ a nonnegative multiple of the pole with Lelong number zero used in Theorem~\ref{thm:mintrace}, we obtain any admissible value of $e_n$ by Lemma~\ref{lem:addition}, without changing the thresholds or the masses of orders less than $n$.
\end{proof}

\begin{proposition}\label{p7:upper-extremum}
Let $u\in\mathcal E_{\rm loc}$ with $e_1(u)>0$ and let $m\geq1$ be an integer. For almost every unitary matrix $U$, the germ
\[
 v(z)=m^{-1}u\bigl(U(z_1^m,\ldots,z_n^m)\bigr)
\]
satisfies
\begin{equation}\label{p7:finite-pullback-threshold}
 e_s(v)=e_s(u)\quad(0\leq s\leq n),\qquad
 c_t(v)=m c_{(n+t)/m-n}(u)\quad(t>-n).
\end{equation}
The identities for $e_s$ hold for every $U$. In particular, if $F$ is realizable on $[0,n]$ with $F(1)>0$, then for every $a>0$ there exists $v\in\mathcal E_{\rm loc}$ with $e_s(v)=F(s)$ for $0\leq s\leq n$ such that
\[
 c_t(v)=\frac{n+t}{F(1)}\qquad(0<n+t\leq a).
\]
For these values of $t$, the right side is the maximum of $c_t$ over all realizations of $F$.
\end{proposition}
\begin{proof}
Put $\pi(z)=U(z_1^m,\ldots,z_n^m)$. The local degree is $m^n$ and $g\circ\pi=mg+O(1)$. Hence $v\in\mathcal E_{\rm loc}$ and $\max(v,ag)=m^{-1}\max(u,ag)\circ\pi+O(1)$ for every $a>0$. By \eqref{eq:finite-push},
\[
 e_j(\max(v,ag))=m^{-n}\MAzero\Big((\max(u,ag)\circ\pi)^{[j]},(g\circ\pi)^{[n-j]}\Big)
         =e_j(\max(u,ag))\quad(0\leq j\leq n).
\]
The same calculation gives $e_j(v)=e_j(u)$. By Corollary~\ref{gap:rec}, $v$ and $u$ have the same masses of all real orders below $n$.

Let $\tau=n+t>0$. Since $\|\pi(z)\|\asymp\|z\|^m$, the change of variables $w=\pi(z)$ gives, off the branch locus, a density for the image of $\|z\|^{2(\tau-n)}dV_{2n}(z)$ comparable to
\[
 \|w\|^{2(\tau-n)/m}\prod_{i=1}^n|(U^{-1}w)_i|^{-2(1-1/m)}
 \geq\|w\|^{2(\tau/m-n)},
\]
with constants independent of $U$. Thus $c_{\tau-n}(v)\leq m c_{\tau/m-n}(u)$ for every $U$.

The Haar mean of the expression on the left in the display is a finite constant times $\|w\|^{2(\tau/m-n)}$. Indeed, $U^{-1}w/\|w\|$ is uniformly distributed on the unit sphere. On each patch where one coordinate has modulus at least $1/\sqrt n$, the product is integrable since the exponents of the remaining coordinates are greater than $-2$. For $0<c<m c_{\tau/m-n}(u)$, multiply by $e^{-2cu(w)/m}$ and integrate over a small ball about $0$. By Tonelli's theorem, $\|z\|^{2(\tau-n)}e^{-2cv(z)}$ is integrable near $0$ for almost every $U$. Taking a common set of full measure for rational $\tau,c$ as above and using continuity in $\tau$, we obtain \eqref{p7:finite-pullback-threshold}.

Let $u$ realize $F$ and choose a positive integer $m\geq a$. For $0<\tau\leq a$ we have $0<\tau/m\leq1$. By \eqref{p7:finite-pullback-threshold} and \eqref{eq:initial-threshold-linear},
\[
 c_{\tau-n}(v)=m c_{\tau/m-n}(u)=\frac{\tau}{F(1)}.
\]
This is the largest possible value since every realization of $F$ is bounded above by $F(1)g+O(1)$.
\end{proof}

\subsection{Weighted thresholds, multiplier ideals and radial cutoffs}\label{sec:metric-threshold}

For a nonzero holomorphic germ $q$ and $t>-n$ put
\[
 c_{t,q}(u)=\sup\{c>0:
   |q|^2\|z\|^{2t}e^{-2c u}\in L^1_{\rm loc}(0)\}.
\]
Thus $c_{t,1}(u)=c_t(u)$.

\begin{lemma}\label{lem:scalar-threshold}
Let $h$ be a psh germ with $\widehat e_n(h)<\infty$ and let $t>-n$. Then
\[
 \frac1{c_t(h)}\leq K_t \widehat e_n(h)^{1/n},\qquad
 K_t=\begin{cases}
  1/(n+t),&-n<t\leq0,\\
  1/\bigl(n(1+t)^{1/n}\bigr),&t>0 .
 \end{cases}
\]
\end{lemma}
\begin{proof}
If $e_1(h)=0$, then $c_t(h)=\infty$ by Skoda's theorem and H\"older's inequality. Assume $e_1(h)>0$. For $-n<t\leq0$, concavity gives $c_t(h)\geq(n+t)c_0(h)/n$ and the assertion follows from \eqref{eq:weighted-integral-bound}. For $t>0$, the estimate following \eqref{eq:weighted-ordinary-threshold} with $p(s)=c_{s-1}(h)$, $\varepsilon=0$ and $\rho=1+t$ gives
\[
 \widehat e_n(h)\geq I_n(h)\geq\frac{n^n(1+t)}{c_t(h)^n}.\qedhere
\]
\end{proof}

\phantomsection\label{notation:distance}%
For psh germs $u,v$ with finite regularized residual masses, put
\[
 d_{\widehat M}(u,v)^n
 =\widehat e_n(u)+\widehat e_n(v)-2\widehat e_n(\max(u,v)).
\]
This agrees with the definition in Section~\ref{sec:mixed-mass-metrics} on $\mathcal E_{\rm loc}$. Since $\max(\max(u,bg),\max(v,bg))=\max(u,v,bg)$, we have $d_{\widehat M}(\max(u,bg),\max(v,bg))\to d_{\widehat M}(u,v)$ as $b\to\infty$.

\begin{theorem}\label{thm:metric-threshold}
Let $u,v$ be psh germs in $\mathbb C^n$, $n\geq2$, with $\widehat e_n(u),\widehat e_n(v)<\infty$, and let $q$ be a nonzero holomorphic germ. Then
\begin{equation}\label{eq:metric-integral}
 (n-1)^n\int_{-1}^\infty
 \left|\frac1{c_{t,q}(u)}-\frac1{c_{t,q}(v)}\right|^n\,dt
 \leq d_{\widehat M}(u,v)^n .
\end{equation}
For every $t>-n$, with $K_t$ as in Lemma~\ref{lem:scalar-threshold}, we have
\begin{equation}\label{p7:min-threshold-cont}
 \left|\frac1{c_{t,q}(u)}-\frac1{c_{t,q}(v)}\right|
 \leq K_t d_{\widehat M}(u,v).
\end{equation}
Both estimates are sharp already for $q=1$.
\end{theorem}
\begin{proof}
Suppose first that $u$ and $v$ have logarithmic lower bounds and put $w=\max(u,v)$. Then $e_n=\widehat e_n$ for $u,v,w$. By \eqref{eq:ordered-correcting-envelope} there exists $h\in\mathcal E_{\rm loc}$ such that
\[
 w+h\leq u,\qquad e_n(h)\leq e_n(u)-e_n(w).
\]
Since $v\leq w$, by H\"older's inequality for $|q|^2\|z\|^{2t}dV_{2n}$ we have
\[
 \left(\frac1{c_{t,q}(u)}-\frac1{c_{t,q}(v)}\right)_+
 \leq\frac1{c_{t,q}(u)}-\frac1{c_{t,q}(w)}
 \leq\frac1{c_{t,q}(h)}\leq\frac1{c_t(h)}.
\]
By \eqref{eq:weighted-integral-bound} and Lemma~\ref{lem:scalar-threshold},
\[
 I_n(h)\leq e_n(h)\leq e_n(u)-e_n(w),\qquad
 \frac1{c_t(h)^n}\leq K_t^n\big(e_n(u)-e_n(w)\big).
\]
Interchanging $u$ and $v$ and adding the bounds for the $n$th powers of the positive parts, we obtain \eqref{eq:metric-integral} and \eqref{p7:min-threshold-cont}.

For an arbitrary psh germ $u$ with $\widehat e_n(u)<\infty$, we claim that
\begin{equation}\label{eq:weighted-test-limit}
 \lim_{b\to\infty}c_{t,q}(\max(u,bg))=c_{t,q}(u)\qquad(t>-n).
\end{equation}
If $e_1(u)=0$, both thresholds are infinite. Otherwise let $v^{(m)}$ be the approximants in the proof of Theorem~\ref{thm:weighted-threshold-main}. For fixed $m$ with $me_1(u)\geq n$, we have $u\leq v^{(m)}+O(1)$ and $v^{(m)}$ has a logarithmic lower bound. Thus for all sufficiently large $b$,
\[
 c_{t,q}(u)\leq c_{t,q}(\max(u,bg))\leq c_{t,q}(v^{(m)}).
\]
Letting first $b\to\infty$ and then $m\to\infty$, we obtain \eqref{eq:weighted-test-limit} by \eqref{eq:weighted-threshold-convergence} with the additional factor $|q|^2$. Applying the two estimates to $\max(u,bg)$ and $\max(v,bg)$ and letting $b\to\infty$ gives \eqref{p7:min-threshold-cont} and, by Fatou's lemma, \eqref{eq:metric-integral}.

We take $q=1$, $v=0$ and $u=g$ for equality in \eqref{eq:metric-integral} and in \eqref{p7:min-threshold-cont} for $t\leq0$. For $t>0$ take $v=0$ and $u=\max(\log\|z'\|_\infty,(1+t)\log|z_n|),\ z'=(z_1,\ldots,z_{n-1})$. Then $c_t(u)=n$ and $\widehat e_n(u)=1+t$ by \eqref{eq:diagonal-inverse} and Proposition~\ref{prop:diagonal}.
\end{proof}

\begin{corollary}\label{cor:weighted-test-representative}
Let $u$ be a psh germ with $\widehat e_n(u)<\infty$. The representative $v\in\mathcal F(B)$ of Theorem~\ref{thm:regularized-realization} satisfies
\[
 c_{s,q}(v)=c_{s,q}(u)\qquad(s>-n)
\]
for every nonzero holomorphic germ $q$. In particular, for $f$ as in Theorem~\ref{thm:inverse-threshold}{\rm(ii)} with $J(f)<\infty$,
\[
 e_{*,n}(f)=\inf\{\widehat e_n(u):u\text{ psh},\
                  c_s(u)=f(s)\text{ for every }s>-n\}.
\]
Both infima are attained by the same toric indicator.
\end{corollary}
\begin{proof}
We have $v\geq u$ and $e_n(v)=\widehat e_n(v)=\widehat e_n(u)$. Thus $d_{\widehat M}(u,v)=0$, and \eqref{p7:min-threshold-cont} gives the first assertion. Taking $q=1$ and using $\widehat e_n\leq e_n$ on $\mathcal E_{\rm loc}$, we obtain the equality of the infima. The last assertion follows from Theorem~\ref{thm:inverse-threshold}{\rm(ii)}.
\end{proof}

\begin{proposition}\label{prop:tangent-gap}
Let $f$ satisfy the conditions of Theorem~\ref{thm:inverse-threshold}{\rm(ii)} and assume $J(f)<\infty$. Then
\begin{equation}\label{eq:tangent-gap}
 e_{*,n}(f)\geq \mathcal P_n(f)+
 (n-1)^n\int_0^\infty\left(\frac1{f(s)}
 -\frac1{f(0)+s f'_-(0)}\right)^n\,ds.
\end{equation}
In particular, $e_{*,n}(f)=\mathcal P_n(f)$ implies $f(s)=f(0)+s f'_-(0)$ for every $s\geq0$.
\end{proposition}
\begin{proof}
Put $a=1/f'_-(0)$. For any $u\in\mathcal E_{\rm loc}$ with $c_s(u)=f(s)$ for every $s>-n$, we have $d_{\widehat M}(u,\max(u,ag))^n=\widehat e_n(u)-e_n(\max(u,ag))$ since $u\leq\max(u,ag)$. By \eqref{eq:tangent-cutoff} with $x=n$ and \eqref{eq:metric-integral} with the constant holomorphic function one, the integral term in \eqref{eq:tangent-gap} is at most this \mbox{difference}. Since $c_s(\max(u,ag))=f(s)$ for $-n<s\leq0$, applying \eqref{eq:real-thresholds} to $\max(u,ag)$ at order $n$ gives $e_n(\max(u,ag))=\widehat e_n(\max(u,ag))\geq\mathcal P_n(f)$. Taking the infimum gives \eqref{eq:tangent-gap}. If $e_{*,n}(f)=\mathcal P_n(f)$, the integral vanishes. Since $f(s)\leq f(0)+sf'_-(0)$ for $s\geq0$, continuity gives equality for every $s\geq0$.
\end{proof}

The functions in \eqref{eq:diagonal-inverse} are exactly the functions $f$ for which there is a psh germ $u$ with $c_s(u)=f(s)$ for $s>-n$, $\widehat e_n(u)<\infty$ and $\widehat e_t(u)=\mathcal P_t(f)$ for $0<t<n$. Indeed, putting $f(-n)=0$, we get from Theorem~\ref{thm:real-thresholds} that $f$ is affine on $[j-n,j+1-n]$ for $0\leq j<n$. By left continuity, $\widehat e_n(u)=\mathcal P_n(f)$. By Corollary~\ref{cor:weighted-test-representative} and Theorem~\ref{thm:real-thresholds}, $e_{*,n}(f)=\mathcal P_n(f)$. Proposition~\ref{prop:tangent-gap} implies that $f$ is affine on $[0,\infty)$. The converse follows from Corollary~\ref{cor:diagonal-inverse}.

\newpage
\begin{corollary}\label{cor:metric-ideals}
Let $a>b>0$ and let $u,v$ be as in Theorem~\ref{thm:metric-threshold}. If $d_{\widehat M}(u,v)<n(1/b-1/a)$, then
\[
 \mathcal J(au)_0\subset\mathcal J(bv)_0,\qquad
 \mathcal J(av)_0\subset\mathcal J(bu)_0 .
\]
\end{corollary}
\begin{proof}
For $0\ne q\in\mathcal J(au)_0$, \eqref{p7:min-threshold-cont} gives
\[
 \frac1{c_{0,q}(v)}\leq\frac1a+\frac1n d_{\widehat M}(u,v)<\frac1b.
\]
Hence $q\in\mathcal J(bv)_0$. Interchanging $u,v$ proves the other inclusion.
\end{proof}

\begin{theorem}\label{thm:sharp-cutoff}
Let $u$ be a plurisubharmonic germ at $0\in\C^n$, $n\geq2$, with $e_1(u)>0$. For $a\geq e_1(u)$ and $t>-n$ we have
\begin{equation}\label{eq:sharp-cutoff}
 0\leq c_t(\max(u,ag))-c_t(u)\leq\frac{(n-1+t)_+}{a}.
\end{equation}
Equality on the right holds for $u=d\log|z_1|$ whenever $0<d\leq a$ and $t>-n$.
\end{theorem}
\begin{proof}
We put $d=e_1(u)$ and $k=n-1$. The first inequality follows from $u\leq \max(u,ag)$. Since $e_1(\max(u,ag))=d$, for $-n<t\leq-k$ both thresholds are $(n+t)/d$ by \eqref{eq:initial-threshold-linear}.

Suppose first that $u$ has analytic singularities and $t>-k$. We choose linear coordinates $z=(z',z_n)$ so that the initial form of a generator of least order does not vanish at $(0,\ldots,0,1)$. Then $u=d\log\|z\|+O(1)$ on $\{\|z'\|\leq\varepsilon\|z\|\}$ for some $\varepsilon>0$. In particular
\[
 \max(u,a\log\|z'\|)=\max(u,ag)+O(1).
\]
It suffices to prove $c_t(u)\geq c-(k+t)/a$ whenever $(k+t)/a<c<c_t(\max(u,ag))$.

\emph{Case $t\geq0$.} Put $m=\lceil t\rceil$. On the graph $w=z'$ in $\C^n\times\C^k$ consider $(z_1^m,\ldots,z_k^m)$ if $m>0$ and the constant $1$ if $m=0$. Its squared norm is comparable to $\|z'\|^{2m}$. Hence it is square integrable near $0$ on the graph with respect to the weight
\[
 e^{-2c\max(u(z),a\log\|w\|)}\|w\|^{2(t-m)},
\]
since $\|z'\|^{2t}\leq\|z\|^{2t}$. The negative logarithm of the weight is psh since $t-m\leq0$. Applying \cite{OT87} to each component successively along hyperplanes, we obtain a holomorphic extension $f(z,w)=\sum_\gamma h_\gamma(z)w^\gamma$ square integrable with this weight. Integrating first over $\{\|w\|<e^{u(z)/a}\}$ and using orthogonality, we get on a small ball $B$ about $0$
\[
 \int_B\|h_\gamma\|^2e^{-2(c-(k+t-m+|\gamma|)/a)u}\,dV_{2n}<\infty .
\]
On $w=z'$ the remainder after degree $m$ is $O(\|z'\|^{m+1})$. Thus on a smaller ball
\[
 \|z'\|^{2m}\leq C\sum_{|\gamma|\leq m}\|h_\gamma\|^2\|z'\|^{2|\gamma|}.
\]
On $\{u\leq ag-C_0\}$, for $C_0$ sufficiently large, $\|z'\|\geq\varepsilon\|z\|$. Multiply the last inequality by $\|z'\|^{2(t-m)}e^{-2(c-(k+t)/a)u}$. The right side is integrable there by the preceding estimate, since for $|\gamma|\leq m$,
\[
 \|z'\|^{2(t-m+|\gamma|)}e^{2(m-|\gamma|)u/a}
 \leq C\|z\|^{2t}\leq C .
\]
On the complement $\max(u,ag)=u+O(1)$. This proves the assertion for $t\geq0$.

\newpage
\emph{Case $-k<t<0$.} By continuity it suffices to take $t=k(j/N-1)$, where $1\leq j<N$ are integers. We may choose the first $k$ coordinate forms so that the condition on the last axis holds and, on a small ball $B$ about zero,
\[
 \int_B\prod_{i=1}^k|z_i|^{2(j/N-1)}e^{-2c \max(u,ag)}\,dV_{2n}<\infty .
\]
Indeed, integrating independently over the unit sphere of linear forms, each factor has average $C\|z\|^{2(j/N-1)}$. Since $c<c_t(\max(u,ag))$, the integral is finite for almost every tuple of forms. For almost every such tuple the forms are independent and the initial form does not vanish on their common kernel.

We put $\zeta^N=(\zeta_1^N,\ldots,\zeta_k^N),\ \zeta\in\C^k$ and $v(\zeta,z_n)=u(\zeta^N,z_n)$. The change of variables $z'=\zeta^N$ gives square integrability of $\prod_{i=1}^k \zeta_i^{j-1}$ on the graph $w=\zeta$ near zero for the weight
\[
 e^{-2c\max(v(\zeta,z_n),Na\log\|w\|_\infty)} .
\]
Here $\log\|\zeta^N\|=N\log\|\zeta\|_\infty+O(1)$. By \cite{OT87}, take a holomorphic extension $f$ with finite weighted integral and replace it by
\[
 \frac1{N^k}\sum_{\omega_i^N=1}
 \left(\prod_{i=1}^k\omega_i^{1-j}\right)
 f(\omega \zeta,z_n,\omega w),
\]
where $\omega \zeta=(\omega_1\zeta_1,\ldots,\omega_k\zeta_k)$ and similarly for $\omega w$. This preserves the restriction to $w=\zeta$ and square integrability with the given weight. In the expansion $\sum_\gamma h_\gamma(\zeta,z_n)w^\gamma$ of the new extension, each monomial $\zeta^\beta z_n^\ell$ of $h_\gamma$ satisfies $\beta_i+\gamma_i\equiv j-1\pmod N$.

Comparing the coefficient of $\prod_i \zeta_i^{j-1}$ on $w=\zeta$, $z_n=0$, we find $\gamma$ with $0\leq\gamma_i\leq j-1$ such that
\[
 h_\gamma(\zeta,z_n)=\Big(\prod_i \zeta_i^{j-1-\gamma_i}\Big)h(\zeta,z_n),
 \qquad h(0,0)\ne0 .
\]
The divisibility follows from the congruences and $j-1<N$. Integration first over $\{\|w\|_\infty<e^{v/(Na)}\}$ gives
\[
 |h_\gamma|^2 e^{-2(c-(k+|\gamma|)/(Na))v}\in L^1_{\rm loc}(0).
\]
Since $h(0,0)\ne0$, $|\zeta_i|<1$ and $k+|\gamma|\leq kj=N(k+t)$, it follows that
\[
 \prod_{i=1}^k|\zeta_i|^{2(j-1)}e^{-2(c-(k+t)/a)v}\in L^1_{\rm loc}(0).
\]
Changing variables back to $z'=\zeta^N$ and using $\|z\|^{2t}\leq C\prod_{i=1}^k|z_i|^{2(j/N-1)}$, we obtain $c_t(u)\geq c-(k+t)/a$.

For an arbitrary $u$ put $v^{(m)}=m^{-1}\log|\mathcal J(mu)_0|$. The point extension estimate gives $u\leq v^{(m)}+O(1)$, so $c_t(\max(u,ag))\leq c_t(\max(v^{(m)},ag))$ and $e_1(v^{(m)})\leq d$. For $md\geq n$ we have $e_1(v^{(m)})>0$. The proof of \eqref{eq:weighted-threshold-convergence} gives $c_t(v^{(m)})\to c_t(u)$ also without the assumption $\widehat e_n(u)<\infty$, since it uses only the point extension estimate and the integrability of the generators. Thus the required estimate follows by applying it to $v^{(m)}$ and letting $m\to\infty$.

Finally, for $u=d\log|z_1|$ and $t>-k$, polar coordinates give $c_t(u)=1/d$. Since $d\leq a$, $\max(u,ag)$ agrees up to $O(1)$ with the diagonal germ of weights $d,a,\ldots,a$. By \eqref{eq:diagonal-inverse}, $c_t(\max(u,ag))=1/d+(k+t)/a$.
\end{proof}

In particular, for every psh germ $u\not\equiv-\infty$,
\begin{equation}\label{p7:cutoff-threshold-limit}
 \lim_{a\to\infty}c_t(\max(u,ag))=c_t(u)\qquad(t>-n).
\end{equation}
If $e_1(u)=0$, both thresholds are infinite by \cite{De12} and H\"older's inequality.

\newpage
\subsection{Extremal thresholds and the last representing measure}\label{sec:last-slope}

\subsubsection{The extremal threshold and the minimizing indicator}

Let $u\in\mathcal E_{\rm loc}$, $d=e_1(u)>0$ and
\[
 G(a)=e_n(\max(u,ag))\quad(a>0),\qquad G(0)=0.
\]
By Corollary~\ref{gap:rec}, $G$ depends only on the values of $e_s(u)$ for $0<s<n$. For a partition $0=s_0<s_1<\cdots<s_m=a$ put $\Delta s_i=s_i-s_{i-1}$ and $\Delta G_i=G(s_i)-G(s_{i-1})$. Set
\[
 S(a)=\sup\left\{\sum_{i=1}^m \Delta s_i\left(\frac{\Delta s_i}{\Delta G_i}\right)^{1/(n-1)}:
                \frac{\Delta G_1}{\Delta s_1}\geq\cdots\geq\frac{\Delta G_m}{\Delta s_m}\right\},
\]
where the supremum is taken over all such partitions and a zero increment gives $+\infty$. Since $G(a)\leq\min(a^n,\widehat e_n(u))$, the partition with one interval gives
\[
 S(a)\geq\left(\frac{a^n}{G(a)}\right)^{1/(n-1)}\geq1.
\]
Since $G(a)=a^n$ for $0\leq a\leq d$, strict convexity of $a^n$ implies that the only admissible partition at $a=d$ consists of one interval. Thus $S(d)=1$.

\begin{lemma}\label{lem:last-level}
For $a\geq d$ and $r<1+(n-1)S(a)$ we have $\mathbf1_{\{u\leq ag\}}\|z\|^{-2r}\in L^1_{\rm loc}(0)$. In particular,
\begin{equation}\label{eq:last-general-bound}
 c_t(u)\geq\inf_{a\geq d}\frac{1+t+(n-1)S(a)}a,\qquad t>-n .
\end{equation}
\end{lemma}
\begin{proof}
Since $u\leq d\cdot g+O(1)$, by subtracting a constant we may assume that $u\in\mathcal E$ and $u\leq d\cdot g\leq0$ on a small ball. Subtraction of a nonnegative constant enlarges $\{u\leq ag\}$ and leaves $G$ and the thresholds unchanged. We fix a partition as in the definition of $S(a)$. For a positive integer $N$ put
\[
 d_i=\min\left(N,\left(\frac{\Delta s_i}{\Delta G_i}\right)^{1/(n-1)}\right),\qquad
 S_N=\sum_{i=1}^m d_i\,\Delta s_i .
\]
Then $0<d_1\leq\cdots\leq d_m$. We put $w_m=d_m\max(u,s_m g)$. If $i\geq2$ and $w_i\leq d_i\max(u,s_i g)\leq d_i\max(u,s_{i-1} g)$, apply Lemma~\ref{metric:env} to $w_i$ and $d_i\max(u,s_{i-1} g)$ with $t=1-d_{i-1}/d_i$. By \eqref{metric:env1} and \eqref{metric:env2} there exists $w_{i-1}\in\mathcal E$ such that
\begin{align*}
 w_{i-1}&\leq d_{i-1}\max(u,s_{i-1} g),\\
 w_{i-1}+(d_i-d_{i-1})\max(u,s_{i-1} g)&\leq w_i,\\
 e_n(w_{i-1})&\leq e_n(w_i)-(d_i^n-d_{i-1}^n)G(s_{i-1}).
\end{align*}
The last inequality is obtained by taking the mass at $0$ in \eqref{metric:env2}. Summing over $i$, we get
\[
 e_n(w_1)\leq\sum_{i=1}^m d_i^n\,\Delta G_i\leq S_N .
\]
Since $\max(u,s_i g)\geq s_i g$, summing the second inequalities gives, off the origin,
\[
 w_1\leq d_m\max(u,ag)-(d_ma-S_N)g,\qquad
 d_ma-S_N=\sum_{i=2}^m(d_i-d_{i-1})s_{i-1}\geq0 .
\]
By \eqref{eq:weighted-integral-bound} and the estimate after \eqref{eq:weighted-ordinary-threshold} with $\varepsilon=0$ and $\rho=S_N$,
\[
 c_{S_N-1}(w_1)\geq n\left(\frac{S_N}{e_n(w_1)}\right)^{1/n}\geq n.
\]
On $\{u\leq ag\}$ we have $w_1\leq S_Ng$. Thus for $1<c<n$,
\[
 \mathbf1_{\{u\leq ag\}}\|z\|^{-2(1+(c-1)S_N)}
 \leq\|z\|^{2(S_N-1)}e^{-2cw_1}\in L^1_{\rm loc}(0).
\]
Letting $c\uparrow n$, then $N\to\infty$, and taking the supremum over the partitions gives the first assertion.

Fix $t>-n$ and take $a=1/c'_{t,-}(u)\geq d$ as in \eqref{eq:tangent-cutoff}. For any admissible partition of $[0,a]$ and $1<c<n$, the upper bound for $w_1$ gives
\[
 \|z\|^{2(S_N-1+c(d_ma-S_N))}e^{-2cd_m\max(u,ag)}
 \leq\|z\|^{2(S_N-1)}e^{-2cw_1}\in L^1_{\rm loc}(0).
\]
Using the supporting line of slope $1/a$ at $t$ in \eqref{eq:tangent-cutoff}, we obtain
\[
 cd_m\leq c_{S_N-1+c(d_ma-S_N)}(\max(u,ag))
 \leq c_t(u)+\frac{S_N-1+c(d_ma-S_N)-t}{a}.
\]
Hence $a c_t(u)\geq1+t+(c-1)S_N$. Letting $c\uparrow n$, then $N\to\infty$, and taking the supremum over the partitions, we get $a c_t(u)\geq1+t+(n-1)S(a)$. This proves \eqref{eq:last-general-bound}.
\end{proof}

\begin{proof}[Proof of Theorems~\ref{thm:inverse-rigidity} and~\ref{thm:last-slope}]\phantomsection\label{pr:GH}%
Let $d>0$ and let $\sigma$ be a positive measure of mass $d^{n-1}$ on $[d,\infty)$ with finite first moment. Let $H$ be as \hyperref[notation:tail]{defined in the Introduction}. Put $K(r)=\sigma((r,\infty))$ for $r\geq d$ and
\[
 f_\sigma(t)=\min_{a\geq d}\frac{n+t+(n-1)H(a)}a,\qquad t>-n.
\]
Since $K(r)\to0$, we have $H(a)/a\to\infty$ as $a\to\infty$. Thus the minimum is attained by lower semicontinuity. The function $f_\sigma$ is increasing and concave, and $f_\sigma(t)/(n+t)$ is nonincreasing.

Let $u$ be a psh germ with $e_1(u)=d$, $\widehat e_n(u)<\infty$, $\widehat e_{n-1}(u)=d^{n-1}$ and $\sigma_{n-1}^u=\sigma$. For $a\geq d$ we have $e_{n-1}(\max(u,ag))=\widehat e_{n-1}(u)$ by \mbox{log-convexity} and comparison. Hence by \eqref{eq:minkowski-T-cutoff} and Proposition~\ref{prop:row-compat},
\[
 G(a)=T_{n-1}^u(a)=\int_{[d,\infty)}\min(a,r)\,d\sigma(r)
     =d^n+\int_d^a K(r)\,dr .
\]

Fix $b>d$. For $\max(u,bg)$ the function $G$ in Lemma~\ref{lem:last-level} is replaced by $G(\min(a,b))$. Thus the supremum in the definition of $S(a)$ is unchanged for $a\leq b$ and is infinite for $a>b$, by the partition $0<b<a$. For $d<a\leq b$ take $[0,d]$ and the dyadic subintervals of $[d,a]$. The first slope is $d^{n-1}$ and the others are averages of the nonincreasing function $K\leq d^{n-1}$. For $N\geq1/d$, by bounded convergence the sums $S_N$ tend to
\[
 1+\int_d^a\min\left(N,K(r)^{-1/(n-1)}\right)\,dr
\]
as the mesh on $[d,a]$ tends to zero. Letting $N\to\infty$ and recalling $S(d)=1$, we obtain $S(a)\geq1+H(a)$ for $d\leq a\leq b$. By \eqref{eq:last-general-bound},
\[
 c_t(\max(u,bg))\geq\inf_{d\leq a\leq b}\frac{n+t+(n-1)H(a)}a\geq f_\sigma(t).
\]
Letting $b\to\infty$ and using \eqref{p7:cutoff-threshold-limit}, we get $c_t(u)\geq f_\sigma(t)$. For $-n<t\leq-1$, the minimum is attained at $a=d$ since $H(a)\geq(a-d)/d$. Thus $c_t(u)=f_\sigma(t)=(n+t)/d$ by $u\leq d\cdot g+O(1)$.

\phantomsection\label{notation:quant}%
Put $k=n-1$ and let
\[
 Q_\sigma(x)=\inf\{r\geq d:K(r)\leq x\}\qquad(0<x\leq d^k)
\]
be the decreasing quantile of $\sigma$. By right continuity of $K$, we have $Q_\sigma(x)>r$ if and only if $x<K(r)$. Thus the image of Lebesgue measure on $(0,d^k)$ by $Q_\sigma$ is $\sigma$.

\newpage
For $\lambda\geq k/d$ put
\[
 P_\sigma(\lambda)=\int_{k/d}^{\lambda}Q_\sigma\big((k/y)^k\big)\,dy .
\]
Then $P_\sigma$ is finite, convex and increasing from $0$ to $+\infty$, with $P_\sigma'\geq d$ almost everywhere. Since $Q_\sigma((k/y)^k)>r$ if and only if $y>kK(r)^{-1/k}$ for $y\geq k/d$ and $r\geq d$, Tonelli's theorem gives
\begin{align*}
 P_\sigma(\lambda)
 &=d\lambda-k+\int_d^\infty\big(\lambda-kK(r)^{-1/k}\big)_+\,dr\\
 &=\max_{a\geq d}\big\{a\lambda-k(1+H(a))\big\}.
\end{align*}
Here $0^{-1/k}=+\infty$. The integrand is positive precisely for $d\leq r<Q_\sigma((k/\lambda)^k)$, so the maximum is attained at $a=Q_\sigma((k/\lambda)^k)$. For $s\geq-1$, taking $\lambda=P_\sigma^{-1}(s+1)$ gives
\[
 f_\sigma(s)=\min_{a\geq d}\frac{n+s+kH(a)}a=P_\sigma^{-1}(s+1).
\]
Since $P_\sigma$ and $f_\sigma$ are locally Lipschitz, by changing variables $s+1=P_\sigma(\lambda)$ and $x=(k/\lambda)^k$ we have
\[
 J(f_\sigma)=k^n\int_{-1}^\infty\frac{ds}{f_\sigma(s)^n}
     =\int_0^{d^k}Q_\sigma(x)\,dx=\int_{[d,\infty)}r\,d\sigma(r)<\infty.
\]
Moreover,
\[
 k^n f_\sigma'(s)f_\sigma(s)^{-n}\,ds=-dx,\qquad
 1/f_\sigma'(s)=Q_\sigma(x)\quad\text{almost everywhere}.
\]
Thus the image of the measure $k^n f_\sigma'(s)f_\sigma(s)^{-n}\,ds$ on $(-1,\infty)$ by $1/f_\sigma'$ is $\sigma$.

Suppose now that $u$ satisfies the hypotheses of Theorem~\ref{thm:inverse-rigidity}. By Proposition~\ref{prop:weighted-equality-rigidity}, $d=e_1(u)=(n-1)/c_{-1}(u)$ and $\widehat e_t(u)=d^t$ for $0\leq t\leq n-1$. We can therefore take $\sigma=\sigma_{n-1}^u$ in the preceding argument. The lower bound and Proposition~\ref{prop:row-compat} give
\begin{gather*}
 c_s(u)\geq f_\sigma(s)\qquad(s\geq-1),\\
 I_n(u)=\widehat e_n(u)=\int_{[d,\infty)}r\,d\sigma(r)=J(f_\sigma)<\infty.
\end{gather*}
Since $c_s(u)\geq f_\sigma(s)$ and both functions are continuous, we have $c_s(u)=f_\sigma(s)$ for $s\geq-1$. The above change of variables gives the formula for $\sigma_{n-1}^u$, and \eqref{eq:scalar-rows} gives \eqref{eq:inverse-last-masses}.

Finally let $G_\sigma$ be given by \eqref{eq:last-profile}. Every realization satisfies the hypotheses of the lower bound above by Theorem~\ref{thm:intro-measures}. By Theorem~\ref{thm:inverse-threshold}{\rm(i)} there exists a toric indicator $v$ with $c_s(v)=f_\sigma(s)$ for $s\geq-1$ and $e_n(v)=J(f_\sigma)$. Then $\widehat e_n(v)=J(f_\sigma)$ by \eqref{eq:weighted-integral-bound} and $e_1(v)>0$ since $c_0(v)<\infty$. By Theorem~\ref{thm:inverse-rigidity}, just proved, $e_1(v)=(n-1)/f_\sigma(-1)=d$, $e_r(v)=d^r$ for $0\leq r\leq n-1$ and $\sigma_{n-1}^v=\sigma$. Hence $v$ realizes $G_\sigma$. We have $c_t(v)=f_\sigma(t)$ for $t\geq-1$, and equality for $-n<t<-1$ follows from the first part of the proof. For $d_1=\cdots=d_{n-1}=d$, the function $P$ in Section~\ref{sec:paired-intro} satisfies $P(a)=(n-1)H(a)$ for $a\geq d$. Thus the indicator $v$ constructed above satisfies Theorem~\ref{thm:paired-threshold}, and \eqref{eq:last-threshold} holds for every such indicator.
\end{proof}

\newpage
\subsubsection{Comparison of the last representing measures}

\begin{corollary}\label{cor:last-stability}
Let $F$ be a realizable function on $(0,n)$ with $F(1)=d>0$. There exists a realization $u$ of $F$ with $I_n(u)=F(n-)$ if and only if $F(n-1)=d^{n-1}$. Under the same assumption $F(n-1)=d^{n-1}$, a realization $u$ satisfies $I_n(u)=F(n-)$ if and only if $c_t(u)=c_{*,t}(F)$ for every $t>-n$.
\end{corollary}
\begin{proof}
Since $\widehat e_n(u)=F(n-)$, the necessity follows from Theorem~\ref{thm:inverse-rigidity}. If $F(n-1)=d^{n-1}$, we have $F=G_\sigma$ for its last representing measure $\sigma$. By the proof of Theorem~\ref{thm:last-slope}, there exists an indicator $v$ realizing $F$ with $I_n(v)=F(n-)$ and $c_t(v)=c_{*,t}(F)\leq c_t(u)$. Equality of the integrals $I_n(u)$ and $I_n(v)$ is equivalent, by continuity, to equality of the thresholds for $t\geq-1$. For $-n<t\leq-1$, both thresholds are $(n+t)/d$.
\end{proof}

\subsubsection{An integral inequality for the extremal weighted thresholds}

\begin{theorem}\label{int:envelope}
Let $F$ be a realizable function on $(0,n)$ with $F(1)>0$. Then
\begin{equation}\label{int:inequality}
 (n-1)^n\int_{-1}^\infty\frac{dt}{\big(c_{*,t}^{\rm tor}(F)\big)^n}
 \leq (n-1)^n\int_{-1}^\infty\frac{dt}{c_{*,t}(F)^n}
 \leq F(n-).
\end{equation}
Each of the two integrals multiplied by $(n-1)^n$ is equal to $F(n-)$ if and only if $F(n-1)=F(1)^{n-1}$. Moreover, for every realization $u$ of $F$,
\[
 (n-1)^n\int_{-1}^\infty
 \left(\frac1{c_{*,t}(F)}-\frac1{c_t(u)}\right)^n\,dt
 \leq F(n-)-I_n(u).
\]
We have $\lim_{t\to\infty}c_{*,t}(F)/t^{1/n}=+\infty$. There exists a toric indicator $v\in\mathcal F(\mathbb D^n)$ such that $c_t(v)=c_{*,t}(F)$ for all $t>-n$.
\end{theorem}

\begin{proof}
Put $k=n-1$ and $d=F(1)$. Let $u$ be a realization of $F$. Recall that $G(s)=e_n(\max(u,sg))$ depends only on $F$ by Corollary~\ref{gap:rec}. The function $G$ is continuous, $G(s)=s^n$ for $0\leq s\leq d$ and $G(s)$ increases to $F(n-)$ as $s\to\infty$.

\emph{A comparison of the extremal thresholds.} Let $\widehat G$ be the least concave majorant of $G$ on $[0,\infty)$. We put
\[
 a^k=\max_{s>0}\frac{G(s)}s,\qquad
 K(s)=\widehat G'_+(s)\quad(s\geq0),\qquad
 Z(r)=\int_0^r K(s)^{-1/k}\,ds.
\]
The maximum is attained since $G(s)\leq\min(s^n,F(n-))$. If it is attained at $b$, then $b\geq a\geq d$. The line $s\mapsto a^k s$ majorizes $G$ and agrees with $G$ at $0$ and $b$. Hence $\widehat G(s)=a^k s$ on $[0,b]$. Since $G\leq\widehat G\leq F(n-)$, $\widehat G$ is nondecreasing and tends to $F(n-)$ at infinity.

Let $\sigma$ be the positive measure on $[a,\infty)$ of mass $a^k$ such that $\sigma((s,\infty))=K(s)$ for $s\geq a$. Its first moment is $a^n+\int_a^\infty K(s)\,ds=F(n-)$. We consider the function $G_\sigma$ in \eqref{eq:last-profile} with $a$ in place of $d$. For $r\geq a$ we have $Z(r)=1+H(r)$ with $H$ as in Theorem~\ref{thm:last-slope}. We claim that
\begin{equation}\label{int:comparison}
 c_{*,t}(F)\geq c_{*,t}(G_\sigma)
 =\min_{r\geq a}\frac{1+t+k Z(r)}r,\qquad t\geq-1 .
\end{equation}

Fix $t\geq-1$ and put $r=1/c'_{t,-}(u)$. By \eqref{eq:initial-threshold-linear} and \eqref{eq:tangent-cutoff}, $r\geq d$ and
\[
 c_s(\max(u,rg))\leq c_t(u)+\frac{s-t}r,\qquad s>-n.
\]
Take a partition $0=s_0<s_1<\cdots<s_m=r$ and $1/a=b_1\leq\cdots\leq b_m$. Put
\[
 \rho=\sum_{i=1}^m b_i\,\Delta s_i.
\]
\newpage
Applying the construction in the proof of Lemma~\ref{lem:last-level} with $b_i$ in place of $d_i$, we obtain $w\in\mathcal E_{\rm loc}$ such that
\[
 w+\sum_{i=1}^{m-1}(b_{i+1}-b_i)\max(u,s_i g)\leq b_m \max(u,rg),\qquad
 e_n(w)\leq\sum_{i=1}^m b_i^n\,\Delta G_i.
\]
Since $\max(u,s_i g)=\max(u,rg,s_i g)$, we have
\begin{equation}\label{int:obstacles}
 w\leq \max(u,rg)/a,\qquad w\leq b_m \max(u,rg)-(b_mr-\rho)g.
\end{equation}
As in the proof of Lemma~\ref{lem:last-level}, for $0<c<c_{\rho-1}(w)$ the second inequality in \eqref{int:obstacles} gives
\[
 c b_m\leq c_{\rho-1+c(b_mr-\rho)}(\max(u,rg))
 \leq c_t(u)+\frac{\rho-1+c(b_mr-\rho)-t}r.
\]
Letting $c\uparrow c_{\rho-1}(w)$ gives the upper bound in
\begin{equation}\label{int:scalar}
 n\left(\frac{\rho}{e_n(w)}\right)^{1/n}
 \leq c_{\rho-1}(w)\leq 1+\frac{r c_t(u)-1-t}{\rho}.
\end{equation}
The lower bound follows from \eqref{eq:weighted-integral-bound} and the estimate after \eqref{eq:weighted-ordinary-threshold} with $\varepsilon=0$, which give
\begin{equation}\label{int:support}
 e_n(w)\geq I_n(w)\geq\frac{n^n\rho}{c_{\rho-1}(w)^n}.
\end{equation}

For $\lambda>1/a$ let $h(s)=\min(\lambda,K(s)^{-1/k})$. On each open interval where $\widehat G>G$, the function $\widehat G$ is affine. Indeed, around each point of this set we may replace $\widehat G$ on a sufficiently small closed interval by its chord and still have a concave majorant of $G$. Thus the measure $d(h^n)$ is supported on $\{\widehat G=G\}$. Integration by parts gives
\[
 \int_0^r h^n\,dG\leq\int_0^r h^n\,d\widehat G
 =\int_0^r h(s)^n K(s)\,ds\leq\int_0^r h(s)\,ds .
\]
In fact, the difference of the first two integrals is $h(r-)^n(G(r)-\widehat G(r))$. Take $b_i=h(s_{i-1})$ and let the mesh tend to zero. By bounded convergence, $\rho$ tends to $\int_0^r h(s)\,ds$ and the upper bound for $e_n(w)$ tends to $\int_0^r h^n\,dG$. Applying \eqref{int:scalar} and letting $\lambda \to\infty$, we obtain
\begin{equation}\label{int:level}
 r c_t(u)\geq 1+t+k Z(r).
\end{equation}
For $r\leq a$ we have $Z(r)=r/a$ and, since $t\geq-1$,
\[
 \frac{1+t+k Z(r)}r=\frac{1+t}r+\frac{k}{a}\geq\frac{1+t+k}a.
\]
Thus \eqref{int:level} and Theorem~\ref{thm:last-slope} give \eqref{int:comparison}.

By Corollary~\ref{cor:last-stability} applied to $G_\sigma$,
\[
 k^n\int_{-1}^\infty\frac{dt}{c_{*,t}(G_\sigma)^n}=G_\sigma(n-)=F(n-).
\]
Together with \eqref{int:comparison} and $c_{*,t}^{\rm tor}(F)\geq c_{*,t}(F)$, this gives \eqref{int:inequality}. If $F(k)=d^k$ (in particular when $n=2$), equality in both inequalities follows from Theorem~\ref{thm:last-slope} and Corollary~\ref{cor:last-stability}.

\emph{The equality case.} Suppose $k>1$ and the middle term of \eqref{int:inequality} equals $F(n-)$. The two functions in \eqref{int:comparison} are continuous, and the integrals of their reciprocal $n$th powers on $[-1,\infty)$ are equal. Hence $c_{*,t}(F)=c_{*,t}(G_\sigma)$ for $t\geq-1$. By \eqref{eq:real-thresholds} at order $k$ and Jensen's inequality on $[1-n,-1]$, for every realization $u$ we have
\[
 a^k\geq d\exp\left(-\int_{1-n}^{-1}\log c'_s(u)\,ds\right)
 \geq d\left(\frac{k-1}{c_{-1}(u)-1/d}\right)^{k-1}.
\]
Consequently
\[
 \frac{k}{a}=c_{*,-1}(F)\geq\frac1d+
 (k-1)\left(\frac d{a^k}\right)^{1/(k-1)}\geq\frac{k}{a}.
\]
Equality in the arithmetic--geometric mean inequality gives $a=d$.

Assume $F(k)>d^k$. Then $F(n-)>d^n$ by log-convexity. Since the middle integral in \eqref{int:inequality} equals $F(n-)$, there is $t>-1$ with $c_{*,t}(F)<(n+t)/d$. Take realizations $\varphi^{(j)}$ with $c_t(\varphi^{(j)})\to c_{*,t}(F)$ and put $r_j=1/c'_{t,-}(\varphi^{(j)})$. Since $K(s)\to0$, we have $Z(r)/r\to\infty$ as $r\to\infty$, so \eqref{int:level} implies that $(r_j)$ is bounded. Since $\widehat G(d)=d^n<F(n-)$, we have $K(d)>0$. Thus $Z$ is continuous at $d$ and $Z(d)=1$. The same inequality gives $r_j\geq d+\delta$ for some $\delta>0$ and all large $j$. By \eqref{int:level}, \eqref{int:comparison} and $c_{*,t}(F)=c_{*,t}(G_\sigma)$,
\[
 0\leq r_jc_t(\varphi^{(j)})-1-t-k Z(r_j)
 \leq r_j(c_t(\varphi^{(j)})-c_{*,t}(F))\longrightarrow0.
\]
For each $j$, choose $\lambda$ and then a partition as above, with $\varphi^{(j)},r_j$ in place of $u,r$, so that
\[
 |\rho_j-Z(r_j)|\leq 1/j,\qquad e_n(w^{(j)})\leq \rho_j+1/j .
\]
Since $1=Z(d)\leq Z(r_j)=O(1)$ by \eqref{int:level}, we get from \eqref{int:scalar}
\[
 n\left(\frac{\rho_j}{\rho_j+1/j}\right)^{1/n}
 \leq c_{\rho_j-1}(w^{(j)})
 \leq 1+\frac{k Z(r_j)+o(1)}{\rho_j}\longrightarrow n .
\]

We show that $e_k(w^{(j)})\to1$. By \eqref{int:obstacles} with $a=d$, we have $e_1(w^{(j)})\geq1$. By \eqref{metric:env1}, each $w^{(j)}$ has a logarithmic lower bound, so $\widehat e_i(w^{(j)})=e_i(w^{(j)})$ for $1\leq i\leq n$. Fix $0\leq \varepsilon<1$. By concavity and \eqref{eq:initial-threshold-linear}, $c_{s-1}(w^{(j)})\leq c_{-1}(w^{(j)})+\varepsilon$ for $0\leq s\leq \varepsilon$. Since $\rho_j\geq1-1/j$, we may apply the estimate after \eqref{eq:weighted-ordinary-threshold} on $[\varepsilon,\infty)$ for all large $j$. Thus
\[
 \begin{aligned}
 \rho_j+1/j&\geq e_n(w^{(j)})\geq I_n(w^{(j)})\\
 &\geq \varepsilon\left(\frac{k}{c_{-1}(w^{(j)})+\varepsilon}\right)^n
      +\frac{n^n(\rho_j-\varepsilon)}{c_{\rho_j-1}(w^{(j)})^n}.
 \end{aligned}
\]
The last term is $\rho_j-\varepsilon+o(1)$ since $(\rho_j)$ is bounded. Taking $\varepsilon=0$ gives $e_n(w^{(j)})-I_n(w^{(j)})\to0$ by \eqref{int:support}. For $\varepsilon>0$ we obtain $\liminf_j c_{-1}(w^{(j)})\geq k-\varepsilon$. Letting $\varepsilon\downarrow0$ and using $c_{-1}(w^{(j)})\leq k/e_1(w^{(j)})\leq k$, we obtain $c_{-1}(w^{(j)})\to k$. Hence \eqref{eq:weighted-equality-slice-gap} gives
\[
 \int_0^1\left(s^k e_k(w^{(j)})-
       \left(\frac{k}{c_{-1}(w^{(j)})}\right)^k\right)_+\,ds\longrightarrow0 .
\]
Since the integrand is nondecreasing in $s$, it tends to zero for each $0<s<1$. Thus $\limsup_j e_k(w^{(j)})\leq1$ by letting $s\uparrow1$. The reverse bound follows from $e_k(w^{(j)})\geq e_1(w^{(j)})^k\geq1$.

On the other hand, $e_k(\max(u,(d+\delta)g))>d^k$. In fact, equality would imply $e_i(\max(u,(d+\delta)g))=d^i$ for all $i\leq k$ by log-convexity. Starting with $e_1(u)=d$, we obtain successively, by \eqref{eq:cutoff-base},
\[
 \int_{[d,\infty)}\min(s,d+\delta)\,d\sigma_i^u(s)=d^{i+1},
 \qquad \sigma_i^u=d^i\delta_d,\qquad 1\leq i<k,
\]
and hence $F(k)=d^k$. By \eqref{int:obstacles} and Corollary~\ref{gap:rec},
\[
 e_k(w^{(j)})\geq d^{-k}e_k\big(\max(\varphi^{(j)},r_j g)\big)\geq d^{-k}e_k(\max(u,(d+\delta)g))>1
\]
for all large $j$, a contradiction. This proves the assertion on equality.

The estimate for an arbitrary realization follows from \eqref{int:inequality} and $(x-y)^n\leq x^n-y^n$ for $x\geq y\geq0$. Since $t\mapsto c_{*,t}(F)$ is nondecreasing,
\[
 \frac{t}{2c_{*,t}(F)^n}\leq\int_{t/2}^t\frac{ds}{c_{*,s}(F)^n}\longrightarrow0 .
\]
Finally, $t\mapsto c_{*,t}(F)$ is concave as the infimum of concave functions and equals $(n+t)/d$ for $-n<t\leq1-n$. The last assertion follows from Theorem~\ref{thm:inverse-threshold}{\rm(ii)}.
\end{proof}

The indicator in the last assertion of Theorem~\ref{int:envelope} need not realize $F$, as shown by Example~\ref{ex:fixed-profile-toric-gap}, where $c_{*,0}(F_\mu)<c_{*,0}^{\rm tor}(F_\mu)$.

\subsubsection{Quantiles of the last representing measure}

\begin{proposition}\label{prop:last-quantile}
Let $u\in\mathcal E_{\rm loc}$, $d=e_1(u)>0$ and $e_{n-1}(u)=d^{n-1}$. Put $\varepsilon=\widehat e_n(u)-I_n(u)$. Let $v$ be the indicator of Theorem~\ref{thm:inverse-threshold}{\rm(i)} for $f(s)=c_s(u)$, $s\geq-1$, with $e_n(v)=I_n(u)$. Then
\[
 e_n(\max(v,ag))\leq e_n(\max(u,ag))\quad(a\geq d),\quad
 e_t(v)\leq e_t(u)\quad(0<t<n).
\]
Equality at one order $n-1<t<n$ implies $\sigma_{n-1}^u=\sigma_{n-1}^v$ and $\widehat e_n(u)=I_n(u)$. For $\sigma=\sigma_{n-1}^u$ and $\eta=\sigma_{n-1}^v$, the decreasing quantiles defined in the proof of Theorem~\ref{thm:last-slope} satisfy
\[
 \int_0^{d^{n-1}}|Q_\sigma(x)-Q_\eta(x)|\,dx
 \leq\varepsilon+2\sqrt{\frac{n-1}{n}\big(\widehat e_n(u)+I_n(u)\big)\varepsilon}.
\]
\end{proposition}
\begin{proof}
Put $D=d^{n-1}$ and $\alpha=n/(n-1)$. By Theorems~\ref{thm:last-slope} and~\ref{thm:inverse-rigidity}, $f(-1)=(n-1)/d$ and $e_t(v)=e_t(u)=d^t$ for $0\leq t\leq n-1$. For $\mu=\sigma,\eta$ let $P_\mu$ be as in the proof of Theorem~\ref{thm:last-slope}. By that theorem and Corollary~\ref{cor:last-stability},
\[
 P_\sigma^{-1}(s+1)\leq f(s)=P_\eta^{-1}(s+1)\qquad(s\geq-1).
\]
For $r\geq0$ put $x=De^{-r}$, $U_\mu(r)=xQ_\mu(x)$ and
\[
 V(r)=x^\alpha\int_x^D(Q_\sigma-Q_\eta)(y)y^{-\alpha}\,dy .
\]
The integral equals $(P_\sigma-P_\eta)((n-1)x^{-1/(n-1)})$ and is nonnegative by the preceding inequality. Since $V$ is locally absolutely continuous, $V(0)=0$ and $V'+\alpha V=U_\sigma-U_\eta$ almost everywhere, we obtain
\[
 \int_x^D(Q_\sigma-Q_\eta)(y)\,dy
 =V(r)+\alpha\int_0^r V(s)\,ds\geq0 .
\]
For $a\geq d$, comparison and log-convexity give $e_{n-1}(\max(u,ag))=D$. By \eqref{eq:cutoff-base} and monotonicity of $Q_\sigma$,
\[
 e_n(\max(u,ag))=T_{n-1}^u(a)
 =\min_{0\leq x\leq D}\left(ax+\int_x^D Q_\sigma(y)\,dy\right).
\]
Using the same formula for $v$ and the inequality for the integrals of the quantiles gives $e_n(\max(v,ag))\leq e_n(\max(u,ag))$. For $0<a<d$, the integrals of $\min(a,r)$ against both \mbox{measures} equal $aD$. Integrating the inequality for these two integrals against $\theta(1-\theta)a^{\theta-2}\,da$ gives $e_{n-1+\theta}(v)\leq e_{n-1+\theta}(u)$ for $0<\theta<1$ by \eqref{gap:rec2}. Equality implies equality of the integrals of $\min(a,r)$ for all $a>0$ by continuity. Their right derivatives determine the measures, so $\sigma=\eta$ and $\widehat e_n(u)=I_n(u)$.

Extend $U_\mu$ and $V$ by zero to $r<0$. We have $\|U_\sigma\|_1=\widehat e_n(u)$ and $\|U_\eta\|_1=I_n(u)$, where $\|\cdot\|_1$ denotes the norm in $L^1(\mathbb R)$. Since $V(r)\to0$ by dominated convergence, letting $r\to\infty$ in the identity for the integral of $Q_\sigma-Q_\eta$ gives $\alpha\|V\|_1=\varepsilon$.
Since $e^rU_\mu(r)$ is nondecreasing on $\mathbb R$, we have $U_\mu(r+s)\geq e^{-s}U_\mu(r)$ for $s\geq0$. By translation invariance,
\[
 \|U_\mu(\cdot+s)-U_\mu\|_1
 =2\int_{\mathbb R}\big(U_\mu(r)-U_\mu(r+s)\big)_+\,dr\leq2s\|U_\mu\|_1 .
\]
Let $A_h$ denote averaging on $[r-h,r+h]$. Averaging the last estimate for the two translations by $\pm s$, $0\leq s\leq h$, gives $\|U_\mu-A_h U_\mu\|_1\leq h\|U_\mu\|_1$. Also $A_hV'(r)=(V(r+h)-V(r-h))/(2h)$, so $\|A_hV'\|_1\leq\|V\|_1/h$. Thus
\[
 \int_0^D|Q_\sigma-Q_\eta|\,dx=\|U_\sigma-U_\eta\|_1
 \leq h\big(\widehat e_n(u)+I_n(u)\big)+\varepsilon/(\alpha h)+\varepsilon .
\]
Taking the infimum over $h>0$ proves the assertion.
\end{proof}

\subsubsection{The last representing measure on the extended half-line}

We extend Theorem~\ref{thm:last-slope} to arbitrary psh germs $u$ with $e_1(u)=d>0$ and $\widehat e_{n-1}(u)=d^{n-1}$. For $b>d$, comparison and log-convexity give $e_i(\max(u,bg))=d^i$, $1\leq i\leq n-1$. By \eqref{eq:local-slope-measure}, there is a unique measure $\sigma$ of mass $d^{n-1}$ on $[d,\infty]$ such that
\begin{equation}\label{eq:compact-last}
 \sigma_{n-1}^{\max(u,bg)}=(r\mapsto\min(r,b))_*\sigma\qquad(b>d).
\end{equation}
Indeed, the measures $\sigma_{n-1}^{\max(u,bg)}$ agree with $\sigma_{n-1}^u$ on $[d,b)$ and have mass $d^{n-1}$. Thus $\sigma_{n-1}^u([d,\infty))\leq d^{n-1}$, and we put
\[
 \sigma=\sigma_{n-1}^u+\big(d^{n-1}-\sigma_{n-1}^u([d,\infty))\big)\delta_\infty .
\]

\begin{corollary}\label{cor:last-infinite}
Let $\sigma$ be any positive measure of mass $d^{n-1}$ on $[d,\infty]$. Among the above germs satisfying \eqref{eq:compact-last},
\[
 \min_u c_t(u)=\inf_{a\geq d}\frac{n+t+(n-1)H(a)}a,\qquad
 H(a)=\int_d^a\frac{dr}{\sigma((r,\infty])^{1/(n-1)}} .
\]
One toric indicator attains the minima for every $t>-n$.
\end{corollary}
\begin{proof}
Put $\sigma_b=(r\mapsto\min(r,b))_*\sigma$. Since $\sigma_b((r,\infty))=\sigma((r,\infty])$ for $d\leq r<b$ and is zero for $r\geq b$, Theorem~\ref{thm:last-slope} gives
\[
 c_t(\max(u,bg))\geq\min_{d\leq a\leq b}\frac{n+t+(n-1)H(a)}a.
\]
Let $b\to\infty$ and use \eqref{p7:cutoff-threshold-limit}.

For $0<x\leq d^{n-1}$ let $Q_\sigma(x)=\inf\{r\geq d:\sigma((r,\infty])\leq x\}$. The decreasing quantile of $\sigma_b$ is $Q_{\sigma_b}=\min(Q_\sigma,b)$. By \eqref{eq:inverse-indicator-diagram} and the proof of Theorem~\ref{thm:last-slope}, the minimizing indicator $\varphi_{\Gamma_b}$ for $\sigma_b$ has diagram
\[
 \Gamma_b=\{\xi\in\R_+^n:\xi_n\geq h_b(\xi_1+\cdots+\xi_{n-1})\},
 \qquad
 h_b(x)=x\int_x^d Q_{\sigma_b}(y^{n-1})\,\frac{dy}{y^2}\quad(0<x\leq d),
\]
where we take the limit at zero and put $h_b=0$ above $d$. Indeed, $f_{\sigma_b}^{-1}=P_{\sigma_b}-1$, so the indicator formula gives $h_b(x)=xP_{\sigma_b}((n-1)/x)/(n-1)$. Substituting $y=(n-1)/\lambda$ in the defining integral for $P_{\sigma_b}$ gives the stated formula.

Let $d<a<b$ and $\rho=\sigma((a,\infty])^{1/(n-1)}$. Then $h_a=h_b$ on $[\rho,\infty)$. If $\rho>0$, the graph of $h_a$ on $[0,\rho]$ is the segment joining $(0,a)$ to $(\rho,h_b(\rho))$. Since $h_a(x)\leq a(1-x/d)_+$ for $x\geq0$, it follows that $\Gamma_a$ is the closed convex hull of $\Gamma_b$ and $a\Delta$. Hence $\max(\varphi_{\Gamma_b},a\varphi_\Delta)=\varphi_{\Gamma_a}$. The $\varphi_{\Gamma_b}$ decrease and are bounded below by $d\log|z_1|$. Their limit $v$ is a toric psh indicator with $\max(v,ag)=\varphi_{\Gamma_a}+O(1)$ for every $a>d$. Thus $v$ satisfies \eqref{eq:compact-last}. Since $v\leq \varphi_{\Gamma_b}$, we have $c_t(v)\leq c_t(\varphi_{\Gamma_b})=\min_{d\leq a\leq b}(n+t+(n-1)H(a))/a$. Letting $b\to\infty$ gives the reverse inequality.
\end{proof}

For $\sigma=d^{n-1}\delta_\infty$ one obtains $v=d\max_{1\leq i\leq n-1}\log|z_i|$ and $c_t(v)=\min(n+t,n-1)/d$. For $t>-1$ the infimum over $a$ is not attained at any finite $a$.

\subsection{Reciprocal moments and the case of dimension two}\label{sec:reciprocal-moments}

Let $F$ be a realizable function on $(0,n)$. For $0\leq j<n$ put
\[
 \kappa_j(F)=\frac{1}{F(j)}\int_{[F(1),+\infty)}\frac{d\sigma_j(r)}{r}.
\]
In particular, $\kappa_0(F)=1/F(1)$. We first prove the inequality in Theorem~\ref{th:reciprocal} for $F(n-1)=F(1)^{n-1}$.

\begin{proposition}\label{prop:last-reciprocal}
Let $F$ be a realizable function on $(0,n)$ with $d=F(1)>0$. Suppose that $F(n-1)=d^{n-1}$. Then
\begin{equation}\label{p7:surface-reciprocal}
 c_{*,t}(F)\geq Q_t(F)\qquad(-n<t\leq0).
\end{equation}
Equality holds for $-n<t\leq-1$. For $-1<t\leq0$ equality holds if and only if $\sigma_{n-1}$ is concentrated at one point.
\end{proposition}
\begin{proof}
Put $k=n-1$. By \eqref{eq:last-profile} and Theorem~\ref{thm:intro-measures}, we have $F=G_{\sigma_k}$ and $\sigma_j=d^j\delta_d$ for $0\leq j<k$. Thus $\kappa_j(F)=1/d$ for $j<k$. For $t\leq-1$ the assertion follows from Theorem~\ref{thm:last-slope}. For $-1<t\leq0$ we have
\[
 Q_t(F)=\frac{k}{d}+(1+t)\kappa_k(F).
\]
Let $H$ be as in Theorem~\ref{thm:last-slope} for $\sigma_k$ and put $K(r)=\sigma_k((r,\infty))$. Fix $a\geq d$ with $H(a)<\infty$. Since $a/r-1\leq(a-r)_+/d$ for $r\geq d$, we have
\[
 a\kappa_k(F)-1\leq\frac1{d^{k+1}}\int_{[d,\infty)}(a-r)_+\,d\sigma_k(r)
 =\frac1d\int_d^a\left(1-\frac{K(r)}{d^k}\right)\,dr.
\]
For $0<y\leq1$ we have $k(y^{-1/k}-1)\geq1-y\geq(1+t)(1-y)$, with equality throughout only for $y=1$. Taking $y=K(r)/d^k$ and integrating on $(d,a)$ gives
\[
 kH(a)-\frac{k(a-d)}d\geq(1+t)\big(a\kappa_k(F)-1\big).
\]
Thus $(n+t+kH(a))/a\geq Q_t(F)$. Equality implies that $K(r)=d^k$ almost everywhere on $(d,a)$ and $\sigma_k((a,\infty))=0$, since $a/r-1<0$ for $r>a$. Hence equality holds precisely when $\sigma_k=d^k\delta_a$, also for $a=d$. Taking the minimum in \eqref{eq:last-threshold} proves the assertion.
\end{proof}

\newpage
\begin{corollary}\label{p7:surface-threshold}
Let $F$ be a realizable function on $(0,2)$ with $d=F(1)>0$, and let $\sigma_1$ be its first representing measure. For every $t>-2$, we have
\[
 c_{*,t}(F)=c_{*,t}^{\rm tor}(F)
 =\min_{a\geq d}\frac{1}{a}\left(2+t+\int_d^a\frac{ds}{\sigma_1((s,\infty))}\right),
\]
where the integral is zero for $a=d$ and $1/0=+\infty$. The same toric indicator attains the minimum for every $t>-2$. In the unrestricted class, the minimum is also attained when any admissible value of $e_2$ is prescribed.
\end{corollary}
\begin{proof}
For $n=2$ we have $F=G_{\sigma_1}$. The formula and simultaneous attainment follow from Theorem~\ref{thm:last-slope}. Proposition~\ref{p7:endpoint-independence} allows us to prescribe any admissible value of $e_2$ in the unrestricted class.
\end{proof}

\subsection{Increments of the weighted thresholds and the least common cutoff}\label{sec:increments}

Let $k=n-1$, $d>0$ and $d^n\leq E<\infty$.
\phantomsection\label{notation:increments}%
Put
\[
 \mathcal U(d,E)=\{u\in\PSH:e_1(u)=d,\ \widehat e_n(u)=E\},
 \qquad B^\sharp(r)=d+(E-d^n)\left(\frac r{kd}\right)^k
 \quad(r\geq k).
\]
For $k\leq x<y$, $r\geq k$ and $b\geq d$ write
\[
 \Delta_{d,E}(x,y)=\min_{x\leq r\leq y}
 \left(\frac{r-x}{d}+\frac{y-r}{B^\sharp(r)}\right),\qquad
 h_{r,b}(\tau)=\min\left(\frac{\tau}{d},\frac r d+\frac{\tau-r}{b}\right)
 \quad(\tau\geq0).
\]

For $x\leq r\leq y$ we have
$h_{r,b}(y)-h_{r,b}(x)=(r-x)/d+(y-r)/b$.

\begin{theorem}\label{thm:sharp-increments}
For $k\leq x<y$ we have
\[
 \min_{u\in\mathcal U(d,E)}\big(c_{y-n}(u)-c_{x-n}(u)\big)
   =\Delta_{d,E}(x,y).
\]
A toric indicator with $e_n=E$ attains the minimum. In particular, if $t\geq-1$, $x=n+t$ and $0<s\leq xB^\sharp(x)/(kd)$, then
\[
 \min_{u\in\mathcal U(d,E)}\big(c_{t+s}(u)-c_t(u)\big)=\frac{s}{B^\sharp(x)}.
\]
If $E>d^n$, the minimizing $r$ in the definition of $\Delta_{d,E}(x,y)$ is unique. It is $x$ when $y-x\leq xB^\sharp(x)/(kd)$ and otherwise is the unique solution in $(x,y)$ of
\[
 rB^\sharp(r)=kd(y-r).
\]
A germ $u\in\mathcal U(d,E)$ attains the minimum if and only if $c_{\tau-n}(u)=h_{r,B^\sharp(r)}(\tau)$ for this $r$ and all $\tau\geq0$. If $E=d^n$, every germ in $\mathcal U(d,E)$ satisfies $c_{\tau-n}(u)=\tau/d$.
\end{theorem}
\begin{proof}
Since $c_{\tau-n}(u)\leq\tau/d$, we have $E\geq I_n(u)\geq k^n\int_k^\infty(d/\tau)^n\,d\tau=d^n$ by \eqref{eq:weighted-integral-bound}. If $E=d^n$, we get $c_{\tau-n}(u)=\tau/d$ first for $\tau\geq k$ and then for $0\leq\tau\leq k$ by concavity. In this case we may take $u=d\varphi_\Delta$.

Suppose $E>d^n$ and put $1/b=c'_{y-n,+}(u)$. By concavity, the slope of the chord on $[x,y]$ lies in $[1/b,1/d]$. Hence we can choose $r\in[x,y]$, taking $r=x$ if $b=d$, such that
\[
 c_{y-n}(u)-c_{x-n}(u)=\frac{r-x}{d}+\frac{y-r}{b}.
\]
Since $c_{x-n}(u)\leq x/d$, the supporting line at $y$ gives
\[
 c_{\tau-n}(u)\leq c_{y-n}(u)+\frac{\tau-y}{b}
 \leq\frac rd+\frac{\tau-r}{b}\qquad(\tau\geq0).
\]
\newpage
Thus $c_{\tau-n}(u)\leq h_{r,b}(\tau)$ and, by \eqref{eq:weighted-integral-bound},
\begin{equation}\label{eq:increment-mass}
 E\geq I_n(u)\geq k^n\int_k^\infty\frac{d\tau}{h_{r,b}(\tau)^n}
 =d^n+(b-d)\left(\frac{kd}{r}\right)^k .
\end{equation}
Thus $b\leq B^\sharp(r)$ and $c_{y-n}(u)-c_{x-n}(u)\geq\Delta_{d,E}(x,y)$. Differentiating $(r-x)/d+(y-r)/B^\sharp(r)$ gives
\[
 \frac{B^\sharp(r)-d}{dB^\sharp(r)^2}
 \left(B^\sharp(r)-\frac{kd(y-r)}r\right).
\]
The function in parentheses is strictly increasing on $[x,y]$ and is positive at $y$. Hence the minimum is attained uniquely at $x$ if $y-x\leq xB^\sharp(x)/(kd)$ and otherwise at the unique zero of that function. In particular, $r<y$ at the minimum. Thus equality in the lower bound implies $b=B^\sharp(r)$ and equality in \eqref{eq:increment-mass}. By continuity, $c_{\tau-n}(u)=h_{r,b}(\tau)$ for $\tau\geq k$. Since $c_{-1}(u)=k/d$ and $c_{\tau-n}(u)\leq\tau/d$, concavity gives equality for $0\leq\tau\leq k$ as well. Conversely, the asserted formula for $c_{\tau-n}(u)$ gives equality.

For each $r\geq k$ take $b=B^\sharp(r)$ and put $f(s)=h_{r,b}(n+s)$ for $s\geq-1$. Then $f$ is increasing and concave, $f(s)/(n+s)$ is nonincreasing and $J(f)=E$ by the computation in \eqref{eq:increment-mass}. Since $f(-1)=k/d$, the extension in the proof of Theorem~\ref{thm:inverse-threshold}{\rm(i)} is $(n+s)/d$ on $[-n,-1]$. The indicator $v_r$ given by \eqref{eq:inverse-indicator-diagram} therefore satisfies
\[
 c_{\tau-n}(v_r)=h_{r,b}(\tau)\quad(\tau\geq0),\qquad
 e_1(v_r)=d,\qquad e_n(v_r)=\widehat e_n(v_r)=E.
\]
Taking the minimizing $r$ gives the assertion.
\end{proof}

For $r\geq k$, put $a=kd/r$, $b=B^\sharp(r)$ and $\psi=\max_{1\leq i\leq k}\log|z_i|$. The indicators in the preceding proof can be written as
\begin{equation}\label{eq:increment-model}
 v_r=\max\big(d\psi,a\psi+(d-a)\log|z_n|,b\log|z_n|\big),
\end{equation}
omitting the middle term when $a=d$. Indeed, for $f(s)=h_{r,b}(n+s)$ and $0<x\leq d$ we have
\[
 f^{-1}(k/x)+1=k\frac{d-x}{x}+k(b-d)\left(\frac1x-\frac1a\right)_+.
\]
Thus the lower boundary in the coordinates $x=\xi_1+\cdots+\xi_k$ and $\xi_n$ is given by
\[
 \xi_n=(d-x)_++(b-d)(1-x/a)_+,\qquad x\geq0.
\]
It joins $(0,b)$, $(a,d-a)$ and $(d,0)$ and continues along the horizontal axis. This gives \eqref{eq:increment-model}, also when $a=d$ or $b=d$.

\begin{corollary}\label{rec:bounded}
For $x>k$, the least $a>0$ such that
\[
 c_t(\max(u,ag))=c_t(u)\qquad(-n<t\leq x-n,\ u\in\mathcal U(d,E))
\]
is $B^\sharp(x)$. In particular, the least common cutoff for $-n<t\leq0$ is
\begin{equation}\label{eq:least-common-cutoff}
 a_*=B^\sharp(n)=d+(E-d^n)\left(\frac n{(n-1)d}\right)^{n-1}.
\end{equation}
\end{corollary}
\begin{proof}
For a fixed $u$, the least cutoff level is $b=1/c'_{x-n,-}(u)$ by \eqref{eq:tangent-cutoff} and its proof. Since $c_{\tau-n}(u)\leq h_{x,b}(\tau)$ for $\tau\geq0$, \eqref{eq:increment-mass} gives $b\leq B^\sharp(x)$. For $k\leq r<x$, take $v_r$ in \eqref{eq:increment-model}. Since $1/c'_{x-n,-}(v_r)=B^\sharp(r)$, any cutoff level which works for all $u\in\mathcal U(d,E)$ is at least $B^\sharp(r)$. Letting $r\uparrow x$, we get the reverse inequality.
\end{proof}

If $x>k$ and $E>d^n$, the inequality $1/c'_{x-n,-}(u)\leq B^\sharp(x)$ is strict. Indeed, equality in \eqref{eq:increment-mass} would give $c_{\tau-n}(u)=h_{x,B^\sharp(x)}(\tau)$ for $\tau\geq0$. Thus $1/c'_{x-n,-}(u)=d<B^\sharp(x)$, a contradiction. For the right derivative, the inequality $1/c'_{x-n,+}(u)\leq B^\sharp(x)$ becomes an equality for $v_x$.

Theorem~\ref{thm:sharp-increments} and Corollary~\ref{rec:bounded} remain valid with $\mathcal U(d,E)$ replaced by $\{u\in\mathcal E_{\rm loc}:e_1(u)=d,\ e_n(u)=E\}$. Indeed, $\widehat e_n(u)\leq E$ and $e_n(v_r)=E$ for the indicators in \eqref{eq:increment-model}.
\newpage

\section{Extremal mixed masses and weighted thresholds}\label{sec:paired}

We prove parts {\rm(i)} and {\rm(ii)} of Theorem~\ref{thm:extremal-duality}. For the lower bound in \eqref{pair:et}, we only assume \eqref{pair:data}.

\subsection{The weighted thresholds for a prescribed last representing measure}

Let $F$ and $\sigma$ be as in \eqref{pair:mass}. Put $k=n-1$, $a=d_k$, $D_0=1$ and $D_j=\prod_{i=1}^j d_i$ for $1\leq j\leq k$. With $\eta$ and $P$ as in Section~\ref{sec:paired-intro}, we write
\[
 K(s)=\sigma((s,\infty)),\qquad a_i(s)=\min(d_i,\eta(s)),\qquad
 \prod_{i=1}^k a_i(s)=K(s)\quad(s\geq0).
\]
Since $x\mapsto\prod_{i=1}^k\min(d_i,x)$ is continuous and strictly increasing on $[0,a]$, $\eta$ is nonincreasing and right-continuous. We have $a_i(s)=d_i$ for $0\leq s<a$. Splitting the integrals defining $P$ at $a$ gives
\begin{equation}\label{pair:cost}
 P(r)=
 \begin{cases}
 \displaystyle\sum_{i=1}^k(r/d_i-1)_+,&0\leq r\leq a,\\[4pt]
 \displaystyle P(a)+\int_a^r\sum_{i=1}^k\frac{1}{a_i(s)}\,ds,&r>a.
 \end{cases}
\end{equation}
Here and below $1/0=+\infty$. Since $\eta$ is nonincreasing, $P$ is convex and lower semicontinuous. As $K(s)\to0$, we have $P(r)/r\to+\infty$ as $r\to+\infty$. Since $P(d_1)=0$, the minimum below is attained. We prove that
\begin{equation}\label{pair:min}
 c_{*,t}(F)=c_{*,t}^{\rm tor}(F)
   =\min_{r\geq d_1}\frac{n+t+P(r)}r,\qquad t>-n .
\end{equation}

\begin{proposition}\label{dg:lower}
Let $u\in\mathcal E_{\rm loc}$ satisfy $\sigma_{i-1}^u=D_{i-1}\delta_{d_i}$ for $1\leq i\leq k$, and take $\sigma=\sigma_k^u$ in \eqref{pair:cost}. For every divisorial valuation $\nu$ centered at $0$ with $\nu(\m)=1$, we have
\begin{equation}\label{dg:cost}
 A_{\C^n}(\nu)\geq n+P(\nu(u)).
\end{equation}
In particular,
\[
 c_t(u)\geq\min_{r\geq d_1}\frac{n+t+P(r)}r\qquad(t>-n).
\]
\end{proposition}
\begin{proof}
By \eqref{eq:scalar-rows}, $\sigma_k^u$ has mass $e_k(u)=d_kD_{k-1}=D_k$. For $0<s<a$, \eqref{eq:scalar-dom} gives $K(s)\geq d_kD_{k-1}=D_k$. Thus $\supp\sigma_k^u\subset[a,\infty)$.

After a dilation and addition of a constant, we may assume that $u\leq d_1g$ on the unit ball. For a sequence $(K_R)$ as in Lemma~\ref{dg:flag}, put $r=\rho_K(u)$. Then $d_1\leq r<\infty$ by integration. We prove that $\delta\geq n+P(r)$. By \eqref{gap:rec1} we have
\begin{align}
 e_i(\max(u,sg))&=\prod_{j=1}^i\min(d_j,s)\qquad(1\leq i\leq k,\ s>0),\label{dg:cuts}\\
 e_n(\max(u,bg))-e_n(\max(u,sg))&=\int_s^b K(t)\,dt\qquad(a\leq s\leq b).\label{dg:tail}
\end{align}
Indeed, \eqref{dg:cuts} follows by induction on $i$. For $s\geq a$ we have $e_k(\max(u,sg))=e_k(u)=D_k$ and hence $e_n(\max(u,sg))=T_k^u(s)=\int_0^s K(t)\,dt$. This gives \eqref{dg:tail}.

Apply Lemma~\ref{dg:flag} to $(K_R)$ and the functions $\max(u,sg)$ for $s=r$, $s=\min(r,d_i)$, $1\leq i\leq k$, and, if $r>a$, for all rational $s\in(a,r)$. Let $y$ be the vector in \eqref{dg:normal} and put
\[
 Q_r=Q(\max(u,rg)),\qquad Q_s=\overline{\conv}(Q_r\cup s\Delta)\quad(0<s<r).
\]
Since $r\mathbf e_n\in Q_r$ and $y_n=1$, we have $r\geq h_{Q_r}(y)\geq\rho_K(\max(u,rg))=r$. For the chosen values of $s$, $Q(\max(u,sg))$ contains $s\Delta$ by Lemma~\ref{dg:flag} and $Q_r$ by \eqref{dg:inclusion}. Hence it contains $Q_s$. For $s=\min(r,d_i)$, \eqref{dg:cuts} gives $e_i(\max(u,sg))=e_i(\max(u,rg))$. Thus the sections of $Q(\max(u,sg))$ and $Q_r$ in the first $i$ coordinates coincide by \eqref{dg:sections}. In particular,
\begin{equation}\label{dg:axes}
 \min(r,d_i)\mathbf e_i\in Q_r\qquad(1\leq i\leq k).
\end{equation}
If $r\leq a$, then $y_i\geq\max(1,r/d_i)$ by $h_{Q_r}(y)=r$ and \eqref{dg:axes}. Thus $\sum_{i=1}^n y_i\geq n+P(r)$, as required.

Suppose $r>a$. Put $V(s)=n!\covol(Q_s)$ for $a\leq s\leq r$. Then $V$ is nondecreasing, $V(r)=e_n(\max(u,rg))$ and $V(s)\geq e_n(\max(u,sg))$ for the chosen values of $s$ in $[a,r]$ by \eqref{dg:sections}. Since $e_n(\max(u,sg))$ is continuous in $s$ by \eqref{dg:tail}, the last inequality holds on $[a,r]$ by monotonicity. It follows that
\begin{equation}\label{dg:interval}
 V(r)-V(s)\leq\int_s^r K(t)\,dt\qquad(a\leq s\leq r).
\end{equation}

For $x'=(x_1,\ldots,x_k)\in\R_+^k$ and $a\leq s\leq r$ put
\[
 H_s(x')=\min\{x_n\geq0:(x',x_n)\in Q_s\},\qquad
 b_s(x')=\sup_{\lambda>0}\lambda\big(s-H_r(x'/\lambda)\big).
\]
Write $y'=(y_1,\ldots,y_k)$. Since $r\mathbf e_n\in Q_r$ and $h_{Q_r}(y)=r$, we have
\[
 H_r(0)=r,\qquad H_r(x')\geq r-\langle y',x'\rangle,\qquad
 0\leq b_s(x')\leq\langle y',x'\rangle .
\]
The function $b_s$ is homogeneous of degree one. Applying convexity of $H_r$ to $x'/\lambda$ and $\widetilde x'/\lambda'$ with weights $\lambda/(\lambda+\lambda')$ and $\lambda'/(\lambda+\lambda')$, then taking suprema over $\lambda,\lambda'>0$, gives $b_s(x'+\widetilde x')\geq b_s(x')+b_s(\widetilde x')$.

For fixed $x'$, the function $s\mapsto b_s(x')$ is convex and nondecreasing. Denote its right derivative by $\dot b_s(x')$ for $a\leq s<r$. Since $H_r$ is lower semicontinuous and continuous on each open ray, we may take the supremum over positive rational $\lambda$. Thus $b_s(x')$ and $\dot b_s(x')$ are measurable in $(s,x')$.

We claim that
\begin{equation}\label{dg:axis-derivative}
 \dot b_s(x')\geq\frac{b_s(x')}{s}\geq\sum_{i=1}^k\frac{x_i}{d_i}
 \qquad(x'\in\R_+^k,\ a\leq s<r).
\end{equation}
For $x'=0$ all three terms vanish. If $x'\ne0$, then $H_r(x'/\lambda)=0$ for $\lambda=\sum_i x_i/d_i$ by \eqref{dg:axes} and convexity. This gives the second inequality. The supremum is attained since $\lambda(s-H_r(x'/\lambda))$ tends to $0$ as $\lambda\downarrow0$ and to $-\infty$ as $\lambda\to\infty$. For every maximizing $\lambda$ we have $b_s(x')\leq s\lambda$ and $b_{s+h}(x')\geq b_s(x')+h\lambda$ for $0<h<r-s$. Thus $\dot b_s(x')\geq\lambda\geq b_s(x')/s$.

By \eqref{dg:axes}, $Q_s$ is the closed convex hull of $Q_r$ and $s\mathbf e_n$. Taking the segments joining $s\mathbf e_n$ to points of $Q_r$, we obtain for $x'\ne0$
\[
 H_s(x')=s-\sup_{0<\lambda\leq1}\lambda\big(s-H_r(x'/\lambda)\big)
 \geq s-b_s(x').
\]
Taking the closure does not change the infimum of the heights since $H_r$ is lower semicontinuous and $0\leq H_r\leq r$. If $\dot b_s(x')\leq1$, every maximizing $\lambda$ for $b_s(x')$ is at most one, so equality holds. Since $H_{s+h}\geq H_s$ for $0<h<r-s$, we get
\[
 \liminf_{h\downarrow0}\frac{H_{s+h}(x')-H_s(x')}{h}
 \geq (1-\dot b_s(x'))_+ .
\]

Since $V(s)=n!\int_{\R_+^k}H_s(x')\,dx'$, Fatou's lemma gives, for almost every $s\in(a,r)$,
\begin{equation}\label{dg:derivative}
 V'(s)\geq n!\int_{\R_+^k}(1-\dot b_s(x'))_+\,dx'>0.
\end{equation}
Indeed, the integrand is positive near $0$ since, by convexity in $s$,
\[
 0\leq\dot b_s(x')\leq\frac{b_r(x')-b_s(x')}{r-s}\leq\frac{\langle y',x'\rangle}{r-s}.
\]
By monotonicity of $V$ and \eqref{dg:interval},
\begin{equation}\label{dg:order}
 \int_s^r V'(t)\,dt\leq V(r)-V(s)\leq\int_s^r K(t)\,dt\qquad(a\leq s\leq r).
\end{equation}
Since $K$ is nonincreasing, \eqref{dg:derivative} and \eqref{dg:order} imply $K(s)>0$ for $a\leq s<r$.

Put $\Omega=\{x'\in\R_+^k:\sum_i x_i<1\}$. Since $n=k+1$, we have $n!|\Omega|=n$ and $n!\int_\Omega x_i\,dx'=1$. For fixed $x'\in\Omega$ consider the function
\[
 s\longmapsto \frac{b_s((a_i(s)x_i)_i)}{\eta(s)}
       +s\sum_{i=1}^k\left(\frac1{d_i}-\frac1{\eta(s)}\right)_+x_i
 \qquad(a\leq s<r).
\]
By homogeneity the first term is $b_s((a_i(s)x_i/\eta(s))_i)$, and the coefficient of $sx_i$ in the second is $(1-a_i(s)/\eta(s))/d_i$. For fixed $s$, increasing any one of the ratios $a_i(s)/\eta(s)$ in $[0,1]$ cannot decrease the sum, by superadditivity and \eqref{dg:axis-derivative}. With the ratios fixed, the sum is nondecreasing in $s$. Since $a_i(s)/\eta(s)=\min(1,d_i/\eta(s))$ is nondecreasing, so is the above function. Taking all ratios equal to zero or to one gives the bounds $a\sum_i x_i/d_i$ and $\langle y',x'\rangle$, respectively.

Keeping the ratios fixed at their values at $s$ in the right difference quotient, we see that the derivative is at least
\[
 \frac{\dot b_s((a_i(s)x_i)_i)}{\eta(s)}
 +\sum_{i=1}^k\left(\frac1{d_i}-\frac1{\eta(s)}\right)_+x_i
\]
almost everywhere. Its integral over $(a,r)$ does not exceed $\langle y',x'\rangle-a\sum_i x_i/d_i$. Integrating over $\Omega$ and using Tonelli's theorem, we get
\[
 \sum_{i=1}^k(y_i-a/d_i)\geq
 \int_a^r\left[\frac{n!}{\eta(s)}\int_\Omega\dot b_s((a_i(s)x_i)_i)\,dx'
       +\sum_{i=1}^k\left(\frac1{d_i}-\frac1{\eta(s)}\right)_+\right]ds .
\]
In \eqref{dg:derivative} integrate over the image of $\Omega$ by $x_i\mapsto a_i(s)x_i$. Since the Jacobian is $K(s)$ and $(1-t)_++t\geq1$, we get
\[
 V'(s)+n!K(s)\int_\Omega\dot b_s((a_i(s)x_i)_i)\,dx'\geq nK(s)
\]
for almost every $s\in(a,r)$. Integrating over $(t,r)$ and using \eqref{dg:order} gives
\[
 n!\int_t^r K(s)\int_\Omega\dot b_s((a_i(s)x_i)_i)\,dx'\,ds
 \geq k\int_t^r K(s)\,ds\qquad(a\leq t<r).
\]
Since $1/(\eta K)$ is nondecreasing on $(a,r)$, this inequality holds on each of its superlevel sets, up to the endpoints. Integrating in the level over $(0,\infty)$ and applying Tonelli's theorem to each side gives
\[
 \int_a^r\frac{n!}{\eta(s)}\int_\Omega\dot b_s((a_i(s)x_i)_i)\,dx'\,ds
 \geq\int_a^r\frac{k}{\eta(s)}\,ds .
\]
As $1/\eta+(1/d_i-1/\eta)_+=1/a_i$ on $(a,r)$, we conclude that
\[
 \sum_{i=1}^k y_i\geq\int_0^r\sum_{i=1}^k\frac{1}{a_i(s)}\,ds=k+P(r).
\]
By \eqref{dg:normal}, $\delta\geq n+P(r)$. Using the coordinate tubes before Lemma~\ref{dg:flag} gives \eqref{dg:cost} by monotonicity of $P$.

If $s\mapsto c_{s-n}(u)$ is differentiable at $n+t$, take the sets constructed there for $n+t$. We get
\[
 c_t(u)=\frac{\delta+t}{r}\geq
 \min_{b\geq d_1}\frac{n+t+P(b)}b.
\]
Both sides are finite concave functions of $t>-n$. Continuity proves the assertion.
\end{proof}

\subsection{A toric indicator attaining the minimum}

\begin{proposition}\label{pair:realize}
Let $F$ be given by \eqref{pair:mass}. Then \eqref{pair:min} holds. Moreover, there exists a toric indicator $v\in\mathcal F(\mathbb D^n)$ such that $e_s(v)=F(s)$ for $0\leq s\leq n$ and $c_t(v)=c_{*,t}(F)$ for $t>-n$.
\end{proposition}
\begin{proof}
For $r\geq d_1$ with $P(r)<\infty$ put
\[
 y_i(r)=\max\left\{1,\int_0^r\frac{ds}{a_i(s)}\right\}
 \quad(1\leq i\leq k).
\]
Then $\sum_i y_i(r)=k+P(r)$ by \eqref{pair:cost}, since $y_i(r)=\max(1,r/d_i)$ for $r\leq a$ and $y_i(r)=\int_0^r ds/a_i(s)$ for $r\geq a$.
Let $\Gamma$ be the set of $x=(x',x_n)\in\R_+^k\times\R_+$ such that
\begin{equation}\label{pair:planes}
 x_n+\sum_{i=1}^k y_i(r)x_i\geq r
       \qquad(r\geq a,\ P(r)<\infty).
\end{equation}
For $a\leq b\leq\infty$, the inequalities in \eqref{pair:planes} with $r\leq b$ define the epigraph of
\begin{equation}\label{pair:height}
 H_b(x')=\int_{\{0<s<b:\,K(s)>0\}}
 \left(1-\sum_{i=1}^k\frac{x_i}{a_i(s)}\right)_+\,ds .
\end{equation}
Indeed, for these $r$,
\[
 r-\sum_{i=1}^k y_i(r)x_i=\int_{(0,r)}\left(1-\sum_{i=1}^k\frac{x_i}{a_i(s)}\right)\,ds .
\]
On $\{0<s<b:K(s)>0\}$ the integrand is nonincreasing and equals $1-\sum_i x_i/d_i$ on $(0,a)$. If this value is nonpositive, then $H_b(x')=0$. Otherwise the integrand is positive on an initial interval containing $(0,a)$. Take $r=a$ if this interval ends at $a$, and otherwise let $r$ tend to its right endpoint from within the interval, where $K(r)>0$ and hence $P(r)<\infty$. Thus the positive part of the supremum over $r$ is $H_b(x')$.

For $a\leq b<\infty$ the epigraph of $H_b$ equals $\overline{\conv}(\Gamma\cup b\Delta)$. It contains $\Gamma$ and $b\Delta$ since $y_i(r)\geq1$. If $K(b)=0$, then $H_b=H_\infty$. If $K(b)>0$, we have $H_b(x')=H_\infty(x')$ for $\sum_i x_i/a_i(b)\geq1$. On the simplex $\sum_i x_i/a_i(b)\leq1$, $H_b$ is affine and $H_b(0)=b$. Its graph there consists of the segments joining $(0,b)$ to the points $(x',H_\infty(x'))$ with $\sum_i x_i/a_i(b)=1$. This proves the reverse inclusion.

For $K(s)>0$ we use the simplex $\Omega$ of Proposition~\ref{dg:lower}. The change of variables $x_i\mapsto a_i(s)x_i$ gives
\[
 n!\int_{\R_+^k}\left(1-\sum_i x_i/a_i(s)\right)_+\,dx'
 =n!K(s)\int_\Omega\left(1-\sum_i x_i\right)\,dx'=K(s).
\]
Thus, for $a\leq b\leq\infty$, with $\min(\infty,r)=r$,
\begin{equation}\label{pair:volume}
 n!\int_{\R_+^k} H_b(x')\,dx'=\int_0^b K(s)\,ds
                 =\int_{[a,\infty)}\min(b,r)\,d\sigma(r).
\end{equation}
Taking $b=\infty$, we get $v=\varphi_\Gamma\in\mathcal F(\mathbb D^n)$ and $e_n(v)=\widehat e_n(v)=\int_{[a,\infty)}r\,d\sigma(r)$.

\newpage
Since $y_1(r)\geq\cdots\geq y_k(r)\geq1$, the epigraph of each $H_b$ is stable under transfer of any part of a coordinate to an earlier one. By \eqref{pair:height}, its section at $x_n=0$ is given by $\sum_i x_i/d_i\geq1$. For finite $b$ its indicator equals $\max(v,bg)+O(1)$. Lemma~\ref{em:coordinate} and Proposition~\ref{prop:diagonal} give
\[
 e_s(v)=F(s)\quad(0\leq s\leq k),\qquad e_k(\max(v,bg))=D_k\quad(b\geq a).
\]
For $k=1$ we use $e_s(v)=e_1(v)^s$ on $[0,1]$. By \eqref{eq:cutoff-base} and \eqref{pair:volume},
\[
 T_k^v(b)=e_n(\max(v,bg))=\int_{[a,\infty)}\min(b,r)\,d\sigma(r)\qquad(b\geq a).
\]
Since $T_k^v(a)=aD_k$ and $\sigma_k^v$ has mass $D_k$, we have $\sigma_k^v([d_1,a))=0$. Taking right derivatives for $b\geq a$ gives $\sigma_k^v((b,\infty))=K(b)$. The total masses agree, so $\sigma_k^v=\sigma$ and $e_s(v)=F(s)$ also for $k<s\leq n$.

For every $r\geq d_1$ with $P(r)<\infty$, the vector $y=(y_1(r),\ldots,y_k(r),1)$ satisfies $\min_i y_i=1$, $\sum_{i=1}^n y_i=n+P(r)$ and $h_\Gamma(y)\geq r$. The last inequality follows from \eqref{pair:planes} for $r\geq a$ and, for $r<a$, by multiplying \eqref{pair:planes} at $a$ by $r/a$. Consequently, by \eqref{em:toric},
\[
 c_t(v)\leq\min_{r\geq d_1}\frac{n+t+P(r)}r .
\]
By Proposition~\ref{dg:lower}, the reverse inequality holds for every realization of $F$.
\end{proof}

\subsection{Recovery of the last representing measure from extremal thresholds}\label{pair:recover}

For $\lambda\geq\sum_{i=1}^k 1/d_i$, let $h(\lambda)\in(0,a]$ be the unique number such that
\begin{equation}\label{pair:h}
 \sum_{i=1}^k\frac1{\min(d_i,h(\lambda))}=\lambda,\qquad
 D(\lambda)=\prod_{i=1}^k\min(d_i,h(\lambda)).
\end{equation}
Put $D(+\infty)=0$. The functions $h,D$ are continuous, strictly decreasing and piecewise smooth. On each interval of smoothness only the factors with $d_i>h(\lambda)$ vary. Hence
\[
 \frac{d}{d\lambda}\log D(\lambda)
 =-h(\lambda)\frac{d}{d\lambda}\sum_{i=1}^k\frac1{\min(d_i,h(\lambda))}
 =-h(\lambda).
\]
Thus $D'=-hD$ almost everywhere. If $\lambda\geq k/d_1$, then $h(\lambda)=k/\lambda$ and $(hD)(\lambda)=(k/\lambda)^n$.

\goodbreak
\begin{samepage}
\begin{proposition}\leavevmode\label{pair:inverse}
Let $f$ satisfy the conditions in Theorem~\ref{thm:inverse-threshold}{\rm(ii)}, $J(f)<\infty$ and $\chi(x)=f(x-n)$ for $x>0$, $\chi(0)=0$. Assume that $\chi$ is affine on $[i-1,i]$ with slope $1/d_i$ for $1\leq i\leq k$. Then there is a unique measure $\sigma$ in \eqref{pair:mass} such that $c_{*,t}(F)=f(t)$ for every $t>-n$. It is given by
\begin{equation}\label{pair:image}
 \sigma=\left(x\mapsto\frac1{\chi'_+(x)}\right)_*
       \big[(hD)(\chi(x))\,\chi'_+(x)\,dx\big]
\end{equation}
where the measure on the right is taken on $(k,\infty)$. In particular,
\begin{equation}\label{pair:mom}
 F(k+\theta)=\int_k^\infty (hD)(\chi(x))\,\chi'(x)^{1-\theta}\,dx,
                  \qquad 0\leq\theta\leq1 .
\end{equation}
\end{proposition}
\end{samepage}
\newpage
\begin{proof}
Since $J(f)<\infty$, $\chi$ is unbounded and hence strictly increasing by concavity. Define $\sigma$ by \eqref{pair:image}. We have $\chi(k)=\sum_{i=1}^k1/d_i$ and $0<\chi'_+(x)\leq1/a$ for $x>k$. Thus $\sigma$ is supported on $[a,\infty)$ and
\[
 \sigma([a,\infty))=D(\chi(k))=D_k,\qquad
 \int_{[a,\infty)}r\,d\sigma(r)=\int_k^\infty(hD)(\chi(x))\,dx<\infty,
\]
since $(hD)(\chi(x))=(k/\chi(x))^n$ for all large $x$. Taking moments gives \eqref{pair:mom}.

For $s\geq a$, the set $\{x>k:s\chi'_+(x)\geq1\}$ is an initial interval of $(k,\infty)$. Its complement is the set where $1/\chi'_+(x)>s$. Changing variables $\lambda=\chi(x)$ on this complement and using $D'=-hD$, we get
\[
 K(s)=D\left(\chi(k)+\int_{\{x>k:\,s\chi'_+(x)\geq1\}}\chi'_+(x)\,dx\right).
\]
By \eqref{pair:h}, the argument of $D$ is $\sum_i1/a_i(s)$, with both equal to $+\infty$ if $K(s)=0$. Using the slopes of $\chi$ on $[0,k]$, we obtain
\[
 \int_{\{x>0:\,s\chi'_+(x)\geq1\}}\chi'_+(x)\,dx
 =
 \begin{cases}
 \displaystyle\sum_{d_i\leq s}1/d_i,&0\leq s<a,\\[3pt]
 \displaystyle\sum_{i=1}^k1/a_i(s),&s\geq a.
 \end{cases}
\]
Since
\[
 \int_0^r\chi'_+(x)\mathbf1_{\{s\chi'_+(x)\geq1\}}\,ds=(r\chi'_+(x)-1)_+,
\]
\eqref{pair:cost} and Tonelli's theorem give
\[
 P(r)=\int_0^\infty(r\chi'_+(x)-1)_+\,dx
     =\sup_{x\geq0}\{r\chi(x)-x\}.
\]
The last equality follows since $r\chi'_+-1$ is nonincreasing and $\chi(0)=0$. For each $x>0$ the choice $r=1/\chi'_+(x)\geq d_1$ gives $P(r)=r\chi(x)-x$ by concavity. Thus $\chi(x)=\min_{r\geq d_1}(x+P(r))/r$ and Proposition~\ref{pair:realize} proves existence.

Conversely, let $\sigma$ be as in \eqref{pair:mass} and put $\chi(x)=c_{*,x-n}(F)$ for $x>0$, $\chi(0)=0$. By Proposition~\ref{pair:realize} and Theorem~\ref{thm:inverse-threshold}, $\chi$ is strictly increasing and unbounded, and $J(f)<\infty$ for $f(t)=\chi(n+t)$. If $i-1\leq x\leq i$, $1\leq i\leq k$, then
\[
 \frac{x+P(d_i)}{d_i}=\sum_{j<i}\frac1{d_j}+\frac{x-i+1}{d_i}.
\]
By \eqref{pair:cost} this number lies between the left and right derivatives of $P$ at $d_i$, even when some $d_j$ coincide. Hence for $x>0$ in this interval the minimum in \eqref{pair:min} is attained at $d_i$ and $\chi$ has slope $1/d_i$.

Since $P$ is convex and lower semicontinuous, it is the supremum of its affine minorants. Each has the form $r\mapsto r\lambda-x$ with $x\geq0$ since $P(0)=0$. For $x\geq0$ we have
\[
 r\lambda-x\leq P(r)\quad\text{for all }r\geq0
 \quad\Longleftrightarrow\quad \lambda\leq\chi(x).
\]
Indeed, it suffices to consider $r\geq d_1$ since $P=0$ on $[0,d_1]$. Now use \eqref{pair:min} for $x>0$ and $P(d_1)=0$ for $x=0$. Thus $P(r)=\sup_{x\geq0}\{r\chi(x)-x\}$.

For $s\geq a$, $K(s)>0$ if and only if $P$ is finite on a right neighborhood of $s$, by right continuity of $K$ and \eqref{pair:cost}. In this case $P'_+(s)=\sum_i1/a_i(s)$, so $K(s)=D(P'_+(s))$ by \eqref{pair:h}. This determines $K$ on $[a,\infty)$ and hence $\sigma$, including the mass $D_k-K(a)$ at $a$.
\end{proof}

\newpage
\subsection{The least mixed masses between orders \texorpdfstring{$n-1$ and $n$}{n-1 and n}}

We use the notation of Proposition~\ref{pair:inverse}.

\begin{proposition}\label{pair:top}
Let $u\in\mathcal E_{\rm loc}$ satisfy
\begin{equation}\label{pair:data}
 c_{i-n}(u)=\chi(i)\quad(1\leq i<k),\qquad
 c_{x-n}(u)=\chi(x)\quad(x\geq k).
\end{equation}
Then
\begin{equation}\label{pair:topmass}
 \widehat e_n(u)\geq\int_k^\infty (hD)(\chi(x))\,dx.
\end{equation}
\end{proposition}
\begin{proof}
On $[k,\infty)$ let $\widetilde\chi$ be the minimum of the right tangent at $k$ and finitely many tangents to $\chi$ at points of differentiability in $(k,\infty)$. On $[0,k]$ set $\widetilde\chi=\chi$. Let $\sigma$ be the measure given by Proposition~\ref{pair:inverse} for $t\mapsto\widetilde\chi(n+t)$. We use $K$, $P$, $y_i$ and $H_\infty$ for this measure as in Proposition~\ref{pair:realize}.

By \eqref{pair:image}, $\supp\sigma$ consists of the reciprocals of the slopes of $\widetilde\chi$ on $[k,\infty)$. For $r\in\supp\sigma$ the corresponding line is $x\mapsto(x+P(r))/r$, since a line attaining the minimum in \eqref{pair:min} inside an affine interval has the same slope.

By \eqref{pair:data} these lines are tangents to $x\mapsto c_{x-n}(u)$. Apply Lemma~\ref{em:top}, including the right tangent at $k$. Multiply the vector for $r$ by $r$ and write it as $(\widetilde y_1(r),\ldots,\widetilde y_k(r),1)$. By \eqref{em:feas} and \eqref{pair:data},
\begin{equation}\label{pair:sums}
 \sum_{j=1}^k\widetilde y_j(r)=k+P(r)=\sum_{j=1}^k y_j(r),\qquad
 \sum_{j=1}^i\widetilde y_j(r)\geq r\chi(i)\quad(1\leq i<k).
\end{equation}
Integrating in the last coordinate in \eqref{em:sectionbound} gives
\[
 \widehat e_n(u)\geq n!\int_{\R_+^k}
 \max_{r\in\supp\sigma}\left(r-\sum_{i=1}^k\widetilde y_i(r)x_i\right)_+\,dx'.
\]

For $K(s)>0$ put $\Omega_s=\{(a_i(s)x_i)_{i=1}^k:x'\in\Omega\}$, and put $\Omega_s=\varnothing$ if $K(s)=0$. Define $\Omega_{r-}$ using the left limits $a_i(r-)$. Since $K$ is constant between consecutive atoms, the sets $\Omega_{r-}\setminus\Omega_r$, $r\in\supp\sigma$, partition $\{H_\infty>0\}$ up to their boundaries. On each such set $H_\infty(x')=r-\sum_i y_i(r)x_i$ by \eqref{pair:height}. Hence the integrand above minus $H_\infty(x')$ is at least
\[
 \sum_{j=1}^k\big(y_j(r)-\widetilde y_j(r)\big)x_j
 =\sum_{i=1}^{k-1}(x_{i+1}-x_i)\sum_{j=1}^i\big(\widetilde y_j(r)-y_j(r)\big)
\]
by \eqref{pair:sums}. The sum on the right is zero for $k=1$.

Since $n!\int_\Omega x_i\,dx'=1$, for $i<k$ we have
\[
 n!\int_{\Omega_s}(x_{i+1}-x_i)\,dx'
 =\big(a_{i+1}(s)-a_i(s)\big)K(s).
\]
Both factors on the right are nonnegative and nonincreasing in $s$, since $a_{i+1}-a_i=\min(d_{i+1}-d_i,(\eta-d_i)_+)$. Thus the integral over $\Omega_{r-}\setminus\Omega_r$ is nonnegative. If it is positive, then $a_{i+1}(r-)>a_i(r-)$, so $a_j(s)=d_j$ for $j\leq i$ and $0\leq s<r$. By \eqref{pair:sums},
\[
 \sum_{j=1}^i y_j(r)=r\sum_{j=1}^i\frac{1}{d_j}=r\chi(i)
 \leq\sum_{j=1}^i\widetilde y_j(r).
\]

Thus the integral of the difference over each $\Omega_{r-}\setminus\Omega_r$ is nonnegative. Summing over $r$ and using \eqref{pair:volume} and \eqref{pair:mom}, we obtain
\[
 \widehat e_n(u)\geq n!\int_{\R_+^k}H_\infty(x')\,dx'
 =\int_{[a,\infty)}r\,d\sigma(r)=\int_k^\infty(hD)(\widetilde\chi(x))\,dx .
\]
Let the finite sets of tangents increase so that the points of contact become dense in $(k,\infty)$. Then $\widetilde\chi\downarrow\chi$. Since $hD$ is continuous and nonincreasing, monotone convergence gives \eqref{pair:topmass}.
\end{proof}

\newpage
\begin{corollary}\label{pair:last}
Let $u$ satisfy \eqref{pair:data}. For every $0\leq\theta\leq1$ we have
\begin{equation}\label{pair:lowerlast}
 \widehat e_{k+\theta}(u)\geq
 \int_k^\infty (hD)(\chi(x))\chi'(x)^{1-\theta}\,dx .
\end{equation}
If equality holds for some $0<\theta<1$, then $\sigma_k^u$ is given by \eqref{pair:image}.
\end{corollary}
\begin{proof}
Let $\sigma$ be the measure in \eqref{pair:image} and $v$ the indicator of Proposition~\ref{pair:realize} for this measure. We prove that
\begin{equation}\label{pair:comparison}
 T_k^u(b)\geq T_k^v(b)=\int_{[a,\infty)}\min(b,r)\,d\sigma(r),\qquad b>0 .
\end{equation}
Let $x>k$ be a point of differentiability of $\chi$ and put $b=1/\chi'(x)\geq a$. By concavity, $b\chi'(t)\geq1$ for almost every $t\in(k,x)$ and $b\chi'(t)\leq1$ for almost every $t>x$. Thus \eqref{pair:image} and $D'=-hD$ give
\[
 \begin{aligned}
 T_k^v(b)&=\int_k^\infty(hD)(\chi(t))\min(1,b\chi'(t))\,dt\\
 &=\int_k^x(hD)(\chi(t))\,dt+bD(\chi(x)).
 \end{aligned}
\]
By \eqref{eq:tangent-cutoff}, $\max(u,bg)$ satisfies \eqref{pair:data} with $\chi$ unchanged on $[0,x]$ and replaced by its tangent at $x$ on $[x,\infty)$. Since $e_n(\max(u,bg))=\widehat e_n(\max(u,bg))$, \eqref{eq:cutoff-base} and \eqref{pair:topmass} give
\[
 \begin{aligned}
 T_k^u(b)\geq e_n(\max(u,bg))
 &\geq\int_k^x(hD)(\chi(t))\,dt
       +\int_x^\infty(hD)\bigl(\chi(x)+(t-x)/b\bigr)\,dt\\
 &=\int_k^x(hD)(\chi(t))\,dt+bD(\chi(x))=T_k^v(b).
 \end{aligned}
\]

By \eqref{pair:image}, the closure of the set of these $b$ contains $\supp\sigma$. Hence \eqref{pair:comparison} holds on $\supp\sigma$ by continuity. Both transforms vanish at zero. On each bounded complementary interval of $\supp\sigma$ in $(0,\infty)$, $T_k^u$ is concave and $T_k^v$ is affine. On the unbounded complementary interval, if any, $T_k^u$ is nondecreasing and $T_k^v$ is constant. This proves \eqref{pair:comparison}.

For $\theta=0$, divide \eqref{pair:comparison} by $b$ and let $b\downarrow0$. For $\theta=1$ use \eqref{pair:topmass}. For $0<\theta<1$, by \eqref{eq:minkowski-T-moment},
\[
 \widehat e_{k+\theta}(u)-\widehat e_{k+\theta}(v)
 =\theta(1-\theta)\int_0^\infty
       \big(T_k^u(b)-T_k^v(b)\big)b^{\theta-2}\,db\geq0 .
\]
Together with \eqref{pair:mom}, this proves \eqref{pair:lowerlast}. In case of equality for some $0<\theta<1$, the nonnegative continuous difference $T_k^u-T_k^v$ vanishes identically. Taking right derivatives gives $\sigma_k^u=\sigma$.
\end{proof}

\subsection{A lower bound in terms of the sectional thresholds}

\begin{theorem}\label{pair:product}
Let $f$ satisfy the conditions in Theorem~\ref{thm:inverse-threshold}{\rm(ii)} with $J(f)<\infty$. Put $\chi(x)=f(x-n)$, $\chi(0)=0$ and
\[
 d_i=\frac1{\chi(i)-\chi(i-1)}\quad(1\leq i\leq n),\qquad D_0=1,\qquad D_j=\prod_{i=1}^j d_i\quad(1\leq j\leq n).
\]
Then, for $0\leq j<n$ and $0\leq\theta\leq1$,
\begin{equation}\label{pair:prod}
 e_{*,j+\theta}^{\rm tor}(f)\geq e_{*,j+\theta}(f)
                      \geq D_j d_{j+1}^{\theta}.
\end{equation}
Let $1\leq j<n$ and $0<\theta\leq1$. Either infimum equals the last term if and only if $\chi$ is affine on $[i-1,i]$ for each $1\leq i\leq j+1$ and, in case $j+1=n$, $\chi$ is affine on $[n-1,\infty)$.
\end{theorem}
\newpage
\begin{proof}
Let $u$ be a realization of $f$. For $j=0$ we have $e_\theta(u)=d_1^\theta$. For $\theta=0$ the assertion follows from \eqref{eq:real-thresholds} and Jensen's inequality.

Assume that $j\geq1$ and $0<\theta\leq1$. Put $m=j+1$ and let $\chi_m$ be as in Section~\ref{em:subsection}. Interpolate $\chi_m$ linearly at $0,1,\ldots,j$ on $[0,j]$ and leave it unchanged on $[j,\infty)$. The resulting function is concave since the slopes of the first $j$ intervals are $1/d_1,\ldots,1/d_j$ and $\chi'_+(j)\leq1/d_j$.

Use \eqref{pair:h} with $k=j$. If $m<n$, apply Corollary~\ref{pair:last} to the restriction in \eqref{em:cut}. Its thresholds are given by $\chi_m$ and its mass of order $j+\theta$ is at most $e_{j+\theta}(u)$. If $m=n$, apply the corollary to $u$ and use $e_{j+\theta}(u)\geq\widehat e_{j+\theta}(u)$. In both cases \eqref{pair:data} holds for the interpolated function in dimension $m$. We obtain
\[
 \begin{aligned}
 e_{j+\theta}(u)
 &\geq\int_j^\infty(hD)(\chi_m(x))\,\chi_m'(x)^{1-\theta}\,dx\\
 &\geq D_j\int_j^m\chi_m'(x)^{-\theta}\,dx
 \geq D_jd_m^\theta .
 \end{aligned}
\]
The last inequality follows from Jensen's inequality since $m-j=1$ and $\chi_m(m)-\chi_m(j)=1/d_m$.

To prove the second inequality, use $D'=-hD$, $D(+\infty)=0$ and $\chi_m(j)=\sum_{i=1}^j1/d_i$. We have
\[
 \int_j^\infty(hD)(\chi_m(x))\,\chi_m'(x)\,dx=D(\chi_m(j))=D_j .
\]
Moreover, $h\leq d_j$, $D(\chi_m(x))<D_j$ for $x>j$ and $0<\chi_m'(x)\leq1/d_j$ almost everywhere on $(j,\infty)$. Thus
\[
 0<(hD)(\chi_m(x))\,\chi_m'(x)<D_j
 \qquad\text{for almost every }x>j .
\]
Since $m-j=1$, the two functions $(hD)(\chi_m)\chi_m'$ and $D_j\mathbf1_{(j,m)}$ have the same integral on $(j,\infty)$. Hence the difference between the two sides of the second inequality is
\[
 \int_j^\infty
 \bigl(\chi_m'(x)^{-\theta}-(\chi'_-(m))^{-\theta}\bigr)
 \bigl((hD)(\chi_m(x))\,\chi_m'(x)-D_j\mathbf1_{(j,m)}(x)\bigr)\,dx .
\]
Both factors are nonpositive on $(j,m)$ and nonnegative on $(m,\infty)$ almost everywhere. Since the second factor is nonzero almost everywhere, equality implies that $\chi_m'(x)=\chi'_-(m)$ almost everywhere on $(j,\infty)$. Thus the second inequality is strict unless $\chi_m$ is affine on $[j,\infty)$.

Suppose that $\chi_m$ is affine on $[j,\infty)$ and that $\chi$ is not affine on some $[i-1,i]$, $1\leq i\leq j$. Since $\chi'=1/d_m$ on $(j,m)$, \eqref{eq:real-thresholds} and Jensen's inequality on each of the first $j$ intervals give
\[
 e_{j+\theta}(u)\geq d_m^\theta\exp\left(-\int_0^j\log\chi'(x)\,dx\right)>D_jd_m^\theta.
\]
In both cases the strict lower bound depends only on $f$, $j$ and $\theta$.

Conversely, suppose that $\chi_m$ is affine on each $[i-1,i]$, $1\leq i\leq j$, and on $[j,\infty)$. By Corollary~\ref{cor:diagonal-inverse} and Proposition~\ref{prop:diagonal}, the diagonal indicator in dimension $m$ with exponents $d_1,\ldots,d_m$ has thresholds $c_{x-m}=\chi_m(x)$ and mass $D_jd_m^\theta$ of order $j+\theta$. For the slope $1/d_i$, take the vector with coordinates $1/d_{\min(i,\ell)}$, $1\leq\ell\leq m$. These vectors satisfy \eqref{em:feas}. The last one defines the diagonal diagram and all the others dominate it coordinatewise. If $m<n$, Lemma~\ref{em:lift} gives a toric indicator realizing $f$ with the same mass.
\end{proof}

\newpage
\begin{proof}[Proof of parts {\rm(i)} and {\rm(ii)} of Theorem~\ref{thm:extremal-duality}]
Propositions~\ref{pair:realize} and~\ref{pair:inverse} give \eqref{pair:ct} and the assertions on $f$. Indeed, in the converse assertion, $f$ is nondecreasing by positivity and concavity, and unbounded since $J(f)<\infty$. Thus $f$ is strictly increasing. With $f(-n)=0$, the numbers $d_i$ of Theorem~\ref{pair:product} satisfy $0<d_1\leq\cdots\leq d_k$ and $f(t)=(n+t)/d_1$ for $-n<t\leq1-n$.

If $u$ satisfies \eqref{pair:data}, the increments of $x\mapsto c_{x-n}(u)$ on $[i-1,i]$ are $1/d_i$ for $1\leq i\leq k$. Hence \eqref{pair:prod} gives $e_s(u)\geq F(s)$ for $0\leq s\leq k$. For $k<s\leq n$, Corollary~\ref{pair:last} and \eqref{pair:mom} give $e_s(u)\geq\widehat e_s(u)\geq F(s)$. The indicator of Proposition~\ref{pair:realize} gives equality in \eqref{pair:et}.
\end{proof}

\goodbreak
\begin{samepage}
\begin{corollary}\leavevmode\label{pair:two}
Let $f$ be as in Theorem~\ref{pair:product}. For every $0\leq\theta\leq1$ we have
\begin{equation}\label{pair:twoformula}
 e_{*,1+\theta}(f)=e_{*,1+\theta}^{\rm tor}(f)=
 \begin{cases}
 \displaystyle\int_1^\infty\frac{\chi'(x)^{1-\theta}}{\chi(x)^2}\,dx,
       & n=2,\\[6pt]
 \displaystyle\int_1^2\frac{\chi'(x)^{1-\theta}}{\chi(x)^2}\,dx
       +\frac1{\chi(2)\chi'_-(2)^\theta},& n\geq3 .
 \end{cases}
\end{equation}
There is a toric indicator attaining both infima for all these orders.
\end{corollary}\nopagebreak
\vspace{-3.204bp}
\begin{proof}
For $n=2$, $\chi(x)=x/d_1$ on $[0,1]$ and $h(\lambda)=D(\lambda)=1/\lambda$. The first formula follows from Theorem~\ref{thm:paired} and \eqref{pair:mom}. If $n\geq3$, apply \eqref{em:cut} with $m=2$ and use the formula in dimension two for $\chi_2$. Since $\chi_2$ is affine on $[2,\infty)$ with slope $\chi'_-(2)$, we have
\[
 \int_2^\infty\frac{\chi_2'(x)^{1-\theta}}{\chi_2(x)^2}\,dx
 =\frac{1}{\chi(2)\chi'_-(2)^\theta}.
\]
For the reverse inequality take the planar indicator $v=\varphi_\Gamma$ of Propositions~\ref{pair:realize} and~\ref{pair:inverse} for $s\mapsto\chi_2(s+2)$. By \eqref{pair:mom}, $e_{1+\theta}(v)$ equals the right-hand side of \eqref{pair:twoformula} for $n\geq3$.

For each $x$ in the dense set of Section~\ref{em:subsection} for $m=2$, including $2$, put $r=1/\chi_2'(x)$. By \eqref{pair:min}, $P(r)=r\chi_2(x)-x$. Take the vector
\[
 \left(\frac{1+P(r)}r,\frac1r\right).
\]
It satisfies \eqref{em:feas} since the corresponding function equals the tangent $(t+P(r))/r$ on $[1,2]$ and equals $t(1+P(r))/r\geq t\chi_2(1)=\chi_2(t)$ on $[0,1]$.

Since $y_1(r)=1+P(r)$, each of these vectors gives an inequality in \eqref{pair:planes}. Hence the diagram of this family contains $\Gamma$. By comparison and Lemma~\ref{em:lift}, there exists a toric indicator realizing $f$ whose masses up to order two do not exceed those of $v$. The lower bound gives equality for all $0\leq\theta\leq1$.
\end{proof}
\end{samepage}

\section{Computation and comparison of extremal mixed masses}\label{sec:extremal-mixed-masses}

\begingroup
\setlength{\abovedisplayskip}{9pt plus 2pt minus 2pt}
\setlength{\belowdisplayskip}{\abovedisplayskip}
\setlength{\belowdisplayshortskip}{4pt plus 2pt minus 1pt}
Throughout this section, let $f$ satisfy the conditions of Theorem~\ref{thm:inverse-threshold}{\rm(ii)} with $J(f)<\infty$. We use $\chi$, $\chi_m$ and $d=1/f(1-n)$ as in Section~\ref{em:subsection}.

\subsection{Computation of the extremal mixed masses}\label{exm:computation}

\subsubsection{The toric infimum}
Suppose $\chi(s)=\min_{0\le i\le N}L_i(s)$ is piecewise affine with finitely many pieces. We retain only the affine functions which agree with $\chi$ on nonempty open intervals. Write $L_0(s)=s/d$ and denote the slopes of $L_i$ by $b_i>0$. We do not impose a common ordering on the coordinates of the normals.

\begin{proposition}\label{exm:toricfinite}
Choose $w^i\in\R_+^n$ subject to
\begin{equation}\label{exm:polytest}
 \min_j w^i_j=b_i,\qquad \sum_j w^i_j=L_i(n) .
\end{equation}
Suppose that for every corner $s\in(0,n)$ of $\chi$ there exists $\xi(s)$ such that
\begin{equation}\label{exm:cert}
 0\le \xi_j(s)\le1,\quad \sum_j\xi_j(s)=s,\qquad
 \langle w^i,\xi(s)\rangle\ge\chi(s)\quad(0\le i\le N).
\end{equation}
For $P=P(\{w^0,\ldots,w^N\})$ we then have
\[
 e_{*,t}^{\rm tor}(f)=\min_{\eqref{exm:polytest},\eqref{exm:cert}} e_t(\varphi_P)
 \qquad(0\le t\le n).
\]
The masses $e_t(\varphi_P)$ are given by the mixed facet formula in Section~\ref{sec:facet-formula}.
\end{proposition}
\begin{proof}
At $0$ and $n$, \eqref{exm:cert} holds with $0$ and $\one$, respectively. By linear interpolation it holds on $[0,n]$. Thus $\xi(s)/\chi(s)\in P$ for $0<s\le n$. For $y\in(0,\infty)^n$ we have
\[
 \chi(s)h_P(y)\le\langle y,\xi(s)\rangle
 \le\sum_i y_i+(s-n)\min_i y_i.
\]
For $s>n$ take $\xi(s)=\one+(s-n)\mathbf e_j$ with $y_j=\min_i y_i$. Then $\langle w^i,\xi(s)\rangle\ge L_i(s)\ge\chi(s)$, so the same estimate holds. By \eqref{em:toric}, $c_{s-n}(\varphi_P)\ge\chi(s)$. Taking $y=w^i$ gives the reverse inequality.

Conversely, let $u$ be a toric realization of $f$ with diagram $Q$. By Section~\ref{sec:facet-formula}, $u,\varphi_Q$ and $\max(u,\varphi_Q)$ have the same diagram $Q$ and residual mass $n!\covol(Q)$. Thus $d_{\widehat M}(u,\varphi_Q)\le d_{\MAzero}(u,\varphi_Q)=0$. Corollary~\ref{metric:mixed-tests} and \eqref{p7:min-threshold-cont} with $q=1$ give
\[
 e_t(u)=e_t(\varphi_Q),\qquad c_{s-n}(\varphi_Q)=\chi(s)\quad(s>0).
\]
On $\Sigma_n$ the numerator in \eqref{em:toric} is at least $\min(1,s/n)$, and $h_Q$ vanishes on the boundary since $Q$ has finite covolume. Hence the minimum is attained in the interior. For $s$ inside each affine piece choose a minimizing direction $w^i$ normalized by $h_Q(w^i)=1$. The corresponding supporting line agrees with $L_i$ by differentiability. Thus \eqref{exm:polytest} holds and $Q\subset P$.

For $0<s\le n$ we claim that
\[
 \chi(s)Q\cap\left\{\xi\in[0,1]^n:\sum_i\xi_i=s\right\}\ne\varnothing.
\]
Otherwise strict separation gives $y$ such that $\chi(s)h_Q(y)>\langle y,\xi\rangle$ for all $\xi$ in the second set. Since $Q+\R_+^n=Q$ and $h_Q$ vanishes on the boundary, we may relabel the coordinates so that $y_1\ge\cdots\ge y_n>0$. By monotonicity of $h_Q$ and \eqref{em:toric} applied to $(\max\{y_i,y_{\lceil s\rceil}\})_i$,
\[
 \chi(s)h_Q(y)\le S_y(s)
 =\max\left\{\langle y,\xi\rangle:\xi\in[0,1]^n,\ \sum_i\xi_i=s\right\},
\]
a contradiction. Any point of the intersection satisfies \eqref{exm:cert} since $Q\subset P$. By comparison, $e_t(\varphi_P)\le e_t(\varphi_Q)=e_t(u)$.

The set of normals and vectors satisfying \eqref{exm:polytest} and \eqref{exm:cert} is compact. Since all coordinates of the normals are at least $\min_i b_i>0$, for nearby families with diagrams $P,P'$ we have $(1+\varepsilon)P\subset P'\subset(1-\varepsilon)P$, where $\varepsilon\downarrow0$ as the families approach each other. For a fixed finite diagram the masses are continuous in the order by the logarithmic bounds and Lemma~\ref{mass:row}. Homogeneity and comparison give joint continuity in the normals and the order. Thus the minimum is attained.
\end{proof}

\newpage
Choose a countable dense set of differentiability points of $\chi$ in $(0,\infty)$. For each such $r$ use $b_r,L_r$ as in Section~\ref{em:subsection} with $m=n$ and put $a_r=1/b_r$. Let $\mathcal D_j$ and $\mathcal B_j$ be increasing finite sets exhausting these points and a dense subset of $[1,n]$, respectively. Choose them so that $\mathcal D_j\cap(0,1)\ne\varnothing$ and $1\in \mathcal B_j$ for every $j$. Use the same normal at points with the same tangent line.

Let $E_{j,t}$ be the minimum of $e_t(\varphi_P)$ for $P=P(\{w(r):r\in \mathcal D_j\})$, where
\begin{align}
 \min_i w_i(r)&=b_r,\qquad \sum_{i=1}^n w_i(r)=L_r(n),\label{exm:eq:row-general}\\
 \xi(s)&\in[0,1]^n,\quad \sum_i \xi_i(s)=s,\quad
 \langle w(r),\xi(s)\rangle\ge\chi(s)
       \quad (r\in \mathcal D_j,\ s\in \mathcal B_j).\label{exm:eq:test-general}
\end{align}
For each $s\in \mathcal B_j$ the same vector $\xi(s)$ must satisfy \eqref{exm:eq:test-general} for all $r\in \mathcal D_j$. The minima exist by compactness and the continuity established in the proof of Proposition~\ref{exm:toricfinite}.

\begin{theorem}\label{exm:thm:general-toric}
For every $0\le t\le n$ we have
\begin{equation}\label{exm:eq:general-toric}
 e_{*,t}^{\rm tor}(f)=\lim_{j\to\infty}E_{j,t},\qquad E_{j,t}\le E_{j+1,t}.
\end{equation}
For $n-1<t<n$, the residual masses of the indicators attaining $E_{j,t}$ are uniformly bounded in $j$ by a constant depending only on $\chi,n,t$. For each $n-1\le t\le n$, there exists a toric indicator attaining $e_{*,t}^{\rm tor}(f)$.
\end{theorem}

\begin{proof}
Put $k=n-1$. Let $u$ be a toric realization of $f$ with diagram $Q$. As in the proof of Proposition~\ref{exm:toricfinite}, for each $r\in\mathcal D_j$ take a minimizing direction $w(r)$ in \eqref{em:toric} with $h_Q(w(r))=1$. The supporting line at $r$ is $L_r$, so \eqref{exm:eq:row-general} holds. For $s\in\mathcal B_j$, the same separation argument gives $\xi(s)\in\chi(s)Q$ satisfying \eqref{exm:eq:test-general}. Since $Q\subset P$, comparison gives $E_{j,t}\le e_t(u)$ and hence $E_{j,t}\le e_{*,t}^{\rm tor}(f)$. Omitting normals and conditions gives $E_{j,t}\le E_{j+1,t}$.

For every admissible family, \eqref{exm:eq:row-general} gives $w(r)=\one/d$ for the line $s/d$. Hence $\sum_i x_i\ge d$ on $P$, while \eqref{exm:eq:test-general} gives $d\,\xi(1)\in P$ and $\sum_i d\,\xi_i(1)=d$. Thus $e_1(\varphi_P)=d$ and, by Section~\ref{em:subsection},
\[
 E_{j,t}=d^t=e_{*,t}^{\rm tor}(f)\qquad(0\le t\le1).
\]
When $n=2$, every toric realization of $f$ attains the infimum at $t=k=1$.

If a family of normals satisfies \eqref{exm:eq:test-general} on the dense set, compactness gives the same condition on $[1,n]$. For $0\le s\le1$ take $\xi(s)=s\xi(1)$. If the diagram has finite covolume, its indicator realizes $\chi$ by the first part of the proof of Proposition~\ref{exm:toricfinite}, since the infimum of the selected supporting lines is $\chi$ by density and concavity.

For a finite or countable family satisfying these conditions, choose $p$ with $\xi_p(1)\le1/2$. We may take
\begin{equation}\label{exm:eq:quarter-test}
 s-\xi_p(s)\ge s/2
\end{equation}
at every prescribed level. Indeed, if $s>1$ and $\xi_p(s)>s/2$, then $s<2$. On the segment joining $\xi(s)$ to $s\xi(1)$ take the point whose $p$th coordinate is $s/2$. The other coordinates are nonnegative and sum to $s/2$, so the point belongs to $[0,1]^n$. Both endpoints satisfy the scalar product inequalities in \eqref{exm:eq:test-general} since $s\chi(1)\ge\chi(s)$. Thus we may use this point in place of $\xi(s)$.

Put $C_r=L_r(0)$. For any line with $C_r\ge2k/d$ we may replace its normal by
\begin{equation}\label{exm:eq:balanced-normal}
 w_p=b_r,\qquad w_i=b_r+C_r/k\quad(i\ne p).
\end{equation}
Indeed, \eqref{exm:eq:quarter-test} gives $\langle w,\xi(s)\rangle=b_rs+(C_r/k)(s-\xi_p(s))\ge s/d\ge\chi(s)$. Since $C_r\ge\chi(s)-s/a_r$ for every $s>0$ and $\chi$ is unbounded, $C_r\to\infty$ as $a_r\to\infty$. Fix $a_0>d$ so large that $C_r\ge2k/d$ whenever $a_r>a_0$.

Let $P$ be the diagram of any family of normals of the form \eqref{exm:eq:balanced-normal}. Put $y=k^{-1}\sum_{i\ne p}x_i$ and, for $y>0$, $s=k+x_p/y$. Each such normal satisfies
\[
 \langle w,x\rangle=b_r\sum_i x_i+C_r y=yL_r(s)\ge y\chi(s).
\]
Hence $y<1/\chi(s)$ outside $P$ for $y>0$. Since $x_p=(s-k)y$ and the simplex $\sum_{i\ne p}x_i<ky$ in $\R_+^k$ has volume $(ky)^k/k!$, we obtain
\begin{equation}\label{exm:eq:balanced-budget}
 n!\covol(P)\le\frac{n!k^k}{(k-1)!}\int_k^\infty\int_0^{1/\chi(s)}y^k\,dy\,ds
 =k^n\int_k^\infty\chi(s)^{-n}\,ds=J(f).
\end{equation}

\smallskip
\noindent\emph{Boundedness of the residual masses.}
Let $t=k+\theta$, $0<\theta<1$. For a finite family of normals defining $P$, put $a_i=1/\min_j w_j^i$. Let $\mu_i$ be $n!/a_i$ times the volume of the cone from $0$ to the facet $\langle w^i,x\rangle=1$ of $P$. Put $\mu_i=0$ for redundant inequalities. By the mixed facet formula in Section~\ref{sec:facet-formula},
\begin{equation}\label{exm:eq:facet-budget}
 \sigma_k^{\varphi_P}=\sum_i\mu_i\,\delta_{a_i},\qquad
 e_{k+\alpha}(\varphi_P)=\sum_i a_i^\alpha\mu_i
 \qquad(0\le\alpha\le1).
\end{equation}
If some defining half-spaces are omitted, the facets in the remaining hyperplanes can only increase. Hence the corresponding coefficients $\mu_i$ cannot decrease. By comparison, the total $\sum_i\mu_i$ cannot increase.

Choose a family of normals attaining $E_{j,t}$. For $c\ge a_0$ omit all normals with $a_i>c$. The decrease of $e_t$ is at least
\[
 \sum_{a_i>c}(a_i^\theta-c^\theta)\mu_i .
\]
Indeed the sum of the increases of the remaining coefficients $\mu_i$ is at most $\sum_{a_i>c}\mu_i$. Replace the omitted normals by those given in \eqref{exm:eq:balanced-normal}. The increase of $e_t$ is bounded by the mass of order $t$ of the indicator defined only by the new normals. This follows from \eqref{exm:eq:facet-budget}, since intersection with the retained half-spaces cannot increase the volume of any new facet and the volumes of the retained facets cannot increase. Since the new family satisfies the required conditions, minimality gives the same upper bound for the decrease.

Index the levels $a_r>a_0$ in increasing order as $a_1,a_2,\ldots$, keeping $a_0$ fixed. Write $C_i$ for their intercepts and $\mu_i$ for their coefficients in \eqref{exm:eq:facet-budget}. Distinct supporting lines have distinct slopes. Let $\mu_i'$ be the coefficients for the family consisting only of the normals \eqref{exm:eq:balanced-normal} at these levels. If $a_{i-1}\le c<a_i$, then
\begin{equation}\label{exm:eq:tail-exchange}
 \sum_{a_h>c}(a_h^\theta-c^\theta)\mu_h
 \le a_i^\theta(k/C_i)^k+\sum_{h>i}a_h^\theta\mu_h'.
\end{equation}
Indeed, the affine functions defining these hyperplanes in the $p$th direction are
\[
 a_h-(k+a_h C_h)y,\qquad y=\frac1k\sum_{j\ne p}x_j.
\]
For $h>i$, wherever the $h$th affine function exceeds the $i$th, it also exceeds all the preceding affine functions. Indeed $a_h C_h$ is the value at $a_h$ of the convex function $a\mapsto\sup_{s>0}(a\chi(s)-s)$. The assertion follows from the monotonicity of the secant slopes on either side of $a_i$. Thus only the volume of the first remaining facet can increase. Its projection lies in $y\le 1/C_i$, and its coefficient is $k!$ times the projected volume. This proves \eqref{exm:eq:tail-exchange}.

Integrate \eqref{exm:eq:tail-exchange} against $(1-\theta)c^{-\theta}\,dc$ on $(a_0,\infty)$, extending both sides by zero outside the intervals $[a_{i-1},a_i)$. The integral on the left is at least
\[
 (1-\theta)\sum_{a_h>2a_0}\mu_h
 \int_{a_h/2}^{a_h}(a_h^\theta-c^\theta)c^{-\theta}\,dc
 =\frac{1+\theta-2^\theta}{2}\sum_{a_h>2a_0}a_h\mu_h .
\]
Changing the order of summation and using \eqref{exm:eq:balanced-budget}, we obtain for the second term on the right
\[
 \sum_{h\ge2}a_h^\theta\mu_h'(a_{h-1}^{1-\theta}-a_0^{1-\theta})
 \le\sum_h a_h\mu_h'\le J(f).
\]
Since $a_i^\theta(a_i^{1-\theta}-a_{i-1}^{1-\theta})\le a_i-a_{i-1}$, the integral of the first term is at most
\[
 k^k\sum_{a_i>a_0}\frac{a_i-a_{i-1}}{C_i^k}
 \le \frac{2^n}{k}J(f).
\]
Indeed, the intervals $[a_{i-1}C_i,a_i C_i]$ lie in $[k,\infty)$ and have disjoint interiors since $a_0>d$, $C_i\ge2k/d$ and the intercepts increase. On each such interval $\chi(s)\le C_i+s/a_i\le2C_i$. The cones of level at most $2a_0$ have disjoint interiors and lie in $\sum_{j=1}^n x_j\le2a_0$. It follows that
\begin{equation}\label{exm:eq:uniform-budget}
 e_n(\varphi_P)\le(2a_0)^n+
 \frac{2(1+2^n/k)J(f)}
      {1+\theta-2^\theta}.
\end{equation}

\smallskip
\noindent\emph{The limit.}
By a diagonal argument, we may assume that the normals and the vectors $\xi(s)$ of the minimizing families converge for each fixed index. Let $P_i$ be the diagram of the limiting normals indexed by $\mathcal D_i$, and put $P_\infty=\bigcap_i P_i$. By comparison and continuity for finite families of normals, we have
\[
 e_t(\varphi_{P_i})\le\lim_j E_{j,t}.
\]
For $t>k$ the residual masses of these diagrams are uniformly bounded by \eqref{exm:eq:uniform-budget} when $t<n$, and by $e_{*,n}^{\rm tor}(f)$ when $t=n$. Hence $\covol(P_\infty)<\infty$. Since $P_i\downarrow P_\infty$, the definition in Section~\ref{sec:mixed-mass-metrics} and monotone convergence of the covolumes give
\[
 d_{\MAzero}(\varphi_{P_i},\varphi_{P_\infty})^n
 =e_n(\varphi_{P_\infty})-e_n(\varphi_{P_i})\longrightarrow0.
\]
By Corollary~\ref{metric:mixed-tests} we obtain
\[
 e_t(\varphi_{P_\infty})\le\lim_j E_{j,t}.
\]
By the preceding characterization, $c_{s-n}(\varphi_{P_\infty})=\chi(s)$ for $s>0$. Hence $\varphi_{P_\infty}$ attains the infimum.

It remains to consider $1<t\le k$, so $k\ge2$. Fix $0<\varepsilon\le d/2$ and let $P_\varepsilon$ be the diagram of the limiting normals with $C_r<k/\varepsilon$. The corresponding $a_r$ are bounded since $C_r\to\infty$ as $a_r\to\infty$. Thus $P_\varepsilon$ has finite covolume and the preceding argument applied to finite subfamilies gives $e_t(\varphi_{P_\varepsilon})\le\lim_j E_{j,t}$.

For the remaining normals we have $C_r\ge k/\varepsilon\ge2k/d$. Replace them by \eqref{exm:eq:balanced-normal} and let $Q_\varepsilon$ be their diagram, with $Q_\varepsilon=\R_+^n$ if there are none. By \eqref{exm:eq:balanced-budget} the intersection $P_\varepsilon\cap Q_\varepsilon$ has finite covolume and its indicator realizes $\chi$ by the preceding characterization. Since $\varepsilon\mathbf e_i\in Q_\varepsilon$ for $i\ne p$ and $P_\varepsilon+Q_\varepsilon\subset P_\varepsilon\cap Q_\varepsilon$, on a general hyperplane through zero we have
\[
 \varphi_{P_\varepsilon\cap Q_\varepsilon}\ge\varphi_{P_\varepsilon}+\varepsilon g-O(1)
 \ge (1+\varepsilon/d)\varphi_{P_\varepsilon}-O(1).
\]
Indeed the coordinates other than the $p$th form a linear coordinate system on the hyperplane, and the normal corresponding to the line $s/d$ gives $\varphi_{P_\varepsilon}\le d\cdot g+O(1)$. Apply Lemma~\ref{em:section} to the radial cutoffs of the intersection at levels tending to infinity and to $\varphi_{P_\varepsilon}$, choosing a common general hyperplane for these countably many germs. By comparison and Proposition~\ref{mass:singlecut} we obtain
\[
 e_{*,t}^{\rm tor}(f)\le(1+\varepsilon/d)^t\lim_j E_{j,t}.
\]
Letting $\varepsilon\downarrow0$ proves \eqref{exm:eq:general-toric}. For $k\ge2$, attainment at $t=k$ follows from Theorem~\ref{em:integer}.
\end{proof}

\begin{corollary}\label{exm:cor:toric-lsc}
Let $f_i,f$ satisfy the conditions of Theorem~\ref{thm:inverse-threshold}{\rm(ii)} with $J(f_i),J(f)<\infty$ in the same dimension, with $f_i(\tau)\to f(\tau)$ for $\tau>-n$. If $0\le t_i\le n$ and $t_i\to t$, then
\[
 e_{*,t}^{\rm tor}(f)\le\liminf_{i\to\infty} e_{*,t_i}^{\rm tor}(f_i).
\]
\end{corollary}
\begin{proof}
Passing to a subsequence, we may assume that the infima converge to their finite lower limit. Choose toric realizations $u^{(i)}$ of $f_i$ with $e_{t_i}(u^{(i)})\le e_{*,t_i}^{\rm tor}(f_i)+1/i$. Fix $\mathcal D_j,\mathcal B_j$ for $f$. For each $r\in\mathcal D_j$ choose a minimizing direction for $u^{(i)}$ as in Theorem~\ref{exm:thm:general-toric}. By the secant inequalities, the slopes of the supporting lines converge to $b_r$ even if $f_i$ is not differentiable at $r-n$. Thus the normals are bounded and their coordinates are bounded away from zero for large $i$. Pass to a subsequence on which they and the vectors $\xi(s)$, $s\in\mathcal B_j$, converge. The limits satisfy \eqref{exm:eq:row-general} and \eqref{exm:eq:test-general}. If several limiting lines coincide, keep one normal for each distinct line. This only enlarges the diagram. By comparison and the joint continuity in Proposition~\ref{exm:toricfinite}, the lower limit is at least $E_{j,t}$. Let $j\to\infty$.
\end{proof}

\subsubsection{Approximation by ideals}
Let $(\tau_\ell)$ be an enumeration of the rationals in $(-n,\infty)$. Choose a positive integer $m_1$ with $m_1d>n$ and put $m_{i+1}=2m_i$ for $i\ge1$. For each $i$ choose a positive integer $h_i$ with $f(h_i)>m_i$. For $M>0$ consider finite sequences of proper ideals $I_1,\ldots,I_N$ in $\mathcal O_{\C^n,0}$ with
\begin{gather}
 \m^{h_i}\subset I_i,\quad u^{(i)}=m_i^{-1}u_{I_i},\quad e_n(u^{(i)})\le M\quad(1\le i\le N),\qquad
 I_{i+1}\subset I_i^2\quad(i<N),\label{exm:chain}\\
 0\le\frac1{f(\tau_\ell)}-\frac1{c_{\tau_\ell}(u^{(i)})}
 \le \frac1{m_i}\max\left(1,\frac n{n+\tau_\ell}\right)
 \qquad(1\le \ell\le i\le N).\label{exm:chain2}
\end{gather}
Write $A_{N,t}(M)$ for the minimum of $e_t(u^{(N)})$ over all such sequences of ideals, and $A_{N,t}^{\rm tor}(M)$ for the same minimum with monomial ideals. The minimum over the empty set is $+\infty$.

\begin{theorem}\label{exm:allreal}
For each $0\le t\le n$ we have
\begin{align}
 e_{*,t}(f)&=\inf_{M>0}\lim_{N\to\infty} A_{N,t}(M),\label{exm:limgen}\\
 e_{*,t}^{\rm tor}(f)&=\inf_{M>0}\lim_{N\to\infty} A_{N,t}^{\rm tor}(M).\label{exm:limtor}
\end{align}
For fixed $M$, both sequences are nondecreasing and their limits give the minima in the corresponding classes with $e_n(u)\le M$, whenever these classes are nonempty. If $b_\infty=\lim_{s\to\infty}\chi'_+(s)>0$, one may use the single bound $M=b_\infty^{-n}$ in both formulas. In that case both infima are attained for every order.
\end{theorem}

\begin{proof}
For fixed $h$, an ideal containing $\m^h$ is determined by a subspace of the Taylor polynomials of degree $<h$ invariant under truncated coordinate multiplication. Use the finitely many matrix charts obtained by choosing pivot columns, and append the monomials of degree $h$ to the basis. A finite test will mean a finite combination of polynomial equalities and nonvanishings in the entries of these matrices. Invariance and the inclusions in \eqref{exm:chain} are rank conditions, using truncation at $\max(h_{i+1},2h_i)$ for an adjacent pair. Section~\ref{sec:comparison-algebra} gives finite tests for the masses. We prove the corresponding assertion for the entire threshold function by one-variable estimates of the type used in \cite{PS00}.

For $s\to\infty$ write $[w]_{s,b}=\min(b,\max(0,-s^{-1}\log|w|))$ and use $[0]_{s,b}=b$. Apply the same convention to norms. Fix rational numbers $0<\eta\leq b$. Given a polynomial tuple $F$ of bounded length and degree in dimension $m$, there is a finite partition by finite tests such that on each part finitely many compact rational polytopes carry rational affine functions $\beta,a_j,\mu$. We have $\eta\le\beta\le b$, and $\beta,a_j$ represent limits of $[z]_{s,b},[F_j(z)]_{s,b}$, respectively. We require the following two properties.
\begin{enumerate}
\item There is a nonnegative Borel function $\rho$, positive off a null set, depending on the tuple, with $\rho^{-2\lambda}$ locally integrable near zero for $0<\lambda<1$. Every sequence $s\to\infty$, $z=z(s)$ with limiting value of $[z]_{s,b}$ at least $\eta$ admits a subsequence with a parameter giving all the limiting logarithms and $\liminf(-s^{-1}\log\rho)\ge\mu$.
\item Each parameter is realized, for all large $s$, on measurable sets where the errors in these logarithms tend uniformly to zero and the volume is at least $\exp(-2s(\mu+o(1)))$.
\end{enumerate}
We subdivide the polytopes whenever we take a minimum of affine functions. In one variable the nonzero entries have $a_j=\min(b,\beta\ord_0 F_j)$, a zero entry gives $b$, $\mu=\beta$ and $\rho=|z|$. Round annuli give the lower bound.

In higher dimension remove zero and constant polynomials, keeping their constant limiting logarithms. If none remain use $\mu=m\beta$ and $\rho=\|z\|^m$. Otherwise choose a last axis on which all highest homogeneous parts are nonzero. This choice takes only finitely many tests. Indeed the product of those parts has bounded degree, so a fixed finite interpolation grid contains a nonzero value. Use a fixed invertible linear change for each choice. The change of norm costs $O(1/s)$. Each remaining entry is a polynomial in the last variable $w$ with constant nonzero leading coefficient. Its roots, listed in a block, are bounded for $z'$ near zero. All symmetric functions used below are polynomials in $z'$ with rational dependence on the parameters and nonzero denominators on the chosen part.

\medskip\noindent\emph{Pairwise distances.}
List the roots $\alpha_i$ with multiplicities and adjoin $\alpha_0=0$. Put $D_{ij}(s)=[\alpha_i-\alpha_j]_{s,b}$ for all $i,j$. Write $D(s)$ for the vector of these numbers for the $N_0$ pairs $i<j$ in a fixed order. Let $G$ permute the roots within their blocks, fixing $0$. For $D\in[0,b]^{N_0}$ and each integer $1\le k\le(N_0-1)|G|+1$ arrange in increasing order the numbers
\[
 \sum_{j=1}^{N_0} k^{j-1}(\pi D)_j,\qquad \pi\in G,
\]
and take all partial sums, denoted collectively by $S(D)$. This is a continuous piecewise linear map with integral coefficients. It determines the orbit of $D$. Indeed, if $S(D)=S(D')$, for each $k$ the entry for the identity at $D$ occurs at $D'$ for some permutation. The same permutation occurs at least $N_0$ times. The Vandermonde matrix gives $D=\pi D'$. By compactness the inverse on orbits is uniformly continuous.

The exponential of $-s$ times any component of $S(D(s))$ is, up to bounded factors, the maximum of finitely many expressions
\[
 e^{-sbj}\max_{\pi\in G}|P(\pi\alpha)|,
\]
with $P$ a monomial in root differences. Indeed take the maximum of products over subsets of the specified size, replace each distance by its maximum with $e^{-sb}$, and expand. The upper clipping of moduli at one costs only bounded factors. By the elementary symmetric functions, the maximum over the orbit is comparable to $\max_{1\le i\le |G|}|\sum_{\pi\in G} P(\pi\alpha)^i|^{1/i}$. To see this, normalize the largest modulus to one and use compactness and Newton's identities. These power sums are separately symmetric within each block. Expressing them through the coefficients uses only symmetric polynomial elimination. There are finitely many such polynomials on the base with bounded degrees. Choose a rational cap $b'$ larger than $|G|$ times the largest possible partial sum and larger than $b$. Their clipped logarithms at cap $b'$ determine the limiting partial sums by minima of rational affine functions. Thus the possible limiting $D=\lim_{\nu\to\infty}D(s_\nu)$ are given by finitely many linear conditions after subdivision, and any two choices for the same base parameter differ by a block permutation.

\medskip\noindent\emph{Induction on the dimension.}
Apply the construction in dimension $m-1$ with cap $b'$ and the same $\eta$ to the power sums. Let $\beta',\mu'$ be the radial logarithm and volume exponent on the base. To each base parameter adjoin a vector $D\in[0,b]^{N_0}$ for which $S(D)$ equals the vector of partial sums determined by this parameter, an index $i$ among all the roots including zero, and $0\le \gamma\le b$. With $D_{ji}=D_{ij}$ and $D_{ii}=b$, put
\[
 \beta=\min(\beta',\gamma,D_{i0}),\qquad
 a_j=\min\left(b,\sum_{k\ {\rm in\ block}\ j}\min(\gamma,D_{ik})\right),
 \qquad \mu=\mu'+\gamma .
\]
Retain $\beta\geq\eta$. There are only finitely many polytopes and tests, since degrees and block sizes at each step are bounded and the dimension decreases. Each required test on a rational coefficient is made after clearing its nonzero denominator.

For the first property take a nearest root $\alpha_i$ to $w$, including zero. Then $|w-\alpha_k|\asymp\max(|w-\alpha_i|,|\alpha_i-\alpha_k|)$. After passing to a subsequence take $\gamma$ to be the limiting clipped logarithm of this nearest distance. The same comparison with the extra root zero gives the formula for $\beta$, and multiplication within each block gives $a_j$. Put $\rho=\rho'(z')\min_i|w-\alpha_i|$. The integral in $w$ of the inverse power of the minimum is bounded by a sum of uniformly bounded disc integrals for $\lambda<1$. The minimum is continuous in the unordered roots. Fubini gives local integrability of $\rho^{-2\lambda}$, and the lower bound for the rate follows from that on the base and the clipping at $b$.

For the second property take the sets given by induction on the base. On them the partial sums of the actual clipped distances converge uniformly to the prescribed $S(D)$, by the power sum comparison. Uniform continuity on orbits gives, at each base point, a single labeling for which all distance errors tend uniformly to zero. Within $|w-\alpha_i|<e^{-s\gamma}$ remove all discs of radius $\epsilon e^{-s\gamma}$ about the roots, where the fixed $\epsilon>0$ is small compared with the number of roots. The remaining area is bounded below by a fixed multiple of $e^{-2s\gamma}$ and all the distances have the asserted rates. Indeed each is comparable to the larger of $e^{-s\gamma}$ and the distance of its center from $\alpha_i$, by the triangle inequality and the deleted discs. Over the measurable base set take all $w$ for which the logarithms of the original polynomial moduli and of the norm differ from the prescribed values by at most the resulting uniform error tending to zero. This set is measurable by continuity of the clipped logarithms. Each fiber contains a set of the stated area. Fubini applies without any measurable choice of labeling. This proves both properties.

\medskip\noindent\emph{The threshold.}
For a proper ideal $I$ containing $\m^h$, take $b=1$, $\eta=1/h$ and generators $F_j$ including all monomials of degree $h$. We claim that
\[
 c_t(u_I)=\min\{\mu+t\beta:a_j=1\text{ for all }j\},\qquad t>-n .
\]
The first property with $\|z\|=e^{-s}$ gives a parameter with all $a_j=1$. The second gives $\mu\ge n\beta$ by comparison with a ball of radius $e^{-s(\beta+o(1))}$. Thus the minimum is positive.

In a small ball $B$ put $E_s=\{z\in B:\max_j|F_j(z)|\le e^{-s}\}$. Summing over successive levels gives
\[
 c_t(u_I)=\liminf_{s\to\infty}-\frac1{2s}
 \log\int_{E_s}\max(\|z\|,e^{-s})^{2t}\,dV_{2n}.
\]
Indeed the weights $\|z\|^{2t}$ and $\max(\|z\|,e^{-s})^{2t}$ agree outside $\{\|z\|<e^{-s}\}$. On its intersection with $E_s$ both integrals are comparable to $e^{-2s(n+t)}$ since $E_s$ contains a ball about zero of radius a fixed positive multiple of $e^{-s}$.

Let $0<c$ be less than the minimum. By compactness choose $0<\lambda<1$ with $\lambda\mu+t\beta>c$ whenever all $a_j=1$. For large $s$,
\[
 \rho(z)^\lambda\max(\|z\|,e^{-s})^t\le e^{-cs}\qquad(z\in E_s).
\]
Otherwise, since the monomials of degree $h$ give $\|z\|\le\sqrt n\,e^{-s/h}$ on $E_s$, the first property gives a subsequence with all $a_j=1$ and $\lambda\mu+t\beta\le c$. Hence the integral over $E_s$ is bounded by $e^{-2cs}\int_B\rho^{-2\lambda}\,dV_{2n}$ for $B$ sufficiently small, so $c_t(u_I)\ge c$.

Conversely, for each parameter with all $a_j=1$, the sets in the second property lie in $E_{(1-o(1))s}$. At this level the clipped logarithm of the norm still tends uniformly to $\beta$, including when $\beta=1$. Hence the integral is at least $e^{-2s(\mu+t\beta+o(1))}$. This proves the formula. The conditions $a_j=1$ cut out compact rational polytopes. Taking their vertices gives a finite minimum of affine functions, with the same tests for all $t>-n$.

\medskip\noindent\emph{The minimizing sequences.} Thus for each $N$ the conditions in the theorem are finite tests and the possible objective values form a finite set.

Take a realization $u\in\mathcal E_{\rm loc}$ of $f$ with $e_n(u)\le M$ and let $I_i=\mathcal J(m_i u)_0$. The choice of $h_i$ implies $\m^{h_i}\subset I_i$ directly by integration. By the choice of $m_1$, these ideals are proper. We recall the analytic subadditivity argument of \cite[Theorem~2.6]{DEL00}. Extend a germ in $I_{i+1}$ from the diagonal by \cite{OT87} on a product of small balls with weight $2m_i(u(z)+u(w))$. Almost all slices in either variable belong to $I_i$ by Fubini. Modulo $\m_z^{h_i}$, every linear functional annihilating the Taylor space of $I_i$ therefore annihilates the extension identically in $w$, by holomorphy. The same holds in the other variable. Truncate both Taylor expansions at degree $2h_i-1$. The resulting coefficient tensor lies in the tensor product of the two spaces of jets of $I_i$, by extending bases in each factor. On the diagonal it belongs to $I_i^2$, as does the remainder of order at least $2h_i$. Thus $I_{i+1}\subset I_i^2$. The approximation estimate \eqref{eq:weighted-threshold-convergence} gives \eqref{exm:chain2}, and $u\le u^{(i)}+O(1)$ gives $e_t(u^{(i)})\le e_t(u)$ for every $t$. For toric $u$ the ideals are monomial by averaging over coordinate rotations. This gives the upper bound at fixed $M$. Also $u^{(i+1)}\le u^{(i)}+O(1)$, so restricting a sequence to its first $N$ ideals proves monotonicity in $N$.

Conversely, suppose that the limit $A$ at fixed $M$ is finite. For every $N$, there exists a finite sequence of ideals with $e_t(u^{(i)})\le A$ for $i\le N$. We construct an infinite sequence of ideals with these properties. List the scalar entries of the matrices in a single sequence, including finitely valued chart indices as needed. The projection of any finite system of tests is again a finite test. To eliminate one variable, split according to degrees and zero polynomials. If an inequation requires the zero polynomial to be nonzero, discard that case. If there is no nonzero equation, the inequations exclude only finitely many points. Otherwise compute the common monic divisor of the equations by one-variable division, branching on vanishing leading coefficients. A constant divisor gives no solution. Otherwise divide the divisor by its common divisor with its derivative. There is an allowed root precisely when this square-free polynomial does not divide the product of the polynomials required to be nonzero. All decisions use finitely many coefficient tests. Disjunctions are treated separately.

The possible first entries for extension to length $N$ form decreasing nonempty subsets of $\C$, each finite or cofinite by projection. Their intersection is nonempty, by stabilization if one is finite and by uncountability otherwise. Fix such an entry and repeat for the next one. Each condition uses finitely many entries and is satisfied by the resulting sequence. For monomial ideals there are only finitely many choices at each step.

For $\ell>i$ we have $u^{(\ell)}\le u^{(i)}+O(1)$, hence $d_{\MAzero}(u^{(i)},u^{(\ell)})^n=e_n(u^{(\ell)})-e_n(u^{(i)})$. Since the masses increase and are bounded, the right-hand side tends to zero as $i,\ell\to\infty$. By Theorem~\ref{metric:complete}, $u^{(i)}$ converges to some $u\in\mathcal E_{\rm loc}$ in $d_{\MAzero}$ and $d_{\widehat M}\le d_{\MAzero}$. Corollary~\ref{metric:mixed-tests} and \eqref{p7:min-threshold-cont} give $e_n(u)\le M$, $e_t(u)\le A$ and $c_{\tau_\ell}(u)=f(\tau_\ell)$ for each $\ell$. By continuity, we obtain $c_s(u)=f(s)$ for every $s>-n$. For monomial ideals the normalized diagrams decrease by inclusion, and the intersection has finite covolume by monotone convergence. Its indicator is a representative of the limit, by \eqref{em:volume} and the same distance identity. Thus the minima at fixed $M$ are attained. Taking the infimum over all $M>0$, we obtain \eqref{exm:limgen} and \eqref{exm:limtor}.

If $b_\infty>0$, then $1/\chi'_-(r)\le1/b_\infty$ for every $r$. By \eqref{eq:tangent-cutoff} and comparison, replacing any $u$ by $\max(u,g/b_\infty)$ preserves all the prescribed thresholds. It does not increase any of the mixed masses and gives $e_n(\max(u,g/b_\infty))\le b_\infty^{-n}$. This proves the last assertion.
\end{proof}

\begin{theorem}\label{exm:thm:one-ideal}
\addtolength{\abovedisplayskip}{-3pt}\addtolength{\belowdisplayskip}{-3pt}%
Fix $0\le t\le n$ and $M>0$. With $\tau_\ell,m_i,h_i$ as in Theorem~\ref{exm:allreal}, let $B_{i,t}(M)$ be the minimum of $e_t(u^{(i)})$ over proper ideals $I_i\supseteq\m^{h_i}$ for which $u^{(i)}=m_i^{-1}u_{I_i}$ satisfies $e_n(u^{(i)})\le M$ and \eqref{exm:chain2} for $1\le \ell\le i$. If there is no such ideal, put $B_{i,t}(M)=+\infty$. Then
\begin{equation}\label{exm:eq:one-ideal}
\begin{gathered}
 \inf\{e_t(u):u\in\mathcal E_{\rm loc},\ e_n(u)\leq M,\ c_s(u)=f(s)\ (s>-n)\}
 =\lim_{i\to\infty}B_{i,t}(M),\\
 e_{*,t}(f)=\inf_{M>0}\lim_{i\to\infty}B_{i,t}(M).
\end{gathered}
\end{equation}
The same assertion holds for the toric infima with monomial ideals. At fixed $M$ both restricted infima are lower semicontinuous with respect to pointwise convergence of the prescribed threshold functions.
\end{theorem}
\begin{proof}
We first prove lower semicontinuity. Suppose $f_j\to f$ pointwise. Take realizations $v^{(j)}$ of $f_j$ with $e_n(v^{(j)})\le M$ such that $e_t(v^{(j)})$ has a finite limit. Fix $N$ and take the ideals $\mathcal J(m_i v^{(j)})_0$ for $1\le i\le N$. For large $j$ they are proper and contain $\m^{h_i}$ since $m_1d>n$, $f_j(1-n)\to1/d$ and $f_j(h_i)>m_i$. They satisfy \eqref{exm:chain} and \eqref{exm:chain2} with $f_j$ in place of $f$, and the mass of order $t$ of the last germ is at most $e_t(v^{(j)})$. By the proof of Theorem~\ref{exm:allreal}, for fixed $N$ these masses and the thresholds in \eqref{exm:chain2} take only finitely many values. Each tuple of values occurring infinitely often satisfies the limiting conditions for $f$. Thus $A_{N,t}(M)\le\lim_j e_t(v^{(j)})$. Let $N\to\infty$ and use Theorem~\ref{exm:allreal}. Taking realizations approaching the lower limit of the infima proves the assertion. The proof also applies to monomial ideals.

The last ideal of every admissible chain is allowed in the definition of $B_{i,t}(M)$. Thus $B_{i,t}(M)\le A_{i,t}(M)$, and Theorem~\ref{exm:allreal} gives the upper bound for $\limsup_i B_{i,t}(M)$. If the lower limit is finite, take a subsequence converging to it and choose minimizing ideals. By \eqref{exm:chain2} the thresholds of the corresponding germs converge to $f$ at each $\tau_\ell$, hence everywhere by monotonicity and continuity of $f$. Lower semicontinuity at fixed $M$ gives the reverse bound. This also proves the toric formula.
\end{proof}

\subsubsection{Extension by one variable and dimension reduction}
\begin{theorem}\label{exm:thm:extend-one}
Let $m\ge1$ and let $\chi(x)=f(x-m-1)$ for $f$ satisfying the conditions of Theorem~\ref{thm:inverse-threshold}{\rm(ii)} with $J(f)<\infty$ in dimension $m+1$. Put $a=1/\chi'_-(m)$. Let $v\in\mathcal E_{\rm loc}$ near $0\in\C^m$ satisfy
\[
 v\ge a g,\qquad c_{x-m}(v)=\chi(x)\quad(0<x\le m).
\]
There exists $u\in\mathcal E_{\rm loc}$ near $0\in\C^{m+1}$ with
\begin{equation}\label{exm:eq:extend-one}
 c_{x-m-1}(u)=\chi(x)\quad(x>0),\qquad
 e_t(u)=e_t(v)\quad(0\le t\le m).
\end{equation}
We may take
\begin{equation}\label{exm:eq:one-variable-form}
 u(z,w)=\left(\sup_{r\ge m}
  \frac{\chi(m)v(z)+(r-m)\log|w|}{\chi(r)}\right)^* .
\end{equation}
In particular the extension is toric if $v$ is toric, and
\begin{equation}\label{exm:eq:extension-budget}
 e_{m+1}(u)\le m(a\chi(m))^m\int_m^\infty\chi(r)^{-m-1}\,dr .
\end{equation}
\end{theorem}

\begin{proof}
We work on a product neighborhood on which $v<0$. In the term corresponding to $r=m$, we use $0\log0=0$. Put
\[
 s=-\log\|z\|,\quad y=-v(z),\quad \tau=-\log|w|,\qquad
 H(y,\tau)=\inf_{r\ge m}\frac{\chi(m)y+(r-m)\tau}{\chi(r)} .
\]
The function $H$ is continuous on $(0,\infty)^2$, nondecreasing in each variable and homogeneous of degree one. We have
\begin{equation}\label{exm:eq:saturated}
 \min(y,a\tau)\le H(y,\tau)\le y,\qquad H(y,\tau)=y\quad\text{if }\tau\ge y/a.
\end{equation}
Indeed, the term $r=m$ gives the upper bound, with equality for $\tau\ge y/a$ by the supporting line at $m$ of slope $1/a$. If $y>a\tau$, then $H(y,\tau)\ge H(a\tau,\tau)=a\tau$. By $c_{1-m}(v)=\chi(1)$ and \eqref{eq:initial-threshold-linear} (or its \mbox{one-dimensional} counterpart), $e_1(v)=1/\chi(1)=d$. Thus $d\cdot s-O(1)\le y\le as$ and $H(y,\tau)\ge d\min(s,\tau)-O(1)$.
Formula \eqref{exm:eq:one-variable-form} gives a psh germ as the upper semicontinuous regularization of a locally bounded above family. For $z\ne0$ and $w\ne0$ it equals $-H(y,\tau)$ by monotonicity and continuity, and for $z\ne0$ and $w=0$ it equals $v(z)$ by \eqref{exm:eq:saturated}.

We have $u\ge-H(-a\log\max_i|z_i|,\tau)$, with the usual extension across the coordinate loci. The function on the right-hand side is the indicator whose diagram is the closed convex upper hull of
\[
 \left\{(x_1,\ldots,x_{m+1})\in\R_+^{m+1}:
  \sum_{i=1}^m x_i=\frac{a\chi(m)}{\chi(r)},\quad x_{m+1}=\frac{r-m}{\chi(r)},\quad r\ge m\right\}.
\]
Put $h=\sum_{i=1}^m x_i$ and, for $h>0$, $r=m+a\chi(m)x_{m+1}/h$. Then
\[
 \frac{a\chi(m)}{h\chi(r)}(x_1,\ldots,x_{m+1})
\]
belongs to the section corresponding to $r$. Hence $h<a\chi(m)/\chi(r)$ outside the diagram. For fixed $h$ we have $dx_{m+1}=h\,dr/(a\chi(m))$. Integrating with density $h^{m-1}/(m-1)!$, we bound $(m+1)!$ times the covolume by
\[
 \frac{m(m+1)}{a\chi(m)}\int_m^\infty\int_0^{a\chi(m)/\chi(r)}h^m\,dh\,dr
 =m(a\chi(m))^m\int_m^\infty\chi(r)^{-m-1}\,dr .
\]
Thus the diagram has finite covolume, and comparison gives $u\in\mathcal E_{\rm loc}$ and \eqref{exm:eq:extension-budget}.

For $\lambda>0$ and $c>0$, integration in the last variable gives, up to a factor bounded above and below by positive constants, the integral in $\tau$ of
\begin{equation}\label{exm:eq:last-exponent}
 \exp\big(2cH(y,\tau)-2(\lambda-m)\min(s,\tau)-2(\tau-s)_+\big)
\end{equation}
from a fixed positive number to infinity. The integral over $[s,\infty)$ is equal to $\tfrac12\exp(2cy-2(\lambda-m)s)$. If $0<\lambda<m$, the integral for $\tau\le s$ is at most $\exp(2cy-2(\lambda-m)s)/(2(m-\lambda))$ by $H\le y$. The given thresholds of $v$ prove \eqref{exm:eq:extend-one} for $0<\lambda<m$.

Suppose $\lambda\ge m$. For $c<\chi(\lambda)$, taking $r=\lambda$ in the definition of $H$ gives
\[
 cH(y,\tau)-(\lambda-m)\tau\le\frac{c\chi(m)}{\chi(\lambda)}y .
\]
Using this inequality for $\tau\le s$ and $H(y,\tau)=y$ for $\tau\ge s$, we bound the integral of \eqref{exm:eq:last-exponent} by
\[
 \left(s+\frac12\right)\exp\left(\frac{2c\chi(m)}{\chi(\lambda)}y\right).
\]
This is integrable in $z$ since $d\cdot s\le y+O(1)$ and $c_0(v)=\chi(m)$.

For $c>\chi(\lambda)$ put
\[
 b=\frac{\chi(m)\chi'_+(\lambda)}{\chi(\lambda)-(\lambda-m)\chi'_+(\lambda)} .
\]
Then $0<b\le1/a$ and the right tangent at $\lambda$ gives $\chi(\lambda)H(1,b)=\chi(m)+(\lambda-m)b$. For $z$ sufficiently close to zero integrate over $[by,by+1]$. Since $by\le y/a\le s$ and $H(y,\tau)\ge yH(1,b)$ on this interval, half the exponent in \eqref{exm:eq:last-exponent} is at least
\[
 cyH(1,b)-(\lambda-m)(by+1)-1
 \ge\frac{c\chi(m)}{\chi(\lambda)}y-(\lambda-m)-1 .
\]
Now $c\chi(m)/\chi(\lambda)>\chi(m)=c_0(v)$, so the integral in $z$ diverges. This proves the formula for the weighted thresholds, including $\lambda=m$.

Finally, on any linear graph $w=Lz$ we have $\tau\ge s-O(1)$. By \eqref{exm:eq:saturated} and $y\le as$, we get $u(z,Lz)=v(z)+O(1)$. For every integer $k\ge a$ the restriction of $\max(u,kg)$ to the graph also equals $v+O(1)$ since $\log\|(z,Lz)\|=g(z)+O(1)$. Applying Lemma~\ref{em:section} on a general graph (or the generic line formula for $m=1$), we obtain $e_t(\max(u,kg))=e_t(v)$ for $0\le t\le m$. Letting $k\to\infty$ gives \eqref{exm:eq:extend-one} by Proposition~\ref{mass:singlecut}.
\end{proof}

For $1\leq m<n$ let $f_m(s)=\chi_m(s+m)$ for $s>-m$, where $\chi_1(x)=x/d$. The infima associated with $f_m$ are taken in dimension $m$.

\newpage
\begin{corollary}\label{exm:cor:general-reduction}
For $1\leq m<n$ and $0\leq t\leq m$ we have
\[
 e_{*,t}(f)=e_{*,t}(f_m),\qquad
 e_{*,t}^{\rm tor}(f)\leq e_{*,t}^{\rm tor}(f_m).
\]
For every $0\leq t\leq n-1$, the infimum $e_{*,t}(f)$ is attained.
\end{corollary}
\begin{proof}
For $m=1$ take $v=d\cdot g$, which gives both infima $d^t$ on $[0,1]$. For $m\geq2$, by \eqref{em:cut}, restriction of $\max(u,g/\chi'_-(m))$ to a general $m$-plane gives the lower bound for $e_{*,t}(f)$. Conversely, let $v$ be a realization of $f_m$ and replace it by $\max(v,g/\chi'_-(m))$. This preserves its thresholds by \eqref{eq:tangent-cutoff} and does not increase its masses.

In either case apply Theorem~\ref{exm:thm:extend-one} successively with $\chi_j$ in dimensions $j=m+1,\ldots,n$. At each intermediate dimension $j<n$ the extension is bounded below by $g/\chi'_-(j)+O(1)$. Indeed, the term corresponding to $r=j-1$ in \eqref{exm:eq:one-variable-form} bounds the function below in the first $j-1$ variables and letting $r\to\infty$ bounds it below by $\log|w|/\chi'_-(j)$. The reciprocal slopes are nondecreasing. Adding constants gives the lower logarithmic bounds required at the next step. The extensions preserve toricity and the mass of order $t$. For $2\le m<n$, Theorem~\ref{exm:allreal} gives a minimizing germ in dimension $m$ since $\chi_m$ has positive slope on $[m,\infty)$.
\end{proof}
\begin{theorem}\label{exm:thm:integral-upper}
For $1\le m<n$ and $0\le\theta\le1$ one has
\begin{equation}\label{exm:eq:integral-upper}
 e_{*,m+\theta}^{\rm tor}(f)\le
 m\chi(m)^m e_{*,m}(f)
 \int_m^\infty\frac{\chi_{m+1}'(s)^{1-\theta}}{\chi_{m+1}(s)^{m+1}}\,ds .
\end{equation}
There exists a toric germ whose masses of orders $m+\theta$ are given by the right-hand side for all $0\le\theta\le1$. When $a_\infty=\left(\lim_{s\to\infty}(\chi_{m+1})'_+(s)\right)^{-1}$ is finite, the right-hand side is at most $a_\infty^\theta e_{*,m}(f)$. In this case the latter inequality is strict if $\theta>0$ and $\chi_{m+1}'$ is not constant almost everywhere on $(m,\infty)$.
\end{theorem}

\begin{proof}
For $m\ge2$ take a minimizing indicator $v$ for $f_m$ in dimension $m$ as in Theorem~\ref{em:integer}. For $m=1$ take $v=d\cdot g$. By Corollary~\ref{exm:cor:general-reduction}, $e_m(v)=e_{*,m}(f)$. The diagram $P$ of $v$ is defined by normals $w$ whose coordinates are at least $\chi'_-(m)$. Let $u$ be the extension of $v$ given by \eqref{exm:eq:one-variable-form} with $\chi_{m+1}$ in place of $\chi$. The required lower logarithmic bound holds up to an additive constant, which changes the extension by a bounded term.

Suppose first that $P$ has finitely many defining normals and $\chi_{m+1}$ has finitely many affine pieces on $[m,\infty)$. On each maximal interval $[p,q]$ where $\chi_{m+1}$ is affine, write
\[
 \chi_{m+1}(s)=c\chi(m)+\beta(s-m)\qquad(p\le s\le q),
 \qquad c\ge1,\quad 0<\beta\le\chi'_-(m).
\]
The diagram of $u$ is the closed convex upper hull of the sections
\[
 x\in\frac{\chi(m)}{\chi_{m+1}(s)}P,\qquad
 x_{m+1}=\frac{s-m}{\chi_{m+1}(s)},\qquad s\ge m .
\]
These are its exact sections at the indicated heights. Indeed, for each supporting line as above and each defining normal $w$ of $P$, we have $c\langle w,x\rangle+\beta x_{m+1}\ge1$ on all these sections. At the height corresponding to $s$, the supporting line at $s$ gives the reverse inclusion.

The height increases with $s$ and the dilation factor decreases. Hence the facets corresponding to $[p,q]$ project, up to their boundaries, onto
\[
 \frac{\chi(m)}{\chi_{m+1}(q)}P\ \setminus\
 \frac{\chi(m)}{\chi_{m+1}(p)}P .
\]
For $q=\infty$ the first set is understood to be $\R_+^m$ by closure, since $P$ contains $\Delta/\chi'_-(m)$. As $\beta$ is the smallest coordinate of $(cw,\beta)$, the contribution to $e_{m+\theta}(u)$ is, by dilation and the facet formula in Section~\ref{sec:facet-formula},
\[
 \begin{aligned}
 &e_m(v)\chi(m)^m\beta^{-\theta}
 \big(\chi_{m+1}(p)^{-m}-\chi_{m+1}(q)^{-m}\big)\\
 &\qquad=m\chi(m)^m e_m(v)\int_p^q
 \frac{\chi_{m+1}'(s)^{1-\theta}}{\chi_{m+1}(s)^{m+1}}\,ds .
 \end{aligned}
\]
Summing over the intervals gives the right-hand side of \eqref{exm:eq:integral-upper}.

In the general case, exhaust the defining normals of $P$ by increasing finite families and take increasing finite families of supporting lines on $[m,\infty)$, including the line at $m$ of slope $\chi'_-(m)$. Choose the points of tangency dense in the set of differentiability points. The minima of these lines decrease to $\chi_{m+1}$ and their derivatives converge almost everywhere by the secant inequalities. The integrands are bounded by $(\chi'_-(m))^{1-\theta}\chi_{m+1}^{-m-1}$. The diagrams decrease to the required diagram by the inequalities with normals $(cw,\beta)$. Indeed, at each $s$ the selected lines approximate a supporting line at $s$. If the limiting height is finite, letting $s\to\infty$ gives the whole orthant there and above it. The formula for $\theta=1$ gives a uniform bound for the residual masses. Thus the mass metric, Corollary~\ref{metric:mixed-tests} and dominated convergence give the formula at every order. If $m+1<n$, extend successively as in the proof of Corollary~\ref{exm:cor:general-reduction}. For $a_\infty<\infty$ the last assertions follow from $(\chi_{m+1}')^{1-\theta}\le a_\infty^\theta\chi_{m+1}'$ almost everywhere, with strict inequality where $\theta>0$ and $\chi_{m+1}'>1/a_\infty$.
\end{proof}

\subsection{Comparison of the general and toric infima}\label{exm:comparison}

\begin{theorem}\label{anct:main}
Let $u$ be a psh germ at $0\in\C^n$ with $d=e_1(u)>0$ and $\widehat e_n(u)<\infty$. There exists a toric indicator $v\in\mathcal F(\mathbb D^n)$ such that
\begin{equation}\label{anct:integer}
 c_s(v)=c_s(u)\quad(s>-n),\qquad
 e_j(v)\le\widehat e_j(u)\quad(j=1,\ldots,n).
\end{equation}
For every integer $2\leq m\leq n$ and every $t=m-1+\theta$ with $0<\theta<1$, the same $v$ satisfies
\begin{equation}\label{anct:power}
 \theta\left(\frac mt\right)^m\big(e_t(v)-d^\theta e_{m-1}(v)\big)
 \le\widehat e_t(u)-d^\theta e_{m-1}(v),
\end{equation}
\begin{equation}\label{anct:end}
 \left(\frac{t}{t+\theta(1-\theta)}\right)^{m-1} e_t(v)
 \le\widehat e_t(u)
\end{equation}
and
\begin{equation}\label{anct:strong}
 (3313t+162\theta)e_t(v)+162(m-1)\,d^\theta e_{m-1}(v)\leq 3600t\,\widehat e_t(u).
\end{equation}
In particular,
\[
 e_t(v)<\frac{3600}{3313}\,\widehat e_t(u)\qquad(0\leq t\leq n).
\]
\end{theorem}

The last assertion follows from \eqref{anct:integer}, \eqref{anct:strong} and $e_t(v)=d^t=\widehat e_t(u)$ for $0\leq t\leq1$. 

\begin{corollary}\label{exm:thm:less-two}
Let $2\leq m\leq n$ be an integer and $t=m-1+\theta$, where $0<\theta<1$. Then
\begin{align*}
 \theta\left(\frac mt\right)^m
 \big(e_{*,t}^{\rm tor}(f)-d^\theta e_{*,m-1}(f)\big)
 &\leq e_{*,t}(f)-d^\theta e_{*,m-1}(f),\\
 (3313t+162\theta)e_{*,t}^{\rm tor}(f)+162(m-1)\,d^\theta e_{*,m-1}(f)
 &\leq 3600t\,e_{*,t}(f).
\end{align*}
In particular,
\begin{equation}\label{exm:eq:less-two}
 1\le\frac{e_{*,t}^{\rm tor}(f)}{e_{*,t}(f)}
 \leq\min\left\{\frac1\theta\left(\frac tm\right)^m,
 \left(1+\frac{\theta(1-\theta)}t\right)^{m-1},
 \frac{3600t}{3313t+162\theta}\right\}
 <\frac{3600}{3313}.
\end{equation}
\end{corollary}
\begin{proof}
Apply Theorem~\ref{anct:main} to any realization $u\in\mathcal E_{\rm loc}$ of $f$. Move the term in $e_{m-1}(v)$ on the right of \eqref{anct:power} to the left. In both \eqref{anct:power} and \eqref{anct:strong} the coefficients on the left are then nonnegative, since $\theta(m/t)^m\leq1$. Replacing these masses by their toric infima and taking the infimum over $u$ gives the two inequalities, as $\widehat e_t(u)=e_t(u)$ for $t<n$ and $e_{*,m-1}^{\rm tor}(f)=e_{*,m-1}(f)$. Together with \eqref{anct:end} they give \eqref{exm:eq:less-two}, since $e_{*,t}(f)\geq d^t>0$.
\end{proof}

\newpage
\setlength{\abovedisplayskip}{10.3pt plus 2pt minus 2pt}
\setlength{\belowdisplayskip}{\abovedisplayskip}
\setlength{\belowdisplayshortskip}{4pt plus 2pt minus 1pt}
\subsubsection{Taylor coefficients on a flag}
In unitary coordinates put $L_m=\{z_{m+1}=\cdots=z_n=0\}$, with $L_n=\C^n$. The first monomial of a nonzero germ is the least monomial with nonzero Taylor coefficient in lexicographic order, comparing exponents from the last coordinate to the first.

\begin{proposition}\label{anct:commonflag}
Let $n\ge1$, let $I$ be an $\m$-primary ideal and put $u=u_I$. Consider countably many sequences of measurable sets $K_R$ on which the following estimates hold uniformly as $R\to\infty$.
\[
 g=-R+o(R),\qquad u\le-aR+o(R)\quad\text{on }K_R,\qquad
 |K_R|=e^{-2\delta R+o(R)}.
\]
The numbers $a>0$ and $\delta<\infty$ may depend on the sequence. There are common unitary coordinates and, for each sequence, a vector $w$ such that
\[
 w_1\ge\cdots\geq w_n\ge1,\qquad \sum_{j=1}^n w_j=\delta,
\]
and $S_w(x)\geq a c_{x-n}(u)$ for every $x>0$. For $n\ge2$ we may take $w_n=1$. If $h$ is a nonzero holomorphic germ with first monomial $z^\alpha$, then
\begin{equation}\label{anct:lead}
 \log|h|\le-bR+o(R)\quad\text{on }K_R
 \quad\Longrightarrow\quad \langle w,\alpha\rangle\geq b .
\end{equation}
For each $2\leq m\leq n$, each nonempty finite set $D$ of pairs of nonnegative integers and each nonzero germ $h$ on $L_m$ with first monomial $z^\alpha$, we have
\begin{equation}\label{anct:flag}
 h\in\sum_{(i,j)\in D}z_m^i (I|_{L_m})^j
 \quad\Longrightarrow\quad
 \sum_{p=1}^m w_p\alpha_p\ge\min_{(i,j)\in D}(iw_m+aj).
\end{equation}
The flag may be chosen so that $e_t(u|_{L_m})=e_t(u)$ for $2\leq m\leq n$, $0\leq t\leq m$. At each step almost every choice of the last coordinate admits a suitable choice of the remaining coordinates.
\end{proposition}
\begin{proof}
The volume bound gives $\delta\geq n$. Integrating $\|z\|^{2(x-n)}e^{-2cu}$ on $K_R$ and letting $c\uparrow c_{x-n}(u)$ gives
\[
 a c_{x-n}(u)\le\delta+x-n\qquad(x>0).
\]
For $n=1$ take $w_1=\delta$. Indeed $c_{x-1}(u)=x/e_1(u)$, $a\leq e_1(u)$ and $-\log|h|/R$ tends to the order of $h$ at zero.

For $\varphi$ with two-sided logarithmic bounds, the sublevel set construction preceding Lemma~\ref{dg:flag} gives, in dimension $n$, for every $r>0$, sets with $g=-R+o(R)$ and
\begin{equation}\label{anct:shell}
 \varphi=-aR+o(R),\qquad |K_R|=e^{-2\delta R+o(R)},\qquad
 \delta=n-r+a c_{r-n}(\varphi),\qquad a>0.
\end{equation}
Suppose $n\ge2$. As in the proof of Lemma~\ref{dg:flag}, for almost every choice of the last coordinate $z_n$ we have
\[
 c_{x-n+1}(u|_{L_{n-1}})\geq c_{x-n}(u)\qquad(0<x\leq n-1).
\]
Moreover, in each sequence we may pass to a subsequence and discard sets of relative volume $o(1)$ so that $\log|z_n|=-R+o(R)$ uniformly on the retained sets. For $n>2$ require also $e_t(u|_{L_{n-1}})=e_t(u)$ for $0\leq t\leq n-1$ by Lemma~\ref{em:section}. At each step we may impose any further full measure condition on the last coordinate, in particular the one used in Lemma~\ref{anct:product}.

Let $k$ run through the factorials greater than $a$. For each sequence let $J_k$ be the ideal of germs satisfying the bound in \eqref{anct:lead} with $b=k$ on the retained sets. Since $\m^k\subseteq J_k\subseteq\m$, $u\leq g+O(1)$ and $k>a$, we have
\[
 g-O(1)\le\varphi:=\max\left(\frac ua,\frac{u_{J_k}}k\right)\le\frac gk+O(1).
\]
On the retained sets $\varphi\le-R+o(R)$. For $0<c<c_0(\varphi|_{L_{n-1}})$, the Ohsawa--Takegoshi theorem \eqref{inverse} gives local integrability of $e^{-2c\varphi}$ times any power of $1/|z_n|$ of order less than $2$. Integrating on these sets and letting the order tend to $2$ gives $c+1\le\delta$. Hence $c_0(\varphi|_{L_{n-1}})\le\delta-1$.

By \eqref{anct:shell} at weight zero on $L_{n-1}$ we obtain sets on which $\varphi|_{L_{n-1}}=-a'R+o(R)$ with $0<a'\leq1$. Suppose $\log|h|\leq-bR+o(R)$ on the retained sets for some rational $b>0$. For all sufficiently large $k$, $k/b$ is an integer and $h^{k/b}\in J_k$. Hence $\log|h|\le (b/k)u_{J_k}+O(1)$ near $0$. On the new sets in $L_{n-1}$ we obtain
\[
 u\leq-aa'R+o(R),\qquad
 \log|h|\leq-ba'R+o(R).
\]
Apply induction to $u|_{L_{n-1}}$ simultaneously for all these sequences and all $k$. By \eqref{anct:shell} the entries of each vector sum to $a'c_0(\varphi|_{L_{n-1}})$. Divide by $a'$, append $1$ and increase the first entry to make the sum $\delta$. For $0<x\leq n-1$ the partial sum inequality follows by restriction. For $x\geq n-1$ the sum equals $\delta+x-n$, so the integral bound at the beginning of the proof applies.

If $h|_{L_{n-1}}\ne0$, restriction preserves the first monomial. Thus the scalar product of the resulting vector with $\alpha$ is at least $b$ for all sufficiently large $k$. For each original sequence these vectors lie in $[1,\delta]^n$ and are independent of $h$ and $b$. Passing to a convergent subsequence as $k\to\infty$ gives \eqref{anct:lead} for every such $h$ and every rational $b>0$. For real $b>0$ let positive rationals increase to $b$.

In general, divide $h$ by $z_n^{\alpha_n}$. The quotient has nonzero restriction to $L_{n-1}$ and satisfies the bound with $b-\alpha_n$ in place of $b$, since $\log|z_n|=-R+o(R)$ on the retained sets. As $w_n=1$, this proves \eqref{anct:lead} when $b>\alpha_n$. The case $b\le\alpha_n$ is immediate.

For $m=n$, each summand in \eqref{anct:flag} has logarithmic modulus at most $-(i+aj)R+o(R)$ on the original sets. Apply \eqref{anct:lead} and use $w_n=1$. For $2\leq m<n$ apply \eqref{anct:flag} on $L_{n-1}$ by induction and divide both sides by $a'$. This replaces $aa'$ by $a$. Increasing the first coordinate leaves the right hand side unchanged since $m\ge2$. The coordinates were chosen simultaneously for all $k$. As the minimum is finite and continuous in the weights, passage to the same subsequence gives \eqref{anct:flag} for every $m,D,h$. The mass identities follow by successive restriction.
\end{proof}

\medskip
\noindent\emph{Sections of the diagram.}
Let $n\ge2$ and put $d=e_1(u)$ for $u=u_I$ as in Proposition~\ref{anct:commonflag}. Fix finitely many $r>0$, one in $(0,1)$. Use \eqref{anct:shell} for $u$ at each $r$. By integration the lines $(s+\delta-n)/a$ majorize $c_{s-n}(u)$ and agree with it at their respective $r$. At $0<r<1$ the line is $s/d$ by \eqref{eq:initial-threshold-linear}. Thus one row is $(d,\one)$. Denote the rows by $(a_i,w^i)$ and put
\[
 P=\{x\in\R_+^n:\langle w^i,x\rangle\geq a_i\text{ for every }i\},\qquad v=\varphi_P.
\]
By the partial sum inequalities the test vector in the proof of Lemma~\ref{em:realize} divided by $c_{s-n}(u)$ belongs to $P$. Using this vector for the lower bound and the normals for the upper bound gives
\[
 c_{s-n}(u)\leq c_{s-n}(v)\le\min_i\frac{s-n+\sum_j w^i_j}{a_i}.
\]
There is equality at every selected $r$.

Fix an integer $2\leq m\leq n$. Until the passage to arbitrary germs, write $u,v$ for $u|_{L_m},\varphi_{P\cap\R_+^m}$, respectively. Their masses through order $m$ agree with those of the original germs by Proposition~\ref{anct:commonflag} and Lemma~\ref{em:coordinate}. Normalize the rows by
\[
 A_i=\frac{a_i}{w_m^i},\qquad y^i=\frac{(w_1^i,\ldots,w_{m-1}^i)}{w_m^i},\qquad x=(x',x_m),\quad x'=(x_1,\ldots,x_{m-1}).
\]
The section is given by $x_m+\langle y^i,x'\rangle\geq A_i$ in $\R_+^{m-1}\times\R_+$. Every entry of $y^i$ is at least one. Keep the row $(d,\mathbf1)$ and discard the other rows with $A_i\leq d$, which are redundant. In particular the least level is $d$.

\newpage
\begin{lemma}\label{anct:product}
The flag in Proposition~\ref{anct:commonflag} may be chosen so that for every $2\leq m\leq n$ and every $c>0$,
\[
 \MAzero\big(u^{[m-1]},\max(u,c\log|z_m|)\big)=T_{m-1}^u(c).
\]
For this flag and every continuous nondecreasing concave function $H$ on $[0,\infty)$ with $H(0)=0$ and $H'\in L^m(0,r)$ for every $r>0$, we have
\begin{equation}\label{anct:mult}
 \int_0^\infty H'(s)^m(T_{m-1}^u)'_+(s)\,ds
 \geq m!\int_{\R_+^{m-1}}\max_i\max_{0\leq s\leq A_i}
 \left(H(s)-\frac{s}{A_i}\langle y^i,x'\rangle\right)\,d x' .
\end{equation}
\end{lemma}
\begin{proof}
On $L_m$ consider the curve cut out by $m-1$ general linear combinations of the generators of $I|_{L_m}$. For each such curve, almost every unit linear form $z_m$ satisfies $\ord_\gamma z_m=b_\gamma$ on all its branches, since it suffices to avoid the finitely many hyperplanes annihilating their leading vectors. By \eqref{eq:sigma-moments}, the exceptional condition is that the intersection multiplicity with $\{z_m=0\}$ exceed $\sum_\gamma b_\gamma=e_{m-1}(u)$, counting a nonisolated intersection as infinite. By Nakayama's lemma, the same colength test modulo $\m_{L_m}^{e_{m-1}(u)+1}$ suffices, so this is a measurable rank condition.

By Fubini's theorem, for almost every $z_m$ the order equalities hold for almost all choices of the linear combinations. Fix such a $z_m$. By \eqref{eq:analytic-slice} and \eqref{eq:main-mellin}, for every positive rational $c$,
\[
 \MAzero\big(u^{[m-1]},\max(u,c\log|z_m|)\big)
 =\sum_\gamma\min(c_\gamma,cb_\gamma)=T_{m-1}^u(c).
\]
By mixed comparison the left hand side is nondecreasing in $c$, and the right hand side is continuous. Thus the identity holds for every $c>0$. We impose this condition at each step in Proposition~\ref{anct:commonflag}.

We first treat nonzero step functions $H'$ with rational values, rational breakpoints and bounded support. Both sides of \eqref{anct:mult} are homogeneous of degree $m$ in $H$ by dilation in $x'$. Take a common denominator $\ell$ of the breakpoints and scale $H$ so that each drop of $H'$ is a multiple of $\ell$. Then
\[
 H(s)=\sum_j\min(\ell s,j),\qquad J=\prod_j\big((I|_{L_m})^\ell+(z_m^j)\big),
\]
where $j$ runs through a finite list of positive integers with repetitions. Since $u_J=\sum_j\max(\ell u,\allowbreak j\log|z_m|)+O(1)$, we factor out $\ell^m$ in each term of the expansion of $e_m(J)$. Let $c$ be the least of the $m$ levels $j/\ell$ in this term. Keeping one factor at level $c$ and replacing the other $m-1$ by $u$, we bound the term by $T_{m-1}^u(c)=\int_0^c(T_{m-1}^u)'_+(s)\,ds$. Now $H'(s)=\ell\sum_j\mathbf1_{(0,j/\ell)}(s)$ almost everywhere, and the product of the $m$ characteristic functions in each term is $\mathbf1_{(0,c)}$. Hence
\begin{equation}\label{anct:upper}
 e_m(J)\le
 \int_0^\infty H'(s)^m(T_{m-1}^u)'_+(s)\,ds.
\end{equation}

For a positive integer $k$, every summand $z_m^i(I|_{L_m})^j$ in the expansion of $J^k$ satisfies $i+sj\ge kH(s)$ for $s\ge0$. Let $z^\alpha$ be the first monomial of a nonzero germ in $J^k$, with $\alpha=(\alpha',\alpha_m)$. Discard the summands with $i>\alpha_m$, which cannot affect this monomial. For each row $p$ choose a remaining pair $(i,j)$ attaining the minimum in \eqref{anct:flag}. Then $\alpha_m\ge i$ and $\alpha_m+\langle y^p,\alpha'\rangle\ge i+A_pj$. By linear interpolation,
\[
 \alpha_m+\frac{s}{A_p}\langle y^p,\alpha'\rangle
 \ge i+sj\ge kH(s)\qquad(0\le s\le A_p).
\]
Thus the monomials $z^\alpha$ for which $\alpha/k$ lies strictly below the graph in \eqref{anct:mult} are linearly independent modulo $J^k$. Indeed, the first monomial of any nonzero linear combination is one of them. By Section~\ref{sec:comparison-algebra}, $m!k^{-m}\dim_\C(\mathcal O_{L_m,0}/J^k)\to e_m(J)$. The graph for piecewise linear $H$ bounds a region of finite volume with piecewise linear boundary. Riemann sums and \eqref{anct:upper} give \eqref{anct:mult}. Approximate $H'$ monotonically from below by a sequence of nonnegative, nonincreasing step functions with rational values and breakpoints and bounded support and apply monotone convergence.
\end{proof}

Taking $H(s)=s$ gives $e_m(v)\leq e_m(u)$ by the covolume formula. We also have $e_1(v)=d$ by the equality of the thresholds at a chosen $0<r<1$ in the original dimension and Lemma~\ref{em:coordinate}.

\subsubsection{Integration on the rays}
Let $t=m-1+\theta$, where $0<\theta<1$. Order the remaining rows by $d=A_0\le\cdots\leq A_\ell$. In \eqref{anct:mult} take
\[
 H(s)=\frac mt\theta^{1/m}s^{t/m},\qquad
 H'(s)^m=\theta s^{\theta-1}.
\]
By \eqref{mass:moment} the left hand side of \eqref{anct:mult} is $e_t(u)$. Write $x'=r\xi$, where $\xi\in\Sigma_{m-1}$. With $d\omega_{m-1}$ the normalized measure on $\Sigma_{m-1}$, $(m-1)!\,d x'=(m-1)r^{m-2}\,dr\,d\omega_{m-1}(\xi)$. For $m=2$ the measure $d\omega_1$ is unit mass at $1$. For fixed $\xi$, let $k_\xi$ be the function whose graph is the lower boundary of the convex hull of the points
\[
 (0,0),\qquad (A_i,\langle y^i,\xi\rangle),\quad 0\leq i\leq\ell.
\]
All slopes are positive. We have
\begin{align*}
 B_0(r)&=\max_i\max_{0\leq s\leq A_i}
 \left(H(s)-r\frac{s}{A_i}\langle y^i,\xi\rangle\right)\\
 &\leq B(r)=\max_{0\leq s\leq A_\ell}\big(H(s)-rk_\xi(s)\big)
          =\int_0^{A_\ell}\big(H'(s)-rk_\xi'(s)\big)_+\,d s .
\end{align*}
At each level $A_i$ only the least ordinate matters for both $k_\xi$ and $B_0$. The last equality follows from the concavity of $H-rk_\xi$. Integrating first in $r$, we have
\begin{equation}\label{anct:ray}
 m(m-1)\int_0^\infty r^{m-2}B(r)\,d r
  =\int_0^{A_\ell}\frac{\theta s^{\theta-1}}{k_\xi'(s)^{m-1}}\,d s .
\end{equation}
By the facet formula in Section~\ref{sec:facet-formula}, each compact facet at level $A_i$ contributes to $\sigma_{m-1}^v(\{A_i\})$ its projected volume on $\R_+^{m-1}$ times $(m-1)!$, since the last component of its normal is minimal. We count identical facets only once and add contributions of distinct facets at coincident levels. Along $x'=r\xi$ the diagram is given by
\[
 x_m\ge\max\{0,\max_i(A_i-r\langle y^i,\xi\rangle)\}.
\]
By convexity of $k_\xi$, apart from ties the maximizing level (zero for the constant term) exceeds $s$ exactly when $rk_\xi'(s)<1$. Integrating $(m-1)r^{m-2}\,d r$ along the ray gives, for almost every $0<s<A_\ell$,
\[
 \sigma_{m-1}^v((s,+\infty))=\int_{\Sigma_{m-1}}\frac{d\omega_{m-1}(\xi)}{k_\xi'(s)^{m-1}}.
\]
Integrating against $\theta s^{\theta-1}\,d s$ shows that the average of \eqref{anct:ray} over $\xi$ is $e_t(v)$. For $0<s<d$ the tail equals $e_{m-1}(v)$.

\medskip
\noindent\emph{Proof of (\ref{anct:power}) for ideals.}
Put $\beta=\theta(m/t)^m\leq1$ by the arithmetic--geometric mean inequality. Apply \eqref{anct:mult} to the function equal to $sH(d)/d$ on $[0,d]$ and to $H(s)$ for $s\geq d$. Since $\sigma_{m-1}^u$ has mass $e_{m-1}(u)$ and is supported on $[d,\infty)$, the left hand side becomes
\[
 e_t(u)-(1-\beta)d^\theta e_{m-1}(u),
\]
where we used $H(d)^m/d^{m-1}=\beta d^\theta$.

Fix $\xi$. Since the first edge of $k_\xi$ contains $[0,d]$, this function agrees with $H$ at every vertex. Restrict the maximum on the right of \eqref{anct:mult} to these vertices and interpolate $H$ linearly between them. The interpolant is concave and its difference with $rk_\xi$ attains its maximum at a vertex. By the calculation in \eqref{anct:ray}, the right hand side of \eqref{anct:mult} is therefore at least the average over $\xi$ of
\[
 \sum_{[a,b]}\frac{(H(b)-H(a))^m}{(k_\xi(b)-k_\xi(a))^{m-1}},
\]
where the sum is taken over the edges of $k_\xi$. On each edge H\"older's inequality gives
\[
 a^{t/m}+(b-a)^{(m-1)/m}(b^\theta-a^\theta)^{1/m}
 \leq b^{(m-1)/m}(b^\theta)^{1/m}=b^{t/m}.
\]
Hence
\[
 \frac{(H(b)-H(a))^m}{(k_\xi(b)-k_\xi(a))^{m-1}}
 \geq\beta\,\frac{b^\theta-a^\theta}{(k_\xi')^{m-1}},
\]
where $k_\xi'$ is the slope on $[a,b]$. Summing and averaging, we obtain by \eqref{anct:ray}
\[
 \beta e_t(v)+(1-\beta)d^\theta e_{m-1}(u)\leq e_t(u).
\]
Since $e_{m-1}(v)\leq e_{m-1}(u)$, this proves \eqref{anct:power} for ideals.

\medskip
\noindent\emph{Proof of (\ref{anct:end}) for ideals.}
Put $\lambda=t/(t+\theta(1-\theta))$. Let $s$ maximize $H-rk_\xi$. Since $H'_+(0)=+\infty$, we have $s>0$. At a positive vertex the corresponding row gives
\[
 B_0(\lambda r)\geq B(r)+(1-\lambda)rk_\xi(s).
\]
On an open edge use the row of its right endpoint at $s$. The slope of the segment from the origin to this endpoint is at most $k_\xi'(s)$ by convexity. Thus the same bound holds after subtracting at most $\lambda r(sk_\xi'(s)-k_\xi(s))$. Integrate with respect to $m(m-1)\,r^{m-2}\,d r$. Since $rk_\xi'(s)=H'(s)$ and $|dr|/r=(1-\theta)\,d s/(ms)$ on each open edge, the total subtraction is bounded by
\[
 \lambda(m-1)(1-\theta)\int_0^{A_\ell}\frac{\theta s^{\theta-1}}{k_\xi'(s)^{m-1}}
 \left(1-\frac{k_\xi(s)}{sk_\xi'(s)}\right)\,d s .
\]
On each open edge we have
\[
 \frac{1}{t}\left(\frac{m-1}t\right)^m
 \frac{d}{ds}\frac{s^t}{k_\xi(s)^{m-1}}
 \le\frac{s^{\theta-1}}{k_\xi'(s)^{m-1}}
 \left(\frac{k_\xi(s)}{sk_\xi'(s)}-\frac{m-1}t\right).
\]
Indeed, the left hand side is the right hand side multiplied by $\big((m-1)sk_\xi'(s)/(tk_\xi(s))\big)^m$, which is at most $1$ when the right hand side is nonnegative and at least $1$ otherwise. The terms at the interior vertices cancel on integration, and $s^t/k_\xi(s)^{m-1}$ tends to zero at $0$ since $k_\xi$ is linear on the first edge. The integral of the derivative is therefore positive. As $1-(m-1)/t=\theta/t$, the subtraction is at most $\lambda(m-1)\theta(1-\theta)/t=(m-1)(1-\lambda)$ times \eqref{anct:ray}. This upper bound equals the integral of the added term, since $B'(r)=-k_\xi(s)$ almost everywhere and integration by parts gives
\[
 \int_0^\infty r^{m-1} k_\xi(s)\,d r=(m-1)\int_0^\infty r^{m-2}B(r)\,d r .
\]
The boundary terms vanish by monotonicity of $B$ and \eqref{anct:ray}. Changing variables on the left and averaging over $\xi$, we obtain $e_t(u)\ge\lambda^{m-1} e_t(v)$ by \eqref{anct:mult} and \eqref{anct:ray}.

\newpage
\setlength{\abovedisplayskip}{10.8pt plus 2pt minus 2pt}
\setlength{\belowdisplayskip}{\abovedisplayskip}
\setlength{\belowdisplayshortskip}{4pt plus 2pt minus 1pt}
\begin{lemma}\label{anct:scalar}
Let $0<\theta<1$, $w>0$ and $x\geq0$. Then
\begin{align}
 &\theta(1-\theta)\int_0^w e^{-(1-\theta)\tau}
 \min\{(1-\theta)(e^\tau-1-\tau),x(1-e^{\tau-w})\}\,d \tau\notag\\
 &\hspace{18mm}\le
 \frac5{144}(1-e^{-(1-\theta)w})(e^x-1)+\frac9{200}(e^{\theta w}-1).
 \label{anct:scalarineq}
\end{align}
\end{lemma}
\begin{proof}
Put $h=3/(5(1-\theta))$. First assume that $0<w\leq h$. Using the first term in the minimum and writing $e^\tau-1-\tau=\int_0^\tau(\tau-y)e^y\,dy$, we obtain
\begin{align*}
 \frac{\theta(1-\theta)^2}{e^{\theta w}-1}\int_0^w e^{-(1-\theta)\tau}(e^\tau-1-\tau)\,d\tau
 &=(1-\theta)^2\int_0^w s e^{-(1-\theta)s}
 \frac{\int_0^{w-s}e^{\theta y}\,dy}{\int_0^w e^{\theta y}\,dy}\,ds\\
 &\leq\int_0^{(1-\theta)w}\tau e^{-\tau}\left(1-\frac{\tau}{(1-\theta)w}\right)\,d\tau\\
 &\leq\frac9{25}\int_0^1 \tau(1-\tau)e^{-3\tau/5}\,d\tau .
\end{align*}
The first inequality follows from the monotonicity of $e^{\theta y}$. For the second, increase $(1-\theta)w$ to $3/5$ and rescale the integral. Taylor's formula at zero gives
\[
 \int_0^1 \tau(1-\tau)e^{-3\tau/5}\,d\tau
 \le\sum_{j=0}^4\frac{(-3/5)^j}{j!(j+2)(j+3)}=\frac{5233}{42000}<\frac18 .
\]
This bounds the left-hand side of \eqref{anct:scalarineq} by $\frac9{200}(e^{\theta w}-1)$.

For $w>h$ the same argument bounds the contribution of $[0,h]$ by $\frac9{200}(e^{\theta h}-1)$. On $[h,w]$ we use the second term and the following estimate.
\begin{equation}\label{anct:kernel}
 \left(\theta(1-\theta)\int_h^w e^{-(1-\theta)\tau}(1-e^{\tau-w})\,d\tau\right)^2
 \leq\frac3{320}(1-e^{-(1-\theta)w})(e^{\theta w}-e^{\theta h}).
\end{equation}
Put $r=w-h$ and
\[
 \rho_\theta=\frac{\int_0^r e^{-(1-\theta)\tau}\,d\tau}
                  {\int_0^r e^{\theta\tau}\,d\tau}\geq e^{-r}.
\]
Translating by $h$, we get
\[
 \int_h^w e^{-(1-\theta)\tau}(1-e^{\tau-w})\,d\tau
 =e^{-(1-\theta)h}(\rho_\theta-e^{-r})\int_0^r e^{\theta\tau}\,d\tau .
\]
Since $w>r$, we have
\[
 \begin{aligned}
  1-e^{-(1-\theta)w}&\geq (1-\theta)\rho_\theta\int_0^r e^{\theta\tau}\,d\tau,\\
  e^{\theta w}-e^{\theta h}&=\theta e^{\theta h}\int_0^r e^{\theta\tau}\,d\tau.
 \end{aligned}
\]
Thus the left hand side of \eqref{anct:kernel} divided by $(1-e^{-(1-\theta)w})(e^{\theta w}-e^{\theta h})$ is at most
\[
 \theta(1-\theta)e^{-(2-\theta)h}\frac{(\rho_\theta-e^{-r})^2}{\rho_\theta}.
\]
\newpage
\setlength{\abovedisplayskip}{7.2pt plus 2pt minus 2pt}
\setlength{\belowdisplayskip}{\abovedisplayskip}
\setlength{\belowdisplayshortskip}{4pt plus 2pt minus 1pt}
We claim that
\begin{equation}\label{anct:hyper}
 \frac{(\rho_\theta-e^{-r})^2}{\rho_\theta}
 \leq\frac3{20}+\frac{(1-2\theta)_+}{10}.
\end{equation}
Translating both integrals by $r/2$ and using symmetry, we obtain
\[
 e^{r/2}\rho_\theta=
 \frac{\int_0^{r/2}\cosh((1-\theta)s)\,ds}
      {\int_0^{r/2}\cosh(\theta s)\,ds}.
\]
For $s\geq0$, by convexity of $\sinh$ on $[0,\infty)$,
\[
 \begin{aligned}
 \cosh((1-\theta)s)-\cosh(\theta s)
 &=2\sinh(s/2)\sinh((1-2\theta)s/2)\\
 &\leq(1-2\theta)_+(\cosh s-1).
 \end{aligned}
\]
Here the difference is nonpositive if $\theta\geq1/2$. Since the denominator is at least $r/2$, integration gives
\[
 \rho_\theta\leq e^{-r/2}+(1-2\theta)_+(\rho_0-e^{-r/2}),
 \qquad \rho_0=\frac{1-e^{-r}}r .
\]
The function $y\mapsto(y-e^{-r})^2/y$ is increasing and convex for $y\ge e^{-r}$. At $e^{-r/2}$ its value is $e^{-r/2}(1-e^{-r/2})^2\leq4/27<3/20$. It suffices to bound its value at $\rho_0$ by $1/4$.

Writing $\rho_0-e^{-r}=r^{-1}\int_0^r e^{-\tau}(1-e^{\tau-r})\,d\tau$, we obtain by the Cauchy--Schwarz inequality
\[
 \frac{(\rho_0-e^{-r})^2}{\rho_0}
 \leq\frac1r\int_0^r e^{-\tau}(1-e^{\tau-r})^2\,d\tau
 =2e^{-r}\left(\frac{\sinh r}{r}-1\right).
\]
The last expression is increasing on $(0,2]$, since $r^2e^{-r}$ is increasing there and the power series of $(\sinh r-r)/r^3$ has nonnegative coefficients. For $r\geq2$ it is at most $1/r-2e^{-r}\leq1/4$. Indeed, $(4-r)e^r/r$ has derivative $-e^r(r-2)^2/r^2$ and its value at $2$ is $e^2<8$. This proves \eqref{anct:hyper}.

For $\theta\geq1/2$ the product of the right hand side of \eqref{anct:hyper} and $\theta(1-\theta)e^{-(2-\theta)h}$ is at most $3e^{-9/5}/80<3/320$, since $e^{9/5}>4$. For $0<\theta<1/2$ this product is
\[
 \frac{\theta(1-\theta)(5-4\theta)}{20}
 \exp\left(-\frac{3(2-\theta)}{5(1-\theta)}\right).
\]
Its logarithm has second derivative at most $-1/\theta^2-1/(1-\theta)^2\leq-8$ and first derivative $-763/6750$ at $2/7$. Thus the increase of the logarithm from its value at $2/7$ is at most $|\theta-2/7|/8-4(\theta-2/7)^2\leq1/1024$. The product is therefore bounded by
\[
 \frac{27}{686}\exp(-36/25+1/1024)
 <\frac{27}{686}\,e^{-23/16}
 <\frac{27}{686}\frac5{21}=\frac{45}{4802}<\frac3{320},
\]
since $e^{23/16}>\sum_{j=0}^6 (23/16)^j/j!>21/5$. This proves \eqref{anct:kernel}.

Finally, for $x\ge0$, Taylor's formula gives
\begin{align*}
 120(e^x-1-3x^2/2)
 &\ge x\big(x^4+5x^3+20x^2-120x+120\big)\\
 &=x\big((x^2-4)^2+5x(x-2)^2+4(12x^2-35x+26)\big)\ge0,
\end{align*}
since the last quadratic has discriminant $-23$. Thus \eqref{anct:kernel} and the arithmetic--geometric mean inequality give
\[
 \theta(1-\theta) x\int_h^w e^{-(1-\theta)\tau}(1-e^{\tau-w})\,d\tau\leq\frac5{144}(1-e^{-(1-\theta)w})(e^x-1)
       +\frac9{200}(e^{\theta w}-e^{\theta h}),
\]
since $6(5/144)(9/200)=3/320$. Adding the bound on $[0,h]$ proves \eqref{anct:scalarineq}.
\end{proof}

\newpage
\medskip
\noindent\emph{The uniform bound for ideals.}
When the maximum defining $B(r)$ is attained at a vertex or on the first edge, $B_0(r)=B(r)$. On any other edge $[a,b]$, write $k_\xi'$ for its slope. Put
\[
 w=\log(b/a),\qquad x=t\left(1-\frac{k_\xi(a)}{ak_\xi'}\right).
\]
Then $0\leq x<t$. If the maximum is attained at $s=ae^\tau$ in the open edge, then $rk_\xi'=H'(s)$. Using the left endpoint $a$ in $B_0(r)$ gives
\[
 \frac{t(B(r)-B_0(r))}{aH'(s)}
 \leq (1-\theta)(e^\tau-1)-m(e^{(1-\theta)\tau/m}-1)\leq (1-\theta)(e^\tau-1-\tau).
\]
Using $s$ in the row of $b$ gives
\[
 \frac{t(B(r)-B_0(r))}{aH'(s)}
 \le\frac{t}{ak_\xi'}\left(\frac{s}{b}k_\xi(b)-k_\xi(s)\right)
 =x(1-e^{\tau-w}).
\]
Since $|dr|=(1-\theta)r\,d\tau/m$ and $H'(s)^m=\theta s^{\theta-1}$, we have
\[
 m(m-1)\,r^{m-2}\frac{aH'(s)}{t}|dr|
 =\frac{(m-1)a^\theta}{t(k_\xi')^{m-1}}\,\theta(1-\theta) e^{-(1-\theta)\tau}\,d \tau .
\]
By Lemma~\ref{anct:scalar} the contribution of this edge to $m(m-1)\int_0^\infty r^{m-2}(B(r)-B_0(r))\,d r$ is at most
\[
 \frac{(m-1)a^\theta}{t(k_\xi')^{m-1}}
 \left(\frac5{144}(1-e^{-(1-\theta)w})(e^x-1)+\frac9{200}(e^{\theta w}-1)\right).
\]

To estimate the term with coefficient $5/144$, we use
\begin{equation}\label{anct:edge}
 \frac{(m-1)a^\theta}{t(k_\xi')^{m-1}}(1-e^{-(1-\theta)w})(e^x-1)
 \le\frac{a^t}{k_\xi(a)^{m-1}}-\frac{b^t}{k_\xi(b)^{m-1}}
       +\frac{b^\theta-a^\theta}{(k_\xi')^{m-1}}.
\end{equation}
Indeed, $k_\xi(a)=ak_\xi'(1-x/t)$ and $k_\xi(b)=bk_\xi'(1-xe^{-w}/t)$. Multiplying the right hand side of \eqref{anct:edge} by $(k_\xi')^{m-1}/a^\theta$, we obtain
\[
 (1-x/t)^{1-m}-1-e^{\theta w}\big((1-xe^{-w}/t)^{1-m}-1\big).
\]
Since $y\mapsto(1-y/t)^{1-m}-1$ is convex and vanishes at zero,
\[
 (1-xe^{-w}/t)^{1-m}-1\leq e^{-w}\big((1-x/t)^{1-m}-1\big).
\]
On $[0,x]$ its derivative is $(m-1)(1-y/t)^{-m}/t\geq(m-1)e^y/t$ since $x<t<m$. Hence $(1-x/t)^{1-m}-1\geq(m-1)(e^x-1)/t$. The last two inequalities give \eqref{anct:edge}.

When we sum \eqref{anct:edge} over all but the first edge, the interior endpoint terms cancel. Since $k_\xi$ is linear on the first edge and $k_\xi(0)=0$, the initial term is the contribution of that edge to \eqref{anct:ray}, and the final term is nonpositive. Thus the sum is bounded by the integral in \eqref{anct:ray}. In the bound for the loss, the terms with coefficient $9/200$ contribute at most $9(m-1)/(200t)$ times the integral on $[d,A_\ell]$, because the first edge contains $[0,d]$. For a single edge the loss is zero. Averaging over $\xi$ and using \eqref{anct:mult} and \eqref{anct:ray}, we obtain
\[
 e_t(v)-e_t(u)\leq\frac5{144}e_t(v)
 +\frac{9(m-1)}{200t}\big(e_t(v)-d^\theta e_{m-1}(v)\big).
\]
Multiplying by $3600t$ and using $3475t-162(m-1)=3313t+162\theta$, we obtain \eqref{anct:strong} for ideals of finite colength.

The flag in Lemma~\ref{anct:product} is independent of $c$ and $H$. Thus the same diagram gives these estimates for every $m$ and every $\theta$.

\medskip
\noindent\emph{Passage to arbitrary germs.}
Return to dimension $n$. By homogeneity, multiplying the logarithm of an ideal of finite colength by a positive constant amounts to dilating the diagram by the same factor. For the germ of Theorem~\ref{anct:main} take $u^{(j)}=j^{-1}u_{\mathcal J(ju)_0}$. By the proof of Theorem~\ref{thm:weighted-threshold-main}, in particular by \eqref{eq:weighted-approximation-mass}--\eqref{eq:weighted-threshold-convergence}, the ideals are proper and of finite colength for large $j$, $u^{(j)}\geq u\nobreak+O(1)$~and
\[
 c_s(u^{(j)})\longrightarrow c_s(u)\quad(s>-n),\qquad
 e_1(u^{(j)})\longrightarrow d,\qquad e_t(u^{(j)})\le\widehat e_t(u)\quad(0\leq t\leq n).
\]
For the last inequality compare $u^{(j)}$ with $\max(u,bg)$ for $b$ sufficiently large, using the lower logarithmic bound of $u^{(j)}$.

Here we take $f(s)=c_s(u)$, so that $\chi(x)=c_{x-n}(u)$. Choose a countable dense set of positive differentiability points of $\chi$, starting with one in $(0,1)$. Use its first $j$ points for $u^{(j)}$. Normalize each normal to have right hand side one, and write $b_j(r)$ for the last coordinate at $r$. The corresponding line is
\[
 c_{r-n}(u^{(j)})+(x-r)b_j(r).
\]
By the secant inequalities at $r$ and pointwise convergence, $b_j(r)\to\chi'(r)>0$. Indeed $\chi$ is unbounded by \eqref{eq:weighted-integral-bound} and concave. The coordinates are ordered, their sum is $c_{r-n}(u^{(j)})+(n-r)b_j(r)$, and each is at least $b_j(r)$. Take one diagonal subsequence on which every fixed normal converges. The partial sum inequalities pass to the limit, so the limiting normals satisfy \eqref{em:feas}.

Let $P_k$ be the diagram defined by the first $k$ limiting normals. For $j\geq k$, retaining only the first $k$ inequalities enlarges the diagram and can only decrease its mixed masses. The integer mass bounds and \eqref{anct:power}--\eqref{anct:strong} are preserved, since $\theta(m/t)^m\leq1$. For fixed $k$, the mixed masses of the resulting indicators converge to those of $\varphi_{P_k}$ by the continuity proved in Proposition~\ref{exm:toricfinite}. Letting $j\to\infty$ and using $e_1(u^{(j)})\to d$ and $e_t(u^{(j)})\leq\widehat e_t(u)$, we obtain the same bounds for $\varphi_{P_k}$.

The diagrams $P_k$ decrease to $P$. Their covolumes increase to $\covol(P)\le\widehat e_n(u)/n!$, so $v=\varphi_P\in\mathcal F(\mathbb D^n)$. The infimum of the limiting tangents is finite and concave. It majorizes $\chi$ and agrees with it on the chosen dense set, hence everywhere. By Lemma~\ref{em:realize}, $c_{x-n}(v)=\chi(x)$ for every $x>0$. Moreover $\varphi_{P_k}\geq v$ and $e_n(\varphi_{P_k})\to e_n(v)$. Thus the distance in Section~\ref{sec:mixed-mass-metrics} for the residual mass tends to zero. Corollary~\ref{metric:mixed-tests} gives convergence of the masses of every real order. The subsequence depends only on the normals. This proves Theorem~\ref{anct:main} for all orders simultaneously.\hfill$\square$

\setlength{\abovedisplayskip}{8.6pt plus 2pt minus 2pt}
\setlength{\belowdisplayskip}{\abovedisplayskip}
\setlength{\belowdisplayshortskip}{4pt plus 2pt minus 1pt}

\subsubsection{Threshold functions affine on \texorpdfstring{$[2-n,+\infty)$}{[2-n,+infty)}}

\begin{lemma}\label{exm:straight}
Let $I$ be an $\m$-primary ideal, $M$ a positive integer and $v=M^{-1}u_I$ in $\C^n$, $d=e_1(v)$ and $\chi_v(s)=c_{s-n}(v)$. Thus $Md=\ord_0 I$. Choose finitely many differentiability points $1<s_i<2$ such that $\chi_v(s_i)<s_i/d$. The equation of the tangent line at $s_i$ is $(s+\tau_i)/a_i$. In suitable holomorphic coordinates every monomial $z^\alpha$ occurring in a generator of $I$ satisfies
\begin{equation}\label{exm:monomialearly}
 |\alpha|+\tau_i\alpha_1\ge M a_i\qquad\text{for every }i .
\end{equation}
After a linear change the coordinates can be obtained by subtracting a polynomial in $z'=(z_2,\ldots,z_n)$ from $z_1$.
\end{lemma}

\begin{proof}
Choose the first coordinate axis so that the initial form of some generator of order $Md$ is nonzero on it. By Lemma~\ref{em:section} and Fubini's theorem on the space of flags we may also suppose that for almost all $y\in\C^{n-1}$ the restrictions to the planes $z'=wy$ have shifted thresholds given by $\chi_v(s)$ for $0<s\le 2$. In dimension two, it suffices to choose $y\ne0$. Take polynomial generators, including generators of a sufficiently high power of $\m$.

Fix such a plane, with coordinates $(z_1,w)$. By the construction before Lemma~\ref{dg:flag} in dimension two, for each $i$ we have sets on which
\[
 |K_R|=e^{-2(2+\tau_i)R+o(R)},\qquad
 \|(z_1,w)\|=e^{-R+o(R)},\qquad |I|\leq e^{-Ma_i R+o(R)} .
\]
Since $\tau_i\geq0$ and $\chi_v(s_i)<s_i/d$, we have $a_i>d$. On $|w|\leq\epsilon|z_1|$, for small fixed $\epsilon>0$, the chosen generator has modulus at least a positive constant times $|z_1|^{Md}$. Thus $|w|=e^{-R+o(R)}$ on $K_R$.

Adjoin zero to the roots of the generators that are nonconstant in $z_1$. For small $w\ne0$ these roots become single valued after $w=\zeta^p$ for some positive integer $p$. Indeed one-variable division by the common divisor of the product and its derivative separates the distinct roots over the meromorphic functions of $w$. Off zero the discriminant does not vanish after shrinking the disc. The monodromy permutes finitely many roots, and the root bound gives at most a pole at $\zeta=0$.

Put $h_i=1+\tau_i$. Remove from $K_R$ the discs in each fiber of radii $e^{-(h_i+\eta)R}$ about all the roots. For fixed $\eta>0$ their total volume is $O(e^{-2(2+\tau_i+\eta)R+o(R)})$. Choose points outside these discs with $\eta\downarrow0$ along a subsequence. Pass to a further subsequence and choose lifts of $w$ so that the nearest root is a fixed branch. Its modulus is at most $2|z_1|$ since zero was included. Its expansion in powers of $w^{1/p}$ thus starts at order at least one, unless it vanishes identically. Let $P_i(w)$ be the terms of order less than $h_i$.

At the selected values of $w$, on the whole disc $|z_1-P_i(w)|\leq |w|^{h_i}$ we still have $|I|\leq e^{-Ma_iR+o(R)}$. Indeed, every distance to a root is at most its original value plus the nearest distance and $O(|w|^{h_i})$. This increases each factor by at most $e^{o(R)}$, and the leading coefficients in $z_1$ are unchanged. Substitute $z_1=P_i(w)+Z$ in the generators. For $1\leq t\leq h_i$ let $q_i(t)$ be the least of $(t\ell+r)/M$ over their nonzero terms $Z^\ell w^r$. Cauchy's inequalities on the disc bound the coefficient of $Z^\ell$ by $e^{-(Ma_i-\ell h_i)R+o(R)}$. Comparing with its first nonzero power of $w^{1/p}$ gives $q_i(h_i)\geq a_i$. Since $q_i(1)=d$, $h_i>1$. On a sector of an annulus $|w|\asymp\varepsilon$ with $|z_1-P_i(w)|\le\varepsilon^t$, the norm of $(z_1,w)$ is comparable to $\varepsilon$ and $|I|=O(\varepsilon^{Mq_i(t)})$. The volume is comparable to $\varepsilon^{2+2t}$. By considering integrability on such disjoint annuli, we obtain
\[
 q_i(t)\le\frac{s_i-1+t}{\chi_v(s_i)} .
\]
Equality holds at $h_i$. By concavity,
\begin{equation}\label{exm:majority}
 (q_i)'_+(t)\ge1/\chi_v(s_i)>d/2\qquad(1\le t<h_i).
\end{equation}

Fix $1\le t<h_i$. Subtract the terms of $P_i$ of order less than $t$, take the initial parts at the least weight of the ideal for $(t,1)$ and put $w=1$. Translation by the coefficient of $w^t$ in $P_i$ (zero if the term is absent) gives the initial parts after the full substitution. Among their terms of least weight the smallest exponent of $Z$ is the integer $M(q_i)'_+(t)$, by the definition of $q_i$. Hence this coefficient is a root of multiplicity at least $M(q_i)'_+(t)$ of each nonzero initial polynomial before translation. Each has degree at most $Md$ since the term $z_1^{Md}$ of the chosen generator bounds the least weight by $tMd$.

Suppose that a nonintegral exponent occurs in $P_i$ and let $t$ be the smallest such exponent. All previously subtracted terms then have integral exponents. The exponents $\ell$ occurring in a fixed initial polynomial then satisfy $t\ell\equiv\mathrm{const}\pmod{1}$. A nonzero root would have distinct conjugates of the same multiplicity under multiplication by roots of unity of order the denominator of $t$. This contradicts \eqref{exm:majority}. At each integer $t$ this coefficient is the same in all the expansions with $h_i>t$. Indeed by induction the terms previously subtracted are the same, and a polynomial of degree at most $Md$ has at most one root of multiplicity greater than $Md/2$.

We make these subtractions simultaneously on almost all the planes by induction on the integers $1\le t<\max_i h_i$. After subtracting the terms of lower order, take a nonzero initial polynomial $F(z_1,z')$ of least weight for weights $(t,1,\ldots,1)$. On almost all these planes the corresponding initial polynomial at $w=1$ is $F(Z,y)\ne0$. For any fixed $i$ with $h_i>t$ it has a root of multiplicity at least $M/\chi_v(s_i)>Md/2$. The root is rational in $y$. Indeed, apply one-variable division to $F(Z,y)$ and its first $\lfloor Md/2\rfloor$ derivatives in $Z$. Outside the zeros of finitely many nonzero polynomials in $y$ the divisions have fixed degrees. The common monic divisor has exactly one distinct root, so its coefficient of next-to-highest degree divided by the negative of its degree is this root. By weighted homogeneity the root is homogeneous of degree $t$.

Let $k$ be the generic multiplicity of the root. By \eqref{exm:majority} and $s_i<2$, the weighted degree of $F$ is at most $M(s_i-1+t)/\chi_v(s_i)<(t+1)k$. Since $\deg_Z F\ge k$, the leading coefficient of $F$ in $Z$ has degree less than $k$ in $y$. By Gauss's lemma the $k$th power of the reduced denominator of the root divides this coefficient. Thus the denominator is constant and the root is a homogeneous polynomial of degree $t$.

On every plane under consideration outside a set of measure zero the weight of each generator after these changes of coordinates for $(h_i,1)$ is at least $Ma_i$. Terms subtracted at exponents at least $h_i$ preserve this inequality. A term of smaller weight in $\C^n$ would give a nonzero initial polynomial after restriction for almost all $y$. This proves \eqref{exm:monomialearly}.
\end{proof}

\begin{theorem}\label{exm:early}
Suppose that $\chi$ is affine on $[2,\infty)$ with slope $\chi'_-(2)$. Then a single toric indicator attains both minima for every $0\le t\le n$. In the piecewise affine case write
\[
 \chi(x)=\min_{0\le i\le N}\frac{x+\tau_i}{a_i},\qquad
 d=a_0<a_1<\cdots<a_N,\qquad \tau_0=0,
\]
where each affine function agrees with $\chi$ on a nonempty open interval. Set $r_0=d$, $r_{N+1}=0$ and $r_i=(a_i-a_{i-1})/(\tau_i-\tau_{i-1})$ for $1\le i\le N$. For $2\le m\le n$ and $0\le\theta\le1$ we have
\begin{equation}\label{exm:earlyanswer}
 e_{*,m-1+\theta}(f)=e_{*,m-1+\theta}^{\rm tor}(f)
 =(m-1)\sum_{i=0}^N a_i^\theta\int_{r_{i+1}}^{r_i}
           \big(a_i-(1+\tau_i)s\big)^{m-2}\,ds .
\end{equation}
For an arbitrary function $\chi$ satisfying the same hypothesis, take the limit over increasing finite families of tangents at differentiability points dense in $(0,2)$, including the first line.
\end{theorem}

\begin{proof}
Select finitely many distinct supporting lines at differentiability points in $(0,2)$, including $x/d$. Write the selected lines as above and put
\[
 w^i=(1+\tau_i,1,\ldots,1)/a_i,\qquad v=\varphi_{P(\{w^0,\ldots,w^N\})}.
\]
For $x\ge1$ we have $S_{w^i}(x)=(x+\tau_i)/a_i$, and the first slope of $S_{w^i}$ is at least $1/d$. Thus Lemma~\ref{em:realize} gives $c_{x-n}(v)=\min_i(x+\tau_i)/a_i$ for $x>0$.

Let $u$ realize $\chi$ and put $u^{(M)}=M^{-1}u_{\mathcal J(Mu)_0}$. By concavity and \eqref{eq:weighted-threshold-convergence}, $x\mapsto c_{x-n}(u^{(M)})$ converges locally uniformly to $\chi$. Its first line is $x/e_1(u^{(M)})$, with $e_1(u^{(M)})\to d$. For the other lines choose differentiability points tending to the selected points in $(1,2)$. The tangents converge by the secant inequalities. Since each limiting tangent is strictly below $x/d$ at its point of tangency, Lemma~\ref{exm:straight} applies for large $M$.

Fix $0<\varepsilon<1$. For large $M$ each approximating normal is bounded coordinatewise by $w^i/(1-\varepsilon)$ for the corresponding $i$. In the coordinates of Lemma~\ref{exm:straight}, \eqref{exm:monomialearly} and $|\alpha|/M\ge e_1(u^{(M)})$ give $\alpha/M\in(1-\varepsilon)P(\{w^0,\ldots,w^N\})$ for every monomial of the generators. Hence $u^{(M)}\le(1-\varepsilon)v+O(1)$ and
\[
 e_t(u)\ge e_t(u^{(M)})\ge(1-\varepsilon)^t e_t(v).
\]
Here we used comparison and biholomorphic invariance since the coordinates may depend on $M$. Let $\varepsilon\downarrow0$.

We take an increasing sequence of finite families of supporting lines as in the statement. The normals are bounded and have coordinates at least $\chi'_-(2)>0$. The closure of the family of normals defines an indicator realizing $\chi$, since the infimum of the lines agrees with $\chi$ also beyond $2$. The finite sets converge to this closure in the Hausdorff metric, so the relative errors of the corresponding scalar products with nonzero nonnegative vectors tend uniformly to zero. By the same argument using homogeneity and comparison, all the mixed masses converge. Hence the limiting indicator minimizes the mixed masses of all orders.

By Lemma~\ref{em:coordinate}, the masses through order $m$ are unchanged on replacing the diagram by its intersection with $\R_+^m$. At $x_1=s$ the lower boundary of this section is
\[
 \sum_{j=2}^m x_j=\max_i\big(a_i-(1+\tau_i)s\big)_+ .
\]
The $i$th affine function defines the boundary on $[r_{i+1},r_i]$ since $r_i$ is the reciprocal of the threshold at the $i$th corner. Projecting this facet onto the first $m-1$ coordinates shows that the normalized volume of its cone from zero is $(m-1)a_i\int_{r_{i+1}}^{r_i}(a_i-(1+\tau_i)s)^{m-2}\,ds$. In the mixed mass $T_{m-1}^v(c)$ the factor $a_i$ is replaced by $\min(c,a_i)$ by the mixed facet formula of Section~\ref{sec:facet-formula}. Taking the moment of order $\theta$ proves \eqref{exm:earlyanswer}.
\end{proof}

\subsubsection{An example in dimension three}

Let $n=3$ and put
\begin{equation}\label{exm:three-pieces}
 \chi(s)=f(s-3)=\min\left\{s,\frac{s+3/2}{2},\frac{s+11/2}{4}\right\},\qquad s>0.
\end{equation}
For $11/4\leq r\leq11/2$ denote by $V(r)$ and $G(r)$ the normalized covolumes of the diagrams defined by the first two normals $(1,1,1)$, $(5/4,1/2,1/2)$ and the third normal
\[
 \frac14(1+r,\,13/2-r,\,1),
 \qquad
 \frac16(3+r,\,17/2-r,\,3),
\]
respectively. Both functions are convex by the integral in \eqref{em:volume}.

\begin{lemma}\label{exm:joint-example}
For every realization $u$ of the threshold function in \eqref{exm:three-pieces} there exists $r\in[11/4,11/2]$ such that
\begin{equation}\label{exm:jointineq}
 e_3(u)\ge V(r),\qquad e_3(\max(u,2g))\ge G(r).
\end{equation}
\end{lemma}

\begin{proof}
Let $I=\mathcal J(Mu)_0$, $u^{(M)}=M^{-1}u_I$ and $d_M=e_1(u^{(M)})$. Choose differentiability points of the shifted thresholds of $u^{(M)}$ tending to fixed points in $(3/2,2)$ and $(5/2,\infty)$, respectively. The tangent lines $(s+\tau_M)/a_M$ and $(s+\lambda_M)/b_M$ converge to the corresponding lines in \eqref{exm:three-pieces}. In the coordinates given by Lemma~\ref{exm:straight} for the first point, the construction preceding Lemma~\ref{dg:flag} for the second gives
\[
 \rho_K(u^{(M)})=b_M,\qquad
 \|z\|=e^{-R+o(R)}\quad(z\in K_R),\qquad
 |K_R|=e^{-2(3+\lambda_M)R+o(R)} .
\]
Since $d_M\to1$ and $b_M\to4$, we have $d_M<2<b_M$ for all sufficiently large $M$. Put $J=I+\m^{2M}$.

By Section~\ref{sec:comparison-algebra}, we may choose an integer $k=k(M)\ge M$ such that
\[
 \left|\frac{3!}{(kM)^3}\dim_\C(\mathcal O_{\C^3,0}/I^k)-e_3(M^{-1}u_I)\right|<\frac1M
\]
and the same inequality holds with $I$ replaced by $J$. For $L=I^k,J^k$ write $W_{L,j}$ for the image of $L\cap\m^j$ in $\m^j/\m^{j+1}$. Every form in this space has a lift $h\in L$ with
\begin{equation}\label{exm:liftineq}
 \begin{split}
 \rho_K(\log|h|)&\geq j+b_{L,j},\\
 b_{I^k,j}&=kMb_M-j,\qquad
 b_{J^k,j}=\frac{b_M-d_M}{2-d_M}(2kM-j).
 \end{split}
\end{equation}
For $I^k$ this follows from $\rho_K(u^{(M)})=b_M$. In the expansion of $J^k$ discard the terms from $I^{k-i}\m^{2Mi}$ with $kMd_M+iM(2-d_M)>j$. This leaves the homogeneous component of degree $j$ unchanged. For each remaining term the rate of the logarithm of its modulus is at least
\[
 kMb_M-iM(b_M-2)
 \ge kMb_M-\frac{b_M-2}{2-d_M}(j-kMd_M)=j+b_{J^k,j}.
\]

\newpage
We claim that in common linear coordinates there exists $r_M\in[\lambda_M/2,\lambda_M]$ such that the first two exponents $i_1,i_2$ of the lexicographically largest monomial of each nonzero form in $W_{L,j}$ satisfy
\begin{equation}\label{exm:angular}
 r_M i_1+(\lambda_M-r_M)i_2\ge b_{L,j}.
\end{equation}
We compare first the exponents of $z_1$ and then those of $z_2$. It suffices to consider the finitely many $W_{L,j}\ne\{0\}$ with $b_{L,j}>0$. Choose a linear coordinate $z_3$ not proportional to the original first coordinate such that $|z_3|\geq c\|z\|$ on subsets of $K_R$ of comparable volume. Indeed, take a basis of linear forms none proportional to that coordinate and pass to a subsequence. In the chart
\[
 (z_1,z_2,z_3)=(\zeta w_1,\zeta w_2,\zeta)
\]
the inverse images have bounded $w=(w_1,w_2)$, $|\zeta|=e^{-R+o(R)}$ and volume $e^{-2(1+\lambda_M)R+o(R)}$ since the real Jacobian is $|\zeta|^4$. For each member $F$ of a basis of $W_{L,j}$ choose a lift $h$ as in \eqref{exm:liftineq}. Put
\[
 \varphi(\zeta,w)=\max_{L,j,F}\frac{\log|\zeta^{-j}h(\zeta w,\zeta)|}{b_{L,j}},
 \qquad
 \varphi(0,w)=\max_{L,j,F}\frac{\log|F(w,1)|}{b_{L,j}} .
\]
The quotients extend holomorphically across $\zeta=0$. On the transformed sets $\varphi(\zeta,w)\leq-R+o(R)$. If the local threshold of $\varphi(0,\cdot)$ exceeded $\lambda_M$ at every limiting direction, a finite covering and \eqref{inverse} would give integrability of $|\zeta|^{-2\gamma}e^{-2c\varphi(\zeta,w)}$ near this compact set for some $c>\lambda_M$ and all $\gamma<1$. Integration on the transformed sets gives $c+\gamma\leq1+\lambda_M$, a contradiction.

In a small ball about a direction with threshold at most $\lambda_M$, the volume of $\{\varphi(0,w)<-R\}$ is at least $e^{-2\lambda_M R+o(R)}$ along a sequence. Otherwise summation over integer levels gives integrability for some exponent greater than $\lambda_M$. Choose affine coordinates in which the original first linear form has nonzero coefficients in both $w_1,w_2$. As in Section~\ref{sec:fiber-volumes}, discard fibers in $w_1$ of area less than $e^{-2(\lambda_M+1)R}$. Group the others according to the logarithms of their areas in intervals of length $\sqrt R$. Among the $O(\sqrt R)$ groups, one of largest volume still has volume at least $e^{-2\lambda_M R+o(R)}$.

Passing to a subsequence, write the area of its base as $e^{-2(\lambda_M-r_M)R+o(R)}$, $0\le r_M\le\lambda_M$. Since the logarithms of the fiber areas differ by at most $\sqrt R$, each area is at least $e^{-2r_M R+o(R)}$ uniformly. If $r_M<\lambda_M/2$, interchange the coordinates and repeat the grouping on the retained sets. Each new fiber lies in the old base, so the new base has area at least $e^{-2r_M R+o(R)}$ by the same volume bound. Taking a further subsequence and defining $r_M$ by the final base area, we may assume $r_M\ge\lambda_M/2$.

On these sets each fixed form in $W_{L,j}$ has modulus at most $C e^{-b_{L,j}R}$ in the affine chart. Applying the one-variable leading coefficient estimate first on the fibers and then on the base gives \eqref{exm:angular} with one $r_M$ for both ideals. By homogeneity the leading exponents in this chart are the first two leading exponents of the form in the new linear coordinates.

In the coordinates of Lemma~\ref{exm:straight}, every monomial $z^\gamma$ of a degree $j$ form in $W_{L,j}$ satisfies
\[
 j+\tau_M\gamma_1\ge kMa_M\quad(L=I^k),\qquad
 j+\tau_M\gamma_1\ge kM\min(a_M,2)\quad(L=J^k).
\]
The form is therefore divisible by the corresponding power of the original first coordinate. In the new coordinates this linear form has a nonzero coefficient of $z_1$ even after the possible interchange. Each of its powers has leading monomial proportional to the same power of $z_1$, so both inequalities hold with $i_1$ in place of $\gamma_1$.

In each degree choose a basis with distinct leading monomials. The colength of $L$ is obtained by summing the codimensions in the corresponding graded spaces of the $\m$-adic filtration. After dividing exponents by $kM$, the three inequalities are the degree bound $\sum x_i\ge d_M$, the inequality corresponding to the first supporting line, and \eqref{exm:angular}. The latter becomes
\[
 \sum x_i+r_M x_1+(\lambda_M-r_M)x_2\ge b_M\quad(L=I^k),
\]
and for $J^k$ it becomes
\[
 \sum x_i+\frac{2-d_M}{b_M-d_M}\big(r_M x_1+(\lambda_M-r_M)x_2\big)\ge2.
\]
Pass to a subsequence such that $r_M\to r\in[11/4,11/2]$ as $M\to\infty$. Since $(2-d_M)/(b_M-d_M)\to1/3$, the limiting normals are those defining $V(r)$ and $G(r)$ for the same $r$. The complements of the diagrams are uniformly bounded and the limiting boundaries have measure zero. Thus the numbers of excluded lattice points of mesh $1/(kM)$, multiplied by $3!/(kM)^3$, tend to $V(r)$ and $G(r)$, respectively. Each count is at most the corresponding colength. By the choice of $k$ and comparison we obtain \eqref{exm:jointineq}, since $u\le u^{(M)}+O(1)$ and $M^{-1}u_J=\max(u^{(M)},2g)+O(1)$.
\end{proof}

\begin{example}\label{exm:three-ex}
Let $f$ be given by \eqref{exm:three-pieces} and set $q=2^\theta$, $0\leq\theta\leq1$. Then
\begin{equation}\label{exm:three-answer}
\begin{split}
 e_{*,2+\theta}(f)&=e_{*,2+\theta}^{\rm tor}(f)\\
 &=\begin{cases}
 \displaystyle\frac{5+10q}{9}
 +(q-1)\left(\frac{18\sqrt{q+1}+4\sqrt{12q+1}}{33}\right)^2,
           &1\leq q\leq25/24,\\[6pt]
 \displaystyle\frac{1+14q+20q^2}{21},&25/24\leq q\leq2 .
 \end{cases}
\end{split}
\end{equation}
In particular, $e_{*,5/2}(f)=e_{*,5/2}^{\rm tor}(f)=41/21+2\sqrt2/3$. Although the two infima agree at every order, no realization attains the minima for all orders simultaneously.

\begin{proof}
The ordered normals satisfying \eqref{em:feas} in dimension three are those of $V(r)$ with $7/2\leq r\leq11/2$. This follows from the inequalities at the two corners $3/2$ and $5/2$. Denote by $v^{(r)}$ the indicator of the diagram defining $V(r)$.

Suppose $7/2\le r\le9/2$. The first two inequalities of either diagram determine its section at $x_3=0$, since the third holds at $(1,0)$, $(2/3,1/3)$ and $(0,2)$. Hence both second mixed masses are $5/3$ by Lemma~\ref{em:coordinate}. On $\sum_i x_i=1$ both diagrams are given by
\[
 x_1\ge2/3,\qquad rx_1+(11/2-r)x_2\ge3.
\]
In the projection onto the first two coordinates the second inequality cuts off a right triangle at $(2/3,0)$ with legs $(3-2r/3)/r$ and $(3-2r/3)/(11/2-r)$. By the mixed facet formula, the two last representing measures have the same mass at $1$, namely
\[
 \frac19-\frac{(3-2r/3)^2}{r(11/2-r)}.
\]
Their supports are contained in $\{1,2,4\}$ and $\{1,2\}$, respectively. Subtracting this mass from twice the total mass gives
\[
 G(r)=T_2^{v^{(r)}}(2)=\frac{29}9+\frac{(3-2r/3)^2}{r(11/2-r)} .
\]
The normalized covolume for the first two normals is
\[
 3\int_0^{2/3}(2-5x_1/2)^2\,dx_1+3\int_{2/3}^1(1-x_1)^2\,dx_1=\frac{29}9.
\]
Since the third inequality does not change the section at $x_3=0$, integration of the additional height with respect to $x_2$ gives
\[
 V(r)=\frac{29}9+\frac{3}{11/2-r}
 \left[\int_0^{2/3}\big(2+(3/2-r)x_1\big)^2\,dx_1+
       \int_{2/3}^{3/r}(3-rx_1)^2\,dx_1\right].
\]
Here $2/3\le3/r\le1$. Thus
\[
 V(r)=\frac{25}9+\frac{200}{99(11/2-r)}+\frac{54}{11r},\qquad
 G(r)=\frac{25}9+\frac{8}{99(11/2-r)}+\frac{18}{11r}.
\]
We have $V'_+(7/2)=46/441>0$ and $G'_-(9/2)=0$. By convexity, $V$ is strictly increasing on $[7/2,11/2]$, while $G$ is nonincreasing on $[11/4,9/2]$ and nondecreasing on $[9/2,11/2]$.

\setlength{\abovedisplayskip}{8.6pt plus 6pt}
\setlength{\belowdisplayskip}{\abovedisplayskip}
\setlength{\belowdisplayshortskip}{4pt}
By \eqref{eq:tangent-cutoff}, replacing a realization $u$ of $f$ by $\max(u,4g)$ preserves the thresholds and does not increase the masses. We may thus assume that the last representing measure of $u$ is supported on $[1,4]$. For $0<\theta\leq1$, concavity of $x\mapsto x^\theta$ and interpolation at $1,2,4$ give
\[
 e_{2+\theta}(u)\geq(2-q)e_2(u)
 +\frac{q-1}{2}\big((2-q)T_2^u(2)+q e_3(u)\big).
\]
By Corollary~\ref{pair:two}, $e_2(u)\geq5/3$. By Lemma~\ref{exm:joint-example} and comparison, $e_3(u)\geq V(r)$ and $T_2^u(2)\geq G(r)$ for the same $r$. If $r<7/2$, Theorem~\ref{em:integer} gives $e_3(u)\ge V(7/2)$, while $G(r)\ge G(7/2)$. For $r>9/2$ both bounds hold at $9/2$. Conversely, for $7/2\leq r\leq9/2$, $v^{(r)}$ realizes $f$ by Lemma~\ref{em:realize}, with $e_2(v^{(r)})=5/3$, $T_2^{v^{(r)}}(2)=G(r)$ and $e_3(v^{(r)})=V(r)$. Interpolation is exact since the measure is supported on $\{1,2,4\}$. Thus the two infima equal
\[
 \frac{5(2-q)}3+
 \frac{q-1}{2}\min_{7/2\leq r\leq9/2}
           \big\{qV(r)+(2-q)G(r)\big\}.
\]
By the Cauchy--Schwarz inequality,
\[
 \begin{aligned}
 qV(r)+(2-q)G(r)-\frac{50}9
 &=\frac1{99}\left(\frac{16(12q+1)}{11/2-r}+\frac{324(q+1)}r\right)\\
 &\ge 2\left(\frac{4\sqrt{12q+1}+18\sqrt{q+1}}{33}\right)^2 .
 \end{aligned}
\]
Equality holds if and only if $r/(11/2-r)=(9/2)\sqrt{(q+1)/(12q+1)}$. The left hand side increases from $7/4$ to $9/2$. The right hand side is at most $9/2$ and is at least $7/4$ precisely when $324(q+1)\ge49(12q+1)$, or $q\le25/24$. Otherwise the point of equality lies to the left of $7/2$, so strict convexity gives the minimum at $7/2$. Substitution gives \eqref{exm:three-answer}.

The unique ordered diagram minimizing $e_3$ is that of $v^{(7/2)}$. By Theorem~\ref{rig9:rigid}, every minimizer of $e_3$ has the same last representing measure as $v^{(7/2)}$. For $1<q<25/24$, strict convexity gives a unique minimum at $r>7/2$. Hence no such germ minimizes $e_{2+\theta}$. Corollary~\ref{pair:two} covers $0\leq t\leq2$.
\end{proof}
\end{example}
\vspace{-2.66561bp}
\par\endgroup

\begingroup
\hyphenpenalty=10000\exhyphenpenalty=10000
\setlength{\abovedisplayskip}{6pt plus 1pt minus 1pt}
\setlength{\belowdisplayskip}{\abovedisplayskip}
\setlength{\belowdisplayshortskip}{3pt plus 1pt minus 1pt}
\subsection{Strict inequality between the general and toric infima}\label{sec:deform}

In Example~\ref{exm:three-ex} the two infima agree at each order. We now show that for every $2<t<3$ they can differ even when the prescribed thresholds are those of an $\m$-primary ideal.

\begin{theorem}\label{deform:strict}
Let $n\geq3$ and $2<t<3$. There exists an $\m$-primary ideal $I\subset\mathcal O_{\C^n,0}$ such that the function $f$ defined by $f(r-n)=c_{r-n}(u_I)$ for $r>0$ has four affine pieces and
\[
 e_{*,t}(f)\leq e_t(u_I)<e_{*,t}^{\rm tor}(f).
\]
Both infima are attained. No minimizer of $e_{*,t}(f)$ is toric in any local holomorphic coordinates.
\end{theorem}

\subsubsection{A variation of the mixed mass}

Fix $\theta=t-2\in(0,1)$. Let $\alpha$ vary in a compact subinterval of $(0,\infty)$ which may depend on $\theta$. For $\varepsilon>0$ sufficiently small put
\[
\begin{aligned}
 &a_0=\tfrac53,\qquad a_1=\tfrac83,\qquad
 a_3=a_1+\tfrac32\alpha,\qquad a_2=\tfrac12(a_1+a_3),\\
 &\tau_0=0,\qquad \tau_1=1+\varepsilon^2,\qquad
 \tau_3=\tau_1+2\alpha,\qquad \tau_2=\tfrac12(\tau_1+\tau_3)-\varepsilon.
\end{aligned}
\]
Set $\chi_0(r)=\min_{0\leq i\leq3}(r+\tau_i)/a_i$ for $r\geq0$. For $1/2\leq s\leq2$ put $\rho=1/2+\varepsilon s/\alpha$. Define four weights $\xi^i$ by
\[
 \xi_3^i=1,\qquad \xi_1^i+\xi_2^i=2+\tau_i,\qquad
 \xi_2^0=\xi_2^1=1,\quad \xi_2^2=1+\rho\alpha,\quad \xi_2^3=1+\alpha .
\]
Put $H_i(x_1,x_2)=a_i-\xi_1^i x_1-\xi_2^i x_2$ for $0\leq i\leq3$.

In $\mathcal O=\mathcal O_{\C^3,0}$ let $\nu_i$ be the monomial valuation of weight $\xi^i$ in $z=(z_1,z_2,z_3)$ for $i=0,2,3$ and in $(z_1-z_2z_3,z_2,z_3)$ for $i=1$. For rational $\alpha,s,\varepsilon$ and a sufficiently divisible integer $N>0$ put
\[
 J=\{h\in\mathcal O:\nu_i(h)\geq Na_i,\ 0\leq i\leq3\},
 \qquad \varphi=N^{-1}u_J .
\]
Define $J_0$ by the same inequalities with all four valuations monomial in $z$, and put $\varphi_0=N^{-1}u_{J_0}$.

\begin{lemma}\label{deform:variation}
For $r>0$ we have $c_{r-3}(\varphi)=c_{r-3}(\varphi_0)=\chi_0(r)$. Moreover,
\begin{equation}\label{deform:mass}
 e_t(\varphi)-e_t(\varphi_0)
 =\frac94 M\varepsilon^2s^2\big((1-\rho)a_1^\theta+\rho a_3^\theta-a_2^\theta\big),
\end{equation}
where $M$ is positive and continuous in the real parameters $\alpha,s,\varepsilon$ for $\varepsilon>0$.
\end{lemma}
\begin{proof}
Fix $i$. On the product of annuli of outer radii $R^{\xi_1^i},R^{\xi_2^i},R$ and inner radii half as large in the coordinates of $\nu_i$, we have $\|z\|\asymp R$ and $\varphi\leq a_i\log R+O(1)$. For $0<c<c_{r-3}(\varphi)$ the integral of $\|z\|^{2(r-3)}e^{-2c\varphi}$ over this product tends to zero as $R\downarrow0$ and is bounded below by a positive constant times $R^{2(r+\tau_i-ca_i)}$. Hence $c_{r-3}(\varphi)\leq(r+\tau_i)/a_i$. For $\varphi_0$ we use the same radii in the original coordinates.

The four lines defining $\chi_0$ have decreasing slopes and meet successively at $q_1,q_2,q_3$. The ordinates
\[
 \tau_1,\qquad \tfrac43(1-\varepsilon/\alpha),\qquad \tfrac43(1+\varepsilon/\alpha)
\]
increase strictly. As $\varepsilon\to0$, $q_1=a_0\tau_1\to5/3$ and $q_2,q_3\to23/9$. Thus \mbox{$1<q_1<2<q_2<q_3<3$}. For $r=q_1$ take $\eta=(1,r-1,0)$, and for $r=q_2,q_3$ take $\eta=(1,1,r-2)$. Then
\begin{equation}\label{deform:corner}
 \langle\xi^i,\eta\rangle\geq a_i\chi_0(r)\qquad(0\leq i\leq3).
\end{equation}
At $q_1$ equality holds for $i=0,1$, while the differences for $i=2,3$ tend to $\alpha/12,\alpha/6$, respectively. At $q_2,q_3$ the left hand side is $r+\tau_i$. The difference is exactly $2\varepsilon$ for $i=3$ at $q_2$ and for $i=1$ at $q_3$.

For sufficiently divisible $N$ we have $z^{N\eta/\chi_0(r)}\in J_0$. For $J$ replace $z_1$ by $z_1-z_2z_3$ at $q_1,q_2$ only. Indeed, $\xi_1^i-\xi_2^i-1$ is negative for $i=0,2$ and equals $\varepsilon^2$ for $i=1,3$. Since $\eta_1=1$, the only losses in \eqref{deform:corner} are $\varepsilon^2$ for $i=3$ at $q_1,q_2$ and for $i=1$ at $q_3$. These losses are smaller than the differences above. Hence the products belong to $J$ and give $\nu_i(J)=Na_i$ for every $i$. For $J_0$, each bound $Na_i$ is attained by a monomial in the original coordinates.

For the reverse inequality at each corner, use the coordinates in which the product is a monomial. The two norms are equivalent. For $0<c<\chi_0(r)$ the angular and radial integrals converge since $c\eta_j/\chi_0(r)<1$ for each $j$ and $c\sum_j\eta_j/\chi_0(r)<r$. Concavity gives equality up to $q_3$. As $\m^{Na_3}\subset J\cap J_0$, both thresholds are at least $r/a_3$. By concavity all their secant slopes are at least $1/a_3$, giving equality with $\chi_0$ also for $r>q_3$.

For the following count, define $J,J_0$ as above for every integer $N\geq1$ and vary the $a_i$ independently near their original values. For fixed $\alpha,s,\varepsilon$ we claim that, uniformly in the $a_i$,
\begin{equation}\label{deform:length}
 6\left(\dim_\C\frac{\mathcal O}{J}-\dim_\C\frac{\mathcal O}{J_0}\right)
 =N^3M\big((1-\rho)a_1+\rho a_3-a_2\big)^3+O(N^2).
\end{equation}

Give $z_1,z_2,z_3$ bidegrees $(1,1),(1,0),(0,1)$. Since $z_1-z_2z_3$ is bihomogeneous and both ideals contain a power of $\m$, we may count by bidegree. Replacing $z_2z_3$ by $z_1$ changes the weight by $\xi_1^i-\xi_2^i-1$. For $\nu_1$ use $z_1-z_2z_3$ in place of $z_1$. Thus in each bidegree $\nu_0,\nu_2$ are determined by the highest exponent of $z_1$, $\nu_3$ by the lowest and $\nu_1$ by the lowest exponent of $z_1-z_2z_3$.

Let $z^{Nx}$ be the leading monomial in $z_1$ of a bihomogeneous form in $J$, where $x=(x_1,x_2,x_3)$ and $Nx\in\mathbb Z_{\geq0}^3$. If $j$ is the least exponent of $z_1$, the order of divisibility by $z_1-z_2z_3$ is at most $Nx_1-j$ since $z_1$ and $z_1-z_2z_3$ are relatively prime. Replacing the form by $z_1^j(z_1-z_2z_3)^{Nx_1-j}z_2^{Nx_2}z_3^{Nx_3}$ preserves $\nu_0,\nu_2,\nu_3$ and cannot decrease $\nu_1$. By triangularity, one such product for each leading monomial gives a basis in each bidegree. Every such leading monomial belongs to $J_0$, since the leading coefficient is the same in the expansions in powers of $z_1$ and of $z_1-z_2z_3$.

We have $z^{Nx}\in J_0$ if and only if $x_3\geq\max_i H_i$. Such a monomial is the leading monomial in $z_1$ of a bihomogeneous form in $J$ if and only if some integer $0\leq j\leq Nx_1$ satisfies
\[
 j\leq N(x_3-H_1)/\varepsilon^2,\qquad
 Nx_1-j\leq N(x_3-H_3)/\varepsilon^2.
\]
For real $j$ this is equivalent to $2x_3-H_1-H_3\geq\varepsilon^2 x_1$. Thus, up to rounding and boundary points, the difference of colengths counts the points of $N^{-1}\mathbb Z_{\geq0}^3$ in
\[
 x_3\geq\max_i H_i,\qquad 2x_3-H_1-H_3\leq\varepsilon^2 x_1.
\]
If the upper bounds for $j$ and $Nx_1-j$ add up to at least $Nx_1+1$, their integer parts add up to at least $Nx_1$, so such an integer $j$ exists. Thus rounding and including the boundary affect only the strip $0\leq 2x_3-H_1-H_3-\varepsilon^2x_1\leq\varepsilon^2/N$. The strip has width $\varepsilon^2/(2N)<1/N$ in $x_3$, so at most one point is affected for each $(x_1,x_2)$. Since $j=Nx_1$ suffices if $2x_1+x_2+x_3>a_1$, the error is $O(N^2)$.

In $\R^3$ the cone $x_3\geq\max(H_1,H_3)$, $2x_3-H_1-H_3\leq\varepsilon^2x_1$ has vertex $x_1=0$, $x_3=H_1=H_3$. Each section $x_1>0$ is a triangle since $(x_2,x_3)\mapsto(x_3-H_1,x_3-H_3)$ has absolute Jacobian $\alpha$. Now
\[
 H_2-(1-\rho)H_1-\rho H_3
 =\varepsilon(1+2s)x_1-\big((1-\rho)a_1+\rho a_3-a_2\big).
\]
At the vertex $x_3-H_2=(1-\rho)a_1+\rho a_3-a_2$, which equals $3\varepsilon s/2$ for the original $a_i$. Along each ray $x_3-H_2$ decreases by at least $\varepsilon(1+2s-\varepsilon)$ per unit increase in $x_1$. Thus $x_3\geq H_2$ cuts out a tetrahedron. For the original $a_i$ we obtain
\[
 (1+2s-\varepsilon)x_1\leq3s/2,\qquad
 \alpha|x_1+x_2-3/2|=|H_1-H_3|\leq\varepsilon^2x_1.
\]
Hence $x_1<2/3$, $x_2>0$ and $x_3\geq H_1>H_0>0$. These strict inequalities persist for nearby $a_i$ by continuity.

Translate the vertex of the cone to the origin and divide the coordinates by $(1-\rho)a_1+\rho a_3-a_2$. The resulting tetrahedron is independent of the $a_i$. Let $M$ be six times its volume. Since the vertices vary continuously for $\varepsilon>0$, so does $M$. Each original face meets $O(N^2)$ cubes of side $1/N$ uniformly, proving \eqref{deform:length}.

For the original $a_i$, the exponents of the products of $z_1,z_2,z_3,z_1-z_2z_3$ satisfying the valuation inequalities, together with $N\geq0$, form the lattice points of a rational polyhedral cone. These products generate the graded algebra over $\mathcal O$ by the basis argument. Indeed, at each level we may truncate modulo a power of $\m$ whose monomial generators are among these products. By Gordan's lemma the algebra is finitely generated. Taking a Veronese subalgebra generated in degree one gives, for sufficiently divisible $N$ and all $k\geq1$,
\[
 J^k=\{h\in\mathcal O:\nu_i(h)\geq kNa_i,\ 0\leq i\leq3\},
\]
and similarly for $J_0$. Passing to multiples of $N$ thus changes $\varphi,\varphi_0$ only by $O(1)$.

Fix a rational $\lambda>0$ and replace $N$ by a multiple such that $N\lambda$ is an integer. By \cite[Proposition~17.2.2 and Theorem~17.4.6]{HS06}, a general linear combination $h$ of the generators of $J+\m^{N\lambda}$ is superficial for the pair $(J+\m^{N\lambda},J)$ and $e(J+\m^{N\lambda},J^{[2]})$ is the Hilbert--Samuel multiplicity of the image of $J$ in $\mathcal O/(h)$. Put $\lambda_i=\min(a_i,\lambda)$. Since $\nu_i(J)=Na_i$ and $\nu_i(\m)=1$, each condition $\nu_i(h)>N\lambda_i$ defines a proper linear subspace of the coefficient space. Thus we may take $\nu_i(h)=N\lambda_i$ for all $i$. By additivity, $(J^k:h)$ is given by the inequalities for $J^k$ with $a_i$ replaced by $a_i-\lambda_i/k$.

Multiplication by $h$ on $\mathcal O/J^k$ has kernel and cokernel of the same dimension. Since $N\max(\varphi,\lambda g)=u_{J+\m^{N\lambda}}+O(1)$, the Hilbert--Samuel formula and Section~\ref{sec:comparison-algebra} give
\[
 \lim_{k\to\infty}\frac{2}{k^2N^3}\dim_\C\frac{(J^k:h)}{J^k}
 =\lim_{k\to\infty}\frac{2}{k^2N^3}\dim_\C\frac{\mathcal O}{J^k+(h)}
 =T_2^\varphi(\lambda).
\]
Subtract the analogous expression for $J_0$, choosing $h$ anew. Write the kernel dimensions as differences of colengths. Applying \eqref{deform:length} at level $kN$ to $a_i$ and $a_i-\lambda_i/k$ and expanding at $3\varepsilon s/2$ gives
\[
 \frac94M\varepsilon^2s^2\big((1-\rho)\lambda_1+\rho\lambda_3-\lambda_2\big)
 +O(k^{-1})+O(N^{-1}).
\]
By \eqref{deform:length} the last error is uniform for large $k$. As $k\to\infty$ the normalized difference tends to $T_2^\varphi(\lambda)-T_2^{\varphi_0}(\lambda)$. Since this limit is unchanged on passing to multiples of $N$, letting $N\to\infty$ gives the leading term. By continuity this holds for all $\lambda>0$. By \eqref{eq:mellin-integral}, integration over $(0,\infty)$ against $\theta(1-\theta)\lambda^{\theta-2}\,d\lambda$ replaces each $\lambda_i=\min(a_i,\lambda)$ by $a_i^\theta$ and gives~\eqref{deform:mass}.
\end{proof}

\subsubsection{A toric minimizer}

For $(b,p)\in[0,\tau_2]\times[0,\tau_3]$ put $\xi_2^2=1+b$, $\xi_2^3=1+p$, keeping $\xi_1^i+\xi_2^i=2+\tau_i$. With these weights in $H_i$, let $F(b,p)$ be the mass of order $t$ of the indicator of the polyhedron $x_3\geq H_i(x_1,x_2)$, $0\leq i\leq3$, in $\R_+^3$. Projecting the compact facets onto the $(x_1,x_2)$-plane gives by Section~\ref{sec:facet-formula}
\[
 F(b,p)=2\sum_{j=0}^3 a_j^\theta
 \vol_2\{(x_1,x_2)\in\R_+^2:H_j=\max(0,H_0,H_1,H_2,H_3)\}.
\]
Thus $F$ is independent of $s$. The regions lie in $[0,a_3]^2$ and the maximum is unique almost everywhere, so $F$ is continuous in $(\alpha,b,p)$ by dominated convergence. Rescaling the rectangle to the unit square gives continuity of $\min F$ in $\alpha$.

\begin{lemma}\label{deform:min}
For every sufficiently small $\varepsilon>0$ one can choose $\alpha$ in a fixed compact subinterval of $(0,\infty)$ and $1/2<s<2$ so that $F$ attains its minimum at $(\rho\alpha,\alpha)$.
\end{lemma}
\begin{proof}
We first show that $F$ is convex. The piecewise linear interpolant of $r^\theta$ at $0,a_0,\ldots,a_3$, extended constantly beyond $a_3$, is a nonnegative linear combination of the functions $\min(r,a_i)$, since its slopes decrease to zero. Thus it suffices to prove convexity of the sum obtained by replacing $a_j^\theta$ by $\min(a_j,a_i)$ for each fixed $i$.

This sum is six times the covolume of the closed convex hull of the polyhedron and $(0,0,a_i)$. The pyramids from the origin over the compact facets fill the complement in $\R_+^3$ up to boundaries. Each has volume $a_j/3$ times the projected area of its base $x_3=H_j$. For $i<3$ every segment from $(0,0,a_i)$ to the polyhedron first meets it on a facet with $a_j>a_i$, since the other inequalities hold throughout the segment. Thus the pyramids from this point over these facets cover the added region and have disjoint interiors. The factor $a_j/3$ becomes $(a_j-a_i)/3$. For $i=3$ the polyhedron is unchanged.

Let $\beta$ be the coefficient of $(0,0,a_i)$ in the convex combination. For $\beta<1$ the point in the polyhedron has first two coordinates $x_1/(1-\beta),x_2/(1-\beta)$. Thus the lower boundary of the hull at $(x_1,x_2)\in\R_+^2$ has height
\[
 \min_{0\leq\beta\leq1}\left\{\beta a_i+
 \max_{0\leq j\leq3}(H_j-\beta a_j)_+\right\},
\]
with the value at $\beta=1$ given by continuity. The expression in braces is jointly convex in $(\beta,b,p)$. Since $[0,1]$ is convex, the minimum is convex in $(b,p)$. Integrating over $\R_+^2$ proves the claim.

For fixed $\alpha$ and $\varepsilon$, let $G(p)$ be the mass obtained by omitting $x_3\geq H_2$. For each $x_1$ take $j=1$ if $\tau_1 x_1\leq1$ and $j=0$ otherwise. Then $H_j=\max(H_0,H_1)=H_1+(\tau_1 x_1-1)_+$ and
\[
 H_3-H_j=p(x_1-x_2)+\alpha(3/2-2x_1)-(\tau_1 x_1-1)_+ .
\]
For $\varepsilon=0$, $p=\alpha$, both segments of $H_3=H_j$ in $\R_+^2$ satisfy $x_1+x_2\leq3/2$, so $H_j\geq H_0\geq1/6$. They persist with $H_j>0$ for small $\varepsilon$ and $p$ near $\alpha$. Below the graph $H_3=H_j$, $H_3$ replaces $H_j$. Differentiating on the graph at fixed $x_1$ gives $p\,\partial_p x_2=x_1-x_2$. Since $x_2=0$ at the moving endpoint,
\[
 G'(p)=\frac2p\int_0^{(a_3-a_0)/(\tau_3-p)}
        (a_3^\theta-a_j^\theta)(x_1-x_2)\,dx_1 .
\]
Here $H_3=H_j$ determines $x_2$ for each $x_1$. Thus $G'(p)$ is continuous in $(\alpha,\varepsilon,p)$ near $\varepsilon=0$, $p=\alpha$. At these values $x_2=3/2-x_1-(x_1-1)_+/\alpha$ and integration gives
\[
 \alpha G'(\alpha)=a_1^\theta-a_0^\theta
 -\frac{4+5\alpha}{4(1+\alpha)^2}(a_3^\theta-a_0^\theta).
\]
Take $\alpha=16/15$ as the left endpoint. Then $a_1^2=a_0a_3$ and the fraction exceeds $1/2$. Hence $2a_1^\theta<a_0^\theta+a_3^\theta$ and $G'(\alpha)<0$. Since $\theta<1$, we have $\alpha G'(\alpha)\to a_1^\theta-a_0^\theta>0$ as $\alpha\to\infty$. Fix the right endpoint sufficiently large.

For $p$ sufficiently close to $\alpha$ and $b=\rho p$, put
\[
 D(x_1)=H_2-(1-\rho)H_j-\rho H_3
 =\varepsilon\big((1+2s)x_1-3s/2\big)-(1-\rho)(\tau_1 x_1-1)_+ .
\]
For $x_1>1/\tau_1$ the slope of $D$ tends uniformly to $-1/2$. Thus $D(x_1)>0$ implies $x_1\leq1/\tau_1+O(\varepsilon)$ and $D(x_1)=O(\varepsilon)$. For such $x_1$, both $x_2$ and $H_j$ on $H_3=H_j$ stay uniformly positive. Since $\partial_{x_2}(H_3-H_j)=-p$, the interval where $H_2>\max(H_j,H_3)$ extends $D(x_1)/(\rho p)$ above the graph and $D(x_1)/((1-\rho)p)$ below it. Both lengths are $O(\varepsilon)$, so throughout this interval $x_2>0$ and $H_j>0$. Integrating on the two sides gives
\begin{equation}\label{deform:comp}
 p\big(F(\rho p,p)-G(p)\big)=\frac{2}{\rho(1-\rho)}
\int_0^\infty D(x_1)_+
 \big(a_2^\theta-(1-\rho)a_j^\theta-\rho a_3^\theta\big)\,dx_1 .
\end{equation}
The part of \eqref{deform:comp} with $x_1>1/\tau_1$ is thus $O(\varepsilon^2)$. On the remaining interval, uniformly in $\alpha,s$,
\[
 \frac1\varepsilon\int_0^{1/\tau_1}D(x_1)_+\,dx_1
 =\frac{\big((1+2s)/\tau_1-3s/2\big)^2}{2(1+2s)}
 \longrightarrow\frac{(s+2)^2}{8(1+2s)} .
\]
Since $\rho\to1/2$ and $(s+2)^2/(1+2s)=3+(s-1)^2/(1+2s)$, we obtain, uniformly in $\alpha,s$,
\[
 \frac{p}{\varepsilon}\big(F(\rho p,p)-G(p)\big)
 \longrightarrow
 \frac{2a_2^\theta-a_1^\theta-a_3^\theta}{2}
 \left(3+\frac{(s-1)^2}{1+2s}\right)
 \qquad(\varepsilon\to0).
\]
By strict concavity, $2a_2^\theta-a_1^\theta-a_3^\theta$ has a positive lower bound. Thus for small $\varepsilon$ the right hand side of \eqref{deform:comp} is smaller at $s=1$ than at either endpoint. Its minimum over $[1/2,2]$ is continuous in $\alpha$ and uniformly $O(\varepsilon)$. Since $\alpha^2G'(\alpha)$ has limits of opposite signs at the two endpoints of the $\alpha$-interval as $\varepsilon\to0$, this minimum equals $\alpha^2G'(\alpha)$ for some $\alpha$.

Fix this $\alpha$ and an interior minimizer $s$. Since $\rho$ increases strictly with $s$, every nearby ratio $b/p$ occurs in \eqref{deform:comp}. For each fixed ratio the right hand side is independent of $p$. Thus near $(\rho\alpha,\alpha)$,
\[
 F(b,p)\geq F(\rho p,p)=G(p)+\frac{\alpha^2G'(\alpha)}p .
\]
By convexity, $p\mapsto F(\rho p,p)$ attains its minimum at $p=\alpha$, where its derivative vanishes. Thus $F$ has a local minimum at $(\rho\alpha,\alpha)$. Since $F$ is convex, this minimum is global.
\end{proof}

\begin{proof}[Proof of Theorem~\ref{deform:strict}]
Fix a sufficiently small rational $\varepsilon>0$. Since $\rho\to1/2$ uniformly and $a_2=(a_1+a_3)/2$, strict concavity of $r^\theta$ gives, for $(\alpha,s)$ as in Lemma~\ref{deform:min},
\[
 F(\rho\alpha,\alpha)+\frac94 M\varepsilon^2s^2
 \big((1-\rho)a_1^\theta+\rho a_3^\theta-a_2^\theta\big)<\min F .
\]
By continuity of $M$, $F$ and $\min F$, we may now fix a nearby rational pair $(\alpha,s)$ satisfying this inequality. For sufficiently divisible $N$, the polyhedron defining $F(\rho\alpha,\alpha)$, dilated by $N$, has integral vertices and is the Newton polyhedron of $J_0$. Thus $e_t(\varphi_0)=F(\rho\alpha,\alpha)$ and \eqref{deform:mass} gives $e_t(\varphi)<\min F$.

In $\mathcal O_{\C^n,0}$ with maximal ideal $\m$ put $I=J\mathcal O_{\C^n,0}+\m^{Na_3}$. Since $\m^{Na_3}\subseteq I\subseteq\m^{Na_0}$, $u_I$ has two-sided logarithmic bounds. For $n>3$ the restriction of $I$ to a general three-plane is $J$ in the coordinates $z_1,z_2,z_3$, since $(z_1,z_2,z_3)^{Na_3}\subseteq J$. By Lemma~\ref{deform:variation} and, for $n>3$, Lemma~\ref{em:section},
\[
 e_t(u_I)=N^te_t(\varphi),\qquad Nf(r-n)=\chi_0(r)\quad(0<r\leq3).
\]
Since $q_3<3$ and $Nf(r-n)\geq r/a_3$, concavity gives the same equality for $r>3$ as in Lemma~\ref{deform:variation}. Thus $f$ has four affine pieces.

Apply Proposition~\ref{exm:toricfinite} to $\chi=\chi_0/N$ with the four lines $(r+\tau_i)/(Na_i)$. For any admissible family write $w^i=\xi^i/(Na_i)$ in \eqref{exm:polytest}. Then $\xi^i\in\R_+^n$, $\min_j\xi_j^i=1$, $\sum_j\xi_j^i=n+\tau_i$ and the polyhedron is given by $\langle\xi^i,\cdot\rangle\geq Na_i$. At each corner $r$ of $\chi$ put $\eta=\xi(r)$ in \eqref{exm:cert}. Thus $\eta\in[0,1]^n$, $\sum_j\eta_j=r$ and
\[
 \sum_{j=1}^n(\xi_j^i-1)(1-\eta_j)\leq r+\tau_i-a_i\chi_0(r),
 \qquad 0\leq i\leq3.
\]
At $q_1<2$ the right hand side vanishes for $i=1$. Hence $\eta_j=1$ whenever $\xi_j^1>1$. There is exactly one such index. We may assume $\xi_1^1=1+\tau_1$.

\begin{samepage}
At $q_3$ the right hand side vanishes for $i=2,3$ and equals $2\varepsilon$ for $i=1$. For small $\varepsilon$ we have
\[
 \eta_1\geq1-2\varepsilon/\tau_1>q_3-2
\]
since $q_3\to23/9$. Hence $\sum_{j=2}^n\eta_j<2$. Each $j\geq2$ with $\xi_j^2>1$ or $\xi_j^3>1$ satisfies $\eta_j=1$, so there is at most one such $j$. After permuting the last $n-1$ coordinates we obtain the weights defining $F(b,p)$ with $n-3$ ones appended, where $b=\xi_2^2-1\in[0,\tau_2]$ and $p=\xi_2^3-1\in[0,\tau_3]$.
\par\end{samepage}

\lineskiplimit=-1pt
Since $\xi^0=\one$ and $\xi_j^i\geq1$, the indicator has two-sided logarithmic bounds. For $n>3$ choose a general three-plane as in Lemma~\ref{em:section} so close to the $(z_1,z_2,z_3)$-plane that $|z_j|\leq\max(|z_1|,|z_2|,|z_3|)$ for $j>3$. As in the proof of Lemma~\ref{em:coordinate}, for each $x$ in the polyhedron transfer $x_4,\ldots,x_n$ to an $x_j$ with $j\leq3$ for which $|z_j|$ is maximal. Since $\xi_j^i=1$ for $j>3$, this preserves the inequalities and cannot decrease $\sum_{j=1}^n x_j\log|z_j|$. Conversely, we may append zeros to the exponents in dimension three. Thus the restricted indicator agrees almost everywhere, hence everywhere, with that of the three-dimensional polyhedron dilated by $N$. Its mass of order $t$ is $N^tF(b,p)$ by Lemma~\ref{em:section} and homogeneity. For $n=3$ this follows by homogeneity alone. Hence
\[
 e_{*,t}(f)\leq e_t(u_I)<N^t\min F\leq e_{*,t}^{\rm tor}(f).
\]
The last slope of $f$ is $1/(Na_3)>0$. Thus both infima are attained by Theorem~\ref{exm:allreal}. A local biholomorphic change of coordinates preserves the weighted thresholds and, by Theorem~\ref{thm:intro-measures}, the mixed masses. Hence no minimizer in the general class can be made toric by such a change.
\end{proof}

In dimension three it follows from Theorems~\ref{thm:inverse-threshold}{\rm(ii)} and~\ref{deform:strict} that the orders for which $e_{*,t}(f)=e_{*,t}^{\rm tor}(f)$ for every realizable $f$ are precisely those in $[0,2]\cup\{3\}$.
\par\endgroup

\section[Masses at the Lelong number and two-point representing measures]{Masses at the Lelong number\\and two-point representing measures}\label{sec:extremal-least-atoms}

We use the notation of Section~\ref{sec:minkowski} for mixed products. The masses of $u|_H$ are computed with respect to the induced Euclidean norm on $H$. The Grassmannian of complex $\ell$-planes through $0$ is equipped with the unitary invariant probability measure. Let $u$ be a psh germ with $e_1(u)>0$. By \eqref{eq:local-least-atoms}, for $a>e_1(u)$ and $0\leq j<n$, we have $\gamma_j(u)=\sigma_j^u(\{e_1(u)\})=\gamma_j(\max(u,ag))$.

\begingroup
\hyphenpenalty=10000\exhyphenpenalty=10000

\subsection{Restriction to a general linear subspace}

\begin{lemma}\label{p1:generic}
For $1\leq \ell\leq n$, almost every complex $\ell$-plane $H$ through $0$ satisfies
\[
 e_1(u|_H)=e_1(u),\qquad \gamma_j(u|_H)=\gamma_j(u)\quad(0\leq j<\ell).
\]
\end{lemma}

\begin{proof}
The assertion is clear for $\ell=n$. For $\ell<n$, take a sequence $a\downarrow e_1(u)$. By \eqref{p1:linear}, for almost every $H$ we have
\[
 e_j(\max(u|_H,ag))=e_j(\max(u,ag)),\qquad 1\leq j\leq\ell,
\]
simultaneously for all $a$ in this sequence. For $j=1$ the right-hand side is $e_1(u)<a$. Hence $u|_H\not\equiv-\infty$ and $e_1(u|_H)=e_1(u)$. Applying \eqref{eq:local-cutoff-recurrence} and \eqref{p1:def} in dimensions $\ell$ and $n$ gives the remaining equalities.
\end{proof}

\setlength{\abovedisplayskip}{11pt plus 2pt minus 2pt}
\setlength{\belowdisplayskip}{\abovedisplayskip}
\setlength{\belowdisplayshortskip}{4pt plus 2pt minus 1pt}
\subsection{Comparison and polarization}\label{sec:least-polarization}

\begin{lemma}\label{leastmono}
Let $u,v$ be plurisubharmonic germs with $u\leq v+O(1)$ and $e_1(u)=e_1(v)>0$. Then $\gamma_j(u)\leq \gamma_j(v)$ for $1\leq j<n$.
\end{lemma}

We prove this lemma after Proposition~\ref{prop:mixed-comparison-index} in Section~\ref{sec:simultaneous-sections}.

Let $m=n-1\geq2$ and let $u_1,\ldots,u_p$ be psh germs with $d_i=e_1(u_i)>0$. For $t_i>0$ put
\[
 u(t)=\sum_i t_i u_i,\qquad d(t)=e_1(u(t))=\sum_i t_i d_i.
\]
After adding constants we may assume $u_i\leq d_i g$. For $b_i>d_i$, replacing $u_i$ by $\max(u_i,b_i g)$ leaves $\gamma_j(u(t))$ unchanged. Indeed, take $0<h<\min_i\{t_i(b_i-d_i)\}$. Wherever $u_i<b_i g$ for some $i$, both sums are bounded above by $(d(t)+h)g$. Thus their cutoffs at this level coincide.

We may therefore assume that all the germs have logarithmic lower bounds. For $w_1,\ldots,w_m$ chosen from $u_1,\ldots,u_p,g$, put
\[
 L(u,w_1,\ldots,w_m)=\lim_{a\downarrow e_1(u)}
 \frac{\MAzero\big(ag-\max(u,ag),w_1,\ldots,w_m\big)}{a-e_1(u)}.
\]
The limit exists by concavity of the cutoff mass in $a$. It is symmetric and multilinear in the last $m$ arguments. We show that $L(u(t),w_1,\ldots,w_m)$ is independent of $t_i>0$. For $s_i,t_i>0$ let $c=\min_i s_i/t_i$. Since $s_i-ct_i\geq0$, we have off the origin
\[
 u(s)-c u(t)=\sum_i(s_i-ct_i)u_i\leq\big(d(s)-c d(t)\big)g.
\]
Taking the maximum with $(d(s)+h)g$ gives
\[
 \max(u(s),(d(s)+h)g)
 \leq c\max(u(t),(d(t)+h/c)g)+\big(d(s)-c d(t)\big)g.
\]
By comparison, dividing by $h$ and letting $h\downarrow0$, we obtain
\[
 L(u(s),w_1,\ldots,w_m)\leq L(u(t),w_1,\ldots,w_m).
\]
Interchanging $s,t$ gives equality. The maximum identity gives
\[
 \gamma_j(u)=L(u,u^{[j]},g^{[m-j]}),\qquad 1\leq j\leq m.
\]
Expanding in the $j$ copies of $u(t)$, we see that $\gamma_j(u(t))$ is a homogeneous polynomial of degree $j$ for $t_i>0$. Its coefficients are nonnegative by comparison in the definition of $L$ and independent of the cutoffs since the polynomial is unchanged.

It remains to consider the boundary of the positive orthant. Let $d=e_1(u)>0$ and $e=e_1(v)>0$, with $u\leq d\cdot g$ and $v\leq eg$. For $h,t>0$ put $\varphi=\max(u,(d+h)g)$. Then
\[
 w=\max(u+tv,(d+te+h)g)=\max(\varphi+tv,(d+te+h)g).
\]
Subtracting the two maximum identities, we may replace $u$ by $\varphi$ in the other arguments of a mixed mass containing $(d+te+h)g-w$. The same holds for a mixed mass containing $(d+h)g-\varphi$. Since $\varphi+tv\leq w\leq\varphi+teg$, we get
\begin{align*}
 0&\leq\MAzero\big(w-\varphi-teg,u^{[j]},g^{[m-j]}\big)\\
  &=\MAzero\big(w-\varphi-teg,\varphi^{[j]},g^{[m-j]}\big)\\
  &\leq t\MAzero\big(v-eg,\varphi^{[j]},g^{[m-j]}\big)
    \leq te\big((d+h)^j-d^j\big).
\end{align*}
\newpage
The last inequality follows by comparing $\varphi$ with $(d+h)g$ and $d\cdot g$ in the two terms separately. Dividing by $h$ and letting $h\downarrow0$, we obtain
\[
 0\leq L(u,u^{[j]},g^{[m-j]})-L(u+tv,u^{[j]},g^{[m-j]})
 \leq jted^{j-1}.
\]
The difference is independent of $t>0$ and hence vanishes. Expanding in the last $m$ arguments of $L$, we see that the constant term of $\gamma_j(u+tv)$ in $t$ is $\gamma_j(u)$. At any nonzero boundary point, take $u$ to be the sum with the prescribed positive coefficients and $v$ the sum of the remaining germs. The polynomial therefore takes the required value there. At the origin it vanishes by homogeneity for $j\geq1$.

Hence $\gamma_m$ has a symmetric polarization $\mathcal B$. Comparing coefficients for a sum and its summands gives additivity and positive homogeneity in each entry. Since adding $g$ shifts the cutoff level by one,
\[
 L(u+g,w_1,\ldots,w_m)=L(u,w_1,\ldots,w_m).
\]
Comparing coefficients of $t^j$ in the two expansions of $\gamma_m(g+tu)$, we obtain
\[
 \mathcal B(u^{[j]},g^{[m-j]})=\gamma_j(u),\qquad
 \mathcal B(g^{[m]})=1.
\]
\begin{proposition}\label{prop:mixed-comparison-index}
Let $m=n-1\geq2$. Assume that all arguments of $\mathcal B$ are psh germs at $0$ with positive Lelong number. For any such germs $w_1,\ldots,w_{m-1}$,
\begin{equation}\label{mixedmon}
 \mathcal B(u,w_1,\ldots,w_{m-1})\leq\mathcal B(v,w_1,\ldots,w_{m-1})\quad
       \text{if }u\leq v+O(1),\quad e_1(u)=e_1(v)>0.
\end{equation}
For any $m-2$ fixed factors, the resulting bilinear form on a finite family of germs has at most one positive eigenvalue.
\end{proposition}

We prove Proposition~\ref{prop:mixed-comparison-index} in Section~\ref{sec:simultaneous-sections}.

\subsection{An index inequality on projective space}
Let $(X,\omega)$ be a connected compact K\"ahler manifold of dimension $k\geq2$. For $1\leq i\leq p$, let $(a_{i,N})_{N\geq1}$ be a convergent sequence of nonnegative real numbers. Let $\Lambda_N\to\infty$ and assume that there are smooth functions $\varphi_{i,N}$ on $X$ such that
\[
 -\Lambda_N\leq\varphi_{i,N}\leq0,\qquad
 T_{i,N}=a_{i,N}\omega+dd^c\varphi_{i,N}\geq0 .
\]
Put $a_{0,N}=1$, $T_{0,N}=\omega$, $\varphi_{0,N}=0$, and $U_N=\max_{0\leq i\leq p}(-\varphi_{i,N}/\Lambda_N)$. Let $\mathbf e_0,\ldots,\mathbf e_p$ be the coordinate vectors in $\R^{p+1}$.

\begin{theorem}\label{index}
Assume that for each $0\leq i_1,\ldots,i_k\leq p$ there exists $c\geq0$ such that
\begin{equation}\label{endpoints}
 (U_N)_*\big(T_{i_1,N}\wedge\cdots\wedge T_{i_k,N}\big)
 \ \longrightarrow\
 B(\mathbf e_{i_1},\ldots,\mathbf e_{i_k})\delta_0+c\delta_1
\end{equation}
weakly. Extend $B$ by multilinearity and assume $B(\mathbf e_0^{[k]})>0$. For $\mathbf b_3,\ldots,\mathbf b_k\geq0$ the form
\[
 (\mathbf h,\mathbf h')\longmapsto B(\mathbf h,\mathbf h',\mathbf b_3,\ldots,\mathbf b_k)
\]
has at most one positive eigenvalue.
\end{theorem}

\begin{proof}
By continuity of the eigenvalues, we may assume that all coordinates of $\mathbf b_3,\ldots,\mathbf b_k$ are positive. Omitting the index $N$, we write $T(\mathbf b)=\sum_{i=0}^p b_iT_i$ and put
\[
 S=T(\one),\qquad H=T(\mathbf h),\qquad
 W=T(\mathbf b_3)\wedge\cdots\wedge T(\mathbf b_k),\qquad
 \psi=\sum_{i=0}^p\varphi_i.
\]
\newpage
For $k=2$ we take $W=1$. Throughout the proof, $C$ denotes a positive constant independent of $N$ and $0<\delta<1/4$. We have
\[
 S=\left(\sum_{i=0}^p a_i\right)\omega+dd^c\psi\geq\omega,\qquad
 0\leq S-dd^c\psi\leq C\omega.
\]
Each factor of $W$ lies between fixed positive multiples of $S$, so $W$ lies between fixed positive multiples of $S^{k-2}$ in the order of strongly positive forms. The integrals of $S^j\wedge\omega^{k-j}$ are uniformly bounded by Stokes' formula. We apply \eqref{endpoints} term by term to the positive products of the $T_i$.

We omit the fixed arguments $\mathbf b_3,\ldots,\mathbf b_k$ of $B$. Since $B(\one,\one,\mathbf b_3,\ldots,\mathbf b_k)\geq B(\mathbf e_0^{[k]})\prod_{i=3}^k(\mathbf b_i)_0>0$, it suffices to prove
\begin{equation}\label{primitive}
 B(\mathbf h,\one)=0\quad\Longrightarrow\quad B(\mathbf h,\mathbf h)\leq0 .
\end{equation}
Fix $\mathbf h$ with $B(\mathbf h,\one)=0$. We have $-CS\leq H\leq CS$.

\medskip
\linespread{0.97}\selectfont
\setlength{\abovedisplayskip}{5pt plus 2pt minus 2pt}
\setlength{\belowdisplayskip}{\abovedisplayskip}
\noindent\emph{The elliptic equation.} Choose a smooth nondecreasing function $f:\R\to[0,1]$ with $f(s)=0$ for $s\leq-2\delta\Lambda$ and $f(s)=1$ for $s\geq-\delta\Lambda$. Since $U\leq-\psi/\Lambda\leq pU$, we have $\mathbf1_{\{U\leq\delta/p\}}\leq f(\psi)\leq\mathbf1_{\{U\leq2\delta\}}$. For fixed $\delta$, the denominator below tends to $B(\one,\one)>0$ by \eqref{endpoints}. Thus for all sufficiently large $N$ we can put
\[
 \lambda=\frac{\displaystyle\int_X f(\psi)H\wedge S\wedge W}{\displaystyle\int_X f(\psi)S^2\wedge W}\longrightarrow
       \frac{B(\mathbf h,\one)}{B(\one,\one)}=0 .
\]
We have $|\lambda|\leq C$ since $-CS\leq H\leq CS$. Solve
\begin{equation}\label{poisson}
 dd^cv\wedge S\wedge W=f(\psi)(H-\lambda S)\wedge S\wedge W,\qquad \int_X v\,\omega^k=0.
\end{equation}
For each such $N$ the operator on the left, divided by $\omega^k$, is elliptic and self-adjoint on $L^2(\omega^k)$ since $S\wedge W$ is strictly positive and closed. Integration by parts and connectedness show that its kernel consists of the constants. Since the integral of the right-hand side is zero, the Fredholm alternative and elliptic regularity give a smooth real solution $v$.

We first show that
\begin{equation}\label{en:estimate}
 E=\int_X dv\wedge d^cv\wedge S\wedge W\leq C(1+\delta\Lambda).
\end{equation}
We use the identity
\[
 S^k=(S-dd^c\psi)^k+dd^c\psi\wedge\Omega,\qquad
 \Omega=\sum_{j=0}^{k-1}S^j\wedge(S-dd^c\psi)^{k-1-j}.
\]
Since $S-dd^c\psi=(\sum_i a_i)\omega$, the form $\Omega$ is closed, $0\leq\Omega\leq CS\wedge W$ and $\int_X\omega\wedge\Omega\leq C$. Multiplying \eqref{poisson} by $-v$ and integrating over $X$, we obtain $E\leq C\int_X f(\psi)|v|S^k$. By the Poincar\'e inequality and $S\wedge W\geq C^{-1}\omega^{k-1}$, we have $\int_X|v|\,\omega^k\leq C\sqrt E$. Hence
\[
 \int_X f(\psi)|v|S^k\leq C\sqrt E+\int_X f(\psi)|v|\,dd^c\psi\wedge\Omega .
\]
Integrating by parts and approximating $|v|$ by $(v^2+\varepsilon^2)^{1/2}$, we obtain
\[
 \int_X f(\psi)|v|\,dd^c\psi\wedge\Omega
 \leq-\int_X f(\psi)\,d|v|\wedge d^c\psi\wedge\Omega,
\]
since $f'\geq0$. A second integration by parts gives
\[
 \int_X f(\psi)^2\,d\psi\wedge d^c\psi\wedge\Omega
 =-\int_X\left(\int_{-\infty}^{\psi}f(s)^2\,ds\right)dd^c\psi\wedge\Omega
 \leq C\delta\Lambda,
\]
since the inner integral lies in $[0,2\delta\Lambda]$ and $dd^c\psi\geq-C\omega$. By Cauchy--Schwarz and $\Omega\leq CS\wedge W$, the absolute value of the term containing $d|v|$ is at most $C\sqrt{\delta\Lambda E}$. Thus $E\leq C(1+\sqrt{\delta\Lambda})\sqrt E$, which proves \eqref{en:estimate}.

\medskip
Put
\[
 \chi=1-\frac1{\Lambda}\log\left(\frac{1}{p+1}
                          \sum_{i=0}^p\exp(-\varphi_i)\right).
\]
We have
\begin{equation}\label{second:weight}
 0\leq\chi-(1-U)\leq\frac{\log(p+1)}{\Lambda},\qquad
  dd^c\chi\leq \frac{C}{\Lambda}S,\qquad
 \int_X d\chi\wedge d^c\chi\wedge S^{k-1}\leq\frac{C}{\Lambda}.
\end{equation}
The first inequality follows from the definition of $U$. The first derivatives of $-\log\sum_i\exp(-y_i)$ are nonnegative with sum one, and its Hessian is negative semidefinite. This gives the second inequality since $dd^c\varphi_i\leq T_i\leq S$. As $-\Lambda\leq\varphi_i\leq0$, we have $0\leq\chi\leq1$. By Stokes' formula,
\[
 \int_X d\chi\wedge d^c\chi\wedge S^{k-1}
 =\int_X(1-\chi)dd^c\chi\wedge S^{k-1}
 \leq\frac C{\Lambda}\int_X S^k\leq\frac C{\Lambda}.
\]

\medskip
For every real $(1,1)$-form $\Theta$, we have pointwise
\begin{equation}\label{pointwise}
 \Theta^2\wedge W\leq\frac{(\Theta\wedge S\wedge W)^2}{S^2\wedge W}.
\end{equation}
In local coordinates we identify real $(1,1)$-forms with Hermitian matrices and forms of top degree with their densities. The determinant does not vanish on matrices $A$ with $\operatorname{Im}A=(A-A^*)/(2i)>0$. We claim that this property is preserved under successive directional differentiation along $T(\mathbf b_3),\ldots,T(\mathbf b_k)$.

Indeed, suppose the homogeneous polynomial $P$ obtained so far has this property and let $R>0$ be the next direction. Then $P(R)>0$ by positivity of the mixed product of positive definite forms. Thus $P(A+tR)$ has degree $\deg P$ in $t$. All its zeros satisfy $\operatorname{Im}t<0$, since $\operatorname{Im}(A+tR)>0$ for $\operatorname{Im}t\geq0$. By the \mbox{Gauss--Lucas} theorem its derivative at $t=0$ is nonzero. This proves the claim.

At $A=\Theta+\zeta S$ the resulting polynomial is a positive multiple of
\[
 (\Theta+\zeta S)^2\wedge W
 =\Theta^2\wedge W+2\zeta\Theta\wedge S\wedge W+\zeta^2 S^2\wedge W .
\]
For $k=2$ no differentiation is needed. Since $S>0$, the polynomial has no zero in the upper half-plane. Its coefficients are real, so its discriminant is nonnegative. This gives \eqref{pointwise}.

Put $\Theta=H-dd^cv$. By \eqref{poisson}, we have
\[
 \frac{\Theta\wedge S\wedge W}{S^2\wedge W}=(1-f(\psi))\frac{H\wedge S\wedge W}{S^2\wedge W}+f(\psi)\lambda.
\]
The left-hand side is bounded and equals $\lambda$ on $\{U\leq\delta/p\}$. By \eqref{pointwise}, we obtain
\[
 \int_X\chi \Theta^2\wedge W\leq C\lambda^2+C\int_{\{U\geq\delta/p\}}\chi S^2\wedge W.
\]
By \eqref{endpoints} and \eqref{second:weight}, we have
\begin{equation}\label{lim:J}
 \limsup_{N\to\infty}\int_X\chi \Theta^2\wedge W\leq0
 \qquad\text{for each fixed }\delta.
\end{equation}

Integration by parts, $-CS\leq H\leq CS$ and \eqref{second:weight} give
\[
 \left|\int_X\chi H\wedge dd^cv\wedge W\right|
 =\left|\int_X d\chi\wedge d^cv\wedge H\wedge W\right|
 \leq C\sqrt{E/\Lambda}.
\]
The last inequality follows by applying the Cauchy--Schwarz inequality separately to the sums defining $H$ with positive and negative coefficients. Also
\begin{equation}\label{ibp:sign}
 \int_X\chi(dd^cv)^2\wedge W
  =-\int_X dd^c\chi\wedge dv\wedge d^cv\wedge W\geq-CE/\Lambda .
\end{equation}
This follows by integration by parts and the identity $v\,dd^cv=dd^c(v^2/2)-dv\wedge d^cv$. Expanding $\Theta^2$ gives
\[
 \int_X\chi H^2\wedge W\leq
 \int_X\chi \Theta^2\wedge W+C\sqrt{E/\Lambda}+CE/\Lambda.
\]
Letting $N\to\infty$ and using \eqref{endpoints}, \eqref{en:estimate}, \eqref{second:weight} and \eqref{lim:J}, we get $B(\mathbf h,\mathbf h)\leq C(\sqrt\delta+\delta)$. Letting $\delta\downarrow0$ gives \eqref{primitive}.
\end{proof}

\newpage

\subsection{Simultaneous restrictions to linear subspaces}\label{sec:simultaneous-sections}
\begin{proof}[Proof of Proposition~\ref{prop:mixed-comparison-index}]
\linespread{0.97}\selectfont
\setlength{\abovedisplayskip}{5pt plus 2pt minus 2pt}
\setlength{\belowdisplayskip}{\abovedisplayskip}
\setlength{\belowdisplayshortskip}{4pt plus 2pt minus 1pt}
Let $u_1,\ldots,u_p$ be psh germs with $d_i=e_1(u_i)>0$. After a dilation and addition of suitable constants, we may assume that $u_i\leq d_i g-2$ on the unit ball. Let $0<h<1$, $b_i=d_i+h$, and put $v_i=\max(u_i,b_i g)$ on the ball and $v_i=b_i g$ outside. The two definitions agree near the unit sphere. For rational $t_i>0$ with $\sum_i t_i=1$, use $u(t),d(t)$ as in Section~\ref{sec:least-polarization} and put
\[
 v(t)=\sum_i t_i v_i,\qquad b(t)=d(t)+h.
\]
For rational $0<\eta<\min_i t_i$ put $c=d(t)+\eta h$ and $F_c=\max(v(t),cg)-\max(b(t)g,cg)$ on $\C^n\setminus\{0\}$. As $b(t)>c$, $F_c$ vanishes near and outside the unit sphere and equals $\max(u(t),cg)-cg$ near zero by Section~\ref{sec:least-polarization}.

For $0\leq j\leq m$, put $S=(dd^cv(t))^j\wedge(dd^cg)^{m-j}$. On a general affine fiber $H_\tau=\{f(z)=\tau\}$ of a unit linear form, $|\tau|=e^{-R}$, denote the mixed product on the fiber by $S|_{H_\tau}$. For fixed $h$ and a finite family of triples $(t,\eta,j)$ we can choose the same sequence of fibers with $R\to\infty$ such that
\begin{equation}\label{fib}
 \frac1R\int_{H_\tau} F_c\, S|_{H_\tau}\longrightarrow
              C_j^{v(t)}(c),\qquad
 \frac1R\int_{H_\tau}(-g)_+\,S|_{H_\tau}\longrightarrow e_j(v(t)).
\end{equation}
By Lelong monotonicity, the trace mass of $S$ on a ball of radius $r$ is $O(r^2)$. Thus $F_c S$ and $(-g)_+S$ are well-defined currents with compact support. By the isolated-pole product formula \cite{De93}, the signed measures $dd^c(F_c S)$ and $dd^c((-g)_+S)$ have masses $-C_j^{v(t)}(c)$ and $-e_j(v(t))$ at zero, respectively. For the first mass we also use the maximum identity and \eqref{eq:local-cutoff-recurrence}.

For each $z\ne0$, almost every unit linear form $f$ satisfies $f(z)\ne0$. By Fubini's theorem, the total variations of these finitely many measures give no mass to $\ker f\setminus\{0\}$ for almost every $f$. Fix such an $f$. Pushforward then preserves the masses at zero.

Both $F_c$ and $(-g)_+=\max(g,0)-g$ are differences of locally bounded psh functions off zero. Over a compact annulus in the punctured $\tau$-plane the fibers stay away from $0$. On the support of a smooth cutoff equal to one near the supports of the weights, the decreasing smooth psh approximants are uniformly bounded over the annulus. The Chern--Levine--Nirenberg inequalities give uniform mass bounds on these parallel fibers. By Fubini's theorem for the approximants, Bedford--Taylor continuity applied to each term and dominated convergence, each weighted current pushes forward to the corresponding fiber integral almost everywhere.

By compact support and $dd^c\log|\cdot|=\delta_0$, we have in the sense of distributions on $\mathbb C$
\[
 f_*(F_c S)=(dd^c\log|\cdot|)*f_*(F_c S)=\log|\cdot|*f_*\big(dd^c(F_c S)\big),
\]
and likewise for $(-g)_+$. On $|\tau|=e^{-R}$ the atoms at zero contribute $R C_j^{v(t)}(c)$ and $R e_j(v(t))$, respectively. For large $R$ the mean of $|\log|\tau-\lambda||$ equals $\min(R,-\log|\lambda|)$ near $\lambda=0$ and is bounded on the rest of the support. By dominated convergence the remaining potential divided by $R$ tends to zero in $L^1$ for normalized arc length. By Fubini in polar coordinates the identities hold almost everywhere on almost every circle. The sum of the absolute errors in \eqref{fib} has mean tending to zero. Choose an angle where the identities hold and the sum is at most twice its mean.

On the fiber, take unitary coordinates $z=\tau(1,\zeta)$ so that $g=-R+\tfrac12\log(1+\|\zeta\|^2)$. Let $\omega$ be the Fubini--Study form on $\mathbb P^m$ with $\int_{\mathbb P^m}\omega^m=1$. Put
\[
 \psi_i=(v_i-b_i g)|_{H_\tau}-hR,\qquad
 X_i=-\psi_i/(hR),\qquad S_i=b_i\omega+ dd^c\psi_i .
\]
The functions $\psi_i$ extend by the constant $-hR$ near infinity in $\mathbb P^m$. We have $0\leq X_i\leq1$ and $S_i\geq0$. The mixed product on the fiber is $(\sum_i t_i S_i)^j\wedge\omega^{m-j}$ and its total mass is $b(t)^j$. On the entire fiber,
\[
 \frac{F_c}{hR}=
       \left(1-\sum_i t_i X_i-(1-\eta)(-g)_+/R\right)_+.
\]
Since $0\leq(-g)_+/R\leq1$ on the fiber and $x\mapsto x_+$ is $1$-Lipschitz, replacing $(-g)_+/R$ by $1$ changes the integral by at most
\[
 \int_{\mathbb P^m}\left(1-\frac{(-g)_+}{R}\right)
 \left(\sum_i t_i S_i\right)^j\wedge\omega^{m-j}
 =b(t)^j-\frac1R\int_{H_\tau}(-g)_+\,S|_{H_\tau}.
\]

Enumerate the admissible rational triples $(t,\eta,j)$. For $N\geq2$ take $h=1/N$ and choose a common fiber with $R\geq N^2$ such that both errors in \eqref{fib} are at most $N^{-2}$ for the first $N$ triples. We have $e_j(v(t))\geq d(t)^j$ since $v(t)\leq d(t)g$ near zero, and $C_j^{v(t)}(c)=C_j^{u(t)}(c)$ by \eqref{eq:local-cutoff-recurrence}. Thus, after division by $h$ and the above replacement, the error in approximating $C_j^{u(t)}(c)/h$ is at most
\[
 N^{-1}+N^{-2}+b(t)^j-d(t)^j=O(N^{-1}),
\]
uniformly since $d(t)\leq\max_i d_i$. For each fixed triple, $C_j^{u(t)}(c)/h\to\eta\,\gamma_j(u(t))$ by \eqref{p1:def}. Hence
\begin{equation}\label{hinge}
 \int_{\mathbb P^m}\left(\eta-\sum_i t_i X_i\right)_+
               \left(\sum_i t_i S_i\right)^j\wedge\omega^{m-j}
                  \longrightarrow \eta\,\gamma_j(u(t)),
\end{equation}
where $\gamma_0=1$.

On the chosen fiber we have $g\geq-R$ and $hR\geq2$. Since $u_i\leq d_i g-2$ on the ball and $v_i=b_i g$ outside, we get $-hR\leq\psi_i\leq-2$. In the affine chart we replace $\psi_i$ by
\[
 (\psi_i+b_i g)*\kappa_\delta-b_i g,
\]
where $\kappa_\delta$ is the dilation to radius $\delta$ of a fixed smooth radial probability density supported in the unit ball. These functions are $b_i\omega$-psh and decrease to $\psi_i$ as $\delta\downarrow0$. They are bounded above by $-2+b_i(g*\kappa_\delta-g)<0$ for small $\delta$ since $\nabla g$ is bounded. Near infinity $\psi_i=-hR$ and, in homogeneous coordinates $[Z_0:Z']$ with $\zeta=Z'/Z_0$,
\[
 g(\zeta-y)-g(\zeta)=\frac12\log
 \frac{|Z_0|^2+\|Z'-Z_0y\|^2}{|Z_0|^2+\|Z'\|^2}.
\]
The right-hand side is smooth and vanishes on $Z_0=0$. Averaging in $y$ gives smooth $b_i\omega$-psh extensions with value $-hR$ there.

Since $\eta<1$, the coefficient in \eqref{hinge} after regularization vanishes in a fixed neighborhood of infinity for all sufficiently small $\delta$. On the affine chart the original coefficient is
\[
 \frac1{hR}\left[\max\left(\eta hR+\sum_i t_i(\psi_i+b_i g),b(t)g\right)-b(t)g\right].
\]
Both the convolved potentials and the corresponding maximum decrease to locally bounded psh functions as $\delta\downarrow0$. By the Bedford--Taylor continuity theorem the integrals converge on this fixed fiber. For each $N$ choose a common $\delta$ so that the first $N$ integrals change by less than $1/N$. Thus \eqref{hinge} still holds.

We keep the notation $\psi_i,X_i,S_i$ for the regularized functions and forms. Fix a rational $0<r<1/p$. For rational $t_i>r$ with $\sum_i t_i=1$, choose a rational $\eta$ with $r<\eta<\min_i t_i$. Then
\[
 \frac{(r^2-\sum_i t_iX_i)_+}{r^2}
 \leq\mathbf1_{\{\max_i X_i\leq r\}}
 \leq\frac{(\eta-\sum_i t_iX_i)_+-(r-\sum_i t_iX_i)_+}{\eta-r}.
\]
Indeed, $\sum_i t_iX_i>r^2$ if some $X_i>r$, and $\sum_i t_iX_i\leq r$ otherwise. Integrating these inequalities against \mbox{$(\sum_i t_iS_i)^j\wedge\omega^{m-j}$} and using \eqref{hinge} at $r^2,r,\eta$, we get
\[
 \int_{\{\max_i X_i\leq r\}}\left(\sum_i t_i S_i\right)^j\wedge\omega^{m-j}
 \longrightarrow\gamma_j(u(t)).
\]
The domain of integration is independent of $t$. Thus the integral is a homogeneous polynomial of degree $j$ in $t$, as is $\gamma_j(u(t))$ by Section~\ref{sec:least-polarization}. By homogeneity and density, such a polynomial is determined by its values at the rational points of the open simplex $t_i>r$, $\sum_i t_i=1$. Since this polynomial space is finite dimensional, interpolation at finitely many of these points gives convergence of all coefficients. Taking $0\leq j\leq m$, $S_0=\omega$ and $u_0=g$, we obtain
\[
 \int_{\{\max_i X_i\leq r\}}S_{i_1}\wedge\cdots\wedge S_{i_m}
 \longrightarrow\mathcal B(u_{i_1},\ldots,u_{i_m}),\qquad 0\leq i_1,\ldots,i_m\leq p.
\]

\newpage
Put $\Lambda=hR/p$. We regularize $s\mapsto\max(s,-\Lambda)$ by convolution with a smooth even probability kernel supported on $[-1,1]$ and compose the resulting function with each $\psi_i$. The resulting $\varphi_i$ are $b_i\omega$-psh, take values in $[-\Lambda,0]$ for $\Lambda>2$ and agree with $\psi_i$ where $\psi_i>-\Lambda+1$. Put $U=\max_i(-\varphi_i/\Lambda)$. Since $\Lambda\to\infty$, for each fixed rational $0<r<1/p$ and all sufficiently large $N$,
\[
 \{U\leq pr\}=\{\max_i X_i\leq r\},\qquad
 b_i\omega+dd^c\varphi_i=S_i\quad\text{near this set}.
\]
By monotonicity, for each mixed product of the new forms and $\omega$, the limiting mass of $\{U\leq s\}$ is independent of $0<s<1$. The total masses converge by Stokes' formula. Thus \eqref{endpoints} holds with $B$ given by $\mathcal B$ on the chosen family and $B(\mathbf e_0^{[m]})=1$. Theorem~\ref{index} with $k=m$ gives the index inequality.

To prove \eqref{mixedmon}, include $u,v$ in the family and add constants so that $u\leq v$ before taking the common cutoff. Since $b_u=b_v$, the convolutions and truncations preserve this order. Hence $\varphi_u\leq\varphi_v$. Put $T_i=b_i\omega+dd^c\varphi_i$ and let $W$ be the product of the $m-1$ forms corresponding to $w_1,\ldots,w_{m-1}$, with $\omega$ for each copy of $g$. Put
\[
 \rho=\left(1+\frac1\Lambda\sum_i\varphi_i\right)_+^3,\qquad
 (1-pU)_+^3\leq\rho\leq(1-U)^3 .
\]
Since $dd^c\varphi_i\geq-b_i\omega$ and $s\mapsto(s_+)^3$ is convex, we have \mbox{$dd^c\rho\geq-(C/\Lambda)(1-U)^2\omega$}. Integrating by parts and using $0\leq\varphi_v-\varphi_u\leq\Lambda U$, we obtain
\begin{align*}
 \int_{\mathbb P^m}\rho(T_v-T_u)\wedge W
 &=\int_{\mathbb P^m}(\varphi_v-\varphi_u)dd^c\rho\wedge W\\
 &\geq -C\int_{\mathbb P^m}U(1-U)^2\,\omega\wedge W .
\end{align*}
The last integral tends to zero by \eqref{endpoints}. Applying \eqref{endpoints} to $T_v\wedge W$ and $T_u\wedge W$ separately and using the bounds on $\rho$, we obtain \eqref{mixedmon}.
\end{proof}

\setlength{\abovedisplayskip}{5pt plus 2pt minus 2pt}
\setlength{\belowdisplayskip}{\abovedisplayskip}
\setlength{\belowdisplayshortskip}{4pt plus 2pt minus 1pt}
\begin{proof}[Proof of Lemma~\ref{leastmono}]
Let $d=e_1(u)=e_1(v)$. For $a>d$, by \eqref{eq:local-cutoff-recurrence} and comparison,
\[
 C_1^u(a)=ad-e_2(\max(u,ag))\leq ad-e_2(\max(v,ag))=C_1^v(a).
\]
Dividing by $a-d$ and letting $a\downarrow d$, we get $\gamma_1(u)\leq\gamma_1(v)$ by \eqref{p1:def}. For $2\leq j<n$ the assertion follows by applying \eqref{mixedmon} successively to the $j$ copies of $u$ in $\gamma_j(u)=\mathcal B(u^{[j]},g^{[m-j]})$, where $m=n-1$.
\end{proof}

\subsection{Log-concavity and the equality case}
\begin{theorem}\label{thm:general-least-logconcavity}
Let $m=n-1\geq2$ and let $u$ be a psh germ with $e_1(u)>0$. We have
\begin{equation}\label{gram}
 \gamma_j(u)^2\geq \gamma_{j-1}(u)\gamma_{j+1}(u),\quad 1\leq j<m,\qquad \gamma_j(u)\leq\gamma_1(u)^j,\quad 1\leq j\leq m.
\end{equation}
\end{theorem}
\begin{proof}
For $1\leq j<m$, fix $u^{[j-1]},g^{[m-j-1]}$ in Proposition~\ref{prop:mixed-comparison-index}. The matrix of the resulting form on the pair $(g,u)$,
\[
 \begin{pmatrix}
 \gamma_{j-1}(u)&\gamma_j(u)\\
 \gamma_j(u)&\gamma_{j+1}(u)
 \end{pmatrix},
\]
has nonnegative diagonal entries and at most one positive eigenvalue. Its determinant is therefore nonpositive. Since $0\leq\gamma_j(u)\leq e_1(u)\gamma_{j-1}(u)$ by the inequality following \eqref{eq:local-least-atoms}, all terms following a zero vanish. On the positive part of the sequence the successive ratios are nonincreasing. As $\gamma_0(u)=1$, this proves \eqref{gram}.
\end{proof}

If $\gamma_m(u)=\gamma_1(u)^m$, the preceding argument gives $\gamma_j(u)=\gamma_1(u)^j$ for $1\leq j\leq m$, even when $\gamma_1(u)=0$. We prove that
\begin{equation}\label{mixed:kernel}
 \mathcal B(u,v_2,\ldots,v_m)=\gamma_1(u)\,\mathcal B(g,v_2,\ldots,v_m).
\end{equation}
This holds when each of $v_2,\ldots,v_m$ is either $u$ or $g$. We proceed by induction on the number of these arguments different from $u$ and $g$. 
\newpage
Fix $m-2$ factors as in the preceding step, add $\varepsilon g$ to each for $\varepsilon>0$ and denote the resulting bilinear form by $Q$. Then $Q(g,g)>0$ since $\mathcal B(g^{[m]})=1$ and $\mathcal B$ is nonnegative. By multilinearity and the induction hypothesis,
\[
 Q(u,g)=\gamma_1(u)Q(g,g),\qquad Q(u,u)=\gamma_1(u)^2Q(g,g).
\]
By Proposition~\ref{prop:mixed-comparison-index}, the matrix of $Q$ on $(g,u,v)$ has exactly one positive eigenvalue. Thus
\[
 0\leq\det\bigl(Q|_{(g,u,v)}\bigr)
   =-Q(g,g)\bigl(Q(u,v)-\gamma_1(u)Q(g,v)\bigr)^2.
\]
Hence $Q(u,v)=\gamma_1(u)Q(g,v)$. Letting $\varepsilon\downarrow0$ completes the induction. The same proof applies for $2\leq\ell\leq m$ if $\gamma_\ell(u)=\gamma_1(u)^\ell$, with $m-\ell$ arguments fixed and equal to $g$.

\setlength{\abovedisplayskip}{7.1pt plus 2pt minus 2pt}
\setlength{\belowdisplayskip}{\abovedisplayskip}
\setlength{\belowdisplayshortskip}{4pt plus 2pt minus 1pt}
\subsection{Masses at the Lelong number for toric germs}
Let $u\in\mathcal E_{\rm loc}$ be toric with $d=e_1(u)>0$ and indicator diagram $P$. We use the notation of Section~\ref{sec:facet-formula} and put $\xi_0=\one/\sqrt n$. Then
\begin{equation}\label{eq:least-face-mixed}
 \gamma_j(u)=\frac{(n-1)!}{\sqrt n}\operatorname{MV}_{n-1}
      \bigl((P^{\xi_0})^{[j]},(\Delta^{\xi_0})^{[n-1-j]}\bigr),
 \qquad 0\leq j<n.
\end{equation}
The mixed volumes are taken after translating the faces into $\xi_0^\perp$.

\begin{proof}[Proof of \eqref{eq:least-face-mixed}]
For $b>d$ we have $h_P(\xi_0)=d/\sqrt n<b\,h_\Delta(\xi_0)$. Hence $h_{P_b}=\min(h_P,bh_\Delta)=h_P$ in a neighborhood of $\xi_0$. If $x\in P_b^{\xi_0}$, the concave function $\xi\mapsto h_P(\xi)-\langle x,\xi\rangle$ has a local maximum equal to zero at $\xi_0$. It is therefore nonpositive on $(0,\infty)^n$, so $x\in P$ by separation. Since $P\subset P_b$, we get $P_b^{\xi_0}=P^{\xi_0}$. By \eqref{eq:local-cap-measures} we may replace $u$ by $\max(u,bg)$ and assume that $P$ has bounded complement.

Let $S_j$ be the mixed surface area measure of $P^{[j]},\Delta^{[n-1-j]}$ on the inward unit normals in $(0,\infty)^n$. Since $h_{P_a}=\min(h_P,a h_\Delta)$, the mixed covolume formula \cite{Sc18}, the formula for mixed toric masses \cite{KR21} and uniqueness in Lemma~\ref{mass:row} give
\[
 \sigma_j^u=(h_P/h_\Delta)_*\bigl((n-1)!h_\Delta S_j\bigr).
\]
For $x\in P\subset d\Delta$ we have
\[
 \langle x,\xi\rangle\geq(\min_i\xi_i)\sum_i x_i
                  \geq d\min_i\xi_i=d h_\Delta(\xi).
\]
If $h_P(\xi)=d h_\Delta(\xi)$, then every $x\in P^\xi$ satisfies $\sum_i x_i=d$ and $x_i=0$ if $\xi_i>\min_k\xi_k$. For $\xi\ne\xi_0$ it follows that $(P+\Delta)^\xi$ lies in a proper face of the simplex $(d+1)\Delta^{\xi_0}$. The union of these faces has zero $(n-1)$-dimensional area. Hence the surface area measure of $P+\Delta$ does not charge the corresponding normals. By positivity and multilinearity, the same holds for each $S_j$. By polarization of the area of $(sP+t\Delta)^{\xi_0}$, we obtain
\[
 S_j(\{\xi_0\})=\operatorname{MV}_{n-1}
 \bigl((P^{\xi_0})^{[j]},(\Delta^{\xi_0})^{[n-1-j]}\bigr).
\] Since $h_\Delta(\xi_0)=1/\sqrt n$, this proves the formula.
\end{proof}

\setlength{\abovedisplayskip}{7.1pt plus 2pt minus 2pt}
\setlength{\belowdisplayskip}{\abovedisplayskip}
\setlength{\belowdisplayshortskip}{4pt plus 2pt minus 1pt}

\subsection{Radial cutoffs of logarithmically homogeneous weights}\label{sec:homogeneous-cutoffs}

For circular psh functions smooth off the origin, the Hopf fibration gives a boundary integral formula on projective space \cite[Theorem~4.4]{HLX23} and an upper bound for the residual mass in terms of the Lelong number and the maximal directional Lelong number \cite[Theorem~1.2]{HLX23}.

Put $m=n-1$ and let $\pi:\mathbb C^n\setminus\{0\}\to\mathbb P^m$ be the canonical projection. Let $\omega$ be the Fubini--Study form normalized by
\[
 \pi^*\omega=dd^cg,\qquad \int_{\mathbb P^m}\omega^m=1.
\]
\newpage
For $d>0$, denote by $\PSH(\mathbb P^m,d\cdot\omega)$ the set of quasi-psh functions $v\not\equiv-\infty$ on $\mathbb P^m$ such that $d\cdot\omega+dd^cv\geq0$. Let $v\in\PSH(\mathbb P^m,d\cdot\omega)$ and put $T=d\cdot\omega+dd^cv$. We denote by $\langle T^j\rangle$ the non-pluripolar product \cite[Section~1]{BEGZ10}. Adding a constant to $v$ changes the cutoffs below by a bounded term, so we may assume $\sup v=-1$. For $0\leq j\leq m$, the measures
\[
 \mathbf1_{\{v>-R\}}
 \bigl(d\cdot\omega+dd^c\max(v,-R)\bigr)^j
 \wedge\omega^{m-j}
\]
increase to $\langle T^j\rangle\wedge\omega^{m-j}$. This measure gives no mass to $\{v=-\infty\}$ and has total mass at most $d^j$, since the products before restriction have mass $d^j$ by Stokes' formula.

The function $u=d\cdot g+\pi^*v$ is psh on $\mathbb C^n\setminus\{0\}$ and satisfies
\[
 u(\lambda z)=d\log|\lambda|+u(z)\qquad(\lambda\ne0).
\]
It extends across zero with $u(0)=-\infty$. Since $\sup_{\|z\|=r}u(z)=d\log r+\sup v$, we have $e_1(u)=d$. For $a>d$, the bounds $ag\leq \max(u,ag)\leq d\cdot g$ on the unit ball give local boundedness off zero.

\begin{lemma}\label{lem:fiber-laplacian}
Let $U\subset\mathbb C^m$ and $D\subset U\times\mathbb C$ be open sets, and let $\operatorname{pr}_1:D\to U$ be the projection. Let $\mu$ be a locally finite positive Borel measure on $U$, considered as a current of bidegree $(m,m)$. For $\varphi\in\PSH(D)\cap L^\infty_{\rm loc}(D)$, set
\[
 dd^c\varphi\wedge \operatorname{pr}_1^*\mu:=dd^c(\varphi \operatorname{pr}_1^*\mu).
\]
Then $dd^c\varphi\wedge \operatorname{pr}_1^*\mu$ is a positive Radon measure. With $D_w=\{\zeta:(w,\zeta)\in D\}$, it satisfies
\begin{equation}\label{eq:fiber-laplacian}
 \int_D\eta\,dd^c\varphi\wedge \operatorname{pr}_1^*\mu
 =\int_U\left(\int_{D_w}\eta(w,\zeta)\,
                    dd^c_\zeta\varphi(w,\zeta)\right)d\mu(w)
 \qquad(\eta\in C_c^\infty(D)).
\end{equation}
Here $dd^c_\zeta$ denotes the operator $dd^c$ in the variable $\zeta$.
\end{lemma}
\begin{proof}
The current $\operatorname{pr}_1^*\mu$ is positive, closed and of top degree in the base variables. Hence $dd^c(\varphi\operatorname{pr}_1^*\mu)$ is a positive Radon measure \cite[Proposition~1.2]{De93}. By Fubini's theorem,
\[
 \int_D\varphi\,dd^c\eta\wedge\operatorname{pr}_1^*\mu
 =\int_U\left(\int_{D_w}\varphi(w,\zeta)\,dd^c_\zeta\eta(w,\zeta)\right)d\mu(w).
\]
Integration by parts on each fiber gives \eqref{eq:fiber-laplacian}. The integrals are finite by local boundedness of $\varphi$ and local finiteness of $\mu$. The formula extends to nonnegative Borel functions by the monotone class theorem.
\end{proof}

For $d=1$, $a=2$ and $k=n$, the following formula was proved by Li \cite[Proposition~5.2]{Li24} for $v$ with analytic singularities. For general $v$ and the same values of $d$ and $a$, Do and Vu \cite[Theorem~1.1]{DV24} obtained upper and lower bounds for $e_k(\max(u,ag))-1$.

\begin{theorem}\label{thm:angular-cap}
For $u=d\cdot g+\pi^*v$, we have
\[
 \gamma_j(u)=\int_{\mathbb P^m}\langle T^j\rangle\wedge\omega^{m-j},\qquad 0\leq j<n.
\]
For $a>d$ and $1\leq k\leq n$ we have
\begin{equation}\label{eq:angular-cap-mass}
 e_k(\max(u,ag))=a^k-(a-d)\sum_{j=0}^{k-1}a^{k-1-j}\gamma_j(u).
\end{equation}
Moreover,
\begin{equation}\label{eq:angular-cap-atoms}
 \sigma_j^{\max(u,ag)}=\gamma_j(u)\delta_d+\bigl(e_j(\max(u,ag))-\gamma_j(u)\bigr)\delta_a,
 \qquad 0\leq j<n.
\end{equation}
The first moment of $\sigma_{n-1}^{\max(u,ag)}$ equals $e_n(\max(u,ag))$.
\end{theorem}

\setlength{\abovedisplayskip}{8.4pt plus 2pt minus 2pt}
\setlength{\belowdisplayskip}{\abovedisplayskip}
\setlength{\belowdisplayshortskip}{4pt plus 2pt minus 1pt}
\begin{proof}
Let $a>d$ and put $\widetilde\omega=\pi^*\omega=dd^cg$ on the punctured ball. For $R=2,3,\ldots$ put
\[
 A_R=\{-R<(a-d)g<0\},\qquad T_R=d\cdot\omega+dd^c\max(v,-R).
\]
\newpage
On $A_R$ we have
\[
 \max(u,ag)=\max\bigl(\max(u,d\cdot g-R),ag\bigr),\qquad
 dd^c\max(u,d\cdot g-R)=\pi^*T_R .
\]
Applying B\l{}ocki's maximum identity (see \cite[Theorem~4]{Bl00} and \cite[Lemma~2.2]{DV24}) to the locally bounded psh functions $\max(u,d\cdot g-R)$ and $ag$ and wedging with $\widetilde\omega^{n-k}$, we get
\begin{equation}\label{eq:angular-cap-annulus}
 (dd^c\max(u,ag))^k\wedge\widetilde\omega^{n-k}
 =\sum_{j=0}^{k-1}a^{k-1-j}\,dd^c\max(u,ag)\wedge\pi^*(T_R^j\wedge\omega^{m-j}).
\end{equation}
Indeed, every product of $n$ factors $\pi^*T_R$ or $\widetilde\omega$ vanishes by dimension. For $k=1$ the identity is immediate.

On each fiber over $w$ choose a unit vector representing $w$, so that $g=\log|\zeta|$. If $v(w)\leq-R$, then $\max(u,ag)=ag$ on the fiber in $A_R$. Otherwise its slope in $g$ jumps from $d$ to $a$ at $g=v(w)/(a-d)$. Since $dd^c\log|\zeta|=\delta_0$, the fiber Laplacian in $A_R$ has mass $a-d$ concentrated on this circle. By Lemma~\ref{lem:fiber-laplacian} and plurifine locality,
\[
 \int_{A_R}dd^c\max(u,ag)\wedge\pi^*(T_R^j\wedge\omega^{m-j})
 =(a-d)\int_{\{v>-R\}}\langle T^j\rangle\wedge\omega^{m-j}.
\]
Since $A_R$ increases to the punctured ball and the non-pluripolar products give no mass to $\{v=-\infty\}$, monotone convergence in \eqref{eq:angular-cap-annulus} yields
\[
 \int_{\mathbb B^n\setminus\{0\}}(dd^c\max(u,ag))^k\wedge\widetilde\omega^{n-k}
 =(a-d)\sum_{j=0}^{k-1}a^{k-1-j}
 \int_{\mathbb P^m}\langle T^j\rangle\wedge\omega^{m-j}.
\]

Since $\sup v=-1$, we have $\max(u,ag)=ag$ near $\partial\mathbb B^n$. For large $\ell$, Stokes' formula gives
\[
 \int_{\mathbb B^n}(dd^c\max(u,ag,-\ell))^k\wedge(dd^c\max(g,-\ell))^{n-k}
 =a^k\int_{\partial\mathbb B^n}d^cg\wedge\widetilde\omega^m=a^k.
\]
The measures vanish on a fixed neighborhood of the boundary since $\widetilde\omega^n=0$ there. As $\max(u,ag),g\in\mathcal E_{\rm loc}$ by their logarithmic lower bounds, continuity under decreasing limits gives the same total mass for $\max(u,ag),g$. Subtracting the mass off zero and taking the difference at consecutive orders, we get by \eqref{eq:local-cutoff-recurrence}, with $e_0(\max(u,ag))=1$,
\[
 C_j^u(a)
 =(a-d)\int_{\mathbb P^m}\langle T^j\rangle\wedge\omega^{m-j},
 \qquad 0\leq j<n.
\]
Dividing by $a-d$ and letting $a\downarrow d$, we see from \eqref{p1:def} that the integral equals $\gamma_j(u)$. Iteration gives \eqref{eq:angular-cap-mass}. By the definition of $C_j^u$ and \eqref{eq:local-least-atoms},
\[
 \int_{(d,a)}(a-r)\,d\sigma_j^u(r)
 =C_j^u(a)-(a-d)\gamma_j(u)=0.
\]
Thus $\sigma_j^u((d,a))=0$. By \eqref{eq:local-slope-measure}, $\sigma_j^{\max(u,ag)}$ agrees with $\gamma_j(u)\delta_d$ on $[d,a)$. By Lemma~\ref{mass:row} it is supported on $[d,a]$ and has mass $e_j(\max(u,ag))$ and first moment $e_{j+1}(\max(u,ag))$. This proves \eqref{eq:angular-cap-atoms} and the last assertion.
\end{proof}

\setlength{\abovedisplayskip}{8.6pt plus 2pt minus 2pt}
\setlength{\belowdisplayskip}{\abovedisplayskip}
\setlength{\belowdisplayshortskip}{4pt plus 2pt minus 1pt}
\subsubsection{Threshold functions with one corner}

\begin{theorem}\label{oc:main}
Let $n\geq2$, $0<d<a$, $\beta\geq1$ and $\tau=\beta(a/d-1)$. We put
\[
 f(s)=\min\left(\frac{n+s}{d},\frac{n+s+\tau}{a}\right),\quad s>-n,
 \qquad k=\min(\lfloor\beta\rfloor,n-1),\qquad \lambda=\frac{kd}{\beta}.
\]
\newpage
Let $z'=(z_1,\ldots,z_k)$ and
\[
 v(z)=\max\big(\lambda\log\|z'\|+(d-\lambda)g(z),ag(z)\big).
\]
Then $c_s(v)=f(s)$ for every $s>-n$. For $0\leq j<n$ and $0\leq\theta\leq1$, we have
\begin{equation}\label{oc:interpolation}
\begin{aligned}
 e_{*,j+\theta}(f)=e_{*,j+\theta}^{\rm tor}(f)&=e_{j+\theta}(v)\\
 &=\frac{a d^\theta-d a^\theta}{a-d}\,e_j(v)
   +\frac{a^\theta-d^\theta}{a-d}\,e_{j+1}(v).
\end{aligned}
\end{equation}
Moreover, $e_j(v)=d^j$ for $0\leq j\leq k$ and, for $k<j\leq n$,
\begin{equation}\label{oc:masses}
 e_j(v)=d^j+k\binom{j}{k}
 \int_0^\lambda r^{k-1}
 \left[\left(a-\left(1+\frac \tau k\right)r\right)^{j-k}-(d-r)^{j-k}\right]\,dr .
\end{equation}
\end{theorem}
\begin{proof}
Replacing the Euclidean norms by the maximum norms, we obtain a toric indicator which differs from $v$ by a bounded function. Its diagram is given by
\begin{equation}\label{oc:diagram}
 x\in\R_+^n,\qquad \sum_{i=1}^n x_i\geq d,\qquad
 \sum_{i=1}^n x_i+\frac \tau k\sum_{i=1}^k x_i\geq a .
\end{equation}
Indeed, the diagram is the closed convex hull of $a\Delta$ and $\{x\in d\Delta:\sum_{i=1}^k x_i\geq\lambda\}$. Both sets satisfy \eqref{oc:diagram} since $\tau\lambda=k(a-d)$. Conversely, let $x$ satisfy \eqref{oc:diagram} and put $r=\sum_{i=1}^k x_i$. If $r=0$, then $x\in a\Delta$. If $r\geq\lambda$, then $x$ belongs to the second set. For $0<r<\lambda$ we have
\[
 \sum_{i>k}x_i\geq a-\left(1+\frac{\tau}{k}\right)r
 =\left(1-\frac r\lambda\right)a+\frac r\lambda(d-\lambda).
\]
Take two points with coordinate sums $(0,a)$ and $(\lambda,d-\lambda)$ over the two groups of indices $i\leq k$ and $i>k$. Distribute each sum in proportion to the coordinates of $x$ in its group. Their convex combination with coefficients $1-r/\lambda$ and $r/\lambda$ is bounded above by $x$ coordinatewise. Hence $x$ belongs to the convex hull, which is stable under addition of nonnegative vectors.

The two normals in \eqref{oc:diagram}, normalized so that the right-hand side is one, satisfy \eqref{em:feas}. Indeed, for the second normal $w$ we have $S_w(y)=(1+\tau/k)y/a\geq y/d$ on $[0,k]$ and $S_w(y)=(y+\tau)/a$ for $y\geq k$. The corresponding affine functions are $y/d$ and $(y+\tau)/a$. By Lemma~\ref{em:realize}, we have $c_s(v)=f(s)$.

Both normals in \eqref{oc:diagram} have nonincreasing coordinates. By Lemma~\ref{em:coordinate}, $e_j(v)$ is $j!$ times the covolume of the section of \eqref{oc:diagram} by $\R_+^j$, $1\leq j\leq n$. For $j\leq k$ the second lower bound is redundant since $(1+\tau/k)d\geq a$, so $e_j(v)=d^j$. For $j>k$ the second lower bound on $\sum_i x_i$ exceeds the first precisely for $0\leq r<\lambda$. Integrating in the last $j-k$ variables and then in $r$ gives \eqref{oc:masses}.

Let $u\in\mathcal E_{\rm loc}$ satisfy $c_s(u)=f(s)$ for every $s>-n$. Then $e_1(u)=d$ by \eqref{eq:initial-threshold-linear}. Hence $e_j(u)\geq d^j=e_j(v)$ for $j\leq k$. For $j>k$, either $j=n$ or $\beta<j$. Hence in the notation of Theorem~\ref{em:integer} we have $\chi_j(y)=\chi(y)=f(y-n)$ for $y>0$. In dimension $j$ the first normal is $(1/d,\ldots,1/d)$, and by \eqref{em:feas} the second normal $w$ satisfies
\[
 w_1\geq\cdots\geq w_j=1/a,\qquad \sum_{i=1}^j w_i=(j+\tau)/a.
\]
Thus $S_w(y)-y/a$ is nondecreasing and equals $\tau/a$ for $y\geq j$. Using \eqref{em:feas} on $[0,j]$ and this equality for $y\geq j$, we obtain
\[
 \frac{\beta+\tau}{a}=\chi(\beta)\leq S_w(\beta)\leq\frac{\beta+\tau}{a}.
\]
Hence $S_w(y)=(y+\tau)/a$ for $y\geq\beta$. Since $S_w$ has slope $w_i$ on $(i-1,i)$ and $w_j=1/a$, we get $w_i=1/a$ for $k<i\leq j$.

\newpage
The integral in \eqref{em:formula} is convex and symmetric in $w_1,\ldots,w_k$. Averaging over their permutations gives the minimum at $w_1=\cdots=w_k=(1+\tau/k)/a$, since this choice satisfies \eqref{em:feas}. By \eqref{oc:diagram} in dimension $j$, we obtain $e_j(u)\geq e_j(v)$ for every $j$.

Applying \eqref{eq:tangent-cutoff} at any $y>\beta$, we get $c_s(\max(u,ag))=f(s)$ for every $s>-n$. After subtracting a constant from $u$, we have $ag\leq \max(u,ag)\leq d\cdot g$. By Lemma~\ref{mass:row}, $\sigma_j^{\max(u,ag)}$ is supported on $[d,a]$. For $d\leq r\leq a$ we have
\[
 r^\theta\geq\frac{a d^\theta-d a^\theta}{a-d}
             +\frac{a^\theta-d^\theta}{a-d}\,r .
\]
Both coefficients are nonnegative. Integrating with respect to $\sigma_j^{\max(u,ag)}$ and using $e_i(\max(u,ag))\geq e_i(v)$ for $i=j,j+1$, we obtain the right-hand side of \eqref{oc:interpolation} as a lower bound for $e_{j+\theta}(\max(u,ag))\leq e_{j+\theta}(u)$. Since $\lambda\log\|z'\|+(d-\lambda)g$ is logarithmically homogeneous of degree $d$, \eqref{eq:angular-cap-atoms} gives $\supp\sigma_j^v\subset\{d,a\}$. Equality in the interpolation inequality holds for $r=d,a$. This proves \eqref{oc:interpolation}.
\end{proof}

\begin{example}\label{oc:example}
Let $n=3$ and put
\[
 f_\beta(s)=\min\left(s+3,\frac{s+3+\beta}{2}\right),\qquad
 s>-3,\quad 1\leq\beta\leq2.
\]
For $1\leq\beta<2$ we have $k=1$. By \eqref{oc:masses},
\[
 e_{*,2}(f_\beta)=1+\frac1\beta,\qquad e_{*,3}(f_\beta)=1+\frac4\beta-\frac1{\beta^2}.
\]
For $\beta=3/2$ we recover Example~\ref{ex:nonintegral-break}. By \eqref{oc:interpolation},
\[
 e_{*,t}(f_{3/2})=e_{*,t}^{\rm tor}(f_{3/2})=
 \begin{cases}
 1& (0\leq t\leq1),\\
 (1+2^t)/3& (1\leq t\leq2),\\
 (1+14\cdot2^{t-2})/9& (2\leq t\leq3).
 \end{cases}
\]
Both infima are attained by $\max(\frac23\log|z_1|+\frac13g,2g)$.

As $\beta\uparrow2$, $f_\beta\to f_2$ uniformly since $\|f_\beta-f_2\|_\infty=(2-\beta)/2$. At $\beta=2$ we have $k=2$. Thus Theorem~\ref{oc:main} gives
\[
 \lim_{\beta\uparrow2}e_{*,2}(f_\beta)=\frac32>1=e_{*,2}(f_2),\qquad
 \lim_{\beta\uparrow2}e_{*,3}(f_\beta)=\frac{11}4>2=e_{*,3}(f_2).
\]
By \eqref{oc:interpolation}, both infima are therefore discontinuous at $f_2$ for every $1<t\leq3$.
\end{example}

\subsection{Masses at the Lelong number for ideals}

Let $I=(f_1,\ldots,f_p)$ be an $\m$-primary ideal. Put $d=e_1(u_I)=\ord_0 I$. Let $\mathbf F=(F_1,\ldots,F_p)$ consist of the homogeneous terms of degree $d$ of the $f_i$. On $\mathbb P^m$, $m=n-1$, put $\Phi=[F_1:\cdots:F_p]$ off the base locus and let $\omega_{\rm FS}$ be the normalized Fubini--Study form on the target. Then
\begin{equation}\label{projective}
 \gamma_j(u_I)=\int_{\{[z]\in\mathbb P^m:\,\mathbf F(z)\ne0\}}
       (\Phi^*\omega_{\rm FS})^j\wedge\omega^{m-j},
       \qquad 0\leq j\leq m.
\end{equation}

Since $|f_i-F_i|=O(\|z\|^{d+1})$, we have $\max(u_I,ag)=\max(\log\|\mathbf F\|,ag)+O(1)$ for $d<a\leq d+1$. By \eqref{eq:local-least-atoms}, $\gamma_j(u_I)=\gamma_j(\log\|\mathbf F\|)$. The angular potential of $\log\|\mathbf F\|$ is $\log(\|\mathbf F(z)\|/\|z\|^d)$, and the corresponding current equals $\Phi^*\omega_{\rm FS}$ off the base locus. Since its non-pluripolar products give no mass to this set, Theorem~\ref{thm:angular-cap} gives \eqref{projective}.

\phantomsection\label{notation:mobile-part}%
Dividing the $F_i$ by their greatest common factor gives forms spanning the moving part of the system. They have no common zero on a general projective line. Thus $\Phi$ extends across the omitted points on that line. By Stokes' formula the integral of $\Phi^*\omega_{\rm FS}$ over the line is the degree of the moving part. Averaging over lines identifies this degree with $\gamma_1(u_I)$.

More generally, let $T_i=d_i\omega+dd^cv_i$ be positive currents on $\mathbb P^m$ with $d_i>0$, $v_i\leq0$, and put $u_i=d_i g+\pi^*v_i$. For $m=1$ put $\mathcal B(u_1)=\gamma_1(u_1)$. Then
\begin{equation}\label{eq:mixed-angular-leading}
 \mathcal B(u_1,\ldots,u_m)=
 \int_{\mathbb P^m}\langle T_1\wedge\cdots\wedge T_m\rangle .
\end{equation}
This follows by polarizing the first equality in Theorem~\ref{thm:angular-cap} for $j=m$, using the multilinearity of the non-pluripolar product \cite[Propositions 1.4 and 1.6]{BEGZ10}. By the cutoff argument in Section~\ref{sec:least-polarization}, \eqref{eq:mixed-angular-leading} still holds if each $u_i$ is replaced by $\max(u_i,b_i g)$ with $b_i>d_i$.

Darvas, Di Nezza and Lu proved the log-concavity inequality for the total masses of non-pluripolar products on compact K\"ahler manifolds (see Theorem~B in \cite{DDL21}). On projective space we obtain the following index inequality with $m-2$ currents fixed.

For $m\geq2$ let $S_1,\ldots,S_p,T_3,\ldots,T_m$ be closed positive $(1,1)$-currents on $\mathbb P^m$. By \eqref{eq:mixed-angular-leading} and Proposition~\ref{prop:mixed-comparison-index}, the matrix
\[
 \left(\int_{\mathbb P^m}
  \langle S_i\wedge S_j\wedge T_3\wedge\cdots\wedge T_m\rangle
 \right)_{1\leq i,j\leq p}
\]
has at most one positive eigenvalue. Indeed, every nonzero current in this list has the form $d\cdot\omega+dd^cv$ with $d>0$, so we may apply \eqref{eq:mixed-angular-leading} to the corresponding logarithmically homogeneous weights. The assertion is immediate for a zero fixed current, and a zero $S_i$ gives a zero row and column.

For $m$ systems of initial forms, the same cutoff argument gives the integral of the product of the corresponding smooth forms off the union of the base loci. The mixed formula extends to positive rescalings by multilinearity. If the projective maps extend holomorphically to a common smooth proper modification that is biholomorphic off the base loci, the integrals are the corresponding intersection numbers. Indeed, one can integrate the smooth pullbacks of $\omega_{\rm FS}$ and $\omega$ there, since the omitted analytic sets have measure zero. Adjoining all monomials of a fixed higher degree realizes any homogeneous system of positive degree as the system of initial forms of an $\m$-primary ideal.

\setlength{\abovedisplayskip}{8.6pt plus 2pt minus 2pt}
\setlength{\belowdisplayskip}{\abovedisplayskip}
\setlength{\belowdisplayshortskip}{4pt plus 2pt minus 1pt}

\subsection{Realization of measures supported on two points}\label{sec:two-slope}

Let $0<d<a$ and let $F:[0,n]\to\mathbb R$ satisfy $F(0)=1$. For $0\leq j<n$ put
\[
 \gamma_j=\frac{aF(j)-F(j+1)}{a-d}.
\]
Assume that $\gamma_0=1$, $0\leq\gamma_j\leq d\gamma_{j-1}$ for $1\leq j<n$ and
\[
 F(j+\theta)=\gamma_j d^\theta+\big(F(j)-\gamma_j\big)a^\theta
 \qquad(0\leq\theta\leq1,\ 0\leq j<n).
\]
Then $F(1)=d$. To check \eqref{eq:scalar-dom}, observe that
\[
 F(j)-\gamma_j=a\big(F(j-1)-\gamma_{j-1}\big)+d\gamma_{j-1}-\gamma_j,
 \qquad 1\leq j<n.
\]
Since $F(0)-\gamma_0=0$, all the coefficients $F(j)-\gamma_j$ are nonnegative. For the measures $\gamma_j\delta_d+(F(j)-\gamma_j)\delta_a$, the tail inequality \eqref{eq:scalar-dom} at $d\leq b<a$ is therefore equivalent to $\gamma_j\leq d\gamma_{j-1}$. For $0<b<d$ the two sides of \eqref{eq:scalar-dom} are equal, and for $b\geq a$ both vanish. Taking $\theta=1$ on the last interval gives $F(n)=F(n-)$, so every realization satisfies $R(u)=0$. See Theorem~\ref{thm:mintrace} for the possible values of the classical residual mass when $R(u)>0$.

\setlength{\abovedisplayskip}{10.3pt plus 2pt minus 2pt}
\setlength{\belowdisplayskip}{\abovedisplayskip}
\setlength{\belowdisplayshortskip}{4pt plus 2pt minus 1pt}
\begin{theorem}\label{thm:two-slopes}
Under the above assumptions, the following conditions are equivalent.
\begin{enumerate}
\item There exists a psh germ $u\in\mathcal E_{\rm loc}$ with $e_t(u)=F(t)$ for $0\leq t\leq n$.
\item $\gamma_j^2\geq \gamma_{j-1}\gamma_{j+1}$ for $1\leq j\leq n-2$.
\item $F$ is realized by a germ in $\mathcal E_{\rm loc}$ that is a maximum of finitely many functions $\sum_{i=1}^n\alpha_i\log|z_i|$, $\alpha_i\geq0$.
\end{enumerate}
If $F(j)>\gamma_j$ for some $j<n$, there is a germ with analytic singularities realizing $F$ if and only if {\rm(2)} holds and
\[
 \frac{a}{d}\in\mathbb Q,\qquad
 \frac{\gamma_j}{d^j}\in\mathbb Q\quad(1\leq j<n).
\]
In this case one can take a positive multiple of the logarithmic weight of an $\m$-primary monomial ideal.
\end{theorem}

\begin{proof}
For $n=1$, the assumptions give $F(t)=d^t$ on $[0,1]$, and the assertions follow by taking $u=d\cdot g$. We may assume $n\geq2$. For $n=2$, condition (2) is vacuous. By uniqueness of the representing measures, any realization $u$ of $F$ satisfies $\gamma_j(u)=\gamma_j$ for $0\leq j<n$. Thus for $n\geq3$, Theorem~\ref{thm:general-least-logconcavity} gives $(1)\Rightarrow(2)$.

Assume (2). For $1\leq j<n$ put
\[
 r_j=\begin{cases}
 \dfrac{\gamma_j}{\gamma_{j-1}},&\text{if }\gamma_{j-1}>0,\\[6pt]
 0,&\text{otherwise}.
 \end{cases}
\]
Since $0\leq\gamma_j\leq d\gamma_{j-1}$, all terms following a zero vanish. By (2),
\[
 d\geq r_1\geq\cdots\geq r_{n-1}\geq0,\qquad
 \gamma_j=\prod_{i=1}^j r_i\quad(1\leq j<n).
\]
Put
\[
 u(z)=\max\left\{d\log|z_n|,\ \max_{1\leq i<n}
 \big(r_i\log|z_i|+(d-r_i)\log|z_n|\big),\ a\max_{1\leq i\leq n}\log|z_i|\right\},
\]
where terms with zero coefficient are omitted. The maximum of the first two expressions is logarithmically homogeneous of degree $d$ and the last expression is $ag+O(1)$. Thus $u\in\mathcal E_{\rm loc}$, $e_1(u)=d$ and, by \eqref{eq:angular-cap-atoms}, the representing measures of $u$ are supported on $\{d,a\}$. By Lemma~\ref{mass:row}, the first moment of the last measure is $e_n(u)$.

Fix $1\leq j<n$. By Lemma~\ref{p1:generic} we can choose a $(j+1)$-plane $H$ with coordinates $z_1,\ldots,z_j,z_n$ such that $\gamma_j(u|_H)=\gamma_j(u)$ and
\[
 |z_i|\leq\max(|z_1|,\ldots,|z_j|,|z_n|),\qquad j<i<n .
\]
As in the proof of Lemma~\ref{em:coordinate}, the graphs of linear maps of operator norm less than one with respect to the maximum norms form a nonempty open set. For $j=n-1$ take $H=\C^n$.

On $H$ we may omit the terms with $j<i<n$. In fact, if $|z_n|$ is maximal, each of these terms is at most $d\log|z_n|$. If $|z_\ell|$ is maximal for some $\ell\leq j$, then $r_i\leq r_\ell$ gives
\[
 |z_i|^{r_i}|z_n|^{d-r_i}\leq
 |z_\ell|^{r_\ell}|z_n|^{d-r_\ell},\qquad j<i<n .
\]
Here factors with zero exponent are omitted. The logarithms of the induced norm and the coordinate norm differ by a bounded function. Hence we may compute $\gamma_j(u|_H)$ in these coordinates by Proposition~\ref{prop:basic-invariance} and \eqref{eq:local-cutoff-recurrence}--\eqref{p1:def}.

Since $a>d$, the face of the diagram of $u|_H$ with coordinate sum $d$ is the convex hull of
\[
 d\mathbf e_{j+1},\qquad r_i\mathbf e_i+(d-r_i)\mathbf e_{j+1}
 \quad(1\leq i\leq j),
\]
where the $\mathbf e_i$ are the coordinate vectors in $\R^{j+1}$ (see Section~\ref{sec:facet-formula}). Its projection onto the first $j$ coordinates has volume $r_1\cdots r_j/j!$. The map $x\mapsto(x,d-\sum_i x_i)$ has $j$-dimensional Jacobian $\sqrt{j+1}$. Thus by \eqref{eq:least-face-mixed} in dimension $j+1$,
\[
 \gamma_j(u)=\gamma_j(u|_H)
 =\frac{j!}{\sqrt{j+1}}\,\frac{\sqrt{j+1}}{j!}\prod_{i=1}^j r_i
 =\gamma_j .
\]
If $r_j=0$, the face has dimension less than $j$ and both sides vanish. One can also compute $\gamma_j(u)$ by \eqref{eq:least-face-mixed} in dimension $n$ and the mixed volume formula for two simplices \cite[pp.~134--136]{Sh60}.

Since $\gamma_0(u)=\gamma_0=1$ and the measures are supported on $\{d,a\}$, we have
\[
 e_{j+1}(u)=a e_j(u)-(a-d)\gamma_j,\qquad 0\leq j<n.
\]
The same recurrence holds for $F(j)$. Starting with $e_0(u)=F(0)=1$, we obtain $e_j(u)=F(j)$ for all $j$, and hence $e_t(u)=F(t)$ on $[0,n]$ by interpolation. Thus $(2)\Rightarrow(3)$. The implication $(3)\Rightarrow(1)$ is immediate.

Suppose $F(j)>\gamma_j$ for some $j<n$ and let $v=c u_I+O(1)$ realize $F$, where $c>0$. Choose an integer $N$ with $cN>a$. By Proposition~\ref{prop:finite-support},
\[
 \max(v,cNg)=c\,u_{I+\m^N}+O(1)
\]
has the same representing measures as $v$. By \eqref{eq:sigma-def}, the slopes of $u_{I+\m^N}$ are rational and the masses of its atoms are integers. Since at least one of the measures of $v$ has an atom at $a$, homogeneity gives $a/c\in\mathbb Q$ and $\gamma_j/c^j\in\mathbb Z$ for $0\leq j<n$. The rationality conditions follow since $d/c=\ord_0(I+\m^N)$.

Conversely, assume (2) and the rationality conditions. Since $a/d$ and all $r_i/d$ are rational, we can choose an integer $N>0$ such that $Na/d$ and all $Nr_i/d$ are integers. The monomials
\[
 z_n^N,\qquad z_i^{Nr_i/d}z_n^{N-Nr_i/d}\quad(1\leq i<n),\qquad
 z_\ell^{Na/d}\quad(1\leq\ell<n)
\]
generate an $\m$-primary ideal. Since $z_n^{Na/d}$ is divisible by $z_n^N$, the logarithmic weight of this ideal multiplied by $d/N$ equals $u$ up to a bounded term. Finally, if $F(j)=\gamma_j$ for every $j<n$, the recurrence gives $F(t)=d^t$ on $[0,n]$, which is realized by $d\cdot g$.
\end{proof}

\begin{example}\label{ex:mixture}
Let $n\geq3$, $a>1$ and $0<c<1$. Let $F$ be the convex combination, with coefficients $1-c$ and $c$, of the functions associated with the diagonal germs with exponents $(1,\ldots,1)$ and $(1,a,\ldots,a)$. By Proposition~\ref{prop:diagonal},
\[
 F(t)=1-c+ca^{(t-1)_+}\qquad(0\leq t\leq n).
\]
There is no germ $u\in\mathcal E_{\rm loc}$ such that $e_t(u)=F(t)$ for $t=1,3/2,2,3$. The same holds for the regularized masses of psh germs.

Indeed, suppose that such a germ $u$ exists. The values at $1,3/2,2$ give
\[
 \int_{[1,\infty)}r^s\,d\sigma_1^u(r)=1-c+ca^s,\qquad s=0,\tfrac12,1.
\]
For $r\geq1$, factoring $r-a=(\sqrt r-\sqrt a)(\sqrt r+\sqrt a)$ gives
\[
 (r-a)^2\geq(1+\sqrt a)^2(\sqrt r-\sqrt a)^2,
\]
with equality precisely at $1$ and $a$. Integrating against $\sigma_1^u$ and using the three moments above and Proposition~\ref{prop:row-compat}, we obtain
\[
\begin{aligned}
 F(3)=1-c+ca^2
 &\leq\int_{[1,\infty)}r^2\,d\sigma_1^u(r)\\
 &\leq\int_{[1,\infty)}r\,d\sigma_2^u(r)
 =\widehat e_3(u)\leq F(3).
\end{aligned}
\]
Hence $\sigma_1^u$ is supported on $\{1,a\}$ and the moment equalities give $\sigma_1^u=(1-c)\delta_1+c\delta_a$. By \eqref{eq:scalar-dom} the tail of $\sigma_2^u$ dominates that of $r\,d\sigma_1^u(r)$. The two tails have equal integrals on $(0,\infty)$ by the preceding equalities and Tonelli's theorem.
\newpage
Right continuity gives equality of the tails at $1$. Since both measures have mass $F(2)$, we get $\gamma_2(u)=\gamma_1(u)=1-c>(1-c)^2=\gamma_1(u)^2$, contrary to \eqref{gram}. Thus the set of realizable functions is not convex, even after projection onto these four coordinates.

\setlength{\abovedisplayskip}{10.95pt plus 2pt minus 2pt}
\setlength{\belowdisplayskip}{\abovedisplayskip}
\setlength{\belowdisplayshortskip}{6.5pt plus 2pt minus 1pt}
For $a=2$ and $c=1/2$ both diagonal germs have analytic singularities up to bounded terms. In dimension three, for circular germs with $e_1(u)=1$, slopes in $\{1,2\}$, $e_2(u)=3/2$ and $e_3(u)=\widehat e_3(u)$, the exact range is
\[
 \frac{11}{4}\leq e_3(u)\leq3.
\]
Indeed, $\widehat e_3(u)=\lim_{t\uparrow3}e_t(u)$ by Corollary~\ref{mass:trace}. The recurrence and \eqref{gram} give $\gamma_1(u)=2-e_2(u)=1/2$, $0\leq \gamma_2(u)\leq \gamma_1(u)^2=1/4$, and $e_3(u)=2e_2(u)-\gamma_2(u)$. Conversely, every $\gamma_2\in[0,1/4]$ satisfies the tail and log-concavity inequalities. By Theorem~\ref{thm:two-slopes}, every value $3-\gamma_2$ in $[11/4,3]$ is attained by a toric germ, which is in particular circular. For $r_1=r_2=1/2$ the construction in its proof gives $\max((g+\log|z_3|)/2,2g)$ up to a bounded term, attaining the lower endpoint. The convex combination above gives $F(3)=5/2<11/4$.
\end{example}
\par\endgroup

\section[The least residual mass for a prescribed first representing measure]{The least residual mass for a prescribed\\first representing measure}\label{sec:minimal-profile}
We use the notation of Section~\ref{sec:minkowski} and \eqref{p7:min-masses}--\eqref{p7:min-rows}.

\subsection{Rooftop envelopes and the first variation of the residual mass}

On the unit ball in $\C^n$, take negative plurisubharmonic functions $\varphi,\psi$ in the Cegrell class $\mathcal E$ and use the \hyperref[notation:envelope]{rooftop envelope} $P(\varphi,\psi)$. Since $\varphi$ and $\psi$ are upper semicontinuous, we have $\varphi+\psi\leq P(\varphi,\psi)\leq\min(\varphi,\psi)$. Hence $P(\varphi,\psi)\in\mathcal E$.

\begin{lemma}\label{roof:submod}
For all such $\varphi,\psi$ we have
\[
 e_n(P(\varphi,\psi))+e_n(\max(\varphi,\psi))\leq e_n(\varphi)+e_n(\psi).
\]
\end{lemma}
\begin{proof}
Put $u=\max(\varphi,\psi)$. For $k\geq1$, set
\[
 \varphi^{(k)}=\max(\varphi,u-k),\quad \psi^{(k)}=\max(\psi,u-k),\quad w^{(k)}=P(\varphi^{(k)},\psi^{(k)}).
\]
Since $\varphi^{(k)},\psi^{(k)},w^{(k)}\geq\varphi+\psi$, they belong to $\mathcal E$. Moreover, $u-k\leq w^{(k)}\leq\varphi^{(k)},\psi^{(k)}\leq u$. By \cite[Lemma~3.2]{ACLR25}, the measures $\mu(\varphi^{(k)})$, $\mu(\psi^{(k)})$, $\mu(w^{(k)})$ and $\mu(u)$ have the same \hyperref[notation:polar-parts]{polar part}, which dominates $e_n(u)\delta_0$. By \cite[Corollary~2.9]{ACLR25}, the non-pluripolar part of $\mu(w^{(k)})$ is bounded above by the sum of those of $\mu(\varphi^{(k)})$ and $\mu(\psi^{(k)})$. Hence
\[
 \mu(w^{(k)})+e_n(u)\delta_0\leq\mu(\varphi^{(k)})+\mu(\psi^{(k)}).
\]
As $k\to\infty$, $w^{(k)}$ decreases to $P(\varphi,\psi)$ since its limit is psh and lies between $P(\varphi,\psi)$ and $\min(\varphi,\psi)$. Passing to the weak limit by \cite{Ce04} and evaluating the resulting measure inequality at $\{0\}$ gives the assertion.
\end{proof}

Suppose $n\geq2$, $0<d<a$, $e_1(u)=d$ and $ag\leq u\leq d\cdot g$ on the ball. Define, for $d\leq s\leq a$,
\[
 v^{(s)}=P(u,sg),\qquad E(s)=e_n(v^{(s)}).
\]
We have $v^{(d)}=u$, $v^{(a)}=ag$ and $\max(ag,u+(s-d)g)\leq v^{(s)}\leq sg$. Hence $e_1(v^{(s)})=s$.

\begin{lemma}\label{roof:variation}
The function $E$ is nondecreasing, convex and Lipschitz, and
\[
 E'_+(s)=n\,\gamma_{n-1}(v^{(s)})\quad(d\leq s<a).
\]
Consequently $s\mapsto \gamma_{n-1}(v^{(s)})$ is nondecreasing on $[d,a)$ and
\[
 e_n(v^{(s)})=a^n-n\int_s^a \gamma_{n-1}(v^{(r)})\,dr .
\]
\end{lemma}
\begin{proof}
Let $2\leq j\leq n$. By Theorem~\ref{thm:minkowski}, $e_j$ is convex (cf.~\cite[Theorem~1.4]{KR21}). Since
\[
 v^{((1-t)s+tr)}\geq(1-t)v^{(s)}+tv^{(r)}\qquad(0\leq t\leq1),
\]
comparison gives the convexity of $s\mapsto e_j(v^{(s)})$. For $d\leq s<s+h\leq a$ we have $v^{(s)}+hg\leq v^{(s+h)}\leq v^{(s)}$. By multilinearity and $v^{(s)}\geq ag$,
\[
 0\leq e_j(v^{(s+h)})-e_j(v^{(s)})
 \leq e_j(v^{(s)}+hg)-e_j(v^{(s)})\leq (a+h)^j-a^j .
\]
Moreover, $v^{(s+h)}+\max(v^{(s)},(s+h)g)\leq v^{(s)}+(s+h)g$. The tangent inequality for $e_j$, mixed comparison and \eqref{eq:cutoff-base} give
\[
\begin{aligned}
 \frac{e_j(v^{(s+h)})-e_j(v^{(s)})}{j}
 &\geq\MAzero\bigl((v^{(s)})^{[j-1]},v^{(s+h)}-v^{(s)},g^{[n-j]}\bigr)\\
 &\geq\MAzero\bigl((v^{(s)})^{[j-1]},(s+h)g-\max(v^{(s)},(s+h)g),g^{[n-j]}\bigr)\\
 &=C_{j-1}^{v^{(s)}}(s+h).
\end{aligned}
\]
Since $e_1(v^{(s)})=s$, dividing by $h$ and letting $h\downarrow0$ gives the lower bound $j\gamma_{j-1}(v^{(s)})$ for the right derivative by \eqref{p1:def}.

For $j=n$, fix $0<h\leq a-s$. Since $v^{(s)}\leq\min(u,sg)$, for $0<t<1$ we have
\[
 P\big(v^{(s)},(1-t)v^{(s)}+t(s+h)g\big)\leq v^{(s+th)}.
\]
By comparison and Lemma~\ref{roof:submod},
\[
\begin{aligned}
 E(s+th)-E(s)
 &\leq e_n\big((1-t)v^{(s)}+t(s+h)g\big)\\
 &\quad-e_n\big((1-t)v^{(s)}+t\max(v^{(s)},(s+h)g)\big).
\end{aligned}
\]
Divide by $nt$ and let $t\downarrow0$. By multilinearity and \eqref{eq:cutoff-base}, the quotient on the right tends to $C_{n-1}^{v^{(s)}}(s+h)$. Together with the preceding lower bound this gives
\[
 \frac hn E'_+(s)\leq C_{n-1}^{v^{(s)}}(s+h)\leq\frac{E(s+h)-E(s)}n .
\]
Dividing by $h$ and letting $h\downarrow0$, we get $E'_+(s)=n\gamma_{n-1}(v^{(s)})$ by \eqref{p1:def}. The remaining assertions follow from the convexity and absolute continuity of $E$ and the equality $E(a)=a^n$.
\end{proof}
\begin{remark}\label{roof:lower}
For $2\leq j<n$ the proof also shows that $s\mapsto e_j(v^{(s)})$ is convex and Lipschitz, with
\[
 \frac1j\bigl(e_j(v^{(s)})\bigr)'_+\geq\gamma_{j-1}(v^{(s)})
 \qquad(d\leq s<a).
\]
\end{remark}

\subsection{Angular energy and the first representing measure}\label{rt:sec}

Let $n\geq2$. In this subsection we assume that, after subtraction of a constant if necessary, each psh germ $h$ satisfies $ag-O(1)\leq h\leq d_hg$ on a small ball, with $d_h=e_1(h)$ and $a>0$ depending on $h$. If $d_h=0$, we put $\sigma_1^h=0$ since comparison with $ag$ in one factor gives $0\leq e_2(h)\leq ad_h=0$.

On the punctured ball put
\[
 \tau=-g,\qquad \widetilde\omega=dd^cg,\qquad \Theta=dg\wedge d^cg,\qquad
 X_h=\frac{h}{g}-d_h .
\]
For a finite family of such germs, the functions $X_h$ are nonnegative and uniformly bounded. Fix $\chi\geq0$ in $C_c^\infty((1,2))$ with integral one. For $R>0$ put $\mathcal A_R=\{R<\tau<2R\}$ and write
\[
 \Theta_R=\frac{\chi(\tau/R)}{R}\,\Theta\wedge\widetilde\omega^{n-2},
 \qquad d\mu_R^h=dd^ch\wedge\Theta_R.
\]
For real functions $U,V$ on $\mathcal A_R$ put
\[
 \langle dU,dV\rangle_R=\int_{\mathcal A_R}\tau\,dU\wedge d^cV\wedge\Theta_R,
 \qquad \|dU\|_R^2=\langle dU,dU\rangle_R.
\]
The pairing is symmetric and positive semidefinite. For a real one-form $\sum_i f_i\,dU_i$ we use the same integral with $dU$ and $d^cU$ replaced by $\sum_i f_i\,dU_i$ and $\sum_i f_i\,d^cU_i$, respectively. Since $d\tau\wedge\Theta=d^c\tau\wedge\Theta=0$, only tangential derivatives contribute.

\begin{lemma}\label{rt:ann}
For every continuous function $H$ on $[0,\infty)$,
\begin{equation}\label{rt:law}
 \lim_{R\to\infty}\int_{\mathcal A_R} H(h/g)\,d\mu_R^h
   =\int_{[d_h,\infty)} H(r)\,d\sigma_1^h(r),\qquad
 \lim_{R\to\infty}\int_{\mathcal A_R} X_h\,d\mu_R^g=0.
\end{equation}
Let $W=\Phi(X_{h_1},\ldots,X_{h_p})$, where the $h_i$ satisfy the above bounds and $\Phi$ is of class $C^1$ with bounded values and first derivatives on a neighborhood of the range of $(X_{h_1},\ldots,X_{h_p})$. Then
\begin{equation}\label{rt:ibp}
 \int_{\mathcal A_R} W\,(d\mu_R^h-d_h\,d\mu_R^g)
   =\langle dW,dX_h\rangle_R+o(1).
\end{equation}
In particular $\|dX_h\|_R^2\to e_2(h)-d_h^2$.
\end{lemma}
\begin{proof}
Let $w,h$ be two germs as above. We first show that
\[
 \lim_{R\to\infty}\int_{\mathcal A_R}\frac{w}{g}\,d\mu_R^h
 =\MAzero(w,h,g^{[n-2]}).
\]
Take a smooth cutoff $\zeta$ compactly supported in the ball and equal to one near zero. For $t<0$ put
\[
 f_R(t)=\int_1^2\min\left(1,\frac{-t}{Rs}\right)\chi(s)\,ds .
\]
Then $f_R=1$ on $(-\infty,-2R]$, $|f_R'|\leq1/R$ and $f_R''(t)=\chi(-t/R)/(Rt)$. Applying $dd^cw\wedge dd^ch\wedge(dd^cg)^{n-2}=dd^c(w\,dd^ch\wedge(dd^cg)^{n-2})$ \cite{De93} to the smooth function $\zeta f_R(g)$ gives, for $R$ sufficiently large,
\begin{align*}
 &\int_{\supp\zeta}\zeta f_R(g)\,dd^cw\wedge dd^ch\wedge(dd^cg)^{n-2}\\
 &\quad=\int_{\mathcal A_R}\frac wg\,d\mu_R^h
 +\int_{\supp\zeta\setminus\{0\}}\zeta w f_R'(g)\,dd^ch\wedge\widetilde\omega^{n-1}+O(R^{-1}).
\end{align*}
Indeed, $f_R(g)=O(R^{-1})$ on the support of $d\zeta$. Off zero, $w f_R'(g)$ is uniformly bounded and tends to zero since $|w|\leq C|g|$ and $f_R'=0$ on $(-\infty,-2R]$. Since $\zeta f_R(g)\to\mathbf1_{\{0\}}$, the formula follows by dominated convergence.

For $w=g$ and $w=\max(h,ag)$, $a>0$, the limits are $d_h$ and $\int_{[d_h,\infty)}\min(r,a)\,d\sigma_1^h(r)$, respectively, by \eqref{mass:cut}. Piecewise linear approximation on a common compact interval gives the first equality in \eqref{rt:law}. Applying the formula to the pairs $(h,g)$ and $(g,g)$ gives the second. Both limits hold for smooth cutoffs of integral one supported in any fixed compact subinterval of $(0,\infty)$.

\setlength{\abovedisplayskip}{10pt plus 2pt minus 4pt}
\setlength{\belowdisplayskip}{\abovedisplayskip}
We claim that
\begin{equation}\label{rt:rad}
 \int_{\mathcal A_R}d(\tau X_h)\wedge d^c(\tau X_h)\wedge\widetilde\omega^{n-1}=o(R).
\end{equation}
On each relatively compact annulus the germs are bounded and belong to $W^{1,2}_{\rm loc}$, by applying the formula for $dd^c(h^2)$ to smooth regularizations and integrating against a cutoff. Radial convolutions converge locally in $W^{1,2}$ and pointwise by the submean inequality.

Since $\tau X_h=d_hg-h$ and $\widetilde\omega^n=0$ off zero, integration by parts gives
\[
\begin{aligned}
 &\frac1R\int_{\mathcal A_R}\chi(\tau/R)\,d(\tau X_h)\wedge d^c(\tau X_h)\wedge\widetilde\omega^{n-1}\\
 &\quad=\frac1R\int_{\mathcal A_R}\chi(\tau/R)\,\tau X_h\,dd^ch\wedge\widetilde\omega^{n-1}
 +\frac1{2R^3}\int_{\mathcal A_R}\chi''(\tau/R)\,\tau^2 X_h^2\,\Theta\wedge\widetilde\omega^{n-1}.
\end{aligned}
\]
To justify this identity, fix $R$ and test $dd^c(\tau X_h)\wedge\widetilde\omega^{n-1}$ against $\chi(\tau/R)$ times a radial regularization of $\tau X_h$ and then pass to the limit. The first term tends to zero since $\tau X_h=O(R)$ and the mass of $dd^ch\wedge\widetilde\omega^{n-1}$ on $\mathcal A_R$ tends to zero. The second term tends to zero by $X_h^2\leq CX_h$, $\tau/R\leq2$ and the second equality in \eqref{rt:law}, applied with a smooth majorant of $|\chi''|$ supported in $(1,2)$ after normalization. The same argument applies to any nonnegative smooth cutoff of compact support in $(0,\infty)$, integrating over an annulus containing the support of $\chi(\tau/R)$. Taking such a cutoff equal to one on $[1,2]$ proves \eqref{rt:rad}.

On a compact box in the annulus, a subsequence of the radial regularizations of the $h_i$ converges in $W^{1,2}$ on almost every segment parallel to a coordinate axis by Fubini. The convergence there is uniform, so the $h_i$ are absolutely continuous on these segments. The chain rule and the bounds on $\Phi$ give $W\in W^{1,2}_{\rm loc}$. Every point is a Lebesgue point of each $h_i$ by upper semicontinuity and the submean inequality, hence also of $W$. Thus radial regularizations of $W$ converge locally in $W^{1,2}$ and pointwise. For fixed $R$ we can pass to the limit against $\mu_R^h$ and $\mu_R^g$ by bounded convergence.

Integrate $-dd^c(\tau X_h)$ against $W\Theta_R$. Since $d^c(\tau X_h)\wedge\Theta_R=\tau\,d^cX_h\wedge\Theta_R$ and $d\Theta=-dg\wedge\widetilde\omega$, the integral differs from $\langle dW,dX_h\rangle_R$ by at most
\[
 \frac{\|\chi\|_\infty\|W\|_\infty}{R}
 \int_{\mathcal A_R}|dg\wedge d^c(\tau X_h)\wedge\widetilde\omega^{n-1}|=o(1)
\]
by Cauchy--Schwarz, \eqref{rt:rad} and $\int_{\mathcal A_R}\Theta\wedge\widetilde\omega^{n-1}=O(R)$.
This proves \eqref{rt:ibp}. Taking $W=X_h$ and using \eqref{rt:law}, we obtain
\[
 \lim_{R\to\infty}\|dX_h\|_R^2
 =\int_{[d_h,\infty)}(r-d_h)\,d\sigma_1^h(r)=e_2(h)-d_h^2.
\]
\end{proof}

\begin{proposition}\label{rt:bound}
Assume that $v\leq u+O(1)$ and put $d=e_1(u)$, $s=e_1(v)\geq d$. Then
\begin{equation}\label{rt:obstacle}
 e_2(v)\ \geq\ s^2+\int_{(d,\infty)} \frac{(r-s)_+^2}{r-d}\,d\sigma_1^u(r).
\end{equation}
Let $\mathcal D(u,v)$ denote the left-hand side of \eqref{rt:obstacle} minus the right-hand side. Put
\[
 X=X_u,\qquad Y=X_v,\qquad \rho_\varepsilon=\frac{Y}{X+\varepsilon}\qquad(\varepsilon>0).
\]
If equality holds in \eqref{rt:obstacle}, then
\begin{align}
 &\lim_{R\to\infty}\int_{\mathcal A_R} |Y-(X+d-s)_+|^2\,d\mu_R^u=0,\label{rt:values}\\
 &\lim_{\varepsilon\downarrow0}\limsup_{R\to\infty}\|dY-\rho_\varepsilon\,dX\|_R^2=0.\label{rt:gradient}
\end{align}
\end{proposition}
\begin{proof}
Fix $\varepsilon>0$. For any germ $w$ as in Lemma~\ref{rt:ann}, apply \eqref{rt:ibp} with $h=u$ and $W=X_w^2/(X+\varepsilon)$. The integral against $\mu_R^g$ tends to zero by \eqref{rt:law}, since $0\leq W\leq C_\varepsilon X_w$. Expanding the square, we get
\[
 \int_{\mathcal A_R}\frac{X_w^2}{X+\varepsilon}\,d\mu_R^u+
 \left\|dX_w-\frac{X_w}{X+\varepsilon}\,dX\right\|_R^2
 =\|dX_w\|_R^2+o(1)\longrightarrow e_2(w)-d_w^2 .
\]
Take $w=v$. Since $v\leq u+O(1)$ and $Y\geq0$, we have $Y\geq(X+d-s)_+-O(1/R)$ on $\mathcal A_R$. Thus
\[
 Y^2\geq(X+d-s)_+^2+|Y-(X+d-s)_+|^2-O(1/R).
\]
By \eqref{rt:law},
\[
 \lim_{R\to\infty}\int_{\mathcal A_R}\frac{(X+d-s)_+^2}{X+\varepsilon}\,d\mu_R^u
 =\int_{(d,\infty)}\frac{(r-s)_+^2}{r-d+\varepsilon}\,d\sigma_1^u(r).
\]
The integrand extends by zero at $d$. The integrated error is $O(1/(\varepsilon R))$ since $\mu_R^u(\mathcal A_R)\to d$. Letting first $R\to\infty$ and then $\varepsilon\downarrow0$, by monotone convergence we obtain
\begin{equation}\label{rt:combined}
 \limsup_{\varepsilon\downarrow0}\limsup_{R\to\infty}
 \left(\|dY-\rho_\varepsilon\,dX\|_R^2+
 \int_{\mathcal A_R}\frac{|Y-(X+d-s)_+|^2}{X+\varepsilon}\,d\mu_R^u\right)
 \leq\mathcal D(u,v).
\end{equation}
This proves \eqref{rt:obstacle} by nonnegativity. If $\mathcal D(u,v)=0$, both \eqref{rt:values} and \eqref{rt:gradient} follow since $X$ is uniformly bounded.
\end{proof}

\begin{lemma}\label{rt:transfer}
With the notation of Proposition~\ref{rt:bound}, assume that $s>d$ and $Y\leq kX+O(\tau^{-1})$ for some $k\geq1$. Let $w$ be a germ satisfying the above logarithmic bounds. Put $\vartheta_s(r)=(r-s)_+/(r-d)$ for $s\geq d,\ r>d$, with $\vartheta_s(d)=0$. For $F\in C^1([0,k+1])$ we have
\begin{equation}\label{rt:uniform}
\begin{split}
 &\limsup_{\varepsilon\downarrow0}\limsup_{R\to\infty}
 \left|\int_{\mathcal A_R} XF(\rho_\varepsilon)\,d\mu_R^w
             -\int_{\mathcal A_R} X_wF(\vartheta_s(d+X))\,d\mu_R^u\right|\\
 &\hspace{18mm}\leq\|F'\|_\infty\sqrt{(e_2(w)-d_w^2)\mathcal D(u,v)} .
\end{split}
\end{equation}
It follows that for $N\geq1$ the left-hand side of \eqref{rt:uniform} is bounded by
\[
 C_F\left((N+1)\sqrt{\mathcal D(u,v)}+N^{-1}\right),
\]
where $C_F$ depends only on $\|F\|_{C^1}$ and an upper bound for $e_2(w)$. If $Y\leq X$, then \eqref{rt:uniform} also holds with $Y/X$ in place of $\rho_\varepsilon$ and $F\in C^1([0,1])$, where $Y/X=0$ on $\{X=0\}$.

In particular, when equality holds in \eqref{rt:obstacle}, for every continuous $F$ on $[0,\infty)$,
\begin{equation}\label{rt:paired}
 \lim_{\varepsilon\downarrow0}\limsup_{R\to\infty}
 \left|\int_{\mathcal A_R} XF(\rho_\varepsilon)\,d\mu_R^w
             -\int_{\mathcal A_R} X_wF(\vartheta_s(d+X))\,d\mu_R^u\right|=0.
\end{equation}
\end{lemma}
\pagebreak[3]
\begin{proof}
Fix $\varepsilon>0$. For $R$ sufficiently large we have $0\leq\rho_\varepsilon\leq k+1$. Extend $F$ to a $C^1$ function on a neighborhood of this interval. Apply \eqref{rt:ibp} to the two pairs
\[
 (h,W)=\big(w,(X+\varepsilon)F(\rho_\varepsilon)\big),\qquad
 (h,W)=\big(u,X_wF(\rho_\varepsilon)\big).
\]
Subtracting, we see that the terms containing $F(\rho_\varepsilon)$ in the two pairings cancel by symmetry. Since $(X+\varepsilon)d\rho_\varepsilon=dY-\rho_\varepsilon\,dX$, we obtain
\[
\begin{aligned}
 &\int_{\mathcal A_R}XF(\rho_\varepsilon)\,d\mu_R^w-
       \int_{\mathcal A_R}X_wF(\rho_\varepsilon)\,d\mu_R^u\\
 &\quad=\int_{\mathcal A_R}\tau F'(\rho_\varepsilon)(dY-\rho_\varepsilon\,dX)
       \wedge\left(d^cX_w-\frac{X_w}{X+\varepsilon}\,d^cX\right)\wedge\Theta_R
       +O(\varepsilon)+o(1).
\end{aligned}
\]
Indeed, the integrals of $X$ and $X_w$ against $\mu_R^g$ tend to zero, while $\mu_R^g(\mathcal A_R)\to1$ and $\mu_R^w(\mathcal A_R)\to d_w$. Here and below $o(1)$ is taken as $R\to\infty$ with $\varepsilon$ fixed.

Since $X\vartheta_s(d+X)=(X+d-s)_+$ even at $X=0$, we have
\[
 (X+\varepsilon)\big(\rho_\varepsilon-\vartheta_s(d+X)\big)
 =Y-(X+d-s)_+-\varepsilon\vartheta_s(d+X).
\]
Moreover, $\vartheta_s(d+X)$ vanishes for $X\leq s-d$ and is at most one. Thus replacing $F(\rho_\varepsilon)$ by $F(\vartheta_s(d+X))$ in the second integral on the left gives an error of at most
\[
 \|F'\|_\infty\int_{\mathcal A_R}
 \frac{X_w\,|Y-(X+d-s)_+|}{X+\varepsilon}\,d\mu_R^u+O_s(\varepsilon),
\]
since $\varepsilon\vartheta_s(d+X)/(X+\varepsilon)\leq\varepsilon/(s-d)$, $X_w$ is bounded and $\mu_R^u(\mathcal A_R)\to d$.
Apply Cauchy--Schwarz to each integral and then to the sum of the two products. By the first identity in the proof of Proposition~\ref{rt:bound} applied to $w$, we get
\[
\begin{aligned}
 &\left|\int_{\mathcal A_R}XF(\rho_\varepsilon)\,d\mu_R^w
    -\int_{\mathcal A_R}X_wF(\vartheta_s(d+X))\,d\mu_R^u\right|\\
 &\quad\leq\|F'\|_\infty\sqrt{e_2(w)-d_w^2}
 \left(\|dY-\rho_\varepsilon\,dX\|_R^2+
 \int_{\mathcal A_R}\frac{|Y-(X+d-s)_+|^2}{X+\varepsilon}\,d\mu_R^u\right)^{1/2}
 +O_s(\varepsilon)+o(1).
\end{aligned}
\]
Letting $R\to\infty$ and then $\varepsilon\downarrow0$, we obtain \eqref{rt:uniform} by \eqref{rt:combined}.

If $Y\leq X$, then $0\leq\rho_\varepsilon\leq1$ and $X|Y/X-\rho_\varepsilon|\leq\varepsilon$. This gives the assertion for $Y/X$. If $\mathcal D(u,v)=0$, uniform approximation on $[0,k+1]$ gives \eqref{rt:paired}, since $X,X_w$ are bounded and the masses of $\mu_R^w,\mu_R^u$ are bounded as $R\to\infty$.
\end{proof}

\subsection{A test for equality using a linear form}

\phantomsection\label{notation:hyperplane-test}%
Let $L$ be a linear form of norm one and let $\alpha>0$. In unitary coordinates with $L=z_1$, put
\[
 \psi_\alpha=\max(\log|L|,(1+\alpha)g),\qquad
 X_{\psi_\alpha}
   =\min\left(\frac{g-\log|L|}{\tau},\alpha\right),
 \qquad e_1(\psi_\alpha)=1.
\]
For $h\in\mathcal E_{\rm loc}$ we put
\[
 a_h^L(\alpha)=\MAzero(h,\psi_\alpha-g,g^{[n-2]}).
\]
In Section~\ref{sec:extremal-leading-system} we omit the superscript when $L$ is fixed.

\pagebreak[3]
\begin{lemma}\label{rt:linear}
For every logarithmically bounded $h$ as in Section~\ref{rt:sec},
\begin{equation}\label{rt:point}
 \lim_{R\to\infty}
    \int_{\mathcal A_R} |X_h-a_h^L(\alpha)|^2\,d\mu_R^{\psi_\alpha}=0.
\end{equation}
Moreover, $d_h+a_h^L(\alpha)$ is the directional Lelong number, given by the limit of
\[
 \frac{1}{-T}\sup\left\{h(z):|L(z)|\leq e^{-(1+\alpha)T},\
                    \|z'\|\leq e^{-T}\right\},
 \qquad z'=(z_2,\ldots,z_n),\qquad T\to\infty .
\]
\end{lemma}
\begin{proof}
On $\{\log|L|>(1+\alpha)g\}$ the function $\psi_\alpha$ is pluriharmonic. On $\{\log|L|<(1+\alpha)g\}$ we have $\mu_R^{\psi_\alpha}=(1+\alpha)\mu_R^g$ and $X_{\psi_\alpha}=\alpha$. Hence, by \eqref{rt:law},
\[
 \int_{\mathcal A_R\cap\{\log|L|<(1+\alpha)g\}}d\mu_R^{\psi_\alpha}
 \leq\frac{1+\alpha}{\alpha}\int_{\mathcal A_R}X_{\psi_\alpha}\,d\mu_R^g\longrightarrow0 .
\]
Since $\mu_R^{\psi_\alpha}(\mathcal A_R)\to1$, its mass on $\{\log|L|=(1+\alpha)g\}$ tends to one. The intersection of this set with $\{\tau=T\}$ is given by
\begin{equation}\label{rt:spheres}
 |z_1|=e^{-(1+\alpha)T},\qquad
 \|z'\|=e^{-T}\sqrt{1-e^{-2\alpha T}} .
\end{equation}

The supremum in the statement is convex in $T$ by the three-lines theorem applied to
\[
 \zeta\longmapsto h\big(e^{-(1+\alpha)\zeta}\xi_1,e^{-\zeta}\xi'\big),
 \qquad |\xi_1|,\|\xi'\|\leq1 .
\]
This function is subharmonic and on each boundary line of a vertical strip it is bounded above by the corresponding supremum. By the logarithmic bounds the supremum divided by $-T$ has a finite limit $\ell$.

On \eqref{rt:spheres}, $h/(-T)\geq\ell-o(1)$. Apply the Poisson inequality in both factors of the product with radii \eqref{rt:spheres} at points of the smaller product in the statement for $T+\sqrt T$. The ratios of the radii, $e^{-(1+\alpha)\sqrt T}$ and $e^{-\sqrt T}/\sqrt{1-e^{-2\alpha T}}$, tend to zero. The product of the normalized kernels is therefore at least $1-o(1)$ uniformly. Since $h\leq0$, its supremum on the smaller product is at most $1-o(1)$ times its mean on \eqref{rt:spheres}. Dividing by $-T$ and using $(T+\sqrt T)/T\to1$, we see that the mean of $h/(-T)$ is at most $\ell+o(1)$.

The lower bound now gives convergence to $\ell$ in $L^1$ for the invariant probability measures on \eqref{rt:spheres}, hence in $L^2$ by boundedness. By the $U(1)\times U(n-1)$ invariance of $\mu_R^{\psi_\alpha}$, the vanishing of its mass off these orbits in the limit and the mixed mass formula in the proof of Lemma~\ref{rt:ann},
\[
 \ell=\lim_{R\to\infty}\int_{\mathcal A_R}\frac hg\,d\mu_R^{\psi_\alpha}
 =\MAzero(h,\psi_\alpha,g^{[n-2]})=d_h+a_h^L(\alpha).
\]
The $L^2$ convergence on the orbits gives \eqref{rt:point}.
\end{proof}

\subsection{The lower bound for the residual mass}\label{sec:first-measure-minimum}
Let $n\geq3$, $m=n-1$ and $u\in\mathcal E_{\rm loc}$ with $d=e_1(u)>0$. Put
\[
 \mu=\sigma_1^u,\qquad \gamma=\mu(\{d\}),\qquad W(s)=s-D_\mu(s)\quad(s\geq d).
\]
We write $G_i=\widehat e_i(u)-L_i(\mu)$ whenever $L_i(\mu)<\infty$, $0\leq i\leq n$. As above, $v^{(s)}=P(u,sg)$ and $C_j^u$ is given by \eqref{eq:local-cutoff-recurrence}.

If $bg\leq u\leq d\cdot g$ near zero, then for almost every $\ell$-plane $H$, $2\leq\ell<n$,
\[
 e_t(u|_H)=e_t(u)\quad(0\leq t\leq\ell),\qquad
 \sigma_i^{u|_H}=\sigma_i^u\quad(0\leq i<\ell).
\]
The first equality follows from Lemma~\ref{em:section} and the second from uniqueness in Proposition~\ref{prop:row-compat}, since the logarithmic bounds give $\widehat e_\ell(u|_H)=e_\ell(u|_H)$.

\begin{lemma}\label{p7:min-energy}
Suppose $ag\leq u\leq d\cdot g$ on a ball, $a>d$. Put
\[
 A(s)=\tfrac12\bigl(e_2(v^{(s)})\bigr)'_+,\qquad
 Z(s)=\gamma_m(v^{(s)})^{1/m}\qquad(d\leq s<a).
\]
Then $G_n=e_n(u)-L_n(\mu)\geq0$, and
\begin{align}
 \int_s^a\bigl(W(r)^m-Z(r)^m\bigr)\,dr&\geq0\quad(d\leq s\leq a),\label{p7:min-energy-tail}\\
 \int_d^a\bigl(W(r)^m-Z(r)^m\bigr)\,dr&=G_n/n,\notag\\
 \int_d^a\bigl(|W(r)-A(r)|^m+A(r)^m-Z(r)^m\bigr)\,dr&\leq G_n/n.\label{p7:min-energy-est}
\end{align}
There is a constant $C_n$ depending only on $n$ such that
\begin{equation}\label{p7:min-integer-gaps}
 0\leq e_k(u)-L_k(\mu)\leq C_n G_n^{k/n}\qquad(2\leq k\leq n).
\end{equation}
\end{lemma}
\begin{proof}
By \eqref{rt:obstacle},
\[
 e_2(v^{(s)})\geq s^2+\int_{(d,a]}\frac{(r-s)_+^2}{r-d}\,d\mu(r)
 =a^2-2\int_s^a W(r)\,dr.
\]
Thus $\int_s^a(W(r)-A(r))\,dr\geq0$ for every $s\in[d,a]$. By Lemma~\ref{roof:variation}, Remark~\ref{roof:lower} and \eqref{gram}, $Z$ and $A$ are nondecreasing and $0\leq Z(s)\leq\gamma_1(v^{(s)})\leq A(s)$. For $x,y\geq0$ and $m\geq2$,
\[
 x^m-y^m-m y^{m-1}(x-y)\geq |x-y|^m.
\]
Integration by parts against the nondecreasing function $A^{m-1}$ on $[s,a]$ gives $\int_s^a A(r)^{m-1}(W(r)-A(r))\,dr\geq0$. Applying the preceding inequality with $x=W(r)$ and $y=A(r)$, adding $A(r)^m-Z(r)^m$ and using Lemma~\ref{roof:variation}, we obtain \eqref{p7:min-energy-tail}--\eqref{p7:min-energy-est}.

For $3\leq k<n$, restriction to a general $k$-plane and the inequality just proved in dimension $k$ give $G_k\geq0$. Also $e_2(u)=\int_{[d,\infty)}r\,d\mu(r)=L_2(\mu)$. For $2\leq k<n$, Remark~\ref{roof:lower} and \eqref{gram} give
\[
 0\leq\frac{G_k}{k}\leq\int_d^a\bigl(W(r)^{k-1}-Z(r)^{k-1}\bigr)\,dr.
\]
If $G_n=0$, then $W=A=Z$ almost everywhere by \eqref{p7:min-energy-est}, so $G_k=0$. Otherwise put $\rho=\max(\gamma,G_n^{1/n})$ and consider the concave function
\[
 F(x)=\min\{x^{(k-1)/m},\rho^{k-n}x\},\qquad x\geq0 .
\]
It is linear on $[0,\rho^m]$ and $0\leq F'_+\leq\rho^{k-n}$. Since $Z$ is nondecreasing, $F'_+(Z^m)$ is nonincreasing. By the tangent inequality, integration by parts and \eqref{p7:min-energy-tail},
\[
\begin{aligned}
 \int_d^a\big(F(W^m)-F(Z^m)\big)\,dr
 &\leq\int_d^a F'_+(Z^m)(W^m-Z^m)\,dr\\
 &\leq\rho^{k-n}G_n/n .
\end{aligned}
\]
We have $F(Z^m)\leq Z^{k-1}$ and $F(W^m)=W^{k-1}$ wherever $W\geq\rho$. Since $W(r)\geq\max(\gamma,r-d)$, the latter equality holds everywhere if $\rho=\gamma$. If $\rho>\gamma$, it holds outside $[d,d+\rho]$ and the integral of $W^{k-1}-F(W^m)$ is at most $\rho^k=G_n\rho^{k-n}$. Hence
\[
 0\leq G_k\leq C_nG_n\rho^{k-n}\leq C_nG_n^{k/n}.
\]
\end{proof}

For a general $u$, fix $b>d$. By \eqref{eq:local-cap-measures}, and since both first representing measures have mass $d$, $\mu_b:=\sigma_1^{\max(u,bg)}=(\min(\cdot,b))_*\mu$. We have $D_{\mu_b}\uparrow D_\mu$ and $L_j(\mu_b)\uparrow L_j(\mu)$. The inequalities
\[
 s^{m-1}D_\mu(s)\leq s^m-W(s)^m\leq m s^{m-1}D_\mu(s)
\]
and the identity, for $r>d$,
\[
 m\int_d^r s^{m-1}\frac{r-s}{r-d}\,ds
 =\frac1{r-d}\int_d^r t^m\,dt-d^m
 \in\left[\frac{r^m}{m+1}-d^m,r^m\right]
\]
give $L_n(\mu)<\infty$ if and only if $\int_{[d,\infty)}r^m\,d\mu(r)<\infty$, by Tonelli's theorem. Each cutoff can be normalized as in Lemma~\ref{p7:min-energy} by bounded changes and a dilation. Applying the lemma to $\max(u,bg)$ and letting $b\to\infty$ proves necessity and the lower bound in Theorem~\ref{p7:first-measure-realization}. In particular, all the $G_i$ are finite and \eqref{p7:min-integer-gaps} holds with $e_k$ replaced by $\widehat e_k$.

\subsection{Stability and equality in the mass bound}\label{sec:mass-equality-necessity}
For $0\leq j<n$ and $c>0$ put
\[
 C_j^*(c)=\int_{[d,\infty)}(c-r)_+\,d\eta_j^\mu(r).
\]

\begin{theorem}\label{thm:first-measure-stability}
Let $n\geq3$, $u\in\mathcal E_{\rm loc}$, $d=e_1(u)>0$ and $\mu=\sigma_1^u$. Put $a_0=\widehat e_n(u)$ and $\rho=\max(\gamma,G_n^{1/n})$. For $0\leq j<n$ and $c>0$ we have
\begin{equation}\label{p7:min-uniform-remainder}
 \left|\int_{[d,\infty)}\min(c,r)\,d(\sigma_j^u-\eta_j^\mu)(r)\right|
 \leq C_n a_0^{j/n}\min(c,a_0^{1/n})
 \sqrt{\frac{G_n}{a_0^{3/n}\rho^{n-3}}}
\end{equation}
and
\begin{equation}\label{p7:min-uniform-profile}
 \sup_{0<t<n}\frac{|e_t(u)-F_\mu(t)|}{a_0^{t/n}}
 \leq C_n\sqrt{\frac{G_n}{a_0^{3/n}\rho^{n-3}}}.
\end{equation}
The square root is taken to be zero if $G_n=0$ and is at most $(G_n/a_0)^{3/(2n)}$.
For $2\leq j<n$ and $c\geq d$ we also have
\begin{equation}\label{p7:min-hinge-upper}
 |C_j^u(c)-C_j^*(c)|
 \leq C_n\bigl(G_n\max(a_0,c^n)\bigr)^{(j+1)/(2n)}.
\end{equation}
Here $C_n$ depends only on $n$. In particular, $\widehat e_n(u)=L_n(\mu)$ implies \eqref{p7:min-rows} for all the representing measures of $u$. If $\sigma_1^{u^{(k)}}=\mu$ and $\widehat e_n(u^{(k)})\to L_n(\mu)$, then $\sigma_j^{u^{(k)}}\to\eta_j^\mu$ weakly and their first moments converge for every $0\leq j<n$. Moreover,
\[
 \lim_{k\to\infty}\sup_{0<t<n}|e_t(u^{(k)})-F_\mu(t)|=0.
\]
\end{theorem}

\begin{proof}
\setlength{\abovedisplayskip}{10pt plus 2pt minus 4pt}
\setlength{\belowdisplayskip}{\abovedisplayskip}
We first establish an identity for any measure $\mu$ of mass $d$ supported on $[d,b]$, $b>d$. For $1\leq j\leq m$ and $c\geq d$,
\begin{equation}\label{eq:eta-hinge}
 C_j^*(c)=(j+1)\int_d^c W(s)^j\,ds-jW(c)\int_d^c W(s)^{j-1}\,ds.
\end{equation}
Indeed, $D_\mu(s)=\int_{(s,b]}\frac{r-s}{r-d}\,d\mu(r)$. By Tonelli's theorem, $W$ is absolutely continuous on $[d,c]$, $W(d)=\gamma$ and, for $d<s<c$,
\[
 W'_+(s)=1+\int_{(s,b]}\frac{d\mu(r)}{r-d},\qquad
 \int_{(s,c]}\frac{c-r}{r-d}\,d\mu(r)=(c-s)W'_+(s)-W(c)+W(s).
\]
By \eqref{p7:min-rows} and Tonelli's theorem,
\[
 C_j^*(c)=(c-d)\gamma^j+j\int_d^c W(s)^{j-1}\bigl((c-s)W'_+(s)-W(c)+W(s)\bigr)\,ds .
\]
Integrating $(c-s)\,d(W(s)^j)$ by parts gives \eqref{eq:eta-hinge}. For $c\geq b$, $D_\mu$ vanishes on $[b,c]$, so the right-hand side is $cL_j(\mu)-L_{j+1}(\mu)$. Thus $\eta_j^\mu$ has mass $L_j(\mu)$ and first moment $L_{j+1}(\mu)$, also for $j=0$ by definition.

For unbounded support and $\int_{[d,+\infty)} r^m\,d\mu(r)<\infty$, apply these identities to $\mu_b=(\min(\cdot,b))_*\mu$. The atom at $d$ is unchanged. For $1\leq j\leq m$ and $x=\min(b,r)>d$ the density in \eqref{p7:min-rows} for $\mu_b$ tends to that for $\mu$ at $r$, since $D_{\mu_b}\uparrow D_\mu$, and is bounded by $jx^{j-1}$. After pullback to $\mu$, the integrands for the mass and first moment are bounded by $C_n(1+r^m)$. Dominated convergence gives both identities and $\eta_j^{\mu_b}\to\eta_j^\mu$ weakly.

Now suppose $bg\leq u\leq d\cdot g$ with $b>d$ and $\mu=\sigma_1^u$. We first prove \eqref{p7:min-uniform-remainder} and \eqref{p7:min-hinge-upper} for $j=m$. Under $u\mapsto\lambda u$, $\lambda>0$, both $\sigma_j^u$ and $\eta_j^\mu$ are pushed forward by $r\mapsto\lambda r$ and multiplied by $\lambda^j$, by \eqref{mass:cut} and \eqref{p7:min-rows}, while $L_i(\mu)$ is multiplied by $\lambda^i$. Thus we may assume $a_0=e_n(u)=1$. By logarithmic convexity $e_i(u)\leq1$, and $G_0=G_1=G_2=0$ by the first moment identity for $\mu$. For $G_n>0$ the proof of Lemma~\ref{p7:min-energy} gives
\begin{equation}\label{p7:min-atom-gaps}
 0\leq G_i\leq C_n G_n\rho^{i-n}\leq C_n G_n^{i/n}
                    \qquad(0\leq i\leq n).
\end{equation}

By the identities for the masses and first moments,
\begin{equation}\label{p7:min-cutoff-balance}
 \begin{aligned}
 \mathcal T(c)&:=\int_{[d,\infty)}\min(c,r)\,d(\sigma_m^u-\eta_m^\mu)(r)\\
 &=cG_m-C_m^u(c)+C_m^*(c)\\
 &=G_n-\int_{[d,\infty)}(r-c)_+\,d(\sigma_m^u-\eta_m^\mu)(r).
 \end{aligned}
\end{equation}

Let $\chi$ be a nondecreasing $1$-Lipschitz function on $[d,b]$ with $d\leq\chi(d)<b$ and $\chi(b)\leq b$. Put
\[
 W_\chi(s)=s-\int_{(d,b]}\frac{(\chi(r)-s)_+}{r-d}\,d\mu(r),\qquad \chi(d)\leq s\leq b.
\]
If $bg\leq v\leq\chi(d)g$, $e_1(v)=\chi(d)$ and $v/g\geq\chi(u/g)$, then
\[
 e_n(v)\geq b^n-n\int_{\chi(d)}^b W_\chi(s)^m\,ds .
\]
Indeed, $v+(s-\chi(d))g\leq P(v,sg)\leq sg$, so $e_1(P(v,sg))=s$. Moreover,
\[
 P(v,sg)/g-s\geq(\chi(u/g)-s)_+,\qquad
 0\leq(\chi(u/g)-s)_+\leq u/g-d.
\]
Using $(\chi(u/g)-s)_+$ in place of $(u/g-s)_+$ in the proof of Proposition~\ref{rt:bound} and applying \eqref{rt:law}, we get
\[
 e_2(P(v,sg))\geq s^2+\int_{(d,b]}\frac{(\chi(r)-s)_+^2}{r-d}\,d\mu(r)
          =b^2-2\int_s^b W_\chi(r)\,dr.
\]
The quotient extends continuously by zero at $d$. Since $W_\chi$ is increasing and $W_\chi(s)\geq s-d$, the integration by parts in Lemma~\ref{p7:min-energy} gives the assertion.

\setlength{\abovedisplayskip}{7pt plus 2pt minus 3pt}
\setlength{\belowdisplayskip}{\abovedisplayskip}
Fix $c\geq d$, enlarging $b$ if necessary so that $c<b$. For $0<h\leq1/2$ put
\[
 \lambda_k=\binom nk(1-h)^{n-k}h^k\qquad(0\leq k\leq n).
\]
First take
\[
 \chi(r)=r+h(c-r)_+,\qquad v=P(u,(1-h)u+hcg).
\]
Then $v/g\geq\chi(u/g)$ and $e_1(v)=\chi(d)$, since $u+h(c-d)g\leq v\leq(1-h)u+hcg$. Also $bg\leq v$. By Lemma~\ref{roof:submod} and \eqref{mass:cut},
\[
\begin{aligned}
 e_n(v)&\leq 1+e_n((1-h)u+hcg)-e_n((1-h)u+h\max(u,cg))\\
 &\leq 1+\lambda_1 C_m^u(c)+\sum_{k=2}^n\lambda_k c^k e_{n-k}(u),
\end{aligned}
\]
where we have omitted the terms with at least two factors $\max(u,cg)$ in the last expansion.

We have $W_\chi=W$ on $[c,b]$ and
\[
 W_\chi((1-h)s+hc)=(1-h)W(s)+hW(c)\qquad(d\leq s\leq c).
\]
Hence
\[
 e_n(v)-L_n(\mu)\geq n\int_d^c
 \bigl(W(s)^m-(1-h)((1-h)W(s)+hW(c))^m\bigr)\,ds.
\]
Write $1=\sum_{k=0}^n\lambda_k$ in the first term and expand the second. The coefficient of $\lambda_0$ vanishes. For $1\leq k\leq n$ the coefficient of $\lambda_k$ is
\[
 n\int_d^c W(s)^m\,ds-(n-k)W(c)^k\int_d^c W(s)^{n-k-1}\,ds
 =\sum_{i=0}^{k-1}W(c)^i C_{m-i}^*(c),
\]
where the second integral is omitted for $k=n$. The equality follows by summing \eqref{eq:eta-hinge} with $j=m-i$ after multiplication by $W(c)^i$, using $C_0^*(c)=c-d$. Thus each coefficient is nonnegative and that of $\lambda_1$ is $C_m^*(c)$.

For $2\leq k\leq n$ the same coefficient is at least $c^kL_{n-k}(\mu)-L_n(\mu)$. Indeed, for $k<n$ replace $W(c)^k$ by $c^k$ in the term with the minus sign. Splitting the integrals in \eqref{p7:min-masses} at $c$, we need only observe that
\[
 (n-k)c^k\big(s^{n-k-1}-W(s)^{n-k-1}\big)
 \leq n\big(s^{n-1}-W(s)^{n-1}\big)\qquad(s\geq c).
\]
For $k=n$ we have $n\int_d^c W(s)^m\,ds\geq c^n-L_n(\mu)$ by \eqref{p7:min-masses}.

Comparing the two bounds for $e_n(v)$, we obtain
\[
 \lambda_1\big(\mathcal T(c)-cG_m\big)\leq G_n+\sum_{k=2}^n\lambda_k
 \big(c^kG_{n-k}+\min(c^kL_{n-k}(\mu),L_n(\mu))\big).
\]
Since $L_i(\mu)\leq e_i(u)\leq1$ and $\lambda_1\geq n2^{1-n}h$, this gives
\begin{equation}\label{p7:min-first-variation}
 \mathcal T(c)\leq cG_m+C_n\left(\frac{G_n}{h}+h\min(c^2,1)
       +\sum_{k=2}^n h^{k-1}c^kG_{n-k}\right).
\end{equation}

Next take
\[
 \chi(r)=r-h(r-c)_+,\qquad v=(1-h)u+h\max(u,cg).
\]
Then $v/g=\chi(u/g)$ and $\chi(d)=d$. By comparison, each mixed mass with $k\geq2$ factors $\max(u,cg)$ and $n-k$ factors $u$ is at most $\min(1,c^ke_{n-k}(u))\leq\min(c^2,1)$. Thus by \eqref{mass:cut},
\[
 e_n(v)\leq\lambda_0+\lambda_1\int_{[d,\infty)}\min(c,r)\,d\sigma_m^u(r)
             +C_n h^2\min(c^2,1).
\]
For $c\leq s\leq b$ we have $W_\chi((1-h)s+hc)=(1-h)W(s)+hc$, and $W_\chi(s)=s$ for $(1-h)b+hc\leq s\leq b$. Since $0\leq W(s)\leq s$, all the terms in the binomial expansion of the difference after this change of variables are nonnegative. Keeping the first two, we get
\[
\begin{aligned}
 n\int_c^b\big(s^m-W_\chi(s)^m\big)\,ds
 &\geq\lambda_0 n\int_c^b\big(s^m-W(s)^m\big)\,ds\\
 &\quad+\lambda_1 cm\int_c^b\big(s^{m-1}-W(s)^{m-1}\big)\,ds .
\end{aligned}
\]
On $[d,c]$, since $D_\mu$ is nonincreasing,
\[
 0\leq W(s)\leq W(s)+D_\mu(c)\leq s,\qquad
 W_\chi(s)=(1-h)W(s)+h\big(W(s)+D_\mu(c)\big).
\]
We write
\[
 c^n-n\int_d^c W_\chi(s)^m\,ds=d^n+n\int_d^c\big(s^m-W_\chi(s)^m\big)\,ds.
\]
The expansion of $s^m-W_\chi(s)^m$ in powers of $1-h$ and $h$ has nonnegative coefficients, since
\[
 s^m-W(s)^{m-k}\big(W(s)+D_\mu(c)\big)^k\geq0\qquad(0\leq k\leq m).
\]
Multiply this expansion by $1=(1-h)+h$ and write $d^n=d^n((1-h)+h)^n$. Keeping only the terms with $\lambda_0$ and $\lambda_1$, we get
\[
\begin{aligned}
 c^n-n\int_d^c W_\chi(s)^m\,ds
 &\geq(\lambda_0+\lambda_1)\left(c^n-n\int_d^c W(s)^m\,ds\right)\\
 &\quad-\lambda_1 mD_\mu(c)\int_d^c W(s)^{m-1}\,ds.
\end{aligned}
\]
Adding the two bounds on $[d,c]$ and $[c,b]$ and using \eqref{p7:min-masses} and \eqref{eq:eta-hinge}, we get
\[
 e_n(v)\geq\lambda_0 L_n(\mu)+\lambda_1\big(cL_m(\mu)-C_m^*(c)\big).
\]
Here $cL_m(\mu)-C_m^*(c)=\int_{[d,\infty)}\min(c,r)\,d\eta_m^\mu(r)$.
Comparing with the upper bound and using $\lambda_1\geq n2^{1-n}h$, we get
\begin{equation}\label{p7:min-second-variation}
 -\mathcal T(c)\leq C_n\left(\frac{G_n}{h}+h\min(c^2,1)\right).
\end{equation}
If $G_n=0$, all the $G_i$ vanish by \eqref{p7:min-integer-gaps}. Letting $h\downarrow0$ in \eqref{p7:min-first-variation} and \eqref{p7:min-second-variation} gives $\mathcal T(c)=0$ for $c\geq d$. For $c<d$ we have $\mathcal T(c)=cG_m=0$. Thus $C_m^u=C_m^*$ by \eqref{p7:min-cutoff-balance}.

Suppose now that $0<G_n<1$. We prove
\begin{equation}\label{p7:min-top-rate}
 \begin{aligned}
 |\mathcal T(c)|&\leq C_n\min(c,1)
 \begin{cases}
 \sqrt{G_n} & (n=3),\\
 \sqrt{G_n/\rho} & (n\geq4),
 \end{cases}\\
 |C_m^u(c)-C_m^*(c)|&=|cG_m-\mathcal T(c)|\leq C_n c\sqrt{G_n}.
 \end{aligned}
\end{equation}

By \eqref{p7:min-atom-gaps}, $G_m\leq C_n G_n^{(n-1)/n}\leq C_n\sqrt{G_n}$. For $c<d$ we have $\mathcal T(c)=cG_m$. For $d\leq c<\sqrt{G_n}$, both $C_m^u(c)$ and $C_m^*(c)$ lie in $[0,c^n]$ by \eqref{gap:rec1} and \eqref{eq:eta-hinge}. In either case \eqref{p7:min-cutoff-balance} gives
\[
 |cG_m-\mathcal T(c)|+|\mathcal T(c)|\leq C_n c\sqrt{G_n}.
\]
For $c\geq\max(d,\sqrt{G_n})$ take $h=\sqrt{G_n}/(2\min(c,1))$ in \eqref{p7:min-second-variation}. Then
\[
 -\mathcal T(c)\leq C_n\min(c,1)\sqrt{G_n}.
\]
If $n=3$, then $G_m=0$ and the sum in \eqref{p7:min-first-variation} vanishes. Taking the same $h$ in \eqref{p7:min-first-variation} gives the reverse bound, hence \eqref{p7:min-top-rate}.

If $n\geq4$, take
\[
 h=\frac12\min\left(\frac{\sqrt{G_n}}{\min(c,1)},\frac{\rho}{c}\right)
\]
in \eqref{p7:min-first-variation}. Since $hc\leq\rho/2$, \eqref{p7:min-atom-gaps} gives
\[
 \sum_{k=2}^n(hc)^kG_{n-k}\leq C_nG_n\sum_{k=2}^n(hc/\rho)^k\leq C_nG_n .
\]
Using $G_m\leq C_nG_n/\rho$ and the lower bound for $\mathcal T(c)$, we obtain
\[
 \mathcal T(c)\leq C_n\big(\min(c,1)\sqrt{G_n}+cG_n/\rho\big),\qquad
 |cG_m-\mathcal T(c)|\leq C_nc\sqrt{G_n},
\]
where we used $\rho\geq\sqrt{G_n}$. This proves \eqref{p7:min-top-rate} for $c\leq1$.

It remains to bound $\mathcal T(c)$ from above when $c\geq1$ and $n\geq4$.
Applying \eqref{eq:scalar-dom} successively to the nonnegative increasing functions $r^i(r-c)_+$, we obtain
\[
 \int_{[d,\infty)}(r-c)_+\,d\sigma_m^u(r)
 \geq\int_{[d,\infty)}(r-c)_+r^{m-1}\,d\mu(r).
\]
By \eqref{p7:min-rows} the density of $\eta_m^\mu$ with respect to $\mu$ on $(d,\infty)$ is at most $(r^m-d^m)/(r-d)\leq r^{m-1}+(m-1)dr^{m-2}$. Consequently
\[
 \mathcal T(c)-G_n\leq(m-1)d\int_{(c,\infty)}r^{m-1}\,d\mu(r)
 \leq\frac{m-1}{c},
\]
since $d\leq1$ and $\int_{[d,+\infty)} r^m\,d\mu(r)\leq1$. Combining the two upper bounds and using $G_n\leq\sqrt{G_n}$ and $\rho\leq1$, we obtain
\[
 \mathcal T(c)\leq C_n\bigl(\sqrt{G_n}+\min(cG_n/\rho,1/c)\bigr)\leq C_n\sqrt{G_n/\rho}.
\]
This proves \eqref{p7:min-top-rate}.

For $2\leq j<m$ put $\ell=j+1$. By the restriction property preceding Lemma~\ref{p7:min-energy}, on a general $\ell$-plane $H$ we have $\sigma_i^{u|_H}=\sigma_i^u$ for $0\leq i\leq j$ and $e_\ell(u|_H)-L_\ell(\mu)=G_\ell$. If $G_\ell=0$, the assertion follows from the equality case in dimension $\ell$. Otherwise apply \eqref{p7:min-top-rate} to $u|_H/e_\ell(u)^{1/\ell}$ and rescale. Since $e_\ell(u)\leq1$, we get
\[
 \left|\int_{[d,\infty)}\min(c,r)\,d(\sigma_j^u-\eta_j^\mu)(r)\right|
 \leq C_n\min(c,1)
 \begin{cases}
 \sqrt{G_3} & (\ell=3),\\
 \sqrt{G_\ell/\max(\gamma,G_\ell^{1/\ell})} & (\ell\geq4).
 \end{cases}
\]
By \eqref{p7:min-atom-gaps}, $G_3\leq C_nG_n\rho^{3-n}$. For $\ell\geq4$, if $\rho=\gamma$, the quotient under the square root is at most $G_\ell/\gamma\leq C_nG_n\rho^{\ell-1-n}$. If $\rho=G_n^{1/n}$, it is at most
\[
 G_\ell^{1-1/\ell}\leq C_nG_n^{(\ell-1)/n}=C_nG_n\rho^{\ell-1-n}.
\]
Since $\ell-1-n\geq3-n$ for $\ell\geq4$ and $\rho\leq1$, this proves \eqref{p7:min-uniform-remainder} for $2\leq j<m$. For $j=0,1$ the assertion follows directly, and for $j=m$ it follows from \eqref{p7:min-top-rate}. The second estimate of \eqref{p7:min-top-rate} in dimension $\ell$, after rescaling, gives for $2\leq j\leq m$ (with $\ell=n$ if $j=m$)
\[
 |C_j^u(c)-C_j^*(c)|\leq C_n c e_\ell(u)^{(\ell-2)/(2\ell)}\sqrt{G_\ell}
 \leq C_n cG_n^{\ell/(2n)}
 \leq C_n(G_n\max(1,c^n))^{\ell/(2n)} .
\]
By homogeneity, we obtain \eqref{p7:min-hinge-upper} and \eqref{p7:min-uniform-remainder} for arbitrary $a_0$.

For a general germ $u$, we apply both estimates to $\max(u,bg)$ and let $b\to\infty$. Since $\eta_j^{\mu_b}\to\eta_j^\mu$ weakly, the integrals of the bounded continuous functions $(c-r)_+$ and $\min(c,r)$ converge for each fixed $c>0$. For $b>c\geq d$, \eqref{eq:local-cap-measures} gives $C_j^{\max(u,bg)}(c)=C_j^u(c)$, and for $c<d$ both sides vanish. Since $e_j(\max(u,bg))\to e_j(u)$ for $j<n$, the integrals of $\min(c,r)=c-(c-r)_+$ against $\sigma_j^{\max(u,bg)}$ converge as well. The atom of $\mu$ at $d$ is unchanged by truncation at $b>d$. Since $e_n(\max(u,bg))\to a_0$ and $L_n(\mu_b)\uparrow L_n(\mu)$, the right-hand sides converge even when $G_n=0$, by the bound $(G_n/a_0)^{3/(2n)}$ for the square root.

For $0<\theta<1$ use
\[
 r^\theta=\theta(1-\theta)\int_0^\infty\min(c,r)c^{\theta-2}\,dc .
\]
We integrate \eqref{p7:min-uniform-remainder} against $\theta(1-\theta)c^{\theta-2}\,dc$ on $(0,\infty)$ and apply Theorem~\ref{thm:intro-measures} to obtain \eqref{p7:min-uniform-profile} at $t=j+\theta$. For the integer orders take $0<c<d$ in \eqref{p7:min-uniform-remainder} and divide by $c$.

The integrals of $\min(c,r)$ for all $c>0$ determine a finite measure on $[d,\infty)$ since their right derivatives give its tails. Thus \eqref{p7:min-uniform-remainder} gives equality of the measures when $G_n=0$. For the sequence in the theorem, \eqref{p7:min-integer-gaps} gives convergence of the masses and first moments, hence tightness. By \eqref{p7:min-uniform-remainder} every weak limit equals $\eta_j^\mu$. Uniform convergence of the mixed masses follows from \eqref{p7:min-uniform-profile}.
\end{proof}

Suppose $\widehat e_n(u)=L_n(\mu)$ and let $A_b,Z_b$ be the functions in Lemma~\ref{p7:min-energy} for $\max(u,bg)$. Since $D_{\mu_b}\uparrow D_\mu$ locally uniformly by continuity, \eqref{p7:min-energy-est} gives $A_b(s),Z_b(s)\to W(s)$ in $L^m_{\rm loc}((d,\infty))$. For a nondecreasing function $f$,
\[
 \frac1h\int_{s-h}^s f(r)\,dr\leq f(s)\leq\frac1h\int_s^{s+h} f(r)\,dr.
\]
Applying these inequalities to $A_b,Z_b$ and using uniform continuity of $s\mapsto W(s)$ on compact subintervals of $(d,\infty)$ gives local uniform convergence.

\begin{example}\label{ex:first-measure-sharp}
In dimension three the exponent $1/2$ in \eqref{p7:min-uniform-remainder} and \eqref{p7:min-uniform-profile} is optimal. The same holds in every dimension $n\geq3$ if $\mu(\{d\})/\widehat e_n(u)^{1/n}$ is bounded below by a positive constant. The exponent in \eqref{p7:min-uniform-profile} remains optimal for a fixed $\mu$ and a fixed order $2+\theta$, $0<\theta<1$.
\end{example}
\begin{proof}
For $0\leq\tau<1/4$ and $x\in\R_+^n$ put
\[
 s=\sum_{i=1}^n x_i-3,\qquad y_1=x_1+s-1,\qquad y_2=x_2+s/2-1 .
\]
Let $u(\tau)=\varphi_{P(\tau)}$ be the toric indicator with diagram
\[
 P(\tau)=\{x\in\R_+^n:s\geq0,\ y_1\geq0,\ y_2\geq0,\ y_1+y_2\geq\tau\}.
\]
We have $d=3$ and $5\Delta\subset P(\tau)$. For $p=2,3$ with $p<n$, choose a $p$-plane as in the restriction property preceding Lemma~\ref{p7:min-energy}. We may take the graph of a linear map of norm less than one for the maximum norms, since these graphs form a nonempty open set. Transferring $\sum_{i>p}x_i$ to a coordinate of largest modulus among $z_1,\ldots,z_p$ leaves $s$ unchanged and can only increase $y_1,y_2$. This does not decrease the expression in the supremum defining the indicator. Thus in these coordinates the restriction is the indicator of $P(\tau)\cap\{x_{p+1}=\cdots=x_n=0\}$.

On the two-dimensional section we have $y_1+y_2=1+5s/2$. The compact edges join the successive vertices
\[
 (0,4),\quad (1,2),\quad (2,1),\quad (5,0).
\]
Their levels are $4,3,5$, respectively. The first two edges project onto intervals of length one on the $x_1$-axis and the last onto an interval of length one on the $x_2$-axis. By the mixed facet formula in Section~\ref{sec:facet-formula},
\[
 \sigma_1^{u(\tau)}=\mu=\delta_3+\delta_4+\delta_5,\qquad e_2(u(\tau))=12.
\]
For $\tau=0$ the sections of $P(0)$ by $\sum_i x_i=3+s$, $s\geq0$, are translated simplices of size
\[
 W(3+s)=3+s-(1-s)_+-(1-s/2)_+ .
\]
Integrating the projected volumes of the complementary sections and using \eqref{p7:min-masses}, we get
\[
 e_n(u(0))=3^n+n\int_0^\infty\big((3+s)^{n-1}-W(3+s)^{n-1}\big)\,ds=L_n(\mu).
\]
By Theorem~\ref{thm:first-measure-stability}, $\sigma_2^{u(0)}=\eta_2^\mu$.

On the three-dimensional section the inward normals to $s=0$, $y_1=0$, $y_2=0$ and $y_1+y_2=\tau$ are proportional to
\[
 (1,1,1),\qquad (2,1,1),\qquad (1,3,1),\qquad (5,5,3),
\]
respectively. The last coordinate of each normal is minimal. Thus the mass at each level is twice the area of the face projected onto the $(x_1,x_2)$-plane. The triangle removed from $s=0$ has area $\tau^2/2$. On $y_1=0$ we have $x_1=1-s$ and on $y_2=0$ we have $x_2=1-s/2$, $y_1\geq(s-1)_+$. The losses of mass on these two faces are therefore
\[
 2\int_0^1\tau\,ds=2\tau,\qquad
 \int_0^2\big(\tau-(s-1)_+\big)_+\,ds=\tau+\frac{\tau^2}{2}.
\]
The new face has level $(13+2\tau)/3$. Since the total mass is $12$, we obtain
\[
 \sigma_2^{u(\tau)}-\eta_2^\mu
 =\left(3\tau+\frac32\tau^2\right)\delta_{(13+2\tau)/3}
 -\tau^2\delta_3-2\tau\delta_4-\left(\tau+\frac{\tau^2}2\right)\delta_5.
\]
Taking $c=13/3$, we obtain
\[
 \int_{[3,\infty)}\min(13/3,r)\,d(\sigma_2^{u(\tau)}-\eta_2^\mu)(r)
 =\frac{2\tau}{3}(1+2\tau).
\]
For $0<\theta<1$ we also have
\[
 e_{2+\theta}(u(\tau))-F_\mu(2+\theta)
 =\bigl(3(13/3)^\theta-2\cdot4^\theta-5^\theta\bigr)\tau+O_\theta(\tau^2).
\]
The coefficient of $\tau$ is positive by strict concavity of $r^\theta$, since $13/3=(4+4+5)/3$.

On $P(0)\setminus P(\tau)$ we have $y_1+y_2<\tau$ and
\[
 0\leq s\leq1+y_1,\qquad \sum_{i=3}^n x_i=1+5s/2-y_1-y_2 .
\]
Indeed, $x_1\geq0$ gives $s\leq1+y_1<2$, so $x_2>0$. The change from $(x_1,x_2,x_3)$ to $(y_1,y_2,s)$ has Jacobian one. The simplex in the remaining coordinates has volume $(1+5s/2-y_1-y_2)^{n-3}/(n-3)!$ for $n>3$. Since $1-\tau\leq1+5s/2-y_1-y_2\leq5$ and $1\leq1+y_1\leq1+\tau$, the mass difference $e_n(u(\tau))-L_n(\mu)$ is comparable to the area $\tau^2/2$ of the triangle $y_1,y_2\geq0$, $y_1+y_2<\tau$. For $n=3$ we have
\[
 e_3(u(\tau))-L_3(\mu)=6\int_0^\tau(\tau-y_1)(1+y_1)\,dy_1=3\tau^2+\tau^3.
\]
Thus $\mu(\{3\})/e_n(u(\tau))^{1/n}$ stays bounded away from zero. The two preceding tests prove the assertions.
\end{proof}

\subsection{Measures of finite support}\label{sec:finite-model}
\phantomsection\label{notation:finitemodel}%
Let $n\geq3$, $d>0$, $0<a_1<\cdots<a_k=H$ and $\beta_i>0$ with $\gamma=d-\sum_{i=1}^k \beta_i\geq0$. Let $\mu=\gamma\delta_d+\sum_{i=1}^k \beta_i\delta_{d+a_i}$. For $x\geq0$ put $\alpha_i(x)=\beta_i(1-x/a_i)_+$. Then
\[
 D_\mu(d+x)=\sum_i\alpha_i(x),\quad B_\mu(d+x)=\max_i\alpha_i(x),\quad
 w_\mu(x)=W(d+x)=d+x-\sum_i\alpha_i(x).
\]
For this choice of $\mu$, formula \eqref{p7:min-rows} gives
\begin{equation}\label{eq:fixed-profile-slope-rows}
 \eta_0^\mu=\delta_d,\qquad
 \eta_j^\mu=\gamma^j\delta_d+
 \sum_{i=1}^k\frac{j\beta_i}{a_i}
       \left(\int_{0}^{a_i}w_\mu(x)^{j-1}\,dx\right)\delta_{d+a_i},
 \quad1\leq j<n.
\end{equation}

Let $f_1,\ldots,f_k$ be pairwise nonproportional linear forms on $\C^n$ with $\|f_i\|=1$. Put
\begin{equation}\label{intro:pencil}
 \varphi_x=w_\mu(x)g+\sum_i\alpha_i(x)\log|f_i|\quad(0\leq x\leq H),\qquad
 v=\max_{0\leq y\leq H}\varphi_y .
\end{equation}
We omit terms with zero coefficients. To prove $\sigma_j^v=\eta_j^\mu$ for $0\leq j<n$, we first show that
\begin{equation}\label{eq:arrangement-envelope}
 P(v,(d+x)g)=\max_{x\leq y\leq H}\varphi_y,\qquad 0\leq x\leq H .
\end{equation}
Fix $z\ne0$. The function $y\mapsto\varphi_y(z)$ is finite precisely when $y\geq a_i$ for every $i$ with $f_i(z)=0$. On the interval where it is finite, it is affine between consecutive points of $\{0,a_1,\ldots,a_k\}$. Thus the maximum on $[x,H]$ is attained at $x$ or at some $a_i>x$. At zero all the functions are $-\infty$. Both maxima in \eqref{intro:pencil} and \eqref{eq:arrangement-envelope} are therefore maxima of finitely many psh functions.

On the unit ball $(d+H)g\leq v\leq d\cdot g$ and $e_1(v)=d$ by restriction to a general line. For $y\geq x$ we have $\varphi_y\leq\min(v,(d+x)g)$. This gives one inequality in \eqref{eq:arrangement-envelope}, with equality for $x=H$.

For the converse fix $z$ in the unit ball off the hyperplanes. By circularity of the envelope,
\[
 t\longmapsto P(v,(d+x)g)(e^tz)-(d+x)t
\]
is convex and bounded above by $(d+x)g(z)$ on $(-\infty,-g(z))$, hence nondecreasing. If the maximum defining $v(z)$ is attained at some $y\geq x$, the assertion follows from $P(v,(d+x)g)\leq v$.

Otherwise, at $t=0$ the maximum of $\varphi_y(e^tz)$ on $[0,x]$ is larger than that on $[x,H]$. At $t=-g(z)$ the first maximum is at most the second since $\varphi_y$ is nondecreasing in $y$ on the unit sphere. Both maxima are continuous in $t$, so they agree for some $0<t\leq-g(z)$. Since $\varphi_y(e^tz)$ is concave in $y$, the maximum is then attained at $x$. By monotonicity,
\[
 P(v,(d+x)g)(z)\leq v(e^tz)-(d+x)t=\varphi_x(z),
\]
where we take the left limit if $t=-g(z)$. This proves \eqref{eq:arrangement-envelope} off the hyperplanes, hence everywhere by plurisubharmonicity.

For $x<H$ let $a_i$ be the least height greater than $x$. Since $\varphi_{a_q}\leq(d+a_i)g$ for $q\geq i$, \eqref{eq:arrangement-envelope} gives
\[
 \max(P(v,(d+x)g),(d+a_i)g)=\max(\varphi_x,(d+a_i)g).
\]
The function $\varphi_x$ is logarithmically homogeneous of degree $d+x$. Off the hyperplanes with $\alpha_i(x)>0$ its angular current is $w_\mu(x)\omega$. By \eqref{eq:local-least-atoms} and Theorem~\ref{thm:angular-cap},
\[
 \gamma_j(P(v,(d+x)g))=\gamma_j(\varphi_x)=w_\mu(x)^j,\qquad 0\leq j<n .
\]
Lemma~\ref{roof:variation} now gives
\begin{equation}\label{model:top}
 e_n(v)=(d+H)^n-n\int_0^H w_\mu(x)^{n-1}\,dx=L_n(\mu).
\end{equation}
Formula \eqref{model:top} also holds in dimension two and when some heights coincide. In the formula for $B_\mu$, the weights at each common height must first be added.

Fix $c>0$. By \eqref{p1:linear} we may compute $e_2(\max(v,(d+c)g))$ on a general two-plane. The restrictions of the $f_i$ have distinct zeros on the projective line. Near the zero of $f_i$ the functions $\log|f_j|-g$ are bounded for $j\ne i$. Taking the maximum first on $[0,a_i]$ and then on $[a_i,H]$, we get
\[
 v=d\cdot g+\max\big(\beta_i(\log|f_i|-g),a_i g\big)+O(1).
\]
Away from these neighborhoods $v=d\cdot g+O(1)$. Thus on this plane $\max(v,(d+c)g)$ agrees up to a bounded term with the germ obtained by replacing each $a_i$ by $\min(a_i,c)$. By \eqref{model:top} in dimension two,
\[
 e_2(\max(v,(d+c)g))=d^2+\sum_i\beta_i\min(a_i,c)
 =\int_{[d,\infty)}\min(r,d+c)\,d\mu(r).
\]
Since $e_1(\max(v,(d+c)g))=d$, \eqref{gap:rec1} gives $\sigma_1^v=\mu$. By \eqref{model:top} and the logarithmic bounds, $\widehat e_n(v)=e_n(v)=L_n(\mu)$. Theorem~\ref{thm:first-measure-stability} gives $\sigma_j^v=\eta_j^\mu$ as in \eqref{eq:fixed-profile-slope-rows}.

\subsection{Realization by logarithmic potentials}

\begin{lemma}\label{p7:logarithmic-substitution}
Let $\rho$ be a probability measure on a compact set $K\subset[0,1/4]$ such that its logarithmic potential is $-\infty$ at every point of $K$. Put
\[
 u(z_1,z_2)=\int_K\log|z_1-\lambda z_2|\,d\rho(\lambda).
\]
Let $F_1,\ldots,F_n$ be finite maxima of linear forms with nonnegative coefficients on the negative orthant. Assume that $F_j(\log|z_1|,\ldots,\log|z_n|)$ have two-sided positive logarithmic bounds near zero. Then replacing $\log|z_1|$ by $u$ in these functions does not change their mixed mass.
\end{lemma}

\begin{proof}
Put $\boldsymbol\varphi=(u,\log|z_2|,\ldots,\log|z_n|)$ and $v=\max_i \varphi_i$. The estimates $|z_1-\lambda z_2|\leq |z_1|+|z_2|/4$ and $|z_1-\lambda z_2|\geq 3|z_1|/4$ for $|z_1|\geq |z_2|$ give $v=g+O(1)$. By homogeneity, the bounds on $F_j$ in logarithmic coordinates hold with suitable constant multiples of $\max_i x_i$ on the whole negative orthant. The functions $F_j(\boldsymbol\varphi)$ are psh with isolated logarithmic singularities.

The function $u$ is pluriharmonic off the union of the hyperplanes $z_1=\lambda z_2$, $\lambda\in K$, and is $-\infty$ on this union. Fix $z_2$ and take differentials in $z_1$. For $f\in C_c^\infty(\R)$ the form
\[
 \left(\int_{-\infty}^{u}f(t)\,dt\right)d^cu
\]
vanishes near the poles and extends smoothly by zero. Its differential is $f(u)\,du\wedge d^cu$. The Riesz measure of $u(\cdot,z_2)$ is the image of $\rho$ under $\lambda\mapsto\lambda z_2$, so the integral of $d^cu$ over any sufficiently large circle is one. Since $u=\log|z_1|+o(1)$ at infinity, Stokes' formula gives
\[
 \int_{\C} f(u)\,du\wedge d^cu=\int_{\R}f(t)\,dt .
\]
The derivatives of $u$ in $z_2$ give zero after wedging with $d\varphi_2\wedge d^c\varphi_2$. By Fubini's theorem, off the pole sets,
\begin{equation}\label{p7:substitution-jac}
 \boldsymbol\varphi_*\left(\bigwedge_{i=1}^n (d\varphi_i\wedge d^c\varphi_i)\right)=dx_1\cdots dx_n .
\end{equation}

For $N\geq2$ convolve $\max(F_j,-N)$ with a smooth radial probability kernel rescaled from the unit ball to radius $1/N$. These functions decrease to $F_j$ since the truncations decrease, spherical means of convex functions increase with the radius and the Lipschitz bounds give an error $O(1/N)$.

On $\{\max_i x_i<-1\}$, for each $N$ the regularizations are independent of $x_q$ for $x_q$ sufficiently negative. Indeed, every form involving $x_q$ is then below $-N$ even after translation. Thus the compositions extend smoothly across the poles and decrease there to $F_j(\boldsymbol\varphi)$ since only forms omitting the infinite coordinates contribute. Near a pole their mixed top product vanishes since at most $n-1$ pluriharmonic coordinates occur.

Elsewhere the chain rule expresses the mixed top product as a function of $\boldsymbol\varphi$ times the volume form in \eqref{p7:substitution-jac}. Writing $F_j$ for the regularized functions, we have
\[
 dd^c F_j(\boldsymbol\varphi)=\sum_{r,t=1}^n
 \frac{\partial^2 F_j}{\partial x_r\partial x_t}(\boldsymbol\varphi)\,d\varphi_r\wedge d^c\varphi_t.
\]
The expansion gives the same polynomial in the Hessians in both cases. Thus the integrals of the mixed measures against any continuous cutoff of $v$ supported in $\{v<-2\}$ and constant near $-\infty$ agree with the ordinary logarithmic integrals with the corresponding cutoff. The sets used are relatively compact, by the bounds for $v$.

The function $v$ is continuous outside the origin and tends to $-\infty$ at zero, by upper semicontinuity at the poles and smoothness elsewhere. Letting $N\to\infty$, we apply continuity of mixed products under decreasing limits with isolated singularities \cite[Corollary~2.3]{De93}. Finally take cutoffs decreasing to the characteristic function of $\{0\}$. This proves the assertion.
\end{proof}

\begin{lemma}\label{p7:grouped-model}
In \eqref{intro:pencil} one may replace the functions $\log|f_i|$ by
\[
 u_i=\int_{K_i}\log|z_1-\lambda z_2|\,d\rho_i(\lambda)
\]
where each probability measure $\rho_i$ satisfies Lemma~\ref{p7:logarithmic-substitution} and the $K_i$ are pairwise disjoint. The resulting germ has the same integer mixed masses with $g$ at every radial cutoff as the original arrangement.
\end{lemma}
\begin{proof}
Put $\phi=\log\max(|z_1|,|z_2|)$. In \eqref{intro:pencil} replace all $\log|f_i|$ by $\phi$ to obtain $v_0$. Replacing the $i$th copy of $\phi$ by $u_i$ gives $v_i$, and making all these replacements gives $v$. We may use $\log\max_j|z_j|$ for $g$ up to bounded terms. On the projective line take pairwise disjoint neighborhoods of the $K_i$. Off $\{z_1=z_2=0\}$ all $u_i-\phi$ are uniformly bounded above and all but at most one are uniformly bounded below. Since the coefficients in the maxima are bounded, we have
\begin{equation}\label{p7:substitution-split}
 v+(k-1)v_0=\sum_i v_i+O(1),\qquad
 \max(v_i,v_q)=v_0+O(1)\quad(i\ne q).
\end{equation}
On $\{z_1=z_2=0\}\setminus\{0\}$ only terms with $\sum_i\alpha_i(x)=0$ are finite, so the values agree. The same argument applies after taking the maximum of each germ with $cg$ for $c>d$.

For any $1\leq j\leq n$ we get
\begin{equation}\label{p7:substitution-masssplit}
 e_j(v)=e_j(v_0)+\sum_i\bigl(e_j(v_i)-e_j(v_0)\bigr).
\end{equation}
Indeed, in the multilinear expansion given by \eqref{p7:substitution-split}, every term containing $v_i-v_0$ and $v_q-v_0$ with $i\ne q$ vanishes by the second identity and \eqref{mass:blocki}. The same holds for the common cutoffs.

Since $\phi=\max(u_i,\log|z_2|)+O(1)$, both $v_i$ and the radial factors are, modulo bounded terms, maxima of linear forms in $u_i,\log|z_2|,\ldots,\log|z_n|$ with nonnegative coefficients. By Lemma~\ref{p7:logarithmic-substitution} their mixed masses are unchanged when $\rho_i$ is replaced by a Dirac measure at a point of $K_i$. Applying \eqref{p7:substitution-masssplit} again gives the integer masses of \eqref{intro:pencil} for pairwise nonproportional linear forms, also at every cutoff. Corollary~\ref{gap:rec} gives equality of the representing measures.
\end{proof}

\begin{proof}[Completion of the proof of Theorem~\ref{p7:first-measure-realization}]\phantomsection\label{pr:D}%
Assume that $\int_{[d,\infty)}r^{n-1}\,d\mu(r)<\infty$. If $\gamma=d$, take $v=d\cdot g$. Suppose now that $\gamma<d$. For each integer $j\geq1$ partition $(d,d+j]$ into intervals of length $2^{-j}$, open on the left and closed on the right, and adjoin $(d+j,\infty)$. These finite partitions refine one another. For each interval $I$ of positive mass at level $j$ choose a closed interval $J_I\subset[0,1/4]$ with
\[
 0<|J_I|\leq\exp\bigl(-j(d-\gamma)/\mu(I)\bigr).
\]
Choose them inductively, disjoint at each level and with $J_{I'}\subset J_I$ if $I'\subset I$. Let $K$ be the intersection over all levels of the unions of these intervals.

For $\mu$-almost every $r>d$, the interval of each partition containing $r$ has positive mass. The corresponding $J_I$ are nested and have length at most $e^{-j}$ at level $j$. Associate to $r$ their unique common point. This map is Borel on a set of full measure since it is the limit of the left endpoints. Let $\kappa$ be the image of $\mu|_{(d,\infty)}/(d-\gamma)$ under this map. Then $\kappa(J_I)=\mu(I)/(d-\gamma)$. For $\lambda\in K$ and the unique $J_I$ at level $j$ containing it,
\[
 \int_{J_I}\log|\lambda-\zeta|\,d\kappa(\zeta)\leq\kappa(J_I)\log|J_I|\leq-j.
\]
Since $K\subset[0,1/4]$, the logarithmic potential of $\kappa$ is $-\infty$ on $K$. The same property holds for the normalized restriction of $\kappa$ to each $J_I$, by considering the intervals contained in $J_I$ at subsequent steps.

For $b>d$ put $r_{j,b}=\min(b,\sup I)$ on $K\cap J_I$ at level $j$, with $\sup I=+\infty$ on the last interval. On the punctured unit ball put
\[
 v_{j,b}(z)=\max_{d\leq s\leq b}\left\{sg(z)+(d-\gamma)\int_K
 \vartheta_s(r_{j,b}(\lambda))\log\frac{|z_1-\lambda z_2|}{2\|z\|}\,d\kappa(\lambda)\right\}.
\]
We omit terms with zero coefficient. The logarithm is nonpositive, so $bg\leq v_{j,b}\leq d\cdot g$. For each height the normalized restriction of $\kappa$ to its level set has potential $-\infty$ there. The maximum is attained at $d$ or at a height $r_{j,b}$ as in Section~\ref{sec:finite-model}. The factor $2$ changes the germ by a bounded term. By Lemma~\ref{p7:grouped-model} and \eqref{model:top},
\[
 \sigma_1^{v_{j,b}}=\gamma\delta_d+(d-\gamma)(r_{j,b})_*\kappa,\qquad
 e_n(v_{j,b})=L_n(\sigma_1^{v_{j,b}}).
\]

\setlength{\abovedisplayskip}{7.5734pt plus 2pt minus 3pt}
\setlength{\belowdisplayskip}{\abovedisplayskip}
For $k\geq j\geq b-d$ both $r_{j,b}$ and $r_{k,b}$ are $b$ on the last interval at level $j$, and all other intervals have length $2^{-j}$. Hence
\[
 0\leq r_{j,b}-r_{k,b}\leq2^{-j},\qquad
 v_{j,b}\leq v_{k,b}\leq v_{j,b}-2^{-j}g .
\]
Indeed, $\vartheta_s$ is nondecreasing in the height. For the upper bound compare the term at $s$ for $v_{k,b}$ with that at $\min(s+2^{-j},b)$ for $v_{j,b}$. Since $r_{k,b}\leq r_{j,b}\leq r_{k,b}+2^{-j}$ and $r_{j,b}\leq b$, we have pointwise on $K$
\[
 \vartheta_{\min(s+2^{-j},b)}(r_{j,b})
 \leq\vartheta_s(r_{k,b}).
\]
The assertion follows since the logarithm is nonpositive.

Hence $v_{j,b}$ converges locally uniformly off zero to a circular psh function $v(b)$, extended by $-\infty$ at zero. Since $v_{j,b}\leq v(b)\leq(1-2^{-j}/d)v_{j,b}$ for large $j$, comparison and Section~\ref{sec:mixed-mass-metrics} give
\[
 d_{\MAzero}(v_{j,b},v(b))^n=e_n(v_{j,b})-e_n(v(b))\longrightarrow0.
\]
For $\mu$-almost every $r>d$ the corresponding height $r_{j,b}$ tends to $\min(b,r)>d$. Since the atom at $d$ is fixed, bounded convergence with respect to $\kappa$ applied to bounded continuous functions of the heights and to $\vartheta_s$ gives $\sigma_1^{v_{j,b}}\to\mu_b$ weakly and $D_{\sigma_1^{v_{j,b}}}(s)\to D_{\mu_b}(s)$ for $s\geq d$. By Corollary~\ref{metric:mixed-tests}, $\sigma_1^{v(b)}=\mu_b$. Dominated convergence in \eqref{p7:min-masses} on $[d,b]$ gives $e_n(v(b))=L_n(\mu_b)$.

If $b'>b$, then $r_{j,b'}\geq r_{j,b}$, so the terms with $s\leq b$ decrease. Those with $s>b$ are at most $bg\leq v_{j,b}$. Thus $v(b')\leq v(b)$ and
\[
 d_{\MAzero}(v(b'),v(b))^n=L_n(\mu_{b'})-L_n(\mu_b).
\]
Since $L_n(\mu_b)\uparrow L_n(\mu)<\infty$, the classes of $v(b)$, $b\in\mathbb N$, $b>d$, form a Cauchy sequence. By Theorem~\ref{metric:complete} the limit has $R=0$ and mass $L_n(\mu)$. Its representative $v$ on the unit ball given by Theorem~\ref{thm:atomic-representative} is circular by uniqueness, since scalar rotations act isometrically and fix each $v(b)$. By Corollary~\ref{metric:mixed-tests}, $\sigma_1^v$ is the weak limit of $\mu_b$, hence equals $\mu$. As $R(v)=0$ and $e_n(v)=L_n(\mu)$, Theorem~\ref{thm:first-measure-stability} gives $\sigma_j^v=\eta_j^\mu$ for $0\leq j<n$. Recall the identities proved after \eqref{eq:eta-hinge},
\begin{equation}\label{p7:min-moments}
 \int_{[d,\infty)} d\eta_j^\mu=L_j(\mu),\qquad \int_{[d,\infty)} r\,d\eta_j^\mu(r)=L_{j+1}(\mu)\qquad(0\leq j<n).
\end{equation}
Conversely, suppose that $\sigma_j^u=\eta_j^\mu$ for $0\leq j<n$. By the first moment identity for $\sigma_{n-1}^u$ and \eqref{p7:min-moments}, we have $\widehat e_n(u)=L_n(\mu)$. Since $e_n(u)=\widehat e_n(u)+R(u)$, we obtain
\[ e_n(u)=L_n(\mu)\quad\Longleftrightarrow\quad \sigma_j^u=\eta_j^\mu\ (0\leq j<n),\quad R(u)=0. \]
\end{proof}

\section{Linear systems of initial forms on the first blow-up}\label{sec:extremal-leading-system}

We use the fixed and \hyperref[notation:mobile-part]{moving parts} of the linear system of initial forms as in Section~\ref{notation:mobile-part}. For logarithmically bounded psh germs $u$ with $e_1(u)>0$ and $\gamma_{n-1}(u)=\gamma_1(u)^{n-1}$, we estimate divisorial valuations and weighted thresholds by means of \eqref{projective}, \eqref{eq:mixed-angular-leading} and analytic approximations preserving the Lelong number.

\subsection{Two integrability estimates in dimension two}\label{tc:plane}

\begin{lemma}\label{tc:surface}
\setlength{\belowdisplayshortskip}{2.58pt plus 1pt minus 1pt}
\setlength{\abovedisplayskip}{5pt plus 2pt minus 3pt}
\setlength{\belowdisplayskip}{\abovedisplayskip}
Let $u$ be a psh germ at $0\in\mathbb C^2$ with $\widehat e_2(u)<\infty$ and let $L$ be a nonzero linear form. Then
\begin{equation}\label{tc:volume}
 \frac1{c_t(u)}\leq\frac{\sqrt{\widehat e_2(u)}}{2\sqrt{1+t}}\qquad(t\geq0).
\end{equation}
For $0\leq a<1$ and $b>0$ we have
\begin{equation}\label{tc:mobile}
 b^2\widehat e_2(u)<4(1-a)\quad\Longrightarrow\quad
               |L|^{-2a}e^{-2bu}\in L^1_{\rm loc}(0).
\end{equation}
\end{lemma}
\begin{proof}
Lemma~\ref{lem:scalar-threshold} gives \eqref{tc:volume}. To prove \eqref{tc:mobile}, we may assume that $L=z_1$ up to a constant. Choose $0<r<1-a$ so close to $1-a$ that $b^2\widehat e_2(u)<4r(r+a)$. Then $b/r<c_{a/r}(u)$ by \eqref{tc:volume}. Since $\|z\|\geq|z_2|$,
\[
 |z_1|^{-2a}e^{-2bu}
 \leq\big(\|z\|^{2a/r}e^{-2bu/r}\big)^r |z_1z_2|^{-2a}.
\]
As $a<1-r$, we have $|z_1z_2|^{-2a}\in L^{1/(1-r)}_{\rm loc}(0)$. H\"older's inequality gives \eqref{tc:mobile}.
\end{proof}

\subsection{Analytic approximation preserving the Lelong number}

Let $n\geq2,\ m=n-1$. We use the direction charts $\pi(w,y)=(w,wy)$ and their coordinate permutations. Their real Jacobian is $|w|^{2m}$. For $\nu=\ord_E/\ord_E(\m)$ as in Section~\ref{sec:dg-flag}, choose $w=z_i$ with $\ord_E z_i=\ord_E(\m)$. The quotients $(z_j\circ\rho)/(z_i\circ\rho)$ are holomorphic near a general point of $E$. Thus $\pi^{-1}\circ\rho$ extends holomorphically there and the chain rule gives
\begin{equation}\label{eq:blowup-jacobian}
 \ord_E\operatorname{Jac}\rho
 =\ord_E\operatorname{Jac}(\pi^{-1}\circ\rho)+m\ord_E(\m).
\end{equation}

\begin{lemma}\label{lem:exact-order-approx}
Let $u\in\mathcal E_{\rm loc}$ and let $s=e_1(u)$ be a positive integer. For integers $j>k\geq1$ put
\[
 \psi=(j-k)u+(ks+m)g,\qquad I_j=\mathcal J(\psi)_0,\qquad u^{(j)}=\frac1j\log|I_j|.
\]
Then $I_j$ is $\m$-primary, $\ord_0 I_j=js$, $u\leq u^{(j)}+O(1)$ and
\begin{equation}\label{eq:exact-order-approx}
 0\leq\nu(u)-\nu(u^{(j)})
 \leq\frac{k(\nu(u)-s)+A_{\C^n}(\nu)-m}{j}
\end{equation}
for every such $\nu$.
\end{lemma}

\begin{proof}
Since $\widehat e_n(u)\leq e_n(u)<\infty$, Lemma~\ref{lem:scalar-threshold} gives $c_t(u)\to\infty$ as $t\to\infty$. Choose an integer $N>ks+m$ with $c_{N-ks-m}(u)>j-k$. Then $\|z\|^{2N}e^{-2\psi}$ is integrable near zero, so $\m^N\subset I_j$. Since $\psi\leq(js+m)g+O(1)$, polar integration gives $\ord_0 f>js-1$ for $0\ne f\in I_j$. Hence $\ord_0 I_j\geq js$.

Let $B=B(0,r)$ be so small that $u$ is defined on $3B$. We claim that
\begin{equation}\label{eq:approx-generation-vanishing}
 \sup\left\{|f(z)|:f\in\mathcal O(B),\
     \int_B |f|^2 e^{-2\psi}\,dV_{2n}\leq1\right\}
 \geq C^{-1}\exp\big((j-k)u(z)+ks\,g(z)\big)
\end{equation}
near zero, with $C>0$ independent of $z$. We may assume $z\ne0$ and $u(z)>-\infty$. Choose unitary coordinates $(w,z')$ in which $z=(w_0,0)$. On $\{|w|<r,\ \|y\|<2\}$ put
\[
 \varphi=\psi\circ\pi-(js+m)\log|w|.
\]
Since $\psi\leq(js+m)g+O(1)$, $\varphi$ extends plurisubharmonically across $w=0$. By the point extension estimate \cite{OT87,De92} on this product there is a holomorphic function $G$ such that
\[
 |G(w_0,0)|=e^{\varphi(w_0,0)},\qquad
 \int_{\{|w|<r,\ \|y\|<2\}}|G|^2e^{-2\varphi}\,dV_{2n}=O(1)
\]
uniformly for $z$ near zero. As $|w|^{2js}|w|^{2m}e^{-2\psi\circ\pi}=e^{-2\varphi}$, the change of variables $z'=wy$ gives
\[
 \int_{B\cap\{\|z'\|<|w|\}}|w^{js}G(w,z'/w)|^2e^{-2\psi}\,dV_{2n}=O(1).
\]
Let $\chi$ be a smooth function of $y$ equal to one for $\|y\|\leq1/2$ and zero for $\|y\|\geq1$. On $B\cap\{w\ne0\}$ we solve
\[
 \bar\partial H=w^{js}G(w,z'/w)\,\bar\partial[\chi(z'/w)]
\]
with the weight $\widetilde\psi=(j-k)u+ks\,g+m\log\|z'\|+\|z\|^2$. The right hand side, extended by zero outside $\|z'\|<|w|$, is $\bar\partial$-closed since it is the $\bar\partial$ of the cutoff product. On the support of $\bar\partial\chi$ we have $\widetilde\psi=\psi+O(1)$. Since $\chi$ depends only on the direction, $i\partial\chi\wedge\bar\partial\chi\leq C\,i\partial\bar\partial g$. Keeping the smooth term $ks\,g$ fixed, we regularize the other psh terms by convolution on a pseudoconvex exhaustion. The squared norm of $\bar\partial\chi$ with respect to the inverse complex Hessian is at most $C/(ks)$. Hence the $L^2$ estimate for $\bar\partial$ \cite{Ho65} and weak compactness give
\[
 \int_{B\cap\{w\ne0\}}|H|^2e^{-2\widetilde\psi}\,dV_{2n}=O(1).
\]
The function $f=\chi(z'/w)w^{js}G(w,z'/w)-H$ is holomorphic for $w\ne0$, the first term being zero outside the cone. Since $\widetilde\psi\leq\psi+O(1)$, $f$ extends across $w=0$ by square integrability and $\int_B|f|^2e^{-2\psi}\,dV_{2n}=O(1)$. Near $(w_0,0)$, $H$ is holomorphic and $|H|^2\|z'\|^{-2m}$ is integrable. Thus $H(w_0,0)=0$. It follows that
\[
 |f(z)|=|w_0|^{js}|G(w_0,0)|=e^{\psi(z)-mg(z)}
 =e^{(j-k)u(z)+ks\,g(z)}.
\]
Dividing $f$ by a uniform constant gives \eqref{eq:approx-generation-vanishing}.

For each $f$ in \eqref{eq:approx-generation-vanishing}, the Taylor polynomial of order $N-1$ belongs to $I_j$ since $\m^N\subset I_j$. As $\psi$ is bounded above near zero, Cauchy's inequalities give uniform bounds for the coefficients in a fixed basis of the polynomials of degree $<N$ in $I_j$. The remainder is uniformly $O(\|z\|^N)=O(|I_j|)$. Hence
\[
 \log|I_j|\geq(j-k)u+ks\,g+O(1)\geq ju+O(1).
\]
Thus $\ord_0 I_j\leq js$, proving equality. Choose a generator $f$ of $I_j$ with $\nu(f)=j\nu(u^{(j)})$. On the coordinate tubes of Section~\ref{sec:dg-flag} we have $|f(z)|\asymp\|z\|^{\nu(f)}$ after shrinking the tangential polydisc so that the leading coefficient of $f\circ\rho$ does not vanish. Integrating $|f|^2e^{-2\psi}$ on these tubes gives
\[
 j\nu(u^{(j)})+A_{\C^n}(\nu)\geq\nu(\psi)=(j-k)\nu(u)+ks+m .
\]
Together with $u\leq u^{(j)}+O(1)$ this proves \eqref{eq:exact-order-approx}. By \eqref{eq:blowup-jacobian}, $A_{\C^n}(\nu)-m$ is the log discrepancy in the direction chart.
\end{proof}

\subsection{An estimate for the moving part}

Let $m=n-1\geq2$ and fix $x\in\mathbb P^m$. In unitary coordinates with $x=[0:\cdots:0:1]$ put
\[
 h_x=\max\big(\log\|(z_1,\ldots,z_m)\|,2g\big),\qquad
 B_x(u,v)=\mathcal B(u,v,h_x^{[m-2]})
\]
for psh germs $u,v$ at $0$ with positive Lelong numbers. On every projective $i$-plane not containing $x$, projection from $x$ is a linear embedding. By \eqref{projective} and averaging, $\gamma_i(h_x)=1$ for $0\leq i<m$. We have
\begin{equation}\label{test:point}
 B_x(u,g)=\gamma_1(u).
\end{equation}
For $m=2$ this follows from the definition of $B_x$. For $m>2$ apply \eqref{mixed:kernel} in degree $m-1$ with one factor $g$ fixed, successively replacing each $h_x$ by $g$.
\begin{lemma}\label{rm:max}
Let $u,v$ be psh germs at $0$ with positive Lelong numbers. Put $w=\max(u,v)$. Then
\[
 B_x(w-u,w-v)=0.
\]
\end{lemma}
\begin{proof}
By the cutoff argument in Section~\ref{sec:least-polarization} we may replace $u,v$ by $\max(u,cg),\max(v,cg)$ with $c>\max(e_1(u),e_1(v))$. Their maximum is $\max(w,cg)$. Thus we may assume two-sided logarithmic bounds. Polarize as in the same section with the common sum $u+v+w+(m-2)h_x$. By \eqref{mass:blocki} both mixed masses with factors $w-u,w-v$ vanish before passage to the limit.
\end{proof}

Let $u$ be logarithmically bounded, with
\[
 s=e_1(u)>0,\qquad a=\gamma_1(u),\qquad
 \gamma_m(u)=a^m,\qquad \delta=s-a.
\]
Let $L$ be a linear form of norm one. We also write $L$ for the corresponding hyperplane. With $\psi_\alpha$ and $a_u(\alpha)=a_u^L(\alpha)$ as in Lemma~\ref{rt:linear}, put
\[
 b_L=\lim_{\alpha\downarrow0}\frac{a_u(\alpha)}{\alpha}.
\]
By mixed comparison $a_u$ is concave and $0\leq a_u(\alpha)\leq s\alpha$ since $(1+\alpha)g\leq\psi_\alpha\leq g$. Thus the limit exists.

Assume that $s$ is a positive integer. For $j\geq2$ take $I_j,u^{(j)}$ as in Lemma~\ref{lem:exact-order-approx} with $k=1$. Let $\mathcal S_j$ be the linear system on $\mathbb P^m$ spanned by the terms of degree $js$ of the generators of $I_j$. We divide degrees and orders by $j$ and write $\varphi_j=\log|\mathcal S_j|$ for $1/j$ times the logarithm of the norm of this tuple of forms. We use the same notation in local homogeneous coordinates. Thus $\mathcal S_j$ has degree $s$ and the coefficient $b_j(L)$ of $L$ in its fixed part is the least order of these forms along $L$ divided by $j$. We use the same convention for any positive integer denominator.

\begin{lemma}\label{rm:lines}
We have
\begin{equation}\label{rm:uniform}
 0\leq b_j(L)\leq b_L\leq\delta,\qquad
 \sup_L\big(b_L-b_j(L)\big)\longrightarrow0 .
\end{equation}
\end{lemma}
\begin{proof}
Take $L=z_1$. For $0<\alpha<1/(js)$ every monomial in the generators of $I_j$ has degree at least $js+\alpha jb_j(L)$ with respect to the weights $(1+\alpha,1,\ldots,1)$. Indeed, the terms of degree $js$ are divisible by $z_1^{jb_j(L)}$ and $js+\alpha jb_j(L)<js+1$. Since $u\leq u^{(j)}+O(1)$, Taylor expansion on the product of balls in Lemma~\ref{rt:linear} gives $\alpha b_j(L)\leq a_u(\alpha)$. Letting $\alpha\downarrow0$, we get $b_j(L)\leq b_L$.

Conversely, fix $\alpha>0$ and choose a generator $f$ with a monomial of degree $js$ whose exponent in $z_1$ is $jb_j(L)$. By Lemma~\ref{rt:linear}, on the product below we have
\[
 \psi=(j-1)u+(s+m)g\leq-\big(js+m+(j-1)a_u(\alpha)\big)T+o(T).
\]
Using this bound and the orthogonality of the Taylor monomials for Lebesgue measure, we obtain
\[
 \begin{aligned}
 C&\geq\int_{\{|z_1|\leq e^{-(1+\alpha)T},\,\|z'\|\leq e^{-T}\}} |f|^2 e^{-2\psi}\,dV_{2n}\\
 &\geq\exp\!\big(2T\big((j-1)a_u(\alpha)-j\alpha b_j(L)-1-\alpha\big)+o(T)\big).
 \end{aligned}
\]
Indeed, the integral is bounded since $f\in I_j$. For the lower bound we keep only the chosen monomial after rescaling the two balls. The volume contributes the factor $e^{-2(n+\alpha)T}$ and $n-m=1$. Letting $T\to\infty$, we get
\[
 b_j(L)\geq\frac{j-1}{j}\frac{a_u(\alpha)}{\alpha}-\frac{1+\alpha}{j\alpha}.
\]
Letting first $j\to\infty$ and then $\alpha\downarrow0$ gives $b_j(L)\to b_L$.

For any finite family of distinct hyperplanes, $\sum_L b_j(L)\leq s-\gamma_1(u^{(j)})\leq\delta$ by Section~\ref{notation:mobile-part} and Lemma~\ref{leastmono}. Thus $\sum_L b_L\leq\delta$ for each such family. For every $\varepsilon>0$ only finitely many $L$ have $b_L>\varepsilon$, proving \eqref{rm:uniform}.
\end{proof}

Fix $j$ and a hyperplane $L$. Put $b=b_j(L)$. For a rational number $0\leq t\leq s-b$ let
\[
 \varphi=(s-b-t)g+(b+t)\log|L|,\qquad
 w=\max(u,\varphi),\qquad w^{(j)}=\max(u^{(j)},\varphi).
\]
We omit terms with zero coefficients. All three germs have Lelong number $s$. By the argument following \eqref{projective},
\[
 \max(w^{(j)},cg)=\max(\varphi_j,\varphi,cg)+O(1)
 \qquad(s<c\leq s+1/j).
\]
Indeed, the terms of order greater than $js$ in the generators of $I_j$ are $O(\|z\|^{js+1})$. Thus by Section~\ref{sec:least-polarization} we may use $\max(\varphi_j,\varphi)$ in computing $B_x(w^{(j)},w^{(j)})$.

Clear denominators by taking products of the initial forms in $\mathcal S_j$ and, for $\varphi$, the appropriate power of $L$ times all monomials of the complementary degree. The weight of the combined system is $\max(\varphi_j,\varphi)+O(1)$. In scaled degrees the first system has fixed multiplicity $b$ along $L$ and the second has fixed divisor $(b+t)L$. Thus the fixed divisor is $bL$ and the moving part $\mathcal M$ has degree $s-b$.

For almost every projective plane $\Pi$ through $x$ the base locus of $\mathcal M|_\Pi$ is finite. Indeed, the base locus has codimension at least two. Away from $x$ the incidence projection to $\mathbb P^m$ is a submersion, so almost every such plane meets each smooth stratum of the base locus transversally there. Denote by $d\Pi$ the invariant probability measure on these planes. For $m=2$ we take the whole plane. On $\Pi$ we denote by $e_2(v,y)$ the mass of $(dd^cv)^2$ at $y$. Then
\begin{equation}\label{eq:angular-plane-mean}
 \int_{\Pi\ni x}\sum_{y\in\Pi}e_2\big((\log|\mathcal M|)|_\Pi,y\big)\,d\Pi
 =(s-b)^2-B_x(w^{(j)},w^{(j)}).
\end{equation}

Off $x$ the angular form of $h_x$ is the pullback of the Fubini--Study form by projection from $x$. Its $(m-2)$nd power is the average of the currents of integration over the planes through $x$, by unitary invariance on the target. The fixed divisor contributes no curvature off its support and the non-pluripolar product gives it no mass. Thus by \eqref{eq:mixed-angular-leading} and Fubini's theorem, $B_x(w^{(j)},w^{(j)})$ is the average of the integrals of $(dd^c((\log|\mathcal M|)|_\Pi))^2$ off the base points.

Including the atoms, the total mass on each such plane is $(s-b)^2$. In fact, for a local homogeneous representative $Z$ on $\Pi$ the weights
\[
 \max\big((\log|\mathcal M|)|_\Pi,(s-b)\log\|Z\|-k\big),\qquad k\to\infty,
\]
are locally bounded and have curvature in the class $(s-b)[\omega]$. Stokes' formula and continuity under decreasing limits with isolated poles give the assertion, hence \eqref{eq:angular-plane-mean}.

\begin{proposition}\label{rm:mobile}
For $b=b_j(L)$ and rational $0\leq t\leq s-b$ we have
\begin{equation}\label{rm:loss}
 (s-b)^2-B_x(w^{(j)},w^{(j)})\leq(s+a-b-t)(b_L-b)+t(\delta-b).
\end{equation}
\end{proposition}
\begin{proof}
If $b+t>0$, then for $\alpha>0$,
\[
 \max(w,(s+(b+t)\alpha)g)=\max\big(u,(s-b-t)g+(b+t)\psi_\alpha\big).
\]
By comparison in both arguments,
\[
 e_2\big(\max(w,(s+(b+t)\alpha)g)\big)
 \leq\MAzero(u,(s-b-t)g+(b+t)\psi_\alpha,g^{[n-2]})
 =s^2+(b+t)a_u(\alpha).
\]
Subtracting $s^2$, dividing by $(b+t)\alpha$ and letting $\alpha\downarrow0$, we get $\gamma_1(w)\geq s-b_L$ by \eqref{eq:local-cutoff-recurrence} and \eqref{p1:def}. For $b+t=0$ this follows from $w=sg+O(1)$.

The angular current of $\varphi$ is $(s-b-t)\omega+(b+t)[L]$. Thus $\gamma_i(\varphi)=(s-b-t)^i$ for $1\leq i\leq m$ by Theorem~\ref{thm:angular-cap}. Since $\gamma_m(u)=a^m$, \eqref{mixed:kernel} and \eqref{test:point} give $B_x(u,h)=a\gamma_1(h)$ and $B_x(\varphi,h)=(s-b-t)\gamma_1(h)$ for every psh germ $h$ of positive Lelong number. By \eqref{mixedmon} and Lemma~\ref{rm:max},
\begin{align*}
 B_x(w^{(j)},w^{(j)})&\geq B_x(w,w)\\
 &=B_x(u,w)+B_x(\varphi,w)-B_x(u,\varphi)\\
 &=(s+a-b-t)\gamma_1(w)-a(s-b-t)\\
 &\geq(s+a-b-t)(s-b_L)-a(s-b-t).
\end{align*}
Subtracting from $(s-b)^2$ gives \eqref{rm:loss}.
\end{proof}

\subsection{Integrability on the exceptional divisor}

\begin{lemma}\label{lem:mobile-general-plane}
Let $x\in\mathbb P^m$ and let $\mathcal M$ be a scaled homogeneous system without a fixed divisor. The number $e_2\big((\log|\mathcal M|)|_\Pi,x\big)$ is constant for almost every projective plane $\Pi$ through $x$. In particular, for the moving part in \eqref{eq:angular-plane-mean} with rational $0\leq t\leq s-b$,
\[
              e_2\big((\log|\mathcal M|)|_\Pi,x\big)\leq (s-b)^2-B_x(w^{(j)},w^{(j)})
\]
for almost every such $\Pi$.
\end{lemma}
\begin{proof}
This is clear if $m=2$ or if $x$ is not a base point. Otherwise take affine coordinates $z$ centered at $x$ after a unitary change of homogeneous coordinates. By \eqref{p1:linear}, on almost every plane through $x$ the second mass of $\max(\log|\mathcal M|,k\log\|z\|)$ at $x$ is unchanged by restriction, simultaneously for all positive integers $k$. Since the restricted base points are isolated, the \L ojasiewicz inequality gives equality of the restricted weight with $(\log|\mathcal M|)|_\Pi$ near $x$ for all large $k$, depending on $\Pi$. Thus for almost every $\Pi$ we obtain the same limiting mass. Averaging over these planes and using \eqref{eq:angular-plane-mean} gives the desired bound.
\end{proof}

\begin{proposition}\label{prop:angular-integrability}
Let $u$ be logarithmically bounded with $s=e_1(u)$ a positive integer, $a=\gamma_1(u)>0$ and $\gamma_m(u)=a^m$. With $\varphi_j$ as above, put
\[
 \delta=s-a,\qquad \beta=\max(\delta/2,\sup_L b_L),\qquad
 \varepsilon_j=\sqrt{2s\sup_L(b_L-b_j(L))}.
\]
Then $\nu(\varphi_j,x)\leq\delta$ at every $x\in\mathbb P^m$, and
\begin{equation}\label{eq:angular-integrability}
      e^{-2c\varphi_j}\in L^1_{\rm loc}(\mathbb P^m)
                  \qquad\text{if } c>0,\quad c(\beta+\varepsilon_j)<1.
\end{equation}
\end{proposition}
\begin{proof}
Fix $x\in\mathbb P^m$ and put $\rho=\nu(\varphi_j,x)$. If $\rho=0$, one of the forms is nonzero at $x$ and the assertion is clear. For $L$ through $x$ put $b=b_j(L)\leq b_L\leq\delta<s$ by \eqref{rm:uniform}. Dividing the forms of $\mathcal S_j$ by $L^{jb}$ gives a weight $v$ with the same denominator $j$. In affine coordinates at $x$ put
\[
 \varphi_j=b\log|L|+v,\qquad v_L(t)=\max(v,t\log|L|)\quad(t>0).
\]
For rational $0<t\leq s-b$, $v_L(t)$ agrees up to a bounded term with the weight of the moving part in \eqref{eq:angular-plane-mean}. By Lemma~\ref{lem:mobile-general-plane} and \eqref{rm:loss}, for almost every plane $\Pi$ through $x$ and all such $t$,
\[
 e_2(v_L(t)|_\Pi,x)\leq(s+a-b-t)(b_L-b)+t(\delta-b)
 \leq\varepsilon_j^2+t(\delta-b).
\]
Since $m\geq2$ and only countably many $L$ have $b_L>0$ by the proof of Lemma~\ref{rm:lines}, we may choose $L$ through $x$ with $b_L=0$. Then $b=0$ and $v=\varphi_j$. As $j\rho$ is an integer between $1$ and $js$, taking $t=\rho$ in the first bound gives
\[
 \rho^2\leq e_2(v_L(\rho)|_\Pi,x)\leq\rho\delta,
\]
since $\nu(v_L(\rho)|_\Pi,x)\geq\rho$. Thus $\rho\leq\delta$.

For any fixed $L$, take $\Pi$ as above. All $v_L(t)|_\Pi$, $t>0$, have the same pole set, contained locally in $\{x\}$. At $t=s-b$ the total mass gives the bound $(s-b)^2$. For $t>s-b$, comparison with $t\,v_L(s-b)/(s-b)\leq v_L(t)+O(1)$ gives the bound $t^2$. For $0<t<s-b$, use $v_L(t')\leq v_L(t)$ near $x$ and let rational $t'\downarrow t$ in the upper bound. Hence
\begin{equation}\label{eq:mobile-local-bound}
 e_2(v_L(t)|_\Pi,x)\leq\max\{t^2,\varepsilon_j^2+t(\delta-b)\}
 \qquad(t>0).
\end{equation}

Fix $c$ as in \eqref{eq:angular-integrability}. Then $c\rho\leq c\delta<2$. The terms of degree $j\rho$ at $x$ of the generators of $\mathcal S_j$ define a system on $\mathbb P(T_x\mathbb P^m)$ with fixed divisor of scaled degree at most $\rho$. A general line avoids the base locus of its moving part, the singular loci of the reduced components and their pairwise intersections, all of codimension at least two. By Sard's theorem applied to the incidence manifolds it meets each reduced component transversally. For $m=2$ take the whole projective line. Let $\lambda$ denote the order of the restricted system at a point of this line divided by $j$. It is the coefficient of the scaled divisor at an intersection and zero elsewhere.

Since $c\rho<2$, at most one component has $\lambda\geq1/c$, and it must be linear. In this case let $L$ be the corresponding hyperplane through $x$. Choose $\Pi$ with $\mathbb P(T_x\Pi)$ general as above, requiring also \eqref{eq:mobile-local-bound} for $L$ if such a component exists.

In the charts $(r,\theta)\mapsto(r,r\theta)$ and $(r,\theta)\mapsto(r\theta,r)$ on $\Pi$ at $x$, the pullback of $\varphi_j|_\Pi$ is $\rho\log|r|+\psi$, where $\psi|_{r=0}$ has order $\lambda$. If $c\lambda<1$, then $e^{-2c\psi}$ is integrable on the exceptional line near this point. The Jacobian contributes $|r|^2$, so \eqref{inverse} with $c\rho-1<1$ gives the required integrability there.

Suppose $\lambda\geq1/c$. Put $b=b_j(L)$ and use coordinates $(r,y)$ with $y=L$ on $\Pi$, omitting the restrictions to $\Pi$. The direction is $(0,0)$ in the chart $y=r\theta$. Since $b\leq\beta<1/c\leq\lambda\leq\rho$, we have $\nu(v,x)=\rho-b>0$ and $v\leq0$ near $x$. As $cb<1$ and $c(\delta+2\varepsilon_j)<2$, we can choose
\[
 \max\{1/c,\delta-b+2\varepsilon_j\}<T<2/c-b.
\]
For $\varepsilon_j<t<T$, $t^2<tT$ and $t(T-\delta+b)>\varepsilon_j^2$, so \eqref{eq:mobile-local-bound} gives $e_2(v_L(t),x)<tT$. In particular, $e_2(v_L(T/2),x)<T^2/2$ since $T>2\varepsilon_j$.

We claim that $\nu(v(r,r\theta),0)<T$. Otherwise every monomial in the generators defining $v$ would have degree at least $jT$ with respect to the weights $(1,2)$ in $(r,y)$. Hence
\[
 v_L(T/2)\leq\max\big(T\log|r|,(T/2)\log|y|\big)+O(1).
\]
Comparison and Proposition~\ref{prop:diagonal} would give $e_2(v_L(T/2),x)\geq T^2/2$. The least weighted degree is at most twice the least ordinary degree $j(\rho-b)$. Thus $\nu(v(r,r\theta),0)/2\leq\min(\rho-b,T/2)$. Since all the generators after substitution are divisible by $r^{j(\rho-b)}$, the function
\[
 \frac2T\big(v(r,r\theta)-\min(\rho-b,T/2)\log|r|\big)
\]
extends plurisubharmonically across $r=0$ with Lelong number at most $\nu(v(r,r\theta),0)/T<1$. By Skoda's integrability theorem \cite{De12} and $4\min(\rho-b,T/2)/T\leq2$,
\[
 |r|^2\exp\big(-4v(r,r\theta)/T\big)\in L^1_{\rm loc}(0).
\]
On $\{v\leq T\log|L|\}$ we have $c\varphi_j\geq c(1+b/T)v\geq2v/T$ since $c(b+T)<2$. As the real Jacobian is $|r|^2$, this proves integrability on this set near the given direction.

It remains to consider $T\log|L|\leq v\leq0$. For $\varepsilon_j<t<T$ we have $\widehat e_2(v_L(t),x)\leq e_2(v_L(t),x)<tT$. Applying \eqref{tc:mobile} with coefficients $1-t/T$ and $2/T$, we get
\[
 |L|^{-2(1-t/T)}e^{-4v_L(t)/T}\in L^1_{\rm loc}(x).
\]
For each $q\in[0,T]$ there is a $t\in(\varepsilon_j,T)$ such that
\[
 c(b+q)<1-t/T+2\min(q,t)/T.
\]
Indeed, on the segment joining $(0,\varepsilon_j)$ to $(T,T)$ we have $q\leq t$, so both sides are affine. At $q=0$ we have $cb<1-\varepsilon_j/T$ since $c(b+\varepsilon_j)<1$ and $T>1/c$. At $q=T$ we have $c(b+T)<2$ by the choice of $T$. By continuity each $q$, including either endpoint, has a neighborhood on which the inequality holds for a fixed $t\in(\varepsilon_j,T)$. By compactness finitely many such $t$ suffice. Taking $q=v/\log|L|$ for $0<|L|<1$ and multiplying by $\log|L|<0$, we get $c\varphi_j>(1-t/T)\log|L|+2v_L(t)/T$ for one of these $t$. Thus $e^{-2c\varphi_j}$ is bounded by the sum of the corresponding integrable functions. This proves integrability on $\Pi$. If $m>2$, extend $1$ from $\Pi$ with weight $2c\varphi_j$ by \cite{OT87}. The extension is nonzero near $x$, proving \eqref{eq:angular-integrability}.
\end{proof}

\subsection{Log discrepancies and weighted thresholds}

\begin{theorem}\label{discrep:sharp}
Let $u$ be logarithmically bounded in dimension $n=m+1\geq3$ with $s=e_1(u)>0$, $\gamma_1(u)=a$ and $\gamma_m(u)=a^m$. Put
\[
 \beta=\max\left(\frac{s-a}{2},\sup_L b_L\right).
\]
For every divisorial valuation $\nu$ centered at the origin, with $\nu(\m)=1$, we have
\begin{equation}\label{discrep:result}
 \nu(u)\leq s+\beta\big(A_{\C^n}(\nu)-n\big).
\end{equation}
Moreover, for $t>-n$,
\begin{equation}\label{discrep:threshold}
 \frac1{c_t(u)}\leq\max\left(\frac{s}{n+t},\beta\right).
\end{equation}
\end{theorem}
\begin{proof}
\setlength{\abovedisplayskip}{4.8338pt plus 2pt minus 4pt}
\setlength{\belowdisplayskip}{\abovedisplayskip}
We may assume $a>0$. Indeed, by \eqref{gram} and the equality $\gamma_m(u)=a^m$, we have $\gamma_i(u)=a^i$ for $0\leq i\leq m$. By polarization, $\gamma_i(u+\varepsilon g)=(a+\varepsilon)^i$. Since $a_g^L(\alpha)=0$, replacing $u$ by $u+\varepsilon g$ leaves $s-a$ and all $b_L$ unchanged. The estimates for $u$ follow by comparison and passage to the limit as $\varepsilon\downarrow0$. Replacing $u$ by $u/s$ divides $a,b_L,\beta$ by $s$ and multiplies $c_t(u)$ by $s$. Thus we may assume $s=1$.

Fix $t>-n$ and $0<c<n+t$ with $c\beta<1$. Take $k=1$ in Lemma~\ref{lem:exact-order-approx}, so that
\[
 \psi=(j-1)u+ng,\qquad I_j=\mathcal J(\psi)_0,\qquad
 u^{(j)}=\frac1j\log|I_j|.
\]
By \eqref{rm:uniform}, $c(\beta+\varepsilon_j)<1$ for all sufficiently large $j$. In a direction chart $\pi(w,y)=(w,wy)$, the psh extension of $u^{(j)}\circ\pi-\log|w|$ restricts to $\varphi_j$ on $\{w=0\}$. Indeed, after division by $w^j$, the pullbacks of the generators of $I_j$ restrict to their terms of degree $j$ evaluated at $(1,y)$.

By \eqref{eq:angular-integrability} and \eqref{inverse} with $c-t-m<1$,
\[
 |w|^{2(t+m-c)}\exp\big(-2c(u^{(j)}\circ\pi-\log|w|)\big)
 \in L^1_{\rm loc}
\]
near the exceptional divisor. Since $\|\pi(w,y)\|\asymp|w|$ for bounded $y$ and the real Jacobian is $|w|^{2m}$, a finite covering of the directions gives $c_t(u^{(j)})\geq c$.

The Demailly approximation of $\psi/j$ at level $j$ is precisely $u^{(j)}$. Since $\psi/j\leq(1-1/j)u+O(1)$, comparison and \eqref{eq:weighted-threshold-convergence} give
\[
 \frac{1-1/j}{c_t(u)}
 \leq\frac1{c_t(\psi/j)}
 \leq\frac1{c_t(u^{(j)})}+\frac1j\max\left\{1,\frac n{n+t}\right\}
 \leq\frac1c+\frac1j\max\left\{1,\frac n{n+t}\right\}.
\]
Letting $j\to\infty$ gives $c_t(u)\geq c$. This proves \eqref{discrep:threshold} for $s=1$, hence for every $s>0$ by homogeneity.

Integration on the coordinate tubes of Section~\ref{sec:dg-flag} gives $c_t(u)\nu(u)\leq A_{\C^n}(\nu)+t$. For $t>-n$ with $s/(n+t)>\beta$, \eqref{discrep:threshold} yields
\[
 \nu(u)\leq\frac{s}{n+t}\big(A_{\C^n}(\nu)+t\big)
 =s+\frac{s}{n+t}\big(A_{\C^n}(\nu)-n\big).
\]
Letting $s/(n+t)\downarrow\beta$ gives \eqref{discrep:result}, also when $\beta=0$.
\end{proof}

\section{Weighted thresholds at the least residual mass}\label{sec:minimum-threshold-range}

\begingroup
\setlength{\abovedisplayshortskip}{7.87593pt plus 3pt}
Until Section~\ref{sec:directional-example} we use the notation of Theorems~\ref{p7:first-measure-realization} and~\ref{p7:min-exact-threshold}. Let $n\geq3$ and let $\mu$ be a positive measure on $[d,\infty)$ of mass $d>0$ with finite moment of order $n-1$. As in Lemma~\ref{rt:transfer} and Section~\ref{sec:first-measure-minimum} we write
\[
 \vartheta_s(d)=0,\qquad W(s)=s-D_\mu(s)\qquad(s\geq d).
\]
Both $D_\mu$ and $B_\mu$ are continuous and nonincreasing. For $B_\mu$ this follows by retaining only the finitely many atoms of mass greater than $\varepsilon$, with uniform error at most $\varepsilon$.
\par\endgroup

\subsection{The extremal weighted threshold}

\begin{proposition}\label{p7:min-roof}
Let $u\in\mathcal E(\mathbb B^n)$ satisfy
\[
 \sigma_1^u=\mu,\qquad \widehat e_n(u)=L_n(\mu),\qquad u\leq d\cdot g.
\]
For $s>d$, put $v^{(s)}=P(u,sg)$ and
\begin{equation}\label{p7:min-roof-measure}
 \mu^{(s)}=W(s)\delta_s
       +\vartheta_s\mu.
\end{equation}
Then
\[
 \sigma_1^{v^{(s)}}=\mu^{(s)},\qquad
 \widehat e_n(v^{(s)})=L_n(\mu^{(s)}),\qquad R(v^{(s)})=R(u).
\]
Moreover, $\sigma_j^{v^{(s)}}=\eta_j^{\mu^{(s)}}$ for $0\leq j<n$, where \eqref{p7:min-rows} is used with $s,\mu^{(s)}$ in place of $d,\mu$. For $1\leq j\leq n$,
\begin{equation}\label{p7:min-roof-variation}
 e_j(v^{(s)})=e_j(u)+j\int_d^s W(r)^{j-1}\,dr,\qquad
 \frac{d}{ds}e_j(v^{(s)})=j\gamma_{j-1}(v^{(s)}).
\end{equation}
\end{proposition}
\begin{proof}
Since $u+(s-d)g\leq v^{(s)}\leq\min(u,sg)$, we have $e_1(v^{(s)})=s$ and $R(v^{(s)})=R(u)$ by Theorem~\ref{thm:mixed-endpoint-defect} and $R(g)=0$. For $b>s$ put
\[
 v^{(s,b)}=P(\max(u,bg),sg),\qquad \mu_b=(\min(\cdot,b))_*\mu.
\]
Since $P(u,v^{(s,b)})=v^{(s)}$ and $\max(u,v^{(s,b)})\leq \max(u,bg)$, Lemma~\ref{roof:submod} gives $e_n(v^{(s)})-e_n(v^{(s,b)})\leq e_n(u)-e_n(\max(u,bg))$. Subtracting $R(v^{(s)})=R(u)$ gives
\begin{equation}\label{p7:min-roof-conv}
 0\leq \widehat e_n(v^{(s)})-e_n(v^{(s,b)})\leq \widehat e_n(u)-e_n(\max(u,bg))\longrightarrow0.
\end{equation}
Thus $d_{\widehat M}(v^{(s,b)},v^{(s)})\to0$.

By the argument preceding Example~\ref{ex:first-measure-sharp}, the functions $A_b,Z_b$ of Lemma~\ref{p7:min-energy} for $\max(u,bg)$ converge locally uniformly to $W$ on $(d,\infty)$. For $d<r\leq s<b$ we have
\[
 0\leq A_b(r)\leq A_b(s)\longrightarrow W(s),\qquad
 0\leq D_{\mu_b}(r)\leq d,\qquad D_{\mu_b}(r)\longrightarrow D_\mu(r).
\]
Since $e_2(\max(u,bg))=L_2(\mu_b)$, the definition of $\mathcal D$ following \eqref{rt:obstacle}, the identity in the proof of Lemma~\ref{p7:min-energy} and bounded convergence give
\[
 \mathcal D(\max(u,bg),v^{(s,b)})
 =2\int_d^s\big(A_b(r)-r+D_{\mu_b}(r)\big)\,dr\longrightarrow0 .
\]
We claim that
\begin{align}
 e_2(v^{(s)})&=s^2+\int_{(s,\infty)}(r-s)\vartheta_s(r)\,d\mu(r),\label{p7:min-trace-equal}\\
 \gamma_j(v^{(s)})&=W(s)^j\qquad(1\leq j<n).\label{p7:min-roof-atoms}
\end{align}
By \eqref{p7:min-roof-conv} and Corollary~\ref{metric:mixed-tests}, $\sigma_1^{v^{(s,b)}}$ converges weakly to $\sigma_1^{v^{(s)}}$. Since $\{s\}$ is closed, weak convergence and log-concavity give
\[
 \gamma_1(v^{(s)})\geq\limsup_{b\to\infty}\gamma_1(v^{(s,b)})
 \geq\lim_{b\to\infty}Z_b(s)=W(s).
\]

Put $X=X_{\max(u,bg)}$ and $Y=X_{v^{(s,b)}}$ as in Section~\ref{rt:sec}. Since
\[
 \max(u,bg)+(s-d)g\leq v^{(s,b)}\leq\min(\max(u,bg),sg),
\]
we have $0\leq Y\leq X\leq Y+s-d$. For each integer $k\geq1$ take $F(q)=q(1-q)^k$ in \eqref{rt:uniform} with $w=v^{(s,b)}$. Taking $Y/X=0$ on $\{X=0\}$, we have
\[
 \begin{aligned}
 XF(Y/X)&=Y(1-Y/X)^k\leq Y\left(\frac{s-d}{Y+s-d}\right)^k,\\
 YF(\vartheta_s(d+X))&\geq(X-s+d)_+F(\vartheta_s(d+X)).
 \end{aligned}
\]
The right-hand side of \eqref{rt:uniform} tends to zero as $b\to\infty$, since $e_2(v^{(s,b)})\leq e_2(v^{(s)})$ and $\mathcal D(\max(u,bg),v^{(s,b)})\to0$. The upper bound in the first inequality and the lower bound in the second are bounded continuous functions of $Y$ and $X$, respectively. We apply \eqref{rt:law} to them and then let $b\to\infty$. By weak convergence we get
\[
 \int_{(s,\infty)}(r-s)(1-\vartheta_s(r))^k\,d\sigma_1^{v^{(s)}}(r)
 \geq\int_{(s,\infty)}(r-s)F(\vartheta_s(r))\,d\mu(r).
\]
Since $(r-s)(1-\vartheta_s(r))=(s-d)\vartheta_s(r)$ for $r>s$, it follows that
\begin{equation}\label{p7:min-joint}
 \int_{(s,\infty)}\vartheta_s(r)(1-\vartheta_s(r))^{k-1}
 \,d\big(\sigma_1^{v^{(s)}}-\vartheta_s\mu\big)(r)\geq0
 \qquad(k\geq1).
\end{equation}
For $r>s$ the sum of the integrands over $k\geq1$ is one. Applying Tonelli's theorem to the two positive measures separately, we see that the sum of the left-hand sides of \eqref{p7:min-joint} is
\[
 \sigma_1^{v^{(s)}}((s,\infty))-D_\mu(s)
 =W(s)-\gamma_1(v^{(s)})\leq0.
\]
Thus $\gamma_1(v^{(s)})=W(s)$ and equality holds in \eqref{p7:min-joint} for every $k$. The images of $\vartheta_s\sigma_1^{v^{(s)}}$ and $\vartheta_s^2\mu$ under $1-\vartheta_s$ have the same moments on $[0,1]$. By polynomial approximation they coincide. Since $\vartheta_s$ is positive and strictly increasing on $(s,\infty)$, we have $\sigma_1^{v^{(s)}}=\vartheta_s\mu$ there. This proves $\sigma_1^{v^{(s)}}=\mu^{(s)}$. Taking the first moment in \eqref{p7:min-roof-measure} gives \eqref{p7:min-trace-equal}, since $\mu^{(s)}$ has mass $s$.

By \eqref{p7:min-roof-measure}, $D_{\mu^{(s)}}(r)=D_\mu(r)$ for $r\geq s$, with left endpoint $s$ for $\mu^{(s)}$. By Lemma~\ref{roof:variation}, \eqref{p7:min-roof-conv} and $0\leq Z_b(r)\leq r$,
\begin{align*}
 \widehat e_n(v^{(s)})&=\lim_{b\to\infty}\left(e_n(\max(u,bg))+n\int_d^s Z_b(r)^{n-1}\,dr\right)\\
 &=L_n(\mu)+n\int_d^sW(r)^{n-1}\,dr=L_n(\mu^{(s)}).
\end{align*}
Theorem~\ref{p7:first-measure-realization} now gives the asserted representing measures. In particular, by \eqref{p7:min-rows},
\[
 \gamma_j(v^{(s)})=\mu^{(s)}(\{s\})^j=W(s)^j\qquad(1\leq j<n),
\]
which proves \eqref{p7:min-roof-atoms}. Subtracting \eqref{p7:min-masses} for $\mu$ from the corresponding formula for $\mu^{(s)}$ gives the first equality in \eqref{p7:min-roof-variation}, using $R(v^{(s)})=R(u)$ for $j=n$. Differentiation and \eqref{p7:min-roof-atoms} give the second.
\end{proof}

For a linear form $L$ of norm one and $\alpha>0$ we use \hyperref[notation:hyperplane-test]{$\psi_\alpha$} and $a_h^L(\alpha)$ as in Lemma~\ref{rt:linear}. Since $R(\psi_\alpha)=0$, we may replace $\MAzero$ by $\widehat M$ in the definition of $a_h^L(\alpha)$.

\begin{corollary}\label{p7:min-hyperplane-atom}
Under the hypotheses of Proposition~\ref{p7:min-roof}, either $a_u^L\equiv0$ and $a_{v^{(s)}}^L\equiv0$ for every $s>d$, or there is a unique atom $r_L>d$ of $\mu$ such that for all $s>d$ and $\alpha>0$,
\[
 a_{v^{(s)}}^L(\alpha)=\vartheta_s(r_L)a_u^L(\alpha),\qquad
 0<a_u^L(\alpha)\leq\alpha\mu(\{r_L\}).
\]
In both cases
\begin{equation}\label{p7:min-hyperplane}
 a_{v^{(s)}}^L(\alpha)\leq\alpha B_\mu(s).
\end{equation}
\end{corollary}
\begin{proof}
Fix $L,\alpha$ and write $a_h=a_h^L(\alpha)$. Put $v^{(d)}=u$. For $d\leq s<s'$ we have $v^{(s)}+(s'-s)g\leq v^{(s')}\leq v^{(s)}$, hence
\[
 0\leq a_{v^{(s)}}-a_{v^{(s')}}\leq s'-s.
\]
Suppose $a_u>0$. Fix $s>d$ and take $v^{(s,b)},X,Y$ as in the preceding proof. By \eqref{p7:min-roof-conv} and Corollary~\ref{metric:mixed-tests}, $a_{\max(u,bg)}\to a_u$ and $a_{v^{(s,b)}}\to a_{v^{(s)}}$.

Let $0\leq F\in C^1([0,1])$. Apply \eqref{rt:uniform} with $w=\psi_\alpha$. Since $XF(Y/X)$ extends continuously by zero at $X=Y=0$, \eqref{rt:point} applied to $X,Y$ and \eqref{rt:law} give, for $b$ sufficiently large,
\[
 \lim_{R\to\infty}\int_{\mathcal A_R} XF(Y/X)\,d\mu_R^{\psi_\alpha}
 =a_{\max(u,bg)}F\left(\frac{a_{v^{(s,b)}}}{a_{\max(u,bg)}}\right).
\]
In the second integral we use $X_{\psi_\alpha}\leq\alpha$ and \eqref{rt:law}. Letting $b\to\infty$ as in the preceding proof, we obtain
\[
 a_uF(a_{v^{(s)}}/a_u)\leq\alpha\int_{[d,\infty)}F(\vartheta_s(r))\,d\mu(r).
\]
Taking $0\leq F\leq1$ equal to one at $a_{v^{(s)}}/a_u$ with support shrinking to that point, we get
\[
 a_u\leq\alpha\mu\{r\geq d:\vartheta_s(r)=a_{v^{(s)}}/a_u\}.
\]
On the nonempty interval where $s>d$ and $a_{v^{(s)}}>0$, the ratio $a_{v^{(s)}}/a_u$ is strictly less than one since $\vartheta_s$ never takes the value one. Its unique preimage
\[
 d+\frac{s-d}{1-a_{v^{(s)}}/a_u}
\]
is an atom of $\mu$ of mass at least $a_u/\alpha$. This expression is continuous in $s$ and takes only finitely many values, so it is constant, say $r_L$. Thus $a_{v^{(s)}}=a_u\vartheta_s(r_L)$ on the interval, whose right endpoint is $r_L$ by continuity.

Each $a_h^L$ is nonnegative, nondecreasing and concave in $\alpha$, with value zero at zero. Hence it is either identically zero or positive for all $\alpha>0$. Thus $r_L=\sup\{s>d:a_{v^{(s)}}^L(\alpha)>0\}$ is independent of $\alpha$. If $a_u^L\equiv0$, then $a_{v^{(s)}}^L\equiv0$ by comparison. This proves \eqref{p7:min-hyperplane} as well.
\end{proof}

\begin{proof}[Upper bound in \eqref{p7:min-exact-formula}]\phantomsection\label{pr:E}%
Put $\tau=n+t$ for $t>-n$ and let $u$ realize $F_\mu$. Then $\widehat e_n(u)=L_n(\mu)$. After dilation and subtraction of a constant we may assume that $u\in\mathcal E(\mathbb B^n)$ and $u\leq d\cdot g$. For $c>s>d$ put $w=\max(v^{(s)},cg)$ as in Proposition~\ref{p7:min-roof}. By \eqref{eq:local-cap-measures} and \eqref{p7:min-roof-atoms},
\[
 \gamma_1(w)=W(s),\qquad \gamma_{n-1}(w)=\gamma_1(w)^{n-1}.
\]
By comparison and \eqref{p7:min-hyperplane}, $a_w^L(\alpha)\leq a_{v^{(s)}}^L(\alpha)\leq\alpha B_\mu(s)$, hence $b_L\leq B_\mu(s)$ for every $L$. Applying \eqref{discrep:threshold} to $w$ and letting $c\to\infty$ by \eqref{p7:cutoff-threshold-limit}, we obtain
\[
 \frac1{c_t(u)}\leq\frac1{c_t(v^{(s)})}\leq\max\left\{\frac{s}{\tau},\frac{D_\mu(s)}2,B_\mu(s)\right\}.
\]
The bound extends to $s=d$ by continuity. Taking the minimum gives the upper bound in \eqref{p7:min-exact-formula}.
\end{proof}

For $\nu=\lambda\mu|_{(d,\infty)}$ as in Theorem~\ref{p7:min-exact-threshold}, consider the pairs $(E,\ell)=(\{r\},1)$ with $r>d$ and $(E,\ell)=((x,\infty),2)$ with $x>d$. Then
\begin{equation}\label{p7:min-exact-quotients}
 \min_{s\geq d}\max\left\{\frac{s}{\tau},\frac{D_\nu(s)}2,B_\nu(s)\right\}
 =\max\left\{\frac d\tau,\ \sup_{(E,\ell)}
 \frac{\displaystyle\int_E\frac{r}{r-d}\,d\nu(r)}
      {\displaystyle \ell+\tau\int_E\frac{1}{r-d}\,d\nu(r)}\right\}.
\end{equation}
Indeed, for $a\geq d/\tau$ the left-hand side is at most $a$ if and only if $D_\nu(\tau a)\leq2a$ and $B_\nu(\tau a)\leq a$, by monotonicity. These conditions are equivalent to $\int_E(r-\tau a)/(r-d)\,d\nu(r)\leq\ell a$ for all the above pairs. For the tails take $x=\tau a$ if $\tau a>d$ and let $x\downarrow d$ otherwise.

\subsection{Realization of the interval of thresholds}
The following two lemmas hold in every dimension $n\geq2$.
\begin{lemma}\label{p7:min-local-vanishing}
Let $1\leq p\leq n$ and let $u_i,v_i$, $1\leq i\leq p$, be psh germs continuous outside zero and satisfying two-sided logarithmic bounds. If $\min_i|u_i-v_i|$ is bounded on a punctured neighborhood of zero, then for any psh germs $w_1,\ldots,w_{n-p}$ with the same bounds and continuity
\[
 \int_{\{0\}}\bigwedge_{i=1}^p dd^c(u_i-v_i)\wedge\bigwedge_{j=1}^{n-p}dd^cw_j=0.
\]
\end{lemma}
\begin{proof}
Choose $a$ larger than a bound for $\min_i|u_i-v_i|$ near zero. Replace each pair $(u_i,v_i)$ by
\[
 \big(u_i+\max(u_i,v_i+a),\ v_i+\max(v_i,u_i+a)\big).
\]
Up to bounded terms this amounts to adding $\max(u_i,v_i)$ to both entries. Hence the mass in the lemma is unchanged by comparison and multilinearity. On $\{|u_i-v_i|<a\}$ both new entries equal $u_i+v_i+a$. These open sets cover the punctured neighborhood. Truncate all the functions from below at $-N$. The mixed product of the differences with the remaining factors vanishes there by locality and near zero by constancy. Passing to the decreasing limit in each term and taking the mass at zero proves the assertion.
\end{proof}

\begin{lemma}\label{p7:min-coordinate-substitution}
Let $\varphi_1,\ldots,\varphi_n$ be plurisubharmonic functions on $\C^n$, continuous with values in $[-\infty,\infty)$ and pluriharmonic outside their pole sets. Assume that
\[
 \varphi_i(\lambda z)=\log|\lambda|+\varphi_i(z),\qquad \lambda\ne0,\quad 1\leq i\leq n,
\]
and $\max_i\varphi_i=g+O(1)$. Then replacing $\log|z_i|$ by $\varphi_i$, $1\leq i\leq n$, in finite maxima of linear forms with nonnegative coefficients does not change their mixed mass, provided that the original functions have two-sided logarithmic bounds.
\end{lemma}
\begin{proof}
Put $\boldsymbol\varphi=(\varphi_1,\ldots,\varphi_n)$ and $v=\max_i\varphi_i$. By homogeneity $v=g+O(1)$ on $\C^n\setminus\{0\}$. Thus the inverse image of a compact subset of $\R^n$ lies in a compact annulus and avoids the poles by continuity. For $f\in C_c^\infty(\R^n)$, Stokes' formula applied to the compactly supported form
\[
 (f\circ\boldsymbol\varphi)d^c\varphi_i\wedge\bigwedge_{j\ne i}(d\varphi_j\wedge d^c\varphi_j)
\]
shows that the $i$th distributional derivative of
\[
 \boldsymbol\varphi_*\left(\bigwedge_{j=1}^n(d\varphi_j\wedge d^c\varphi_j)\right)
\]
vanishes, since each $d^c\varphi_j$ is closed off the poles. Hence this locally finite measure is a constant multiple of Lebesgue measure.

By homogeneity of the maxima on the negative orthant, the logarithmic bounds persist under substitution. As in the proof of Lemma~\ref{p7:logarithmic-substitution} after \eqref{p7:substitution-jac}, convolve each truncated maximum $\max(F,-N)$ with a fixed smooth radial probability kernel rescaled to radius $1/N$. These functions decrease to $F$ since the spherical means of a convex function increase with the radius. Near each pole the regularized mixed top product vanishes since at most $n-1$ pluriharmonic coordinates occur. Elsewhere the chain rule gives the same polynomial in the Hessians as for the coordinate logarithms. Testing against cutoffs of $v$, letting $N\to\infty$ and then taking the cutoffs decreasing to $\mathbf1_{\{0\}}$, we obtain the same constant factor for the mixed masses. Taking the maximum of the coordinates in every factor gives $e_n(v)=e_n(g)=1$, so the factor is one.
\end{proof}

\begin{proof}[Proof of \eqref{p7:min-range-formula} and completion of the proof of Theorem~\ref{p7:min-exact-threshold}]\phantomsection\label{pr:Erange}%
If $\mu=d\delta_d$, the upper bound just proved and $c_t(d\cdot g)=\tau/d$ give both formulas and the asserted range. Otherwise fix $\lambda$ as in the theorem and let $\nu$ be as in \eqref{p7:min-exact-quotients}.

\medskip\noindent\textit{Two families of hyperplanes.}
Put
\[
 L_a(z)=
 \begin{cases}
 z_1-az_2,&0\leq a\leq1/4,\\
 \displaystyle\sum_{i=1}^n z_i a^{i-1},&1\leq a\leq2.
 \end{cases}
\]
Normalize $\nu$ and $(1-\lambda)\mu|_{(d,\infty)}$ to have mass one, omitting a family if its measure is zero. Apply the construction in the proof of Theorem~\ref{p7:first-measure-realization} on the respective parameter intervals. At level $j$ partition $(d,d+j]$ into intervals of length $2^{-j}$, open on the left and closed on the right, and add $(d+j,\infty)$. For the second family take the product with a sequence of independent fair binary digits, retaining the first $j$ digits at level $j$. Use the resulting cell probabilities in the interval length estimate. Thus the logarithmic potential of each normalized restriction is $-\infty$ on its support.

Let $K\subset[0,1/4]$ and $K'\subset[1,2]$ be the resulting compact sets and let $\kappa$ on $K\cup K'$ be the sum of the two measures rescaled to their original masses. For $a\in K\cup K'$ denote by $I_j(a)$ the height interval of its cell at level $j$. Put
\[
 r_j(a)=\inf I_j(a),\qquad r(a)=\lim_{j\to\infty}r_j(a).
\]
The partitions refine one another. Thus $d\leq r_j(a)\leq d+j$ and $r_j(a)\uparrow r(a)$.
For a parameter obtained from a height $x>d$, the nested intervals contain $x$ and have length $2^{-j}$ for all large $j$. Thus $r$ recovers the height almost everywhere and
\[
 r_*(\kappa|_K)=\nu,\qquad r_*(\kappa|_{K'})=(1-\lambda)\mu|_{(d,\infty)} .
\]
For each atom $r_0$ of $\nu$, the height $r_0$ determines a unique sequence of cells in the first family. Thus $\kappa|_{\{a\in K:r(a)=r_0\}}=\nu(\{r_0\})\delta_{a_0}$ for some $a_0\in K$. On $K'$ the measure has no atoms since each normalized cell has probability at most $2^{-j}$.

On the punctured unit ball put
\[
 w_j(z)=\max_{d\leq s\leq d+j}\left\{
 sg(z)+\int_{K\cup K'}\vartheta_s(r_j(a))
 \log\frac{|L_a(z)|}{2^n\|z\|}\,d\kappa(a)\right\}.
\]
We omit terms with zero coefficient. In particular, cells with $r_j=d$ give no angular term. The logarithm in the integral is nonpositive. Since $\vartheta_s$ is nondecreasing in the height, the terms with $s\leq d+j$ decrease as $j$ increases. The new terms with $s>d+j$ are at most $(d+j)g\leq w_j$. Thus $w_{j+1}\leq w_j$.

\medskip\noindent\textit{The first measure and the residual mass.}
We show that
\[
 \sigma_1^{w_j}=\mu(\{d\})\delta_d+(r_j)_*\kappa,\qquad
 e_n(w_j)=L_n(\sigma_1^{w_j}).
\]
Fix $j$. Number the cells of positive mass and height greater than $d$ in both families together. Denote their masses and heights by $\beta_i$ and $x_i$, respectively, and let $\varphi_i$ be the average of $\log(|L_a|/2^n)$ over the $i$th cell. If there are no such cells, $w_j=d\cdot g$ and both assertions follow.

Each $\varphi_i$ is logarithmically homogeneous of degree one. Its pole set is the union of the hyperplanes $L_a=0$ for $a$ in the support of the restriction to the cell. Indeed, at a zero this follows from the Lipschitz dependence on $a$ and the logarithmic potential of the restriction. Off this closed set the average is pluriharmonic by compactness. Thus $\varphi_i$ is continuous with values in $[-\infty,\infty)$. The term at $s$ in the maximum is
\[
 sg+\sum_i\beta_i\vartheta_s(x_i)(\varphi_i-g).
\]
As in \eqref{eq:arrangement-envelope}, it suffices to take the maximum over $d$ and the $x_i$. In particular $w_j$ is psh, $(d+j)g\leq w_j\leq d\cdot g$ and $e_1(w_j)=d$ by restriction to a line off the poles.

Fix $c>d$. By \eqref{p1:linear} we may compute $e_2(\max(w_j,cg))$ on a two-plane $H$ arbitrarily close to $\{z_3=\cdots=z_n=0\}$. On the latter plane the zeros of the forms in the two families are given by $z_1/z_2=a$ and $z_1/z_2=-a$, respectively. The finitely many compact sets of zeros corresponding to distinct cells are disjoint and remain so on $\mathbb P(H)$ for all sufficiently close $H$.

On $H$ put
\[
 U_i=\max\big((d-\beta_i)g+\beta_i\varphi_i,\min(c,x_i)g\big).
\]
Near the poles of $\varphi_i$ all $\varphi_q-g$ with $q\ne i$ are bounded. Taking the maximum first on $[d,x_i]$ and then on $[x_i,d+j]$, we get $\max(w_j,cg)=U_i+O(1)$ there. Away from these neighborhoods all the germs equal $d\cdot g+O(1)$. Thus, if there are $k$ cells,
\[
 \max(w_j,cg)|_H+(k-1)d\cdot g=\sum_{i=1}^k U_i+O(1).
\]
By comparison and multilinearity we may therefore expand the mass on $H$ using $d\cdot g+\sum_i(U_i-d\cdot g)$. By Lemma~\ref{p7:min-local-vanishing} the mixed terms containing two differences with distinct indices vanish. Hence
\[
 e_2(\max(w_j,cg))=d^2+\sum_i\big(e_2(U_i)-d^2\big).
\]
Choose a linear form on $H$ whose projective zero lies outside the poles of $\varphi_i$. The maximum of its logarithmic modulus and $\varphi_i$ is $g+O(1)$. Applying Lemma~\ref{p7:min-coordinate-substitution} to this pair and then \eqref{model:top} in dimension two with one height, we obtain
\[
 e_2(U_i)=d^2+\beta_i(\min(c,x_i)-d).
\]
It follows that
\[
 e_2(\max(w_j,cg))=d^2+\int_{K\cup K'}\big(\min(c,r_j(a))-d\big)\,d\kappa(a).
\]
Since $e_1(\max(w_j,cg))=d$, \eqref{gap:rec1} gives the first measure, including its atom at $d$.

Off the poles the term at $s$ is concave and piecewise affine in $s$, and nondecreasing in $s$ on the unit sphere. The proof of \eqref{eq:arrangement-envelope} therefore gives $P(w_j,sg)$ by restricting the maximum to $[s,d+j]$. For $d\leq s<d+j$ let $x$ be the next point of $\{x_i\}_i\cup\{d+j\}$ strictly larger than $s$. Then
\[
 \max(P(w_j,sg),xg)
 =\max\left(sg+\sum_i\beta_i\vartheta_s(x_i)(\varphi_i-g),xg\right).
\]
Off the poles with positive coefficient the angular current of the first entry on the right is $(s-D_{\sigma_1^{w_j}}(s))\omega$. Its non-pluripolar products do not charge the poles. By \eqref{eq:local-least-atoms} and Theorem~\ref{thm:angular-cap},
\[
 \gamma_{n-1}(P(w_j,sg))=(s-D_{\sigma_1^{w_j}}(s))^{n-1}.
\]
Lemma~\ref{roof:variation} now gives $e_n(w_j)=L_n(\sigma_1^{w_j})$ as in \eqref{model:top}.

Since $r_j\uparrow r$ and $d<r<\infty$ almost everywhere, $\sigma_1^{w_j}$ converges weakly to $\mu$ and $D_{\sigma_1^{w_j}}(s)\uparrow D_\mu(s)$ for every $s\geq d$. By monotone convergence in \eqref{p7:min-masses}, $e_n(w_j)\uparrow L_n(\mu)$. For $k\geq j$ we have
\[
 d_{\MAzero}(w_k,w_j)^n=e_n(w_k)-e_n(w_j).
\]
By Theorem~\ref{metric:complete} the limit class exists and has $R=0$. Its representative $v_\lambda$ on the ball given by Theorem~\ref{thm:atomic-representative} is circular by uniqueness and rotation invariance. Corollary~\ref{metric:mixed-tests} and Theorem~\ref{p7:first-measure-realization} give
\[
 e_n(v_\lambda)=\widehat e_n(v_\lambda)=L_n(\mu),\qquad
 \sigma_j^{v_\lambda}=\eta_j^\mu\quad(0\leq j<n).
\]

\medskip\noindent\textit{Evaluation of the threshold.}
By \eqref{p7:min-threshold-cont}, $1/c_t(w_j)\to1/c_t(v_\lambda)$. Since $w_j\leq d\cdot g$, the limit is at least $d/\tau$. For $(E,\ell)$ in \eqref{p7:min-exact-quotients} with $\nu(E)>0$ put
\[
 h=\left(\int_E\frac{d\nu(r)}{r-d}\right)^{-1}.
\]
For $E=\{r_0\}$ choose unitary coordinates in which $L_{a_0}$ is a multiple of $z_1$. For a tail keep the original coordinates. Consider the sets
\[
 e^{-R-1}<\|z\|<e^{-R},\qquad
 |z_p|\leq\tfrac14 e^{-(1+h)R}\quad(1\leq p\leq\ell).
\]
Since $\ell<n$, their volumes with respect to $\|z\|^{2t}dV_{2n}$ are comparable to $e^{-2(\tau+\ell h)R}$. For almost every $a\in K$ with $r(a)\in E$ the angular logarithm is at most $-hR+O(1)$ uniformly on these sets. Since $d\leq r_j(a)\leq r(a)$,
\[
 \vartheta_s(r_j(a))\geq\frac{r_j(a)-s}{r(a)-d}\qquad(s\geq d),
\]
even when $r_j(a)=d$. By the definition of $h$, we obtain
\[
 s+h\int_{K\cap r^{-1}(E)}\vartheta_s(r_j(a))\,d\kappa(a)
 \geq h\int_{K\cap r^{-1}(E)}\frac{r_j(a)}{r(a)-d}\,d\kappa(a).
\]
The other angular terms are nonpositive. Thus
\[
 w_j(z)\leq -Rh\int_{K\cap r^{-1}(E)}\frac{r_j(a)}{r(a)-d}\,d\kappa(a)+O(1).
\]
Summing over the disjoint annuli for positive integers $R$ gives
\[
 \frac1{c_t(w_j)}\geq\frac{h}{\tau+\ell h}
 \int_{K\cap r^{-1}(E)}\frac{r_j(a)}{r(a)-d}\,d\kappa(a).
\]
Letting $j\to\infty$ by monotone convergence gives the quotient in \eqref{p7:min-exact-quotients}.

Conversely, fix $s\geq d$. For $d+j\geq s$, taking the term at $s$ and using $r_j\leq r$, we obtain
\[
 w_j(z)\geq sg(z)+\int_{K\cup K'}\vartheta_s(r(a))
 \log\frac{|L_a(z)|}{2^n\|z\|}\,d\kappa(a).
\]
The measure $\vartheta_s(r(a))\,d\kappa(a)$ has mass $D_\nu(s)$ on $K$ and largest point mass $B_\nu(s)$.
Thus the exponential of $-2c$ times the integral over $K$ is locally integrable on projective space if $cB_\nu(s)<1$ and $cD_\nu(s)<2$. Indeed, off the base locus this follows from the one-variable estimate in $z_1/z_2$. Near $z_1=z_2=0$ use polar coordinates in $(z_1,z_2)$ and the same estimate on the projective line.

The integral over $K'$ has zero Lelong number everywhere. On a projective chart, after adding the radial potential of the corresponding degree, its current is the integral of the hyperplane currents. Their Lelong density ratios are uniformly bounded. At any point only finitely many parameters give a hyperplane through it, and $\kappa|_{K'}$ has no atoms. The assertion follows by dominated convergence. Hence Skoda's integrability theorem applies for every $c>0$. Using H\"older's inequality with a slightly larger coefficient in the first term and integrating radially for $cs<\tau$, we obtain
\[
 \frac1{c_t(w_j)}\leq\max\left\{\frac{s}{\tau},\frac{D_\nu(s)}2,B_\nu(s)\right\}.
\]
Letting $j\to\infty$ and minimizing over $s$ gives \eqref{p7:min-range-formula}.

For $\lambda\equiv1$ this proves \eqref{p7:min-exact-formula} for all $t>-n$ with the same germ. For constant $\lambda\in[0,1]$ the right-hand side of \eqref{p7:min-range-formula} varies continuously from $d/\tau$ to $1/c_{*,t}(F_\mu)$ since $D_\mu,B_\mu\leq d$. As $c_t(u)\leq\tau/d$ for every realization, this proves the range assertion even with $e_n(u)=L_n(\mu)$ prescribed.
\end{proof}

\pagebreak
\begin{example}\label{ex:threshold-submeasure}
Let $\mu=(\delta_2+\delta_3)/2$ and take $\lambda(2)=1$, $\lambda(3)=4/5$. Then $d=1$ and $D_{\lambda\mu}/2\leq B_{\lambda\mu}$. By \eqref{p7:min-range-formula},
\[
 c_t(v_\lambda)=\min\left\{\tau,\frac{\tau+2}{2},\frac{\tau+5}{3}\right\}.
\]
The minimum has slope $1/2$ on $(2,4)$. For constant $0<\lambda\leq1$ the three affine functions $\tau$, $(\tau+2/\lambda)/2$ and $(\tau+4/\lambda)/3$ meet at $\tau=2/\lambda$, so the middle slope never occurs on an open interval. For $\lambda=0$ the threshold is $\tau$.
\end{example}

\subsection{Mixed masses, directional Lelong numbers and weighted thresholds}\label{sec:directional-example}
\phantomsection\label{notation:direction}%
Let $n\geq2$, let $w=(w_1,\ldots,w_n)$ be local holomorphic coordinates centered at $0$ and let $\mathbf a=(a_1,\ldots,a_n)$ with $a_i>0$. For a psh germ $\psi$, its directional Lelong number is
\[
 \nu_{w,\mathbf a}(\psi)=\lim_{T\to\infty}\frac{1}{-T}
 \sup\left\{\psi(w):|w_i|\leq e^{-a_iT},\ 1\leq i\leq n\right\}.
\]
The limit exists by convexity of the supremum as a function of $T$. For $0\ne P=\sum_\alpha\zeta_\alpha w^\alpha$, Taylor expansion and Cauchy's inequalities give
\[
 \nu_{w,\mathbf a}(\log|P|)=\ord_{w,\mathbf a}P:=\min_{\zeta_\alpha\ne0}\mathbf a\cdot\alpha.
\]

\begin{theorem}\label{thm:directional-range}
Let $2\leq k_1<\cdots<k_n$ be pairwise coprime integers. Put $s_i=k_i/k_1$ and fix $b\geq s_n$. Consider all $u\in\mathcal E_{\rm loc}$ satisfying
\begin{equation}\label{eq:dir-data}
 \nu_{z,\mathbf a}(u)=\min_i s_i a_i\quad(a_i>0),
 \qquad e_r(u)=b^{(r-1)_+}\quad(0<r<n).
\end{equation}
For $1\leq x\leq s_n$ put $G(x)=\sum_i\max(1,x/s_i)$. For $t>-n$ and $a\geq k_1$ set
\[
 m_t=\min_{1\leq i\leq n}\frac{G(s_i)+t}{s_i},\qquad
 \ell_t(a)=\min\left\{m_t,\ \min_{2\leq i\leq n}
 \frac{G(s_i)+t+a(b-s_i)}{b}\right\}.
\]
For each $t>-n$ the exact range of $c_t(u)$ is $[\ell_t(k_1),m_t]$. Each endpoint is attained by a germ independent of $t$. The range is unchanged if $e_n(u)=b^{n-1}$ is also prescribed.

When $k_n<k_1k_2$, all these assertions remain true if for every local holomorphic coordinate system $w$ centered at $0$ we require
\begin{equation}\label{eq:dir-all}
 \nu_{w,\mathbf a}(u)=\min_i s_i\ord_{w,\mathbf a}z_i\qquad(a_i>0).
\end{equation}
\end{theorem}

On each interval $[s_i,s_{i+1}]$ the function $G$ is affine, so $(G(x)+t)/x$ is monotone or constant there. Moreover $G(x)-ax$ is strictly decreasing on $[1,s_2]$ for $a\geq k_1$. Thus
\[
 m_t=\min_{1\leq x\leq s_n}\frac{G(x)+t}{x},\qquad
 \ell_t(a)=\min\left\{m_t,\ \min_{1\leq x\leq s_n}\frac{G(x)+t+a(b-x)}{b}\right\}.
\]
For $\mathbf r=(r_1,\ldots,r_n)$ with positive entries put
\[
 r=\min_i r_i,\qquad x=\frac{\min_i s_i r_i}{r},\qquad
 S_{\mathbf r}\xi=(e^{-r_i}\xi_i)_{i=1}^n,\qquad
 \mathcal A=\{\xi:e^{-1}<|\xi_i|\leq1,\ 1\leq i\leq n\}.
\]
Then $1\leq x\leq s_n$, $r_i\geq r\max(1,x/s_i)$ and $\sum_i r_i\geq rG(x)$.

\begin{lemma}\label{lem:directional-annuli}
Suppose $u\in\mathcal E_{\rm loc}$ satisfies \eqref{eq:dir-data}. Put $K_j=\lfloor j/k_1\rfloor+\sum_i\prod_{q\ne i}k_q$. For each sufficiently large integer $j$ there are polynomials $P_i\in\mathcal J(j\max(u,bg))_0$ such that whenever $s_i r_i=rx$ and $0<c<j/K_j$,
\[
 \int_{\mathcal A}|P_i(S_{\mathbf r}\xi)|^{-2c/j}\,dV_{2n}(\xi)
 \leq C_{j,c}e^{2crx}
\]
for all sufficiently large $r$, uniformly in $\mathbf r$.
\end{lemma}
\begin{proof}
Since $b\geq s_n$, the cutoff preserves the directional Lelong numbers in \eqref{eq:dir-data}. For the weights $1/k_q$ the directional Lelong number is $1/k_1$. By convexity of the supremum, $\max(u,bg)\leq-T/k_1+O(1)$ on the polydisc $|z_q|\leq e^{-T/k_q}$. For $f\in\mathcal J(j\max(u,bg))_0$ the integral of $|f|^2e^{-2j\max(u,bg)}$ over this polydisc tends to zero. By orthogonality, each monomial $z^\beta$ occurring in $f$ gives a lower bound equal to a positive constant times $\exp(2T(j/k_1-\sum_q(\beta_q+1)/k_q))$. Hence
\[
 \sum_q\frac{\beta_q}{k_q}>\frac{j}{k_1}-\sum_q\frac{1}{k_q}.
\]

Fix $i$. Give $z_i$ weight $1$ and every other variable weight $jb+1$. The directional Lelong number is now $s_i$. By the point extension estimate in Section~\ref{sec:weighted-thresholds},
\[
 \frac1j\log|\mathcal J(j\max(u,bg))_0|\geq\max(u,bg)-O_j(1).
\]
Thus some generator contains a monomial of weighted degree at most $js_i\leq jb$, necessarily a pure power of $z_i$. Let $P_i$ be the Taylor polynomial of degree $\lceil bj\rceil$ of this generator. It contains this power and belongs to the same ideal since the remainder has order greater than $bj$ and $\max(u,bg)\geq bg$.

Suppose the estimate fails for fixed $j,i,c$. Choose a sequence with $s_i r_i=rx$ and $r\to\infty$ along which the left-hand side divided by $e^{2crx}$ tends to infinity. Normalize $P_i(S_{\mathbf r}\xi)$ by dividing by the largest modulus of its coefficients. This modulus is at least $C_j e^{-jrx}$ with $C_j>0$ by the pure power of $z_i$. Thus the corresponding integrals for the normalized polynomials tend to infinity. After passage to a subsequence these polynomials converge coefficientwise to a polynomial $Q\ne0$. Since $r_q\geq k_1rx/k_q$, all terms of weight $\sum_q\beta_q/k_q>j/k_1$ disappear in the limit. Thus the weights occurring in $Q$ belong to
\[
 \left(\frac j{k_1}-\sum_q\frac1{k_q},\,\frac j{k_1}\right]
 \cap\frac1{\prod_q k_q}\mathbb Z .
\]
Their number $M$ is at most $\sum_i\prod_{q\ne i}k_q$.

For two monomials of the same weight the exponents of $\xi_q$ are congruent modulo $k_q$. Indeed, multiply the equality of weights by $\prod_i k_i$ and reduce modulo $k_q$, using pairwise coprimality. Thus each nonzero weighted homogeneous component of $Q$ has the form
\[
 \xi^\gamma H(\xi_1^{k_1},\ldots,\xi_n^{k_n}),\qquad
 0\leq\gamma_q<k_q,\qquad \deg H\leq\lfloor j/k_1\rfloor .
\]
Its order at any point of $\overline{\mathcal A}$ is at most $\lfloor j/k_1\rfloor$ since the power map is locally biholomorphic there. The derivatives of orders $0,\ldots,M-1$ of $Q(e^{t/k_1}\xi_1,\ldots,e^{t/k_n}\xi_n)$ at $t=0$ determine the components by a Vandermonde matrix. As each differentiation lowers the order by at most one,
\[
 \ord_\xi Q\leq\lfloor j/k_1\rfloor+M-1\leq K_j-1
 \qquad(\xi\in\overline{\mathcal A}).
\]

At a zero of $Q$ of order $p$ choose a complex line on which the order is $p$ and a small closed disc on this line centered at the zero and containing no other zero. On nearby parallel discs the normalized polynomials are uniformly bounded away from zero on the boundary and, by Rouch\'e's theorem, have exactly $p$ zeros counted with multiplicity for all large indices. Divide by the corresponding monic linear factors. The quotient is uniformly bounded away from zero on the boundary, hence throughout the disc by the minimum principle. H\"older's inequality for the $p$ factors gives a uniform integral bound on each disc since $pc/j<1$. Away from the zeros of $Q$ the bound follows from local uniform convergence. Fubini's theorem and a finite covering of $\overline{\mathcal A}$ give a contradiction.
\end{proof}

\begin{lemma}\label{lem:dir-cut}
Let $u$ be a psh germ with $e_1(u)=1$. Assume that its pole set is closed and that $u$ is pluriharmonic outside this set. For $a\geq1$ we have
\[
 e_r(\max(u,ag))=a^{(r-1)_+}\qquad(0\leq r\leq n).
\]
\end{lemma}
\begin{proof}
Put $v=\max(u,ag)$. Since $e_1(u)=1$, subtracting a constant from $u$ we may assume $u\leq g$ on a small ball $B$ and $v=ag$ near $\partial B$. This does not change the mixed masses. Off the poles, $dd^cu=0$, so the identity in the proof of Lemma~\ref{lem:mixed-maximum} gives $(dd^cv)^2=a\,dd^cv\wedge dd^cg$. Near each pole other than zero, $v=ag$ and the same identity holds. By induction,
\[
 (dd^cv)^j\wedge(dd^cg)^{n-j}=a^{j-1}dd^cv\wedge(dd^cg)^{n-1}
 \quad\text{on }B\setminus\{0\}.
\]
Truncating $g,v$ at $-N,-aN$ respectively, both sides have total mass $a^j$ by Stokes' formula since $v=ag$ near $\partial B$. For large $N$ these measures vanish on a fixed neighborhood of the boundary. Decreasing convergence and equality off zero therefore give $e_j(v)=a^{j-1}e_1(v)=a^{j-1}$.

For $1\leq j<n$, Lemma~\ref{mass:row} gives $\supp\sigma_j^v\subset[1,a]$ and
\[
 \int_{[1,a]}(a-r)\,d\sigma_j^v(r)=a e_j(v)-e_{j+1}(v)=0.
\]
Hence $\sigma_j^v=a^{j-1}\delta_a$. Since $\sigma_0^v=\delta_1$, the result follows from \eqref{mass:moment}.
\end{proof}

\begin{proof}[Proof of Theorem~\ref{thm:directional-range}]
\setlength{\abovedisplayskip}{9pt plus 2pt minus 3pt}
\setlength{\belowdisplayskip}{\abovedisplayskip}
By Theorem~\ref{thm:intro-measures} and Corollary~\ref{gap:rec}, the masses in \eqref{eq:dir-data} give $\sigma_0^u=\delta_1$, $\sigma_j^u=b^{j-1}\delta_b$ for $1\leq j<n$ and $e_n(\max(u,bg))=\widehat e_n(u)=b^{n-1}$. Hence $d_{\widehat M}(u,\max(u,bg))=0$ and $c_t(u)=c_t(\max(u,bg))$ by \eqref{p7:min-threshold-cont}.

For $1\leq x\leq s_n$ take $r_i=r\max(1,x/s_i)$. Then $\max(u,bg)\circ S_{\mathbf r}\leq-(x-o(1))r$ on $\mathcal A$ by \eqref{eq:dir-data}. The sets $S_{\mathbf r}\mathcal A$ for positive integers $r$ are disjoint, have volume comparable to $e^{-2rG(x)}$ and satisfy $\|z\|\asymp e^{-r}$. Thus $c_t(\max(u,bg))\leq(G(x)+t)/x$, giving $c_t(\max(u,bg))\leq m_t$.

We use the following estimate twice. Put $\ell_t(+\infty)=m_t$. For $k_1\leq a\leq+\infty$ and $0<\lambda<\ell_t(a)$, choose $0<c<\min(\lambda,a)$ sufficiently close to $\min(\lambda,a)$ and then $\varepsilon>0$ so small that
\[
 (1-\varepsilon)G(x)+t-cx-b(\lambda-c)>0
 \qquad(1\leq x\leq s_n).
\]
Indeed, for $\varepsilon=0$ the strict inequality at $c=\lambda$ follows from $\lambda<m_t$, and at $c=a<\lambda$ it follows from $\lambda<\ell_t(a)$. The choice is uniform in $x$ by compactness.

Suppose that $v\geq bg-O(1)$ and that for all sufficiently large $r$, uniformly in $\mathbf r$,
\[
 \int_{\mathcal A}e^{-2c v(S_{\mathbf r}\xi)}\,dV_{2n}(\xi)\leq C e^{2crx}.
\]
On $S_{\mathbf r}\mathcal A$ we have $\|z\|\asymp e^{-r}$ and $v\geq-br-O(1)$. Using this bound with coefficient $\lambda-c$ and the preceding estimate with coefficient $c$, we obtain
\begin{align*}
 \int_{S_{\mathbf r}\mathcal A}\|z\|^{2t}e^{-2\lambda v}\,dV_{2n}
 &\leq C'\exp\left(-2\sum_i r_i-2tr+2crx+2b(\lambda-c)r\right)\\
 &\leq C'\exp\left(-2\varepsilon\sum_i r_i\right),
\end{align*}
since $\sum_i r_i\geq rG(x)$. For integral $r_i$ sufficiently large, these sets partition a small polydisc up to a null set. Summation gives $c_t(v)\geq\lambda$.

Take $a=k_1$ and put $v^{(j)}=j^{-1}\log|\mathcal J(j\max(u,bg))_0|$. By the point extension estimate and Lemma~\ref{lem:directional-annuli},
\[
 v^{(j)}\geq\max(u,bg)-O_j(1),\qquad
 v^{(j)}\geq j^{-1}\log|P_i|-O_j(1).
\]
Since $j/K_j\to k_1>c$, choosing $i$ with $s_i r_i=rx$ gives the required integral bound for $v^{(j)}$ for all large $j$. Thus $c_t(v^{(j)})\geq\lambda$ and by \eqref{eq:weighted-threshold-convergence},
\[
 \frac1{c_t(\max(u,bg))}\leq\frac1\lambda+\frac1j\max\left(1,\frac n{n+t}\right).
\]
Letting $j\to\infty$ and then $\lambda\uparrow\ell_t(k_1)$ proves the lower bound.

\medskip\noindent\textit{Realization of all the values.}
The construction of $K'$ in the proof of \eqref{p7:min-range-formula} is independent of the dimension. With one height and independent fair binary digits on the translated interval $[2,3]$, it gives a nonatomic probability measure $\kappa$ whose logarithmic potential is $-\infty$ on its compact support $K$. For $k_1\leq a\leq+\infty$ put, with $k_1/(+\infty)=0$,
\[
 \kappa_a=\frac{k_1}{a}\delta_1+\left(1-\frac{k_1}{a}\right)\kappa,\qquad
 f_\rho(z)=\sum_{i=1}^n\rho^{i-1}z_i^{k_i}\quad(1\leq\rho\leq3),
\]
\[
 v(a)=\max\left(\frac1{k_1}\int_{\{1\}\cup K}\log|f_\rho|\,d\kappa_a(\rho),\,bg\right).
\]
The first term is psh by integration. If $f_\rho(z)=0$ for some $\rho$ in the support of $\kappa_a$, this term is $-\infty$ at $z$ by the Lipschitz dependence on $\rho$ and the choice of $\kappa_a$. Otherwise it is pluriharmonic near $z$ by compactness. On weighted polydiscs estimate each monomial of $f_\rho$ from above and take positive real coordinates on the distinguished boundary for the reverse bound. Thus the first term has directional Lelong number $\min_i s_i a_i$ and Lelong number one. The cutoff preserves these directional Lelong numbers since $b\geq s_n$. Lemma~\ref{lem:dir-cut} with cutoff $bg$ gives the masses in \eqref{eq:dir-data} and $e_n(v(a))=b^{n-1}$.

We claim that
\[
 c_t(v(a))=\ell_t(a)\qquad(k_1\leq a\leq+\infty).
\]
For $d_i=\exp(rx/s_i-r_i)$ we have $0<d_i\leq1$, $\max_i d_i=1$ and
\[
 e^{k_1rx}f_\rho(S_{\mathbf r}\xi)=f_\rho(d_1\xi_1,\ldots,d_n\xi_n).
\]
For $0<c<a$ we have, uniformly for $0\leq d_i\leq1$ with $\max_i d_i=1$,
\[
 \int_{\mathcal A}\exp\left(-\frac{2c}{k_1}
       \int_{\{1\}\cup K}\log|f_\rho(d_1\xi_1,\ldots,d_n\xi_n)|\,d\kappa_a(\rho)\right)dV_{2n}(\xi)
 \leq C_{c,a}.
\]
Indeed, for fixed $(d_1,\ldots,d_n)$ and $\xi\in\overline{\mathcal A}$ the polynomial in $\rho$ is nonzero. Its roots have total $\kappa_a$-mass at most $k_1/a<k_1/c$. Choose a neighborhood of these roots of $\kappa_a$-mass $\delta<k_1/c$. Outside it the logarithm is bounded below locally uniformly in the parameters and $\xi$. For $\delta>0$, Jensen's inequality bounds the exponential by a constant times the normalized average of $|f_\rho(d_1\xi_1,\ldots,d_n\xi_n)|^{-2c\delta/k_1}$ on this neighborhood. Choose $i$ with $d_i=1$ at the fixed point. There the derivative with respect to $\xi_i$ has modulus $k_i\rho^{i-1}|\xi_i|^{k_i-1}$. It stays bounded away from zero in a neighborhood, uniformly for $\rho\in[1,3]$. The change of variables in this coordinate has multiplicity at most $k_i$ and $2c\delta/k_1<2$. A finite covering gives the estimate.

For $0<\lambda<\ell_t(a)$ choose $c$ as above. Scaling gives the bound $C_{c,a}e^{2crx}$ for the integral of $e^{-2c(v(a)\circ S_{\mathbf r})}$ over $\mathcal A$. Since $v(a)\geq bg$, the argument on the annuli gives $c_t(v(a))\geq\lambda$. Thus $c_t(v(a))\geq\ell_t(a)$.

Since $c_t(v(a))\leq m_t$, equality holds for $a=+\infty$. Let $a<+\infty$ and $x=s_\ell$, $2\leq\ell\leq n$. For $r_i=r\max(1,x/s_i)$,
\[
 f_1(d_1\xi_1,\ldots,d_n\xi_n)\longrightarrow\sum_{i\leq\ell}\xi_i^{k_i}
 \qquad\text{in } C^1\text{ on compact sets}.
\] The limit has a smooth zero with all coordinates nonzero. In a small fixed neighborhood of this point consider the set
\[
 |f_1(d_1\xi_1,\ldots,d_n\xi_n)|\leq e^{-a(b-x)r}.
\]
By the implicit function theorem its volume is at least a positive constant times $e^{-2a(b-x)r}$. This also holds for $b=x$ by shrinking the neighborhood. The functions $f_\rho(d_1\xi_1,\ldots,d_n\xi_n)$ are uniformly bounded there for $\rho\in K$. The atom of mass $k_1/a$ at $1$ therefore gives $v(a)\circ S_{\mathbf r}\leq-br+O(1)$ on this set. Choose a sequence $r\to\infty$ for which the images are disjoint. The integral of $\|z\|^{2t}e^{-2\lambda v(a)}$ over each image is bounded below by a positive constant times
\[
 \exp\big(-2r[G(x)+t+a(b-x)-b\lambda]\big).
\]
This proves $c_t(v(a))\leq\ell_t(a)$.

Since $G(x)+t\geq m_t x$, we have $\ell_t(a)=m_t$ for $a\geq\max(k_1,m_t)$. By continuity and monotonicity of $\ell_t$ every value in the interval is attained. The germs $v(k_1)$ and $v(+\infty)$ attain the endpoints for all $t>-n$.

Suppose finally that $k_n<k_1k_2$. By homogeneity we may assume $\min_i a_i=1$. Then $\min_i\ord_{w,\mathbf a}z_i=1$ since the coordinate change is invertible. We put $d_0=\min_i k_i\ord_{w,\mathbf a}z_i\leq k_n$. For each $i$ attaining this minimum, the initial polynomial of $z_i^{k_i}$ of weight $d_0$ has ordinary order divisible by $k_i$ and at most $d_0$. These orders are distinct, since a common one would be at least $k_i k_j\geq k_1k_2$ for some $i\ne j$. Hence the terms of least ordinary degree in the initial polynomial of $f_\rho$ of weight $d_0$ come from a single summand. At a fixed general point, this homogeneous term is bounded away from zero uniformly for $1\leq\rho\leq3$. Multiplying this vector by a sufficiently small constant, we obtain a point $\xi$ in the unit polydisc at which the initial polynomial is bounded away from zero uniformly in $\rho$. On substituting $w_i=e^{-a_iT}\xi_i$, we get
\[
 \log |f_\rho(z(w))|=-d_0T+O(1)\qquad (1\leq\rho\leq3).
\]
The upper bound holds throughout the weighted polydisc. Thus the first term defining $v(a)$ has directional Lelong number $d_0/k_1$, unchanged by the cutoff since $d_0/k_1\leq b$. All the germs $v(a)$ satisfy \eqref{eq:dir-all}.
\end{proof}

\begin{corollary}\label{cor:directional-sharp}
Let $n=3$ and $(k_1,k_2,k_3)=(2,3,5)$. Suppose that \eqref{eq:dir-data} holds for every $\mathbf a\in(0,\infty)^3$, with $b=6$. For each $t>-3$ the set of values of $c_t$ is
\[
 \left[\min\left\{m_t,\frac{73+6t}{36}\right\},m_t\right],
 \qquad m_t=\min\left\{3+t,\frac{7+2t}{3},\frac{31+6t}{15}\right\}.
\]
The same holds if we impose \eqref{eq:dir-all} and $e_3=36$. In particular the range of $c_0$ is $[73/36,31/15]$.
\end{corollary}
\begin{proof}
Since $G(1)=3$, $G(3/2)=7/2$ and $G(5/2)=31/6$, the formulas follow from Theorem~\ref{thm:directional-range} and $5<2\cdot3$.
\end{proof}

\begin{theorem}\label{thm:directional-example}
Let $n=3$, $f=z_1^2+z_2^3+z_3^5$, $h=f^2+z_1^4$ and
\[
 \varphi_\theta=\max\left(\frac{1-\theta}{2}\log|f|
                   +\frac{\theta}{4}\log|h|,6g\right),
 \qquad 0\leq\theta\leq1,
\]
where terms with zero coefficient are omitted. Then $\varphi_\theta\in\mathcal E_{\rm loc}$ and for every $w,\mathbf a$ as above,
\[
 \nu_{w,\mathbf a}(\varphi_\theta)
 =\tfrac12\min(2\ord_{w,\mathbf a}z_1,3\ord_{w,\mathbf a}z_2,5\ord_{w,\mathbf a}z_3).
\]
Moreover,
\begin{equation}\label{eq:directional-profile}
 e_r(\varphi_\theta)=6^{(r-1)_+}\quad(0\leq r\leq3),
 \qquad
 c_0(\varphi_\theta)=
 \min\left\{\frac{31}{15},\frac{31+42/(1-\theta)}{36}\right\},
\end{equation}
where $1/0=+\infty$. In particular, with all these masses and directional Lelong numbers fixed, $c_0$ takes every value in $[73/36,31/15]$. Every rational value in this interval is attained by a germ with analytic singularities.
\end{theorem}

\begin{proof}
The bounds $6g\leq\varphi_\theta\leq g+O(1)$ give $\varphi_\theta\in\mathcal E_{\rm loc}$. By the initial form argument in Theorem~\ref{thm:directional-range}, replacing the coefficient of $z_1^2$ in $f$ by any nonzero number preserves its weighted order in every coordinate system. Since $h=(f+iz_1^2)(f-iz_1^2)$, we have $\ord_{w,\mathbf a}h=2\ord_{w,\mathbf a}f$. Thus the first term in the maximum has directional Lelong number $\frac12\ord_{w,\mathbf a}f\leq(5/2)\min_i a_i$, unchanged by the cutoff. It has Lelong number one and is pluriharmonic off its closed pole set. Lemma~\ref{lem:dir-cut} with $a=6$ gives the masses.

To compute $c_0$, put
\[
 D_r\xi=(r^{15}\xi_1,r^{10}\xi_2,r^6\xi_3),\qquad
 \mathcal S=\mathbb D^3\setminus D_{1/2}(\mathbb D^3).
\]
For $r=2^{-j}$, $j$ sufficiently large, the sets $D_r(\mathcal S)$ partition a punctured neighborhood of zero. On $\mathcal S$ write $d_\theta=|f(\xi)|^{1-\theta}|h(\xi)|^{\theta/2}$, omitting factors with zero exponent. By a change of variables,
\begin{equation}\label{eq:directional-shell}
 \int_{D_r(\mathcal S)}e^{-2c\varphi_\theta}\,dV_6
 =r^{62-30c}\int_{\mathcal S}
     \max(d_\theta,r^{-30}\|D_r\xi\|^{12})^{-c}\,dV_6 .
\end{equation}
By Corollary~\ref{cor:directional-sharp}, $c_0(\varphi_\theta)\leq31/15$. For $\theta<1$ take a neighborhood in the interior of $\mathcal S$ of a point where $f=0$ and $\xi_1\xi_3\ne0$. There $f$ is a local coordinate. On $|f|<r^{42/(1-\theta)}$ we have
\[
 \max(d_\theta,r^{-30}\|D_r\xi\|^{12})\leq C r^{42}.
\]
The integral over the corresponding subset of $D_r(\mathcal S)$ is bounded below by $Cr^{62+84/(1-\theta)-72c}$, with $C>0$ independent of $r$. Hence $c_0(\varphi_\theta)\leq(31+42/(1-\theta))/36$.

Conversely, put
\[
 \alpha=\min\left\{\frac{31}{15},\frac{2}{1-\theta}\right\},\qquad
 c=\lambda\frac{31+21\alpha}{36},\qquad 0<\lambda<1.
\]
In \eqref{eq:directional-shell} use the lower bound $d_\theta$ for the maximum with exponent $\lambda\alpha$ and the bound $r^{-30}\|D_r\xi\|^{12}\geq r^{42}|\xi_3|^{12}$ with exponent $c-\lambda\alpha=\lambda(31-15\alpha)/36$. Since $62-30c-42(c-\lambda\alpha)=62(1-\lambda)$, we obtain
\[
 \int_{D_r(\mathcal S)}e^{-2c\varphi_\theta}\,dV_6
 \leq r^{62(1-\lambda)}
 \int_{\mathcal S}d_\theta^{-\lambda\alpha}|\xi_3|^{-\lambda(31-15\alpha)/3}\,dV_6 .
\]
On $\overline{\mathcal S}$ the hypersurfaces $f=0$, $f\pm i\xi_1^2=0$ are smooth and transverse to $\xi_3=0$. Off their common intersection $\{\xi_1=f=0\}$ at most one of the three factors vanishes. Local integrability follows since
\[
 \alpha(1-\theta)\leq2,\qquad \alpha\theta/2\leq31/30,\qquad
 0\leq(31-15\alpha)/3\leq1/3.
\]
Near the intersection $|\xi_3|$ is bounded below and $\xi_1,f$ are two local coordinates. Putting $y=\xi_1^2$, we are reduced to the local integrability at the origin in $\C^2$ of
\[
 |y|^{-1}|f|^{-\lambda\alpha(1-\theta)}
 |f+iy|^{-\lambda\alpha\theta/2}|f-iy|^{-\lambda\alpha\theta/2}\,dV_4(y,f).
\]
The four lines meet the unit sphere in disjoint circles. Each exponent is less than two and their sum is $1+\lambda\alpha<4$, so both the angular and the radial integrals are finite. Summing over $r=2^{-j}$ and letting $\lambda\uparrow1$ gives
\[
 c_0(\varphi_\theta)\geq\frac{31+21\alpha}{36}
 =\min\left\{\frac{31}{15},\frac{31+42/(1-\theta)}{36}\right\}.
\]
This proves \eqref{eq:directional-profile}.

If $\theta=p/k$ with integers $0\leq p\leq k$ and $k>0$, then
\[
 \varphi_{p/k}=\frac1{4k}\log\left|\big(f^{2(k-p)}h^p\big)+\m^{24k}\right|+O(1).
\]
For every rational $q\in[73/36,31/15]$, the number $\theta=1-42/(36q-31)$ is rational and belongs to $[0,1/31]$. By \eqref{eq:directional-profile}, $c_0(\varphi_\theta)=q$.
\end{proof}

\pagebreak[3]
The directional data of Theorem~\ref{thm:directional-example} do not determine Lelong numbers over $0$. Blowing up three successive chart origins with exceptional coordinates $z_2$, $y=z_1/z_2$ and $y$ gives
\[
 \pi(y,T,V)=(y^3T,y^2T,y^4TV).
\]
At $P=(0,-1,0)$ the last factor in
\[
 f\circ\pi=y^6T^2(1+T+y^{14}T^3V^5)
\]
has order one. Thus $\ord_P(f\circ\pi)=7$ and $\ord_P(h\circ\pi)=12$ since $h=f^2+z_1^4$. As $\nu(g\circ\pi,P)=2$, we obtain
\[
 \nu(\varphi_\theta\circ\pi,P)=\tfrac72(1-\theta)+3\theta=\frac{7-\theta}{2}.
\]

\section{Extremal weighted thresholds and toric realizations}\label{sec:extremal-toric}

We first consider the functions $F_\mu$ of Theorem~\ref{p7:min-exact-threshold}. In Section~\ref{ratio:sec} we prove Theorem~\ref{ratio:all} for arbitrary $F$ admitting a toric realization. Throughout this section put $\tau=n+t$ for $t>-n$.

\subsection{General and toric minima for measures of finite support}
We use the notation of Section~\ref{sec:finite-model}.

\begin{theorem}\label{thm:fixed-profile-extremal}
Let $n\geq3$, $d>0$, $0<a_1<\cdots<a_k=H$ and $\mu=\gamma\delta_d+\sum_{i=1}^k\beta_i\delta_{d+a_i}$, where $\beta_i>0$ and $\gamma=d-\sum_{i=1}^k\beta_i\geq0$. For $t>-n$ we have
\begin{equation}\label{eq:fixed-profile-threshold-formula}
 \frac1{c_{*,t}(F_\mu)}=
 \min_{s\geq d}
 \max\left\{\frac{s}{\tau},\frac{D_\mu(s)}2,B_\mu(s)\right\}.
\end{equation}
A toric realization of $F_\mu$ exists if and only if $k\leq n$. In this case
\begin{equation}\label{eq:fixed-profile-toric-formula}
 \frac1{c_{*,t}^{\rm tor}(F_\mu)}=
 \min_{s\geq d}\max\left\{\frac{s}{\tau},B_\mu(s)\right\}.
\end{equation}
The germ \eqref{intro:pencil} attains the minimum in \eqref{eq:fixed-profile-threshold-formula} for all $t>-n$ when the $f_i$ are pairwise \mbox{nonproportional} linear forms in $z_1,z_2$. For $k\leq n$, distinct coordinate forms give a toric germ attaining the minimum in \eqref{eq:fixed-profile-toric-formula} for all $t>-n$. Both germs have the representing measures \eqref{eq:fixed-profile-slope-rows}.
\end{theorem}

By Section~\ref{sec:finite-model}, the germ \eqref{intro:pencil} realizes $F_\mu$. Formula \eqref{eq:fixed-profile-threshold-formula} follows from \eqref{p7:min-exact-formula}.

\subsection{The minimum for a pencil of hyperplanes}\label{sec:extremal-pencil}
For a psh germ $v$ with $e_1(v)>0$ and weights $\xi_i>0$, we have
\[
 c_t(v)\,\nu_{z,\xi}(v)\leq\sum_i\xi_i+t\min_i\xi_i .
\]
Indeed, let $0<c<c_t(v)$. On $\frac12e^{-R\xi_i}<|z_i|<e^{-R\xi_i}$, $1\leq i\leq n$, we have $v\leq-R\nu_{z,\xi}(v)+o(R)$ and $\|z\|\asymp e^{-R\min_i\xi_i}$. The integral of $\|z\|^{2t}e^{-2cv}$ on this set tends to zero as $R\to\infty$. Thus $c\,\nu_{z,\xi}(v)\leq\sum_i\xi_i+t\min_i\xi_i$. Let $c\uparrow c_t(v)$.

Let $v$ be given by \eqref{intro:pencil} with the forms in $z_1,z_2$. Take $E=\{i\}$ for $\ell=1$ and $E=\{j,\ldots,k\}$ for $\ell=2$, $1\leq i,j\leq k$. Choose unitary coordinates so that the $f_i$, $i\in E$, depend only on $z_1,\ldots,z_\ell$. Put
\[
 b=\sum_{i\in E}\frac{\beta_i}{a_i},\qquad
 \xi_p=b+\mathbf1_{\{p\leq\ell\}}\quad(1\leq p\leq n).
\postdisplaypenalty=-10000
\]
For $i\in E$ the weighted order of $f_i$ is at least $b+1$. For the other forms it is at least $b$. Since $\alpha_i(x)=\beta_i(1-x/a_i)_+$, the finite maximum in \eqref{intro:pencil} gives
\[
 \nu_{z,\xi}(v)\geq\min_{0\leq x\leq H}
 \left\{b(d+x)+\sum_{i\in E}\alpha_i(x)\right\}
 \geq bd+\sum_{i\in E}\beta_i .
\]
Since $\ell<n$, we have $\min_p\xi_p=b$. Hence
\begin{equation}\label{sharp:lower}
 \frac1{c_t(v)}\geq
 \frac{\displaystyle\sum_{i\in E}\beta_i(1+d/a_i)}
      {\displaystyle\ell+\tau\sum_{i\in E}\beta_i/a_i}.
\end{equation}
Together with $1/c_t(v)\geq d/\tau$ for $\xi=(1,\ldots,1)$, these give all the bounds in \eqref{p7:min-exact-quotients} for $\lambda=1$. Thus $v$ attains the minimum in \eqref{eq:fixed-profile-threshold-formula}. For $\ell=1$, \eqref{sharp:lower} holds for arbitrary forms in \eqref{intro:pencil}.

\subsection{Rigidity of the toric diagrams}\label{sec:extremal-toric-rigidity}

We use the notation of Section~\ref{sec:facet-formula}. Put $\Sigma_n=\{x\in\orth:\sum_i x_i=1\}$ and $\one=(1,\ldots,1)$. Let $\mathbf e_i$ be the coordinate vectors. For a toric germ $v\in\mathcal E_{\rm loc}$ with indicator diagram $A$, write $e_j(A)=e_j(v)$, $\sigma_j^A=\sigma_j^v$ and $c_0(A)=c_0(v)$. For $\xi_i>0$, $h_A(\xi)$ is the directional Lelong number of $v$ (see \cite{Ki94}). We have
\begin{align}
 n!\covol(A+q\Delta)&=\sum_{j=0}^n\binom nj e_j(A)q^{n-j},
                                      \quad q\geq0,\label{gap:poly}\\
 1/c_0(A)&=\min\{r:r\one\in A\}
        =\sup\{h_A(\xi):\xi\in\Sigma_n,\ \xi_i>0\}.\label{gap:threshold}
\end{align}
The first formula follows by expanding the top covolume formula for $v+qg$. For the diagram $A_s$ of $\max(v,sg)$ we have $h_{A_s}=\min(h_A,sh_\Delta)$.

Suppose $n\geq3$, $m=n-1$ and $d=e_1(A)=\min_{x\in A}\sum_i x_i>0$. Put $\mu=\sigma_1^A$ and let $L_n(\mu)$ be given by \eqref{p7:min-masses}. For $1\leq i\leq n$ put
\[
 R_i(y)=h_A(\one+y\mathbf e_i)-d\quad(y\geq0),\qquad
 \nu_i=(R_i)_*(-R_i''),\qquad d_i=\nu_i((0,\infty)),
\]
where the derivative is taken in the sense of distributions on $(0,\infty)$.

\begin{proposition}\label{gap:rigid}
For every Borel set $E\subset(0,\infty)$ we have $\mu(d+E)=\sum_{i=1}^n\nu_i(E)$. Moreover,
\begin{equation}\label{gap:pair-defect}
 e_n(A)-L_n(\mu)\geq\sum_{i:d_i>0}\frac1{d_i}
 \int_{\{0<h<r<\infty\}}h(r^{m-1}-h^{m-1})\,d\nu_i(h)\,d\nu_i(r).
\end{equation}
Suppose that $D_\mu(d)>0$. Let $I_1,\ldots,I_k$ be Borel subsets of $[\delta,\infty)$ at pairwise distance at least $\delta>0$, numbered so that $\mu(d+I_1)\geq\cdots\geq\mu(d+I_k)$. Then
\begin{equation}\label{gap:separated}
 e_n(A)-L_n(\mu)\geq\frac{2^m-2}{4}\,\frac{\delta^m}{D_\mu(d)}
                    \left(\sum_{i>n}\mu(d+I_i)\right)^2 .
\end{equation}
If $\sum_{i=1}^k\mu(d+I_i)=D_\mu(d)$, then
\begin{equation}\label{gap:ray-defect}
 e_n(A)-L_n(\mu)
 \geq\frac{2^m-2}{4}\,\delta^m\sum_j\big(d_j-\max_i\nu_j(I_i)\big)
 \geq\frac{2^m-2}{4}\,\delta^m\sum_{i>n}\mu(d+I_i).
\end{equation}
For $\mu$ as in Theorem~\ref{thm:fixed-profile-extremal}, take the singletons $\{a_i\}$ in order of nonincreasing mass. If $e_n(A)=L_n(\mu)$, then $k\leq n$. If in addition $k=n$, then, up to a permutation of the coordinates,
\[
             A\cap d\Sigma_n=(\beta_1,\ldots,\beta_n)+\gamma\Sigma_n.
\]
In this case $\max_i \beta_i\leq d/n$ implies $c_0(A)=n/d$.
\end{proposition}

\begin{proof}
For $s\geq0$ put
\[
 S_s=A\cap(d+s)\Sigma_n,\qquad \ell_i(s)=\min_{x\in S_s}x_i,\qquad
 Y_A(s)=d+s-\sum_i\ell_i(s)\geq0 .
\]
Each $\ell_i$ is convex and nonincreasing. It is continuous, including at zero by compactness, and tends to zero at infinity. Otherwise the complement of $A$ would contain a slab of infinite volume. By the definition of $R_i$,
\[
 R_i(y)=\min_{s\geq0}\{s+y\ell_i(s)\}.
\]
Thus $R_i$ is nondecreasing and concave, $R_i(0)=0$ and $R_i(y)/y\to0$ as $y\to\infty$. For $y>0$ a minimizing $s$ satisfies $s\leq y\ell_i(0)$ and $\ell_i(s)\leq R_i(y)/y\leq\ell_i(0)$. Hence
\[
 R'_{i,+}(0)=\ell_i(0),\qquad R'_{i,+}(y)\downarrow0\quad(y\to\infty).
\]
Unless $R_i\equiv0$, the function $R_i$ increases strictly on the interval where $R_i(y)<\sup R_i$. Thus $d_i=\ell_i(0)$ and, writing $K_i(r)=\nu_i((r,\infty))$ for $r\geq0$, we have
\[
 K_i(R_i(y))=(-R_i'')((y,\infty))=R'_{i,+}(y).
\]
These identities also hold when $R_i\equiv0$.

\medskip
\noindent\textit{Sections and the first representing measure.} Suppose that $A\supset(d+H)\Delta$ for some $H>0$. Then $\ell_i(s)=0$ for $s\geq H$. We have
\begin{equation}\label{small:areas}
 e_2(A)=d^2+2\sum_i\int_0^H\ell_i(s)\,ds,\qquad
 e_n(A)\geq (d+H)^n-n\int_0^H Y_A(s)^m\,ds .
\end{equation}
On a hyperplane of fixed coordinate sum we compute the volume by omitting one coordinate. The choice is immaterial since the Jacobian of the change of coordinates has absolute value one. As $S_s$ lies in a translate of $Y_A(s)\Sigma_n$, its volume is at most $Y_A(s)^m/m!$. Integration in $s$ gives the inequality in \eqref{small:areas}.

For $q>0$ the section of $A+q\Delta$ of sum $d+s+q$ is $S_s+q\Sigma_n$. Indeed, by completeness any excess over $q$ in the coordinate sum of the second summand can be transferred to the first. Translate $S_s$ by subtracting the coordinate minima. It now lies in $Y_A(s)\Sigma_n$ and meets each coordinate hyperplane. If $x\in(q+Y_A(s))\Sigma_n$ has at most one coordinate less than $Y_A(s)$, choose $i$ with $x_i=\min_j x_j$ and a point $y$ in the translated section with $y_i=0$. Then $x_j\geq Y_A(s)\geq y_j$ for $j\ne i$, so $x-y\in q\Sigma_n$. Every omitted point thus has two coordinates less than $d+H$ for $0\leq s\leq H$. Omitting a third coordinate and integrating in the two small coordinates first gives a volume at most $(d+H)^2(q+d+H)^{m-2}/(m-2)!$ for each pair. Hence uniformly in $s$,
\[
 \vol_m(S_s+q\Sigma_n)
 =\frac{q^m}{m!}
   +\frac{Y_A(s)q^{m-1}}{(m-1)!}+O(q^{m-2})
 \qquad(q\to\infty).
\]
The coefficient of $q^{m-1}$ in
\[
 n!\covol(A+q\Delta)
   =(d+H+q)^n-n!\int_0^H\vol_m(S_s+q\Sigma_n)\,ds
\]
is $\binom n2 e_2(A)$ by polarization. Consequently $e_2(A)=(d+H)^2-2\int_0^H Y_A(s)\,ds$, as claimed in \eqref{small:areas}.

For an arbitrary diagram $A$ we claim that
\begin{equation}\label{small:ray}
 \sigma_1^A=Y_A(0)\delta_d+\sum_i(r\mapsto d+r)_*\nu_i .
\end{equation}
Fix $i$ and omit the index. For $a\geq0$ put
\[
 J_r(a)=\int_0^r(1-a/K(q))_+\,dq,\qquad 0\leq r\leq\infty ,
\]
where the integrand is zero when $K(q)=0$. We have
\[
 \big|\{s\geq0:\ell(s)>a\}\big|
 =\sup_{y\geq0}\{R(y)-ay\}
 =\int_0^\infty(R'_+(y)-a)_+\,dy
 =J_\infty(a).
\]
For $0<a<\ell(0)$ take a supporting line of slope $-1/y$ at the point where $\ell(s)=a$. Then $R(y)=s+ay$ and $R(q)\leq s+aq$ for every $q\geq0$, proving the first equality. The second follows from the concavity of $R$. For the last equality put $q=R(y)$ where $R'_+(y)>0$ and use $K(R(y))=R'_+(y)$. If $a\geq\ell(0)$, all terms vanish. The case $a=0$ follows by monotone convergence.

For $r>0$ the ray function of $A_{d+r}$ is $\min(R,r)$, since $h_\Delta(\one+y\mathbf e_i)=1$. If $R$ first reaches $r$ at $y_0$, the drop of the right derivative there is $(-R'')([y_0,\infty))$. Thus the new ray measure is $(\min(\cdot,r))_*\nu$, with tail $K(q)\mathbf1_{\{q<r\}}$. This also holds if $R$ never reaches $r$. The corresponding level set for the truncated diagram has length $J_r(a)$. Since $2\int_0^\infty J_r(a)\,da=\int_0^r K(q)\,dq$, the layer formula, \eqref{small:areas} and \eqref{eq:cutoff-base} give
\[
 \int_{[d,\infty)}\min(d+r,q)\,d\mu(q)
 =e_2(A_{d+r})=d^2+\sum_i\int_0^r K_i(q)\,dq .
\]
Taking right derivatives gives $\mu((d+r,\infty))=\sum_i K_i(r)$ for $r>0$, hence also for $r=0$ by passage to the limit. Since $\mu$ has mass $d$ and $K_i(0)=\ell_i(0)$, we get $\mu(\{d\})=Y_A(0)$. This proves \eqref{small:ray}.

\medskip
\noindent\textit{Comparison on each ray.} Suppose again that $A\supset(d+H)\Delta$. For every bounded nonnegative nondecreasing function $f$ on $[0,H]$ we have, omitting the index $i$,
\[
 \begin{aligned}
 \int_0^H f(s)\ell(s)\,ds
 &=\int_0^\infty\int_0^{J_H(a)}f(s)\,ds\,da\\
 &=\int_0^H K(r)\int_0^1\theta f\big(J_r((1-\theta)K(r))\big)\,d\theta\,dr .
 \end{aligned}
\]
Indeed, in the inner integral put $s=J_r(a)$. This is an absolutely continuous nondecreasing function of $r$ with derivative $(1-a/K(r))_+$ almost everywhere. Interchanging the integrals and putting $a=(1-\theta)K(r)$ gives the second equality.

Only $r$ with $K(r)>0$ contribute. For such $r$ we have $K(q)\geq K(r)$ if $q<r$, whence $J_r((1-\theta)K(r))\geq\theta r$. Replacing the argument of $f$ by $\theta r$ gives the lower bound
\[
 \int_0^H K(r)\int_0^1\theta f(\theta r)\,d\theta\,dr
 =\int_{(0,H]}\int_0^h f(s)(1-s/h)\,ds\,d\nu(h).
\]
Indeed, write $K(r)=\nu((r,H])$, integrate first in $r$ from $0$ to $h$ and put $s=\theta r$. The remaining integral in $\theta$ extends from $s/h$ to $1$. For the characteristic function of $[s,H]$ we obtain
\begin{equation}\label{small:dominance}
 2\int_s^H\ell_i(r)\,dr\geq
 \int_{(0,H]}\frac{(h-s)_+^2}{h}\,d\nu_i(h),\qquad 0\leq s\leq H .
\end{equation}
Put $w_\mu(s)=d+s-D_\mu(d+s)$. Summing over the rays and using \eqref{small:ray}, we get $\int_0^H f(s)(w_\mu(s)-Y_A(s))\,ds\geq0$. Taking $f=Y_A^{m-1}$ and using convexity, we obtain
\begin{equation}\label{small:tangent}
 \int_0^H (w_\mu^m-Y_A^m)\,ds
 \ \geq\ m\int_0^H Y_A^{m-1}(w_\mu-Y_A)\,ds\ \geq\ 0 .
\end{equation}

\medskip
\noindent\textit{Proof of \eqref{gap:pair-defect}.} Fix $i$ with $d_i>0$ and omit the index in $K$ and $\nu$. We estimate the difference between the two arguments of $f$. For $K(r)>0$ we have
\[
 \begin{aligned}
 J_r((1-\theta)K(r))-\theta r
 &=(1-\theta)\int_0^r\frac{K(q)-K(r)}{K(q)}\,dq\\
 &\geq\frac{1-\theta}{d_i}\int_{(0,r]}h\,d\nu(h),
 \end{aligned}
\]
since $K(q)\leq d_i$ and $\int_0^r(K(q)-K(r))\,dq=\int_{(0,r]}h\,d\nu(h)$. For $0\leq x\leq y\leq H$ we have $Y_A(y)-y\geq Y_A(x)-x\geq0$. Hence
\[
 Y_A(y)^{m-1}-Y_A(x)^{m-1}
 \geq y^{m-1}-x^{m-1}\geq(m-1)x^{m-2}(y-x).
\]
Take $x=\theta r$ and $y=J_r((1-\theta)K(r))$. Multiply by $\theta K(r)$ and integrate in $\theta$ and $r$ as above with $f=Y_A^{m-1}$. By \eqref{p7:min-masses}, $L_n(\mu)=(d+H)^n-n\int_0^H w_\mu(s)^m\,ds$. Thus \eqref{small:areas}, \eqref{small:tangent} and $nm\int_0^1\theta^{m-1}(1-\theta)\,d\theta=1$ give
\[
 \begin{aligned}
 e_n(A)-L_n(\mu)
 &\geq nm\int_0^H Y_A(s)^{m-1}\big(w_\mu(s)-Y_A(s)\big)\,ds\\
 &\geq\sum_{i:d_i>0}\frac{m-1}{d_i}
       \int_0^H r^{m-2}K_i(r)\int_{(0,r]}h\,d\nu_i(h)\,dr\\
 &=\sum_{i:d_i>0}\frac1{d_i}
       \int_{\{0<h<q\leq H\}}h(q^{m-1}-h^{m-1})\,d\nu_i(h)\,d\nu_i(q).
 \end{aligned}
\]
For the last equality write $K_i(r)=\nu_i((r,H])$ and integrate first over $h\leq r<q$.

For general $A$ apply this estimate to $A_{d+H}$. By \eqref{gap:poly} and \eqref{p7:min-masses},
\[
 e_n(A_{d+H})\uparrow e_n(A),\qquad L_n(\sigma_1^{A_{d+H}})\uparrow L_n(\mu)
 \qquad(H\to\infty),
\]
since $A_{d+H}\downarrow A$ and $\sigma_1^{A_{d+H}}=(\min(\cdot,d+H))_*\mu$ by \eqref{small:ray}. The ray masses $d_i$ are unchanged. For $0<h<r$ the truncated kernel $h(\min(r,H)^{m-1}-h^{m-1})_+$ increases to $h(r^{m-1}-h^{m-1})$. Thus \eqref{gap:pair-defect} follows by monotone convergence.

\medskip
\noindent\textit{Separated sets.} Choose a maximal entry in each row of $(\nu_j(I_i))_{j,i}$. Let $U$ be the union of the $I_i$ corresponding to columns not chosen in any row. At most $n$ columns are chosen. Since the sets are numbered in order of nonincreasing mass,
\[
 \sum_j\nu_j(U)=\mu(d+U)\geq\sum_{i>n}\mu(d+I_i).
\]
For $h<r$ in distinct sets we have $h,r-h\geq\delta$, so
$h(r^{m-1}-h^{m-1})\geq(2^{m-1}-1)\delta^m$.
Each pair of distinct sets contributes the product of their masses on the ray when the heights are taken in increasing order. Moreover,
\[
 2\sum_{i<p}\nu_j(I_i)\nu_j(I_p)
 \geq\sum_i\nu_j(I_i)\left(\sum_p\nu_j(I_p)-\max_p\nu_j(I_p)\right)
 \geq\nu_j(U)^2 .
\]
By \eqref{small:ray}, $\sum_jd_j=\mu((d,\infty))=D_\mu(d)$. Hence \eqref{gap:pair-defect} and the Cauchy--Schwarz inequality give
\[
 e_n(A)-L_n(\mu)\geq\frac{2^m-2}{4}\,\delta^m
   \sum_{j:d_j>0}\frac{\nu_j(U)^2}{d_j}
 \geq\frac{2^m-2}{4}\,\delta^m\frac{\mu(d+U)^2}{D_\mu(d)} .
\]
This proves \eqref{gap:separated}. If $\sum_i\mu(d+I_i)=D_\mu(d)$, then $\sum_i\nu_j(I_i)=d_j$ for each $j$. Using $d_j(d_j-\max_i\nu_j(I_i))$ in place of $\nu_j(U)^2$ and observing that $d_j-\max_i\nu_j(I_i)\geq\nu_j(U)$, we obtain \eqref{gap:ray-defect}.

Suppose now that $\mu$ has the stated finite support and $e_n(A)=L_n(\mu)$. By \eqref{small:ray} the first representing measure of $A_{d+H}$ is $\mu$. Thus $L_n(\mu)\leq e_n(A_{d+H})\leq e_n(A)$ by Theorem~\ref{p7:first-measure-realization}, whence $A=A_{d+H}$ by \eqref{gap:poly}. By \eqref{gap:ray-defect}, for each $j$ there is at most one $i$ such that $\nu_j(\{a_i\})>0$. Thus $k\leq n$. Moreover, equality holds in \eqref{small:areas} and \eqref{small:tangent}. Equality in the section volume estimate implies
\[
 S_s=(\ell_1(s),\ldots,\ell_n(s))+Y_A(s)\Sigma_n
\]
for almost every $0<s<H$, since $Y_A(s)>0$ and a proper closed convex subset of that simplex has smaller relative volume. By closedness of $A$ and continuity of the minima the right-hand side is contained in $S_s$ for every $s\in[0,H]$. The reverse inclusion holds by definition. If $k=n$, after relabeling we have $\ell_i(0)=\beta_i$ for $1\leq i\leq n$. Thus $S_0=(\beta_1,\ldots,\beta_n)+\gamma\Sigma_n$. If $\max_i \beta_i\leq d/n$, the point $(d/n)\one$ belongs to this face, which proves the assertion by \eqref{gap:threshold}.
\end{proof}

\subsubsection{The toric minimum for prescribed representing measures}

For any toric realization $v$ of $F_\mu$ with diagram $A$, \eqref{gap:poly} and $A_b\downarrow A$ give $e_n(A)=\widehat e_n(v)=L_n(\mu)$. Thus $k\leq n$ by Proposition~\ref{gap:rigid}. By the proof of that proposition each section is a translated simplex and each nonzero $\nu_j$ is carried by a single $a_i$. In this case $d_j\leq\beta_i$ and the inverse formula for $R_j$ gives
\[
 \ell_j(x)=d_j(1-x/a_i)_+\leq B_\mu(d+x).
\]
If $\nu_j=0$, then $\ell_j=0$.

Let $v\in\mathcal E_{\rm loc}$ be any toric germ with diagram $A$ and $e_1(v)>0$. As in the proof of Proposition~\ref{exm:toricfinite}, the germs $v,\varphi_A$ and $\max(v,\varphi_A)$ have the same diagram and residual mass. Thus $d_{\widehat M}(v,\varphi_A)\leq d_{\MAzero}(v,\varphi_A)=0$. By Corollary~\ref{metric:mixed-tests} and \eqref{p7:min-threshold-cont} with $q=1$, the mixed masses and weighted thresholds of $v$ and $\varphi_A$ coincide. By separation the vectors $\xi/h_A(\xi)$ with $\xi_i>0$ define $A$. We use \eqref{em:toric} with $\xi\in\Sigma_n$, as in \eqref{oc:support} below.

Now let $v$ be a toric realization of $F_\mu$. On the section of sum $d+x$, the minimum of $\langle\xi,\cdot\rangle$ is attained by adding $Y_A(x)$ to a coordinate of $(\ell_j(x))_j$ for which $\xi_j=h_\Delta(\xi)=\min_p\xi_p$. Thus, for $0\leq x\leq H$,
\[
 \begin{aligned}
 h_A(\xi)
 &\leq(d+x)h_\Delta(\xi)+\sum_j(\xi_j-h_\Delta(\xi))\ell_j(x)\\
 &\leq(d+x)h_\Delta(\xi)+(1-nh_\Delta(\xi))B_\mu(d+x).
 \end{aligned}
\]
Since $1+t h_\Delta(\xi)=\tau h_\Delta(\xi)+1-nh_\Delta(\xi)$, we get
\[
 \frac{h_A(\xi)}{1+t h_\Delta(\xi)}
 \leq\max\left\{\frac{d+x}{\tau},B_\mu(d+x)\right\}.
\]
Taking the supremum over $\Sigma_n$ and then the minimum over $0\leq x\leq H$ gives the upper bound in \eqref{eq:fixed-profile-toric-formula}, since $B_\mu(s)=0$ for $s\geq d+H$. For $k\leq n$ take distinct coordinate forms in \eqref{intro:pencil}. Their germ realizes $F_\mu$ by Section~\ref{sec:finite-model}. The lower bounds $d/\tau$ and \eqref{sharp:lower} for $\ell=1$ give the reverse inequality by the singleton case of the argument for \eqref{p7:min-exact-quotients}. This proves Theorem~\ref{thm:fixed-profile-extremal}.\hfill$\square$

\begin{corollary}\label{p7:min-toric-obstruction}
Let $\mu$ be as in Theorem~\ref{p7:min-exact-threshold}. The function $F_\mu$ admits a toric realization if and only if $\mu|_{(d,\infty)}$ is supported on at most $n$ points. In particular, if $\mu$ has unbounded support, there is no toric germ $u\in\mathcal E_{\rm loc}$ with $\sigma_1^u=\mu$ attaining the least residual mass.
\end{corollary}
\begin{proof}
For any toric realization, $e_n(A)=F_\mu(n-)=L_n(\mu)$. The kernel in \eqref{gap:pair-defect} is strictly positive for $0<h<r$ since $n\geq3$. Thus each nonzero $\nu_i$ is carried by one point. By \eqref{small:ray}, $\mu$ has at most $n$ support points in $(d,\infty)$. The converse follows from Theorem~\ref{thm:fixed-profile-extremal}, or from $d\cdot g$ if $\mu=d\delta_d$.
\end{proof}

\pagebreak
\subsubsection{Attainment of the toric minimum}

\begin{proposition}\label{oc:attained}
Let $F$ on $(0,n)$ admit a toric realization and satisfy $F(1)>0$. For each $t>-n$ there exists a toric indicator $v\in\mathcal F(\mathbb D^n)$ such that
\[
 e_s(v)=F(s)\quad(0<s<n),\qquad c_t(v)=c_{*,t}^{\rm tor}(F).
\]
\end{proposition}
\begin{proof}
Fix $t>-n$. Choose diagrams $A^{(j)}$ such that $\varphi_{A^{(j)}}$ realizes $F$ and $c_t(\varphi_{A^{(j)}})\to c_{*,t}^{\rm tor}(F)$. For any toric realization $u$ of $F$ with diagram $A$, we have
\begin{equation}\label{oc:support}
 n!\covol(A)=F(n-),\qquad
 \frac1{c_t(u)}=\sup_{\xi\in \Sigma_n}\frac{h_A(\xi)}{1+t\min_i \xi_i}.
\end{equation}
The first equality follows from \eqref{gap:poly} applied to $A_b$ as $b\to\infty$. The second follows by homogeneity from \eqref{em:toric} since $h_A=0$ on the relative boundary of $\Sigma_n$.

For $\xi\in \Sigma_n$ with positive coordinates, the simplex $\{x\in\orth:\langle x,\xi\rangle<h_{A^{(j)}}(\xi)\}$ lies in the complement of $A^{(j)}$. Hence
\[
 0\leq h_{A^{(j)}}(\xi)\leq\big(F(n-)\,\xi_1\cdots \xi_n\big)^{1/n}.
\]
By concavity the $h_{A^{(j)}}$ are equicontinuous on compact subsets of the relative interior of $\Sigma_n$. The bound above gives uniform convergence to zero at the boundary. Passing to a subsequence we have $h_{A^{(j)}}\to h$ uniformly on $\Sigma_n$. Put
\[
 A=\{x\in\orth:\langle x,\xi\rangle\geq h(\xi)\ \text{for all }\xi\in \Sigma_n\}.
\]
For $\xi\in\Sigma_n$ with $\xi_i>0$ choose $x_j\in A^{(j)}$ with $\langle x_j,\xi\rangle=h_{A^{(j)}}(\xi)$. The sequence is bounded since $\min_i\xi_i>0$. Any limit point belongs to $A$ and has scalar product $h(\xi)$ with $\xi$. Thus $h_A=h$ in the relative interior of $\Sigma_n$, hence also on the boundary by monotonicity of $h_A$ and continuity of $h$.

For fixed $b>0$ and $q\geq0$ the lower support functions of $A_b^{(j)}+q\Delta$ converge uniformly on $\Sigma_n$ to that of $A_b+q\Delta$. The characteristic functions of the complements therefore converge off the boundary of $A_b+q\Delta$, since an interior point satisfies the defining inequalities uniformly strictly. This boundary has measure zero and the complements lie in $[0,b+q]^n$. Thus the covolumes converge by dominated convergence.

For each $b>0$ the polynomials \eqref{gap:poly} for $A_b^{(j)}$ are independent of $j$ by Corollary~\ref{gap:rec}. Their common value is therefore $n!\covol(A_b+q\Delta)$. Taking $q=0$ and letting $b\to\infty$ gives $n!\covol(A)=F(n-)$. Hence $v=\varphi_A\in\mathcal F(\mathbb D^n)$ by Section~\ref{sec:facet-formula}. Comparing coefficients and applying Corollary~\ref{gap:rec} again shows that $v$ realizes $F$. Since $1+t\min_i \xi_i\geq\min(1,1+t/n)>0$ on $\Sigma_n$, uniform convergence in \eqref{oc:support} gives $c_t(v)=\lim_{j\to\infty}c_t(\varphi_{A^{(j)}})=c_{*,t}^{\rm tor}(F)$.
\end{proof}

\subsection{Explicit formulas and minimizing germs}\label{sec:extremal-explicit}
For $\mu$ as in Theorem~\ref{thm:fixed-profile-extremal} put
\[
 r=\max\left\{\frac d\tau,\max_i\frac{\beta_i(d+a_i)}{a_i+\tau\beta_i}\right\}.
\]
Then
\begin{equation}\label{intro:closed}
 \begin{aligned}
 \frac1{c_{*,t}(F_\mu)}
 &=\max\left\{r,\ \max_{1\leq j\leq k}
 \frac{\displaystyle\sum_{i=j}^k\beta_i(1+d/a_i)}
 {2+\displaystyle\tau\sum_{i=j}^k\beta_i/a_i}\right\},\\
 \frac1{c_{*,t}^{\rm tor}(F_\mu)}&=r\qquad(k\leq n).
 \end{aligned}
\end{equation}
The first formula follows from \eqref{p7:min-exact-quotients} with $\lambda=1$. For the second, since $B_\mu$ is nonincreasing, the minimum in \eqref{eq:fixed-profile-toric-formula} is the least $r\geq d/\tau$ such that $B_\mu(\tau r)\leq r$. This amounts to $\beta_i(d+a_i)\leq r(a_i+\tau\beta_i)$ for every $i$.

Since $\beta_i(1+d/a_i)\leq r(1+\tau\beta_i/a_i)$, every quotient in \eqref{intro:closed} with at most two summands is at most $r$. The two minima therefore agree for $k\leq2$. They may differ for $k=3$.
\begin{example}\label{ex:fixed-profile-toric-gap}
Take $n=3$, $d=18$, $a_i=i$ and $\beta_i=6$ for $1\leq i\leq3$. By \eqref{eq:fixed-profile-slope-rows},
\begin{equation}\label{gap:f}
 \begin{aligned}
 \eta_0^\mu&=\delta_{18},\qquad \eta_1^\mu=\mu=6(\delta_{19}+\delta_{20}+\delta_{21}),\\
 \eta_2^\mu&=72\delta_{19}+126\delta_{20}+162\delta_{21}.
 \end{aligned}
\end{equation}
For $t=0$ we have $r=6$. Only the quotient for $j=1$ can exceed $r$, and it equals
\[
 \frac{18+18(6+3+2)}{2+3(6+3+2)}=\frac{216}{35}>6 .
\]
Hence
\begin{equation}\label{intro:example}
 c_{*,0}(F_\mu)=\frac{35}{216}<\frac16=c_{*,0}^{\rm tor}(F_\mu).
\end{equation}
For a linear form $f$ put
\[
 I(f)=\big((z_1z_2f)^6\big)+z_2^3f^4\m^{12}+f^2\m^{18}+\m^{21}.
\]
The four terms correspond to $x=0,1,2,3$ in \eqref{intro:pencil}. Thus $I(z_1+z_2)$ and $I(z_3)$ attain the two minima in \eqref{intro:example}, respectively.
\end{example}

\begin{corollary}\label{cor:ratio-minimal}
Let $n\geq3$, $0\leq k\leq n$ and $t>-n$. If $\mu$ ranges over the measures of Theorem~\ref{p7:first-measure-realization} whose restriction to $(d,\infty)$ is supported on exactly $k$ points, then
\[
 \sup_\mu\frac{c_{*,t}^{\rm tor}(F_\mu)}{c_{*,t}(F_\mu)}
       =\max\left\{1,\frac{\min(k,\tau)}2\right\}.
\]
If the supremum is greater than one, it is not attained.
\end{corollary}
\begin{proof}
For $k=0$ both infima are $\tau/d$ by Theorem~\ref{p7:min-exact-threshold} and the radial realization $d\cdot g$. Let $k\geq1$. With $r$ as in \eqref{intro:closed} we have
\[
 D_\mu(\tau r)\leq\min\{kB_\mu(\tau r),d\}\leq r\min(k,\tau).
\]
Taking $s=\tau r$ in \eqref{eq:fixed-profile-threshold-formula} gives the upper bound. If $\min(k,\tau)>2$, it is strict unless $D_\mu(\tau r)=r\min(k,\tau)$. In this case $D_\mu$ is strictly decreasing near $\tau r$ on the right. Taking $s>\tau r$ sufficiently close to $\tau r$ gives the strict bound also in this case.

For sharpness take $d=k$, $\beta_i=1$ and let $a_1\to\infty$. Since $\sum_i1/a_i\leq k/a_1$, \eqref{intro:closed} gives
\[
 \frac1{c_{*,t}^{\rm tor}(F_\mu)}\longrightarrow\max(k/\tau,1),
 \qquad
 \frac1{c_{*,t}(F_\mu)}\longrightarrow\max\{k/\tau,1,k/2\}.
\]
The quotient has the asserted limit.
\end{proof}

\subsection{Comparison of general and toric thresholds}
\label{ratio:sec}

We prove Theorem~\ref{ratio:all}. Let $n\geq3$ and let $F$ on $(0,n)$ admit a toric realization, with $d=F(1)>0$. For its first representing measure $\mu=\sigma_1$, put
\[
 K(r)=\mu((r,\infty)),\qquad H(a)=\int_d^a\frac{dr}{K(r)}
                       \quad(a\geq d)
\]
with $H(d)=0$ and $1/0=+\infty$ as in Section~\ref{sec:reciprocal-moments}. We first show that
\begin{equation}\label{ratio:plane}
 \postdisplaypenalty=-300
 c_{*,0}(F)\geq \min_{a\geq d}\frac{2+H(a)}a
                            \geq \frac1d+\frac d{F(2)} .
\end{equation}
The minimum exists since $H$ is lower semicontinuous and $H(a)/a\to\infty$ as $a\to\infty$.

Let $u$ realize $F$ and $b>d$. By \eqref{eq:local-cap-measures}, the first representing measure of $\max(u,bg)$ agrees with $\mu$ below $b$, has mass $d$ and is supported on $[d,b]$. Its tail is $K(r)\mathbf1_{\{r<b\}}$ for $r\geq d$. For almost every plane of dimension two through zero the restriction has the same first representing measure, by \eqref{p1:linear} at a countable dense set of cutoff levels and \eqref{gap:rec1}. Thus by restriction \cite[Proposition~2.2]{DK01} and Corollary~\ref{p7:surface-threshold},
\[
 c_0(\max(u,bg))\geq\min_{d\leq a\leq b}\frac{2+H(a)}a\geq\min_{a\geq d}\frac{2+H(a)}a.
\]
Let $b\to\infty$ in \eqref{p7:cutoff-threshold-limit}. For the second inequality in \eqref{ratio:plane}, we have $1/K(r)\geq 1/d+(d-K(r))/F(2)$ since $K\leq d$ and $F(2)\geq d^2$. Integrating and using $\int_d^\infty K(r)\,dr=F(2)-d^2$ gives
\[
 2+H(a)\geq 2+\frac{a-d}d+\frac{d(a-d)-(F(2)-d^2)}{F(2)}
 =a\left(\frac1d+\frac d{F(2)}\right).
\]

For $0<\tau\leq1$, every realization satisfies $c_t(u)=\tau/d$ by \eqref{eq:initial-threshold-linear}. For $1<\tau\leq n$, concavity between $1-n$ and $0$ gives
\[
 c_{*,t}(F)\geq\frac1d+\frac{\tau-1}{n-1}\frac d{F(2)},
 \qquad
 \frac{c_{*,t}^{\rm tor}(F)}{c_{*,t}(F)}
 \leq\frac{\tau}{1+\dfrac{\tau-1}{n-1}\dfrac{d^2}{F(2)}}<\tau,
\]
since $c_t(u)\leq\tau/d$.

\subsubsection{Positive weights}

By Theorem~\ref{int:envelope}, $t\mapsto c_{*,t}(F)$ is concave and unbounded above, hence strictly increasing. Let $t>0$. Normalize $d=1$, put $c=1/c_{*,t}^{\rm tor}(F)$, $\lambda=\tau c-1\geq0$ and take $a$ attaining the minimum in \eqref{ratio:plane}. For any toric realization $v$ with diagram $A$, we have $K(1+s)=\sum_i K_i(s)\leq1$ for $s\geq0$ by \eqref{small:ray}. By \eqref{oc:support},
\[
 1+R_i(y)=h_A(\one+y\mathbf e_i)\leq(\tau+y)/c_t(v)\leq(\tau+y)c .
\]
Thus the formula for $J_\infty$ in the proof of Proposition~\ref{gap:rigid} gives
\begin{equation}\label{ratio:ray-bound}
 \int_0^\infty(1-c/K_i(s))_+\,ds
 =\sup_{y\geq0}\big(R_i(y)-cy\big)\leq \lambda ,
\end{equation}
where $(1-c/0)_+=0$.

Let $0<t\leq t_n$. Put $x=nc$ and $\alpha=1-1/n$. If $x\geq1$, then $c\,c_{*,t}(F)>1/n$ by \eqref{ratio:plane} and strict monotonicity. Otherwise $1/2<x<1$ since $\tau<2n$. For $s\geq0$ put
\[
 \chi_i(s)=(1-c/K_i(s))_+,\qquad \chi(s)=(1-x/K(1+s))_+ .
\]
These functions are nonincreasing and $0\leq\chi\leq1-x$. Since $(K(1+s)-x)_+\leq\sum_i(K_i(s)-c)_+$ and $y\mapsto y/(x+y)$ is increasing and subadditive on $[0,\infty)$,
\[
 \chi(s)\leq\sum_i\frac{(K_i(s)-c)_+}{x+(K_i(s)-c)_+}
 =\frac1n\sum_i\frac{\chi_i(s)}{1-\alpha\chi_i(s)} .
\]
Suppose $\lambda>0$. Since $\chi_i$ is nonincreasing and $\chi_i-\one_{[0,\lambda)}$ is nonpositive before $\lambda$ and nonnegative thereafter, \eqref{ratio:ray-bound} gives
\[
 \int_0^\infty\frac{\chi_i(s)-\one_{[0,\lambda)}(s)}{1-\alpha\chi_i(s)}\,ds
 \leq\frac{\int_0^\infty\chi_i(s)\,ds-\lambda}{1-\alpha\chi_i(\lambda)}\leq0 .
\]
Adding $\lambda$ to the first integral gives the integral of $(1-\alpha\one_{[0,\lambda)})\chi_i/(1-\alpha\chi_i)$. Averaging over $i$ and using the bound for $\chi$, we obtain
\[
 \int_0^\infty\chi(s)\,ds<\lambda+\alpha\int_0^\lambda\chi(s)\,ds
 \leq\lambda(1+\alpha(1-x)).
\]
Indeed, if \eqref{ratio:ray-bound} is strict for some $i$, the integral of $(\chi_i-\one_{[0,\lambda)})/(1-\alpha\chi_i)$ is negative. Otherwise all $\chi_i$ are positive on a common initial interval, where strict subadditivity gives $\chi<\frac1n\sum_i\chi_i/(1-\alpha\chi_i)$.

Since $\lambda=(1+t/n)x-1$ and $t\leq t_n$, the definition of $t_n$ gives
\[
 2x-1-\lambda(1+\alpha(1-x))
 \geq\frac{\alpha\big[1-(2+\sqrt{2+\alpha})(1-x)\big]^2}
          {(1+\sqrt{2+\alpha})^2}\geq0 ,
\]
with equality in the first inequality for $t=t_n$. Hence
\begin{equation}\label{ratio:plane-estimate}
 a-xH(a)\leq1+\int_0^\infty \chi(s)\,ds<2x .
\end{equation}
For $\lambda=0$ this follows from $\chi=0$ almost everywhere and $2x>1$. Hence $a<x(2+H(a))$ and \eqref{ratio:plane} gives $c\,c_{*,t}(F)>1/n$.

For any $t>0$ we have $(K_i(s)-c)_+\leq K_i(0)(1-c/K_i(s))_+$ for $s\geq0$. Summing and integrating over $[0,a-1]$, we obtain by \eqref{ratio:ray-bound} and $\sum_i K_i(0)\leq1$
\[
 \int_1^a K(r)\,dr\leq nc(a-1)+\lambda .
\]
By Cauchy--Schwarz,
\[
 (\sqrt2+a-1)^2\leq(2+H(a))\left(1+\int_1^a K(r)\,dr\right)
                    \leq(2+H(a)) c (na+t).
\]
Consequently
\begin{equation}\label{ratio:large-weight}
 \frac{c_{*,t}^{\rm tor}(F)}{c_{*,t}(F)}
       \leq\sup_{a\geq1}\frac{a(na+t)}{(a+\sqrt2-1)^2}.
\end{equation}
For $t\geq\sqrt2\,n$ the last function is nonincreasing on $[1,\infty)$.

\subsubsection{A finite holomorphic map}

For an integer $\ell\geq2$ put $\pi(z)=(z_1,z_2^\ell,\ldots,z_n^\ell)$, where $z=(z_1,z')$. Let $v$ be a positive rational multiple of the logarithm of an $\m$-primary ideal up to $O(1)$, and put $d=e_1(v)$. Choose the first coordinate axis so that the initial form of a generator of least order does not vanish at $(1,0,\ldots,0)$. This linear change of coordinates preserves the mixed masses. Put $u=v\circ\pi$. Then for $1\leq j\leq n$,
\begin{equation}\label{ratio:change}
 e_j(\max(u,sg))=
 \begin{cases}
   \min(d,s)s^{j-1},&0<s\leq \ell d,\\
   \ell^{j-1}e_j(\max(v,(s/\ell)g)),&s\geq \ell d .
 \end{cases}
\end{equation}

We may omit the bounded term in $v$ by comparison. Put $h=g\circ\pi=\max(\log|z_1|,\ell g)+O(1)$. For $C$ sufficiently large, the choice of the first axis gives
\[
 \begin{aligned}
 u&=d\log|z_1|+O(1)=d\cdot h+O(1) &&\text{on }\{|z_1|>C\|z'\|^\ell\},\\
 h&=\ell g+O(1) &&\text{on }\{|z_1|<2C\|z'\|^\ell\}.
 \end{aligned}
\]
Since $u\leq d\cdot h+O(1)$, for $s\leq\ell d$ we get $\max(u,sg)=\max(d\log|z_1|,sg)+O(1)$. The first formula follows from the mixed masses of diagonal germs.

Let $s\geq\ell d$. On the first set $\max(u,sg)=d\cdot h+O(1)$, and on the second $h=\ell g+O(1)$. Hence
\[
 \max(u,sg)=\max(v,(s/\ell)g)\circ\pi+O(1).
\]
Since $\pi$ has local degree $\ell^{n-1}$, \eqref{eq:finite-push} gives
\[
 \MAzero\big(\max(u,sg)^{[j]},h^{[n-j]}\big)=\ell^{n-1}e_j(\max(v,(s/\ell)g)).
\]
On the other hand, on a punctured neighborhood of zero we have
\[
 \min\{|\max(u,sg)-d\cdot h|,|h-\ell g|\}=O(1).
\]
All four germs are continuous outside zero and satisfy two-sided logarithmic bounds. In the difference below replace the last $n-j$ factors $h$ successively by $\ell g$. Each term of the resulting sum contains $dd^c(h-\ell g)$. By Lemma~\ref{p7:min-local-vanishing} we may therefore replace each of the first $j$ factors $\max(u,sg)$ by $d\cdot h$. Summing gives
\[
 \begin{aligned}
 &\MAzero\big(\max(u,sg)^{[j]},h^{[n-j]}\big)-\ell^{n-j}e_j(\max(u,sg))\\
 &\qquad=d^j\big(e_n(h)-\ell^{n-j}e_j(h)\big)=0 .
 \end{aligned}
\]
Indeed, Lemma~\ref{lem:dir-cut} applied to $\log|z_1|$ gives $e_j(h)=\ell^{j-1}$ for $1\leq j\leq n$. For $j=n$ the difference is already zero. Comparing the two expressions for the mixed mass proves \eqref{ratio:change}.

In particular, for $1\leq j<n$ we have
\begin{equation}\label{ratio:push}
 \sigma_j^u=\ell^{j-1}(r\mapsto \ell r)_*\sigma_j^v,\qquad
 c_t(u)\leq\frac{\ell+\tau-1}{\ell d}\quad(t>-n).
\end{equation}
Indeed, \eqref{gap:rec1} and \eqref{ratio:change} give $C_j^u(s)=\ell^j C_j^v(s/\ell)$ for $s>0$, both sides vanishing for $s\leq\ell d$. Taking two distributional derivatives gives the first equality, including any atom at $\ell d$. Since $u\leq d\cdot h+O(1)$ and $h=\max(\log|z_1|,\ell g)+O(1)$, we have
\[
 \nu_{z,(\ell,1,\ldots,1)}(u)\geq\ell d .
\]
The estimate in Section~\ref{sec:extremal-pencil} with these weights gives the second assertion.

\subsubsection{Toric diagrams with prescribed mass on each ray}

From now on let $d=n$. Fix $0<H_1<\cdots<H_n$ and let $M=(M_{ji})$ satisfy
\[
 M_{j1}>\cdots>M_{jn}>M_{j,n+1}=0,\qquad
 \sum_{j=1}^n M_{ji}=n+1-i\quad(1\leq i\leq n).
\]
For $R>n/H_1$ put $\varepsilon=1/R$, $H_0=n\varepsilon$, $s_{j0}=H_0$ and
\[
 T_{ji}=\sum_{p=1}^i\frac{H_p-H_{p-1}}{M_{jp}},\qquad
 s_{ji}=H_i-M_{j,i+1}T_{ji},\qquad
 q_j(s)=\max_i\frac{(H_i-s)_+}{T_{ji}} .
\]
Since $H_i-s_{j,i-1}=M_{ji}T_{ji}$, we have
\[
 s_{ji}-s_{j,i-1}=(M_{ji}-M_{j,i+1})T_{ji}>0.
\]
Consecutive affine functions agree at $s_{ji}$ and their slopes increase. Hence
\[
 q_j(s)=\frac{H_i-s}{T_{ji}},\qquad s_{j,i-1}\leq s\leq s_{ji}.
\]
In particular $q_j(H_0)=M_{j1}$ and $\sum_j q_j(H_0)=d$.

Let $A=A(M,R)$ be the complete diagram whose section of sum $Rs$, $s\geq H_0$, is
\begin{equation}\label{ratio:section}
 (q_1(s),\ldots,q_n(s))+\left(Rs-\sum_j q_j(s)\right)\Sigma_n .
\end{equation}
Indeed, the inequalities $\sum_i x_i\geq d$ and $x_j\geq q_j((\sum_i x_i)/R)$ in the orthant define a convex complete diagram whose lowest section is a point. For rational $M,H_1,\ldots,H_n,R$, the diagram is rational polyhedral and its indicator has analytic singularities.

For $0\leq k\leq n-2$ we have
\begin{align}
 \sigma_{k+1}^A&=R^k\sum_{i=1}^n
     Y_{i,k}(M,\varepsilon)\,\delta_{RH_i},\label{ratio:coeff}\\
 Y_{i,k}(M,\varepsilon)&=\sum_j\frac{k+1}{T_{ji}}
      \int_{s_{j,i-1}}^{s_{ji}}\left(s-\varepsilon\sum_p q_p(s)\right)^k\,ds .
                                                    \label{ratio:integral}
\end{align}
In particular $Y_{i,0}=\sum_j(M_{ji}-M_{j,i+1})=1$.

For $q\geq0$ the section of $A+q\Delta$ of sum $Rs+q$ is the sum of \eqref{ratio:section} and $q\Sigma_n$ since the $q_j$ are nonincreasing. The side facets have inward normals $\xi=\one+RT_{ji}\mathbf e_j$ with $h_A(\xi)=RH_i$. Omitting any coordinate other than $j$ gives a projection of volume
\[
 \frac1{T_{ji}(n-2)!}
 \int_{s_{j,i-1}}^{s_{ji}}\left(Rs-\sum_p q_p(s)+q\right)^{n-2}\,ds
\]
since $|dx_j|=ds/T_{ji}$. By the mixed facet formula in Section~\ref{sec:facet-formula}, the contribution of this facet to $\sigma_{k+1}^A$ at $RH_i$ is $(n-1)!$ times the coefficient of $q^{n-2-k}$ in the projected volume divided by $\binom{n-1}{k+1}$. Indeed the projection factor is $h_\Delta(\xi/\|\xi\|)=1/\|\xi\|$. The lowest facet contributes only to $\sigma_0^A$. Since $(n-1)\binom{n-2}{k}/\binom{n-1}{k+1}=k+1$, factoring out $R^k$ and summing over $j$ gives \eqref{ratio:coeff} and \eqref{ratio:integral}.

\subsubsection{An open set of coefficient vectors}

Put $Y=(Y_{i,k})_{1\leq i<n,\ 1\leq k\leq n-2}$. Since the mass of $\sigma_{k+1}^A$ is the first moment of $\sigma_k^A$, \eqref{ratio:coeff} gives
\[
 \sum_{i=1}^n Y_{i,k}=\sum_{i=1}^n H_iY_{i,k-1},\qquad 1\leq k\leq n-2 .
\]
Starting with $Y_{i,0}=1$, these identities determine the remaining coefficients $Y_{n,k}$ successively.

We now impose $M_{j1}=1$ for all $j$ and vary the columns $M_{*,2},\ldots,M_{*,n}$ with their sums fixed. At $\varepsilon=0$, \eqref{ratio:integral} gives
\[
 Y_{i,k}(M,0)=\sum_{j=1}^n\frac{s_{ji}^{k+1}-s_{j,i-1}^{k+1}}{T_{ji}} .
\]
Since $H_p-s_{j,p-1}=M_{jp}T_{jp}$ and $H_p-s_{jp}=M_{j,p+1}T_{jp}$, summation gives, for $1\leq k\leq n-2$,
\begin{equation}\label{ratio:triangular}
 \sum_{p=1}^i(H_pY_{p,k-1}-Y_{p,k})=\sum_j M_{j,i+1}s_{ji}^{\,k}.
\end{equation}
For $i=n$, \eqref{ratio:triangular} gives the moment identities at $\varepsilon=0$ since $M_{j,n+1}=0$.

\pagebreak
To compute the differential we use \eqref{ratio:integral} directly. The differential is block lower triangular since $Y_{i,k}(M,0)$ depends only on the first $i+1$ columns for $i<n$. Varying the column $M_{*,i+1}$ in a direction $\xi$ with $\sum_j\xi_j=0$ leaves $T_{ji}$ and $s_{j,i-1}$ fixed and gives $ds_{ji}=-T_{ji}\xi_j$. Thus
\[
 D_{M_{*,i+1}}Y_{i,k}(M,0)[\xi]=-(k+1)\sum_j s_{ji}^k\xi_j .
\]
If $s_{1i},\ldots,s_{ni}$ are distinct, the rows $(s_{ji}^k)_{j=1}^n$, $0\leq k\leq n-2$, are linearly independent by the Vandermonde determinant. The row for $k=0$ gives the constraint $\sum_j\xi_j=0$. Thus each diagonal block has rank $n-2$ and the differential of $M\mapsto Y(M,0)$ is surjective whenever this condition holds for all $i<n$.

We may choose $M$ rational and arbitrarily close to $(\mathbf1_{\{j\geq i\}})_{j,i}$ so that all the interior breakpoints $s_{ji}$, $i<n$, are distinct at $\varepsilon=0$. Indeed, first take a rational convex combination of this limit and the matrix with entries $(n+1-i)/n$, giving the latter a small positive weight. Perturb the columns successively, starting with the second. With the first $i$ columns fixed, each coincidence of a new breakpoint with an earlier one or with another new one defines a proper hyperplane in the space of columns of the prescribed sum. In fact, opposite increments in rows $j,p$ change $s_{ji}$ and $s_{pi}$ in opposite directions and leave all earlier breakpoints fixed. The row inequalities are strict, so the perturbations may be taken rational.

Near $(M,0)$ the order of the breakpoints is unchanged. Split each integral in \eqref{ratio:integral} at all the breakpoints it contains. On each interval the integrand is a polynomial in $s$ whose coefficients, like the endpoints, depend smoothly on $(M,\varepsilon)$. These formulas define $Y$ also for small negative $\varepsilon$.

\subsubsection{Two germs with the same mixed masses}

Take the $H_i$ rational and fix a rational matrix $M$ as above. For a sufficiently large integer $\ell$ let $v$ be the indicator of $A(M,\ell)$ after the linear change of coordinates used in \eqref{ratio:change}, and put $u=v\circ\pi$. By rationality of the diagram a positive integer multiple of $v$ is the logarithm of an $\m$-primary ideal up to $O(1)$. The same holds for $u$ since $\pi^{-1}(0)=\{0\}$.

By \eqref{ratio:push} and \eqref{ratio:coeff},
\[
 \sigma_{k+1}^u=\ell^{2k}\sum_{i=1}^n
       Y_{i,k}(M,1/\ell)\,\delta_{\ell^2 H_i},
 \qquad 0\leq k\leq n-2.
\]
For all sufficiently large $\ell$ there is a matrix $M_\ell$ satisfying the same row inequalities and column sums, with first column $\one$, such that
\[
 Y(M_\ell,1/\ell^2)=Y(M,1/\ell),\qquad M_\ell\longrightarrow M .
\]
Indeed, in local coordinates on the columns of fixed sums, fix the variables outside a nonsingular minor of maximal order of the differential of $M\mapsto Y(M,0)$. Apply the implicit function theorem to $Y(\cdot,\varepsilon^2)-Y(M,\varepsilon)$ at $(M,0)$ and take $\varepsilon=1/\ell$. The first moment identities give equality also for $Y_{n,k}$. Thus $A(M_\ell,\ell^2)$ and $u$ have the same representing measures, including $\sigma_0=\delta_n$. By Corollary~\ref{gap:rec}, this diagram realizes $F_u(s)=e_s(u)$ for $0<s<n$. The entries of $M_\ell$ need not be rational.

\subsubsection{The thresholds of all toric realizations}

Let $M\to(\mathbf1_{\{j\geq i\}})_{j,i}$ through the rational matrices chosen above. For each $M$ choose $\ell$ so large that along this sequence $\ell\to\infty$ and $M_\ell-M\to0$. We shall prove that
\[
 c_{*,0}^{\rm tor}(F_u)\longrightarrow1.
\]

\pagebreak
Put $R=\ell^2$. By Corollary~\ref{gap:rec} and \eqref{oc:support}, every toric diagram $A$ realizing $F_u$ has $\mu=\sigma_1^A=\sum_i\delta_{RH_i}$ and $e_n(A)=F_u(n-)$. We may therefore compute $e_n(A)$ using $A(M_\ell,R)$. Its sections \eqref{ratio:section} are translated simplices, so equality holds in the volume estimate in \eqref{small:areas}. By \eqref{p7:min-masses},
\[
 e_n(A)-L_n(\mu)=nR\int_{n/R}^{H_n}
 \left[\big(Rs-D_\mu(Rs)\big)^{n-1}
       -\Big(Rs-\sum_jq_j(s)\Big)^{n-1}\right]ds .
\]
Here $T_{ji}\to H_i$ for $i\leq j$ and $T_{ji}\to\infty$ for $i>j$. Hence, uniformly for $n/R\leq s\leq H_n$,
\[
 q_j(s)\longrightarrow(1-s/H_j)_+,\qquad
 D_\mu(Rs)=\sum_i\frac{(H_i-s)_+}{H_i-n/R}
      \longrightarrow\sum_i(1-s/H_i)_+ .
\]
The two bases in the integrand belong to $[0,RH_n]$ and differ by $o(1)$ uniformly in $s$. By the mean value theorem and Theorem~\ref{p7:first-measure-realization}, uniformly in $A$,
\begin{equation}\label{ratio:small}
 0\leq e_n(A)-L_n(\mu)=o(R^{n-1}).
\end{equation}

Take $I_i=\{RH_i-n\}$ and $\delta=R\min_{1\leq i\leq n}(H_i-H_{i-1})$ with $H_0=n/R$. Since $\liminf\delta/R>0$ and $\sum_j\nu_j(I_i)=1$, \eqref{gap:ray-defect} and \eqref{ratio:small} give, uniformly in $A$,
\[
 \ell_j(0)=d_j\leq\max_i\nu_j(I_i)+o(1)\leq1+o(1).
\]
Since $\sum_j d_j=d=n$, the lowest section consists of the single point $(d_1,\ldots,d_n)$. By completeness and \eqref{gap:threshold}, $1/\max_j d_j\leq c_0(A)\leq1$. Hence $c_{*,0}^{\rm tor}(F_u)\to1$.

Let $\tau>1$. By \eqref{eq:initial-threshold-linear}, monotonicity and \eqref{ratio:push},
\[
 \frac1n\leq c_{*,t}(F_u)\leq c_t(u)\leq\frac{\ell+\tau-1}{\ell n}.
\]
By concavity for $t\leq0$ and monotonicity for $t>0$,
\[
 \min(1,\tau/n)c_{*,0}^{\rm tor}(F_u)
 \leq c_{*,t}^{\rm tor}(F_u)\leq\tau/n .
\]
It follows that
\[
 \liminf\frac{c_{*,t}^{\rm tor}(F_u)}{c_{*,t}(F_u)}\geq\min(n,\tau).
\]
Choose an integer $j>0$ such that $ju$ is the logarithm of an $\m$-primary ideal up to $O(1)$. Since $e_s(jw)=j^s e_s(w)$ and $c_t(jw)=c_t(w)/j$, scaling by $j$ gives a bijection between the realizations of $F_u$ and $F_{ju}$ and preserves toricity. Both infima are divided by $j$. Thus the same supremum is obtained for functions realized by logarithms of ideals of finite colength.

For $t>t_n$, by the same examples and the monotonicity of $c_t(v)/\tau$ we have
\[
 n\leq\sup_F\frac{c_{*,t}^{\rm tor}(F)}{c_{*,t}(F)}
        \leq\frac{n\tau}{n+t_n}.
\]
Indeed $c_{*,t}(F)\geq c_{*,t_n}(F)$ and $c_{*,t}^{\rm tor}(F)/\tau\leq c_{*,t_n}^{\rm tor}(F)/(n+t_n)$. For $t\geq\sqrt2\,n$ the upper bound improves to $\tau/2$ by \eqref{ratio:large-weight}. The exact supremum for $t>t_n$ remains to be determined.

\begin{remark}\label{rem:ray-limit}
For $t>t_n$, the integral bounds on $K_i$ in \eqref{ratio:ray-bound} and $K\leq1$ alone do not imply \eqref{ratio:plane-estimate}. Indeed, let $\alpha=1-1/n$, $x=1-(2+\sqrt{2+\alpha})^{-1}$, $c=x/n$ and $\lambda=\tau c-1>0$. For $c<b<1-(n-1)c$ put
\[
 h=\frac{\lambda b}{b-c},\qquad
 a=1+\frac{\lambda(1-b)}{1-b-(n-1)c}.
\]
As $b\uparrow1-(n-1)c$, we have $a\to\infty$ while $h$ remains bounded. We may thus assume $a>1+h$.

\pagebreak
\noindent For $s\geq0$ consider the nonincreasing functions
\begin{align*}
 K_1(s)&=c\one_{[0,a-1)}(s)+(b-c)\one_{[0,h)}(s),\\
 K_i(s)&=(1-b)\one_{[0,a-1)}(s)/(n-1)\qquad(2\leq i\leq n).
\end{align*}
Then $K(1+s)=\sum_i K_i(s)\leq1$ and each integral in \eqref{ratio:ray-bound} equals $\lambda$. Since $K(1+s)$ equals $1$ on $[0,h)$ and $1-b+c$ on $[h,a-1)$, we get from $H(a)=\int_1^a dr/K(r)$
\[
 a-xH(a)=1+\lambda\frac{1-b(1-x)}{1-b+c\vphantom{(}}
 \longrightarrow 1+\lambda(1+\alpha(1-x))>2x
\]
as $b\uparrow1-(n-1)c$. The limit equals $2x$ at $t=t_n$. Thus $(2+H(a))/a<1/x$ for $b$ close enough to the limit, and the same holds at a minimum point of $r\mapsto(2+H(r))/r$ on $[1,a]$.
\end{remark}

\section{Reciprocal moments and weighted thresholds}\label{sec:recip-proof}

We prove Theorem~\ref{th:reciprocal} by comparing sublevel volumes and dimensions of spaces of Taylor polynomials with the representing measures.

We denote by $Q_t(u)$, $\mathcal R_u(x)$ and $\kappa_j(u)$ the quantities defined in Sections~\ref{sec:recip-intro} and~\ref{sec:reciprocal-moments} for the function $s\mapsto e_s(u)$ on $(0,n)$. For a germ of positive Lelong number and finite regularized residual mass, we use the function $s\mapsto\widehat e_s(u)$ on $(0,n)$, which is realizable by Theorem~\ref{thm:regularized-realization}.

First suppose that $a_\infty g-O(1)\leq u\leq d\,g+O(1)$ with $d=e_1(u)>0$ and $a_\infty\geq d$. Put $e_h=e_h(u)$, $\sigma_h=\sigma_h^u$ and $\kappa_h=\kappa_h(u)$. We work with negative representatives on a neighborhood of the closure of a small ball $U$ centered at $0$.

\subsection{Two families of boundary measures}

Write $v[R]=\max(v,-R)$. For $\varphi\in\{u,g\}$ and $0\leq j<n$, put
\[
 \mu_{\varphi,j,R}=\mathbf1_{\{\varphi=-R\}}\,dd^c(\varphi[R])\wedge(dd^cu)^j\wedge(dd^cg)^{n-j-1}.
\]

Let $\psi<0$ be psh near $\overline U$ with two-sided logarithmic bounds. We have
\begin{equation}\label{br:jensen}
\lim_{R\to+\infty}\int_U\frac{-\psi}{R}\,d\mu_{\varphi,j,R}
=\MAzero\bigl(\psi,u^{[j]},g^{[n-j-1]}\bigr)\vphantom{\int_{\{0\}}}.
\end{equation}
Fix $R_0$ sufficiently large. For $R>R_0$ the difference $\varphi[R]-\varphi[R_0]$ has compact support in $U$ and is constant near $0$. Applying Stokes' formula to this difference and $\psi[L]$ and letting $L\to\infty$, we obtain
\[
 \int_U\psi\,dd^c(\varphi[R])\wedge(dd^cu)^j\wedge(dd^cg)^{n-j-1}
 =\int_U\varphi[R]\,dd^c\psi\wedge(dd^cu)^j\wedge(dd^cg)^{n-j-1}+O(1),
\]
where the terms with $R_0$ are finite and independent of $R$. By locality, on $\{\varphi>-R\}$ we may replace $dd^c(\varphi[R])$ by $dd^c\varphi$ in the first integral, while on $\{\varphi<-R\}$ it vanishes.
The logarithmic bounds imply that $-\varphi[R]/R$ and $-\mathbf1_{\{\varphi>-R\}}\psi/R$ are uniformly bounded and converge pointwise to $\mathbf1_{\{0\}}$ and $0$, respectively. Dividing by $-R$ and applying bounded convergence gives \eqref{br:jensen}.

For $1\leq h\leq n$, let $d\zeta_h(r)=r\,d\sigma_{h-1}(r)$. We shall prove that
\begin{equation}\label{br:laws}
\begin{aligned}
 (u/g)_*\mu_{g,h,R}&\longrightarrow\sigma_h &&(0\leq h<n),\\
 (u/g)_*\mu_{u,h-1,R}&\longrightarrow\zeta_h &&(1\leq h\leq n).
\end{aligned}
\end{equation}
By \eqref{br:jensen} with $\psi=g$, the measures $(-g/R)\mu_{\varphi,j,R}$ have bounded mass. Since $g$ tends uniformly to $-\infty$ on both level sets and
\[
 d-O(1/|g|)\leq\frac ug\leq a_\infty+O(1/|g|),
\]
the images of these measures under $u/g$ are supported in a fixed compact subset of $(0,\infty)$ for $R$ large. For $\varphi\in\{u,g\}$ and $0\leq j<n$ we have
\[
 \left(\frac ug\right)_*\left(\frac{-g}{R}\,\mu_{\varphi,j,R}\right)
 \longrightarrow\sigma_j .
\]
Indeed, by \eqref{br:jensen} with $\psi=\max(u,ag)$, the integrals of $\min(r,a)$ against the measures on the left tend to $T_j^u(a)$ for every $a>0$. These integrals determine the limit since their right derivatives give the masses of $(a,\infty)$. On $g=-R$ we have $-g/R=1$ and on $u=-R$ we have $(-g/R)(u/g)=1$. This proves \eqref{br:laws}. In particular, $\zeta_h$ has mass $e_h$.

\subsection{Sublevel sets and one-dimensional slices}

\subsubsection{Volumes of fibers}\label{sec:fiber-volumes}

Let $R$ tend to $+\infty$ along a sequence and let $K_R\subset\mathbb C^N$ be Borel sets such that
\[
 |K_R|=\exp(-2DR+o(R)),\qquad
 \sup_{z\in K_R}\|z\|\leq\exp(-\alpha R+o(R)),
 \qquad D<+\infty,\quad\alpha>0.
\]
Here and below $|\cdot|$ denotes Lebesgue measure in the space under consideration. We fix a system of unitary coordinates. After passing to a subsequence, we construct Borel sets $F_R^{(\ell)}\subset\mathbb C^\ell$, $0\leq \ell\leq N$, and numbers $\Delta_\ell\geq\alpha$, $1\leq \ell\leq N$, such that
\[
 F_R^{(N)}\subset K_R,\qquad \sum_{\ell=1}^N\Delta_\ell=D.
\]
For $1\leq \ell\leq N$, the projection of $F_R^{(\ell)}$ onto the first $\ell-1$ coordinates is $F_R^{(\ell-1)}$ and
\[
 \big|\{\zeta\in\mathbb C:(z',\zeta)\in F_R^{(\ell)}\}\big|
 =\exp(-2\Delta_\ell R+o(R))
 \quad(z'\in F_R^{(\ell-1)})
\]
uniformly in $z'$. We take $F_R^{(0)}=\mathbb C^0$, a point of mass one.

We argue by induction on $N$. For $N=1$ take $F_R^{(1)}=K_R$ and $\Delta_1=D$. Suppose $N>1$. Let $A_R(z')$ be the area of the last fiber of $K_R$ over $z'\in\C^{N-1}$. This is a Borel function by Fubini's theorem. The fibers of area less than $e^{-2(D+1)R}$ contribute $o(|K_R|)$ since the base is bounded. The remaining areas lie in $O(\sqrt R)$ intervals
\[
 \big(e^{-(j+1)\sqrt R},e^{-j\sqrt R}\big],\qquad j=0,1,\ldots .
\]
For one of these intervals its inverse image $E_R$ under $A_R$ satisfies
\[
 \int_{E_R} A_R(z')\,dV_{2N-2}(z')\geq cR^{-1/2}|K_R|
\]
with $c>0$ independent of $R$. Passing to a subsequence, let $j/(2\sqrt R)\to\Delta_N$. Then $A_R=e^{-2\Delta_N R+o(R)}$ uniformly on $E_R$ and $\Delta_N\geq\alpha$ by the radius bound. Thus $|E_R|=e^{-2(D-\Delta_N)R+o(R)}$. Apply the induction hypothesis to $E_R$ and put
\[
 F_R^{(N)}=\{(z',\zeta)\in K_R:z'\in F_R^{(N-1)}\}.
\]
By Fubini's theorem, for $1\leq j\leq N$ we have
\[
 \big|\{y\in\mathbb C^j:(x,y)\in F_R^{(N)}\}\big|
 =\exp\left(-2R\sum_{\ell=N-j+1}^N\Delta_\ell+o(R)\right)
 \quad(x\in F_R^{(N-j)})
\]
uniformly in $x$.

Let $P$ be a polynomial in one variable of degree $j\geq1$ with leading coefficient $c$. For every measurable set $F\subset\mathbb C$ of positive finite area we have
\[
 |c|\leq\left(\frac{\pi j}{|F|}\right)^{j/2}\sup_F|P|.
\]
Indeed, $F$ is contained in the union of the $j$ discs centered at the roots of $P$ of radius $(\sup_F|P|/|c|)^{1/j}$.

\begin{lemma}\label{lem:fiber-threshold-product}
Let $I$ be an $\m$-primary ideal in dimension $N$, $v=u_I$, and let $K_R\subset\{v<-R\}$ have volume $\exp(-2c_0(v)R+o(R))$. In unitary coordinates satisfying the sectional threshold identities below, the numbers $\Delta_\ell$ obtained by the fiber construction satisfy
\[
 \prod_{j=1}^N\big(c_{j-N}(v)-c_{j-1-N}(v)\big)\geq\prod_{\ell=1}^N\Delta_\ell.
\]
\end{lemma}
\begin{proof}
By \eqref{eq:sectional-threshold} and Fubini's theorem the chosen coordinates may be taken to satisfy
\[
 c_0(v|_{\{0\}\times\mathbb C^j})=c_{j-N}(v),\qquad 1\leq j<N.
\]
We use the sets obtained by the fiber construction in these coordinates. Write $z=(x,y)$, $y\in\mathbb C^j$. Let $0<c<c_{j-N}(v)$. Since $I$ is $\m$-primary, $v(x,y)$ tends to $v(0,y)$ locally uniformly for $y\ne0$ as $x\to0$. Moreover, $v(x,y)\geq a\log\|y\|-O(1)$. Thus $v(x,\cdot)$ tends to $v(0,\cdot)$ in $L^1_{\rm loc}$. By the semicontinuity theorem of Demailly and Koll\'ar \cite[Main Theorem~0.2(2)]{DK01} (see also \cite{Ph14}), there exist $r>0$ and $C>0$ such that
\[
 e^{2cR}\big|\{y:(x,y)\in F_R^{(N)}\}\big|\leq\int_{\|y\|<r}e^{-2cv(x,y)}\,dV(y)\leq C
\]
for $x\in F_R^{(N-j)}$ and all large $R$, since each fiber then lies in $\{\|y\|<r\}$ and $v<-R$ on $F_R^{(N)}$. Letting $R\to+\infty$ and then $c\uparrow c_{j-N}(v)$, we get
\[
 c_{j-N}(v)\leq\sum_{\ell=N-j+1}^N\Delta_\ell,\qquad 1\leq j\leq N,
\]
with equality for $j=N$.

We set $b_j=c_{j-N}(v)-c_{j-1-N}(v)$. Since $t\mapsto c_t(v)$ is concave and unbounded, $b_1\geq\cdots\geq b_N>0$. By summation by parts,
\[
 \sum_{\ell=1}^N\log\frac{\Delta_{N-\ell+1}}{b_\ell}
 \leq\sum_{\ell=1}^N\frac{\Delta_{N-\ell+1}-b_\ell}{b_\ell}
 =\sum_{j=1}^{N-1}\left(\frac1{b_j}-\frac1{b_{j+1}}\right)
                 \sum_{\ell=1}^j(\Delta_{N-\ell+1}-b_\ell)\leq0.
\]
\end{proof}

\subsubsection{Stable restrictions and polynomial spaces}

Let $R\to\infty$ along a sequence, and let $K_R$ be Borel sets of positive Lebesgue measure in a fixed ball in $\C^n$ such that
\begin{equation}\label{sl:size}
 |K_R|=\exp(-2DR+o(R)),\qquad
 \log\|z\|=-\alpha R+o(R)\quad(z\in K_R)
\end{equation}
uniformly, where $0<\alpha<\infty$ and $D<\infty$. For a holomorphic germ $q$ put
\[
 \lambda_K(q)=\liminf_{R\to\infty}-R^{-1}\log\sup_{K_R}|q|,
 \qquad \lambda_K(0)=+\infty .
\]
For $\alpha=1$ and $q\not\equiv0$, we have $\lambda_K(q)=\rho_K(\log|q|)$ in the notation of Section~\ref{sec:dg-flag}.
A restriction consists of passing to a subsequence and taking Borel subsets $K'_R\subset K_R$ with $\log(|K_R|/|K'_R|)=o(R)$. We call the sequence stable if $\lambda_{K'}(q)=\lambda_K(q)$ for every such restriction and every fixed germ $q$.

\begin{lemma}\label{sl:stable}
Every sequence satisfying \eqref{sl:size} has a stable restriction.
\end{lemma}
\begin{proof}
Enumerate the positive rational numbers $a$. At each step choose a restriction maximizing the dimension of
\[
 \{q\in\C[z_1,\ldots,z_n]:\deg q<a/\alpha,\ \lambda_K(q)\geq a\},
\]
where $K$ denotes the restricted sequence. For each $a$ this space is finite dimensional and increases under restriction. Hence it remains unchanged once the maximum is attained. Restrictions are transitive by additivity of the logarithms of the volume ratios.

At step $j$ choose a set from the $j$th sequence with $R_j>\max(j,R_{j-1})$, starting with $R_0=0$, such that the logarithm of the ratio of the original volume to the selected volume is less than $R_j/j$. Up to finitely many terms, the diagonal sequence and all its restrictions are restrictions of each fixed intermediate sequence. Thus all the selected spaces are preserved. By \eqref{sl:size} the Taylor remainder of order at least $\lceil a/\alpha\rceil$ has rate at least $a$. Hence a germ has rate at least $a$ if and only if its Taylor polynomial of degree $<a/\alpha$ belongs to the indicated space. The rational levels determine the rate.
\end{proof}

Fix a stable sequence and put $\lambda=\lambda_K$.

We have $\lambda(q+h)\geq\min(\lambda(q),\lambda(h))$ and $\lambda(qh)\geq\lambda(q)+\lambda(h)$. If the latter inequality were strict, we could choose $a>\lambda(q)$ and $b>\lambda(h)$ with $a+b<\lambda(qh)$. For all large $R$ the sets $\{|q|\leq e^{-aR}\}$ and $\{|h|\leq e^{-bR}\}$ would cover $K_R$. Along a subsequence one of them would cover at least half the volume of $K_R$, contrary to stability. Thus $\lambda(qh)=\lambda(q)+\lambda(h)$.

The rate of every nonzero polynomial is finite. Indeed, for a polynomial $q$ of degree $j>0$ take a coordinate in which the coefficient of the $j$th power is a nonzero constant. The disc estimate of Section~\ref{sec:fiber-volumes} bounds the volume of $\{|q|\leq e^{-aR}\}$ in a fixed ball by $Ce^{-2aR/j}$, and we use \eqref{sl:size} with $a>jD$.

For $\ell$ independent linear coordinates $x_1,\ldots,x_\ell$ put
\[
 H_\ell(a)=\dim_{\C}\frac{\C[x_1,\ldots,x_\ell]}
 {\{q\in\C[x_1,\ldots,x_\ell]:\lambda(q)\geq a\}}.
\] Put $H_\ell(a)=0$ for $a\leq0$ and $H_0(a)=1$ for $a>0$. By \eqref{sl:size} terms of degree $\geq a/\alpha$ have rate at least $a$. Choose one unitary system of coordinates so that every subset of $\ell$ coordinates gives the same, maximal, rank, simultaneously for all $\ell$ and $a$. Both $g$ and $dV$ are invariant under this change of coordinates. Indeed, for a fixed Taylor degree there are only finitely many different subspaces in the decreasing family of spaces of rate at least $a$. For each such space the rank condition is the nonvanishing of a minor outside a proper exceptional set. The minors are polynomials in the entries of the coordinate change. A nonzero holomorphic polynomial cannot vanish identically on the unitary group, a maximal totally real submanifold. The exceptional sets are therefore null for Haar measure, and there are only countably many conditions. In particular $H_1(a)=\lceil a/\alpha\rceil$ for $a>0$, since some linear coordinate has rate $\alpha$ and the rate of its $j$-th power is $j\alpha$.

\begin{lemma}\label{sl:slice}
There are numbers $\Delta_\ell\geq\alpha$, $1\leq \ell\leq n$, with $\sum_\ell\Delta_\ell=D$, such that for every $a>0$
\begin{equation}\label{sl:rank}
 \sum_{j\geq0}H_{\ell-1}(a-j\Delta_\ell)\leq H_\ell(a)
 \leq\sum_{j\geq0}H_{\ell-1}(a-j\alpha).
\end{equation}
\end{lemma}
\begin{proof}
Apply the fiber construction of Section~\ref{sec:fiber-volumes} in the chosen coordinates. Since $|F_R^{(n)}|=\exp(-2DR+o(R))$, the sets $F_R^{(n)}$ form a restriction of $K_R$. We first prove that
\begin{equation}\label{sl:derivative}
 \lambda\!\left(\frac{\partial P}{\partial x_\ell}\right)\geq\lambda(P)-\Delta_\ell
            \qquad(P\in\C[x_1,\ldots,x_\ell]).
\end{equation}
For $P\ne0$ and $\varepsilon>0$ retain the Borel subset of $F_R^{(n)}$ on which
\[
 \left|\frac{\partial P}{\partial x_\ell}\right|\leq(\deg P)e^{(\Delta_\ell+\varepsilon)R}|P|.
\]
On each fiber of $F_R^{(\ell)}$ over $F_R^{(\ell-1)}$ where $P$ is not identically zero, logarithmic differentiation puts the discarded set in at most $\deg P$ discs of radius $e^{-(\Delta_\ell+\varepsilon)R}$. On the other fibers no points are discarded. Since the fiber areas are uniformly $e^{-2\Delta_\ell R+o(R)}$, lifting through the remaining fibers gives a relative volume at most $Ce^{-2\varepsilon R+o(R)}$ for the discarded set in $F_R^{(n)}$. We thus obtain a restriction of $K_R$. Stability and $\varepsilon\downarrow0$ give \eqref{sl:derivative}.

If $P=\sum_{k=0}^j f_k(x_1,\ldots,x_{\ell-1})x_\ell^k$ and $\lambda(P)\geq a$, applying \eqref{sl:derivative} $j$ times gives
\[
 f_j=\frac{1}{j!}\frac{\partial^jP}{\partial x_\ell^j},\qquad
 \lambda(f_j)\geq a-j\Delta_\ell.
\]
For each $j$ choose representatives of a basis modulo the polynomials of rate at least $a-j\Delta_\ell$ in the first $\ell-1$ variables. Multiplication by $x_\ell^j$ gives independent classes at level $a$, since a relation would contradict the estimate for its highest coefficient. This proves the first inequality in \eqref{sl:rank}. For the second, reduce each coefficient modulo the polynomials of rate at least $a-j\alpha$ and use $|x_\ell|\leq e^{-\alpha R+o(R)}$.
\end{proof}

\subsection{An estimate for Taylor polynomials using the \texorpdfstring{$\bar\partial$}{d-bar} equation}

\begin{lemma}\label{sl:peak}
Let $\ell\geq1$ and let $\varphi$ be psh near $0$ in $\C^\ell$, smooth off $0$, with two-sided logarithmic bounds. For positive integers $m$ let $J_m=\mathcal J(m\varphi)_0$ and write $\operatorname{codim}J_m= \dim_\C(\mathcal O_{\C^\ell,0}/J_m)$. Then
\begin{equation}\label{sl:codim}
 \limsup_{m\to\infty}\frac{\ell!}{m^\ell}\operatorname{codim}J_m\leq e_\ell(\varphi).
\end{equation}
\end{lemma}
\begin{proof}
Choose an integer $k_0$ so large that $\varphi\geq(k_0-1)\log\|z\|-O(1)$. Extend $\varphi$ to $\C^\ell$ by a smooth regularized maximum on an annulus with $k_0\log\|z\|-C$, choosing $C$ so that this function strictly dominates at the outer boundary and then taking the inner boundary sufficiently small. The extension equals $\varphi$ near $0$, is smooth elsewhere and has total mass $k_0^\ell$ by Stokes' formula applied first to bounded truncations.

Let $\mathcal H_m$ be the space of entire functions square integrable for $e^{-2m\varphi}dV$. By orthogonality on spheres, integrability at infinity requires $2k-2mk_0+2\ell<0$ for each nonzero homogeneous term of degree $k$. Thus $\mathcal H_m$ consists of the polynomials of degree $<mk_0-\ell$ belonging to $J_m$. Every Taylor remainder of order at least $mk_0-\ell$ belongs to $J_m$ since $mk_0-\ell-m(k_0-1)=m-\ell>-\ell$. For $mk_0>\ell$ the map from all polynomials of degree $<mk_0-\ell$ to $\mathcal O_{\C^\ell,0}/J_m$ is therefore onto, and
\[
 \dim\mathcal H_m+\operatorname{codim}J_m=\binom{mk_0-1}{\ell}
 =\frac{(mk_0)^\ell}{\ell!}+O(m^{\ell-1}).
\]
For an orthonormal basis $(f_j)$ put $B_m(z)=\sum_j |f_j(z)|^2e^{-2m\varphi(z)}$. At every point $z\ne0$ we claim that
\[
 \liminf_m m^{-\ell}B_m(z)\,dV(z)\geq(dd^c \varphi)^\ell(z)/\ell!.
\]
It suffices to prove this at a point where the complex Hessian is positive definite. We write
\[
 2\varphi(z+w)=2\Re P(w)+\sum_{j=1}^\ell\gamma_j|w_j|^2+O(\|w\|^3),
 \quad \gamma_j>0,\quad P(0)=\varphi(z)
\]
in unitary coordinates, with $P$ holomorphic of degree at most two. Choose $0\leq\chi\leq1$ smooth, equal to one near $0$ and supported in a sufficiently small ball of radius less than one avoiding $-z$, on which $\varphi(z+\cdot)$ is strictly plurisubharmonic. Put
\[
 F_m=\chi e^{mP},\qquad \Phi_m(w)=2m\varphi(z+w)+2\ell\chi(w)\log\|w\|.
\]
By Gaussian integration the squared norm of $F_m$ for $e^{-2m\varphi(z+w)}dV$ is $(1+o(1))\pi^\ell/(m^\ell\prod_j\gamma_j)$ and that of $\bar\partial F_m$ is exponentially small. The negative part of $dd^c(\chi\log\|w\|)$ is bounded and supported on a fixed annulus. Thus $\Phi_m$ is psh for large $m$ and its complex Hessian is bounded below by $cm$ times the identity near the support of $\bar\partial F_m$ for some $c>0$.

For fixed $m$ we apply the $L^2$ estimate of H\"ormander \cite{Ho65} to $\bar\partial F_m$ with the smooth strictly psh weights $\Phi_m*\rho_\delta+\delta\|w\|^2$, where $\rho_\delta(w)=\delta^{-2\ell}\rho(w/\delta)$ and $\rho$ is a smooth nonnegative radial function of compact support and integral one. These weights decrease to $\Phi_m$ as $\delta\downarrow0$. On the support of $\bar\partial F_m$, which avoids both poles, the inverse complex Hessian has norm at most $2/(cm)$ for small $\delta$ and $\chi\log\|w\|$ is bounded. Hence the squared norms of the solutions are bounded by $Ce^{-\varepsilon m}$ with $C,\varepsilon>0$ independent of $m$ and small $\delta$. For each fixed weight in the sequence the same bound holds for all subsequent solutions. Taking a diagonal weak limit and applying monotone convergence, we obtain
\[
 \bar\partial v_m=\bar\partial F_m,\qquad
 \int_{\C^\ell}|v_m|^2 e^{-\Phi_m}\,dV\leq C e^{-\varepsilon m}.
\]
The function $v_m$ is holomorphic near $w=0$. There the integrability condition with the factor $\|w\|^{-2\ell}$ implies that $v_m(0)=0$. Since $\chi\log\|w\|\leq0$, the correction is also exponentially small in norm for $e^{-2m\varphi(z+w)}$. The entire function $F_m-v_m$ in the translated coordinates has value $e^{m\varphi(z)}$ at $w=0$. The extremal characterization of $B_m$ gives the claim since $(dd^c \varphi)^\ell/\ell!=(\prod_j\gamma_j)\,dV/\pi^\ell$ at $z$. Since $\int_{\C^\ell}B_m\,dV=\dim\mathcal H_m$, Fatou's lemma on $\C^\ell\setminus\{0\}$ gives
\[
 \liminf_{m\to\infty}\frac{\ell!}{m^\ell}\dim\mathcal H_m\geq k_0^\ell-e_\ell(\varphi).
\]
The dimension formula now gives \eqref{sl:codim}.

\end{proof}

\subsection{Asymptotic estimates for ranks}

If $\varphi$ is as in Lemma~\ref{sl:peak} in $\ell$ of the chosen coordinates, and $\varphi\leq-bR+o(R)$ on $K_R$ for some $b>0$, then
\begin{equation}\label{sl:lower}
 b^\ell\limsup_{a\to\infty}\frac{\ell!H_\ell(a)}{a^\ell}\leq e_\ell(\varphi).
\end{equation}
Indeed, for fixed $m$ and $q\in J_m$, Fubini's theorem on a fixed small polydisc and \eqref{sl:size} give
\[
 \frac1{|K_R|}\int_{K_R}|q|^2\,dV_{2n}\leq\exp(-2(mb-D)R+o(R)).
\]
On a subset of $K_R$ of volume at least $|K_R|/2$, $|q|^2$ is at most twice its mean on $K_R$. Hence $\lambda(q)\geq mb-D$ by stability. This estimate for $q\in\mathcal J(m\varphi)_0$ uses no smoothness of $\varphi$ off $0$. In particular $H_\ell(mb-D)\leq\operatorname{codim}J_m$. Taking $m=\lceil(a+D)/b\rceil$, we have $H_\ell(a)\leq H_\ell(mb-D)$ and $a/m\to b$. Now apply \eqref{sl:codim}.

For $b>0$ let $\mathbf f_b$ consist of all monomials of degree $\lceil b/\alpha\rceil$ in the $\ell$ coordinates and a basis of the space of polynomials $q$ of degree $<b/\alpha$ with $\lambda(q)\geq b$. By Taylor's formula and \eqref{sl:size},
\[
 (\mathbf f_b)=\{q\in\mathcal O_{\C^\ell,0}:\lambda(q)\geq b\}.
\]
Order the monomials by increasing degree and then by increasing lexicographic order of the exponents. Reduce the basis by Gaussian elimination so that the first nonzero coefficients occur at distinct positions. Write $\mathbf f_b^*$ for the tuple of the first monomials of the components of $\mathbf f_b$, each with coefficient one. We have
\begin{equation}\label{sl:upper}
 e_\ell(\log\|\mathbf f_b\|)\leq e_\ell(\log\|\mathbf f_b^*\|)\leq \ell! H_\ell(b).
\end{equation}
For the first inequality use the dilations
\[
 z_j\longmapsto e^{-R-a_j}z_j,\qquad
 R^{1/(j+1)}\leq a_j\leq 2R^{1/(j+1)},\qquad 1\leq j\leq\ell,
\]
where $R\to\infty$ independently of the sequence of sets $K_R$. Divide each component by the coefficient of its first monomial after dilation. The coefficients of the terms of higher degree are bounded by $\exp(-R+O_b(\sqrt R))$. For another term of the same degree, let $j$ be the first index at which its exponent differs from that of the first monomial. Its exponent at $j$ is larger. Since $a_j\to\infty$ and $a_h/a_j\to0$ uniformly for $h>j$, its coefficient tends to zero. We obtain convergence to $\mathbf f_b^*$ with all derivatives on compact sets, uniformly in the $a_j$. For each $R$ the mass at $0$ is unchanged. Since $\mathbf f_b^*$ has an isolated zero, the logarithmic norms converge smoothly on each small sphere about $0$. Stokes' formula gives convergence of the masses in the ball. Letting the radius tend to zero gives the first inequality.

By the covolume formula of Section~\ref{sec:facet-formula}, $e_\ell(\log\|\mathbf f_b^*\|)$ is $\ell!$ times the volume of the complement in $\R_+^\ell$ of the Newton polyhedron of $\mathbf f_b^*$. The polyhedron contains the unit cubes based at all leading exponents and at all exponents of degree at least $b/\alpha$. Thus the complement is covered by the cubes based at the missing exponents of degree $<b/\alpha$. By the choice of the reduced basis there are $H_\ell(b)$ such cubes. This proves \eqref{sl:upper}.

Applying \eqref{sl:lower} to $\varphi=\log\|\mathbf f_b\|$ and using \eqref{sl:upper}, we obtain
\[
 \limsup_{a\to\infty}\frac{\ell!H_\ell(a)}{a^\ell}
 \leq\inf_{b>0}\frac{\ell!H_\ell(b)}{b^\ell}
 \leq\liminf_{a\to\infty}\frac{\ell!H_\ell(a)}{a^\ell}.
\]

\begin{lemma}\label{br:jac}
There exist positive numbers $r_1,\ldots,r_n$ such that, with $V_0=1$ and $V_h=(r_1\cdots r_h)^{-1}$, we have
\[
 \lim_{a\to\infty}\frac{\ell!H_\ell(a)}{a^\ell}
 =\frac{V_n}{V_{n-\ell}}=\frac{1}{r_{n-\ell+1}\cdots r_n},
 \qquad 1\leq\ell\leq n.
\]
Moreover,
\[
 r_n=\alpha,\qquad
 \alpha\leq r_{n-\ell+1}\leq\Delta_\ell,\quad 1\leq \ell\leq n,
 \qquad \sum_{h=1}^n r_h\leq D.
\]
\end{lemma}
\begin{proof}
Since $H_{\ell-1}$ is increasing, for every $b>0$ we have
\[
 0\leq\sum_{j\geq0}H_{\ell-1}(a-jb)
 -\frac{1}{b}\int_0^a H_{\ell-1}(x)\,dx
 \leq H_{\ell-1}(a).
\]
The limit in the statement exists by the inequalities preceding the lemma. For $\ell=0$ the limit is $1$. If the limit in dimension $\ell-1$ is finite and positive, the above estimate gives
\[
 \lim_{a\to\infty}\frac{\ell!}{a^\ell}\sum_{j\geq0}H_{\ell-1}(a-jb)
 =\frac1b\lim_{a\to\infty}\frac{(\ell-1)!H_{\ell-1}(a)}{a^{\ell-1}} .
\]
By \eqref{sl:rank} the limit in dimension $\ell$ is also finite and positive. Denote the ratio of the limit in dimension $\ell-1$ to that in dimension $\ell$ by $r_{n-\ell+1}$. Then $\alpha\leq r_{n-\ell+1}\leq\Delta_\ell$. Multiplying the ratios gives the first assertion. Finally, $H_1(a)=\lceil a/\alpha\rceil$ gives $r_n=\alpha$, and $\sum_h r_h\leq\sum_\ell\Delta_\ell=D$.
\end{proof}

We use Lemma~\ref{lem:product-poles} also in the case where one of the blocks is of dimension zero, with the convention that its mass is equal to $1$.
\subsection{Comparison on a product of two balls}

For $s>0$ put
\[
 G_h(s)=\zeta_h((0,s])-\sigma_h((0,s]),\qquad 1\leq h<n.
\]
For $0\leq i<j\leq n$ put
\[
 c_i^{i,j}(s)=\sigma_i((s,\infty)),\quad
 c_h^{i,j}(s)=G_h(s)\quad (i<h<j),\quad c_j^{i,j}(s)=\zeta_j((0,s]).
\]
For $1\leq h<n$, the measures $\sigma_h$ and $\zeta_h$ have the same mass $e_h$. Hence $G_h(s)=\sigma_h((s,\infty))-\zeta_h((s,\infty))$ is the difference in the last inequality of Theorem~\ref{thm:intro-measures}, as in the proof of Theorem~\ref{mass:glue}.

\begin{proposition}\label{br:prop}
Let $K_R$ be a stable sequence satisfying \eqref{sl:size} and $u\leq-R+o(R)$ uniformly on $K_R$. Then for every $0\leq i<j\leq n$ and every $s>0$ the coefficients $c_h^{i,j}(s)$ are nonnegative and
\begin{equation}\label{eq:bridge}
 \sum_{h=i}^j\frac{c_h^{i,j}(s)}{V_h}\geq1.
\end{equation}
Taking $i=0$ and $s>{a_\infty}$ gives $V_j\leq e_j$.
\end{proposition}

Fix $0\leq i<j\leq n$ and put $k=j-i$, $r=n-i$. We use $x$ for the original variable $z$. On $\C^n_x\times\C^k_y$ write $v=\log\|y\|$, $w=\max(u,v)$ and
\[
 T=\big(dd^c\max(u,2v)\big)^i\wedge(dd^cw)^k.
\]
The potentials in this product have isolated poles. Thus $T$ is a positive closed current of bidimension $(r,r)$ and has no mass at the origin since $r>0$. For $x\ne0$ we have
\[
 T=(dd^cu)^i\wedge(dd^cw)^k.
\]
Indeed, on $\{u<v\}$ we have $(dd^cw)^k=(dd^cv)^k=0$. On $\{u\geq v\}$ we have $u>2v$ near the origin in the product, and the assertion follows by plurifine locality. Over each compact subset of the punctured base, $w=u$ near $y=0$. At each point with $x=0$ and $y\ne0$ we have $u<v$ in a neighborhood, so $T$ vanishes there. At $(0,0)$ we use the original definition of $T$. By shrinking the base we may assume that the support of $T$ lies in a fixed smaller ball in the $y$ variables, and we extend $T$ by zero in the remaining part of each fiber.

Write $\pi(x,y)=x$. For $s>0$ put
\[
 L_R(x,y)=(e^{-R}x,e^{-sR}y),\quad T_R=L_R^*T,\quad
 M_R=R^{3/4},\quad\Omega_R=\{g<M_R,\ v<M_R\}.
\]
In the next two lemmas $R$ is a dilation parameter independent of the indices of the sets $K_R$.

\begin{lemma}\label{br:boundary-terms}
Over $x\ne0$ let $T_0$ be a product of closed positive $(1,1)$-currents from the base with locally bounded potentials, allowing $T_0=1$. For every bounded Borel function $\chi$ on $\R$ and every $S>0$, with pullbacks understood, we have
\begin{equation}\label{br:fibre}
 \begin{aligned}
 \pi_*\big(\chi(v)\,T_0\wedge(dd^cw)^k\wedge(dd^cv)^p\big)&=\chi(u)\,T_0\wedge(dd^cu)^p
       &&(0\leq p<k),\\
 \pi_*\big(T_0\wedge(dd^cw)^k\wedge(dd^c(v[S]))^m\big)&=T_0\wedge(dd^c(u[S]))^m
       &&(1\leq m\leq k).
 \end{aligned}
\end{equation}
If $s>0$ is not an atom of any of $\sigma_0,\ldots,\sigma_{n-1}$, then for $0\leq m\leq k$, $h=i+m$ and $\ell=r-m=n-h$ we have
\begin{equation}\label{br:box}
 \lim_{R\to\infty}\int_{\Omega_R}T_R\wedge(dd^cg_+)^\ell\wedge(dd^cv_+)^m=c_h^{i,j}(s).
\end{equation}
In particular $c_h^{i,j}(s)\geq0$ for all $s>0$ and $i\leq h\leq j$.
\end{lemma}
\begin{proof}
We first prove \eqref{br:fibre} over a relatively compact open subset of $\{x\ne0\}$. We include $T_0$ in all products and multiply the resulting coefficient measures by the Borel function $\chi(v)$. We may set $\chi(-\infty)=0$.

For $x\ne0$, $y\ne0$, all potentials are locally bounded and \cite[Theorem~4]{Bl00} gives
\[
 (dd^cw)^k=dd^cw\wedge\sum_{q=0}^{k-1}(dd^cu)^{k-1-q}\wedge(dd^cv)^{q}
 -\sum_{q=1}^{k-1}(dd^cu)^{k-q}\wedge(dd^cv)^{q}.
\]
Applying the operation $T'\mapsto dd^c(\varphi T')$ successively for the local potentials $\varphi$ of the factors of $T_0\wedge(dd^cv)^p$, we obtain the same identity with these factors included. Since $(dd^cv)^k=0$ for $y\ne0$, the only term of full degree in $y$ is $T_0\wedge(dd^cu)^p\wedge dd^cw\wedge(dd^cv)^{k-1}$. Near $y=0$ we have $dd^cw=dd^cu$. The current $(dd^cv)^p$ is defined across the axis for $p<k$, and $T_0\wedge(dd^cu)^k\wedge(dd^cv)^p$ has degree less than $k$ in $y$.

Let $\chi\in C^\infty_c(\R)$. Integrating by parts in $dd^c\big(wT_0\wedge(dd^cu)^p\wedge(dd^cv)^{k-1}\big)$ against $\chi(v)$ times the pullback of a test form, we see that both derivatives must fall on $\chi(v)$ by the degree in $y$. Since $\int_{v=t}d^cv\wedge(dd^cv)^{k-1}=1$, the integral in the fiber is
\[
 \int_{\R}\max(u(x),t)\chi''(t)\,dt=\chi(u(x)).
\]
For each test form on the base we thus have equality of the measures in the level variable, giving the first identity for every bounded Borel function $\chi$.

Take $p=m-1$ and $\chi(t)=\max(t,-S)$ with a cutoff above the support in the fiber. The maximum formula with a constant gives
\[
 dd^c\big(v[S](dd^cv)^{m-1}\big)=(dd^c(v[S]))^m,\qquad
 dd^c\big(u[S](dd^cu)^{m-1}\big)=(dd^c(u[S]))^m.
\]
The first equality holds off $y=0$ and both sides vanish near $y=0$, since $v[S]$ is constant there and $(dd^cv)^{m-1}$ is closed across the axis for $m-1<k$. As $w=u$ near this axis over compact subsets of the punctured base, the same identity holds after multiplication by $T_0\wedge(dd^cw)^k$. Commuting $dd^c$ with the proper pushforward proves the second equality in \eqref{br:fibre}.

To prove \eqref{br:box}, fix a common continuity point $s$ as in the statement. After the change of variables we integrate $T\wedge(dd^c(g[R]))^\ell\wedge(dd^c(v[sR]))^m$ over $g<-R+M_R$, $v<-sR+M_R$. We first omit the condition on $v$.

If $\ell>0$, then $dd^c(g[R])=0$ near $x=0$. If $\ell=0$, then $m=r=k$ and $j=n$. In this case $(dd^c(v[sR]))^k$ is carried by $\{v=-sR\}$, whereas $u<-sR$ near $x=0$. Thus $(dd^cw)^k=0$ near this part of the support of $(dd^c(v[sR]))^k$. In both cases we lose no mass over $x=0$. Applying \eqref{br:fibre}, with $p=0$ and $\chi=1$ when $m=0$, and then Stokes' formula, we obtain
\begin{align*}
 &\int_{\pi^{-1}(\{x:g(x)<-R+M_R\})}T\wedge(dd^c(g[R]))^\ell\wedge(dd^c(v[sR]))^m\\
 &\quad=\int_{\{x:g(x)<-R+M_R\}}(dd^cu)^i\wedge(dd^c(u[sR]))^m\wedge(dd^c(g[R]))^\ell\\
 &\quad=\int_{\{x:g(x)<-R+M_R\}}(dd^cu)^i\wedge(dd^c(u[sR]))^m\wedge(dd^cg)^\ell.
\end{align*}
Indeed, $g[R]-g$ has compact support in the ball of integration. For $m=0$ the limit is $e_i$. For $m>0$ the last product equals $dd^c(u[sR])\wedge(dd^cu)^{h-1}\wedge(dd^cg)^{n-h}$. The integral over $u>-sR$ tends to zero, being bounded by the mass of a fixed measure on a punctured ball shrinking to the origin. On $u=-sR$ the condition on $g$ is $u/g<sR/(R-M_R)$. Since this bound tends to $s$, the limit is $\zeta_h((0,s])$ by \eqref{br:laws}.

We must subtract the contribution from $v\geq-sR+M_R$. It is $0$ if $m=k$. If $m<k$, then $(dd^c(v[sR]))^m=(dd^cv)^m$ on $\{v\geq-sR+M_R\}$ and the contribution is
\[
 \int_{\{x:g(x)<-R+M_R\}}\mathbf1_{\{u\geq-sR+M_R\}} (dd^cu)^h\wedge(dd^c(g[R]))^\ell
\]
by \eqref{br:fibre}. In this case $\ell>0$ and $(dd^c(g[R]))^\ell=dd^c(g[R])\wedge(dd^cg)^{\ell-1}$. The contribution away from $g=-R$ tends to $0$ as above. On this level set the condition becomes $u/g\leq(sR-M_R)/R$, giving the limit $\sigma_h((0,s])$. Subtracting gives \eqref{br:box}, including the cases $m=0,k$. Nonnegativity follows for every $s>0$ by right continuity.
\end{proof}

Fix $s>0$ which is not an atom of any $\sigma_h$ and an integer $N>D$. Put $b=N-D$. With the tuples $\mathbf f_b,\mathbf f_b^*$ of \eqref{sl:upper} in all $n$ coordinates, set
\[
 P=(\mathbf f_b(x),y_1^N,\ldots,y_k^N),\qquad
 P^*=(\mathbf f_b^*(x),y_1^N,\ldots,y_k^N).
\]
For a holomorphic tuple $Q$ with an isolated zero at $0$ and a positive closed current $S$ of bidimension $(r,r)$ write
\[
 u_Q=N^{-1}\log\|Q\|,\qquad \nu(S,u_Q)=(S\wedge(dd^cu_Q)^r)(\{0\}).
\]

Write $Z=(x,y)$ and put
\[
 \Lambda Z=(e^{-a_\gamma}Z_\gamma)_\gamma,\qquad
 R^{1/(\gamma+1)}\leq a_\gamma\leq 2R^{1/(\gamma+1)},\qquad 1\leq\gamma\leq n+k.
\]
Set $S_{R,\Lambda}=\Lambda^*T_R$, $\varphi_1=\frac12\log(1+\|x\|^2)$ and $\psi_1=\frac12\log(1+\|y\|^2)$.

\begin{lemma}\label{br:diagonal-limit}
Let $N$ be fixed. For $0\leq m\leq k$, $h=i+m$, $\ell=r-m$ and every compact set $K\subset\C^{n+k}$ we have
\begin{equation}\label{br:uniform}
 \limsup_{R\to\infty}\sup_\Lambda\int_K S_{R,\Lambda}\wedge(dd^c\varphi_1)^\ell\wedge(dd^c\psi_1)^m\leq c_h^{i,j}(s).
\end{equation}
The averages of $S_{R,\Lambda}$ with respect to normalized Lebesgue measure in $a=(a_1,\ldots,a_{n+k})$ have a subsequence converging weakly on compact sets to a current $S_\infty$ of the form
\begin{equation}\label{br:planes}
 S_\infty=\sum_{|I|+|J|=r}b_{I,J}[\C^I\times\C^J],\qquad b_{I,J}\geq0,\qquad
 \sum_{|I|=\ell,\ |J|=m}b_{I,J}\leq c_h^{i,j}(s).
\end{equation}
Here $\C^I,\C^J$ are the coordinate planes indexed by $I,J$ in the groups of variables $x,y$, respectively. Moreover,
\[
 \nu(S_\infty,u_{P^*})\geq \nu(T,u_P).
\]
\end{lemma}
\begin{proof}
After the change of variables $Z\mapsto\Lambda Z$ the potentials $\varphi_1\circ \Lambda^{-1},\psi_1\circ \Lambda^{-1}$ differ from $g_+,v_+$, respectively, by $O(1+\sqrt R)$ uniformly. For $\varepsilon>0$ take their respective maxima with
\[
 \varphi=g_++\varepsilon(g_++v_+)-\sqrt R,\qquad
 \psi=v_++\varepsilon(g_++v_+)-\sqrt R .
\]
On a neighborhood of $\Lambda(K)$ the two new potentials coincide with $\varphi_1\circ\Lambda^{-1}$ and $\psi_1\circ\Lambda^{-1}$, respectively. Near $\partial\Omega_R$ they coincide with $\varphi$ and $\psi$, since $\varepsilon M_R/\sqrt R\to\infty$. By positivity and Stokes' formula we have, for all sufficiently large $R$ and all $\Lambda$,
\[
 \int_K S_{R,\Lambda}\wedge(dd^c\varphi_1)^\ell\wedge(dd^c\psi_1)^m
 \leq \int_{\Omega_R} T_R\wedge(dd^c\varphi)^\ell\wedge(dd^c\psi)^m .
\]
The terms on the right-hand side containing $(dd^c v_+)^p$ with $p>k$ vanish.
Applying \eqref{br:box} to the remaining terms and letting $\varepsilon\to0^+$, we obtain \eqref{br:uniform}.

Since $dd^c(\varphi_1+\psi_1)>0$, the masses of $S_{R,\Lambda}$ are uniformly bounded on compact sets. A subsequence of the averages converges weakly to a positive closed current $S_\infty$. Each interval for $a_\gamma$ has length tending to infinity. Thus a fixed translation in $a$ changes only a proportion $o(1)$ of the domain of integration. The same mass bound holds on the translated domain since $\max_\gamma |a_\gamma|=O(\sqrt R)$ there as well. Hence $S_\infty$ is invariant under positive diagonal dilations.

For a set $L$ of $r$ indices consider the measure
\[
 S_\infty\wedge\bigwedge_{\gamma\in L} dd^c|Z_\gamma|^2 .
\]
If $\gamma\notin L$, the contraction $Z_\gamma\mapsto Z_\gamma/3$ preserves this measure. The successive images of a bounded Borel set in $\{c\leq|Z_\gamma|\leq2c\}$, $c>0$, are disjoint and lie in a fixed compact set. Thus the measure is carried by $\{Z_\gamma=0\}$. If $\gamma\in L$, the mass of the image under the same contraction is $1/9$ of the original mass, by the factor $dd^c|Z_\gamma|^2$. Hence every compact subset of $\{Z_\gamma=0\}$ has mass zero.

Summing over $L$ gives a positive multiple of the trace measure of $S_\infty$. Thus $S_\infty$ is supported on the coordinate $r$-planes and has no mass on their pairwise intersections. Off the intersections each normal coordinate and its conjugate annihilate $S_\infty$, hence so do their differentials by closedness. On each plane away from the others we thus have a closed current of degree zero on a connected set, hence a nonnegative constant. Since the currents of integration over the planes also have no mass on the intersections, the decomposition in \eqref{br:planes} follows.

Apply \eqref{br:uniform} to the averages with compactly supported smooth cutoffs increasing to one and pass first to the weak limit. By Fubini's theorem the integral of $(dd^c\varphi_1)^\ell\wedge(dd^c\psi_1)^m$ on $\C^I\times\C^J$ equals one if $|I|=\ell$, $|J|=m$ and zero otherwise. Monotone convergence gives the coefficient bound in \eqref{br:planes}.

Divide each component of $P\circ L_R\circ\Lambda$ by the coefficient of its first monomial and denote the resulting tuple by $P_{R,\Lambda}$. By the proof of \eqref{sl:upper} in the $x$ variables, the tuples converge to $P^*$ with all derivatives on compact sets, uniformly in $\Lambda$, since the remaining components are $y_1^N,\ldots,y_k^N$. The only common zero of $P^*$ is $0$ since $\mathbf f_b^*$ contains all monomials of degree $\lceil b/\alpha\rceil$ in $x$.

Let $0\leq\chi\leq1$ be smooth with compact support and equal to one near $0$. For $S=S_{R,\Lambda}$ and $Q=P_{R,\Lambda}$, invariance under biholomorphisms and comparison \cite{De87b,De93} give $\nu(T,u_P)=\nu(S,u_Q)$, since division by nonzero constants changes the weight by $O_{R,\Lambda}(1)$. By positivity and Stokes' formula,
\[
 \nu(T,u_P)\leq\int_{\C^{n+k}}\chi S\wedge(dd^cu_Q)^r
 =\int_{\C^{n+k}}u_Q\,dd^c\chi\wedge S\wedge(dd^cu_Q)^{r-1}.
\]
Indeed, one may first truncate $u_Q$ at a level so low that it is unchanged near $\supp dd^c\chi$ and then let the level tend to $-\infty$. On this support $u_Q\to u_{P^*}$ smoothly and uniformly in $\Lambda$. By \eqref{br:uniform}, replacing $u_Q$ by $u_{P^*}$ in the last integral gives an error $o(1)$ uniform in $\Lambda$. Taking averages, passing to the weak limit and applying Stokes' formula again, we get
\[
 \nu(T,u_P)\leq\int_{\C^{n+k}}\chi S_\infty\wedge(dd^cu_{P^*})^r.
\]
Letting the support of $\chi$ shrink to $\{0\}$, we obtain the last assertion.
\end{proof}

\begin{proof}[Proof of Proposition~\ref{br:prop}]
The nonnegativity follows from Lemma~\ref{br:boundary-terms}. Let $s$ be a common \mbox{continuity} point and $N>D$ an integer. Put $b=N-D$. We first prove that
\begin{equation}\label{sl:ot}
u\leq N^{-1}\log\|\mathbf f_b\|+O(1).
\end{equation}
By the estimate in the proof of \eqref{sl:lower}, $\lambda(q)\geq N-D=b$ for $q\in\mathcal J(Nu)_0$. Hence $\mathcal J(Nu)_0\subset(\mathbf f_b)$. The Ohsawa--Takegoshi point extension estimate \cite{OT87} used in Section~\ref{notation:mult} gives \eqref{sl:ot}.

By \eqref{sl:ot}, the potentials defining $T$ are bounded above by $u_P+O(1)$. Since
\[
u_P=\max(N^{-1}\log\|\mathbf f_b\|,\log\|y\|)+O(1),
\]
by mixed comparison, Lemma~\ref{lem:product-poles}, \eqref{sl:lower} and Lemma~\ref{br:jac}, we obtain
\[
\begin{aligned}
\nu(T,u_P)&\geq e_{n+k}(u_P)\\
&=N^{-n}e_n(\log\|\mathbf f_b\|)\\
&\geq(b/N)^n V_n.
\end{aligned}
\]
Let $\ell=|I|$ and $m=|J|$ in \eqref{br:planes}. Assume first that $\ell>0$. The polynomials of degree less than $b/\alpha$ and rate at least $b$ in the $I$ coordinates belong to the corresponding space of polynomials in $n$ variables. By the definition of the reduced basis, the leading index of a nonzero linear combination of the basis elements is the smallest leading index of the elements with nonzero coefficients. Thus each leading monomial in \eqref{sl:upper} for the $I$ coordinates occurs in $\mathbf f_b^*$ and does not vanish identically on $\C^I$. By our choice of coordinates, the dimension of the quotient at level $b$ in the $I$ coordinates is equal to $H_\ell(b)$. By Lemma~\ref{lem:product-poles}, mixed comparison and \eqref{sl:upper}, we obtain
\[
\nu([\C^I\times\C^J],u_{P^*})\leq\frac{\ell!H_\ell(b)}{N^\ell}.
\]
The inequality also holds for $\ell=0$. By \eqref{br:planes} and the inequality $\nu(T,u_P)\leq \nu(S_\infty,u_{P^*})$ we obtain
\[
 (b/N)^n V_n\leq\sum_{h=i}^j c_h^{i,j}(s)\frac{(n-h)!H_{n-h}(b)}{N^{n-h}} .
\]
Letting $N\to\infty$, using $b/N\to1$ and Lemma~\ref{br:jac}, and dividing by $V_n>0$, we obtain \eqref{eq:bridge} at every common continuity point, hence for all $s>0$ by right continuity.
\end{proof}

\subsection{Simultaneous choice of submeasures}

\begin{lemma}\label{br:select}

Under the assumptions of Proposition~\ref{br:prop}, there exist measures $0\leq\xi_j\leq\zeta_j$ of mass $V_j$, $1\leq j\leq n$, such that
\begin{equation}\label{br:transfer}
 \int_{[d,a_\infty]}\frac{d(\xi_{j-1}-r_j\xi_j)(r)}{r}
 \leq e_{j-2}-e_{j-1}\kappa_{j-1},\qquad 2\leq j\leq n.
\end{equation}
\end{lemma}

\begin{proof}
By Proposition~\ref{br:prop}, $V_j\leq e_j$. We choose $\xi_j$ of mass $V_j$ so that
\[
 \frac1{V_j}\int_{[d,a_\infty]}\frac{d\xi_j(r)}r
 =\int_0^\infty\max_{1\leq i\leq j}
 \left(1-\frac{\zeta_i((s,\infty))}{V_i}
       -\sum_{h=i}^{j-1}\frac{G_h(s)}{V_h}\right)_+\frac{ds}{s^2}.
\]
Indeed, every submeasure $\xi_j$ of mass $V_j$ satisfies
\[
 \left(1-\frac{\zeta_j((s,\infty))}{V_j}\right)_+
 \leq\frac{\xi_j((0,s])}{V_j}\leq
 \min\left(1,\frac{\zeta_j((0,s])}{V_j}\right).
\]
The term $i=j$ in the maximum is the lower bound. For $i<j$ the corresponding term is at most the upper bound by \eqref{eq:bridge}, since $c_i^{i,j}(s)=\zeta_i((s,\infty))+G_i(s)$ and $G_h(s)\geq0$.

The two bounds are attained for all $s$ by taking mass $V_j$ from the largest and the smallest radii of $\zeta_j$, respectively, with a fraction of the endpoint atom if necessary. Since $1/r=\int_r^\infty ds/s^2$, integration against $ds/s^2$ and a convex combination of these two measures give the required $\xi_j$.

For $j\geq2$, retain only the terms $i<j$ in the maximum and use $(x-y)_+\geq x_+-y$ with $y=G_{j-1}(s)/V_{j-1}$. Since $r_j=V_{j-1}/V_j$, we obtain
\[
 \int_{[d,a_\infty]}\frac{d(\xi_{j-1}-r_j\xi_j)(r)}{r}
 \leq\int_0^\infty G_{j-1}(s)\frac{ds}{s^2}
 =e_{j-2}-e_{j-1}\kappa_{j-1}
\]
by Tonelli's theorem.
\end{proof}

Put $b(s)=-\log s/(1-s)$ for $0<s<1$ and $b(1)=1$.

\begin{lemma}\label{br:num}
Let $0<\eta,r\leq1$, $0\leq \gamma\leq1$ and $\delta\geq0$. If $(\gamma-1+r)^2\leq r(1-r)\delta$, then
\[
 (b(\eta)-1)\big(r(1+\delta)-\eta\big)+\eta b(\eta)\gamma\geq r b(r)\gamma.
\]
\end{lemma}

\begin{proof}
If $r=1$, then $\gamma=0$ and the assertion follows from $b(\eta)\geq1$. For $r<1$, by the assumption and the arithmetic--geometric mean inequality,
\[
 \begin{aligned}
 r(1+\delta)-\eta(1-\gamma)
 &\geq\frac{\gamma^2}{1-r}+1-\eta-(2-\eta)\gamma\\
 &\geq\gamma\left(2\sqrt{\frac{1-\eta}{1-r}}-2+\eta\right).
 \end{aligned}
\]
Multiply by $b(\eta)-1$ and add $\eta\gamma$. The assertion now follows since for $0<\eta<1$ we have
\[
 \begin{aligned}
 r b(r)-\eta b(\eta)
 &=\int_\eta^r\frac{b(s)-1}{1-s}\,ds\\
 &\leq (b(\eta)-1)\log\frac{1-\eta}{1-r}\\
 &\leq 2(b(\eta)-1)\left(\sqrt{\frac{1-\eta}{1-r}}-1\right).
 \end{aligned}
\]
Indeed, $b$ is decreasing since $\log(1/s)\leq 1/s-1$, so the first inequality holds also for $r<\eta$. The second follows from $\log y\leq y-1$. The case $\eta=1$ follows by continuity.
\end{proof}

\begin{proposition}\label{br:divthm}

For every stable sequence satisfying \eqref{sl:size} and $u\leq-R+o(R)$ on $K_R$ we have
\begin{equation}\label{eq:partial}
 \sum_{h=1}^j r_h\geq\sum_{h=0}^{j-1}\kappa_h+\frac1{a_\infty}\log\frac{e_j}{V_j}
                         \qquad(0\leq j\leq n).
\end{equation}
In particular,
\begin{equation}\label{eq:div}
 V_n\leq e_n,\qquad D\geq Q_0(u)+\frac1{a_\infty}\log\frac{e_n}{V_n} .
\end{equation}
\end{proposition}

\begin{proof}
Choose $\xi_j$ as in Lemma~\ref{br:select}. Put $D_0=0$, $\rho_0=1$ and, for $1\leq j\leq n$,
\[
 \beta_j=\frac{e_j}{e_{j-1}},\qquad \rho_j=\frac{V_j}{e_j},\qquad
 D_j=\sum_{h=1}^j(r_h-\kappa_{h-1}),\qquad
 \theta_j=\frac1{e_{j-1}}\int_{[d,a_\infty]}\frac{d(\zeta_j-\xi_j)(r)}r .
\]
Since $d\zeta_j(r)=r\,d\sigma_{j-1}(r)$, we have $0\leq\theta_j\leq1$ and
\[
 e_j(1-\theta_j-\rho_j)=
 \int_{[d,a_\infty]}\left(\frac{\beta_j}r-1\right)
 \big[(1-\rho_j)\,d\xi_j(r)-\rho_j\,d(\zeta_j-\xi_j)(r)\big].
\]
We apply the Cauchy--Schwarz inequality on two disjoint copies of $[d,a_\infty]$ with measures $\xi_j$ and $\zeta_j-\xi_j$, respectively. Since
\[
 \begin{aligned}
 (1-\rho_j)^2V_j+\rho_j^2(e_j-V_j)&=e_j\rho_j(1-\rho_j),\\
 \int_{[d,a_\infty]}\left(\frac{\beta_j}r-1\right)^2d\zeta_j(r)
 &=e_j(\beta_j\kappa_{j-1}-1),
 \end{aligned}
\]
we obtain
\begin{equation}\label{br:cs}
(\theta_j-1+\rho_j)^2\leq\rho_j(1-\rho_j)(\beta_j\kappa_{j-1}-1).
\end{equation}
Dividing \eqref{br:transfer} by $e_{j-1}$, we get
\begin{equation}\label{br:step}
\kappa_{j-1}-r_j+r_j\theta_j\leq \theta_{j-1}/\beta_{j-1}\qquad(j\geq2).
\end{equation}
We prove by induction that $D_j\geq b(\rho_j)\theta_j/\beta_j$. We have
\[
 D_{j-1}\geq b(\rho_{j-1})(\kappa_{j-1}-r_j+r_j\theta_j).
\]
Indeed, for $j=1$ both sides vanish since $\sigma_0=\delta_d$, $\theta_1=1-\rho_1$ and $r_1=1/(d\rho_1)$. For $j>1$ this follows from the induction hypothesis and \eqref{br:step}. Adding $r_j-\kappa_{j-1}$, we get
\[
 \begin{aligned}
 D_j&\geq (b(\rho_{j-1})-1)(\kappa_{j-1}-r_j)+r_j b(\rho_{j-1})\theta_j\\
    &\geq b(\rho_j)\theta_j/\beta_j .
 \end{aligned}
\]
For the last inequality, use \eqref{br:cs} and Lemma~\ref{br:num} with $\eta=\rho_{j-1}$, $r=\rho_j$, $\gamma=\theta_j$ and $\delta=\beta_j\kappa_{j-1}-1$, and divide by $\rho_j\beta_j$. Indeed $\rho_{j-1}=r_j\beta_j\rho_j$ and $\delta\geq0$ by Jensen's inequality. Since $\supp\zeta_j\subset[d,a_\infty]$, we obtain
\[
 \frac{\theta_j}{\beta_j}=\frac1{e_j}\int_{[d,{a_\infty}]}\frac{d(\zeta_j-\xi_j)(r)}{r}
             \geq\frac{1-\rho_j}{a_\infty}.
\]
This gives \eqref{eq:partial} since $b(\rho_j)(1-\rho_j)=-\log\rho_j$. Taking $j=n$ and using $V_n\leq e_n$ and Lemma~\ref{br:jac} gives \eqref{eq:div}.
\end{proof}

\subsection{The threshold and the volumes of sublevel sets}\label{sec:rec-level}

\begin{lemma}\label{sl:levels}
Assume that $a_\infty g-O(1)\leq v\leq e_1(v)g+O(1)$ and $e_1(v)>0$. Let $q$ be a nonzero holomorphic germ and $t>-n$. Then there exists a stable sequence satisfying \eqref{sl:size} such that $v<-R$ on $K_R$ and
\[
 c_{t,q}(v)=D+t\alpha+\lambda_K(q),\qquad 1/{a_\infty}\leq\alpha\leq 1/e_1(v).
\]
\end{lemma}
\begin{proof}
On a small ball $U$ we may assume $g,v<0$ and, after multiplying $q$ by a constant, $|q|\leq1$. On $\{-R-1\leq v<-R\}$ we have $e^{2cR}\leq e^{-2cv}\leq e^{2c(R+1)}$ for $c>0$. The root test gives
\[
 c_{t,q}(v)=\liminf_{\substack{R\to\infty\\R\in\mathbb N}}
 \frac{-1}{2R}\log\int_{U\cap\{-R-1\leq v<-R\}}|q|^2\|z\|^{2t}\,dV_{2n},
\]
where $\log0=-\infty$. The upper bound for $v$ and the first nonzero homogeneous term of $q$ give $c_{t,q}(v)<\infty$. Take a subsequence realizing the lower limit. For fixed $C>c_{t,q}(v)$ the part where $|q|<e^{-CR}$ contributes $O(e^{-2CR})$ since $t>-n$. On the remaining set
\[
 \frac{R}{a_\infty}-O(1)\leq-g\leq\frac{R+1}{e_1(v)}+O(1),\qquad
 0\leq-\log|q|\leq CR .
\]
Divide both ranges into intervals of length $\sqrt R$. Of the resulting $O(R)$ sets choose one, $K_R$, on which the integral is largest. Its value is $\exp(-2c_{t,q}(v)R+o(R))$. Passing to a subsequence, we may assume that $-g/R$ and $-R^{-1}\log|q|$ converge uniformly on $K_R$ to constants $\alpha$ and $\lambda_K(q)$, respectively. Thus \eqref{sl:size} holds with $D=c_{t,q}(v)-t\alpha-\lambda_K(q)$. The stable restriction given by Lemma~\ref{sl:stable} preserves both limits and $D$.
\end{proof}

For any psh germ $u$ with $e_1(u)>0$ we have
\begin{equation}\label{eq:rec-dual}
 c_t(u)=\inf_{s\geq e_1(u)}\{c_0(\max(u,sg))+t/s\}
                         \qquad(-n<t\leq0).
\end{equation}
The dual formula is
\begin{equation*}\tag{\ref*{eq:rec-dual}$'$}\label{eq:rec-dual-converse}
 c_0(\max(u,sg))=\max_{-n\leq t\leq0}
        \{c_t(u)-t/s\},\qquad s>0,
\end{equation*}
where $c_{-n}(u)=0$.

\begin{proof}[Proof of \eqref{eq:rec-dual}]
Since $u\leq \max(u,sg)$ and $g\leq s^{-1}\max(u,sg)$, for every $a>0$ we have
\[
\|z\|^{2t}e^{-2au}\geq e^{-2(a-t/s)\max(u,sg)}.
\]
It follows that $c_t(u)\leq c_0(\max(u,sg))+t/s$ for every $s>0$.
Assume first that $u$ satisfies two-sided logarithmic bounds. Applying Lemma~\ref{sl:levels} with $v=u$ and $q=1$, we obtain $c_t(u)=D+t\alpha$. Put $s=1/\alpha$. Since $\max(u,sg)\leq-R+o(R)$ on $K_R$, by \eqref{sl:size} we have $c_0(\max(u,sg))\leq D$. This gives the reverse inequality in \eqref{eq:rec-dual}. For an arbitrary $u$ apply this case to $\max(u,kg)$ with $k\geq e_1(u)$. The selected $s$ lies in $[e_1(u),k]$, so $\max(u,kg,sg)=\max(u,sg)$. Let $k\to\infty$ in \eqref{p7:cutoff-threshold-limit}.
\end{proof}

\begin{proof}[Proof of \eqref{eq:rec-dual-converse}]
Subtracting a constant, we may assume that $u\leq e_1(u)g$ on a ball $B\Subset\mathbb B^n$ centered at $0$. Put
\[
 \Phi_u(r)=c_0(\max(u,g/r))\quad(r>0),\qquad \Phi_u(0)=c_0(u).
\]
For $0<r<r'$ we have
\[
 \max(u,g/r)\leq\max(u,g/r')\leq(r/r')\max(u,g/r).
\]
Hence $\Phi_u$ is continuous and nondecreasing on $(0,\infty)$. We show that $\Phi_u(\Re\zeta)$ is subharmonic in the right half-plane.

For $r>0$ and $R\geq1$ put $v=\max(u,g/r)$ and $D_{R,r}=\{z\in B:v(z)<-R\}$. Let $c>\Phi_u(r)$ and $h\in\mathcal O(D_{R,r})$ with $\int_{D_{R,r}}|h|^2\,dV_{2n}\leq1$. Choose a smooth function $\chi$ on $\mathbb R$ equal to $1$ on $(-\infty,-2]$ and to $0$ on $[-1,\infty)$. Extend $h\chi(v+R)$ by zero outside $D_{R,r}$. On a fixed smaller concentric ball $B'\Subset B$, H\"ormander's estimate \cite{Ho65} with weight
\[
 2cv+R^{-1}\log(1+e^{v+R})+\|z\|^2
\]
gives a solution of $\bar\partial b=\bar\partial(h\chi(v+R))$ satisfying
\[
 \int_{B'}|b|^2e^{-2cv}\,dV_{2n}\leq CR e^{2c(R+2)}
\]
with $C$ independent of $c,r,R$ and $h$. Indeed, for smooth $v$ the second term of the weight is uniformly bounded. On $-2\leq v+R\leq-1$ its complex Hessian dominates a positive constant times $R^{-1}i\partial v\wedge\bar\partial v$ and $e^{-2cv}\leq e^{2c(R+2)}$. For general $v$ take smooth negative psh regularizations $v_j\downarrow v$ on $B'$. The functions $h\chi(v_j+R)$ are supported in $D_{R,r}$ and converge in $L^2(B')$ to $h\chi(v+R)$. Weak compactness for each fixed weight $e^{-2cv_j}$ and monotone convergence give the assertion.

Near $0$, $b$ is holomorphic and $b(0)=0$ since $c>\Phi_u(r)$. The mean value inequality for $h\chi(v+R)-b$ on $B'$ gives $|h(0)|^2\leq CR e^{2c(R+2)}$. Letting $c\downarrow\Phi_u(r)$ and removing the normalization, we obtain
\[
 |h(0)|^2 e^{-2(R+2)\Phi_u(r)}
 \leq CR\int_{D_{R,r}}|h|^2\,dV_{2n}.
\]

Let $\Delta$ be a disc centered at $\zeta_0$ with $\overline\Delta\subset\{\Re\zeta>0\}$. On the pseudoconvex open set
\[
 \{(z,\zeta)\in B\times\Delta:u(z)<-R,\ g(z)+R\Re\zeta<0\}
\]
the Ohsawa--Takegoshi theorem \cite{OT87} gives a holomorphic extension $f_R$ of the constant $1$ on the fiber over $\zeta_0$, with squared $L^2$ norm at most $C_\Delta|D_{R,\Re\zeta_0}|$. The submean inequality for $\log|f_R(0,\zeta)|^2$, Jensen's inequality applied to $|f_R(0,\zeta)|^2e^{-2(R+2)\Phi_u(\Re\zeta)}$ and the preceding estimate on the fibers give
\[
 \exp\left(-\frac{2(R+2)}{|\Delta|}\int_\Delta\Phi_u(\Re\zeta)\,dV_2(\zeta)\right)
 \leq C_\Delta R\,|D_{R,\Re\zeta_0}|.
\]
For $0<c<\Phi_u(\Re\zeta_0)$ we have $|D_{R,\Re\zeta_0}|=O_c(e^{-2cR})$ by local integrability of $e^{-2c\max(u,g/\Re\zeta_0)}$. Taking logarithms, dividing by $2R$ and letting $R\to\infty$, then $c\uparrow\Phi_u(\Re\zeta_0)$, we obtain the submean inequality for $\Phi_u(\Re\zeta)$. Thus $\Phi_u$ is convex on $(0,\infty)$.

For $0<r\leq1/e_1(u)$, \eqref{eq:sharp-cutoff} gives $0\leq\Phi_u(r)-\Phi_u(0)\leq(n-1)r$, so $\Phi_u$ is continuous at zero. Since $\Phi_u(r)\geq nr$ with equality for $r\geq1/e_1(u)$, \eqref{eq:rec-dual} gives
\[
 c_t(u)=\inf_{r>0}\{\Phi_u(r)+tr\}\qquad(-n\leq t\leq0),
\]
including $t=-n$. At $1/s$ the nondecreasing convex function $\Phi_u$ has a supporting slope $-t\in[0,n]$. For this $t$ the infimum is attained at $1/s$, which proves \eqref{eq:rec-dual-converse}.
\end{proof}

\begin{proposition}\label{prop:two-radial-levels}
\setlength{\abovedisplayskip}{5pt plus 1pt minus 2pt}
\setlength{\belowdisplayskip}{5pt plus 1pt minus 2pt}
\setlength{\belowdisplayshortskip}{4pt plus 1pt minus 2pt}
Let $u$ be a psh germ with $e_1(u)>0$. For $-n<t\leq0$ and $r>0$ we have
\[
 c_t(\max(u,g/r))=\int_{-n}^t\max\{c'_s(u),r\}\,ds .
\]
Thus $r\mapsto c_t(\max(u,g/r))$ extends to a continuous nondecreasing convex function on $[0,\infty)$ with value $c_t(u)$ at zero. For $m=1,2,\ldots$ we have
\[
 2c_t(\max(u,2mg))-c_t(\max(u,mg))\uparrow c_t(u)
 \qquad(m\to\infty)
\]
uniformly for $-n<t\leq0$. Equality holds at $m$ if and only if the extension is affine on $[0,1/m]$. The error is given by
\[
 c_t(u)-2c_t(\max(u,2mg))+c_t(\max(u,mg))
 =\int_{-n}^t\min\left\{c'_s(u),\left(\frac1m-c'_s(u)\right)_+\right\}\,ds .
\]
It is nondecreasing in $t$ and is $o(1/m)$ uniformly in $t$ for fixed $u$. For $m\geq e_1(u)$ its sharp upper bound is \mbox{$(n-1+t)_+/(2m)$}.
\end{proposition}
\begin{proof}
By concavity and \eqref{eq:initial-threshold-linear}, $s\mapsto c_s(u)$ is Lipschitz on $[-n,0]$. Since $c'_s(u)$ is nonincreasing where defined, \eqref{eq:rec-dual-converse} gives, for $p>0$,
\[
 \Phi_u(p)=c_0(\max(u,g/p))=\max_{-n\leq s\leq0}\{c_s(u)-sp\}
 =np+\int_{-n}^0(c'_s(u)-p)_+\,ds .
\]
Since $\max(u,g/r,g/p)=\max(u,g/\max(r,p))$ and $t\leq0$, the infimum in \eqref{eq:rec-dual} for $\max(u,g/r)$ may be taken over $p\geq r$. Thus
\[
 c_t(\max(u,g/r))=\inf_{p\geq r}\{\Phi_u(p)+tp\}.
\]
For $p\geq r$ we have
\[
 \Phi_u(p)+tp=\int_{-n}^t\max\{c'_s(u),p\}\,ds+\int_t^0(c'_s(u)-p)_+\,ds .
\]
At $p=\max\{r,c'_{t,-}(u)\}$ the second integral vanishes and the first is unchanged if we replace $p$ by $r$. This proves the formula.

Taking $r=1/(2m)$ and $r=1/m$ gives the error formula. Its integrand is nonincreasing in $m$, lies in $[0,1/(2m)]$ and, by \eqref{eq:initial-threshold-linear}, vanishes on $(-n,1-n)$ if $m\geq e_1(u)$. Since the error is largest at $t=0$ and the integrand multiplied by $m$ tends to zero almost everywhere, dominated convergence gives the uniform estimate. Equality at $m$ is equivalent to equality in the midpoint inequality on $[0,1/m]$.

For sharpness take $u=\max(\log|z_1|,2mg)$ and apply Theorem~\ref{thm:sharp-cutoff} to $\log|z_1|$ at the levels $m$ and $2m$.
\end{proof}

\begin{corollary}\label{cor:simultaneous-two-levels}
\setlength{\abovedisplayskip}{5pt plus 1pt minus 2pt}
\setlength{\belowdisplayskip}{5pt plus 1pt minus 2pt}
\setlength{\belowdisplayshortskip}{4pt plus 1pt minus 2pt}
Let $u$ be a psh germ with $e_1(u)>0$ and put $t_0=\min\{t\in[-n,0]:c_t(u)=c_0(u)\}$. For a positive integer $m$, the equality
\[
 2c_t(\max(u,2mg))-c_t(\max(u,mg))=c_t(u)
\]
holds for every $-n<t\leq0$ if and only if $1/m\leq c'_{t_0,-}(u)$. It suffices to check equality at $t=0$.

If $u$ has analytic singularities, equality holds for all sufficiently large $m$, simultaneously for $-n<t\leq0$. In particular, if $I\subset\mathcal O$ is a nonzero proper ideal and $u_I=\log|I|$, then
\[
 c_t(u_I)=\max_{m\geq1}
 \big\{2c_t(\max(u_I,2mg))-c_t(\max(u_I,mg))\big\},
 \qquad -n<t\leq0 ,
\]
where $m$ ranges over the positive integers.
\end{corollary}
\begin{proof}
Since $c_0(u)>0$, we have $t_0>-n$. By concavity $c'_{s,-}(u)>0$ on $(-n,t_0)$, decreases to $c'_{t_0,-}(u)$ as $s\uparrow t_0$ and vanishes on $(t_0,0)$. Thus the error in Proposition~\ref{prop:two-radial-levels} vanishes at $t=0$, hence for all $-n<t\leq0$, precisely when $1/m\leq c'_{t_0,-}(u)$. If $\widehat e_n(u)<\infty$, then $t_0=0$, $c'_{0,-}(u)>0$ and \eqref{eq:tangent-cutoff} gives $c_t(\max(u,mg))=c_t(u)$ for $m\geq1/c'_{0,-}(u)$ by comparison.

For analytic singularities it remains to show that $r\mapsto c_0(\max(u,g/r))$ is affine near zero. By homogeneity and invariance under bounded perturbations, it suffices to consider $u=u_I$. Fix a finite set of generators of $I$. We use the two properties of the clipped logarithms in the proof of Theorem~\ref{exm:allreal} with $b=1$ and $\eta=r$, first for rational $0<r<1$.

For a fixed tuple of holomorphic germs the same induction applies. At each step choose the last axis so that every nonzero germ in the tuple vanishing at $0$ has finite order on this axis. By Weierstrass preparation it is the product of a unit and a monic polynomial in the last variable. The units change the clipped logarithms by $O(1/s)$ at scale $s$. The power sums used to recover the root distances are symmetric in each block of roots, hence holomorphic on the base. The induction applies to this finite tuple, with zero germs and units contributing constant limiting logarithms.

The axes, the Weierstrass polynomials and the successive caps can all be chosen independently of $r$. Indeed, the next cap depends only on the preceding cap and the degrees of the polynomials. At each step the radial logarithm does not exceed that on the base. Hence the condition $\beta\geq r$ implies all the preceding radial lower bounds. We obtain a fixed finite family of compact polytopes on which we impose $\beta\geq r$. The two properties are used only for each fixed $r>0$.

With the notation of that proof we have
\[
 c_0(\max(u_I,g/r))=\min\{\mu:\beta\geq r,\ a_j=1\text{ for all }j\}.
\]
The set on the right is nonempty by the first property applied to points with $\|z\|=e^{-s}$, since all generators vanish at $0$. For $0<c$ less than this minimum we have
\[
 \rho\leq\exp\big(c\max(u_I,g/r)\big)
\]
near $0$ outside the origin. Otherwise take a sequence tending to $0$ on which the inequality fails and put $s=-\max(u_I,g/r)$. Then $s\to\infty$ and the first property gives, on a subsequence, $a_j=1$ for all $j$, $\beta\geq r$ and $\mu\leq\liminf(-s^{-1}\log\rho)\leq c$, a contradiction. Since $\rho^{-2\lambda}$ is locally integrable for $0<\lambda<1$, we obtain the lower bound by letting $\lambda\uparrow1$. Conversely, for each admissible parameter the second property gives sets of volume at least $\exp(-2s(\mu+o(1)))$ on which $\max(u_I,g/r)\leq-s+o(s)$. These sets shrink to $0$ since $r>0$. Integrating over them gives the reverse inequality.

Intersect each polytope with the equations $a_j=1$ for all $j$ and project onto the $(\beta,\mu)$-plane. The minimum of $\mu$ subject to $\beta\geq r$ is attained at a vertex or where $\beta=r$ meets an edge. Thus there are only finitely many affine functions of $r$, each on an interval of feasibility. For all sufficiently small positive rational $r$ the minimum is given by one of them. Continuity gives the assertion.
\end{proof}

\subsection{Comparison and the logarithmic remainder}\label{rec:pair-sec}

For a sequence $(A_j)_{j=0}^n$ we denote by $[A_j]_x$ its linear interpolation on $[0,n]$. Thus $[A_j]_k=A_k$ and $[A_j]_x=A_k+(x-k)(A_{k+1}-A_k)$ for $k<x<k+1$.

\begin{theorem}\label{th:pair}
Let $u\leq v+O(1)$, $e_1(v)>0$, $\widehat e_n(u)<\infty$ and $-n<t\leq0$. For $1\leq j\leq n$ let $d\zeta_j(r)=r\,d\sigma_{j-1}^u(r)$ as in \eqref{br:laws}. By \eqref{eq:scalar-rows}, $\zeta_j$ has mass $\widehat e_j(u)$. Put $A_0=0$ and
\[
 A_j=\frac{b\bigl(\widehat e_j(v)/\widehat e_j(u)\bigr)}{\widehat e_j(u)}
       \int_0^\infty\bigl(\zeta_j((0,s])-\widehat e_j(v)\bigr)_+\frac{ds}{s^2},
\]
where $b$ is defined before Lemma~\ref{br:num}. Then
\begin{equation}\label{eq:ordered-rec}
 c_t(v)\geq Q_t(u)+[A_j]_{n+t} .
\end{equation}
In particular, if $u\geq a_\infty g-O(1)$ for some $0<a_\infty<\infty$, then
\begin{equation}\label{eq:pair}
 c_t(v)\geq Q_t(u)+\frac1{a_\infty}
        \left[\log\frac{e_j(u)}{e_j(v)}\right]_{n+t} .
\end{equation}
\end{theorem}
\begin{proof}
First suppose that $u\geq a_\infty g-O(1)$. Then both $u$ and $v$ have two-sided logarithmic bounds. We choose the sets of Lemma~\ref{sl:levels} for $v$ with $q=1$. On the same sets $u\leq-R+O(1)$. By Proposition~\ref{br:prop} for $v$ we have $V_j\leq e_j(v)$. We use the notation of the proof of Proposition~\ref{br:divthm} for $u$ on these sets. By Lemma~\ref{br:jac}, $D\geq\sum_{h=1}^n r_h$ and $r_h\geq\alpha$. Hence
\[
 D+(j-n)\alpha\geq\sum_{h=1}^j r_h\qquad(0\leq j\leq n),
\]
where the empty sum is zero. Linear interpolation at $n+t$ gives
\begin{equation}\label{rec:interpolate}
 c_t(v)=D+t\alpha\geq \left[\sum_{h=1}^j r_h\right]_{n+t}
                    =Q_t(u)+[D_j]_{n+t} .
\end{equation}
Since
\[
\rho_j=\frac{V_j}{e_j(u)}\leq\frac{e_j(v)}{e_j(u)},\qquad
(\zeta_j-\xi_j)((0,s])\geq\big(\zeta_j((0,s])-e_j(v)\big)_+,
\]
by integration of the distribution function and monotonicity of $b$, we have
\[
\begin{aligned}
D_j&\geq\frac{b(\rho_j)\theta_j}{\beta_j}\\
&=\frac{b(\rho_j)}{e_j(u)}\int_{[e_1(u),a_\infty]}\frac{d(\zeta_j-\xi_j)(r)}{r}\geq A_j.
\end{aligned}
\]
This proves \eqref{eq:ordered-rec} in this case. Since $\zeta_j((0,s])=e_j(u)$ for $s\geq a_\infty$, keeping only this range in the integral defining $A_j$ gives
\[
 A_j\geq\frac{b(e_j(v)/e_j(u))}{a_\infty}
 \left(1-\frac{e_j(v)}{e_j(u)}\right)
 =\frac1{a_\infty}\log\frac{e_j(u)}{e_j(v)} .
\]
Interpolation gives \eqref{eq:pair}.

For arbitrary $u,v$, apply \eqref{eq:ordered-rec} to $\max(u,kg)$ and $\max(v,kg)$. By \eqref{eq:local-slope-measure}, replacing $u$ by $\max(u,kg)$ does not change $\zeta_j((0,s])$ for $k>\max\{s,e_1(u)\}$. By definition $e_j(\max(u,kg))\to\widehat e_j(u)$ and likewise for $v$. The weak convergence in the proof of Proposition~\ref{prop:row-compat} gives $\kappa_h(\max(u,kg))\to\kappa_h(u)$. Now \eqref{eq:ordered-rec} follows from \eqref{p7:cutoff-threshold-limit} and Fatou's lemma.
\end{proof}

\begin{corollary}\label{id:incl}
Let $I,J$ be $\m$-primary ideals with $I^\ell\subseteq J$ for an integer $\ell\geq1$. Suppose $u_I\geq ag-O(1)$ for $a>0$. Then
\[
 \ell\,c_0(u_J)\geq Q_0(u_I)+\frac1{a}\log\frac{\ell^n e_n(I)}{e_n(J)} .
\]
For each positive integer $a$ the coefficient $1/a$ is optimal.
\end{corollary}
\begin{proof}
Apply \eqref{eq:pair} to $u_I$ and $u_J/\ell$ and use Section~\ref{sec:comparison-algebra}. For fixed $a$ take $I=\m^a$ and $J=\m^{\ell a-1}$ with $\ell a>1$. Then
\[
 \frac{\ell\,c_0(u_J)-Q_0(u_I)}{\log(\ell^ne_n(I)/e_n(J))}
 =\frac{1}{a(\ell a-1)\log(\ell a/(\ell a-1))}\longrightarrow\frac1a
 \qquad(\ell\to\infty).
\]
\end{proof}

\subsection{Increasing rearrangement and radial cutoffs}\label{rec:rearr}

Let $u$ be any psh germ with $d=e_1(u)>0$. For $0\leq h<n$ and $s\geq d$, $\sigma_h^{\max(u,sg)}$ is supported on $[d,s]$. Thus for $d\leq q<+\infty$, \eqref{eq:local-slope-measure} gives
\[
\frac{\sigma_h^{\max(u,sg)}([d,q])}{e_h(\max(u,sg))}
=\begin{cases}
1 & \text{if } s\leq q,\\[2mm]
\dfrac{\sigma_h^u([d,q])}{e_h(\max(u,sg))} & \text{if } s>q.
\end{cases}
\]
These distribution functions decrease in $s$ to $\sigma_h^u([d,q])/\widehat e_h(u)$ if $\widehat e_h(u)<+\infty$ and to zero otherwise. Assigning the remaining mass to $+\infty$, we obtain a probability measure $\nu_h$ on $[d,+\infty]$ to which the normalized measures converge weakly. Put
\[
\mu_u=\sum_{h=0}^{n-1}\nu_h,\qquad
r_u(x)=\inf\{s\geq d:\mu_u([d,s])\geq x\},\quad 0<x\leq n,
\]
where $\inf\varnothing=+\infty$. For $0\leq h<n$ and $-n<t\leq0$ put
\[
\kappa_h(u)=\int_{[d,+\infty]}\frac{d\nu_h(r)}{r},\qquad
Q_t(u)=\sum_{j=0}^{n-1}\min(1,(n+t-j)_+)\,\kappa_j(u),
\]
with the convention $1/(+\infty)=0$. If $\widehat e_n(u)<+\infty$, then by Proposition~\ref{prop:row-compat} we have $\nu_h=\sigma_h^u/\widehat e_h(u)$. Hence $\mu_u=\mu_F$, where $F(s)=\widehat e_s(u)$ for $0<s<n$.

Let $0\leq x\leq n$. For $0\leq\nu\leq\mu_u$ of mass $x$ we have $\nu([d,q])\leq\min\{x,\mu_u([d,q])\}$ for every finite $q\geq d$. Taking mass $x$ from the smallest radii, with a fraction of the endpoint atom if necessary, gives equality for all $q$. Since $1/r=\int_r^\infty dq/q^2$ and $r_u(y)\leq q$ if and only if $y\leq\mu_u([d,q])$, Tonelli's theorem gives
\begin{align}
 \mathcal R_u(x)
 &=\max\left\{\int_{[d,+\infty]}\frac{d\nu(r)}{r}:\;
      0\leq\nu\leq\mu_u,\quad\int_{[d,+\infty]}d\nu(r)=x\right\}\nonumber\\
 &=\int_0^x\frac{dy}{r_u(y)}\nonumber\\
 &=\int_d^\infty\min\{x,\mu_u([d,q])\}\,\frac{dq}{q^2} .
 \label{eq:rearr}
\end{align}
Integrating the distribution function at level $s$ against $dq/q^2$ on $[d,+\infty)$ gives
\begin{equation}\label{eq:qcut}
\kappa_h(\max(u,sg))=\frac1s+\int_d^s\frac{\sigma_h^u([d,q])}{e_h(\max(u,sg))}\,\frac{dq}{q^2} .
\end{equation}
By monotonicity of the distribution functions, \eqref{eq:rearr} and dominated convergence, we have
\[
\kappa_h(\max(u,sg))\downarrow \kappa_h(u),\qquad
\mathcal R_{\max(u,sg)}(x)\downarrow\mathcal R_u(x)
\]
as $s\to+\infty$.

\begin{theorem}\label{th:p7}
Let $u$ be a psh germ with $e_1(u)>0$. For $-n<t\leq0$ we have
\begin{equation}\label{eq:p7}
 c_t(u)\geq\inf_{s\geq e_1(u)}\{Q_0(\max(u,sg))+t/s\}
 \geq\mathcal R_u(n+t)\geq Q_t(u).
\end{equation}
\end{theorem}
\begin{proof}
The first inequality follows from \eqref{eq:rec-dual} and \eqref{eq:pair} at weight zero with both germs equal to $\max(u,sg)$. Put $x=n+t$. Fix $s\geq d$. For $d\leq q<s$ we have $\nu_h([d,q])\leq\sigma_h^u([d,q])/e_h(\max(u,sg))$. Splitting the last integral in \eqref{eq:rearr} at $s$ and using \eqref{eq:qcut}, we get
\begin{equation}\label{rec:hinge-cut}
\begin{aligned}
 \mathcal R_u(x)&\leq\frac xs+\int_d^s\mu_u([d,q])\,\frac{dq}{q^2}\\
 &\leq\frac xs+\sum_{h<n}\left(\kappa_h(\max(u,sg))-\frac1s\right)
 =Q_0(\max(u,sg))+t/s .
\end{aligned}
\end{equation}
By monotonicity and right continuity of the distribution function, equality in the first inequality of \eqref{rec:hinge-cut} holds precisely when $\mu_u([d,s))\leq x\leq\mu_u([d,s])$.
For the last inequality of \eqref{eq:p7} take $\nu=\sum_{h<n}\min(1,(x-h)_+)\nu_h$ in \eqref{eq:rearr}.
\end{proof}

\subsection{Strict inequalities for prescribed masses}\label{rec:strict}

Fix a realizable function $F$ on $(0,n)$ with $d=F(1)>0$ and let $u$ be any realization. Then $e_j(\max(u,sg))$ and $\sigma_j^{\max(u,sg)}$ are determined by $F$, by Corollary~\ref{gap:rec} and \eqref{eq:local-cap-measures}. For $s\geq d$, $1\leq j\leq n$, put
\[
 \beta_j(s)=\frac{e_j(\max(u,sg))}{e_{j-1}(\max(u,sg))},\qquad
 \eta_j(s)=\kappa_{j-1}(\max(u,sg))-1/\beta_j(s).
\]
By Jensen's inequality $\eta_j(s)\geq0$, with equality precisely when $\sigma_{j-1}^{\max(u,sg)}$ is a point mass. We define $\Gamma_0(s)=0$ and
\[
 \Gamma_j(s)=\min\left\{
 \frac{d\max\{\eta_j(s),\Gamma_{j-1}(s)\}}{8s},
 \frac{d^2\max\{\eta_j(s),\Gamma_{j-1}(s)\}^2}{32\beta_j(s)}
 \right\}.
\]

\begin{proposition}\label{rec:effective}
For $0<x\leq n$ and $s\geq d$ we have
\begin{equation}\label{rec:gap}
 c_{x-n}(\max(u,sg))\geq Q_{x-n}(\max(u,sg))+[\Gamma_j(s)]_x .
\end{equation}
For $0<x<n$ we have
\[
 c_{*,x-n}(F)\geq\inf_{s\geq d}
          \left(Q_0(\max(u,sg))+\Gamma_n(s)-\frac{n-x}{s}\right)\geq\mathcal R_F(x).
\]
The second inequality in the last display is strict if and only if at least one representing measure of $\max(u,r_u(x)g)$ is not concentrated at a point.
\end{proposition}
\begin{proof}
Fix $s\geq d$ and apply \eqref{rec:interpolate} with both germs equal to $\max(u,sg)$. We prove $D_j\geq\Gamma_j(s)$ by induction, omitting $s$ in the notation. For $j=1$ both $\eta_1$ and $\Gamma_1$ vanish. For $j>1$ the proof of Proposition~\ref{br:divthm} gives
\[
 1-\rho_j\leq sD_j,\qquad (\rho_j-\rho_{j-1})_+^2\leq 2\beta_j D_j,\qquad
 \theta_{j-1}/\beta_{j-1}\leq (1-\rho_{j-1})/d .
\]
Indeed, for $\rho_{j-1}\leq\rho_j$ use $b(\rho_{j-1})-1\geq(1-\rho_{j-1})/2$ and $\beta_j\kappa_{j-1}-\rho_{j-1}/\rho_j\geq \rho_j-\rho_{j-1}$ in the induction step. The last estimate follows by integrating $1/r$ against $\zeta_{j-1}-\xi_{j-1}$ on $[d,s]$.

By \eqref{br:step}, $d(\kappa_{j-1}-r_j)\leq1-\rho_{j-1}$. Thus $dD_{j-1}\leq dD_j+1-\rho_{j-1}$. Since $\rho_jr_j=\rho_{j-1}/\beta_j\leq1/\beta_j$ and $d\kappa_{j-1}\leq1$, we have
\[
\begin{aligned}
 d\eta_j&\leq\rho_j d(\kappa_{j-1}-r_j)+(1-\rho_j)d\kappa_{j-1}\\
 &\leq (1-\rho_{j-1})+(1-\rho_j).
\end{aligned}
\]
Using $d\leq s$ and the induction hypothesis, we get
\[
\begin{aligned}
 d\max\{\eta_j,\Gamma_{j-1}\}&\leq d\max\{\eta_j,D_{j-1}\}\\
 &\leq2sD_j+\sqrt{2\beta_jD_j}
 \leq\max\{8sD_j,\sqrt{32\beta_jD_j}\}.
\end{aligned}
\]
Hence $D_j\geq\Gamma_j$, proving \eqref{rec:gap}. Taking $x=n$ in \eqref{rec:gap} and using \eqref{eq:rec-dual} and \eqref{rec:hinge-cut} gives the two bounds for the infimum.

For $0<x<n$ put $s_0=r_u(x)<\infty$. By the recursion and Jensen's inequality, $\Gamma_n(s)=0$ precisely when all the representing measures at level $s$ are point masses. Their support points are then nondecreasing by Theorem~\ref{thm:intro-measures}. On passing to another level, the measures supported strictly below both levels are unchanged. Indeed, by \eqref{eq:local-cap-measures} the measures agree below the smaller level. Starting with mass one at order zero, the first moment of each unchanged measure gives the total mass of the next.

If the infimum equals $\mathcal R_F(x)$, it is attained at a finite $s$. Indeed, the expression under the infimum is continuous by comparison of cutoffs and \eqref{eq:qcut}, and its lower limit at infinity is at least $Q_0(u)=\mathcal R_F(n)>\mathcal R_F(x)$. At such an $s$ we have $\Gamma_n(s)=0$ and equality in \eqref{rec:hinge-cut}, so $s\geq s_0$. At level $s_0$ the point masses below $s_0$ are unchanged and all remaining measures are supported at $s_0$.

Conversely, if the measures at $s_0$ are point masses, then $\Gamma_n(s_0)=0$ and $\mu_u([d,s_0))\leq x\leq\mu_u([d,s_0])$ gives equality in the first inequality of \eqref{rec:hinge-cut}. If $\sigma_h^u([d,s_0))>0$, the measure of order $h$ at $s_0$ is unchanged at every larger level. Hence $\widehat e_h(u)=e_h(\max(u,s_0g))$. Thus for $d\leq q<s_0$ we have $\nu_h([d,q])=\sigma_h^u([d,q])/e_h(\max(u,s_0g))$, also when $\sigma_h^u([d,s_0))=0$. This gives equality in the second inequality of \eqref{rec:hinge-cut}.
\end{proof}

\begin{proof}[Proof of the assertions on prescribed mixed masses in Theorem~\ref{th:reciprocal}]\phantomsection\label{pr:Cprofiles}%
The lower bounds follow from \eqref{eq:p7}. Let $x=n+t$, $-n<t\leq0$, and take the common level $a_*$ in \eqref{eq:least-common-cutoff} for $d=F(1)$ and $E=F(n-)$. By Corollary~\ref{rec:bounded} and \eqref{rec:gap}, taking the infimum over all realizations gives
\[
 c_{*,t}(F)\geq Q_t(\max(u,a_*g))+[\Gamma_j(a_*)]_x\geq Q_t(F),
\]
since the cutoff masses and representing measures depend only on $F$ by Corollary~\ref{gap:rec} and Proposition~\ref{prop:row-compat}.
If $c_{*,t}(F)=Q_t(F)$, then $\kappa_j(\max(u,a_*g))=\kappa_j(F)$ for $j<x$ by monotonicity. The corresponding distribution functions are ordered, right continuous and have equal integrals against $dq/q^2$ on $[d,+\infty)$. Hence the normalized measures agree. Moreover, $[\Gamma_j(a_*)]_x=0$ implies $\Gamma_{\lceil x\rceil}(a_*)=0$, since the coefficient of this term is positive. Since $\Gamma_j(a_*)=0$ precisely when $\eta_j(a_*)=\Gamma_{j-1}(a_*)=0$, we obtain $\eta_j(a_*)=0$ for $1\leq j\leq\lceil x\rceil$. The equality condition in Jensen's inequality now shows that $\sigma_j$ is concentrated at a point for every $j<x$. Conversely, if all $\sigma_j$ are point masses, their support points are nondecreasing by the tail inequality of Theorem~\ref{thm:intro-measures}. The corresponding diagonal germ realizes $F$ and gives $c_t=Q_t(F)$ for $-n<t\leq0$ by Proposition~\ref{prop:diagonal} and Corollary~\ref{cor:diagonal-inverse}.

We write $\sigma_j=F(j)\delta_{a_{j+1}}$, $0\leq j<n$, in this last case. For every realization $u$, Proposition~\ref{prop:finite-support} gives $e_n(\max(u,a_ng))=F(n-)=\widehat e_n(u)$. Since $u\leq \max(u,a_ng)$, we have $d_{\widehat M}(u,\max(u,a_ng))=0$. For $t>0$, Theorem~\ref{thm:metric-threshold} and $\max(u,a_ng)\geq a_n g$ give
\[
 c_t(u)=c_t(\max(u,a_ng))\geq c_0(\max(u,a_ng))+t/a_n
       =c_0(u)+t/a_n\geq Q_0(F)+t/a_n.
\]
By \eqref{eq:diagonal-inverse} the same diagonal germ attains equality.
\end{proof}

\begin{corollary}\label{rec:positive}
Let $F$ be a realizable function on $(0,n)$, $d=F(1)>0$ and $E=F(n-)$. For $t>0$ we have
\[
 c_{*,t}(F)\geq c_{*,0}(F)+\Delta_{d,E}(n,n+t)
             \geq Q_0(F)+\Delta_{d,E}(n,n+t).
\]
Equality between the first and last terms holds if and only if $E=d^n$.
\end{corollary}
\begin{proof}
Every realization $u$ has $\widehat e_n(u)=E$. We apply Theorems~\ref{thm:sharp-increments} and~\ref{th:reciprocal}. If some $\sigma_j$ is not concentrated at a point, the second inequality is strict. Otherwise write $\sigma_j=F(j)\delta_{a_{j+1}}$. If $E>d^n$, then $a_n\leq E/d^{n-1}=B^\sharp(n-1)<B^\sharp(n)$. Hence
\[
 \Delta_{d,E}(n,n+t)\leq t/B^\sharp(n)<t/a_n
 =c_{*,t}(F)-Q_0(F)
\]
by Theorem~\ref{th:reciprocal}. For $E=d^n$, log-convexity and Theorem~\ref{thm:intro-measures} give $F(s)=d^s$ and $\sigma_j=d^j\delta_d$. In this case $\Delta_{d,E}(n,n+t)=t/d$ and equality follows.
\end{proof}

The hypothesis $F(n-1)=d^{n-1}$ in the last assertion of Corollary~\ref{cor:last-stability} cannot be omitted. In dimension three $u=\max(\log|z_1|,2g)$ agrees up to a bounded term with the diagonal germ of exponents $(1,2,2)$. By Theorem~\ref{th:reciprocal} it minimizes $c_t$ for every $t>-3$ among realizations of its profile $F$. However, $F(2)=2>d^2=1$ and \eqref{eq:diagonal-inverse} gives
\[
 I_3(u)=8\int_2^\infty\left(\frac{\tau+1}{2}\right)^{-3}\,d\tau
 =\frac{32}{9}<4=F(3-).
\]

\subsection{Equality for a germ}\label{rec:geometry}

\begin{lemma}\label{rec:parameters}
If $\sum_{h=1}^n r_h=D$, there are local polynomial coordinates $z_1,\ldots,z_n$ such that
\[
 \lambda(P)=\ord_{z,\Delta}P
 \qquad(0\ne P\in\C[z_1,\ldots,z_n]),\qquad
 \Delta=(\Delta_1,\ldots,\Delta_n).
\]
\end{lemma}
\begin{proof}
Since $\sum_{h=1}^n r_h=D=\sum_{\ell=1}^n\Delta_\ell$, Lemma~\ref{br:jac} gives
\[
 r_{n-\ell+1}=\Delta_\ell,\qquad
 \lim_{s\to\infty}\frac{\ell!H_\ell(s)}{s^\ell}
 =\frac1{\Delta_1\cdots\Delta_\ell}\qquad(1\leq\ell\leq n).
\]
For $\ell=1$ take $z_1=x_1$, since $\lambda(x_1)=\alpha=\Delta_1$. Suppose that we have obtained $z_1,\ldots,z_{\ell-1}$ by triangular polynomial changes. Starting with $z_\ell=x_\ell$, we may add to $z_\ell$ any polynomial in $z_1,\ldots,z_{\ell-1}$ vanishing at $0$. This preserves the polynomial ring and $\partial/\partial z_\ell=\partial/\partial x_\ell$. By \eqref{sl:size} and \eqref{sl:derivative} we have $\alpha\leq a=\lambda(z_\ell)\leq\Delta_\ell$.

\smallskip
\noindent\emph{Step 1.} Give $z_1,\ldots,z_\ell$ the weights $\Delta_1,\ldots,\Delta_{\ell-1},a$ and denote by $\mathrm{wt}(P)$ the least weight of a monomial in $P\ne0$. By multiplicativity, $\lambda(P)\geq\mathrm{wt}(P)$. Equality holds if the part of least weight has rate equal to its weight, since the remaining terms have strictly larger rate. If every nonzero weighted homogeneous polynomial has rate equal to its weight, $H_\ell(s)$ counts the monomials of weight less than $s$. Replacing lattice points by unit cubes changes the bound on the weight by at most the sum of the weights. Thus
\[
 \lim_{s\to\infty}\frac{\ell!H_\ell(s)}{s^\ell}
 =\frac1{a\Delta_1\cdots\Delta_{\ell-1}},
\]
and $a=\Delta_\ell$.

Otherwise choose a nonzero weighted homogeneous polynomial $P_0$ of least weight $b$ such that $\lambda(P_0)>b$. This is possible since only finitely many monomials have weight below any fixed bound. By induction $P_0$ depends on $z_\ell$, so $b\geq a$. Every factor of $P_0$ is weighted homogeneous, since the least and the greatest weights are both additive under multiplication. Hence $P_0$ is irreducible by the minimality of $b$ and the multiplicativity of $\lambda$.

We claim that $P_0$ divides every nonzero weighted homogeneous polynomial $H$ with $\lambda(H)>\mathrm{wt}(H)$. Otherwise, by Gauss' lemma, $P_0$ and $H$ are relatively prime in $\C(z_1,\ldots,z_{\ell-1})[z_\ell]$. Clearing denominators in B\'ezout's identity, we get
\[
 0\ne A P_0+B H\in\C[z_1,\ldots,z_{\ell-1}]
\]
for some polynomials $A,B$. Decomposing $A,B$ into weighted homogeneous parts, we see that each nonzero weighted homogeneous part of $A P_0+B H$ has rate strictly greater than its weight. This contradicts the induction hypothesis.

For $P\ne0$ let $H$ be its part of least weight and $m$ the largest integer such that $P_0^m$ divides $H$. By Leibniz' rule,
\[
 \frac{\partial^m H}{\partial z_\ell^m}\equiv m!\left(\frac{\partial P_0}{\partial z_\ell}\right)^m\frac{H}{P_0^m}
                          \not\equiv0\pmod{P_0}.
\]
Indeed, $P_0$ divides neither $\partial P_0/\partial z_\ell$ nor $H/P_0^m$. By the claim, $\partial^m H/\partial z_\ell^m$ has rate $\mathrm{wt}(P)-ma$. The other nonzero weighted homogeneous parts of $\partial^m P/\partial z_\ell^m$ have larger weight. Applying \eqref{sl:derivative} $m$ times gives
\begin{equation}\label{rec:initial}
 \lambda(P)\leq\mathrm{wt}(P)+m(\Delta_\ell-a).
\end{equation}
If $a=\Delta_\ell$, the assertion follows.

\smallskip
\noindent\emph{Step 2.} Suppose $a<\Delta_\ell$. Choose weighted homogeneous representatives $B$ of a homogeneous basis of $\C[z_1,\ldots,z_\ell]/(P_0)$. Then the products $P_0^m B$, $m\geq0$, form a basis of $\C[z_1,\ldots,z_\ell]$. Indeed, subtracting a linear combination of the representatives from a weighted homogeneous polynomial and dividing the difference by $P_0$ lowers the weight by $b$. Induction on the weight gives the spanning property. In a relation, divide by the smallest power of $P_0$ occurring and reduce modulo $P_0$ to obtain independence.

For $s>0$ the products satisfying
\[
 \mathrm{wt}(B)+m(b+\Delta_\ell-a)<s
\]
are linearly independent modulo the polynomials of rate at least $s$. In a nonzero linear combination let $H$ be the part of least weight and $m$ the smallest exponent of $P_0$ occurring in $H$. Modulo $P_0$, $H/P_0^m$ is a nonzero linear combination of distinct basis elements. Hence \eqref{rec:initial} gives a rate strictly less than $s$ for the combination.

For each $B$ there are at least $(s-\mathrm{wt}(B))_+/(b+\Delta_\ell-a)$ such integers $m\geq0$. On the other hand, $\mathrm{wt}(P_0^mB)<s-b$ means that $(m+1)b<s-\mathrm{wt}(B)$, which holds for at most $(s-\mathrm{wt}(B))_+/b$ integers $m\geq0$. Summing over $B$ and using the homogeneity of the basis, we get
\[
 H_\ell(s)\geq\frac{b}{b+\Delta_\ell-a}
 \#\big\{z^\gamma:\mathrm{wt}(z^\gamma)<s-b\big\}.
\]
Multiply by $\ell!/s^\ell$ and let $s\to\infty$. Counting monomials as in Step~1 gives
\[
 \frac1{\Delta_\ell}\geq\frac{b}{a(b+\Delta_\ell-a)}.
\]
Thus $(b-a)(\Delta_\ell-a)\leq0$. Since $b\geq a$ and $a<\Delta_\ell$, we have $b=a$.

\smallskip
\noindent\emph{Step 3.} Since $P_0$ depends on $z_\ell$ and has weight $a$, we may scale it so that $P_0-z_\ell$ depends only on $z_1,\ldots,z_{\ell-1}$. This difference is nonzero since $\lambda(P_0)>a=\lambda(z_\ell)$. Replacing $z_\ell$ by $P_0$ strictly increases $a$ and preserves $a\leq\Delta_\ell$. Before each replacement $a$ is the weight of a monomial in $P_0-z_\ell$. Only finitely many such weights lie below $\Delta_\ell$. Thus Step~1 gives the assertion after finitely many changes.
\end{proof}

\begin{proof}[Proof of the equality assertion for a germ in Theorem~\ref{th:reciprocal}]\phantomsection\label{pr:Cgerm}%
\leavevmode\\*
Suppose first that $u$ has two-sided logarithmic bounds and $c_0(u)=Q_0(u)$. We use Lemma~\ref{sl:levels} with $v=u$, $q=1$, $t=0$. By \eqref{eq:partial},
\[
 c_0(u)=D\geq\sum_{h=1}^nr_h\geq Q_0(u)+{a_\infty}^{-1}\log(e_n(u)/V_n).
\]
Thus $V_n=e_n(u)$ and $\sum_h r_h=D$. In the coordinates of Lemma~\ref{rec:parameters}, every monomial of $\mathbf f_{N-D}$ has weight at least $N-D$, since the inverse change of coordinates is polynomial and each component has rate at least $N-D$. By \eqref{sl:ot} and Section~\ref{sec:directional-example},
\[
 \nu_{z,\Delta}(u)\geq 1-D/N\qquad(N\in\mathbb N,\ N>D).
\]
Letting $N\to\infty$ gives $\nu_{z,\Delta}(u)\geq1$. The supremum of $u$ on the polydisc $|z_i|\leq e^{-\Delta_i T}$ is convex in $T$ and hence is at most $-T+O(1)$. Hence
\[
 u\leq\max_i\frac{\log|z_i|}{\Delta_i}+O(1),\qquad
 \prod_{i=1}^n\frac1{\Delta_i}=V_n=e_n(u).
\]

For arbitrary $u$ of finite regularized mass, Corollary~\ref{rec:bounded} and equality give $c_0(\max(u,a_*g))=Q_0(\max(u,a_*g))=Q_0(u)$ at the level \eqref{eq:least-common-cutoff} for $d=e_1(u)$ and $E=\widehat e_n(u)$. By the preceding comparison of the distribution functions, all normalized representing measures of $\max(u,a_*g)$ and $u$ agree. Starting with mass one at order zero, successive first moments give $e_n(\max(u,a_*g))=\widehat e_n(u)$. Apply the preceding case to $\max(u,a_*g)$ and use $u\leq \max(u,a_*g)$.

Conversely put $\psi=\max_i a_i\log|z_i|$ and assume the stated domination and mass identity. For $s\geq\max_i a_i$ we have $\max(u,sg)\leq\psi+O(1)$ and $e_n(\psi)\leq e_n(\max(u,sg))\leq\widehat e_n(u)=e_n(\psi)$. Thus $d_{\widehat M}(\max(u,sg),\psi)=0$. By Corollary~\ref{metric:mixed-tests} and Proposition~\ref{prop:row-compat} the measures of $u$ and $\psi$ agree. Now $Q_t(u)\leq c_t(u)\leq c_t(\psi)=Q_t(u)$ for $-n<t\leq0$ by \eqref{eq:p7} and the diagonal formula.
\end{proof}

\begin{corollary}\label{rec:integral-closure}
Let $I$ be an $\m$-primary ideal. Then $c_0(u_I)=Q_0(u_I)$ if and only if in some local holomorphic coordinates we have
\[
 \overline I=\overline{(z_1^{d_1},\ldots,z_n^{d_n})}
\]
for positive integers $d_1,\ldots,d_n$. Here the bar denotes integral closure.
\end{corollary}
\begin{proof}
By the monic equation criterion in Section~\ref{sec:comparison-algebra} (cf.\ \cite[Theorem~2.1]{LT08}), it suffices to prove that equality implies $u_I=\max_i d_i\log|z_i|+O(1)$. In the coordinates of Theorem~\ref{th:reciprocal} we have
\[
 \psi=\max_i a_i\log|z_i|,\qquad u_I\leq\psi+O(1),\qquad
 e_n(I)=\prod_i a_i=e_n(\psi).
\]
Thus $d_{\widehat M}(u_I,\psi)=0$. For every integer $m\geq1$ and every $i$ we have
\[
 z_i^{\lceil(m+n+2)a_i\rceil}\in\mathcal J((m+n+2)\psi)_0
 \subset\mathcal J((m+n+1)u_I)_0\subset I^m.
\]
Indeed, the modulus of this monomial is at most $e^{(m+n+2)\psi}$ near $0$. The inclusions follow from Corollary~\ref{cor:metric-ideals} and Skoda's division theorem as in Section~\ref{sec:comparison-algebra}.

Let $f$ be a tuple of generators of $I$. By Cauchy's inequalities on $|z_j|\leq h^{1/a_j}$ and the bound $u_I\leq\psi+O(1)$, every monomial $z^\gamma$ of $f$ has weight $\sum_j\gamma_j/a_j\geq1$. Let $P$ be the part of weight one. Only finitely many monomials have weight at most two. Thus by absolute convergence of the Taylor series, for some $\varepsilon>0$ we have
\[
 f\big((h^{1/a_j}w_j)_j\big)=hP(w)+O(h^{1+\varepsilon})
 \qquad(h\downarrow0)
\]
uniformly for $\max_j|w_j|=1$. If $P(w)=0$ at such a point, choose $i$ with $|w_i|=1$. Since $z_i^{\lceil(m+n+2)a_i\rceil}\in I^m$, we obtain
\[
 h^{\lceil(m+n+2)a_i\rceil/a_i}=O\big(h^{m(1+\varepsilon)}\big),
\]
which is impossible for $m\varepsilon>n+2+1/a_i$. Hence $\|P\|$ has a positive minimum on $\max_j|w_j|=1$. Taking $h=\max_j|z_j|^{a_j}$ gives $u_I=\psi+O(1)$. Restriction to the $i$th axis shows that $a_i$ is the order of $I$ on this axis, hence a positive integer. The converse follows from the same criterion and the diagonal formula.
\end{proof}

\begin{proof}[Another proof of Corollary~\ref{cor:dp-ideals}]
We prove the necessity without using Proposition~\ref{br:prop}. For $1\leq j\leq n$, we set
\[
 b_j=c_{j-n}(u_I)-c_{j-1-n}(u_I),\qquad
 \alpha_j=\frac{e_{j-1}(I)}{e_j(I)}.
\]
We have $\alpha_1\geq\cdots\geq \alpha_n>0$ by \cite[Lemma~2.1]{DP14}. Moreover, $b_1\cdots b_j\geq1/e_j(I)$. Indeed, for almost every $j$-dimensional subspace $H$, by \eqref{eq:sectional-threshold} and Fubini's theorem on the space of flags, we have
\[
 c_{i-j}(u_I|_H)=c_{i-n}(u_I)\qquad(1\leq i\leq j).
\]
Moreover, $e_j(u_I|_H)=e_j(I)$ by \eqref{eq:sigma-moments} and the restriction formula following Proposition~\ref{prop:ideal-measures}, applied with index $j-1$. It suffices to apply the inequality in Section~\ref{sec:integer-product} to $u_I|_H$.

Assume that $c_0(u_I)=\sum_{j=1}^n\alpha_j$ and put $\alpha_{n+1}=0$. By $\log y\leq y-1$ and summation by parts,
\begin{align*}
 0=\sum_{j=1}^n(b_j-\alpha_j)
 &\geq\sum_{j=1}^n\alpha_j\log\frac{b_j}{\alpha_j}\\
 &=\sum_{j=1}^n(\alpha_j-\alpha_{j+1})
     \log\left(e_j(I)\prod_{i=1}^j b_i\right)\geq0 .
\end{align*}
Equality gives $b_j=\alpha_j$ for every $j$. In particular $b_1\cdots b_n=1/e_n(I)$.

We take the stable sequence given by Lemma~\ref{sl:levels} for $u_I$, $q=1$ and $t=0$. Thus $D=c_0(u_I)$. We choose the coordinates preceding Lemma~\ref{sl:slice} so that the last $j$ coordinates also give the sectional threshold $c_{j-n}(u_I)$ for every $j$. Both conditions hold for almost every unitary change of coordinates. We apply Lemma~\ref{lem:fiber-threshold-product} to the sets and the numbers $\Delta_\ell$ in Lemma~\ref{sl:slice}.

If $q\in I^m$, then $|q|\leq C_q e^{-mR}$ on $K_R$ for all sufficiently large $R$. Thus $I^m\cap\mathbb C[z_1,\ldots,z_n]$ is contained in the space of polynomials of rate at least $m$. Hence $H_n(m)\leq\dim_{\mathbb C}(\mathcal O/I^m)$. By the dimension limit in Section~\ref{sec:comparison-algebra}, Lemma~\ref{br:jac} and Lemma~\ref{lem:fiber-threshold-product}, we get
\[
 e_n(I)\geq V_n\geq\frac1{\Delta_1\cdots\Delta_n}
 \geq\frac1{b_1\cdots b_n}=e_n(I).
\]
Since $r_{n-\ell+1}\leq\Delta_\ell$ and the products are equal, $r_{n-\ell+1}=\Delta_\ell$ for every $\ell$. Thus $\sum_j r_j=D$ and Lemma~\ref{rec:parameters} gives coordinates in which $\lambda(P)=\ord_{z,\Delta}P$ for every nonzero polynomial $P$.

Each generator of $I$ has rate at least one. Its Taylor remainder of sufficiently high order has rate greater than one by \eqref{sl:size}. Thus every monomial $z^\beta$ in its Taylor expansion satisfies $\sum_\ell\Delta_\ell\beta_\ell\geq1$. It follows that
\[
 u_I\leq\max_{1\leq \ell\leq n}\frac{\log|z_\ell|}{\Delta_\ell}+O(1),
 \qquad e_n(I)=\frac1{\Delta_1\cdots\Delta_n}.
\]
The proof of Corollary~\ref{rec:integral-closure} now applies with $a_\ell=1/\Delta_\ell$.
\end{proof}

\begin{example}\label{id:equalprofile}

In $\C^2$ take $I=(z_1^2,z_2^3)$ as in Example~\ref{ex:fractional-monomial-masses} and $K=(z_1^3,z_1z_2,z_2^3)$. The two compact edges of the Newton polygon of $K$ have inward normals $(1,2)$ and $(2,1)$. By Section~\ref{sec:facet-formula},
\[
 \sigma_0(I)=\sigma_0(K)=\delta_2,\qquad \sigma_1(I)=\sigma_1(K)=2\delta_3.
\]
Thus the two ideals have the same mixed masses $F(t)$ for $0\leq t\leq2$. Since $z_1z_2\in K$ and $\ord_0 K=2$, we have $c_0(u_K)=1$. By Theorem~\ref{th:reciprocal},
\[
 c_{*,0}(F)=Q_0(F)=c_0(u_I)=\frac56<1=c_0(u_K).
\]
\end{example}

\begin{example}

Put $k=n-1$ and $\sigma_0=\cdots=\sigma_{k-1}=\delta_1$. For the last representing measure consider
\[
 \mu_A=\frac{3\delta_1+\delta_3}{4},\qquad
 \mu_B=\frac{12\delta_{9/8}+\delta_6}{13}.
\]
Both have first moment $3/2$ and reciprocal moment $5/6$. The functions $G_{\mu_A}$ and $G_{\mu_B}$ defined by \eqref{eq:last-profile} give the same masses at integer orders when we use the left limit at $n$, and the same value $Q_0=n-1/6$. However, for $-n<t\leq0$ we have
\[
 c_{*,t}(G_{\mu_A})=n+t,\qquad c_{*,t}(G_{\mu_B})=n+t-\frac{(1+t)_+}{9}.
\]
Indeed, between successive atoms the quotient in \eqref{eq:last-threshold} is a constant plus a constant divided by $a$. For $G_{\mu_A}$, to the right of $1$ the numerator has slope $k\,4^{1/k}>k+1$. For $G_{\mu_B}$, to the left of $9/8$ the quotient is $k+(1+t)/a$, and to the right the numerator has slope $k\,13^{1/k}>k+1$. Comparison at $1$ and $9/8$ proves the assertion. At $t=0$ the two minima differ by $1/9$. Thus the numbers $e_j,\kappa_j$ do not determine $c_{*,0}$.
\end{example}

In the example of de Fernex \cite[Example~3.13]{Ba26}, we have
\[
 I'=K\mathcal O_{\C^3,0}+(z_3^4,z_3z_1^2)\subset\C\{z_1,z_2,z_3\}.
\]
The restriction to a plane $z_3=az_1+bz_2$ is $K=(z_1^3,z_1z_2,z_2^3)$. Its log canonical threshold is one, since it contains $z_1z_2$ and has order two. Hence $c_{-1}(u_{I'})=1$ and $\sigma_1(I')=2\delta_3$ by \eqref{eq:sectional-threshold} and Section~\ref{sec:facet-formula}. The three compact faces of dimension two of the Newton polyhedron of $I'$ have inward normals
\[
 (1,2,1),\quad (8,4,3),\quad (3,5,2),
\]
where the length of each normal is twice the area of the corresponding triangle. The values of the lower support function at these normals are $3,12,8$, respectively. Thus the formula in Section~\ref{sec:facet-formula} gives
\[
 \sigma_2(I')=\delta_3+5\delta_4,\qquad e_3(I')=23.
\]
The generators $z_1z_2,z_3^4$ give $c_0(u_{I'})\geq5/4$ since $\max(|z_1z_2|,|z_3|^4)\geq |z_1z_2|^{4/5}|z_3|^{4/5}$. On $|z_1|,|z_2|<r^2$, $|z_3|<r$ we have $|I'|=O(r^4)$ and volume $\pi^3r^{10}$, giving the reverse bound. Consequently,
\[
 c_0(u_{I'})-c_{-1}(u_{I'})=\frac14<\frac6{23}<\frac{19}{72}=\kappa_2(u_{I'}).
\]
In particular, we cannot estimate each successive difference from below by the corresponding reciprocal moment. In this example $Q_0(u_{I'})=79/72<1+4/23$, the latter being the lower bound for $c_0(u_{I'})$ in \cite[Theorem~1.2]{Ph23}. On the other hand, for $J=(z_1^2,z_1z_2,z_2^4)$ in Example~\ref{ex:fractional-monomial-masses}, we have $Q_0(u_J)=7/8$, whereas the same theorem gives $5/6$.

\subsection{A bound using the masses of all the cutoffs}\label{rec:coupled}

For $0\leq i<j\leq n$ and $s>0$, the coefficients in \eqref{eq:bridge} satisfy
\begin{equation}\label{rec:poly}
 \begin{aligned}
 \MAzero\big(u^{[i]},\max(u,sg)^{[j-i]},g^{[n-j]}\big)
 &=s^{j-i}e_i-\sum_{h=i}^{j-1}s^{j-1-h}C_h^u(s)\\
 &=\sum_{h=i}^j s^{j-h}c_h^{i,j}(s).
 \end{aligned}
\end{equation}
Indeed, starting with $s^{j-i}e_i$, replace the $j-i$ factors $sg$ by $\max(u,sg)$ one at a time. In the term containing $sg-\max(u,sg)$, we may replace all preceding factors $\max(u,sg)$ by $u$ in view of \eqref{mass:blocki}. After $h-i$ replacements the next step subtracts $s^{j-1-h}C_h^u(s)$. By \eqref{gap:rec1},
\[
 C_h^u(s)=s e_h-T_h^u(s)=s\sigma_h((0,s])-\zeta_{h+1}((0,s]).
\]
Collecting powers of $s$ gives the second equality.
For $u=u_I$ and $s=m/N$, $m,N$ positive integers, this also computes the mixed Hilbert--Samuel multiplicity of $i$ copies of $I$, $j-i$ copies of $I^N+\m^m$ and $n-j$ copies of $\m$, after multiplication of \eqref{rec:poly} by $N^{j-i}$ (see \cite{De09,Ph23}).

Let $F$ be a realizable function with $d=F(1)>0$ and put $k=n-1$. Let $S$ be the function defined before Lemma~\ref{lem:last-level}, and let $a_*$ be the level in Corollary~\ref{rec:bounded} with $E=F(n-)$. We compute $c_h^{i,j}$ for $\max(u,a_*g)$, where $u$ is any realization of $F$. By Corollary~\ref{gap:rec}, these coefficients depend only on $F$. For positive numbers $r_1,\ldots,r_n$, put $V_0=1$, $V_j=(\prod_{h=1}^j r_h)^{-1}$ and $a=1/r_n$. We impose the conditions
\begin{equation}\label{rec:weights}
 d\leq a\leq a_*,\qquad r_h\geq1/a,\qquad
 \sum_{h=i}^j \frac{c_h^{i,j}(s)}{V_h}\geq1
               \quad(0\leq i<j\leq n,\ s>0).
\end{equation}
Let $\mathcal L_{\rm gr}(F,t)$ be the infimum of $\sum_{h=1}^n r_h+t/a$ under \eqref{rec:weights}. For $\mathcal L_{\rm cut}(F,t)$ impose in addition
\begin{equation}\label{rec:coupling}
 V_k^{-1}\geq\big(S(a)/a\big)^k .
\end{equation}

\begin{proposition}\label{rec:coupled-bound}
For $-n<t\leq0$ we have
\begin{align*}
 c_{*,t}(F)&\geq\mathcal L_{\rm cut}(F,t)\\
 &\geq\max\left\{\mathcal L_{\rm gr}(F,t),
                 \inf_{d\leq a\leq a_*}\frac{1+t+kS(a)}a\right\},\\
 \mathcal L_{\rm gr}(F,t)&\geq Q_t(\max(u,a_*g))\geq Q_t(F).
\end{align*}
If $F(k)=d^k$, then $\mathcal L_{\rm cut}(F,t)=c_{*,t}(F)$.
\end{proposition}
\begin{proof}
We choose the stable sets of Lemma~\ref{sl:levels} for $\max(u,a_*g)$ and $q=1$. Lemma~\ref{br:jac} and Proposition~\ref{br:prop} give \eqref{rec:weights} with $a=1/\alpha$. Moreover, by Corollary~\ref{rec:bounded}, we have
\[
c_t(u)=D+\frac{t}{a}\geq\sum_{h=1}^n r_h+\frac{t}{a}.
\]

For an admissible partition of $[0,a]$, take $S_N$ and $w_i$ as in the proof of Lemma~\ref{lem:last-level} for $\max(u,a_*g)$. Since $s_i\leq a\leq a_*$, we have $\max(u,s_i g)=-(s_i/a)R+o(R)$ on $K_R$. Thus
\[
 w_1\leq-(S_N/a)R+o(R)\quad\text{on }K_R,\qquad e_n(w_1)\leq S_N.
\]
By \eqref{metric:env1}, $w_1$ has two-sided logarithmic bounds. Applying Proposition~\ref{br:prop} to $(a/S_N)w_1$ with the same sets $K_R$ gives
\[
V_n\leq\frac{a^n}{S_N^k}.
\]
Since $V_k=V_n/a$, we obtain \eqref{rec:coupling} by letting $N\to+\infty$ and taking the supremum over all partitions.

By \eqref{rec:coupling} and the arithmetic--geometric mean inequality, $\sum_{h=1}^k r_h\geq kS(a)/a$. For every choice satisfying \eqref{rec:weights}, Lemma~\ref{br:select} and the proof of \eqref{eq:partial} apply to these $V_j$. Since $r_h\geq1/a$, interpolation as in \eqref{rec:interpolate} gives the bound for $\mathcal L_{\rm gr}(F,t)$. If $F(k)=d^k$, then $S(a)\geq1+H(a)$ by the proof of Theorem~\ref{thm:last-slope}, and the assertion follows from \eqref{eq:last-threshold}.
\end{proof}

\begin{example}\label{rec:two-constraints}
In $\C^2$ take $F=G_{(\delta_1+\delta_2)/2}$, the function of mixed masses of $u_J/2$ for $J$ in Example~\ref{ex:fractional-monomial-masses}. Then $d=1$, $E=3/2$ and $a_*=2$ by \eqref{eq:least-common-cutoff}. For $1\leq a\leq2$ and $r_2=1/a$, the pair $(1,2)$ in \eqref{rec:weights} gives
\[
 r_1\geq
 \begin{cases}
  1 & (0<s<1),\\
  2a/(a+1) & (1\leq s<2),\\
  2a/3 & (s\geq2).
 \end{cases}
\]
The pair $(0,1)$ requires only $r_1\geq1$. For $(0,2)$ we have equality when $s<1$ and the same bounds as for $(1,2)$ when $s\geq1$. Thus it suffices to take $r_1\geq2a/(a+1)$. Since
\[
 \frac{2a}{a+1}+\frac1a-\frac{11}{6}
 =\frac{(2-a)(3-a)}{6a(a+1)}\geq0,
\]
the minimum is $11/6$ at $a=2$. Moreover, $H(a)=2(a-1)$ on $[1,2]$ and $H(a)=+\infty$ for $a>2$. Hence by \eqref{eq:last-threshold},
\[
 Q_0(F)=7/4 < \mathcal L_{\rm gr}(F,0)=11/6
            <\mathcal L_{\rm cut}(F,0)=c_{*,0}(F)=2.
\]
\end{example}

\pagebreak
\subsection{The minimum for a prescribed Lelong number and residual mass}\label{sec:prescribed-two-data}

Recall from Section~\ref{sec:increments} that $\mathcal U(d,E)$ consists of the psh germs $u$ with $e_1(u)=d$ and $\widehat e_n(u)=E$.

\begin{theorem}\label{thm:prescribed-two-data}
Let $n\geq2$, $k=n-1$, $d>0$ and $d^n\leq E<\infty$. For every $t>-n$ we have
\[
 \min_{u\in\mathcal U(d,E)}c_t(u)=
 \begin{cases}
 \tau/d,&-n<t\leq 1-n,\\[2pt]
 1/d+(\tau-1)(d/E)^{1/k},&1-n\leq t\leq0,\\[2pt]
 1/d+k\big((1+t)d/E\big)^{1/k},&0\leq t\leq E/d^n-1,\\[2pt]
 k/d+\Delta_{d,E}(k,\tau),&t\geq E/d^n-1,
 \end{cases}\qquad \tau=n+t.
\]
For each $t$ the minimum is attained by a toric indicator with $e_n=E$. The same formula holds for $u\in\mathcal E_{\rm loc}$ with $e_1(u)=d$ and $e_n(u)=E$.
\end{theorem}
\begin{proof}
First let $0\leq t\leq E/d^n-1$. Apply Lemma~\ref{sl:levels} to $\max(u,sg)$, $s>d$, with $q=1$. By Lemma~\ref{br:jac} and Proposition~\ref{br:prop}, $r_n=\alpha$, $\sum_j r_j\leq D$, $V_1\leq d$ and $V_n\leq E$. Thus
\[
 c_t(\max(u,sg))\geq\sum_{j=1}^k r_j+(1+t)r_n,\qquad
 r_1\geq1/d,\qquad \prod_{j=1}^n r_j\geq1/E .
\]
Put $a=\big(E/((1+t)d)\big)^{1/k}\geq d$. The product of the $n$ numbers
\[
 dr_1,\qquad ar_j\quad(2\leq j\leq k),\qquad (1+t)ar_n
\]
is at least one. By the arithmetic--geometric mean inequality,
\[
 c_t(\max(u,sg))\geq\frac na+\left(1-\frac da\right)r_1
 \geq\frac1d+\frac ka.
\]
Let $s\to\infty$ in \eqref{eq:sharp-cutoff}. Equality holds for the diagonal germ with exponents
\[
 \big(d,\underbrace{a,\ldots,a}_{n-2},(1+t)a\big)
\]
by \eqref{eq:diagonal-inverse}, since $d(1+t)a^k=E$.

For $1-n\leq t\leq0$, by concavity of $t\mapsto c_t(u)$ and the estimate for $c_0(u)$, we have
\[
 c_t(u)\geq -\frac{t}{k}c_{1-n}(u)+\frac{\tau-1}{k}c_0(u)
 \geq \frac1d+(\tau-1)(d/E)^{1/k}.
\]
For the above diagonal germ corresponding to $t=0$, the last $k$ coefficients are equal. By \eqref{eq:diagonal-inverse}, the function $t\mapsto c_t$ is affine on $[1-n,0]$. Hence equality holds for every $1-n\leq t\leq0$. For $-n<t\leq1-n$, the assertion follows from \eqref{eq:initial-threshold-linear}.

Assume that $1+t\geq E/d^n$. We write $A+(x-k)/b$ for the supporting line to $x\mapsto c_{x-n}(u)$ at $\tau$, where $1/b=c'_{t,+}(u)$. If $b=d$ then $c_t(u)=\tau/d\geq k/d+\Delta_{d,E}(k,\tau)$. If $b>d$ and $A\geq k/d$, the line meets $x/d$ at some $r\in[k,\tau]$. Thus $c_{x-n}(u)\leq h_{r,b}(x)$ for $x\geq0$ and \eqref{eq:increment-mass} gives $b\leq B^\sharp(r)$. It follows that
\[
 c_t(u)=r/d+(\tau-r)/b\geq k/d+\Delta_{d,E}(k,\tau).
\]
If $A<k/d$, then $A\geq c_{-1}(u)>0$ and
\[
E\geq I_n(u)\geq k^n\int_k^{+\infty}
\frac{dx}{(A+(x-k)/b)^n}=b\left(\frac{k}{A}\right)^k.
\]
Applying the arithmetic--geometric mean inequality to $k$ copies of $dA/k$ and one copy of $(k/(dA))^k$, we get
\[
 \left(\frac{k}{dA}\right)^k-1\geq k-dA>0 .
\]
Since $(1+t)d^k/E\geq1/d$, it follows that
\[
 c_t(u)\geq A+\frac{1+t}{E}\left(\frac{k}{A}\right)^k
 \geq\frac{k}{d}+\frac{(1+t)d^k}{E}
 \geq\frac{k}{d}+\Delta_{d,E}(k,\tau),
\]
where the last inequality follows by taking $r=k$.
If $1+t=E/d^n$, then $r=k$ attains the minimum since $B^\sharp(k)/d=E/d^n$. In this case both expressions are equal to $n/d$. For every $r$ attaining the minimum, equality holds for the indicator $v_r$ defined by \eqref{eq:increment-model}. Since in the proof of the lower bounds we only use $\widehat e_n(u)\leq E$, the last assertion follows.
\end{proof}

\bigskip
\noindent
\begin{minipage}{\textwidth}
\small
PHAM HOANG HIEP\\[3pt]
Institute for Artificial Intelligence,\\
University of Engineering and Technology,\\
Vietnam National University, Hanoi, Vietnam\\
\texttt{phhiepvn@vnu.edu.vn}
\end{minipage}

\end{document}